\documentclass[12pt,oneside]{article}
\usepackage[T1]{fontenc}
\usepackage[utf8]{inputenc}
\usepackage{lmodern,amsmath,amssymb,amsthm,mathtools}
\usepackage[margin=1in]{geometry}
\usepackage{microtype,enumitem,booktabs,array,needspace}
\usepackage{tikz}
\usepackage{float}
\usepackage{indentfirst}
\usetikzlibrary{arrows.meta,positioning,calc}
\tikzset{proofbox/.style={draw,rounded corners=2pt,align=center,
 font=\footnotesize,text width=6.0cm,inner sep=6pt},
 proofarrow/.style={-{Latex[length=2mm]},thick}}
\usepackage{xcolor}
\usepackage[colorlinks=true,linkcolor=blue,citecolor=red,urlcolor=green]{hyperref}

\mathtoolsset{showonlyrefs}
\newtheorem{theorem}{Theorem}[section]
\newtheorem{proposition}[theorem]{Proposition}
\newtheorem{problem}[theorem]{Problem}
\newtheorem{lemma}[theorem]{Lemma}
\newtheorem{corollary}[theorem]{Corollary}
\newtheorem{definition}[theorem]{Definition}
\newtheorem{remark}[theorem]{Remark}
\newcommand{\av}[1]{\mu\left(#1\right)}
\newcommand{\R}{\mathbb R}
\newcommand{\C}{\mathbb C}
\newcommand{\D}{\Delta}
\newcommand{\Q}{\mathbb Q}
\newcommand{\Z}{\mathbb Z}
\newcommand{\N}{\mathbb N}
\newcommand{\T}{\mathbb T}
\newcommand{\frakg}{\mathfrak n}
\newcommand{\cum}{\operatorname{cum}}

\newcommand{\Lie}{\operatorname{Lie}}
\newcommand{\Sch}{\mathcal S}
\newcommand{\rd}{\mathrm d}
\newcommand{\norm}[1]{\left\|#1\right\|}
\newcommand{\abs}[1]{\left|#1\right|}

\usepackage{mathrsfs}
\newcommand{\g}{\mathfrak g}
\newcommand{\ns}{\mathfrak n^s}
\newcommand{\nuu}{\mathfrak n^u}
\newcommand{\cD}{\mathcal D}
\newcommand{\cL}{\mathcal L}
\newcommand{\cE}{\mathcal E}
\newcommand{\cB}{\mathcal B}
\DeclareMathOperator{\Ad}{Ad}

\newenvironment{proofdependencies}{\begin{center}\small
\begin{tabular}{@{}>{\raggedright\arraybackslash}p{.24\textwidth}
>{\raggedright\arraybackslash}p{.37\textwidth}
>{\raggedright\arraybackslash}p{.31\textwidth}@{}}
\toprule Result & Ingredients and argument & Role in the proof\\\midrule}
{\bottomrule\end{tabular}\end{center}}

\makeatletter
\newcommand{\subjclass}[2][2020]{%
  \def\@subjclassyear{#1}%
  \def\@subjclass{#2}%
}
\newcommand{\keywords}[1]{\def\@keywords{#1}}
\newcommand{\printinfo}{%
  \begingroup
    \renewcommand{\thefootnote}{}%
    \footnotetext{%
      \hspace*{-1.8em}
      \begin{minipage}[t]{\dimexpr\textwidth-1.8em\relax}
        \small
        \textbf{\@subjclassyear\ Mathematics Subject Classification.}
        \@subjclass.\\
        \textbf{Keywords.} \@keywords.
      \end{minipage}%
    }%
  \endgroup
}
\makeatother

\title{Mixing local limit theorems and Edgeworth expansions for algebraic automorphisms and homogeneous flows}
\author{Changguang Dong, Qiujie Qiao}
\subjclass[2020]{Primary 37A50; Secondary 37A17, 37A25, 37D30, 60F05}
\keywords{Mixing local limit theorem, Edgeworth expansion,
nilmanifold automorphism, homogeneous flow, partial hyperbolicity,
cohomological equation, twisted resolvent}
\date{\today}

\begin{document}

\maketitle
\printinfo

\begin{abstract}
We establish mixing local limit theorems and Edgeworth expansions
for smooth centered observables with positive definite asymptotic covariance. 
For ergodic automorphisms of compact nilmanifolds, 
the expansions hold to every fixed order for Schwartz test functions. 
For partially hyperbolic homogeneous flows on compact irreducible
semisimple quotients and their time-one maps, the same conclusion holds 
 under suitable arithmetic hypotheses. 
 The proof combines directional exponential mixing, finite cumulant expansions, 
and quantitative regularization of approximate twisted eigenfunctions. 
\end{abstract}

\tableofcontents

\section{Introduction and main results}\label{common:intro}

In this paper, we establish mixing local limit theorems and 
Edgeworth expansions for three classes of systems: 
ergodic automorphisms of compact nilmanifolds, 
partially hyperbolic homogeneous flows 
on compact irreducible semisimple quotients, and their time-one maps. 

Central limit theorems characterize the Gaussian fluctuations
of centered Birkhoff sums and ergodic integrals normalized
by the square root of time.
Classical results include geodesic flows on compact manifolds
of negative curvature \cite{Sinai60,Ratner73}, Anosov
diffeomorphisms \cite{GH}, and mixing shifts of finite type
equipped with Gibbs measures \cite{CP90}.
Subsequent work extends these results to nonuniformly
hyperbolic systems \cite{Young98,Young99}, intermittent maps
\cite{Gouezel04}, and classes of partially hyperbolic systems
\cite{Dolgopyat04,FMT03}. 
In algebraic dynamics, central limit theorems are established
for ergodic toral automorphisms \cite{LeBorgne99},
ergodic automorphisms of compact nilmanifolds \cite{GS}, 
and certain homogeneous actions under the assumption of 
exponential mixing of all orders \cite{BG20}.

Local limit theorems resolve probabilities on a fixed spatial
scale, while their mixing versions further incorporate
correlations with observables at the initial and terminal
points of the orbit.
Under suitable regularity and arithmetic assumptions,
local limit theorems have been established for Anosov
diffeomorphisms and subshifts of finite type \cite{GH},
certain systems admitting Young towers \cite{Gouezel05},
and the planar periodic Lorentz process with finite horizon \cite{SV04}.
Other results cover certain circle extensions of nonuniformly
expanding maps \cite{Gouezel09},
fluctuations of the slow variable in partially hyperbolic
fast--slow systems \cite{DL18},
and sequences of expanding maps with observables varying
in time \cite{DH24}.
For flows, mixing local limit theorems are available for
suspensions over classes of hyperbolic and nonuniformly
hyperbolic systems \cite{DN}.

Edgeworth expansions provide higher-order corrections
to the Gaussian approximation in the central limit theorem.
Under suitable regularity and arithmeticity assumptions,
such expansions are available for expanding maps \cite{FL}
and uniformly hyperbolic systems, including Anosov
diffeomorphisms and shifts of finite type \cite{CP90,PP90}.
Results also extend to certain nonuniformly hyperbolic
systems, including Sinai billiards \cite{FP}, and certain
partially hyperbolic toral endomorphisms \cite{CF}. 
Edgeworth expansions similarly refine local limit
theorems in several of these settings \cite{FP,CF}.
A fuller discussion of the background and related literature
is given in \S \ref{sec:literature}.

The theory of local limit theorems is less developed
for dynamical systems that have zero Lyapunov exponents.
In his ICM 2026 plenary proceedings article, Dolgopyat
poses the following problem.

\begin{problem}[{\cite{DolgopyatICM}, Problem 2.1}]\label{Do-problem}
Prove the local limit theorem for $\displaystyle \sum_{n=0}^{N-1} A(f^n x)$
where $f:\mathbb T^d\to\mathbb T^d$ is a linear toral automorphism
whose spectrum does not contain roots of unity and
is not contained in the unit circle, $A$ is a smooth function,
and $x\in\mathbb T^d$ is uniformly distributed on the torus.
\end{problem}

The survey records the local limit theorem in this setting
as already known in the hyperbolic case, when no eigenvalue lies
on the unit circle.
The remaining case allows eigenvalues on the unit circle
and hence neutral directions.

In this paper, we answer this problem for smooth centered
observables with positive definite asymptotic covariance. 
Without this nondegeneracy assumption, the Gaussian local
limit theorem with the usual normalization may fail.
(For example, if $\varphi=u\circ\mathcal T-u$ with
$u\in C^\infty(M,\R)$, then
$S_n\varphi=u\circ\mathcal T^n-u$ is uniformly bounded
and its asymptotic variance is zero.
Choose $\psi\in C_c^\infty(\R)$ equal to one on
$[-2\|u\|_\infty,2\|u\|_\infty]$.
Then $\sqrt n\,\mu(\psi(S_n\varphi))=\sqrt n\to\infty$,
so the usual Gaussian local limit asymptotics cannot hold.)
More generally, under the hypotheses stated in
\S \ref{nil:application} and \S \ref{flow:application}, 
we establish mixing local limit theorems
and Edgeworth expansions for ergodic automorphisms
of compact nilmanifolds $N/\Gamma$, essentially accessible
homogeneous flows on compact semisimple quotients, and
the time-one maps of such flows with arbitrary smooth observables. 
They allow nontrivial center directions and do not require
uniform hyperbolicity.
For toral automorphisms, the local limit theorem follows
from Theorem \ref{thm: nil main thm} by taking
$N=\R^m$, $\Gamma=\Z^m$, and $a=b\equiv1$.
The theorem also gives the mixing local limit theorem
with endpoint observables and Edgeworth expansions
to every fixed order.

In our setting, we obtain Edgeworth expansions by combining
the expansion near the origin with estimates away from the origin,
at intermediate and large frequencies;
see \S \ref{sec:strategy} for an outline of the proof. 

Throughout this paper, we use $M$ to denote the nilmanifold
or homogeneous space under consideration, 
and we use $\mu$ to denote the normalized Haar measure on $M$. 
For a map $F:M\to\mathbb{R}^d$ with integer $d\geq 1$, 
we write $\mu(F)=\int_M F\,\rd\mu$ for short. 
The observable $\varphi:M\to\mathbb{R}^d$ is \textbf{smooth} and \textbf{centered}, 
meaning that $\varphi\in C^\infty(M;\R^d)$ and $\mu(\varphi)=\mathbf{0}$. 
The functions $a,b:M\to\mathbb{C}$ are complex-valued observables 
evaluated at the initial and terminal points of an orbit, respectively; 
we call them the {\bf endpoint observables}. 
We use $\mathcal T$ for a discrete map and $g_t$ for a flow on $M$. 
The corresponding {\bf Birkhoff sums} and {\bf ergodic integrals} are denoted by
\[
S_n\varphi = \sum_{k=0}^{n-1} \varphi \circ \mathcal T^k
\quad \text{and} \quad
S_T\varphi = \int_0^T \varphi \circ g_t\,\rd t,
\]
respectively.
When a statement concerns
both settings, $R_L$ denotes the action at the observation length $L$,
where either $L=n\in\N$ with $n\geq 1$, or $L=T>0$. 
The {\bf asymptotic covariance matrix} is denoted by $\Sigma$, defined for $z \in \R^d$ by
\[
z^{\mathsf T}\Sigma z = \lim_{L \to \infty} \frac{1}{L}\mu\left((z\cdot S_L\varphi)^2\right),
\]
or equivalently in entrywise form as
\[
\Sigma_{ij} = \lim_{L \to \infty} \frac{1}{L}\mu\left((S_L\varphi)_i (S_L\varphi)_j\right), \quad 1 \leq i,j \leq d.
\]
Lemma \ref{flow:lem:directional} and Lemma \ref{nil:lem:directional} 
give exponential decay of correlations between the components
of $\varphi$. These correlations are therefore absolutely
summable in discrete time and absolutely integrable in continuous time. 
This gives the existence of the limits in the definition of $\Sigma$. 

When $\Sigma$ is positive definite, abbreviated as $\Sigma>0$, 
let $\lambda_{\min}(\Sigma)$ denote its smallest eigenvalue. 
We denote the {\bf centered Gaussian density} with covariance $\Sigma$ by 
\[
 g_\Sigma(z)=\frac{\exp(-z^{\mathsf T}\Sigma^{-1}z/2)}
 {(2\pi)^{d/2}\sqrt{\det\Sigma}}. 
\]
In this notation, the {\bf mixing local limit theorem} (MLLT) asserts that
\[
 L^{d/2}\mu\left(a(b\circ R_L)\psi(S_L\varphi-\sqrt Lz)\right)
 \to\mu(a)\mu(b)\left(\int_{\R^d}\psi\right)g_\Sigma(z),
\]
uniformly in $z\in\R^d$. The regularity of the endpoint observables and the test function
$\psi$ is specified in each theorem.  
All higher-order statements apply to an arbitrary \emph{fixed} order 
and do not assert convergence of an infinite series. 

\smallskip\noindent
{\bf Notation.}
Throughout this paper, constants without parameter subscripts,
such as $C,c>0$, depend only on the underlying dynamics and the
chosen vector observable $\varphi$ (denoted by $f$ for a time-one map);
numerical subscripts merely distinguish such constants.
Geometric choices, including the metric, Lie-algebra bases, and
coordinate charts, are fixed once for each system and are treated as
part of the underlying dynamics.
Parameter subscripts list all additional dependencies: for example,
$C_a$, $C_b$, and $C_{a,b,N}$ depend only on the indicated endpoint
observables or expansion order, in addition to the dynamics and the
vector observable.
Here $\asymp$ means that each side is bounded above by a positive
constant times the other, and the same dependence convention applies
to the implicit constants in $O(\cdot)$ and $\asymp$.
Constants may vary from line to line while retaining the stated
dependencies.

\subsection{Main results for nilmanifold automorphisms}\label{nil:application}
Let $N$ be a connected, simply connected nilpotent Lie group, 
let $\Gamma<N$ be a lattice, and let $\alpha\in\operatorname{Aut}(N)$ satisfy $\alpha(\Gamma)=\Gamma$. Set
\[
 M=N/\Gamma,\quad \mathcal T(x\Gamma)=\alpha(x)\Gamma.
\]
Equip $M$ with normalized Haar measure $\mu$, and assume that $\mathcal T$ is ergodic.
Fix $\varphi\in C^\infty(M,\R^d)$ with $\mu(\varphi)={\bf 0}$. 
We assume throughout that $\Sigma$ is positive definite. 

Our first result gives Edgeworth expansions for nilmanifold automorphisms. 

\begin{theorem}\label{thm: nil main thm}
Let $\mathcal T$ and $\varphi$ be as above, with $\mathcal T$ ergodic and $\Sigma$ positive definite. 
For every $a,b\in C^\infty(M,\C)$, $\psi\in\Sch(\R^d)$, 
and integer $J\geq0$, there are explicitly defined functions $Q_0,\ldots,Q_J$, 
each a polynomial multiple of $g_\Sigma$, such that, for every $n\geq1$,
\begin{align}\label{thm: nil main thm-(1)}
 \sup_{z\in\R^d}\left|
 n^{d/2}\mu\left(a(b\circ \mathcal T^n)\psi(S_n\varphi-\sqrt n\,z)\right)
 -\sum_{j=0}^{J}n^{-j/2}Q_j(z)\right|
 \leq C_{J,a,b,\psi}\,n^{-(J+1)/2}.
\end{align}
The coefficients $Q_j$ are defined in \S \ref{sec:coefficient-formula} (see \eqref{common:formal} and \eqref{common:Q}). In particular,
\[
 Q_0(z)=\mu(a)\mu(b)\left(\int_{\R^d}\psi(y)\,\rd y\right)g_\Sigma(z).
\]
For $a,b\in C(M,\C)$ and $\psi\in C_c(\R^d)$, 
we have the leading mixing local limit 
\begin{align}\label{thm: nil main thm-(2)}
\lim_{n\to\infty} \sup_{z\in\R^d}\left|
 n^{d/2}\mu\left(a(b\circ \mathcal T^n)\psi(S_n\varphi-\sqrt n\,z)\right)
 -\mu(a)\mu(b)\left(\int_{\R^d}\psi(y)\,\rd y\right)g_\Sigma(z)\right|=0.
\end{align}
\end{theorem}

The theorem requires neither accessibility nor an embedding of the
automorphism into a higher-rank action. 
Nontrivial Jordan blocks on the center subspace are allowed. 
For the toral automorphism in {\bf Problem \ref{Do-problem}}, 
take $N=\R^m$, $\Gamma=\Z^m$, $a=b\equiv1$, and $\varphi=A-\mu(A)$. 
If the asymptotic variance is positive, 
\eqref{thm: nil main thm-(2)} gives the local limit theorem for $S_nA-n\mu(A)$.

To illustrate the main ideas in a simpler setting,
we recommend that the reader begin with Appendix \ref{app:short proof}, 
which gives a self-contained proof of the local 
and mixing local limit theorems for toral automorphisms 
with $C^1$ observables and positive definite covariance.

\subsection{Main results for homogeneous flows and their time-one maps}\label{flow:application}\label{flow:sec:intro}

Let $G$ be a connected semisimple Lie group with finite center and no compact factors,
so that $\operatorname{Ad}(G) = \prod_{i=1}^q G_i$ decomposes into noncompact simple factors $G_1,\dots,G_q$.
Let $\Gamma<G$ be a cocompact irreducible lattice,
let $M=\Gamma\backslash G$, and let $\mu$ be normalized Haar measure. 
 Recall that a lattice $\Gamma<G$ is \textbf{irreducible} if,
for every nonempty proper subset $I\subset\{1,\ldots,q\}$,
the projection of $\operatorname{Ad}(\Gamma)$ onto
$\prod_{i\in I}G_i$ is dense; when $q=1$, every lattice is irreducible.

Fix $H_0\in\g=\Lie(G)$ and write
\[
 a_t=\exp(tH_0),\quad g_t(x)=xa_t,\quad
 Xf=\left.\frac{\rd}{\rd t}\right|_{t=0}f\circ g_t.
\]
Assume the hyperbolic part of the real Jordan decomposition of $H_0$
is nonzero. Let $\ns$ and $\nuu$ be the stable and unstable subalgebras for
$\Ad(a_t^{-1})$; see \S \ref{sec:algebraic-notation} for more details. 

\begin{definition}\label{def:essential-accessibility}
The flow $(g_t)$ is {\bf essentially accessible} with respect to $\mu$
if every measurable union of strong stable--unstable accessibility
classes has $\mu$-measure zero or one.
\end{definition}

Let $H$ be the connected subgroup with Lie algebra
\[
\mathfrak h=\Lie(\ns,\nuu).
\]
Since the hyperbolic part of $H_0$ is nonzero, $H$ is a
noncompact closed subgroup of $G$.
By Moore's ergodicity theorem, irreducibility of $\Gamma$
implies that the right $H$-action is ergodic.
Because the accessibility classes are precisely the right
$H$-orbits, essential accessibility is equivalent to ergodicity
of this right action, so the flow is naturally essentially accessible.
When $H=G$, the Lie algebra is bracket generating; 
the case $H\ne G$ can occur on an irreducible quotient 
and is treated in \S \ref{ea:sec:proper}.

Fix $\varphi\in C^\infty(M,\R^d)$ with $\mu(\varphi)={\bf 0}$. 
We require $\Sigma$ to be positive definite.  

\subsubsection{Arithmetic hypotheses}\label{subsect:Arithmetic hypotheses}

We write $\mathbb{S}^1=\{z\in\mathbb C:|z|=1\}$. 
Let $b_1=\dim H^1(M;\R)$. Choose smooth closed real one-forms
$\omega_1,\ldots,\omega_{b_1}$ whose cohomology classes form a
$\Z$-basis of the lattice of classes in $H^1(M;\R)$
with periods in $2\pi\Z$. Thus, each $\omega_j$ has periods
in $2\pi\Z$, and there exists a smooth map $u_j:M\to \mathbb{S}^1$
such that
\[
-iu_j^{-1}\,\rd u_j=\omega_j.
\]
Indeed, fix a base point $x_0\in M$ and define
\[
u_j(x)=\exp\left(i\int_{x_0}^x\omega_j\right),
\]
where the integral is taken along any piecewise smooth path
from $x_0$ to $x$. Since $\omega_j$ has periods in
$2\pi\Z$, the definition is independent of the chosen path.
Moreover, by the Poincar\'e lemma, $\omega_j$ is locally exact.
Consequently, $u_j$ is smooth and satisfies
$-iu_j^{-1}\rd u_j=\omega_j$.

Put $J=(J_1,\ldots,J_{b_1})$, where $J_j=\omega_j(X)$. These functions have zero Haar mean, as proved in Lemma \ref{flow:lem:closedforms}. Define the nonnegative quadratic form
\[
 \mathcal Q(\theta,\zeta)=\lim_{T\to\infty}T^{-1}
 \left\|S_T(\langle\theta,\varphi\rangle+\langle\zeta,J\rangle)\right\|_2^2,
 \quad (\theta,\zeta)\in\R^d\times\R^{b_1}.
\]
The limit exists by the second-order cumulant asymptotics in
Proposition \ref{flow:prop:cumulants}, applied to the smooth
centered vector-valued observable $(\varphi,J)$.
If $b_1=0$, expressions involving $J$ or $\zeta$ are omitted. 
We use the following two hypotheses separately.

\begin{definition}\label{flow:def:arithmetic}
\textbf{Continuous nonarithmeticity condition}, denoted by \textup{(NA)}, 
means that for no $\theta\in\R^d\setminus\{\bf 0\}$ and $\omega\in\R$ is 
there a continuous $v:M\to \mathbb{S}^1$ such that
\[
 e^{i\langle\theta,S_t\varphi(x)\rangle}v(g_tx)=e^{i\omega t}v(x)
 \quad\hbox{for every }x\in M,\ t\in\R.
\]
\end{definition}

\begin{definition}\label{flow:def:arithmetic-D}
The \textbf{quantitative separation condition}, denoted by \textup{(D)}, means that there are $c_0>0$ and $\tau\geq0$ such that
\[
 \mathcal Q(\theta,k)\geq
 c_0\frac{\min(1,|\theta|^2)}{(1+|\theta|+|k|)^\tau},
 \quad \theta\ne0,\quad k\in\mathbb Z^{b_1}.
\]
\end{definition}

This Diophantine-type condition controls how closely a real
combination of $\varphi$ can approach an observable with zero
asymptotic variance after addition of an integral combination of the $J_j$.
Condition \textup{(D)} implies \textup{(NA)};
see Corollary \ref{flow:cor:D_NA}. 
The quadratic form $\mathcal Q$ is independent of the chosen smooth
closed representatives $\omega_j$. Changing the integral basis
preserves condition \textup{(D)} above, with the same exponent $\tau$
and possibly a different constant $c_0$; see
Lemma \ref{flow:lem:closedforms}.

\begin{theorem}[Mixing local limit theorems and Edgeworth expansions]\label{flow:thm:main}
Assume the homogeneous hypotheses of \S \ref{flow:application}, 
and $\Sigma>0$. Let $a,b\in C^\infty(M,\C)$ and $\psi\in\Sch(\R^d)$.
\begin{enumerate}[label=(\roman*)]
\item Under \textup{(NA)}, uniformly for $z\in\R^d$,
\[
 T^{d/2}\mu\left(a\,(b\circ g_T)\psi(S_T\varphi-\sqrt Tz)\right)
 =\mu(a)\mu(b)\left(\int\psi\right)g_\Sigma(z)+o(1),
\]
with the Gaussian density $g_\Sigma$.
This leading limit also holds for $a,b\in C(M,\C)$ and
$\psi\in C_c(\R^d)$.
\item Under \textup{(NA)}, if $\mathcal{F}\psi$ has compact support, 
then for every integer $N\geq0$, uniformly for $z\in\R^d$ and $T\geq2$,
\[
 T^{d/2}\mu\left(a\,(b\circ g_T)\psi(S_T\varphi-\sqrt Tz)\right)
 =\sum_{j=0}^N T^{-j/2}Q_j(z)+O_{N,a,b,\varphi,\psi}(T^{-(N+1)/2}).
\]
\item Under \textup{(D)}, the expansion in \textup{(ii)} holds for 
every Schwartz function $\psi$, without a Fourier-support restriction.
\item If $H\ne G$, the expansion in \textup{(ii)} holds for every
Schwartz function without either arithmetic hypothesis. The leading
limit also holds for $a,b\in C(M,\C)$ and $\psi\in C_c(\R^d)$.
\end{enumerate}
The coefficients are the explicit polynomial multiples of $g_\Sigma$ defined in \S \ref{common:coefficients}. In particular,
\[
 Q_0(z)=\mu(a)\mu(b)\left(\int\psi\right)g_\Sigma(z).
\]
Writing $Q_j=p_jg_\Sigma$, the polynomial $p_j$ has degree at most
$3j$ and satisfies $p_j(-z)=(-1)^jp_j(z)$. For real $a,b,\psi$ every coefficient is real.
\end{theorem}

\begin{corollary}[Vanishing first cohomology and higher rank]
  \label{flow:cor:higherrank}
If $H^1(M;\R)=0$, then $\Sigma>0$ implies \textup{(D)}, 
so Theorem \ref{flow:thm:main} \textup{(iii)} applies. 
In particular, it applies when every simple factor of $G$ 
has real rank at least two.
\end{corollary}

Indeed, if $H^1(M;\R)=0$, then
$\mathcal Q(\theta,0)=\theta^{\mathsf T}\Sigma\theta$.
Lemma \ref{flow:lem:h1} gives the higher-rank cohomology assertion. 
\S \ref{flow:sec:obstructions} gives a sufficient condition
for \textup{(D)} and \textup{(D$_1$)} in terms of the joint covariance matrix.
It also provides an example with positive variance for which
the leading nonlattice mixing local limit theorem fails,
and an example satisfying \textup{(NA)} but not \textup{(D)}. 
The latter shows that qualitative nonarithmeticity alone 
does not guarantee the polynomial frequency separation 
used in our quantitative twisted estimates. 

\subsubsection{Time-one maps}\label{timeone:application} 

Let $\mathcal T=g_1$ for a flow as in \S \ref{flow:application}.
Fix a smooth centered observable $f:M\to\R^d$. 
Here we use $f$ in place of $\varphi$ in the earlier definition of $\Sigma$, 
and still denote the resulting covariance matrix by $\Sigma$. 
Set $J^{(1)}_j(x)=\int_0^1 J_j(g_s x)\,\rd s$ using the forms and
functions from \S \ref{flow:application}. These functions are
centered by Haar invariance and Lemma \ref{flow:lem:closedforms}. For
$\theta\in\R^d$ and $\zeta\in\R^{b_1}$, let
\[
 \mathcal Q_1(\theta,\zeta)=\lim_{n\to\infty}n^{-1}
 \|S_n(\theta\cdot f+\zeta\cdot J^{(1)})\|_2^2.
\]
Integer-time exponential mixing gives the limit.

By the same argument as in Lemma \ref{flow:lem:closedforms},
the quadratic form $\mathcal Q_1$ is independent of the chosen
smooth closed representatives $\omega_j$. Changing the integral
basis preserves condition \textup{(D$_1$)} below, with the same
exponent $\tau$ and possibly a different constant $c_0$.

\begin{definition}\label{timeone:def:arithmetic}
The observable $f$ satisfies the {\bf continuous nonarithmeticity condition}
\textup{(NA$_1$)} if there are no
$\theta\ne0$, $\lambda\in \mathbb{S}^1$, and continuous $v:M\to \mathbb{S}^1$ such that
$e^{i\theta\cdot f}v\circ\mathcal T=\lambda v$.
It satisfies the {\bf quantitative separation condition} \textup{(D$_1$)} if, for some $c_0>0$ and $\tau\geq0$,
\[
 \mathcal Q_1(\theta,k)\geq
 c_0\frac{\min(1,|\theta|^2)}{(1+|\theta|+|k|)^\tau},
 \quad \theta\ne0,\quad k\in\Z^{b_1}.
\]
\end{definition}

\begin{theorem}[Mixing local limit theorems and Edgeworth expansions for the time-one map]
\label{timeone:thm:main}
Let $\mathcal T=g_1$ be the time-one map of a flow as above. Assume $\Sigma >0$ and let $a,b\in C^\infty(M,\C)$.
\begin{enumerate}[label=(\roman*)]
\item Under \textup{(NA$_1$)}, the leading mixing local limit holds
for every Schwartz test function $\psi$, uniformly in $z\in\R^d$.
It also holds for continuous endpoint observables and $\psi\in C_c(\R^d)$.
\item Under \textup{(NA$_1$)}, if $\psi$ is Schwartz and
$\mathcal{F}\psi$ has compact support, then for every $N\geq0$,
uniformly in $z\in\R^d$ and integers $n\geq2$,
\begin{align}\label{timeone:eq:main}
 n^{d/2}\mu\left(a(b\circ\mathcal T^n)\psi(S_nf-\sqrt n\,z)\right)
 =\sum_{j=0}^{N}n^{-j/2}Q_j(z)+O_{N,a,b,f,\psi}(n^{-(N+1)/2}).
\end{align}
\item Under \textup{(D$_1$)}, \eqref{timeone:eq:main} holds for every
Schwartz test function.
\item If $H\ne G$, \eqref{timeone:eq:main} holds for every Schwartz
test function without either arithmetic hypothesis. The leading limit
also holds for continuous endpoints and $\psi\in C_c(\R^d)$.
\end{enumerate}
The coefficients are given by \eqref{common:formal} and
\eqref{common:Q} with the discrete time domain, observable $f$, and
covariance $\Sigma $. In particular the leading term in all four
parts is $Q_0(z)=\mu(a)\mu(b)(\int\psi)g_{\Sigma }(z)$.
\end{theorem}

If $H^1(M;\R)=0$, then $\mathcal Q_1(\theta,0)=\theta^{\mathsf T}
\Sigma \theta$ implies \textup{(D$_1$)} with $\tau=0$. Thus, the
higher-rank criterion of Corollary \ref{flow:cor:higherrank} applies
to the time-one map as well.

These statements apply to  every smooth centered observable $f$ for $g_1$ 
with positive definite asymptotic covariance, 
under the respective hypotheses of (i)-(iv). 
If $f=\int_0^1\varphi\circ g_s\,\rd s$, its discrete sums equal the flow
integrals at integer times. In this case the hypotheses and coefficients
agree, as explained in Remark \ref{timeone:rem:sampling}.

\subsubsection{Scope of the three results}

The following table summarizes the hypotheses for expansions to every
fixed order. Positive definite covariance is assumed in each row.

\begin{center}
\small
\begin{tabular}{@{}
  >{\raggedright\arraybackslash}p{.32\textwidth}
  >{\raggedright\arraybackslash}p{.20\textwidth}
  >{\raggedright\arraybackslash}p{.40\textwidth}@{}}
\toprule
System & Additional hypothesis & Test functions for every fixed order \\
\midrule
Ergodic nilmanifold automorphism
  & None & Schwartz \\
\midrule
\multicolumn{3}{@{}l@{}}{%
  \textbf{Essentially accessible homogeneous systems}} \\[5pt]
Flow or time-one map, $H\ne G$
  & None & Schwartz \\[5pt]
Flow, $H=G$
  & \textup{(NA)} & Schwartz with compact Fourier support \\
  & \textup{(D)} & Schwartz \\[5pt]
Time-one map, $H=G$
  & \textup{(NA$_1$)} & Schwartz with compact Fourier support \\
  & \textup{(D$_1$)} & Schwartz \\
\bottomrule
\end{tabular}
\end{center}

In the first two settings, no additional arithmetic
hypothesis of the type \textup{(D)} or \textup{(D$_1$)}
is needed beyond positive definite covariance.
The following two remarks explain the cohomological facts
underlying the corresponding variance bounds. 

\begin{remark}\label{nil:rem:variance-separation}
For a discrete map, consider an analogue of
\textup{(D$_1$)} in which the integral cohomology classes
are restricted to
\[
\mathscr K_{\mathcal T}
=\ker\left(\mathcal T^*-I:
H^1(M;\Z)\to H^1(M;\Z)\right),
\]
where $\mathcal T^*$ is the pullback map on cohomology
induced by $\mathcal T$, and $I$ denotes the identity map
on $H^1(M;\Z)$.

For an ergodic nilmanifold automorphism, the induced
automorphism of the torus $N/([N,N]\Gamma)$ is ergodic.
The projection onto this torus identifies their first
real cohomology groups and intertwines the induced maps.
Hence $\mathcal T^*$ has no eigenvalue equal to one
on $H^1(M;\R)$.
Since $H^1(M;\Z)$ embeds into $H^1(M;\R)$,
we obtain $\mathscr K_{\mathcal T}=\{0\}$.

In this discrete analogue, the variance lower bound
is required for every class in $\mathscr K_{\mathcal T}$.
We may represent its only class by the constant
function $1$, so the corresponding variance is simply
that of $\theta\cdot\varphi$.
By the definition and positive definiteness of $\Sigma$,
\[
\mathcal Q_{\mathcal T}(\theta,0)
:=\lim_{n\to\infty}\frac1n
\|S_n(\theta\cdot\varphi)\|_2^2
=\theta^{\mathsf T}\Sigma\theta
\geq\lambda_{\min}(\Sigma)\min(1,|\theta|^2),
\quad \theta\ne0.
\]
Thus the variance inequality in this discrete analogue
holds with $\tau=0$ and
$c_0=\lambda_{\min}(\Sigma)$.
\end{remark} 

\begin{remark}\label{flow:rem:proper-arithmetic}
In the homogeneous setting with $H\ne G$, positive definite
covariance implies \textup{(D)} for the flow and
\textup{(D$_1$)} for its time-one map, both with $\tau=0$.
Indeed, $H$ is a nontrivial proper connected normal subgroup
of $G$, so $G$ has at least two noncompact simple factors
and $\operatorname{rank}_{\R}G\geq2$.
Since $\Gamma$ is irreducible, Lemma \ref{flow:lem:h1}
gives $H^1(M;\R)=0$.

Consequently, $b_1=0$, and the joint variance form reduces to
\[
\mathcal Q(\theta,0)
=\theta^{\mathsf T}\Sigma\theta
\geq\lambda_{\min}(\Sigma)|\theta|^2
\geq\lambda_{\min}(\Sigma)\min(1,|\theta|^2).
\]
This proves \textup{(D)} with $\tau=0$.
The same argument applies to $\mathcal Q_1$ and the
asymptotic covariance of the chosen time-one observable,
giving \textup{(D$_1$)} with $\tau=0$. 
Proposition \ref{ea:prop:twist} establishes the twisted
correlation estimate directly, without using
\textup{(D)} or \textup{(D$_1$)}. 
\end{remark}

The same formal expression defines the coefficients in all three
settings, using the corresponding discrete or continuous cumulants; 
see \S \ref{sec:coefficient-formula}.

\subsection{Background and related work}\label{sec:literature} 

This section reviews the literature on limit theorems,
algebraic and directional exponential mixing, cumulant methods,
transfer operators, and cohomological equations.

\subsubsection{Limit theorems and their applications}

Sinai \cite{Sinai60} proves a central limit theorem (CLT) for observables 
of geodesic flows on compact manifolds of constant negative curvature.  
Ratner \cite{Ratner73} extends CLTs to variable negative curvature via Markov partitions. 
Guivarc'h and Hardy \cite{GH} obtain CLTs with quantitative
error bounds for Anosov diffeomorphisms with Gibbs measures. 
Gordin \cite{Gordin69} introduces the martingale approximation
method to establish CLTs for stationary processes via a
martingale decomposition of Birkhoff sums. 
Liverani \cite{Liverani96} uses decay of correlations 
and conditional expectation estimates to formulate CLT criteria for
deterministic systems such as expanding and piecewise hyperbolic maps. 
Coelho and Parry \cite{CP90} use Ruelle transfer operators
to study CLT asymptotics for H\"older observables on mixing
shifts of finite type with Gibbs measures. 

Young \cite{Young98,Young99} uses tower constructions with
return-time tail conditions to obtain CLTs. Gou\"ezel
\cite{Gouezel04} combines inducing and spectral methods to
prove CLTs and stable laws for intermittent maps. 
Field, Melbourne, and T\"or\"ok \cite{FMT03} use spectral methods 
to establish CLTs and Brownian-motion approximations for equivariant H\"older
observables on weakly mixing compact Lie group extensions of
hyperbolic basic sets. Dolgopyat \cite{Dolgopyat04} uses
quantitative equidistribution along unstable leaves to prove
CLTs for certain partially hyperbolic systems. In the
algebraic setting, Le Borgne \cite{LeBorgne99} combines
arithmetic and geometric estimates with the martingale
method to prove CLTs for regular observables of ergodic toral automorphisms. 
Gorodnik and Spatzier \cite{GS} prove
exponential mixing for ergodic automorphisms of compact
nilmanifolds and deduce CLTs for H\"older observables. 
Dolgopyat, Fayad, and Kanigowski \cite{DFK25} combine deviation estimates for
Kochergin flows with a skew-product CLT criterion to
construct zero-entropy volume-preserving flows satisfying the
CLT with $\sqrt{T}$ normalization.

Local limit theorems (LLTs) resolve probabilities on a fixed
spatial scale, while mixing local limit theorems (MLLTs)
incorporate observables at the initial and terminal points of the orbit. 
Stone \cite{Stone65} proves a multidimensional
nonlattice LLT for i.i.d.\ random vectors. 
Dolgopyat \cite{Dolgopyat16} treats independent non-identically
distributed vectors to establish LLTs.
Dolgopyat and Sarig \cite{DS} establish LLTs 
for uniformly bounded additive functionals 
of uniformly elliptic inhomogeneous Markov chains,
allowing both the transition probabilities 
and the observables to vary with time.  
Gou\"ezel \cite{Gouezel05} proves a LLT for centered aperiodic observables 
in the tower H\"older class, assuming return-time tails $O(n^{-\beta})$
with $\beta>2$. 
Gou\"ezel \cite{Gouezel09} combines twisted transfer operators with
operator renewal theory to obtain LLTs for
circle extensions of nonuniformly expanding maps. 
De Simoi and Liverani \cite{DL18} combine standard pairs 
and transfer operators over time blocks to establish LLTs 
for fast--slow systems with expanding circle maps. 
Dolgopyat and Hafouta \cite{DH24} prove LLTs for sums of uniformly
H\"older observables along sequences of expanding maps, 
allowing both the maps and the observables to vary with time.

Mixing local limit theorems are available for several classes of smooth systems, 
under appropriate nonarithmeticity and regularity assumptions. 
Guivarc'h and Hardy \cite{GH} prove MLLTs for Anosov diffeomorphisms
and subshifts of finite type with Gibbs measures. 
Sz\'asz and Varj\'u \cite{SV04} prove MLLTs covering both
lattice and nonlattice Young systems, with application to the
planar periodic Lorentz process. Dolgopyat, Dong, Kanigowski,
and N\'andori \cite{DDKN22-1} use such local limit estimates
to obtain mixing of generalized $T,T^{-1}$ transformations.
The same authors \cite{DDKN22-2} use a mixing
temporal LLT for horocycle windings with nonstandard
normalization to construct a weakly mixing, non-mixing smooth
flow of zero entropy satisfying a CLT.
Dong and Kanigowski \cite{DK22} use local limit estimates to establish the Bernoulli property via conditional
measures for skew products over hyperbolic systems. 
For suspension flows over subshifts of finite type, 
Waddington \cite{Wad96} derives precise large deviation
asymptotics and obtains an LLT as a corollary,
with applications to transitive Anosov flows. 
Dolgopyat and N\'andori \cite{DN} prove MLLTs for
suspension flows via joint base estimates for return times and Birkhoff integrals. 
Dolgopyat, N\'andori, and P\`ene \cite{DNP} establish 
correlation expansions to arbitrary order for sufficiently 
regular observables in certain $\mathbb{Z}^d$ extensions
of hyperbolic flows, including geodesic flows on abelian
covers of compact negatively curved manifolds.   
We refer the reader to Gou\"ezel's survey \cite{Gouezel15} on 
the Nagaev--Guivarc'h spectral method for limit theorems. We remark that in \cite{AF26}, Arana–Herrera and Forni give a general method for upgrading limit theorems to mixing limit theorems under mild ergodicity and hyperbolicity assumptions.

Edgeworth expansions provide higher-order corrections to the
Gaussian approximation in the CLT. They originate in the
classical theory of independent random variables via cumulants \cite{Hall}. 
Fernando and Liverani \cite{FL} give sufficient conditions 
for weakly dependent sequences. 
Fernando and P\`ene \cite{FP} establish higher-order
expansions in both CLT and MLLT settings for dynamical systems. 
Arithmetic effects and resonant frequencies can restrict the
expansion order or modify correction terms. 
Dolgopyat and Fernando \cite{DF} study Edgeworth expansions for sums of
finitely supported i.i.d.\ random variables and analyze the
influence of arithmetic properties. 
Dolgopyat \cite[\S 4.2]{DolgopyatICM} surveys higher-order
asymptotic expansions and resonant frequencies in dynamical systems. 
Dolgopyat and Hafouta \cite{DH} establish 
Edgeworth expansions for integer-valued functionals of
inhomogeneous elliptic Markov chains using equidistribution
modulo integers and characteristic function bounds away from the origin. 

These results illustrate the importance of controlling
characteristic functions away from the origin, in addition
to their cumulant expansions near zero.
Our proof combines these two ingredients;
see \S \ref{sec:strategy} for an outline. 

\subsubsection{Algebraic dynamics and directional exponential mixing}

Lind \cite{Lind} proves exponential decay of
correlations for H\"older observables under ergodic toral
automorphisms, including those with eigenvalues on the unit circle. 
P\`ene \cite{Pene02} uses trigonometric approximation and
Fourier estimates to control correlations for ergodic toral automorphisms, 
and establishes limit theorems for averaging errors. 
Dolgopyat \cite{Dolgopyat04} establishes several probabilistic
limit theorems for partially hyperbolic systems, including
the central limit theorem, an invariance principle, and
limit theorems for fluctuations in averaging. 
For ergodic toral automorphisms, his results also recover
the limit theorem for averaging errors in \cite{Pene02}. 

Gorodnik and Spatzier \cite{GS} prove exponential mixing of all
orders for ergodic automorphisms of compact nilmanifolds and derive
probabilistic limit theorems, regularity of solutions to cohomological
equations, and quantitative equidistribution of unstable plaques.
These results allow neutral directions and provide important inputs
for the systems considered here.

For homogeneous systems, Kleinbock and Margulis \cite{KM}
derive exponential mixing estimates from bounds on matrix
coefficients under suitable spectral gap assumptions. 
Oh \cite{Oh} obtains explicit uniform bounds for
$K$-finite matrix coefficients of unitary representations
of connected simple Lie groups with finite center and
real rank at least two, assuming that the representations
have no nonzero invariant vectors. 
Bj\"orklund, Einsiedler, and Gorodnik \cite{BEG20} establish
exponential mixing of all orders for actions of semisimple
Lie groups on homogeneous spaces under a strong spectral gap assumption. 
Their estimates control correlations of several observables 
in terms of Sobolev norms and the separation of the acting group elements.

Wang \cite{WangNil} uses multiple fractional cohomological
equations to obtain directional exponential correlation estimates and
exponential mixing of all orders for nilmanifold automorphisms.
In the semisimple setting, Wang \cite{WangFlow} develops
a fractional cohomological method to prove analogous estimates
under a strong spectral gap assumption. 
These correlation estimates use partial Sobolev norms
along specified subgroups. In the forms used here,
these are the stable and center-unstable subgroups. 
The directional exponential mixing estimates 
proved by Wang play a key role in this paper. 

We refer the reader to \S \ref{subsec:Cumulants, directional exponential mixing, and blocking}
for an explanation of why ordinary exponential mixing does not 
directly yield the required estimates, whereas directional exponential mixing does.

\subsubsection{Cumulant methods and higher order expansions}

Two prominent approaches to probabilistic limit theorems
are the cumulant method and spectral methods.
The cumulant method relies on quantitative correlation decay
to bound higher-order cumulants and deduce normal approximations. 
Bj\"orklund and Gorodnik \cite{BG20} apply this technique
to prove central limit theorems for exponentially mixing
group actions, with applications to Cartan actions on homogeneous spaces. 
D\"oring, Jansen, and Schubert \cite{DJS} provide a systematic
account of quantitative normal approximation via cumulant bounds.

Spectral methods, by contrast, analyze perturbations of transfer
or evolution operators associated with the dynamics.
Guivarc'h and Hardy \cite{GH} pioneer this approach to obtain
limit theorems for Markov chains and Anosov diffeomorphisms.  
More recently, 
Fernando and Liverani \cite{FL} give sufficient conditions
for several forms of Edgeworth expansions for weakly dependent
sequences through a spectral approach, with applications
to dynamical systems and Markov chains.
Fernando and P\`ene \cite{FP} use spectral methods to establish
higher-order expansions in central and mixing local limit
theorems, including correlations with observables at both endpoints of the orbit. 

In this paper, we use the cumulant method to derive
central expansions of weighted characteristic functions.
Finite moment--cumulant identities then allow us to compute
the expansion coefficients and control the remainder,
without assuming convergence of an infinite cumulant series.
We refer the reader to \S \ref{subsec:Cumulants, directional exponential mixing, and blocking}
for an explanation of these methods and their roles in our argument. 

\subsubsection{Transfer operators, anisotropic spaces, and twisted estimates}

Transfer operators provide a functional approach to the
statistical properties of dynamical systems.
Decay of correlations and limit theorems can be studied 
through their spectral properties on suitable function spaces. 
We refer the reader to the book by Demers, Kiamari, and Liverani
\cite{DKL21} for an introduction to this method in the hyperbolic setting. 

For invertible systems, anisotropic spaces account for the
different behavior of stable and unstable directions.
Blank, Keller, and Liverani \cite{BKL02} study the
Ruelle--Perron--Frobenius spectrum of Anosov maps on anisotropic
Banach spaces.
Gou\"ezel and Liverani \cite{GL06} construct Banach spaces
adapted to Anosov systems and establish spectral estimates
via Lasota--Yorke inequalities and compact embeddings;
in \cite{GL08}, they extend this approach to compact locally
maximal hyperbolic sets and weighted transfer operators
associated with Gibbs measures.
Baladi and Tsujii \cite{BT07} construct anisotropic
H\"older and Sobolev spaces using Fourier decompositions
adapted to stable and unstable cones.
Baladi's monograph \cite{Baladi18} gives a systematic
account of these methods and their applications to dynamical
zeta functions and determinants. 

Microlocal methods provide another construction of
anisotropic spaces.
Faure, Roy, and Sj\"ostrand \cite{FRS08} study Ruelle
resonances for Anosov diffeomorphisms on anisotropic
Sobolev spaces.
Faure and Sj\"ostrand \cite{FS11} construct anisotropic
Sobolev spaces for generators of Anosov flows and obtain
bounds on the density of Ruelle resonances.
Dyatlov and Zworski \cite{DZ16} use microlocal resolvent
estimates to prove meromorphic continuation of dynamical
zeta functions for Anosov flows.

These methods also apply beyond uniformly hyperbolic maps.
Giulietti and Liverani \cite{GL19} study
ergodic integrals and cohomological equations for certain
parabolic flows through transfer operators associated with
their renormalizing dynamics. 
Butterley and Kim \cite{ButterleyKim} construct anisotropic
Banach spaces on Heisenberg nilmanifolds and analyze the
spectrum of the composition operator associated with a
partially hyperbolic automorphism. 
Tsujii and Zhang \cite{TZ26} use anisotropic
Sobolev spaces to study perturbations of the time-one map
of a generic volume-preserving three-dimensional Anosov flow.

To study characteristic functions of ergodic sums and integrals,
one introduces transfer operators with oscillatory weights,
usually called {\bf twisted transfer operators}
or simply {\bf twisted operators};
see, for example, \cite[\S 4.3]{DN} and \cite[Definition 3.4]{CF}.
Dolgopyat \cite{Dolgopyat98} establishes estimates for
such operators and uses them to prove decay of correlations
for certain Anosov flows.
His work on compact group extensions \cite{Dolgopyat02}
relates mixing estimates to holonomies and approximate eigenfunctions.
Liverani \cite{Liverani04} combines anisotropic
Banach spaces with an adaptation of Dolgopyat's argument
to obtain resolvent estimates and prove 
exponential mixing for contact Anosov flows.
Tsujii and Zhang \cite{TZ23} prove exponential
mixing for smooth topologically mixing Anosov flows on
compact three-dimensional manifolds with respect to
equilibrium measures for H\"older potentials. 
Their proof uses a Markov partition to reduce the problem
to Dolgopyat estimates for twisted transfer operators on H\"older spaces. 
Castorrini and Fernando \cite{CF} obtain estimates
on Sobolev spaces for twisted transfer operators of certain two-dimensional
partially hyperbolic toral endomorphisms under a quantitative
transversality condition, and derive higher-order central
and mixing local limit expansions.

In this paper, we use anisotropic spaces adapted
to twisted stable and unstable translations to study
twisted Koopman operators.
We refer the reader to
\S \ref{subsec:Twisted operators, anisotropic spaces, and regularization}
for an explanation of these tools and their roles in our argument. 

\subsubsection{Cohomological equations and periodic cycle functionals}

For partially hyperbolic systems, periodic points may be absent, 
so periodic orbit sums alone need not capture all obstructions 
to solving the cohomological equation. 
Katok and Kononenko \cite{KK} introduce periodic cycle
functionals for partially hyperbolic systems. 
These functionals vanish on continuous coboundaries and constants, 
giving obstructions to cohomological solvability modulo constants. 
Wilkinson \cite{Wilkinson13} develops existence and regularity results 
for cohomological equations in the accessible partially hyperbolic setting. 
For ergodic toral endomorphisms, Veech \cite{Veech86} proves that 
a $C^\infty$ observable whose sums vanish on all periodic orbits admits 
a $C^\infty$ transfer function. 
In the algebraic setting, Dong and Wu \cite{DW25} obtain
cycle criteria for ergodic toral endomorphisms with a contracting bundle 
and for three-dimensional Heisenberg automorphisms.
They also treat certain $\operatorname{PSL}(2,\R)$-based flows
under an additional spectral restriction.
Affine toral extensions are discussed there as well. 
Their later work \cite{DW26} establishes a null-homotopic
strong stable--unstable cycle criterion for every ergodic compact
nilmanifold automorphism, without accessibility or diagonalizability
assumptions and with no restriction on the nilpotency step.  
They also establish an analogous criterion for homogeneous
maps and flows under exponential mixing, provided that the
stable and unstable subgroups generate a closed subgroup
with Kazhdan's property \textup{(T)} that acts ergodically;
see \cite[Theorem 1.2]{DW26}. 

In the present paper, we use the $L^2$ consequence of this
criterion in the nilmanifold setting. 
For homogeneous systems with $H=G$, our argument uses
integral cohomology and asymptotic variance directly
to obtain lower bounds for the spectral residuals. 
We refer the reader to \S \ref{subsec:Cohomological obstructions and twisted resolvents}
for an explanation of how these arguments lead to
resolvent and twisted correlation estimates. 

\subsection{Proof strategy and organization}\label{sec:strategy}

The proof splits into four parts corresponding to four frequency ranges:
computing the coefficients in the central range,
and controlling higher frequencies via an intermediate-frequency bound,
a twisted correlation bound, and Schwartz decay.
Specifically, the Edgeworth expansion arises from the cumulant analysis 
in the central range near zero, whereas the estimates in the remaining 
higher-frequency regimes control the Fourier inversion error.
The first two estimates follow from directional exponential mixing
and hold in all three settings;
the third depends on cohomological obstructions,
while the fourth follows from the rapid decay of
the test function's Fourier transform.

In this outline, $L=n$ for a map and $L=T$ for a flow.
For $\psi\in\Sch(\R^d)$, Fourier inversion gives
\[
L^{d/2}\mu\left(a(b\circ R_L)
\psi(S_L\varphi-\sqrt L\,z)\right)
=\frac{L^{d/2}}{(2\pi)^d}
\int_{\R^d}e^{-i\sqrt L\,\theta\cdot z}
\mathcal F\psi(\theta)\Phi_L^{a,b}(\theta)\,\rd\theta,
\]
where
$\Phi_L^{a,b}(\theta)
=\mu\left(a(b\circ R_L)e^{i\theta\cdot S_L\varphi}\right)$.
For a fixed expansion order $N$, the quantitative argument
splits this integral into four frequency ranges:
\begin{itemize}
\item[(i)] {\bf Central range:}
$|\theta|\leq A_N\sqrt{\log L/L}$.
Writing $\xi=\sqrt L\,\theta$, we use the expansion
\[
\Phi_L^{a,b}(\xi/\sqrt L)
=e^{-\xi^{\mathsf T}\Sigma\xi/2}
\sum_{j=0}^N L^{-j/2}P_j(i\xi)
+\mathcal R_{N,L}(\xi).
\]
Combining this with the Taylor expansion of
$\mathcal F\psi(\xi/\sqrt L)$ and integrating the terms
of each order gives the coefficients $Q_j(z)$.

\item[(ii)] {\bf Intermediate range:}
$A_N\sqrt{\log L/L}<|\theta|\leq c_N/\log L$.
The block estimates bound the contribution of this range.

\item[(iii)] {\bf Twisted range:}
$c_N/\log L<|\theta|\leq L^\kappa$.
The twisted correlation estimates control this contribution.

\item[(iv)] {\bf Tail range:}
$|\theta|>L^\kappa$.
The rapid decay of $\mathcal F\psi$, together with
$|\Phi_L^{a,b}(\theta)|\leq\|a\|_\infty\|b\|_\infty$,
controls the remaining integral.
\end{itemize}

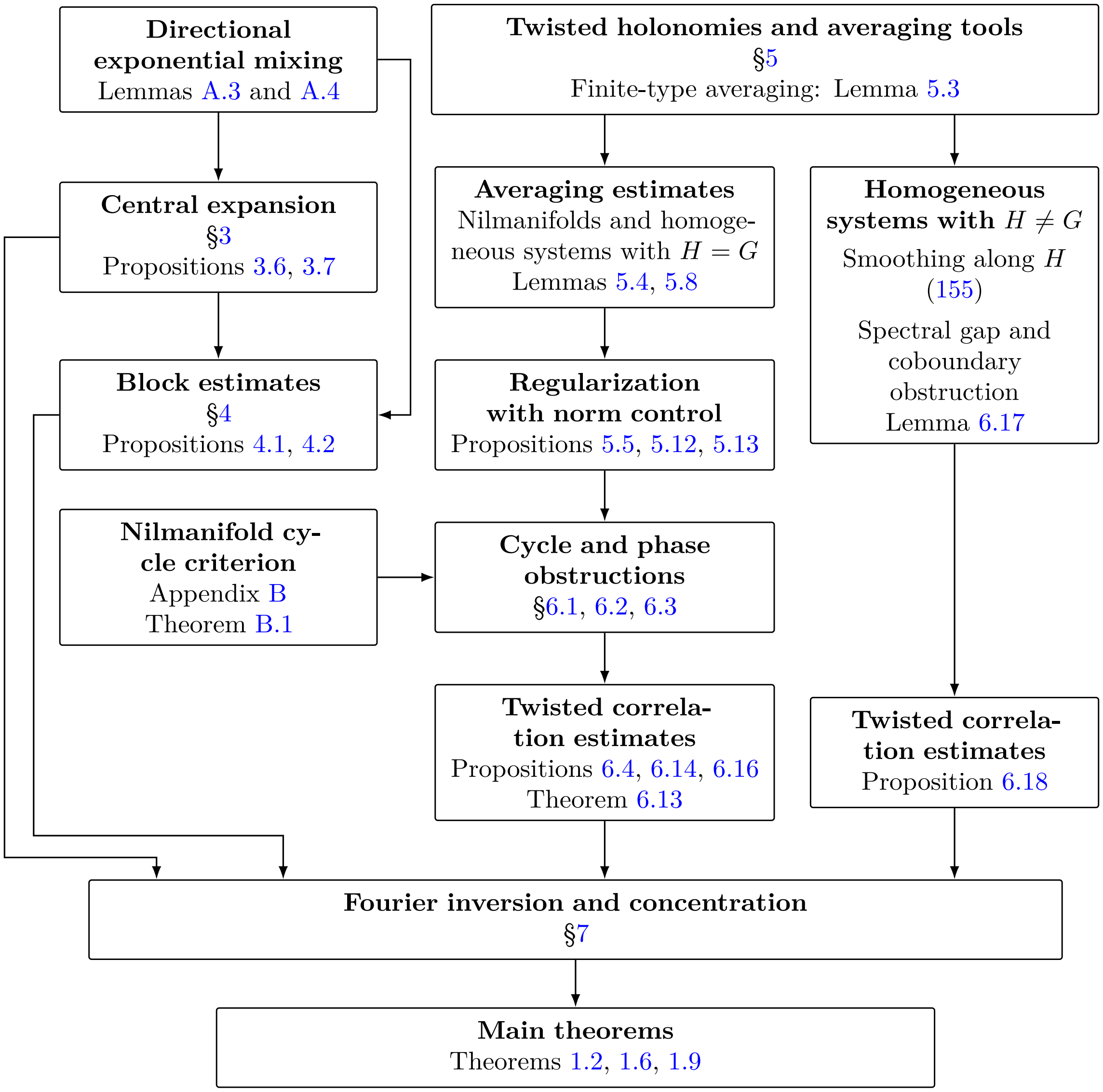
\begin{figure}[H]
\centering
\begin{tikzpicture}[
 box/.style={draw,line width=.55pt,rounded corners=1pt,
 font=\footnotesize,align=center,text width=4cm,
 inner xsep=5pt,inner ysep=5pt,minimum height=1.15cm},
 middle/.style={box,text width=4.3cm},
 terminal/.style={box,minimum height=1.05cm},
 arr/.style={-{Latex[length=1.8mm,width=1.3mm]},line width=.6pt}]

\node[box] (mix) at (-5.3,0)
{\textbf{Directional}\\
\textbf{exponential mixing}\\
Lemmas \ref{flow:lem:directional} and \ref{nil:lem:directional}};

\node[box,text width=8.8cm] (common) at (2.2,0)
{\textbf{Twisted holonomies and averaging tools}\\
\S \ref{sec:regularization}\\
Finite-type averaging: Lemma \ref{common:lem:finite-type}};

\node[middle,anchor=north] (averaging)
at ($(common.south)+(-2.2,-.7)$)
{\textbf{Averaging estimates}\\
Nilmanifolds and homogeneous systems with $H=G$\\
Lemmas \ref{nil:lem:smoothing}, \ref{flow:lem:averaging}};

\node[middle,below=.7cm of averaging] (reg)
{\textbf{Regularization with norm control}\\
Propositions \ref{nil:prop:regularize},
\ref{flow:prop:regularization}, \ref{timeone:prop:regularization}};

\node[middle,below=.7cm of reg] (exclude)
{\textbf{Cycle and phase obstructions}\\
\S \ref{nil:sec:cycles},
\ref{flow:sec:resolvent}, \ref{timeone:sec:resolvent}};

\node[middle,below=.7cm of exclude] (twist)
{\textbf{Twisted correlation estimates}\\
Propositions \ref{nil:prop:twisted},
\ref{flow:prop:compact_frequency}, \ref{timeone:prop:twisted}\\
Theorem \ref{flow:thm:twisted}};

\node[box,text width=3.6cm,anchor=north] (proper-tools)
at ($(common.south)+(2.6,-.7)$)
{\textbf{Homogeneous systems with $H\ne G$}\\[3pt]
Smoothing along $H$\\
\eqref{ea:eq:smooth}\\[4pt]
Spectral gap and\\
coboundary obstruction\\
Lemma \ref{ea:lem:gap}};

\node[box,text width=3.6cm] (proper-twist)
at (proper-tools |- twist)
{\textbf{Twisted correlation estimates}\\
Proposition \ref{ea:prop:twist}};

\node[box] (central) at (mix |- averaging)
{\textbf{Central expansion}\\
\S \ref{sec:central-estimates}\\
Propositions \ref{nil:prop:central}, \ref{flow:prop:central}};

\node[box] (blocks) at (mix |- reg)
{\textbf{Block estimates}\\
\S \ref{sec:intermediate}\\
Propositions \ref{nil:prop:blocks}, \ref{flow:prop:blocking}};

\node[box] (cycles) at (mix |- exclude)
{\textbf{Nilmanifold cycle criterion}\\
Appendix \ref{app:cycle-criterion}\\
Theorem \ref{nil:in:coho}};

\node[terminal,text width=13cm,anchor=north] (fourier)
at ($(twist.south)+(-.4,-.8)$)
{\textbf{Fourier inversion and concentration}\\
\S \ref{sec:inversion}};

\node[terminal,text width=9.5cm,below=.65cm of fourier] (main)
{\textbf{Main theorems}\\
Theorems \ref{thm: nil main thm},
\ref{flow:thm:main}, \ref{timeone:thm:main}};

\coordinate (mix-route) at ($(mix.east)+(.45,0)$);
\coordinate (central-route) at ($(central.west)+(-.75,0)$);
\coordinate (block-route) at ($(blocks.west)+(-.35,0)$);
\coordinate (central-level) at ($(fourier.north)+(0,.3)$);
\coordinate (block-level) at ($(fourier.north)+(0,.6)$);
\coordinate (q1) at ($(fourier.north west)!.07!(fourier.north east)$);
\coordinate (q2) at ($(fourier.north west)!.2!(fourier.north east)$);

\draw[arr] (mix.south)--(central.north);
\draw[arr] (central.south)--(blocks.north);
\draw[arr] (mix.east)--(mix-route)
--(mix-route |- blocks.east)--(blocks.east);

\draw[arr] (common.south -| averaging.north)--(averaging.north);
\draw[arr] (averaging.south)--(reg.north);
\draw[arr] (reg.south)--(exclude.north);
\draw[arr] (exclude.south)--(twist.north);
\draw[arr] (cycles.east)--(exclude.west);

\draw[arr] (common.south -| proper-tools.north)--(proper-tools.north);
\draw[arr] (proper-tools.south)--(proper-twist.north);

\draw[arr] (central.west)--(central-route)
--(central-route |- central-level)--(q1 |- central-level)--(q1);
\draw[arr] (blocks.west)--(block-route)
--(block-route |- block-level)--(q2 |- block-level)--(q2);
\draw[arr] (twist.south)--(twist.south |- fourier.north);
\draw[arr] (proper-twist.south)--(proper-twist.south |- fourier.north);
\draw[arr] (fourier.south)--(main.north);

\end{tikzpicture}
\caption{Diagram of the proof}
\label{fig:proof-structure}
\end{figure}

The cutoffs are chosen so that the contributions of the
last three ranges, together with the approximation error
in the central range, are
$O_{N,a,b,\psi}(L^{-(N+1)/2})$, uniformly in $z$.
Thus,
\[
L^{d/2}\mu\left(a(b\circ R_L)
\psi(S_L\varphi-\sqrt L\,z)\right)
=\sum_{j=0}^N L^{-j/2}Q_j(z)
+O_{N,a,b,\psi}(L^{-(N+1)/2}).
\]
The proof of Proposition \ref{ch7:prop:fourier} specifies
the cutoffs and verifies these bounds in each setting.
We now describe the three main tools used to obtain
the central, intermediate, and twisted estimates.
Figure \ref{fig:proof-structure} summarizes their dependencies and their role in Fourier inversion.

\subsubsection{Cumulants, directional exponential mixing, and blocking}
\label{subsec:Cumulants, directional exponential mixing, and blocking}

The second cumulant determines the Gaussian term,
while higher cumulants enter the correction coefficients.
We need bounds that control both the cumulant order
and the separation between observation times. 

A direct application of ordinary exponential mixing does not
yield sharp enough estimates for products of many time
translates.
Indeed, the standard bound has the form
\[
\abs{\mu(a(b\circ\mathcal T^m))-\mu(a)\mu(b)}
\leq Ce^{-cm}\norm{a}_{C^{r_0}}\norm{b}_{C^{r_0}}.
\]
To apply this to two groups of observations separated by a
gap of length $\Delta$, we write
\[
F=\prod_{i=1}^k f_i\circ\mathcal T^{-s_i}, \quad
G=\prod_{j=1}^{\ell}g_j\circ\mathcal T^{t_j}, \quad
0\leq s_i,t_j\leq D. 
\]
A difficulty arises because the full smooth norms of these
products can grow exponentially with $D$: backward iteration
expands stable derivatives of $F$, while forward iteration
expands unstable derivatives of $G$. 
Consequently, applying the exponential mixing estimate gives 
\[
\abs{\mu(F(G\circ\mathcal T^\Delta))-\mu(F)\mu(G)}
\leq C^{k+\ell}(k\ell)^{r_0}e^{-c\Delta}e^{CD}
\prod_{i=1}^k\norm{f_i}_{C^{r_0}}
\prod_{j=1}^{\ell}\norm{g_j}_{C^{r_0}},
\]
which has the form $e^{-c\Delta}e^{CD}$. 
Thus, derivative growth within the groups may overwhelm
the decay across the gap $\Delta$; in particular, 
a logarithmic gap generally cannot offset this exponential
loss when the groups span long time intervals. 

Directional exponential mixing resolves this issue through an estimate of the form
\[
\abs{\mu(a(b\circ\mathcal T^m))-\mu(a)\mu(b)}
\leq Ce^{-cm}\norm{a}_{C^{r_0}(N^{cu})}\norm{b}_{C^{r_0}(N^s)}.
\]
Here we differentiate the past block $F$ only along
center-unstable directions and the future block $G$ only
along stable directions.
Backward iteration contracts unstable directions and grows
at most polynomially along center directions, whereas forward
iteration contracts stable directions.
Applying directional exponential mixing to $F$ and $G$ therefore yields
\[
\abs{\mu(F(G\circ\mathcal T^\Delta))-\mu(F)\mu(G)}
\leq C^{k+\ell}(k\ell)^{r_0}e^{-c\Delta}(1+D)^P
\prod_{i=1}^k\norm{f_i}_{C^{r_0}}
\prod_{j=1}^{\ell}\norm{g_j}_{C^{r_0}},
\]
where $P$ is independent of $k,\ell,D$, and $\Delta$.
Thus, derivative growth within each group contributes only
a polynomial factor $(1+D)^P$, with both $P$ and the
differentiation order $r_0$ remaining fixed as the number
of observations grows.
A sufficiently large logarithmic gap then suffices to
control these losses for blocks of polynomial length. 
Thus, these directional estimates play a central role in our
cumulant and block arguments. 
Appendix \ref{sec:directional-inputs} gives the precise
statements used here and direct proofs. 
For toral automorphisms, Lemma \ref{lem:directional-mixing}
gives a direct Fourier proof of a directional exponential
mixing estimate using only first derivatives.
Lemma \ref{lem:central} illustrates its use
in a blocking argument.

A cumulant vanishes whenever its arguments split into
two independent groups.
Splitting the observations at the largest gap and applying
directional exponential mixing therefore gives estimates of the form
\[
\left|\cum(f_1\circ R_{t_1},\ldots,f_r\circ R_{t_r})\right|
\leq C^r r!e^{-c\Delta}
\prod_{j=1}^r\norm{f_j}_{C^{r_0}},
\quad 
\Delta=\max_{j<r}(t_{j+1}-t_j),
\]
where $t_1\leq\cdots\leq t_r$ and $r_0$ is independent of $r$.
Summing or integrating these estimates over the observation times
gives the bulk cumulant asymptotics with linear term $L\Gamma_r(w)$
and constant correction $B_r(w)$, together with the limiting
initial and terminal endpoint cumulants $L_{a,r}(w)$ and
$R_{b,r}(w)$.
We then use a finite moment--cumulant expansion to obtain
\[
\Phi_L^{a,b}(\xi/\sqrt L)
=e^{-\xi^{\mathsf T}\Sigma\xi/2}
\sum_{j=0}^N L^{-j/2}P_j(i\xi)
+\mathcal R_{N,L}(\xi).
\]
The preliminary truncation order grows with $L$, and we then
retain the desired fixed expansion order $N$.
This yields the required integrable remainder on a growing ball
in $\xi$, without requiring convergence of an infinite cumulant
series; see Propositions \ref{nil:prop:central}
and \ref{flow:prop:central}.

The same directional estimates are used in the blocking argument
of \S \ref{sec:intermediate}.
The basic idea is to select disjoint time intervals, called blocks,
and separate them by gaps.
The gaps reduce correlations between the blocks, so that estimates
for individual blocks can be combined.
This is a standard method in limit theorems for dependent processes;
see \cite[\S 5]{Gouezel10} and \cite[\S 5.2]{Gouezel15}.

In our argument, each block has length $\ell$, 
chosen according to the frequency.
For small $|\theta|$, we take $\ell\asymp|\theta|^{-2}$. 
The central expansion and positive definite covariance then give
\[
\left|\mu\left(e^{i\theta\cdot S_\ell\varphi}\right)\right|
\leq\tau<1.
\]
Thus, each block contributes a fixed contraction.
We select $k$ such blocks, with gaps of length $\Delta$,
subject to
\[
k\ell+(k+1)\Delta\leq L.
\]
The block length determines the contraction, the gap length
controls the errors from directional exponential mixing, and the number
of blocks determines the resulting decay.
The observations in the gaps are retained and treated by
a finite Taylor expansion.

For any prescribed $M>0$, suitable choices with
$k\asymp_M\log L$ and $\Delta\asymp_M\log L$
make the repeated contraction and all approximation errors
sufficiently small to yield
\[
|\Phi_L^{a,b}(\theta)|\leq C_{M,a,b}L^{-M},
\quad 
A_M\sqrt{\log L/L}\leq|\theta|\leq c_M/\log L.
\]
Allowing the block length to vary with $\theta$ therefore
extends the frequency estimates beyond the central range.

\subsubsection{Twisted operators, anisotropic spaces, and regularization}
\label{subsec:Twisted operators, anisotropic spaces, and regularization}

Our second tool combines anisotropic spaces and averaging
to regularize approximate eigenfunctions of twisted Koopman operators.
These operators express weighted characteristic functions as
correlations: in discrete time,
\[
U_\theta h=e^{i\theta\cdot\varphi}h\circ\mathcal T,
\quad 
\Phi_n^{a,b}(\theta)=\mu(aU_\theta^n b),
\]
with $\varphi$ replaced by $f$ in the time-one setting.
When the map is invertible and measure-preserving, the adjoint of
$U_\theta$ is a weighted transfer operator.
Although $U_\theta$ is unitary on $L^2(M)$, its correlations
with regular observables can decay.
To estimate this decay, we use anisotropic spaces that
measure regularity differently in the stable and unstable directions.

To regularize approximate eigenfunctions in the nilmanifold case
and the homogeneous case with $H=G$, we use the spaces
$\mathcal B_\theta$ and $\mathcal E_\theta$.
The weaker space $\mathcal B_\theta$ allows negative Sobolev
regularity in the unstable directions.
For a fixed basis $(Y_j)$ of the unstable Lie algebra, let
$D_{\theta,Y_j}^u$ denote the infinitesimal generators of
the twisted unstable translations. We set
\[
P_\theta=I+\sum_j(D_{\theta,Y_j}^u)^*D_{\theta,Y_j}^u,
\quad 
\|h\|_{\mathcal B_\theta}=\|P_\theta^{-\rho/2}h\|_2.
\]
Thus, $\mathcal B_\theta$ is the completion of $L^2(M)$
under a norm weaker than the $L^2$ norm.
The stronger space $\mathcal E_\theta$ adds control of
twisted stable derivatives, measured in $\mathcal B_\theta$.
Its norm has the form
\[
\|h\|_{\mathcal E_\theta}=p_0(h)+p_1(h),
\quad 
\mathcal E_\theta\hookrightarrow\mathcal B_\theta
\hookrightarrow\mathcal D'(M),
\]
where $p_0$ controls the $\mathcal B_\theta$ norms of
the twisted stable translates $V_\theta^s(g)h$,
and $p_1$ controls the corresponding translates of
the twisted stable derivatives, $V_\theta^s(g)D_{\theta,Y}^s h$. 

The space $\mathcal E_\theta$ is used to measure spectral
residuals and construct resolvents, while $\mathcal B_\theta$
provides the weaker norm in the regularization estimates.

The stable seminorm $p_1$ contracts under forward iteration,
and unstable expansion produces contraction in the negative
Sobolev norm. 

In discrete time, for a normalized approximate eigenvector, write 
\[
\|h\|_{\mathcal E_\theta}=1,
\quad 
\delta=\|(U_\theta-z)h\|_{\mathcal E_\theta},
\quad  |z|=1,
\quad  R=2+|\theta|.
\]
A small $\delta$ then forces the stable seminorm to be small.
A quadratic-form estimate for the decrease of the
$\mathcal B_\theta$ norm gives the control in the unstable directions. 
In the nilmanifold case, these estimates lead, after
regularization and normalization, to approximate invariance
under the twisted stable and unstable translations,
as quantified below.

An intermediate operator in this argument is
\[
J_\theta=P_\theta^{-(1+\rho)/2}
\colon\mathcal B_\theta\to L^2(M).
\]
To relate this spectral operator to geometric averaging,
we use \cite[Theorem 1.1 and Proposition 1.5]{MRT}
for the convolution kernels of sub-Laplacian multipliers
and their realization in unitary representations.
Combined with truncation and cutoff estimates, these results
allow $J_\theta$ to be approximated by unstable averages
with smooth compactly supported kernels, uniformly in $\theta$.

We then average finite products of twisted translations:
\[
K_\theta h
=\int q(\mathbf g)
V_\theta^{\sigma_1}(g_1)\cdots
V_\theta^{\sigma_\ell}(g_\ell)h\,\rd\mathbf g,
\]
where $\sigma_j\in\{s,u\}$, the integer $\ell$ is the number
of factors, and the smooth compactly supported kernel $q$
is chosen in the construction.
The smoothing mechanism uses the finite-type averaging
theory of Christ, Nagel, Stein, and Wainger \cite{CNSW}.
\S \ref{sec:regularization} treats the H\"older
amplitudes arising from the holonomy phases.

Here smoothing means that averaging improves the regularity
of the input.
Regularization goes further: it replaces a possibly
distributional approximate eigenvector $h\in\mathcal E_\theta$
by the more regular function $K_\theta h$, while controlling
the error in the approximate invariance or eigenfunction
relation and establishing a lower bound for $\|K_\theta h\|_2$. 
This lower bound is used to prevent averaging from
producing a vector too small to normalize without losing
the error estimate. 
Once it is established, we set
\[
v=\frac{K_\theta h}{\|K_\theta h\|_2},
\quad  \|v\|_2=1.
\]
Normalizing only rescales the function.
For example,
\[
\|V_\theta^\sigma(g)v-v\|_2
=\frac{\|V_\theta^\sigma(g)K_\theta h-K_\theta h\|_2}
{\|K_\theta h\|_2},
\]
so the norm lower bound controls the error after normalization.

On nilmanifolds, smoothing gives regularity along
$H=\langle N^s,N^u\rangle$, which may be a proper subgroup.
With the regularization parameters fixed and $\delta$
sufficiently small relative to $R$, the resulting estimate
has the form
\[
\sup_{g\in K_\sigma}
\|V_\theta^\sigma(g)v-v\|_2
\leq CR^B\delta^\eta,
\quad  \sigma=s,u,
\]
for fixed compact neighborhoods $K_s,K_u$ and fixed
$B,\eta>0$; see Proposition \ref{nil:prop:regularize}.

For homogeneous systems with $H=G$, bracket generation
makes the regularization global.
In the time-one setting, Proposition
\ref{timeone:prop:regularization} gives, for
$\delta\leq cR^{-6}$,
\[
\|v\|_2=1,
\quad 
\|v\|_{C^\beta}\leq CR^3,
\quad 
\|(U_\theta-z)v\|_2\leq CR^3\delta^\eta.
\]
The same conclusion holds for the flow with the residuals
$\|(\mathcal L_\theta-i\omega)h\|_{\mathcal E_\theta}$
and $\|(L_\theta^{(2)}-i\omega)v\|_2$ in place of the
discrete residuals; see Proposition
\ref{flow:prop:regularization}.
The time-one construction uses the holonomies of the
arbitrary smooth observable $f$. 

For homogeneous systems with $H\ne G$, we use the averaging
operators to estimate correlations directly. 
For the time-one map, we choose $K_\theta$ as in
Lemma \ref{ea:lem:gap}. Under positive definite asymptotic
covariance, it satisfies 
\[
\|K_\theta\|_{L^2\to L^2}
\leq 1-c_{k_s,k_u}\min\{1,|\theta|^2\}.
\]
Combining the regularity along $H$ supplied by finite-type
averaging with repeated contraction at separated times,
Proposition \ref{ea:prop:twist} gives
\[
\sup_{\varepsilon/\log L\leq|\theta|\leq L}
|\Phi_L^{a,b}(\theta)|
\leq C_{\varepsilon,D,a,b}L^{-D}
\]
for every $\varepsilon,D>0$, smooth endpoint observables
$a,b$, and all sufficiently large $L$.
The flow estimate follows by writing the observation time
as an integer plus a bounded remainder and applying
the discrete estimate to the integrated observable.

\subsubsection{Cohomological obstructions and twisted resolvents}
\label{subsec:Cohomological obstructions and twisted resolvents}

Our third tool uses cohomological obstructions to obtain
lower bounds for the spectral residuals.
We apply these obstructions to the regularized functions
constructed above.
For nilmanifold automorphisms, the argument uses closed
stable--unstable cycles.
For homogeneous systems with $H=G$, it uses the cohomology
classes of a circle-valued function and the asymptotic variance
of a corrected observable.

For nilmanifold automorphisms, we use the $L^2$ consequence
of the null-homotopic cycle criterion of Dong--Wu
\cite[Theorem 1.1]{DW26} (see Theorem \ref{nil:in:coho}), proved directly in
Appendix \ref{app:cycle-criterion}.
Together with positive definite covariance, this criterion
implies that the vector values of null-homotopic cycles
span $\R^d$. 

Proposition \ref{nil:prop:cycles} selects finitely many
stable--unstable words $\mathbf g_j$, each with group
product equal to the identity.
The corresponding product of twisted translations is
multiplication by $e^{-i\theta\cdot C_{\mathbf g_j}}$,
where $C_{\mathbf g_j}(x)$ is the vector cycle value
at the base point $x$.
Set
\[
F_{\theta,j}(x)
=\left|e^{i\theta\cdot C_{\mathbf g_j}(x)}-1\right|^2.
\]
When the spectral residual $\delta$ is sufficiently small
relative to $R$, Proposition \ref{nil:prop:regularize}
provides a unit vector $v$ such that
\[
\|V_\theta^\sigma(g)v-v\|_2
\leq \epsilon,
\quad 
\epsilon=CR^B\delta^\eta\leq1,
\]
for every translation appearing in the chosen words
and every unstable translation with $g\in K_u$,
where $K_u\subset N^u$ is a fixed compact identity neighborhood. 
For a word of length $m_j$, telescoping gives
\[
\mu(F_{\theta,j}|v|^2)
=\left\|(e^{-i\theta\cdot C_{\mathbf g_j}}-1)v\right\|_2^2
\leq m_j^2\epsilon^2.
\]
On the other hand, the fact that the vector cycle values span $\R^d$ 
and the continuity and zero means of the cycle functions give, 
for at least one index $j$,
\[
\mu(F_{\theta,j})
\geq cR^{-D_0}\min\{1,|\theta|^2\},
\]
as proved in Proposition \ref{nil:prop:cycles}. 
The neighborhood estimate
\[
\sup_{g\in K_u}\|V_\theta^u(g)v-v\|_2\leq\epsilon
\]
allows us to apply Lemma \ref{nil:lem:modulus}.
Since $\|F_{\theta,j}\|_{C^\beta}\leq CR$, we obtain
\[
\left|\mu(F_{\theta,j}|v|^2)-\mu(F_{\theta,j})\right|
\leq CR\epsilon^\gamma.
\]
Combining the three estimates gives
\[
cR^{-D_0}\min\{1,|\theta|^2\}
\leq \mu(F_{\theta,j})
\leq m_j^2\epsilon^2+CR\epsilon^\gamma.
\]
Since the chosen words have uniformly bounded lengths,
this inequality and the relation
$\epsilon=CR^B\delta^\eta$ give the quantitative lower
bound for $\delta$ in Proposition \ref{nil:prop:lowerres}.

For toral automorphisms, Lemmas \ref{lem:rectangle-nonconstant}
and \ref{lem:averaging-contraction} give a direct route from 
positive definite asymptotic covariance to contraction of twisted translation averages, 
using a single stable--unstable rectangle. 

For homogeneous systems with $H=G$, the regularized function
is globally H\"older continuous. 
The estimates in Lemmas \ref{flow:lem:phase_decomposition} 
and \ref{timeone:lem:phase} show that 
the normalized approximate eigenfunction $v$ is nowhere vanishing 
when its residual is sufficiently small relative to its H\"older norm. 
Its circle-valued part can then be written as
\[
\frac{v}{|v|}
=u_1^{k_1}\cdots u_{b_1}^{k_{b_1}}e^{i\phi},
\quad  k\in\Z^{b_1},
\]
where the smooth maps $u_j:M\to\mathbb S^1$ represent
the fixed integral cohomology basis and
$\phi:M\to\R$ is continuous.
The integer vector $k$ records the part that cannot
be represented by a single continuous real-valued phase.

For the flow, put
\[
\epsilon=\|(L_\theta^{(2)}-i\omega)v\|_2,
\quad 
F_{\theta,k}
=\langle\theta,\varphi\rangle+\langle k,J\rangle.
\]
Integrating the resulting equation along the flow gives
\[
\|S_TF_{\theta,k}\|_2
\leq\operatorname{osc}\phi+4T\epsilon,
\]
where $\operatorname{osc}\phi=\sup_M\phi-\inf_M\phi$.
The finite-time variance estimate in
Lemma \ref{flow:lem:closedforms} compares
$\|S_TF_{\theta,k}\|_2^2$ with
$T\mathcal Q(\theta,k)$, with an error bounded
independently of $T$.
When $\mathcal Q(\theta,k)>0$, choosing a suitable
observation time gives a lower bound for $\epsilon$.
The bounds on $k$ and $\operatorname{osc}\phi$
make this estimate quantitative.
For the time-one map, the corresponding argument uses
a real difference equation and the corrected observable
$\langle\theta,f\rangle+\langle k,J^{(1)}\rangle$;
see Lemma \ref{timeone:lem:phase}.

Condition \textup{(D)} supplies a quantitative lower bound
for $\mathcal Q(\theta,k)$ and therefore controls the
spectral residual as the frequency grows.
Under \textup{(NA)}, compactness instead gives a uniform
lower bound on each fixed compact frequency annulus:
a sequence with residual tending to zero would produce
a continuous twisted eigenfunction, contrary to
\textup{(NA)}.
Conditions \textup{(D$_1$)} and \textup{(NA$_1$)}
have the corresponding roles for the time-one map.
For higher-order expansions, these different frequency
bounds explain the distinction between Schwartz test functions, 
and those with compactly supported Fourier
transforms; see \S \ref{flow:sec:obstructions}.

We finally convert the residual lower bounds into
resolvent estimates.
For $\theta\ne0$ in the relevant frequency range,
the discrete bound has the form
\[
\|(z-U_\theta)h\|_{\mathcal E_\theta}
\geq d_\theta\|h\|_{\mathcal E_\theta},
\quad  |z|=1,
\]
where $d_\theta>0$.
For flows, the analogous bound is
\[
\|(i\omega-\mathcal L_\theta)h\|_{\mathcal E_\theta}
\geq d_\theta\|h\|_{\mathcal E_\theta},
\quad  \omega\in\R,
\quad  h\in\mathcal D(\mathcal L_\theta).
\]
The discrete twisted operators are contractions on
$\mathcal E_\theta$.
For flows, Proposition \ref{flow:prop:space} establishes
the strongly continuous contraction semigroup and
identifies its generator.
These contraction properties first give the inverses
\[
(z-U_\theta)^{-1}
=\sum_{n\geq0}z^{-n-1}U_\theta^n,
\quad  |z|>1,
\]
and
\[
(z-\mathcal L_\theta)^{-1}
=\int_0^\infty e^{-zt}U_\theta(t)\,\rd t,
\quad  \Re z>0.
\]
The residual lower bounds keep the resolvents uniformly bounded 
as $z$ approaches the unit circle or the imaginary axis.
The resolvent identity then allows passage to the boundary,
and a small perturbation extends the inverse into the
unit disk or the left half-plane.
The resulting inverse bounds are proportional to
$d_\theta^{-1}$, and the extension has width proportional
to $d_\theta$.
Contour integration for powers and inverse Laplace
integration for flows give the twisted correlation
estimates in Proposition \ref{nil:prop:twisted},
Theorem \ref{flow:thm:twisted}, and
Proposition \ref{timeone:prop:twisted}.

\subsection*{Notation}\label{sec:notation-guide} 
The following guide lists the notation used repeatedly in this paper. 
Symbols used and defined locally within a single proof are not listed here. 

\begin{itemize}[leftmargin=*,itemsep=2pt,topsep=4pt]
  \item $a,b$: initial and terminal observables, respectively.
\item $A=\rd_e\alpha$,
$\frakg=\frakg^s\oplus\frakg^c\oplus\frakg^u$:
the differential of the nilmanifold automorphism and its real
generalized spectral decomposition, corresponding to eigenvalues
of modulus less than, equal to, and greater than $1$, respectively
(\S \ref{sec:algebraic-notation}). 
\item $B_r,\Gamma_r$: the constant term and the coefficient of time
in the bulk cumulant expansion (\S \ref{common:cumulants}). 
\item $C_c$: the continuous compactly supported functions. 
\item $C^r(L)$: the norm obtained by differentiating along the subgroup
$L$ (\S \ref{sec:norms}).
\item $\cum(Z_1,\ldots,Z_r)$: the joint cumulant;
$Z^{[r]}$ denotes $r$ repeated arguments.
The functions $c_r(w;s)$ and $\ell(s)$ denote the cumulant
at relative times $s$ and the span of those times, respectively
(\S \ref{common:cumulants}). 
\item $d,m_0$: the number of components of the observable
$\varphi$ (or $f$ in the time-one setting) and $\dim M$, respectively.
\item $\mathcal D'(M)$: the space of distributions on $M$, 
the continuous dual of $C^\infty(M)$ endowed with its standard
Fr\'echet topology.
\item $\mathcal E_\theta,\mathcal B_\theta$: frequency-dependent spaces
used for the twisted estimates (\S \ref{nil:sec:twisted} and \ref{flow:sec:spaces}).
\item $\mathcal F$: the Fourier transform (\S \ref{sec:coefficient-formula}). 
\item $\g=\ns\oplus\g^0\oplus\nuu$:
the real generalized spectral decomposition of
$-\operatorname{ad}(H_0)$ in the homogeneous setting,
corresponding to eigenvalues with negative, zero, and positive
real parts, respectively
(\S \ref{sec:algebraic-notation}). 
\item $g_t,X$: the homogeneous flow and its infinitesimal generator
(\S \ref{flow:application}).
\item $g_\Sigma$: the centered Gaussian density with covariance $\Sigma$. 
\item $H=\langle N^s,N^u\rangle$, $P$:
$H$ is the connected subgroup generated by the stable
and unstable horospherical subgroups $N^s,N^u$; 
$P$ is a connected normal subgroup of $G$
that commutes with $H$ and satisfies $G=HP$ in the homogeneous setting 
(\S \ref{sec:algebraic-notation}). 
\item $H^s(M),C^\beta(M)$: the global Sobolev and H\"older spaces
(\S \ref{sec:norms}).
\item $I$: the identity map on its domain. 
\item $J_j=\omega_j(X)$, $J_j^{(1)}=\int_0^1J_j\circ g_s\,ds$:
the cohomology observables (\S \ref{flow:application}).
\item $L$: an observation length, equal to $n$ for a map and $T$ for a flow.
\item $L_{a,r},R_{b,r}$: the initial and terminal endpoint cumulants
(\S \ref{common:cumulants}). 
\item $\N=\{0,1,2,\ldots\}$. 
\item $N^s,N^u,N^{cu}$ and $N^uG^0$: stable, unstable, and
center-unstable subgroups (\S \ref{sec:algebraic-notation}).
\item $P_j,Q_j$: the characteristic-function 
and Edgeworth expansion coefficients, respectively (\eqref{common:formal}--\eqref{common:Q}).
\item $\mathcal Q,\mathcal Q_1$: the joint asymptotic-variance forms
used in \textup{(D)} and \textup{(D$_1$)}
(\S \ref{flow:application}).
\item $R=2+|\theta|$: the frequency weight in the twisted estimates;
$R_s$ instead denotes the underlying action at time $s$. 
\item $\Sch(\R^d)$: the Schwartz space on $\R^d$. 
\item $S_L\varphi$: a Birkhoff sum or ergodic integral; 
for a time-one map the observable is denoted by $f$.
\item $\operatorname{rank}_{\R}G$: the real rank of $G$, equal to
the dimension of a maximal $\R$-split torus in $\operatorname{Ad}(G)$. 
\item $\mathcal T$: a discrete map; $\mathbb T$: the time domain
$\Z$ or $\R$ with counting or Lebesgue measure $\lambda$.
\item $\Phi_L^{a,b}(\theta)$: the weighted characteristic function
(\S \ref{common:cumulants} ).
\item $\Sigma$: the asymptotic covariance matrix of the chosen
observable for the system under consideration. 
\item $\lambda_{\min}(\Sigma)$: the smallest eigenvalue of $\Sigma$. 
\item $\|\psi\|_{\operatorname{cube}}$: the sum of the sup norms over
unit cubes (\S \ref{app:toral-proofs}). 
\item $U_\theta,V_\theta^\sigma(g)$: the twisted Koopman operator 
and twisted stable and unstable translations, respectively, 
with $\sigma\in\{s,u\}$ (\S \ref{nil:sec:twisted}). 
\end{itemize}

\paragraph{Organization of the paper.}
\S \ref{common:coefficients} collects the preliminary material
and gives the formula for the expansion coefficients.
In \S \ref{sec:central-estimates}, 
we derive the cumulant bounds and asymptotics from directional exponential mixing 
and establish the central expansions in discrete and continuous time.
\S \ref{sec:intermediate} treats intermediate frequencies
by a blocking argument.
In \S \ref{sec:regularization}, we introduce the twisted
holonomy operators and prove the regularization estimates.
\S \ref{sec:resolvents} establishes the twisted correlation
estimates, including the homogeneous case $H\ne G$
(\S \ref{ea:sec:proper}), and discusses conditions
\textup{(D)}, \textup{(NA)}, and their time-one counterparts
(\S \ref{flow:sec:obstructions}).
Finally, \S \ref{sec:inversion} combines these estimates
by Fourier inversion and completes the proofs of the main theorems.
In the Appendix, we prove the results on directional exponential mixing
(Appendix \ref{sec:directional-inputs}) and the null-homotopic
cycle criterion (Appendix \ref{app:cycle-criterion}).  
Finally, in Appendix \ref{app:short proof}, we present a self-contained proof
of the local limit theorem for toral automorphisms (without higher-order
expansions) to illustrate the main tools in a simpler setting. 

\paragraph{Disclosure on the use of AI.}
We regard the contribution of ChatGPT (Astra 6.0 and Sol 6.1) to this
work as comparable in importance to that of a collaborator. We describe
below how we used these tools.

\begin{itemize}
\item[(1)] \emph{Developing the proof strategy.}
In 2019, while working on \cite{DDKN22-1,DDKN22-2, DK22}, the first
author became familiar with the mixing local limit theorem (MLLT) and
its applications to the study of ergodic and statistical properties of
dynamical systems. He subsequently focused on the simplest algebraic
case, formulated in {\bf Problem \ref{Do-problem}}, and recognized that
exponential mixing might be a key ingredient in the proof.
Over the next several years, he worked toward a proof of the local
limit theorem (LLT) by combining the method of cumulants with exponential
mixing, techniques from harmonic analysis and representation theory,
and estimates for resolvent operators. These efforts yielded a number of estimates
and partial results.
A turning point came with Wang's results on directional exponential mixing
\cite{WangNil, WangFlow} and the general result on the cohomological
equation in \cite{DW26} (a generalization of earlier work \cite{DW25}). Drawing on both inputs, we completed the proof with
the help of ChatGPT.

\item[(2)] \emph{Identifying relevant results in the literature.}
We first tried to use the directional smoothing operators from
\cite{WangNil, WangFlow} to estimate the twisted operators. This
approach did not yield the estimates we needed. ChatGPT helped
us identify the finite-type averaging method in \cite{CNSW} as
an alternative. This method proved essential to the argument.

\item[(3)] \emph{Checking the arguments and references.}
After completing the first draft, we repeatedly used ChatGPT to
review the details of each argument and to check the results we
cited against their original sources.

\item[(4)] \emph{Editing the manuscript.}
We also used ChatGPT to help edit the manuscript and prepare
Figure \ref{fig:proof-structure}.
\end{itemize}

We have checked every argument in detail and rewritten all the proofs
ourselves. We take full responsibility for the correctness of this
article.

\paragraph{Acknowledgements.}
C. Dong was supported by the National Key R\&D Program of China (No. 2024YFA1015100), the Nankai Zhide Foundation, 
the Fundamental Research Funds for the Central Universities, the Tianjin Natural
Science Foundation Outstanding Youth Project (25JCJQJC00310), and NSFC
12526207. Q. Qiao was supported by the Nankai Zhide Foundation.

\section{Preliminaries}\label{common:coefficients}

In this section, we first fix the action and differentiation conventions, 
and then define the four cumulant families 
and the formula for the Edgeworth expansion coefficients. 

\subsection{Algebraic splittings and conventions}\label{sec:algebraic-notation}

We refer the reader to \cite{Knapp} for background on
Lie groups and Lie algebras, and to \cite{Margulis91}
for lattices in semisimple Lie groups. 

\subsubsection{Nilmanifold automorphisms}

For the automorphism in \S \ref{nil:application}, set $A=\rd\alpha$
and $\frakg=\Lie(N)$. Since $\alpha$ is an automorphism, $A$ is invertible
and $A[Y,Z]=[AY,AZ]$; thus, the generalized eigenvalues multiply under brackets.
Write
\[
 \frakg=\frakg^s\oplus\frakg^c\oplus\frakg^u
\]
for the real generalized spectral decomposition of $A$. The three
summands correspond to eigenvalues of modulus less than, equal to, and
greater than one. Let $N^s,N^u,N^{cu}$ be the connected subgroups with
Lie algebras $\frakg^s,\frakg^u,\frakg^c\oplus\frakg^u$, respectively.
The center-unstable space $\frakg^c\oplus\frakg^u$ is a Lie subalgebra
because brackets multiply generalized eigenvalues. 
The restriction of $A$ to the center subspace $\frakg^c$ need not be semisimple.

\subsubsection{Homogeneous flows}

For the flow in \S \ref{flow:application}, write
\[
\g=\ns\oplus\g^0\oplus\nuu
\]
for the real generalized spectral decomposition of
$-\operatorname{ad}(H_0)$. The three summands correspond to eigenvalues
with negative, zero, and positive real parts, respectively.
Thus, $\ns$ contracts under $\Ad(a_t^{-1})$ in positive time,
$\nuu$ contracts in negative time, and $\g^0$ is the center subspace.
The corresponding connected subgroups are denoted by
$N^s$, $G^0$, and $N^u$, respectively.
The bracket respects addition of generalized adjoint
weights, so $\nuu\oplus\g^0$ is a Lie subalgebra and $G^0$
normalizes $N^u$. We use $N^uG^0$ for the corresponding
{\bf center-unstable subgroup}, on which the adjoint action of $a_t$ 
restricted to $\g^0$ grows at most polynomially.

The bracket rule shows that $\g^0$ preserves every nonzero real-part space 
and hence the Lie subalgebra $\mathfrak h$ they generate. 
Thus, $\mathfrak h$ is an ideal; specifically, 
it is the sum of the simple ideals on which the hyperbolic part of $H_0$ is nonzero. 
In fact, the projection of each nonzero real-part space onto any remaining simple ideal vanishes, 
while any nonzero ideal of a simple ideal coincides with the whole factor.
Write $\g=\mathfrak h\oplus\mathfrak p$ for the complementary ideals. 
Since $G$ has finite center, 
they integrate to commuting closed connected normal subgroups $H,P$ 
with $HP=G$ and finite intersection, 
as seen in the adjoint product of simple factors. 
The subgroups $N^s$ and $N^u$ generate $H$. 
Therefore, the strong stable--unstable accessibility classes are precisely
the right $H$-orbits, and essential accessibility is equivalent to
ergodicity of the $H$-action.

\subsection{Differentiation, norms, and duality}\label{sec:norms}

The nilmanifold quotient $N/\Gamma$ uses left translations, whereas
$\Gamma\backslash G$ uses right translations. The signs in the two
holonomy formulas below reflect these conventions.
On $N/\Gamma$, a Lie algebra vector $Y$ acts by the skew-adjoint
infinitesimal generator
\[
 Yf(x)=\left.\frac{d}{dt}\right|_{t=0}f(\exp(-tY)x).
\]
For a subgroup $L$ and a nonnegative integer $r$, the leafwise norm
$\|f\|_{C^r(L)}$ is the sum of the sup norms of words of length at most $r$ in a fixed basis of $\Lie(L)$. 
Fractional global and leafwise Sobolev spaces are defined via powers of positive self-adjoint sums of squares plus the identity. 
Equivalent choices of bases do not change the statements. The term of
order zero gives $\|f\|_\infty\leq\|f\|_{C^r(L)}$, and Leibniz's rule
gives $\|fh\|_{C^r(L)}\leq C_r\|f\|_{C^r(L)}\|h\|_{C^r(L)}$.

On the homogeneous quotient, a Lie algebra vector $Y$ acts by
$$
Yf(x)=\left.\frac{d}{dt}\right|_{t=0}f(x\exp(tY)).
$$
The identity
$x\exp(sY)a_t=xa_t\exp(s\Ad(a_t^{-1})Y)$ therefore gives
\[
 Y(f\circ g_t)=(\Ad(a_t^{-1})Yf)\circ g_t.
\]
Global Sobolev spaces $H^s(M)$ are the isotropic $L^2(\mu)$ Sobolev
spaces for a fixed smooth metric. For $0<\beta<1$, $C^\beta$ is the usual H\"older space. 
We write $\langle f,h\rangle_{L^2}=\int_M\overline f h\,\rd\mu$
for the Hermitian pairing used to define adjoints. 

Distributions are complex-linear functionals on smooth test functions. 
We write their action as $u[\phi]$; for a locally integrable function this means
$u[\phi]=\int_M u\phi\,\rd\mu$.
If $u\in L^2(M,\mu)$, we also have
$u[\phi]=\langle\overline\phi,u\rangle_{L^2}$.
Thus, the embedding of functions into distributions is complex-linear.
Differential operators and multiplication by smooth functions extend
with this convention;
in particular, for a divergence-free real field $Y$,
$(Yu)[\phi]=-u[Y\phi]$. The notation $\mu(au)$ denotes $u[a]$
when $u$ is a distribution and $a$ is smooth.

\subsection{Time domains and cumulants}\label{common:cumulants} 

Throughout the paper, cumulants are understood in the complex
multilinear sense.

To define the coefficients simultaneously, let $\mathbb T$ be $\Z$ or $\R$,
with counting measure or Lebesgue measure $\lambda$, respectively. Let $R_s$
be the measure-preserving action: $R_k=\mathcal T^k$ in discrete time and $R_s=g_s$
in continuous time. In the common formulas we write $\varphi$ for the
observable, with $\varphi=f$ for the time-one map, and $\Sigma$ for the
corresponding covariance. The measure $\lambda$ is translation invariant,
and $R_{s+t}=R_sR_t$ preserves $\mu$. For an admissible observation length $L$, write
\[
 S_L\varphi=\int_{[0,L)\cap\mathbb T}\varphi\circ R_s\,\rd\lambda(s).
\]
The \textbf{weighted characteristic function} is defined by 
\[
 \Phi_L^{a,b}(\theta)
 =\mu\left(a\,e^{i\langle\theta,S_L\varphi\rangle}(b\circ R_L)\right).
\]
For every $\theta\in\R^d$, we have 
\[
 |\Phi_L^{a,b}(\theta)|\leq\|a\|_\infty\|b\|_\infty,\quad  
 \Phi_L^{a,b}(0)=\mu(a(b\circ R_L)),\quad  
 \overline{\Phi_L^{a,b}(\theta)}=\Phi_L^{\overline a,\overline b}(-\theta).
\]
For bounded complex random variables $Z_1,\ldots,Z_r$, 
their \textbf{joint cumulant} is defined by 
\[
 \cum(Z_1,\ldots,Z_r):=
 \sum_{\pi\in\mathcal P_r}(|\pi|-1)!(-1)^{|\pi|-1}
 \prod_{B\in\pi}\mu\left(\prod_{j\in B}Z_j\right).
\]
Here $\mathcal P_r$ is the finite set of partitions of $\{1,\ldots,r\}$.
The formula is symmetric in its arguments and invariant under a common
measure-preserving change of variables.
Repeated arguments are denoted by $Z^{[r]}$. The cumulant is multilinear,
and vanishes if its arguments split into two nonempty independent families.
All complexifications below use this multilinear convention.

There are four families of coefficients. In the asymptotic expansion of
the $r$th cumulant of $S_L\varphi$, the bulk coefficient $\Gamma_r$
multiplies $L$, and $B_r$ is the constant correction. The coefficients $L_{a,r}$ and
$R_{b,r}$ describe the contributions of the initial and terminal
observables. We now define them using relative observation times.

For $w\in\C^d$, put $\displaystyle f_w=w\cdot\varphi=\sum_{j=1}^d w_j\varphi_j$. 
For $r\geq2$ and
$s=(s_2,\ldots,s_r)\in\mathbb T^{r-1}$, set
\begin{align}
 c_r(w;s)&=\cum(f_w,f_w\circ R_{s_2},\ldots,f_w\circ R_{s_r}),\\
 \ell(s)&=\max(0,s_2,\ldots,s_r)-\min(0,s_2,\ldots,s_r),\\
 \Gamma_r(w)&=\int_{\mathbb T^{r-1}}c_r(w;s)\,\rd\lambda^{r-1}(s),\\
 B_r(w)&=-\int_{\mathbb T^{r-1}}\ell(s)c_r(w;s)\,\rd\lambda^{r-1}(s).
\end{align}
Here $\ell(s)$ is nonnegative and
$\max_j|s_j|\leq\ell(s)\leq2\max_j|s_j|$; it is unchanged by
permuting the relative times. Multilinearity gives
$c_r(zw;s)=z^r c_r(w;s)$ for $z\in\C$.
Let $\mathbb T_+=\mathbb T\cap[0,\infty)$ and
$\mathbb T_-=\mathbb T\cap(-\infty,0)$; note that in discrete time, the
right endpoint sum over $\mathbb T_-$ uses indices at most $-1$, 
whereas in continuous time including zero makes no difference. Define $L_{a,0}=\mu(a)$,
$R_{b,0}=\mu(b)$, and for $r\geq1$ set
\begin{align}
 L_{a,r}(w)&=\int_{\mathbb T_+^r}
 \cum(a,f_w\circ R_{s_1},\ldots,f_w\circ R_{s_r})\,\rd\lambda^r(s),\\
 R_{b,r}(w)&=\int_{\mathbb T_-^r}
 \cum(b,f_w\circ R_{s_1},\ldots,f_w\circ R_{s_r})\,\rd\lambda^r(s).
\end{align}
Absolute convergence and the asymptotic interpretations of these coefficients
are proved in Lemma \ref{nil:lem:limits} and
Proposition \ref{flow:prop:cumulants}. The polynomials $\Gamma_r,B_r,L_{a,r},R_{b,r}$
are homogeneous of degree $r$ (and may vanish identically), and
$\Gamma_2(w)=w^{\mathsf T}\Sigma w$.

\begin{remark}[Sampling a flow integral]\label{timeone:rem:sampling}
If $f=\int_0^1\varphi\circ g_s\,\rd s$, then $S_nf=S_n\varphi$, where the
right side is the flow integral at integer time $n$. 
Consequently, the flow with observable $\varphi$ and its time-one
map with observable $f$ have the same asymptotic covariance matrix.
The same sampling identity holds for the cohomology observables,
giving $\mathcal Q_1=\mathcal Q$. 

To compare nonarithmeticity, define
\[
 U_\theta(t)h=e^{i\langle\theta,S_t\varphi\rangle}h\circ g_t.
\]
Additivity of the integral and invariance of $\mu$ make this a strongly
continuous unitary group; in particular, $U_\theta(t)$ commutes with
$U_\theta(1)$. If $U_\theta(1)v=\lambda v$ for a continuous circle-valued
$v$, then every $L^2$ eigenfunction $h$ for the same eigenvalue satisfies
$(h/v)\circ\mathcal T=h/v$. Ergodicity makes $h/v$ constant, so the
eigenspace is one-dimensional. The full group therefore acts on it by
a continuous character: $U_\theta(t)v=e^{i\omega t}v$. Continuity and
full support of Haar measure make this identity pointwise. Conversely,
a flow eigenfunction gives a time-one eigenfunction by setting $t=1$.
Thus, \textup{(NA)} and \textup{(NA$_1$)} agree in this sampling case.

For the integrated observable $f=\int_0^1\varphi\circ g_s\,\rd s$,
the flow and its time-one map have identical weighted characteristic
functions at every integer time $n$. For each fixed $\xi$, uniqueness
of their asymptotic expansions at $\theta=\xi/\sqrt n$ implies that
the coefficients $P_j(i\xi)$ agree for every $j$. 

\end{remark}

\subsection{From cumulants to the coefficients}\label{sec:coefficient-formula}

Recall the centered Gaussian density $g_\Sigma$ defined in the introduction.
The change of variables $z=\Sigma^{1/2}y$ gives $\int g_\Sigma=1$;
positive definiteness makes $g_\Sigma$ positive, even, and Schwartz.
Differentiation gives $\nabla g_\Sigma=-\Sigma^{-1}z\,g_\Sigma$.
The coefficients are constructed in two stages. First, the
polynomials $P_j$ encode the weighted characteristic function. 
Then the moments of the test function $\psi$ 
produce the spatial coefficients $Q_j$.

Define $P_j(w)$ by the following formal identity in $\varepsilon$:
\begin{align}\label{common:formal}
 \sum_{j\geq0}\varepsilon^jP_j(w)
 =\exp\left(\sum_{r\geq3}\frac{\varepsilon^{r-2}}{r!}\Gamma_r(w)
       +\sum_{r\geq2}\frac{\varepsilon^r}{r!}B_r(w)\right)
\times\left(\sum_{r\geq0}\frac{\varepsilon^r}{r!}L_{a,r}(w)\right)
 \left(\sum_{r\geq0}\frac{\varepsilon^r}{r!}R_{b,r}(w)\right).
\end{align}
To compute $P_j$, retain only terms of total $\varepsilon$-degree $j$
in the product on the right. This is a finite algebraic operation, so
the identity requires no convergence of the formal series. Set
\[
 E_j(z)=P_j(-\partial_z)g_\Sigma(z),\quad
 m_\nu(\psi)=\int_{\R^d}y^\nu\psi(y)\,\rd y.
\]
For a multi-index $\nu=(\nu_1,\ldots,\nu_d)\in\Z_{\geq0}^d$,
$|\nu|=\sum\nu_j$, $\nu!=\prod\nu_j!$, and
$\partial_z^\nu=\prod\partial_{z_j}^{\nu_j}$. Every $m_\nu(\psi)$ is
finite for $\psi\in\Sch(\R^d)$. 
Since derivatives of a Gaussian density 
are polynomials times that density, $E_j$ is Schwartz. 
The coefficient in each main theorem is
\begin{align}\label{common:Q}
 Q_j(z)=\sum_{k+|\nu|=j}\frac{m_\nu(\psi)}{\nu!}\partial_z^\nu E_k(z).
\end{align}

In the sampling case of Remark \ref{timeone:rem:sampling},
the flow and its time-one map have the same coefficients $P_j$.
By \eqref{common:Q}, their coefficients $Q_j$ also agree
when the same endpoint observables and test function are used. 

For clarity, writing $a_0=\mu(a)$ and $b_0=\mu(b)$, formula \eqref{common:formal} gives
\begin{align}
 P_0={}&a_0b_0,\\
 P_1={}&b_0L_{a,1}+a_0R_{b,1}+\tfrac16a_0b_0\Gamma_3,\\
 P_2={}&\tfrac12b_0L_{a,2}+\tfrac12a_0R_{b,2}+L_{a,1}R_{b,1}
 +\tfrac16\Gamma_3(b_0L_{a,1}+a_0R_{b,1})
 +a_0b_0\left(\tfrac12B_2+\tfrac1{24}\Gamma_4+\tfrac1{72}\Gamma_3^2\right).
\end{align}
In particular, the finite-time covariance correction $B_2/2$ first appears at order $L^{-1}$. 
Even when $a=b=1$, it must not be omitted.

The coefficients depend on the chosen system, observable, endpoints,
and test function. For every fixed $j$, only $\Gamma_r$ with
$r\leq j+2$, $B_r$ with $r\leq j$, and endpoint cumulants with
$r\leq j$ enter $Q_j$.
Moreover, each $Q_j$ has the form $p_jg_\Sigma$, where $p_j$ is a polynomial
of degree at most $3j$ satisfying $p_j(-z)=(-1)^jp_j(z)$.
Indeed, in \eqref{common:formal}, each factor $\Gamma_r$ carries formal
$\varepsilon$-degree $r-2$ and polynomial degree $r$, whereas $B_r$ and the
endpoint cumulants carry formal $\varepsilon$-degree and polynomial degree $r$.
Consequently, $P_k$ has degree at most $3k$ and satisfies
$P_k(-w)=(-1)^kP_k(w)$.
In \eqref{common:Q}, applying $\partial_z^\nu P_k(-\partial_z)$ to 
$g_\Sigma$ yields a polynomial multiple of $g_\Sigma$ whose polynomial
factor has degree at most $3k+|\nu|\leq 3j$ and transforms by
$(-1)^{k+|\nu|}=(-1)^j$ under $z\mapsto -z$. 
Summing over $k+\vert{}\nu\vert{}=j$ gives the stated form of $Q_j$. 

We define the {\bf Fourier transform} by
\[
 \mathcal{F}\psi(\theta)=\int_{\R^d}e^{-i\theta\cdot y}\psi(y)\,\rd y,
 \quad \psi(y)=(2\pi)^{-d}\int_{\R^d}e^{i\theta\cdot y}
 \mathcal{F}\psi(\theta)\,\rd\theta,
\]
and use this convention throughout the paper. 
Differentiation under the integral gives
\[
 \partial^\nu\mathcal F\psi(0)=(-i)^{|\nu|}m_\nu(\psi),
 \quad
 \|\partial^\nu\mathcal F\psi\|_\infty\leq\int|y^\nu\psi(y)|\,\rd y.
\]
For fixed $\xi$ and expansion order $N$, we have
\[
\Phi_L^{a,b}\!\left(\frac{\xi}{\sqrt L}\right)
=
e^{-\xi^{\mathsf T}\Sigma\xi/2}
\sum_{j=0}^{N}L^{-j/2}P_j(i\xi)
+
O_{N,a,b,\xi}\!\left(L^{-(N+1)/2}\right)
\quad (L\to\infty).
\]
Integrating $P_j(i\xi)e^{-\xi^{\mathsf T}\Sigma\xi/2}$ against $e^{-i\xi\cdot z}$ gives
\[
\frac{1}{(2\pi)^d}\int_{\R^d}
e^{-i\xi\cdot z}P_j(i\xi)e^{-\xi^{\mathsf T}\Sigma\xi/2}\,\rd\xi
=
P_j(-\partial_z)g_\Sigma(z),
\]
where $P_j(-\partial_z)$ denotes the differential operator obtained
by replacing each variable $w_k$ in $P_j(w)$ with $-\partial_{z_k}$.
This fixes the signs in
\eqref{common:Q} for both time domains. All expansions are of arbitrary
\emph{fixed} order; convergence of the infinite formal series is not asserted.

\begin{remark}[An explicit first-order formula]
Write $L_{a,1}(w)=\ell_a\cdot w$, $R_{b,1}(w)=r_b\cdot w$, and
$\Gamma_3(w)=\sum_{i,j,k}\kappa_{ijk}w_iw_jw_k$. Then
\begin{align}
 Q_1(z)={}&m_{\mathbf 0}(\psi)\left[-(\mu(b)\ell_a+\mu(a)r_b)\cdot\nabla g_\Sigma(z)
 -\frac{\mu(a)\mu(b)}6\sum_{i,j,k}\kappa_{ijk}\partial_{ijk}g_\Sigma(z)\right]\\
 &\quad+\mu(a)\mu(b)\left(\int_{\R^d}y\psi(y)\,\rd y\right)\cdot\nabla g_\Sigma(z).
\end{align}
Here $m_{\mathbf 0}(\psi)=\int_{\R^d}\psi(y)\,\rd y$. 
The formula distinguishes the skewness correction, 
the two endpoint corrections, and the contribution of the first moment of the test function. 
Higher coefficients are determined without ambiguity by \eqref{common:formal}--\eqref{common:Q}.
\end{remark}

\section{Directional exponential mixing, cumulants, and central expansions}\label{sec:central-estimates}

In this section, we derive bounds and asymptotic formulas for cumulants 
and use them to obtain characteristic-function expansions near the origin.

Keeping the differentiation order fixed allows us to control
the dependence of the cumulant bounds on the cumulant order.
The time-one map uses the discrete argument, with 
Lemma \ref{flow:lem:directional} as its mixing input.
The discrete and continuous arguments use the same coefficient
notation, with sums and integrals taken over their respective time domains. 

\subsection{Discrete cumulant bounds and limits}\label{nil:sec:cumulants}

In this subsection, we derive cumulant estimates for nilmanifold
automorphisms and homogeneous time-one maps, using
Lemma \ref{nil:lem:directional} and Lemma \ref{flow:lem:directional}
at integer times, respectively.
The corresponding center-unstable subgroups are $N^{cu}$ and $N^uG^0$.
For both maps, the differential grows at most polynomially
in the center-unstable directions in negative time and remains
uniformly bounded in the stable directions in positive time.
These mixing and derivative estimates are also used in
Proposition \ref{nil:prop:blocks}.

\subsubsection{A largest-gap estimate}

We use the cumulant convention in \S \ref{common:cumulants}.
The following lemma applies to both nilmanifold automorphisms
and homogeneous time-one maps. 
Since both systems satisfy the same
directional exponential mixing and derivative growth estimates,
the argument is identical in the two settings.
The continuous-time analogue is established separately
in Lemma \ref{flow:lem:gap}.

\begin{lemma}[Largest-gap cumulant estimate]
\label{nil:lem:gap}
Let $r_0\geq1$ be a fixed integer for which the estimates
in Lemmas \ref{nil:lem:directional} and
\ref{flow:lem:directional} hold.
There exist constants $C,c>0$ such that, for every integer
$r\geq2$, every $f_1,\ldots,f_r\in C^{r_0}(M,\C)$,
and all ordered integer times $t_1\leq\cdots\leq t_r$, 
\begin{align}\label{nil:eq:gap}
\abs{\cum(f_1\circ\mathcal T^{t_1},\ldots, f_r\circ\mathcal T^{t_r})}
\leq C^r r!e^{-c\Delta} \prod_{j=1}^r\norm{f_j}_{C^{r_0}}, \quad 
\Delta=\max_{j<r}(t_{j+1}-t_j).
\end{align}
\end{lemma}

\begin{proof}
We first assume that $f_1,\ldots,f_r\in C^\infty(M,\C)$. 

Put $Z_j=f_j\circ\mathcal T^{t_j}$ and $D=t_r-t_1$.
Choose $p$ with $\Delta=t_{p+1}-t_p$, and let
$I_-=\{1,\ldots,p\}$, $I_+=\{p+1,\ldots,r\}$.
Both index sets are nonempty and $D\leq(r-1)\Delta$.
For $J\subset\{1,\ldots,r\}$, we define
\[
 M_J=\mu\!\left(\prod_{j\in J}Z_j\right),\quad
 M_J^*=\mu\!\left(\prod_{j\in J\cap I_-}Z_j\right)
       \mu\!\left(\prod_{j\in J\cap I_+}Z_j\right),
\]
with empty products equal to one. Thus, $M_J=M_J^*$ if
$J$ meets only one index set.

For $J$ meeting both index sets, we define 
\[
 F_J^-:=\prod_{j\in J\cap I_-}f_j\circ\mathcal T^{t_j-t_p},
 \quad
 F_J^+:=\prod_{j\in J\cap I_+}f_j\circ\mathcal T^{t_j-t_{p+1}}.
\]
The first factor uses only past times, the second only future times.
Then we have 
$$
M_J=\mu(F_J^-(F_J^+\circ\mathcal T^\Delta))\quad \text{and}
\quad M_J^*=\mu(F_J^-)\mu(F_J^+).
$$
Write $H^{cu}=N^{cu}$ for the nilmanifold case and
$H^{cu}=N^uG^0$ for a homogeneous time-one map.
Backward derivatives in $H^{cu}$ grow at most polynomially in
$D$; forward stable derivatives are bounded. The Leibniz rule
at the fixed order $r_0$ therefore gives 
\begin{align}
\|F_J^-\|_{C^{r_0}(H^{cu})}
&\leq C^{s_-}(1+s_-)^{r_0}(1+D)^P
\prod_{j\in J\cap I_-}\|f_j\|_{C^{r_0}},
& s_-=|J\cap I_-|, \\
\|F_J^+\|_{C^{r_0}(N^s)}
&\leq C^{s_+}(1+s_+)^{r_0}
\prod_{j\in J\cap I_+}\|f_j\|_{C^{r_0}},
& s_+=|J\cap I_+|.
\end{align} 
In particular, $P$ depends only on the underlying dynamics 
and $r_0$, and is independent of $r$. 

Applying Lemma \ref{nil:lem:directional} for nilmanifold
automorphisms, or Lemma \ref{flow:lem:directional} at integer
times for homogeneous time-one maps, we obtain 
\begin{align}
|M_J-M_J^*|
&\leq Ce^{-c_0\Delta}\|F_J^-\|_{C^{r_0}(H^{cu})}\|F_J^+\|_{C^{r_0}(N^s)}\\
&\leq C^{|J|}(1+r)^{2r_0}(1+D)^P e^{-c_0\Delta}
\prod_{j\in J}\|f_j\|_{C^{r_0}}.\label{nil:eq:gap-moment}
\end{align}
This also holds when $J$ meets only one index set, since the left
side then vanishes.

The moments $M_J^*$ are realized by independent copies of the
two families, so their joint cumulant is zero. Subtracting its
partition formula from that for the $Z_j$ gives
\[
 \cum(Z_1,\ldots,Z_r)
 =\sum_{\pi\in\mathcal P_r}(-1)^{|\pi|-1}(|\pi|-1)!
       \left(\prod_{B\in\pi}M_B-\prod_{B\in\pi}M_B^*\right).
\]
For $\pi=\{B_1,\ldots,B_s\}$, telescope the parenthesis as
\[
 \sum_{\ell=1}^s
   \left(\prod_{j<\ell}M_{B_j}\right)
   (M_{B_\ell}-M_{B_\ell}^*)
   \left(\prod_{j>\ell}M_{B_j}^*\right).
\]
Since $|M_B|,|M_B^*|\leq\prod_{j\in B}\|f_j\|_\infty$,
\eqref{nil:eq:gap-moment} implies
\begin{align}\label{nil:eq:gap-partition}
 |\cum(Z_1,\ldots,Z_r)|
 &\leq C^r(1+r)^{2r_0}(1+D)^Pe^{-c_0\Delta}
       \prod_{j=1}^r\|f_j\|_{C^{r_0}}
       \sum_{\pi\in\mathcal P_r}(|\pi|-1)!\,|\pi|.
\end{align}
The last sum, $A_r=\sum_\pi|\pi|!$, counts ordered partitions.
Sort each block increasingly, concatenate the ordered blocks,
and mark their boundaries. This injects ordered partitions into
pairs of a permutation and a subset of its $r-1$ interior
positions, hence $A_r\leq2^{r-1}r!$. Thus
\begin{align}\label{nil:eq:gap-preliminary}
 |\cum(Z_1,\ldots,Z_r)|
 \leq C^rr!(1+r)^{2r_0}(1+D)^Pe^{-c_0\Delta}
                         \prod_{j=1}^r\|f_j\|_{C^{r_0}}.
\end{align}
Finally $1+D\leq r(1+\Delta)$. Absorb the fixed powers of $r$
into $C^r$ and the fixed power of $1+\Delta$ by replacing
$c_0$ with $c_0/2$. This proves \eqref{nil:eq:gap}, 
including the case where observation times coincide. 

For general factors in $C^{r_0}(M,\C)$, approximate each
factor by smooth functions in the $C^{r_0}$ norm.
At fixed observation times, every joint moment, and hence
the joint cumulant, converges under this approximation.
Passing to the limit gives the stated estimate. 
\end{proof}

\begin{lemma}[Cumulants of Birkhoff sums]
\label{nil:lem:cumsums}
For $v\in\R^d$ with $|v|\le1$, put $f_v=v\cdot\varphi$.
There exists a constant $C>0$ such that for every $r\ge2$,
\begin{align}\label{nil:eq:bulkbound}
\abs{\cum((S_nf_v)^{[r]})} \leq nC^r(r!)^3.
\end{align}
Let $a,b\in C^{r_0}(M,\C)$, where $r_0$ is the fixed regularity order in Lemma \ref{nil:lem:gap}.
There exist constants $C_a, C_b > 0$ such that for every $r\ge0$,
\begin{align}\label{nil:eq:endpointbounds}
\abs{\cum(a,(S_nf_v)^{[r]})} &\leq C_a C^r(r!)^3,\\
\abs{\cum(b\circ\mathcal T^n,(S_nf_v)^{[r]})} &\leq C_b C^r(r!)^3.
\end{align}
Moreover, there exists a constant $C_{a,b}>0$ such that for every $r\ge0$,
\begin{align}\label{nil:eq:crossbound}
\abs{\cum(a,b\circ\mathcal T^n,(S_nf_v)^{[r]})} 
\leq C_{a,b}C^{r+2}(r+2)!\, n^r e^{-cn/(r+1)}.
\end{align}
The notation $X^{[r]}$ for repeated arguments is as in
\S \ref{common:cumulants}; at $r=0$, 
a one-endpoint cumulant is simply its expectation.
\end{lemma}

\begin{proof}
Uniformly for $|v|\leq1$, $\|f_v\|_{C^{r_0}}\leq C$.
For $q\geq1$ introduce the nonnegative gap sum
\[
 H_q(c)=\sum_{\mathbf g\in\Z_{\geq0}^q}e^{-c\max_jg_j}.
\]
Grouping by $m=\max_jg_j$, and using
$x^q\leq q!e^x$ at $x=c(m+1)/2$, gives
\begin{align}
 H_q(c)
 &=\sum_{m\geq0}\left((m+1)^q-m^q\right)e^{-cm}\\
 &\leq q!\left(\frac2c\right)^qe^{c/2}
            \sum_{m\geq0}e^{-cm/2}
 \leq C_c^{q+1}q!.
\end{align}
In particular, the constant depends only on $c$.

\smallskip\noindent
\textbf{Bulk cumulants.}
By multilinearity of cumulants, we have 
\[
\cum\left((S_nf_v)^{[r]}\right)
= \sum_{0\leq j_1,\ldots,j_r<n} \cum\left(f_v\circ\mathcal T^{j_1},\ldots,f_v\circ\mathcal T^{j_r}\right).
\]
We order each time configuration as $0\leq t_1\le\cdots\leq t_r<n$ 
and set $g_\ell = t_{\ell+1}-t_\ell$ ($1\le\ell<r$). 
By Lemma \ref{nil:lem:gap}, we derive 
\[
\abs{\cum\left(f_v\circ\mathcal T^{t_1},\ldots,f_v\circ\mathcal T^{t_r}\right)}
\leq C^r r! e^{-c\max_{\ell<r} g_\ell} \|f_v\|_{C^{r_0}}^r
\leq C^r r! e^{-c\max_{\ell<r} g_\ell} .
\]
There are at most $r!$ orderings of $(j_1,\ldots,j_r)$, 
$n$ choices for $t_1$, and each ordered configuration is determined by 
$t_1$ and gaps $(g_1,\ldots,g_{r-1})$. Therefore, 
\begin{align}
\left|\cum\left((S_nf_v)^{[r]}\right)\right|
\leq C^r r!\,r!\, n\sum_{g_1,\ldots,g_{r-1}\ge0} e^{-c\max_\ell g_\ell}
=nC^r(r!)^2H_{r-1}(c)
\leq nC^r(r!)^3.
\end{align}
This proves \eqref{nil:eq:bulkbound}.

\smallskip\noindent
\textbf{Single-endpoint cumulants.}
For $r=0$, the bounds \eqref{nil:eq:endpointbounds} reduce to 
$|\mu(a)|\leq C_a$ and $|\mu(b)|\leq C_b$. 
For $r\ge1$ and the endpoint $a$ at time $0$, 
multilinearity of cumulants gives
\begin{align}
\cum\left(a,(S_nf_v)^{[r]}\right)
=\sum_{0\leq j_1,\ldots,j_r<n}\cum\left(a,f_v\circ\mathcal T^{j_1}, 
\ldots,f_v\circ\mathcal T^{j_r} \right).
\end{align}
Similarly, we order the times as $0\leq t_1\le\cdots\leq t_r<n$, set $t_0=0$, 
and define the gaps $g_1=t_1$ and $g_\ell=t_\ell-t_{\ell-1}$ for $2\le\ell\leq r$. 
Applying Lemma \ref{nil:lem:gap} then gives
\[
\abs{\cum\left(a,f_v\circ\mathcal T^{t_1},\ldots,f_v\circ\mathcal T^{t_r}\right)}
\leq C_a C^{r+1}(r+1)! e^{-c\max_{1\le\ell\leq r} g_\ell}.
\]
With $t_0=0$ fixed, the gaps $(g_1,\ldots,g_r)$ uniquely determine 
$(t_1,\ldots,t_r)$ via $t_\ell = t_{\ell-1}+g_\ell$, 
so no extra factor of $n$ appears. 
Summing over at most $r!$ orderings and extending the gaps to $\Z_{\ge0}^r$, we obtain
\[
\abs{\cum\left(a,(S_nf_v)^{[r]}\right)}
\leq C_a C^{r+1}(r+1)!\, r! H_r(c)
\leq C_a C^r (r!)^3.
\]
The bound for $b\circ\mathcal T^n$ is analogous using the backward gaps 
$g_1 = n-t_r$ and $g_\ell = t_{r-\ell+2}-t_{r-\ell+1}$ ($2\le\ell\leq r$) 
from the fixed time $n$.

\smallskip\noindent
\textbf{Two-endpoint cumulants.}
For $r=0$, by Lemma \ref{nil:lem:gap}, we have
$$
|\cum(a,b\circ\mathcal T^n)| = |\mu(a(b\circ\mathcal T^n))-\mu(a)\mu(b)| \leq C_{a,b} e^{-cn}. 
$$
For $r\ge1$, multilinearity gives
\begin{align}
\cum\left(a,b\circ\mathcal T^n,(S_nf_v)^{[r]}\right)
=\sum_{0\leq j_1,\ldots,j_r<n}\cum\left(a,b\circ\mathcal T^n,
f_v\circ\mathcal T^{j_1},\ldots,f_v\circ\mathcal T^{j_r}\right).
\end{align}
Order $0=t_0\leq t_1\le\cdots\leq t_r\leq t_{r+1}=n$ and 
set $g_\ell = t_{\ell+1}-t_\ell$ ($0\le\ell\leq r$). 
Since $\displaystyle \sum_{\ell=0}^r g_\ell = n$, we have 
$$
\max_{0\le\ell\leq r} g_\ell \geq n/(r+1). 
$$
Applying Lemma \ref{nil:lem:gap} to the $r+2$ observables gives
\[
\abs{\cum\left(a,b\circ\mathcal T^n,f_v\circ\mathcal T^{j_1},\ldots,f_v\circ\mathcal T^{j_r}\right)}
\leq C_{a,b} C^{r+2}(r+2)! e^{-cn/(r+1)}
\]
for every configuration in $\{0,\ldots,n-1\}^r$. 
Then \eqref{nil:eq:crossbound} follows from the inequality above 
and the $n^r$ choices of $(j_1,\ldots,j_r)$. 
This completes the proof. 
\end{proof}

\subsubsection{Bulk and endpoint limits}
The coefficients $\Gamma_r,B_r,L_{a,r},R_{b,r}$ are those of
\S \ref{common:coefficients}, with $\mathbb T=\Z$ and $R_k=\mathcal T^k$.
Thus, all integrals there are sums. In particular,
\[
 R_{b,r}(w)=\sum_{k_1,\ldots,k_r\leq-1}
 \cum(b,f_w\circ\mathcal T^{k_1},\ldots,f_w\circ\mathcal T^{k_r}).
\]
The sum stops at time $n-1$, while the right endpoint is at time $n$; the
negative orthant therefore excludes zero.

\begin{lemma}[Bulk and endpoint limits]
\label{nil:lem:limits}
Let $a,b\in C^{r_0}(M,\C)$, where $r_0$ is
the fixed regularity order in Lemma \ref{nil:lem:gap}.
The series defining $\Gamma_r$, $B_r$, $L_{a,r}$,
and $R_{b,r}$ converge absolutely for $|w|\leq 1$.

For each fixed $r$, uniformly for $|w|\leq 1$,
\begin{align}
\cum((S_nf_w)^{[r]})
&=n\Gamma_r(w)+B_r(w)+O_r(e^{-c_rn}),\\
\cum(a,(S_nf_w)^{[r]})
&=L_{a,r}(w)+O_{r,a}(e^{-c_rn}),\\
\cum(b\circ\mathcal{T}^n,(S_nf_w)^{[r]})
&=R_{b,r}(w)+O_{r,b}(e^{-c_rn}).
\end{align}
Here the first display holds for $r\geq 2$,
while the two endpoint asymptotics hold for $r\geq 1$.

Moreover, as $r$ varies, the three remainder
terms are bounded, respectively, by
$E_{n,r}$, $C_a E_{n,r}$, and $C_b E_{n,r}$, where
\[
E_{n,r}=C^r(r!)^\kappa(1+n)^{\kappa r} e^{-cn/(r+1)}.
\]
Here $C,c,\kappa>0$ are independent of $n$, $r$, and $w$ with $|w|\leq 1$. 
\end{lemma}

\begin{proof}
Fix $w\in\C^d$ with $|w|\le1$, and put $f_w=w\cdot\varphi$.
Since $\varphi$ is fixed and smooth, there exists $C>0$
independent of $w$ such that
\[
\|f_w\|_{C^{r_0}}\leq C\|\varphi\|_{C^{r_0}}\leq C.
\]

\smallskip\noindent
\textbf{Bulk cumulants:}
Fix $r\ge2$. By multilinearity of cumulants,
\begin{align}
\cum((S_nf_w)^{[r]})
=\sum_{0\leq j_1,\ldots,j_r<n}\cum(f_w\circ\mathcal T^{j_1},
\ldots,f_w\circ\mathcal T^{j_r}).
\end{align}
For each time configuration $(j_1,\ldots,j_r)$,
taking $j_1$ as the reference time,
we set $s_1=0$ and $s_k=j_k-j_1$ for $2\leq k\leq r$.
By the $\mathcal T$-invariance of $\mu$, we have
\begin{align}
\cum(f_w\circ\mathcal T^{j_1},\ldots,f_w\circ\mathcal T^{j_r})
=\cum(f_w,f_w\circ\mathcal T^{s_2},\ldots,f_w\circ\mathcal T^{s_r})
=:c_r(w;s),
\end{align}
where $s=(s_2,\ldots,s_r)\in\Z^{r-1}$.

We now count the number of time configurations corresponding to a fixed $s$.
Put
\[
 s_{\min}=\min_k s_k,\quad s_{\max}=\max_k s_k,\quad
 \ell(s)=s_{\max}-s_{\min}.
\]
For a fixed tuple $s$, the times $j+s_k$ all lie in
$\{0,\ldots,n-1\}$ exactly when
$-s_{\min}\leq j\leq n-1-s_{\max}$. The number of admissible
integer translations is therefore $(n-\ell(s))_+$, where
$x_+=\max(x,0)$. Thus
\begin{align}\label{nil:eq:limits-counting}
 \cum((S_nf_w)^{[r]})
 =\sum_{s\in\Z^{r-1}}(n-\ell(s))_+c_r(w;s)
 =\sum_{\substack{s\in\Z^{r-1}\\\ell(s)<n}}
                   (n-\ell(s))c_r(w;s).
\end{align}

To justify the coefficient sums and estimate their tails, put
$q=r-1$. For a gap vector $\mathbf g\in\Z_{\geq0}^q$, write
\[
 \Delta(\mathbf g)=\max_jg_j,\quad
 \ell(\mathbf g)=\sum_jg_j\leq q\Delta(\mathbf g).
\]
For each ordering of the $r$ labeled times, 
the gaps and the position of the anchored time zero 
determine the time configuration. 
There are at most $r!$ such orderings, allowing coincident times. 
Lemma \ref{nil:lem:gap} therefore supplies a prefactor $C^r(r!)^2$ 
before summing over the gaps. 
Set $\gamma=c$, where $c>0$ is the decay constant in
\eqref{nil:eq:gap}.
The gap estimate in Lemma \ref{nil:lem:cumsums} then gives 
\begin{align}\label{nil:eq:limits-gap-tail}
 \sum_{\mathbf g\in\Z_{\geq0}^q}
 e^{-\gamma\Delta(\mathbf g)/4}
 \leq C_\gamma^{q+1}q!.
\end{align}
The additional span factor is absorbed using
$\ell(\mathbf g)\leq q\Delta(\mathbf g)$ and part of the
exponential decay. This proves absolute convergence of both
$\Gamma_r$ and $B_r$.

We may consequently subtract their defining sums from
\eqref{nil:eq:limits-counting}. The resulting identity is signed:
\[
 \mathcal R_{n,r}(w)
 :=\cum((S_nf_w)^{[r]})-n\Gamma_r(w)-B_r(w)
 =\sum_{\substack{s\in\Z^{r-1}\\\ell(s)\geq n}}
       (\ell(s)-n)c_r(w;s).
\]
On this tail, $\Delta(\mathbf g)\geq n/q$. Taking absolute
values after the identity, and retaining the ordering and
cumulant prefactors, gives
\begin{align}
 |\mathcal R_{n,r}(w)|
 &\leq C^r(r!)^2
 \sum_{\substack{\mathbf g\in\Z_{\geq0}^q\\\ell(\mathbf g)\geq n}}
       \ell(\mathbf g)e^{-\gamma\Delta(\mathbf g)}\\
 &\leq C^r(r!)^2 e^{-\gamma n/(4q)}
 \left(\sup_{x\geq0}qx e^{-\gamma x/4}\right)
 \sum_{\mathbf g\in\Z_{\geq0}^q}e^{-\gamma\Delta(\mathbf g)/2}\\
 &\leq C^r(r!)^3e^{-cn/(r-1)}.
\end{align}
Here fixed powers of $r$ are absorbed into $C^r$, and $c>0$
is independent of $n,r,w$. In particular, for every fixed $r\geq2$,
\[
 \cum((S_nf_w)^{[r]})
 =n\Gamma_r(w)+B_r(w)+O_r(e^{-c_rn}).
\]
\textbf{Initial-endpoint cumulants:}
Fix $r\ge1$ and write
\[
c_{a,r}(w;s)=\cum(a,f_w\circ\mathcal T^{s_1},\ldots,f_w\circ\mathcal T^{s_r}).
\]
The gap summation estimate without the tail restriction
implies the absolute convergence of $L_{a,r}(w)$.
Since $a$ is evaluated at time zero, multilinearity gives
\begin{align}
\cum(a,(S_nf_w)^{[r]})
=\sum_{s\in\{0,\ldots,n-1\}^r}c_{a,r}(w;s)
=L_{a,r}(w)
-\sum_{\substack{s\in\Z_{\ge0}^r\\\max_j s_j\geq n}}c_{a,r}(w;s).
\end{align}

To estimate the last sum, we arrange the $r+1$ times
$0,s_1,\ldots,s_r$ in nondecreasing order and denote
their successive gaps by $g_1,\ldots,g_r$. Then
\[
\Delta(\mathbf g)=\max_{1\leq j\leq r}g_j, \quad
\sum_{j=1}^r g_j=\max_j s_j.
\]
Since $\sum_jg_j\leq r\Delta(\mathbf g)$,
the restriction $\sum_jg_j\geq n$ implies $\Delta(\mathbf g)\geq n/r$. 
By Lemma \ref{nil:lem:gap}, accounting for at most $r!$ orderings, we obtain
\begin{align}
\sum_{\substack{s\in\Z_{\ge0}^r\\\max_j s_j\geq n}}|c_{a,r}(w;s)|
&\leq C_aC^{r+1}(r+1)!\,r!
\sum_{\substack{\mathbf g\in\Z_{\ge0}^r\\\sum_jg_j\geq n}}
e^{-\gamma\Delta(\mathbf g)}\\
&\leq C_aC^{r+1}(r+1)!\,r!e^{-\gamma n/(2r)}
\sum_{\mathbf g\in\Z_{\ge0}^r}e^{-\gamma\Delta(\mathbf g)/2}\\
&\leq C_aC^{r+1}(r+1)!\,r!C_\gamma^{r+1}r!\,e^{-\gamma n/(2r)}
\leq C_aC^r(r!)^3e^{-cn/r}.
\end{align}
Consequently, for every fixed $r\ge1$, we have 
\[
\cum(a,(S_nf_w)^{[r]})=L_{a,r}(w)+O_{r,a}(e^{-c_rn}).
\]

\textbf{Terminal-endpoint cumulants:}
For $r\ge1$, we define
\[
c_{b,r}(w;s) =\cum(b,f_w\circ\mathcal T^{s_1},\ldots,f_w\circ\mathcal T^{s_r}).
\]
By multilinearity and the $\mathcal T$-invariance of $\mu$, we have
\[
\cum(b\circ\mathcal T^n,(S_nf_w)^{[r]})=\sum_{s\in\{-n,\ldots,-1\}^r}c_{b,r}(w;s).
\]
Applying the same argument as in the initial-endpoint case, 
but with the times measured backward from $n$, we obtain the following estimate
\[
\sum_{\substack{s\in\Z_{\le-1}^r\\\min_j s_j<-n}}
|c_{b,r}(w;s)|\leq C_bC^r(r!)^3e^{-cn/r}.
\]
Consequently, we have 
\[
\cum(b\circ\mathcal T^n,(S_nf_w)^{[r]})=R_{b,r}(w)+O_{r,b}(e^{-c_rn}).
\]
These tail bounds also imply the claimed bound for $E_{n,r}$ once 
suitable $C$ and $\kappa\geq3$ are chosen.
\end{proof}

\subsection{Continuous cumulant bounds and limits}\label{flow:sec:cumulants}

The cumulants use the convention in \S \ref{common:cumulants}.

\begin{lemma}[Largest-gap cumulant estimate]\label{flow:lem:gap}
Let $r_0\geq1$ be the regularity order in Lemma \ref{flow:lem:directional}.
There exist constants $C_1,c_1>0$ such that, for every integer $m\geq2$, 
every $f_1,\ldots,f_m\in C^{r_0}(M,\C)$,
and all ordered real times $t_1\leq\cdots\leq t_m$, 
\begin{align}\label{flow:eq:gap}
\abs{\cum(f_1\circ g_{t_1},\ldots,f_m\circ g_{t_m})}
\leq C_1^m m!\,e^{-c_1\Delta}\prod_{j=1}^m\norm{f_j}_{C^{r_0}},
\quad \Delta=\max_{1\leq j<m}(t_{j+1}-t_j).
\end{align}
\end{lemma}

\begin{proof}
We first assume that $f_1,\ldots,f_m\in C^\infty(M,\C)$. 

Apply the proof of Lemma \ref{nil:lem:gap} with
$(r,\mathcal T^{t_j},H^{cu})=(m,g_{t_j},N^uG^0)$. 
Specifically, split the indices at a largest gap $\Delta=t_{p+1}-t_p$
into nonempty sets $I_-$ and $I_+$,
and translate by $g_{t_p}$ and $g_{t_{p+1}}$ so that
$F_J^-$ and $F_J^+$ involve only past ($t_j-t_p\leq 0$) and
future ($t_j-t_{p+1}\geq 0$) flow times, respectively.

Applying Lemma \ref{flow:lem:directional} at time $\Delta$ together
with its product derivative bounds on $N^uG^0$ and $N^s$
gives the corresponding estimate, with $D=t_m-t_1\leq (m-1)\Delta$
(for $m$ ordered times). Arguing as in the proof of
Lemma \ref{nil:lem:gap}, we obtain
\begin{align}
\bigl|\cum(f_1\circ g_{t_1},\ldots,f_m\circ g_{t_m})\bigr|
&\leq C^m(1+m)^{2r_0}(1+D)^P e^{-c_0\Delta}
\prod_{j=1}^m\norm{f_j}_{C^{r_0}}
\sum_{\pi\in\mathcal P_m} (|\pi|-1)!\,|\pi| \nonumber\\
&\leq C_1^m m!\,e^{-c_1\Delta}\prod_{j=1}^m\norm{f_j}_{C^{r_0}}.
\end{align}
The general $C^{r_0}$ case follows by approximation by $C^\infty$ functions, 
as in the proof of Lemma \ref{nil:lem:gap}. 
This completes the proof. 
\end{proof}

For $v\in\R^d$, put $f_v=\langle v,\varphi\rangle$ and $Y_T(v)=S_Tf_v$.
Both depend linearly on $v$, and $Y_T(v)$ is real and centered.
Use the coefficient definitions of \S \ref{common:coefficients} with
$\mathbb T=\R$, Lebesgue measure, and $R_t=g_t$. In particular,
\[
 R_{b,r}(w)=\int_{(-\infty,0]^r}
 \cum(b,f_w\circ g_{s_1},\ldots,f_w\circ g_{s_r})\,\rd s.
\]
Including or excluding the endpoint zero does not change this integral.

\begin{proposition}[Integrated and endpoint cumulants]
\label{flow:prop:cumulants}
Let $a,b\in C^\infty(M,\C)$ and
$Y_T(v)=S_Tf_v$, where $f_v=v\cdot\varphi$.
The integrals defining $\Gamma_n$, $B_n$,
$L_{a,n}$, and $R_{b,n}$ converge absolutely.

There exists $C>0$ such that, uniformly for
$|v|=1$, $T\ge1$, and $n\ge2$,
\[
|\cum(Y_T(v)^{[n]})|
\leq TC^n(n!)^3.
\]
Moreover, there exist constants $C_a,C_b>0$
such that, for every $n\ge0$,
\begin{align}
|\cum(a,Y_T(v)^{[n]})|
&\leq C_aC^n(n!)^3,\\
|\cum(b\circ g_T,Y_T(v)^{[n]})|
&\leq C_bC^n(n!)^3.
\end{align}
For each fixed $n$, we have
\begin{align}
\cum(Y_T(v)^{[n]})
&=T\Gamma_n(v)+B_n(v)+O_n(e^{-c_nT}),\\
\cum(a,Y_T(v)^{[n]})
&=L_{a,n}(v)+O_{n,a}(e^{-c_nT}),\\
\cum(b\circ g_T,Y_T(v)^{[n]})
&=R_{b,n}(v)+O_{n,b}(e^{-c_nT}),
\end{align}
where the first formula holds for $n\ge2$
and the endpoint formulas for $n\ge1$.

The cumulant involving both endpoints satisfies
\[
|\cum(a,b\circ g_T,Y_T(v)^{[n]})|
\leq C_{a,b}C^n(n+2)!T^n e^{-cT/(n+1)},
\quad n\ge0.
\]
In particular, $\Gamma_2(v)=v^{\mathsf T}\Sigma v$.
All constants are uniform for $|v|\leq 1$.
\end{proposition}

\begin{proof}
Use the arguments of Lemmas \ref{nil:lem:cumsums}
and \ref{nil:lem:limits}, replacing counting measure by Lebesgue
measure and their largest-gap input by Lemma \ref{flow:lem:gap}.
The required changes are the following. First, the gap integral is
\[
\int_{[0,\infty)^q}e^{-c\max_j u_j}\,\rd u
=q\int_0^\infty t^{q-1}e^{-ct}\,\rd t=q!c^{-q},\quad q\geq1.
\]
Indeed, the sublevel set $\{u\geq0:\max_j u_j\leq t\}$ has volume $t^q$.
There are at most $n!$ time orderings; the bulk integral has one
free translation of length at most $T$, whereas an endpoint fixes
that translation. These facts give the three factorial bounds.

Second, the admissible translations of a lag configuration form an
interval of length $(T-\ell(s))_+$. Multilinearity and stationarity give
\[
\cum(Y_T(v)^{[n]})=\int_{\R^{n-1}}(T-\ell(s))_+c_n(v;s)\,\rd s.
\]
The gap integral above and the tail argument of
Lemma \ref{nil:lem:limits} give absolute convergence of the
coefficient integrals and, for each fixed $n\geq2$,
\begin{align}
\cum(Y_T(v)^{[n]})-T\Gamma_n(v)-B_n(v)
&=
\int_{\ell(s)\geq T}(\ell(s)-T)c_n(v;s)\,\rd s
\\
&=O_n(e^{-c_nT}).
\end{align}
The same tail estimates give the initial and terminal endpoint
limits from the finite domains $[0,T]^n$ and $[-T,0]^n$,
respectively.

With both endpoints present, the largest gap is at least
$T/(n+1)$. Integrating Lemma \ref{flow:lem:gap} over $[0,T]^n$
gives the stated bound; the case $n=0$ follows from exponential
mixing. 

Finally, since $\mu(Y_T(v))=0$, Green--Kubo formula shows that 
\[
v^{\mathsf T}\Sigma v
=
\lim_{T\to\infty}\frac1T
\mu\left((v\cdot S_T\varphi)^2\right)
=\lim_{T\to\infty}\frac{1}{T}\cum(Y_T(v)^{[2]})=
\Gamma_2(v).
\] 
\end{proof}

\subsection{Central expansion in discrete time}\label{nil:sec:central}

In this subsection, we use the preceding cumulant estimates to
prove the discrete time characteristic function expansion with
a uniform remainder bound on a growing ball of rescaled frequencies.
We first approximate the characteristic function using a finite
cumulant expansion whose truncation order increases with $n$,
and then extract the terms through the prescribed Edgeworth order $J$.

The moment--cumulant relation is the finite combinatorial identity
\[
 \mu\!\left(\prod_{j=1}^r Z_j\right)
 =\sum_{\pi\in\mathcal P_r}\prod_{B\in\pi}\cum(Z_j:j\in B).
\]
Its use at increasing but finite orders does not require a convergent
cumulant generating series. This is the distinction used in
Propositions \ref{nil:prop:central} and \ref{flow:prop:central}.

\begin{proposition}[Central characteristic functions]\label{nil:prop:central}
Let $a,b\in C^\infty(M,\C)$. 
For every integer $J\ge0$, there exist constants $c,c_1,C_{J,a,b}>0$ such that, 
for $n\ge1$ and $|u|\leq c_1n^{1/10}$,
\begin{align}\label{nil:eq:central}
\Phi_n^{a,b}(u/\sqrt n)
=e^{-u^{\mathsf T}\Sigma u/2}\sum_{j=0}^J n^{-j/2}P_j(iu)+\mathcal R_{J,n}(u),
\end{align}
where
\[
|\mathcal R_{J,n}(u)|
\leq C_{J,a,b}n^{-(J+1)/2}(1+|u|^{3J+3})e^{-c|u|^2}+C_{J,a,b}e^{-cn^{1/5}}.
\]
\end{proposition}

\begin{proof}
Write $u=sv$, $s\in\R$, $|v|=1$, and set
\[
 X=\frac{S_nf_v}{\sqrt n},\quad f_v=v\cdot\varphi.
\]
Then $X$ is real and centered. 
It suffices to prove the estimate uniformly for $|v|=1$
and $|s|\leq c_1n^{1/10}$ when $n$ is sufficiently large
depending on $J,a,b$. The remaining values of $n$ are
covered by enlarging $C_{J,a,b}$.

Choose $m=\lfloor\eta n^{1/5}\rfloor$, with a fixed sufficiently
small $\eta>0$, and put
\[
 G_m(z)=\sum_{r=2}^{2m}\frac{\cum(X^{[r]})}{r!}z^r.
\]
In particular, $G_m$ has no constant or linear term. On
$|z|=\sqrt m$, Lemma \ref{nil:lem:cumsums} bounds its order-$r$
term by $M_r=nC^r(r!)^2(m/n)^{r/2}$. 
These are positive majorants; no ratio of actual cumulants
is required. We have $M_2=O(m)$ and
\begin{align}\label{radius convergence}
\frac{M_{r+1}}{M_r}
=C(r+1)^2\sqrt{\frac mn}
\leq4C\eta^{5/2}<\frac14,\quad 2\leq r<2m.
\end{align}
The maximum principle gives 
\begin{align}\label{nil:prop:central-(0)}
\sup_{|z|\leq \sqrt m}|G_m(z)|= \sup_{|z|=\sqrt m}|G_m(z)|\leq C_0m.
\end{align}

Recall the formal moment--cumulant identity
(see \cite[proof of Lemma 2.8]{DJS})
\[
\sum_{k=0}^{\infty}\frac{\mu(X^k)}{k!}z^k
=\exp\left(\sum_{r=1}^{\infty}\frac{\cum(X^{[r]})}{r!}z^r\right).
\]
Since $\mu(X)=0$ and $G_m$ collects the cumulant terms of order $2$ through $2m$, we have
\[
e^{G_m(z)}\equiv \sum_{k=0}^{2m}\frac{\mu(X^k)}{k!}z^k \pmod{z^{2m+1}}.
\]
In particular, on $|z|=\sqrt m$, Cauchy's coefficient estimate gives
\[
\frac{|\mu(X^{2m})|}{(2m)!}
\leq m^{-m}e^{C_0m}.
\]
For $s\in\R$, truncating the Taylor series of $e^{isX}$ gives 
\[
\left|e^{isX}-\sum_{k=0}^{2m-1}\frac{(isX)^k}{k!}\right|
\leq \frac{|sX|^{2m}}{(2m)!}.
\]
Consequently, for $|s|\leq b_0\sqrt m$, with $b_0>0$ sufficiently small, there exists $c_0>0$ such that
\begin{align}\label{nil:prop:central-(1)}
\mu\left(\left|e^{isX}-\sum_{k=0}^{2m-1}\frac{(isX)^k}{k!}\right|\right)
\leq e^{-c_0m}.
\end{align}
Since $a,b\in C^\infty(M)$ are bounded,
the weighted Taylor remainder is bounded by $C_{a,b}e^{-c_0m}$.

Define
\begin{align}
A_m(z)&:=\sum_{r=0}^{2m}\frac{\cum(a,X^{[r]})}{r!}z^r,\\
D_m(z)&:=\sum_{r=0}^{2m}\frac{\cum(b\circ \mathcal T^n,X^{[r]})}{r!}z^r,\\
C_m(z)&:=\sum_{r=0}^{2m}\frac{\cum(a,b\circ \mathcal T^n,X^{[r]})}{r!}z^r.
\end{align}
For $r=0$, the constant terms in $A_m(z)$ and $D_m(z)$ 
are $\mu(a)$ and $\mu(b)$, respectively, while
$C_m(0)=\cum(a,b\circ\mathcal T^n)$.

To identify the weighted coefficients, use two auxiliary formal
variables $\alpha,\beta$ and set
\[
 K(\alpha,\beta,z)
 :=\log\mu\!\left(e^{\alpha a+\beta(b\circ\mathcal T^n)+zX}\right).
\]
The formal logarithm is well defined because the constant coefficient is one. 
Since $\mu(X)=0$, expanding $K$ in the variables $\alpha,\beta$ gives
\begin{align}
K(\alpha,\beta,z)
&\equiv K(0,0,z)
+\alpha\left.\frac{\partial K}{\partial\alpha}\right|_{\alpha=\beta=0}
+\beta\left.\frac{\partial K}{\partial\beta}\right|_{\alpha=\beta=0}
+\alpha\beta
\left.\frac{\partial^2K}{\partial\alpha\partial\beta}
\right|_{\alpha=\beta=0}\\
&\equiv G_m(z)+\alpha A_m(z)+\beta D_m(z)
+\alpha\beta C_m(z)
\pmod{\alpha^2,\beta^2,z^{2m+1}}.
\end{align}
Taking the coefficient of $\alpha\beta$ after exponentiation gives
\begin{align}\label{nil:prop:central-(2)}
 \mu(a(b\circ\mathcal T^n)e^{zX})
 \equiv e^{G_m(z)}\left(A_m(z)D_m(z)+C_m(z)\right)
 \pmod{z^{2m+1}}.
\end{align}
Thus, only finite Taylor coefficients are compared; no convergence
of an infinite cumulant series is used.
By Lemma \ref{nil:lem:cumsums}, for $|z|=\sqrt m$,
the order-$r$ terms in $A_m$ and $D_m$ are bounded by
\[
C_{a,b}C^r(r!)^2\left(\frac mn\right)^{r/2}.
\]
Combining this with \eqref{radius convergence}, we obtain 
\[
\sup_{|z|=\sqrt m}\left(|A_m(z)|+|D_m(z)|\right)\leq C_{a,b}.
\]
For the term $C_m(z)$, Lemma \ref{nil:lem:cumsums} and $m=\lfloor\eta n^{1/5}\rfloor$ give
\begin{align}
|C_m(z)|&\leq C_{a,b}\sum_{r=0}^{2m}C^{r+2}(r+1)(r+2)
(mn)^{r/2}e^{-cn/(r+1)}\nonumber \\
&\leq \exp\left(C_1m\log(n+2)-\frac{cn}{2m+1}\right)
\leq e^{-c_2n^{4/5}}.\label{nil:prop:central-(3)}
\end{align}

Set $H_m(z)=e^{G_m(z)}(A_m(z)D_m(z)+C_m(z))$.
This is an entire function, since all four input functions are polynomials.
For all sufficiently large $n$ (depending on $a,b$),
$\displaystyle \sup_{|z|=\sqrt m}|H_m(z)|\leq e^{C_2m}$, and
\eqref{nil:prop:central-(2)} gives
\[
[z^k]H_m(z)=\frac{\mu(a(b\circ\mathcal T^n)X^k)}{k!}, \quad 0\leq k\le2m.
\]
Here we write $[z^k]$ for the coefficient of $z^k$ in a formal power series. 
For $|s|\leq b_0\sqrt m$, Cauchy's estimate bounds the tail by
\begin{align}
\left|H_m(is)
-\sum_{k=0}^{2m-1}
\frac{\mu(a(b\circ\mathcal T^n)X^k)}{k!}(is)^k
\right|
\leq e^{C_2m}
\sum_{k=2m}^{\infty}
\left(\frac{|s|}{\sqrt m}\right)^k
\leq \frac{e^{C_2m}b_0^{2m}}{1-b_0}
\leq e^{-c_1m}.
\end{align}
Here $b_0$ has been decreased if necessary. Thus
\eqref{nil:prop:central-(1)} gives
$\mu(a(b\circ\mathcal T^n)e^{isX})=H_m(is)+O_{a,b}(e^{-cm})$.
By \eqref{nil:prop:central-(0)} and \eqref{nil:prop:central-(3)}, we obtain 
\[
\sup_{|z|\le\sqrt m}|e^{G_m(z)}C_m(z)|\leq e^{-cm}.
\]
Thus, uniformly for $|s|\leq b_0\sqrt m$, we have 
\begin{align}\label{nil:prop:central-(4)}
\mu(a(b\circ\mathcal T^n)e^{isX})=e^{G_m(is)}A_m(is)D_m(is)+O_{a,b}(e^{-cm}).
\end{align}

Fix $J\ge0$, and put $\varepsilon=n^{-1/2}$ and $w=isv$.
Following the formal identity \eqref{common:formal}, define
\begin{align}
E(t,w) &=\sum_{r=3}^{J+2}\frac{t^{r-2}}{r!}\Gamma_r(w)
+\sum_{r=2}^{J}\frac{t^r}{r!}B_r(w),\\
A(t,w) &=\sum_{r=0}^{J}\frac{t^r}{r!}L_{a,r}(w), \quad
D(t,w)=\sum_{r=0}^{J}\frac{t^r}{r!}R_{b,r}(w).
\end{align}
These are finite polynomials in $t$, with $E(0,w)=0$,
$A(0,w)=\mu(a)$ and $D(0,w)=\mu(b)$. 

At $|z|=|s|$, the majorants for the bulk and endpoint
terms used above are
\[
M_r^{\mathrm{bulk}}(s)
=nC^r(r!)^2(\varepsilon|s|)^r,
\quad  2\leq r\leq2m,
\]
and
\[
M_r^{\mathrm{end}}(s)
=C_{a,b}C^r(r!)^2(\varepsilon|s|)^r,
\quad  1\leq r\leq2m.
\]
For either family, throughout its range,
\[
M_{r+1}(s)
\leq C(r+1)^2\varepsilon|s|M_r(s)
\leq \frac14 M_r(s),
\]
by \eqref{radius convergence}, since
$|s|\leq b_0\sqrt m$ and $b_0\leq1$.
This inequality also holds at $s=0$.
Summing from the first discarded order gives 
\begin{align}
\sum_{r=J+3}^{2m}\left|\frac{\cum(X^{[r]})}{r!}(is)^r\right|
&\leq C_{J,a,b}\varepsilon^{J+1}|s|^{J+3},\\
\sum_{r=J+1}^{2m}\frac{|s|^r}{r!}
\left(|\cum(a,X^{[r]})|+|\cum(b\circ\mathcal T^n,X^{[r]})|\right)
&\leq C_{J,a,b}\varepsilon^{J+1}|s|^{J+1}.
\end{align}
For the remaining finitely many orders, apply
Lemma \ref{nil:lem:limits} to the real unit vector $v$. 
Multiply each order-$r$ identity by
$\varepsilon^r(is)^r/r!$.
By complex multilinearity of cumulants and the
homogeneity of the coefficient polynomials, with
$w=isv$, we obtain 
\begin{align}
\frac{\cum(X^{[r]})}{r!}(is)^r
&=\frac{\varepsilon^{r-2}}{r!}\Gamma_r(w)
+\frac{\varepsilon^r}{r!}B_r(w)
+O_r\left((\varepsilon|s|)^r e^{-c_rn}\right),
\quad 2\leq r\leq J+2,\\
\frac{\cum(a,X^{[r]})}{r!}(is)^r
&=\frac{\varepsilon^r}{r!}L_{a,r}(w)
+O_{r,a}\left((\varepsilon|s|)^r e^{-c_rn}\right),
\quad 1\leq r\leq J,\\
\frac{\cum(b\circ\mathcal T^n,X^{[r]})}{r!}(is)^r
&=\frac{\varepsilon^r}{r!}R_{b,r}(w)
+O_{r,b}\left((\varepsilon|s|)^r e^{-c_rn}\right),
\quad 1\leq r\leq J.
\end{align}
Since $\varepsilon|s|\le1$, the remaining correction terms with $r>J$ satisfy 
\[
\sum_{\substack{2\leq r\leq J+2\\ r>J}}\frac{\varepsilon^r}{r!}|B_r(w)|
\leq C_{J,a,b}\varepsilon^{J+1}(1+|s|^{J+1}).
\]

Using $\Gamma_2(w)=-s^2v^{\mathsf T}\Sigma v$,
we therefore obtain
\begin{align}
G_m(is)&=-\frac{s^2}{2}v^{\mathsf T}\Sigma v
+E(\varepsilon,w)+\mathcal E_G,\\
A_m(is)&=A(\varepsilon,w)+\mathcal E_A, \quad 
D_m(is)=D(\varepsilon,w)+\mathcal E_D,
\end{align}
where
\begin{align}
|\mathcal E_G|&\leq C_{J,a,b}\varepsilon^{J+1}(1+|s|^{J+3})+C_{J,a,b}e^{-cm},\\
|\mathcal E_A|+|\mathcal E_D|&\leq C_{J,a,b}\varepsilon^{J+1}(1+|s|^{J+1})+C_{J,a,b}e^{-cm}.
\end{align}
Truncating $G_m(is)$ at order $2$ yields 
\[
\left|G_m(is)+\frac{s^2}{2}v^{\mathsf T}\Sigma v\right|
\leq C(\varepsilon|s|^3+\varepsilon^2|s|^2).
\]
By setting $\lambda_*=\lambda_{\min}(\Sigma)>0$, 
for any $|v|=1$, we have $v^{\mathsf T}\Sigma v\ge\lambda_*$.
Then,
\begin{align}\label{nil:prop:central-(5)}
\Re G_m(is)
\leq -\frac{\lambda_*}{2}s^2
+C(\varepsilon|s|^3+\varepsilon^2|s|^2)
=-\left(\frac{\lambda_*}{2}-C\varepsilon|s|-C\varepsilon^2\right)s^2
\leq -\frac{\lambda_*}{4}s^2,
\end{align}
where the last inequality follows from $\varepsilon|s|=O(n^{-2/5})$ 
and $\varepsilon^2=n^{-1}$ for sufficiently large $n$.

Similarly, by the definition of $E$ and $t|s|\le\varepsilon|s|\le1$, we have
\[
|E(t,w)|\leq C_J(t|s|^3+t^2|s|^2), \quad 0\leq t\le\varepsilon.
\]
Consequently, using $v^{\mathsf T}\Sigma v\ge\lambda_*>0$, we obtain
\begin{align}\label{nil:prop:central-(6)}
-\frac{s^2}{2}v^{\mathsf T}\Sigma v+\Re E(t,w)
\leq-\frac{\lambda_*}{2}s^2 +C_J(t|s|^3+t^2|s|^2)
\leq-\frac{\lambda_*}{4}s^2,
\end{align}
uniformly for $0\leq t\le\varepsilon$ and all sufficiently large $n$.

By the definition of $\Phi_n^{a,b}$ and \eqref{nil:prop:central-(4)}, we have 
\begin{align}
\Phi_n^{a,b}\left(\frac{sv}{\sqrt n}\right)
=\mu\left(a(b\circ\mathcal T^n)e^{isX}\right)
=e^{G_m(is)}A_m(is)D_m(is)+O_{a,b}(e^{-cm}).
\end{align}
Through \eqref{nil:prop:central-(5)} and \eqref{nil:prop:central-(6)}, 
the identity $\displaystyle e^z-e^{z'}=(z-z')\int_0^1e^{(1-t)z'+tz}\,\rd t$ implies
\[
|e^{G_m(is)}-e^{-s^2v^{\mathsf T}\Sigma v/2+E(\varepsilon,w)}|
\leq e^{-cs^2}|\mathcal E_G|.
\]
By the uniform bounds on $A_m(is)$, $D_m(is)$,
and $A(\varepsilon,w)$, together with
the preceding bounds on $\mathcal E_G,\mathcal E_A,\mathcal E_D$, we obtain
\begin{align}
&\left|e^{G_m(is)}A_m(is)D_m(is)
-e^{-s^2v^{\mathsf T}\Sigma v/2+E(\varepsilon,w)}
A(\varepsilon,w)D(\varepsilon,w)\right|\\
\leq &  \left|e^{G_m(is)}
-e^{-s^2v^{\mathsf T}\Sigma v/2+E(\varepsilon,w)}\right||A_m(is)D_m(is)|\\
&\quad\quad+e^{-s^2v^{\mathsf T}\Sigma v/2+\Re E(\varepsilon,w)}
\left(|\mathcal E_A|\,|D_m(is)|+|A(\varepsilon,w)|\,|\mathcal E_D|\right)\\
\leq & C_{J,a,b}e^{-cs^2}
\left(|\mathcal E_G|+|\mathcal E_A|+|\mathcal E_D|\right)\\
\leq & C_{J,a,b}\varepsilon^{J+1}
(1+|s|^{J+3})e^{-cs^2}+C_{J,a,b}e^{-cm}.
\end{align}
Consequently, setting $F(t,w)=e^{E(t,w)}A(t,w)D(t,w)$, we obtain
\begin{align}\label{nil:prop:central-(7)}
\Phi_n^{a,b}\left(\frac{sv}{\sqrt n}\right)
=e^{-s^2v^{\mathsf T}\Sigma v/2}F(\varepsilon,w)
+O_{J,a,b}\!\left(
\varepsilon^{J+1}(1+|s|^{J+3})e^{-cs^2}
\right)
+O_{J,a,b}(e^{-cm}).
\end{align}

By \eqref{common:formal}, the definitions of $E,A,D$
preserve the coefficients of degrees at most $J$ in $t$. Thus, 
\[
[t^j]F(t,w)=P_j(w), \quad 0\leq j\leq J.
\]
For $0\leq t\le\varepsilon$, we have $t|s|\le\varepsilon|s|\le1$. Thus, 
\begin{align}
|\partial_t^kE(t,w)|
&\leq C_{J,a,b}(1+|s|^{k+2}),
\quad 1\leq k\leq J+1,\\
|\partial_t^kA(t,w)|
+|\partial_t^kD(t,w)|
&\leq C_{J,a,b}(1+|s|^k),
\quad 0\leq k\leq J+1.
\end{align}
By the chain rule, each term in
$\partial_t^kF$ involving $p$ derivatives of $E$
is uniformly bounded by $C_{J,a,b}(1+|s|^{k+2p})e^{\Re E(t,w)}$.
Since $p\leq k$, we have 
\[
|\partial_t^{J+1}F(t,w)|
\leq C_{J,a,b}(1+|s|^{3J+3})e^{\Re E(t,w)}.
\]
By a Taylor expansion with integral remainder
and the estimate \eqref{nil:prop:central-(6)}, we obtain 
\begin{align}
e^{-s^2v^{\mathsf T}\Sigma v/2}
\left|F(\varepsilon,w)
-\sum_{j=0}^{J}\varepsilon^jP_j(w)\right|
&\leq 
\frac{e^{-s^2v^{\mathsf T}\Sigma v/2}}{J!}
\int_0^\varepsilon
(\varepsilon-t)^J
|\partial_t^{J+1}F(t,w)|\,\rd t\\
&\leq C_{J,a,b}\varepsilon^{J+1}
(1+|s|^{3J+3})e^{-\frac{\lambda_*}{4}s^2}.
\end{align}
Combining this with \eqref{nil:prop:central-(7)} proves
\eqref{nil:eq:central} and its remainder bound, since
$e^{-cm}\leq Ce^{-c'n^{1/5}}$ and $J+3\leq3J+3$.
Choose $c_1>0$ so that $|s|\leq c_1n^{1/10}$ lies in the working interval.
This completes the proof. 
\end{proof}

\subsection{Central expansion for flows}\label{flow:sec:central} 

In this subsection, we prove the central characteristic-function
expansion for flows using the continuous-time cumulant bounds
and asymptotics established above.
The proof follows the argument of Proposition \ref{nil:prop:central};
we specify the corresponding coefficients and verify the endpoint
estimate needed to control the remainder.

Recall that the weighted characteristic function satisfies 
\[
 \Phi_T^{a,b}(\theta)=\int_M a(x)b(g_Tx)e^{i\langle\theta,S_T\varphi(x)\rangle}\,d\mu(x).
\]
The formal polynomials $P_j$ are defined by \eqref{common:formal}; they are evaluated at $i\xi$ in the characteristic-function expansion.

\begin{proposition}[Central characteristic functions]\label{flow:prop:central}
Let $a,b\in C^\infty(M,\C)$. 
For every integer $N\ge0$, there exist constants $c,c_1,C_{N,a,b}>0$ such that, 
uniformly for $T\ge1$ and $|\xi|\leq c_1T^{1/10}$, 
\begin{align}\label{flow:eq:central}
\Phi_T^{a,b}\left(\frac{\xi}{\sqrt T}\right)
&=e^{-\xi^{\mathsf T}\Sigma\xi/2} \sum_{j=0}^N T^{-j/2}P_j(i\xi)
+\mathcal R_{T,N}(\xi),
\end{align}
where
\[
|\mathcal R_{T,N}(\xi)|
\leq C_{N,a,b}T^{-(N+1)/2}(1+|\xi|^{3N+3})e^{-c|\xi|^2}+C_{N,a,b}e^{-cT^{1/5}}.
\]
\end{proposition}

\begin{proof}
The proof follows that of Proposition \ref{nil:prop:central},
with the discrete-time cumulant estimates replaced by Proposition \ref{flow:prop:cumulants}.
We record the key estimates.

We write $\xi=sv$, where $s\in\R$ and $|v|=1$, and set $Z=Y_T(v)/\sqrt T$. 
Choose $\eta>0$ sufficiently small.
Fix $T_N\geq1$ sufficiently large that, for every
$T\geq T_N$, $m=\lfloor\eta T^{1/5}\rfloor$ satisfies 
\[
2m\geq N+3, \quad m\geq \frac{\eta}{2}T^{1/5}.
\]
We first prove the estimate for $T\geq T_N$. Define 
\[
G_m(z)=\sum_{r=2}^{2m}\frac{\cum(Z^{[r]})}{r!}z^r.
\]
By Proposition \ref{flow:prop:cumulants},
the ratio of consecutive majorants on $|z|=\sqrt m$ is bounded by
\[
C(2m)^2\sqrt{\frac mT} \leq 4C\eta^{5/2}<\frac{1}{4}.
\]
Consequently, we obtain 
\[
\sup_{|z|\le\sqrt m}|G_m(z)|\leq C_0m.
\]

Define the endpoint cumulant polynomials 
$A_m,D_m,C_m$ as in Proposition \ref{nil:prop:central},
replacing $X$ by $Z$ and $b\circ\mathcal T^n$ by $b\circ g_T$.
The one-endpoint and two-endpoint bounds give
\begin{align}
\sup_{|z|\le\sqrt m}(|A_m(z)|+|D_m(z)|) &\leq C_{a,b},\\
\sup_{|z|\le\sqrt m}|C_m(z)|
&\leq C_{a,b}\exp\left(C_1m\log(T+2)-\frac{cT}{2m+1}\right).
\end{align}
As in the proof of Proposition \ref{nil:prop:central}, 
the formal moment--cumulant identity, the Taylor remainder estimate, 
and Cauchy's coefficient estimate yield
\[
\mu(a(b\circ g_T)e^{isZ})=e^{G_m(is)}A_m(is)D_m(is)+O_{a,b}(e^{-cm}), 
\]
uniformly for $|s|\leq b_0\sqrt m$.

Now set $\varepsilon=T^{-1/2}$ and $w=isv$.
By Proposition \ref{flow:prop:cumulants} and 
the preceding ratio bound, the higher-order cumulant tails satisfy
\begin{align}
&\sum_{r=N+3}^{2m}\frac{|s|^r}{r!}|\cum(Z^{[r]})|
+\sum_{r=N+1}^{2m}\frac{|s|^r}{r!}
\left(|\cum(a,Z^{[r]})|+|\cum(b\circ g_T,Z^{[r]})|\right)\\
&\quad\leq C_{N,a,b}\varepsilon^{N+1}(1+|s|^{N+3}). 
\end{align}
For the retained orders, apply the cumulant limits in
Proposition \ref{flow:prop:cumulants} to the real unit
vector $v$, and multiply each order-$r$ identity by
$\varepsilon^r(is)^r/r!$.
Complex multilinearity gives the coefficients
$\Gamma_r(w),B_r(w),L_{a,r}(w),R_{b,r}(w)$, with
$w=isv$, and errors bounded by
$C_{r,a,b}(\varepsilon|s|)^r e^{-c_rT}$. 

Define $E(t,w),A(t,w),D(t,w)$ as in the proof of Proposition \ref{nil:prop:central},
using the continuous-time coefficients, 
and set $F(t,w)=e^{E(t,w)}A(t,w)D(t,w)$. 
Along the lines of \eqref{nil:prop:central-(7)}, 
the preceding estimates, together with the two-endpoint remainder bound, give
\begin{align}
\Phi_T^{a,b}\left(\frac{sv}{\sqrt T}\right)
=e^{-s^2v^{\mathsf T}\Sigma v/2}F(\varepsilon,w)
+O_{N,a,b}\left(\varepsilon^{N+1}(1+|s|^{N+3})e^{-cs^2}\right)
+O_{a,b}(e^{-cm}). 
\end{align}
Finally, by \eqref{common:formal}, we also have 
\[
[t^j]F(t,w)=P_j(w),\quad 0\leq j\leq N.
\]
The derivative estimates and Taylor's theorem give
\begin{align}
e^{-s^2v^{\mathsf T}\Sigma v/2}
\left|F(\varepsilon,w)-\sum_{j=0}^{N}\varepsilon^jP_j(w)\right|
\leq C_{N,a,b}\varepsilon^{N+1}(1+|s|^{3N+3})e^{-cs^2}.
\end{align}
Choose $0<c_1\leq b_0\sqrt{\eta/2}$.
For $T\geq T_N$, we have
\[
|s|\leq c_1T^{1/10}
\leq b_0\sqrt{\eta/2}\,T^{1/10}
\leq b_0\sqrt m.
\]
The preceding estimates therefore give the desired expansion.
Enlarging $C_{N,a,b}$ covers the remaining compact range
$1\leq T\leq T_N$ and $|\xi|\leq c_1T^{1/10}$.
This completes the proof. 
\end{proof}

\section{Intermediate-frequency estimates}\label{sec:intermediate} 

This section completes the common probabilistic part of the proof.
The argument uses directional exponential mixing and the central
expansions from \S \ref{sec:central-estimates}. It is independent
of the regularization and cohomological arguments in the next two sections.
Propositions \ref{nil:prop:blocks} and \ref{flow:prop:blocking}
give decay of any prescribed polynomial order $M_0>0$ in the observation length on
\[
 A_{M_0}\sqrt{\log L/L}\leq |\theta|\leq c_{M_0}/\log L.
\]
This interval joins the cutoff used for the central expansion in Fourier
inversion to the range where the later twisted bound is effective.

The block length is comparable to $|\theta|^{-2}$, so the order-zero
central expansion gives a fixed contraction on each isolated block.
Directional exponential mixing separates logarithmically many blocks across
logarithmic gaps. The phase on those gaps is retained by a finite Taylor
expansion: a term of degree $p$ occupies at most $p$ gaps, leaving enough
isolated blocks to contract. Thus, no part of the original characteristic
function is discarded. 

\subsection{Discrete-time blocks}

\begin{proposition}[Intermediate frequencies]
\label{nil:prop:blocks}
Let $a,b\in C^\infty(M,\C)$.
For every $M_0>0$, there exist constants
$A_{M_0},c_{M_0},C_{M_0,a,b}>0$ such that, for $n\ge2$,
\begin{align}\label{nil:eq:blocks}
|\Phi_n^{a,b}(\theta)|
\leq C_{M_0,a,b}n^{-M_0}
\quad\text{whenever}\quad
A_{M_0}\sqrt{\frac{\log n}{n}}
\le|\theta|\le\frac{c_{M_0}}{\log n}.
\end{align}
The estimate holds for both nilmanifold
automorphisms and homogeneous time-one maps
under the assumptions of \S \ref{nil:sec:cumulants}.
\end{proposition}

\begin{proof}
The parameters $K_{M_0}$ and $B_{M_0}$ chosen below depend
on $M_0$, whereas $L_0,\tau,r_0,P$ are independent of $M_0$. 
All estimates are uniform in the unit direction $v$.

\smallskip\noindent
\textbf{Step 1. Contraction on one block.}
Write $\theta=qv$, where $q=|\theta|>0$ and $v=\theta/q$.
Fix $L_0>0$ and set $\ell=\lceil L_0/q^2\rceil$, so that
$L_0\leq q^2\ell<L_0+q^2$. Write $\lambda_*=\lambda_{\min}(\Sigma)>0$.

Applying Proposition \ref{nil:prop:central} with $J=0$ and $a=b=1$,
we obtain uniformly for $|v|=1$ and sufficiently small $|q|$ that
\[
\mu(e^{iqS_\ell f_v})
=e^{-q^2\ell v^{\mathsf T}\Sigma v/2}+O_{L_0}(\ell^{-1/2})+O_{L_0}(e^{-c\ell^{1/5}}).
\]
Since $q^2\ell\geq L_0$ and $\Sigma$ is positive definite,
by choosing $L_0$ sufficiently large, we obtain
\begin{align}\label{nil:eq:block-contraction}
|\mu(e^{iqS_\ell f_v})|
\leq e^{-\lambda_*L_0/2}+C_{L_0}\ell^{-1/2}+Ce^{-c\ell^{1/5}}
\leq \tau<1.
\end{align}

\smallskip\noindent
\textbf{Step 2. Choice of blocks and gaps.}
Choose
\[
k=\lceil K_{M_0}\log n\rceil,\quad
\Delta=\lceil B_{M_0}\log n\rceil,\quad
p_0=\lfloor k/4\rfloor,
\]
where $K_{M_0},B_{M_0}>0$ will be fixed below.
We place $k$ blocks of length $\ell$,
separated by gaps of length $\Delta$,
with an additional gap of the same length at each endpoint.
The condition
\begin{align}\label{nil:prop:blocks-(00)}
k\ell+(k+1)\Delta\leq n
\end{align}
will be ensured by the lower bound on $q$
and a sufficiently large choice of $A_{M_0}$.
The unused terminal segment is included
in the final factor together with
$b\circ\mathcal T^n$.

Let $\mathcal G$ denote the set of all $D=(k+1)\Delta$ gap positions
and put $\mathcal B=\{0,\ldots,n-1\}\setminus\mathcal G$.
The sets $\mathcal G,\mathcal B$ partition all observation times; set
\[
W=\sum_{j\in\mathcal G}f_v\circ\mathcal T^j, \quad
S_nf_v-W=\sum_{j\in\mathcal B}f_v\circ\mathcal T^j.
\]
Since $\|W\|_\infty\leq CD$, Taylor's theorem gives
\[
e^{iqW}
=\sum_{p=0}^{p_0}\frac{(iq)^p}{p!}\sum_{(j_1,\ldots,j_p)\in\mathcal G^p}
\prod_{h=1}^p(f_v\circ\mathcal T^{j_h})+\mathcal E,
\]
where the empty product equals $1$ and
\[
|\mathcal E|
\leq \frac{(CqD)^{p_0+1}}{(p_0+1)!}
\leq \left(\frac{CqD}{p_0+1}\right)^{p_0+1}.
\]

For $0\leq p\leq p_0$ and $(j_1,\ldots,j_p)\in\mathcal G^p$,
at most $p$ gaps contain an inserted time.
Cut at every gap containing none of the indices
$j_1,\ldots,j_p$ and set 
\[
H:=a(b\circ\mathcal T^n)
\exp\left(iq\sum_{j\in\mathcal B}
f_v\circ\mathcal T^j\right)\prod_{h=1}^p(f_v\circ\mathcal T^{j_h}).
\]
By the definition of $\Phi_n^{a,b}$, we therefore have
\begin{align}\label{nil:prop:blocks-(0)}
\Phi_n^{a,b}(qv)
=\sum_{p=0}^{p_0}\frac{(iq)^p}{p!}\sum_{(j_1,\ldots,j_p)\in\mathcal G^p}
\mu(H)+\mathcal E_{n,p_0},\quad
|\mathcal E_{n,p_0}| \leq C_{a,b}
\left(\frac{CqD}{p_0+1}\right)^{p_0+1}.
\end{align}
Let $I_1,\ldots,I_\nu$ be disjoint successive intervals containing
the clusters of retained and inserted observation times after these cuts,
with the endpoints $0,n$ assigned to the first and last clusters.
Thus, every retained or inserted factor belongs to exactly one cluster.
For $1\leq i\leq\nu$, define
\[
H_i:=\chi_i
\exp\left(iq\sum_{j\in I_i\cap\mathcal B}f_v\circ\mathcal T^j\right)
\prod_{\substack{1\leq h\leq p\\j_h\in I_i}}(f_v\circ\mathcal T^{j_h}),
\]
where $\chi_1=a$, $\chi_\nu=b\circ\mathcal T^n$,
and $\chi_i=1$ for $1<i<\nu$.
By construction, we have
$\displaystyle H=\prod_{i=1}^\nu H_i$.

Among the $k$ blocks, at most $2p$ are adjacent to gaps
containing one of the indices $j_1,\ldots,j_p$.
Excluding the first and last blocks,
at least $k-2p-2$ of the factors $H_i$ have the form
\[
H_i=\exp\left(iq\sum_{j\in I_i}f_v\circ\mathcal T^j\right),
\]
where $I_i$ is a block of length $\ell$.
By the $\mathcal T$-invariance of $\mu$
and \eqref{nil:eq:block-contraction},
we have $|\mu(H_i)|\le\tau$ for these factors.
The remaining factors have total supremum bound
$\|a\|_\infty\|b\|_\infty\|f_v\|_\infty^p\leq C_{a,b}C^p$,
since their exponentials have modulus one. Hence
\begin{align}\label{nil:prop:blocks-(1)}
\prod_{i=1}^{\nu}|\mu(H_i)|
\leq C_{a,b}C^p\tau^{k-2p-2}.
\end{align}

\smallskip\noindent
\textbf{Step 3. Factorization with fixed derivative order.}
Fix $j_1,\ldots,j_p$ as above.
At each gap containing none of these indices,
write the corresponding product as $UV$,
where $U$ contains all factors before the gap and $V$ contains those after it.
Let $t_-$ and $t_+$ be the last and first observation times in $U$ and $V$, respectively.
Then $t_+-t_-\ge\Delta$. Set
\[
F_-=U\circ\mathcal T^{-t_-},\quad
F_+=V\circ\mathcal T^{-t_+}.
\]
Invariance gives $\mu(UV)=\mu(F_-(F_+\circ\mathcal T^{t_+-t_-}))$ and
$\mu(U)\mu(V)=\mu(F_-)\mu(F_+)$. 
Lemma \ref{flow:lem:directional} or Lemma \ref{nil:lem:directional} gives
\[
|\mu(UV)-\mu(U)\mu(V)| \leq Ce^{-c(t_+-t_-)}
\begin{cases}
\|F_-\|_{C^{r_0}(N^{cu})}\|F_+\|_{C^{r_0}(N^s)},&\text{nilmanifolds},\\
\|F_-\|_{C^{r_0}(N^uG^0)}\|F_+\|_{C^{r_0}(N^s)},&\text{time-one maps}.
\end{cases}
\]
To bound these norms, combine all oscillatory factors on each side
of the cut into a single exponential. In the shifted coordinates
its phase is
\[
 F=q\sum_{j\in E}f_v\circ\mathcal T^{j-t_\pm},
\]
where $E$ is the corresponding set of retained times and all
$j-t_\pm$ have the same sign. At every positive order at most $r_0$,
the allowed directional derivatives of $F$ are bounded by
$Cqn(1+n)^b$ for a fixed $b$: negative center-unstable iterates
have polynomial growth, and positive stable iterates are bounded. 
The chain rule for $e^{iF}$ therefore costs only a fixed power of $n$, 
since $q\leq1$ for large $n$. This power does not depend on the
number of blocks.

The $p$ inserted observables cost $C^p$ in supremum norm.
Distributing at most $r_0$ derivatives among them gives at most
$(1+p)^{r_0}$ choices on each side; derivatives of the selected
insertions have only polynomial cost in $n$. 
When the endpoint factors are present, their shifted
directional norms satisfy
\[
\|a\circ\mathcal T^{-t_-}\|_{C^{r_0}(H^{cu})}
\leq C_a(1+n)^{P_*},
\quad 
\|b\circ\mathcal T^{n-t_+}\|_{C^{r_0}(N^s)}
\leq C_b,
\]
where $H^{cu}=N^{cu}$ in the nilmanifold setting and
$H^{cu}=N^uG^0$ for a homogeneous time-one map.
The exponent $P_*$ depends only on the dynamics and $r_0$.
Absorbing this polynomial growth into $n^P$, multiplying
the two directional norms, and absorbing any additional
fixed power of $1+p$ into $C^p$ gives 
\[
 C_{a,b}C^p(1+p)^{r_0}n^P,
\]
where $P$ depends only on the dynamics and $r_0$, independently of $n,k,p$. 

Separating the clusters successively gives
\begin{align}
\mu(H)-\prod_{i=1}^{\nu}\mu(H_i)
&=
\sum_{i=1}^{\nu-1}
\left(\prod_{j<i}\mu(H_j)\right)
\left[
\mu\left(\prod_{j=i}^{\nu}H_j\right)
-\mu(H_i)\mu\left(\prod_{j=i+1}^{\nu}H_j\right)
\right].
\end{align}
For each summand, bound $|\mu(H_j)|$ by $\|H_j\|_\infty$
for $j<i$ and apply the preceding mixing estimate to the
expression in brackets. Each insertion and each endpoint factor
is counted only once, so
\begin{align}
\left(\prod_{j<i}|\mu(H_j)|\right)
\left|
\mu\left(\prod_{j=i}^{\nu}H_j\right)
-\mu(H_i)\mu\left(\prod_{j=i+1}^{\nu}H_j\right)
\right|
\leq
C_{a,b}C^p(1+p)^{r_0}n^Pe^{-c\Delta}.
\end{align}
Summing over the $\nu-1\leq k+1\leq2k$ terms and enlarging
$C_{a,b}$, we obtain
\begin{align}
\left|\mu(H)-\prod_{i=1}^{\nu}\mu(H_i)\right|
\leq C_{a,b}C^pk(1+p)^{r_0}n^Pe^{-c\Delta}.
\end{align}
Combining this with \eqref{nil:prop:blocks-(1)}, we obtain
\begin{align}\label{nil:prop:blocks-(2)}
|\mu(H)|
\leq \prod_{i=1}^{\nu}|\mu(H_i)|+\left|\mu(H)-\prod_{i=1}^{\nu}\mu(H_i)\right|
\leq C_{a,b}C^p \left(\tau^{k-2p-2} +k(1+p)^{r_0}n^Pe^{-c\Delta}\right).
\end{align}
\smallskip\noindent
\textbf{Step 4. Summation and choice of constants.}
Since there are $D^p$ choices of $(j_1,\ldots,j_p)\in\mathcal G^p$,
by \eqref{nil:prop:blocks-(0)} and \eqref{nil:prop:blocks-(2)}, we obtain
\begin{align}
|\Phi_n^{a,b}(qv)|
\leq C_{a,b}\left[\sum_{p=0}^{p_0}\frac{(CqD)^p}{p!}
\left(\tau^{k-2p-2}+k(1+p)^{r_0}n^Pe^{-c\Delta}\right)
+\left(\frac{CqD}{p_0+1}\right)^{p_0+1}
\right]
\end{align}
Expand $(1+p)^{r_0}$ in the falling factorials $(p)_j$,
$0\leq j\leq r_0$. For $x=CqD\geq0$,
\[
 \sum_{p=j}^{\infty}\frac{(p)_j x^p}{p!}=x^je^x,
 \quad x^j\leq(1+x)^{r_0},
\]
so the mixing-error sum is at most $C(1+qD)^{r_0}e^{CqD}$.
Summing the contraction terms absorbs $\tau^{-2p}$ into $CqD$ and gives
\begin{align}\label{nil:eq:blockmaster}
|\Phi_n^{a,b}(qv)|
\leq C_{a,b}\left[
\tau^{k-2}e^{CqD}
+k n^P(1+qD)^{r_0}e^{-c\Delta+CqD}
+\left(\frac{CqD}{p_0+1}\right)^{p_0+1}
\right]
\end{align}
Choose $K_{M_0}>0$ and $B_{M_0}>0$ sufficiently large such that
\[
\tau^{k/2}+2^{-k/4}=O_{M_0}(n^{-M_0-2}), \quad cB_{M_0}/2>P+M_0+3.
\]
Since $q\leq c_{M_0}/\log n$ and
$D=(k+1)\Delta$, we may choose $c_{M_0}>0$
sufficiently small so that
\[
CqD\leq\frac{k|\log\tau|}{2},\quad
CqD\leq\frac{c\Delta}{2},\quad
\frac{CqD}{p_0+1}\leq\frac{1}{2}.
\]
The three terms in \eqref{nil:eq:blockmaster} are consequently bounded by
$\tau^{k/2-2}$, $kn^P(1+qD)^{r_0}n^{-cB_{M_0}/2}$, and
$2^{-(p_0+1)}$. Since $qD=O_{M_0}(\log n)$ and $p_0+1>k/4$,
each is $O_{M_0}(n^{-M_0})$.

Finally, $q\geq A_{M_0}\sqrt{\log n/n}$ 
and the definitions of $k$ and $\ell$ give 
\begin{align}
 k\ell+(k+1)\Delta
 \leq \frac{L_0k}{q^2}+k+(k+1)\Delta
 \leq \frac{L_0K_{M_0}}{A_{M_0}^2}n
       +O_{M_0}\!\left(\frac{n}{\log n}+(\log n)^2\right).
\end{align}
Choose $A_{M_0}$ so that $L_0K_{M_0}/A_{M_0}^2<1$; the remainder is $o(n)$,
so \eqref{nil:prop:blocks-(00)} holds for all large $n$.
Increasing $C_{M_0,a,b}$ covers the remaining values of $n$. 
This proves the proposition. 
\end{proof}

\subsection{Flows: continuous-time blocks}\label{flow:sec:blocking}

In this subsection, we adapt the blocking argument of
Proposition \ref{nil:prop:blocks} to flows.
The resulting estimate controls the intermediate frequencies
between the central range and the ranges covered by
Theorem \ref{flow:thm:twisted} and
Proposition \ref{flow:prop:compact_frequency}.

\begin{proposition}[Intermediate frequencies]
\label{flow:prop:blocking}
Let $a,b\in C^\infty(M,\C)$.
For every $M_1>0$, there exist constants
$A_{M_1},c_{M_1},C_{M_1,a,b}>0$ such that,
for all sufficiently large $T$,
\[
|\Phi_T^{a,b}(\theta)|
\leq C_{M_1,a,b}T^{-M_1}
\quad\text{whenever}\quad
A_{M_1}\sqrt{\frac{\log T}{T}}
\le|\theta|\le\frac{c_{M_1}}{\log T}.
\]
\end{proposition}

\begin{proof}
We use Steps 2--4 of Proposition \ref{nil:prop:blocks}
under the correspondence
\[
(n,\mathcal T^j,\text{counting measure},M_0)
\to (T,g_t,\text{Lebesgue measure},M_1).
\]
The changes in block lengths, gap phases and directional derivatives
are verified below; endpoints remain at $0,T$.

\smallskip\noindent
\textbf{Step 1. The continuous block contraction.}
Write $\theta=qv$, where $q=|\theta|>0$ and $v=\theta/q$.
Set $\ell=L_0/q^2$, so $q^2\ell=L_0$, where
$L_0>0$ will be chosen below. 
By Proposition \ref{flow:prop:central} with $N=0$ and $a=b=1$, we have
\[
\mu(e^{iqY_\ell(v)})
=e^{-L_0v^{\mathsf T}\Sigma v/2}+O_{L_0}(\ell^{-1/2})+O_{L_0}(e^{-c\ell^{1/5}}).
\]
Since $\Sigma$ is positive definite, choose $L_0$ sufficiently
large that
$\displaystyle
\sup_{|v|=1}
e^{-L_0v^{\mathsf T}\Sigma v/2}\leq\frac14$.
With $L_0$ fixed, the error terms tend to zero as
$q\to0$, since $\ell=L_0/q^2\to\infty$.
Taking $\tau=1/2$, we therefore obtain, for all sufficiently
small $q>0$ and uniformly in $|v|=1$,
\[
|\mu(e^{iqY_\ell(v)})|\leq\tau<1.
\]

\smallskip\noindent
\textbf{Step 2. Gap integrals and their Taylor expansion.}
Choose
\[
k=\lceil K_{M_1}\log T\rceil,\quad
\Delta=B_{M_1}\log T,\quad p_0=\lfloor k/4\rfloor,
\]
where $K_{M_1},B_{M_1}>0$ will be fixed below,
and arrange $k$ blocks and $k+1$ gaps as in Proposition \ref{nil:prop:blocks}.
Let $\mathcal G\subset[0,T]$ be the union of these gaps,
with $D=\operatorname{Leb}(\mathcal G)=(k+1)\Delta$, and put
\[
W=\int_{\mathcal G}f_v\circ g_t\,\rd t, \quad V_{\rm ret}=Y_T(v)-W.
\]
Here, $V_{\rm ret}+W$ is exactly the original ergodic integral.
The continuous-time Taylor expansion gives
\[
e^{iqW}
=\sum_{p=0}^{p_0}\frac{(iq)^p}{p!}\int_{\mathcal G^p}
\prod_{h=1}^p(f_v\circ g_{t_h})\,\rd\mathbf t+\mathcal E,\quad
|\mathcal E|\leq \left(\frac{CqD}{p_0+1}\right)^{p_0+1}.
\]
\smallskip\noindent
\textbf{Step 3. Uniform factorization and summation.}

For almost every $\mathbf t=(t_1,\ldots,t_p)\in\mathcal G^p$,
cut at every gap containing none of the times $t_1,\ldots,t_p$.
Define $H$ and its cluster factors $H_i$ as in Step 2 of the
discrete proof, replacing sums by integrals.
Assign the endpoint factors to the first and last clusters.
The last cluster also contains the remaining terminal interval.
At most $2p$ blocks are adjacent to gaps containing an inserted
time. Excluding the first and last blocks leaves at least
$k-2p-2$ isolated blocks. The single-block contraction therefore gives
\[
\prod_{i=1}^{\nu}|\mu(H_i)|\leq C_{a,b}C^p\tau^{k-2p-2}.
\]
At each cut, shift the last time on the left and the first time
on the right to zero, as in the discrete proof.
The combined oscillatory factor on either side then has the form
\[
\exp\left(iq\int_E f_v\circ g_{s-t_\pm}\,\rd s\right),
\quad \operatorname{Leb}(E)\leq T,
\]
where $s-t_-\leq0$ on the left and $s-t_+\geq0$ on the right.
For $1\leq r\leq r_0$, differentiation under the integral gives
\[
\left\|
Y_1\cdots Y_r
\left(q\int_E f_v\circ g_{s-t_\pm}\,\rd s\right)
\right\|_\infty
\leq CqT(1+T)^b,
\]
where the $Y_j$ belong to the fixed basis of
$\mathfrak n^u\oplus\mathfrak g^0$ on the left and
$\mathfrak n^s$ on the right. 
The shifted endpoint functions satisfy
\[
\|a\circ g_{-t_-}\|_{C^{r_0}(N^uG^0)}
\leq C_a(1+T)^{P_*},
\quad 
\|b\circ g_{T-t_+}\|_{C^{r_0}(N^s)}
\leq C_b,
\]
where $P_*$ depends only on the dynamics and $r_0$.
This polynomial growth is absorbed into the factor
$T^{P_0}$ below by increasing $P_0$ if necessary.

Applying the chain rule and counting the differentiated
insertions as in Step 3 of the discrete proof, Lemma
\ref{flow:lem:directional} bounds each cut error by
\[
C_{a,b}C^p(1+p)^{r_0}T^{P_0}e^{-\lambda\Delta},
\]
where $P_0$ is independent of $T,k,p$.
The same telescoping formula, with each insertion and endpoint
factor counted once, therefore yields
\[
\left|\mu(H)-\prod_{i=1}^{\nu}\mu(H_i)\right|
\leq C_{a,b}C^pk(1+p)^{r_0}T^{P_0}e^{-\lambda\Delta},
\]
since $\nu-1\leq k+1\leq2k$.
Combining these estimates, using
$\operatorname{Leb}(\mathcal G^p)=D^p$, and summing the Taylor
terms as in Step 4 of the proof of Proposition
\ref{nil:prop:blocks}, we obtain
\begin{align}\label{flow:eq:blockmaster}
|\Phi_T^{a,b}(qv)|
\leq C_{a,b}\left[
\tau^{k-2}e^{CqD}
+kT^{P_0}(1+qD)^{r_0}e^{-\lambda\Delta+CqD}
+\left(\frac{CqD}{p_0+1}\right)^{p_0+1}
\right].
\end{align}

\smallskip\noindent
\textbf{Step 4. Parameters and block placement.}
Choose $K_{M_1}$ and $B_{M_1}$ by Step 4 of the discrete proof,
with $(M_0,P,c)$ replaced by $(M_1,P_0,\lambda)$, then choose
$c_{M_1}$ to satisfy its three inequalities for $CqD$.
Those inequalities bound \eqref{flow:eq:blockmaster} by
$O_{M_1,a,b}(T^{-M_1})$.

Finally, the lower frequency bound gives
\[
k\ell+(k+1)\Delta
\leq \frac{L_0K_{M_1}}{A_{M_1}^2}T
      +O_{M_1}\!\left(\frac{T}{\log T}+(\log T)^2\right).
\]
Taking $A_{M_1}$ with $L_0K_{M_1}/A_{M_1}^2<1$ makes the blocks fit
for all large $T$.
This completes the proof.
\end{proof}

\section{Twisted holonomy operators and regularization}\label{sec:regularization}

We now turn to the geometric estimates for twisted Koopman operators.
The cohomological arguments of \S \ref{sec:resolvents} apply to
$L^2$ functions, whereas the operator estimates are formulated on spaces
of distributions. To connect the two, we regularize approximate
eigenfunctions while controlling both the $L^2$ norm of the resulting
function and the error in its eigenfunction equation.

The construction combines stable contraction, a lower bound for the
$L^2$ norm after unstable smoothing, and finite-type averaging \cite{CNSW}.
The smoothed norm is bounded from below before normalization.
Merely smoothing a unit distribution and dividing by its $L^2$ norm
would not control the new residual. 

The nilmanifold construction acts only along the subgroup generated by
the stable and unstable directions and assumes no accessibility.
For homogeneous quotients, accessibility makes the averaging global. {For a proper $H$ the smoothing estimate is applied on its orbits in Proposition \ref{ea:prop:twist}.}
The spaces may depend on the Fourier parameter; they are not used to
differentiate spectral data in the central expansion.

\subsubsection*{A common finite-type averaging estimate}
The following local estimate supplies the two-factor smoothing used
in both settings. Its gain is fixed by the geometry and the H\"older
exponent, independently of the Fourier parameter.

We recall the finite-type curvature condition
introduced by Christ, Nagel, Stein, and Wainger
\cite{CNSW}. This condition admits several
equivalent formulations. We use the following
formulation in terms of Lie brackets of vector fields.

\begin{definition}[\cite{CNSW}, Definition 8.6]
\label{common:def:finite-type}
Let $\{\gamma_t\}_{t \in U}$ be a smooth family of local diffeomorphisms 
of $\R^m$ with $\gamma_0 = \operatorname{id}$, 
where $U \subset \R^k$ is a neighborhood of $0$. 
By \cite[Theorem 8.5]{CNSW}, 
there exist unique smooth vector fields $X_\alpha$, 
indexed by $\alpha\in\Z_{\ge0}^k\setminus\{0\}$, 
such that for every integer $N\ge1$,
\[
\gamma_t(x)
=\exp\left(\sum_{0<|\alpha|<N}
\frac{t^\alpha}{\alpha!}X_\alpha\right)(x)+O_{\gamma,N,x_0}(|t|^N)
\]
uniformly for $x$ near a fixed point $x_0$. 
Here $\exp(X)$ denotes the time-$1$ map of the vector field $X$, 
with $t^\alpha=t_1^{\alpha_1}\cdots t_k^{\alpha_k}$ and 
$\alpha!=\alpha_1!\cdots\alpha_k!$.

We say that $\gamma_t$ satisfies the \textbf{finite-type curvature condition} 
at $x_0$ if the vector fields $X_\alpha$ and their iterated Lie brackets 
span $T_{x_0}\R^m$, that is,
\[
\operatorname{span}\left\{Y(x_0):Y\in\operatorname{Lie}
\{X_\alpha:\alpha\in\Z_{\ge0}^k\setminus\{0\}\}\right\}
=T_{x_0}\R^m.
\]
\end{definition}

\begin{remark}
This is condition $(C_g)$ of \cite[Definition 8.6]{CNSW}.
In fact, by \cite[Theorem 8.8]{CNSW}, 
it is equivalent to the absence of a positive-codimension
smooth submanifold invariant under $\gamma_t$
to infinite order at $x_0$ (condition $(C_M)$), 
and to the nonvanishing of a suitable derivative 
of a Jacobian determinant associated with 
iterated compositions of $\gamma_t$ (condition $(C_J)$).
These equivalent conditions are collectively
denoted by $(C)$ in \cite[Definition 8.9]{CNSW}.
\end{remark}

Under condition $(C)$, \cite[Theorem 8.11]{CNSW} 
establishes a positive Sobolev smoothing gain 
for averaging operators with smooth amplitudes. 
We next extend this estimate to H\"older amplitudes.

\begin{lemma}[Finite-type averaging with H\"older amplitudes]
\label{common:lem:finite-type}
Let $\gamma_t$ be a smooth family of local diffeomorphisms
of $\R^m$, parametrized by $t\in\R^k$ near zero,
with $\gamma_0=\operatorname{id}$.
Assume that both $\gamma_t$ and its inverse family
$\gamma_t^{-1}$ satisfy the finite-type curvature condition
in Definition \ref{common:def:finite-type}
on the coordinate neighborhoods under consideration.

For every point $x_0$ in these neighborhoods,
there exists an open neighborhood $U$ of $(x_0,0)$
in $\R^m\times\R^k$ such that, for every
$0<\eta_0<1$ and every compact set $K\subset U$,
there exists $\rho_*>0$ such that, for every
$0<\rho<\rho_*$ and every $A\in C^{\eta_0}$
with $\operatorname{supp}A\subseteq K$,
the averaging operator
\[
T_Af(x)=\int A(x,t)f(\gamma_t(x))\,\rd t
\]
satisfies
\[
\|T_A\|_{L^2\to H^\rho}+\|T_A\|_{H^{-\rho}\to L^2}
\leq C_{\mathfrak F,\rho}\|A\|_{C^{\eta_0}}.
\]
Here $H^s=H^s(\R^m)$ denotes the Sobolev space of order $s$ 
and $\mathfrak F=(\gamma,U,K,\eta_0)$.
The constants $C_{\mathfrak F}$, $C_{\mathfrak F,\rho}$,
and $C_{\mathfrak F,\rho,s}$ depend only on the parameters
listed in their subscripts and are independent of $A$ and $y$.
The exponent $\rho_*>0$ depends only on $\mathfrak F$.

Moreover, suppose that the same family $\gamma_t$ acts
in the leaf variable $x$, with an additional transverse
parameter $y$.
Let $A(x,y,t)$ be measurable such that, for almost every $y$,
$A(\cdot,y,\cdot)\in C^{\eta_0}$ and
$\operatorname{supp}A(\cdot,y,\cdot)\subseteq K$.
Assume that
\[
M_A:=\operatorname*{ess\,sup}_y
\|A(\cdot,y,\cdot)\|_{C^{\eta_0}_{x,t}}<\infty,
\]
where $\|\cdot\|_{C^{\eta_0}_{x,t}}$ denotes the
$\eta_0$-H\"older norm taken jointly in $(x,t)$.
Then the operator
\[
\mathcal T_Af(x,y)=\int A(x,y,t)f(\gamma_t(x),y)\,\rd t
\]
satisfies
\begin{align}
\|\mathcal T_Af\|_{L^2_y H^\rho_x}
\leq C_{\mathfrak F,\rho} M_A\|f\|_{L^2_{x,y}},
\quad 
\|\mathcal T_Af\|_{L^2_{x,y}}
\leq C_{\mathfrak F,\rho} M_A\|f\|_{L^2_y H^{-\rho}_x}.
\end{align}
In particular, by interpolation, we have
\[
\|\mathcal T_Af\|_{L^2_y H^{s+\rho}_x}
\leq C_{\mathfrak F,\rho,s}M_A\|f\|_{L^2_y H^s_x},
\quad -\rho\leq s\leq0.
\]
Here $A$ is required to be H\"older continuous
only in $(x,t)$, and merely measurable in $y$.
\end{lemma}

\begin{proof}
Fix a point $x_0$ in the coordinate neighborhood under consideration.
By \cite[Theorem 8.11]{CNSW}, applied to
the original family $\gamma_t$ and its inverse family
$\gamma_t^{-1}$, there exist open neighborhoods
$U_+$ and $U_-$ of $(x_0,0)$ in $\R^m\times\R^k$,
respectively, and a common exponent $\sigma>0$
such that the averaging operators associated with
these two families are bounded from $L^2(\R^m)$
to $H^\sigma(\R^m)$ for every smooth amplitude
compactly supported in the corresponding neighborhood.

Consider the smooth map 
$$
\Psi(x,t)=(\gamma_t(x),t).
$$
After restricting to a sufficiently small neighborhood of $(x_0,0)$, 
the map $\Psi$ is a diffeomorphism onto its image, with inverse
$$
\Psi^{-1}(z,t)=(\gamma_t^{-1}(z),t).
$$
Since $\gamma_0=\operatorname{id}$, we have $\Psi(x_0,0)=(x_0,0)$.
Hence we may choose an open neighborhood $U$ of $(x_0,0)$, 
with its closure contained in the domain of $\Psi$, such that
\[
\overline U\subset U_+,\quad
\Psi(\overline U)\subset U_-.
\]
Fix $0<\eta_0<1$ and a compact set $K\subset U$.
Choose a compact set $K'\subset U$ such that
$K\subset\operatorname{int}K'$.
Then, we have 
\[
\Psi(K)\subset\operatorname{int}\Psi(K'),\quad
\Psi(K')\subset U_-.
\]
These choices ensure that smooth amplitudes supported
in $K'$ and $\Psi(K')$ meet the support hypotheses of
\cite[Theorem 8.11]{CNSW} for the original family
and the inverse family, respectively.

Consider the Fr\'echet space 
$$
C_{K'}^\infty := \{A\in C^\infty(\R^{m+k}): 
\operatorname{supp}A\subseteq K'\},
$$
equipped with the seminorms $\Vert{}\cdot\Vert{}_{C^j}$, $j\geq0$, 
and the associated linear map $A\mapsto T_A$ 
from $C_{K'}^\infty$ to $\mathcal L(L^2,H^\sigma)$. 
For bounded functions $A,A'$ supported in $K'$,
since the parameter support is compact and
the Jacobian determinants of $\gamma_t^{-1}$
are uniformly bounded on the relevant compact sets, 
Minkowski's inequality and the change of variables $z=\gamma_t(x)$ give
\begin{align}
\|(T_A-T_{A'})f\|_{L^2}
\leq \int \|(A(\cdot,t)-A'(\cdot,t))(f\circ\gamma_t)\|_{L^2}\,\rd t
\leq C_{\mathfrak F}\|A-A'\|_\infty\|f\|_{L^2}.
\end{align}
Consequently, we obtain  
\[
\|T_A-T_{A'}\|_{L^2\to L^2}\leq C_{\mathfrak F}\|A-A'\|_\infty.
\]
Throughout the proof, 
the integrands are understood to be zero outside the support of
the corresponding coefficient, so that only the 
domains of the local diffeomorphisms are involved.

Suppose that $A_n\to A$ in $C_{K'}^\infty$ and
$T_{A_n}\to S$ in $\mathcal L(L^2,H^\sigma)$.
Since $H^\sigma$ is continuously embedded
in $L^2$, we have $T_{A_n}\to S$ in $\mathcal L(L^2,L^2)$.
On the other hand, the preceding estimate shows 
\[
\|T_{A_n}-T_A\|_{L^2\to L^2}\leq C_{\mathfrak F}\|A_n-A\|_\infty\to 0.
\]
Thus, $S=T_A$, and hence the linear map $A\mapsto T_A$ has closed graph. 
By the closed graph theorem, this map is continuous.
Then, there exist an integer $J_0\geq1$ and $C_{\mathfrak F}>0$ such that
\begin{align}\label{common:eq:finite-type-smooth}
\|T_A\|_{L^2\to H^\sigma}
\leq C_{\mathfrak F}\|A\|_{C^{J_0}}.
\end{align}
Applying the same argument to the inverse family
with the compact set $\Psi(K')$ in place of $K'$,
and enlarging $J_0$ and $C_{\mathfrak F}$ if necessary, we may
assume that the same estimate holds for both families
on their respective fixed compact supports.

Now let $A\in C^{\eta_0}(\R^{m+k})$ with
$\operatorname{supp}A\subseteq K$.
Let $\varrho_\epsilon$ be a standard mollifier
on $\R^{m+k}$ at scale $0<\epsilon\leq1$, and let
$\chi\in C_c^\infty(\R^{m+k})$ be a fixed smooth
function such that $\chi=1$ on a neighborhood of $K$ and 
$\operatorname{supp}\chi\subseteq K'$.
Set $A_\epsilon=\chi(A*\varrho_\epsilon)$.
Then $A_\epsilon\in C_{K'}^\infty$ and 
\[
\chi A=A, \quad A-A_\epsilon=\chi(A-A*\varrho_\epsilon).
\]
By the standard mollification estimates,
we have
\begin{align}
\|A-A_\epsilon\|_\infty\leq C_{\mathfrak F}\epsilon^{\eta_0}\|A\|_{C^{\eta_0}}, \quad 
\|A_\epsilon\|_{C^{J_0}} \leq C_{\mathfrak F}\epsilon^{-J_0}\|A\|_{C^{\eta_0}}.
\end{align}
Combining these estimates with \eqref{common:eq:finite-type-smooth},
respectively, we obtain
\begin{align}
\|T_A-T_{A_\epsilon}\|_{L^2\to L^2}
\leq C_{\mathfrak F}\epsilon^{\eta_0} \|A\|_{C^{\eta_0}},\quad 
\|T_{A_\epsilon}\|_{L^2\to H^\sigma}
\leq C_{\mathfrak F}\epsilon^{-J_0}\|A\|_{C^{\eta_0}}.
\end{align}
Let $(\Delta_j)_{j\geq0}$ be a standard inhomogeneous
Littlewood--Paley decomposition on $\R^m$, where
$\Delta_0$ is the low-frequency cutoff and $\Delta_j$
localizes to frequencies $|\xi|\asymp 2^j$ for $j\geq1$ 
(see \cite[\S 1.3.2]{Gra14}). 
Since the operators $\Delta_j$ are uniformly bounded on $L^2$ and
\[
\|\Delta_jh\|_{L^2}
\leq C_{\mathfrak F}2^{-\sigma j}\|h\|_{H^\sigma},
\]
we obtain
\begin{align}
\|\Delta_jT_A\|_{L^2\to L^2}
&\leq \|\Delta_j(T_A-T_{A_\epsilon})\|_{L^2\to L^2}
+\|\Delta_jT_{A_\epsilon}\|_{L^2\to L^2}\\
&\leq C_{\mathfrak F}\|T_A-T_{A_\epsilon}\|_{L^2\to L^2}
+C_{\mathfrak F}2^{-\sigma j}\|T_{A_\epsilon}\|_{L^2\to H^\sigma}
\leq C_{\mathfrak F}\|A\|_{C^{\eta_0}}
\left(\epsilon^{\eta_0}+2^{-\sigma j}\epsilon^{-J_0}\right).
\end{align}
Choosing $\displaystyle \epsilon=2^{-\sigma j/(J_0+\eta_0)}$
and setting $\displaystyle \gamma_*=\frac{\sigma\eta_0}{J_0+\eta_0}>0$, 
we obtain 
\begin{align}\label{common:eq:finite-type-dyadic}
\|\Delta_jT_A\|_{L^2\to L^2}
\leq C_{\mathfrak F}2^{-\gamma_*j}
\|A\|_{C^{\eta_0}}.
\end{align}
For every $0<\rho<\gamma_*$, combining this with 
the Littlewood--Paley characterization of Sobolev spaces
(see \cite[Theorem 1.3.6]{Gra14}), we obtain 
\begin{align}
\|T_Af\|_{H^\rho}^2
\leq C_{\mathfrak F}\sum_{j\geq0}2^{2\rho j} \|\Delta_jT_Af\|_{L^2}^2
\leq C_{\mathfrak F}\|A\|_{C^{\eta_0}}^2
\sum_{j\geq0}2^{-2(\gamma_*-\rho)j}\|f\|_{L^2}^2
\leq C_{\mathfrak F,\rho}\|A\|_{C^{\eta_0}}^2 \|f\|_{L^2}^2,
\end{align}
where the last inequality follows from $\rho<\gamma_*$.
Thus, we have 
\begin{align}\label{common:eq:finite-type-positive}
\|T_A\|_{L^2\to H^\rho}
\leq C_{\mathfrak F,\rho}\|A\|_{C^{\eta_0}}.
\end{align}

Since the exponents $\sigma$ and $J_0$ were chosen
to be common to the original family and its inverse
family, the same argument gives
\eqref{common:eq:finite-type-positive} for the
inverse family with amplitudes supported in
$\Psi(K)$, using $\Psi(K')$ to contain their
smooth approximations.

For the adjoint operator, Fubini's theorem and the change of variables
$z=\gamma_t(x)$ give
\[
T_A^*h(z)=\int\widetilde A(z,t)h(\gamma_t^{-1}(z))\,\rd t,\quad 
\widetilde A(z,t)
=\overline{A(\gamma_t^{-1}(z),t)}|\det D\gamma_t^{-1}(z)|.
\] 
By the definition of $\Psi$ and the support condition
$\operatorname{supp}A\subseteq K$, we have
\[
\operatorname{supp}\widetilde A \subseteq \Psi(K)\subset U_-,
\]
where $\widetilde A$ is extended by zero outside 
the domain of the inverse family.
Since the map $(z,t)\longmapsto(\gamma_t^{-1}(z),t)$
is smooth and uniformly Lipschitz on the
relevant compact sets, and the Jacobian
factor $|\det D\gamma_t^{-1}(z)|$ is smooth,
we have
\[
\|\widetilde A\|_{C^{\eta_0}}
\leq C_{\mathfrak F}\|A\|_{C^{\eta_0}}.
\]
Applying \eqref{common:eq:finite-type-positive}
for the inverse family with amplitude $\widetilde A$ 
supported in $\Psi(K)$, we obtain
\[
\|T_A^*\|_{L^2\to H^\rho}
\leq C_{\mathfrak F,\rho}\|\widetilde A\|_{C^{\eta_0}}
\leq C_{\mathfrak F,\rho}\|A\|_{C^{\eta_0}}.
\]
For every $f,h\in C_c^\infty(\R^m)$, we have
\begin{align}
|\langle T_Af,h\rangle_{L^2}|
=|\langle f,T_A^*h\rangle_{L^2}|
\leq \|f\|_{H^{-\rho}}\|T_A^*h\|_{H^\rho}
\leq C_{\mathfrak F,\rho}\|A\|_{C^{\eta_0}}\|f\|_{H^{-\rho}}\|h\|_{L^2}.
\end{align}
Taking the supremum over $h\in C_c^\infty(\R^m)$
with $\|h\|_{L^2}=1$, we obtain
\[
\|T_Af\|_{L^2}
\leq C_{\mathfrak F,\rho}\|A\|_{C^{\eta_0}}
\|f\|_{H^{-\rho}}.
\]
By density of $C_c^\infty(\R^m)$ in $H^{-\rho}$,
$T_A$ extends uniquely to a bounded operator
from $H^{-\rho}$ to $L^2$, with
\[
\|T_A\|_{H^{-\rho}\to L^2}
\leq C_{\mathfrak F,\rho}\|A\|_{C^{\eta_0}}.
\]
Combining this with \eqref{common:eq:finite-type-positive}
and enlarging $C_{\mathfrak F,\rho}$ if necessary,
we conclude that
\[
\|T_A\|_{L^2\to H^\rho}+\|T_A\|_{H^{-\rho}\to L^2}
\leq C_{\mathfrak F,\rho}\|A\|_{C^{\eta_0}},
\]
which proves the first assertion.

We now consider the operator $\mathcal T_A$
with the additional transverse parameter $y$.
For almost every $y$, the amplitude
$A(\cdot,y,\cdot)$ belongs to $C^{\eta_0}$
and is supported in the same fixed compact set $K$.
Since the family $\gamma_t$ is independent of $y$,
the preceding estimates apply with constants independent of $y$.
For almost every $y$, we have
\[
\mathcal T_Af(\cdot,y)=T_{A(\cdot,y,\cdot)}f(\cdot,y).
\]
By \eqref{common:eq:finite-type-positive}, we obtain
\begin{align*}
\|\mathcal T_Af(\cdot,y)\|_{H_x^\rho}
\leq C_{\mathfrak F,\rho} \|A(\cdot,y,\cdot)\|_{C^{\eta_0}_{x,t}}\|f(\cdot,y)\|_{L_x^2}
\leq C_{\mathfrak F,\rho} M_A\|f(\cdot,y)\|_{L_x^2},
\end{align*}
and similarly,
\[
\|\mathcal T_Af(\cdot,y)\|_{L_x^2}
\leq C_{\mathfrak F,\rho} M_A \|f(\cdot,y)\|_{H_x^{-\rho}}.
\]
We first consider $f\in C_c^\infty$ in the variables $(x,y)$. 
Since $A$ is measurable and $\gamma_t$ and $f$ are smooth, 
the integrand defining $\mathcal T_Af$ is measurable. 
By Fubini's theorem, $\mathcal T_Af$ is also measurable. 
Using the Fourier characterization of Sobolev spaces in the $x$ variable, 
we conclude that the function 
$y\mapsto\|\mathcal T_Af(\cdot,y)\|_{H_x^\rho}$ is measurable.  
Squaring the preceding two estimates and integrating over $y$,
we obtain 
\begin{align}
\|\mathcal T_Af\|_{L_y^2H_x^\rho}^2
&=\int \|\mathcal T_Af(\cdot,y)\|_{H_x^\rho}^2\,\rd y
\leq C_{\mathfrak F,\rho} M_A^2 \int\|f(\cdot,y)\|_{L_x^2}^2\,\rd y
=C_{\mathfrak F,\rho} M_A^2\|f\|_{L^2_{x,y}}^2,\\
\|\mathcal T_Af\|_{L^2_{x,y}}^2
&=\int \|\mathcal T_Af(\cdot,y)\|_{L_x^2}^2\,\rd y
\leq C_{\mathfrak F,\rho} M_A^2\int\|f(\cdot,y)\|_{H_x^{-\rho}}^2\,\rd y
=C_{\mathfrak F,\rho} M_A^2 \|f\|_{L_y^2H_x^{-\rho}}^2.
\end{align}
Taking square roots and using density yields
the desired bounded extensions
\[
\mathcal T_A:L_y^2H_x^0
\to L_y^2H_x^\rho,
\quad
\mathcal T_A:L_y^2H_x^{-\rho}
\to L_y^2H_x^0.
\]
These two extensions agree on $L_y^2H_x^0$
by the density of compactly supported smooth functions. 
For $-\rho<s<0$, set $\vartheta=1+s/\rho$.
By Calder\'on's complex interpolation theorem, we obtain
\begin{align*}
\|\mathcal T_A\|_{L_y^2H_x^s\to L_y^2H_x^{s+\rho}}
\leq C_{\mathfrak F} \|\mathcal T_A\|_{L_y^2H_x^{-\rho}\to L^2_{x,y}}^{1-\vartheta}
\|\mathcal T_A\|_{L^2_{x,y}\to L_y^2H_x^\rho}^{\vartheta}
\leq C_{\mathfrak F,\rho,s}M_A.
\end{align*} 
The endpoints $s=-\rho,0$ are the two estimates already proved.
This completes the proof.
\end{proof}

\subsection{Leafwise regularization on nilmanifolds}\label{nil:sec:twisted}
We construct the contracting spaces first, establish three complementary
smoothing tools in Lemma \ref{nil:lem:smoothing}, and combine them in
Proposition \ref{nil:prop:regularize}. An average over one stable and one unstable subgroup preserves a
positive lower bound for the norm. An average over a longer word of
translations gives Sobolev regularity along the subgroup generated by
these directions. A compactly supported unstable kernel connects the
first estimate with the functional calculus of the unstable Laplacian.

\subsubsection{Leafwise Sobolev spaces and twisted translations} 
For $f=\varphi$, apply the definitions of $B_f^s,B_f^u$
in Appendix \ref{app:cycle-criterion} componentwise
and abbreviate them to $B^s,B^u$. 
On any compact parameter set $F\subset N^\sigma$, 
these functions are jointly H\"older continuous in $(x,g)$, 
with a common exponent chosen from the dynamics and observable. 
Indeed, the $k$th summand has sup norm $O_F(e^{-c|k|})$ 
in its contracting time direction and Lipschitz norm $O_F(e^{C|k|})$. 
Interpolation and summation give a H\"older bound. 
The functions are smooth in their own leaf variables, 
with derivative bounds $C_{F,j}$ at order $j$ on $F$.

Let
\[
 \mathfrak h=\Lie\langle\frakg^s,\frakg^u\rangle,\quad H=\exp(\mathfrak h).
\]
Because $N$ is simply connected and nilpotent, 
$H$ is a closed connected subgroup. 
Its orbits on $M$ need not be closed and need not be all of $M$. 
We use Sobolev spaces only along these orbits. 
Fix a basis $Z_1,\ldots,Z_{d_H}$ of $\mathfrak h$ and put
\[
 \Lambda_H=I-\sum_{j=1}^{d_H} Z_j^2,\quad
 \norm{f}_{H_H^s}=\norm{\Lambda_H^{s/2}f}_2.
\]
Here $\Lambda_H\geq I$, so $H_H^0=L^2(M)$ and
$\|f\|_{H_H^{-s}}\leq\|f\|_2\leq\|f\|_{H_H^s}$ for $s\geq0$
on the corresponding domains.
Use the positive self-adjoint realization associated with the closed
quadratic form. Fix finitely many foliation charts $(x,y)$, where
$x$ is the leaf variable, and real cutoffs $\chi_j$ with
$\sum_j\chi_j^2=1$. Localization is the map
$f\mapsto(\chi_jf)_j$, expressed in these charts, and patching is
$(f_j)_j\mapsto\sum_j\chi_jf_j$. Their composition on global functions
is the identity. The smooth coordinate densities of Haar measure are
bounded above and below on the fixed supports. The leafwise frame
spans the plaque tangent spaces with uniformly bounded coefficient
matrices and inverses. Consequently localization and patching are
bounded between the global form space and the sum of the local
$L^2_yH^1_x$ spaces, and also at order zero. Interpolation gives
the identification for $0\leq s\leq1$; dualizing the same maps gives
it for $-1\leq s\leq0$. 
Consequently, for every $|s|\leq1$ and $f\in H_H^s$, we have
\begin{align}\label{nil:eq:leafwise-norm-equivalence}
\|f\|_{H_H^s}^2
\asymp\sum_j\int
\|(\chi_j f)(\cdot,y)\|_{H_x^s}^2\,\rd y,
\end{align}
where each $\chi_j f$ is expressed in the corresponding
foliation chart and extended by zero outside the chart,
and the equivalence constants depend on $s$ and the chosen charts,
frame, and cutoffs, but not on $f$.
All cutoffs are compactly supported inside
the charts. Thus, Lemma \ref{common:lem:finite-type} applies leafwise
with uniform constants, whether or not the leaves are closed.

For $\theta\in\R^d$, define the {\bf twisted Koopman operator} and the
{\bf twisted stable and unstable translations} on $L^2(M)$ by
\[
 U_\theta h(x)=e^{i\theta\cdot\varphi(x)}h(\mathcal T x),\quad
 V_\theta^\sigma(g)h(x)=e^{-i\theta\cdot B^\sigma(x,g)}h(g^{-1}x),
 \quad \sigma\in\{s,u\}.
\]
For each fixed $\sigma$, the cocycle identity for $B^\sigma$ makes
$V_\theta^\sigma$ a unitary representation of $N^\sigma$; in particular,
$V_\theta^\sigma(e)=I$ and
$V_\theta^\sigma(g)^*=V_\theta^\sigma(g^{-1})$.
The operator $U_\theta$ is unitary on $L^2(M)$ because its phase has
modulus one and $\mathcal T$ preserves $\mu$.
For a word containing both stable and unstable elements, we use the
ordered product of the corresponding operators.
Shifting either series gives
\[
 B^\sigma(x,g)=\varphi(g^{-1}x)-\varphi(x)
             +B^\sigma(\mathcal T x,\alpha(g)).
\]
For the unstable series, the shift adds the term at time zero with
the sign in the definition of $B^u$.
Together with $\mathcal T(g^{-1}x)=\alpha(g)^{-1}\mathcal T x$ it gives
\begin{align}\label{nil:eq:intertwine}
 V_\theta^\sigma(g)U_\theta
 =U_\theta V_\theta^\sigma(\alpha(g)),\quad
 D_{\theta,Y}^\sigma U_\theta=U_\theta D_{\theta,AY}^\sigma,
\end{align}
where $D_{\theta,Y}^\sigma$ is the infinitesimal generator. 
Its expression is $Y$ plus an imaginary multiplication operator. 
The multiplication coefficient is bounded and H\"older continuous,
uniformly on fixed compact parameter sets, by a fixed power of
$R=2+|\theta|$. The generator is a bounded skew-adjoint perturbation
of the smooth divergence-free field $Y$; its domain is therefore
the weak $L^2$ domain of $Y$.

The leafwise basis, foliation charts, and cutoffs above are chosen
once from the dynamics. Choose adapted Euclidean norms on
$\frakg^s,\frakg^u$ so that
\[
 \norm{A|_{\frakg^s}}\leq\kappa<1,\quad
 |AY|\geq\lambda|Y|\quad(Y\in\frakg^u),\quad\lambda>1.
\]
Let $Y_1,\ldots,Y_{d_u}$ and $X_1,\ldots,X_{d_s}$ be corresponding orthonormal bases. 
For a sufficiently small $\rho>0$, to be fixed below, set
\[
 P_\theta=I+\sum_j(D_{\theta,Y_j}^u)^*D_{\theta,Y_j}^u,
 \quad \norm{h}_{\mathcal B_\theta}=\norm{P_\theta^{-\rho/2}h}_2.
\]
Since $P_\theta\geq I$, its spectrum lies in $[1,\infty)$ and
$\|h\|_{\mathcal B_\theta}\leq\|h\|_2$ for $h\in L^2$.
Take the completion of $L^2$ for this last norm. The form domain of
$P_\theta$ is the intersection of the domains of the smooth unstable
vector fields $Y_j$, since the additional multiplication operators are
bounded.

Smooth functions are a form core: local mollification and the
Friedrichs commutator lemma approximate the weak derivatives along the
smooth fields, and bounded multipliers pass to the $L^2$ limit. For
$0<\rho\leq1$ this gives a core for $P_\theta^{\rho/2}$ by spectral
truncation and approximation in the form norm.

If $h$ is represented in the completion by
$v=\lim P_\theta^{-\rho/2}h_j$ in $L^2$, define its distribution by
\[
 h[f]=\langle P_\theta^{\rho/2}\overline f,v\rangle_{L^2}.
\]
For $h\in L^2$ this equals $\int_M hf\,d\mu$, by self-adjointness.
The image $P_\theta^{\rho/2}C^\infty$ is dense in $L^2$, so this
complex-linear embedding is injective.

The form comparison
$P_\theta\leq CR^2\Lambda_H$ and operator monotonicity give
\begin{align}\label{nil:eq:embedding}
 \mathcal B_\theta\hookrightarrow H_H^{-\rho}\hookrightarrow H^{-\rho}(M),
 \quad \norm{h}_{H_H^{-\rho}}\leq C_\rho R^\rho\norm{h}_{\mathcal B_\theta}.
\end{align}
For $0<\rho\leq1$, \eqref{nil:eq:intertwine} implies
\begin{align}\label{nil:eq:intertwine-2}
 U_\theta^*P_\theta U_\theta\geq I+\lambda^2(P_\theta-I).
\end{align}
For $0<\rho<1$, the order reversal of $t^{-\rho}$ follows from its
positive integral representation in terms of $(t+s)^{-1}$. For
$\rho=1$ it is the order reversal of inversion. Therefore
\[
 U_\theta^*P_\theta^{-\rho}U_\theta
 \leq [I+\lambda^2(P_\theta-I)]^{-\rho}\leq P_\theta^{-\rho}.
\]
Taking its quadratic form proves contraction on $\mathcal B_\theta$.

Fix a compact exponential ball $K_s$ around the identity in the
stable subgroup such that $\alpha(K_s)\subset K_s$.
The choice of $K_s$ depends only on the dynamics.
 Define, initially on smooth functions,
\begin{align}
 p_0(h)&=\sup_{g\in K_s}\norm{V_\theta^s(g)h}_{\mathcal B_\theta},\\
 p_1(h)&=\sup_{g\in K_s}
 \left(\sum_j\norm{V_\theta^s(g)D_{\theta,X_j}^s h}_{\mathcal B_\theta}^2\right)^{1/2},\\
 \norm{h}_{\mathcal E_\theta}&=p_0(h)+p_1(h).
\end{align}
Since $e\in K_s$, we have
$\|h\|_{\mathcal B_\theta}\leq p_0(h)\leq\|h\|_{\mathcal E_\theta}$
on smooth functions; $p_1$ is a seminorm. Let $\mathcal E_\theta$
be the completion. Choose $\rho$ below a common
H\"older exponent of the phases and coefficients, and below the averaging
gains in Lemma \ref{nil:lem:smoothing}. In leaf charts the fractional
difference-quotient estimate and duality bound H\"older multiplication on
$H_H^{-\rho}$. Translations by fixed elements of $H$ preserve the foliation
and are also bounded on this space.

Clearly, by the definition of $\|\cdot\|_{\cE_\theta}$, we have
\[
\|v\|_{\cB_\theta}\leq p_0(v)\leq\|v\|_{\cE_\theta}
\quad\text{for every }v\in\cE_\theta.
\]

To verify injectivity of the distributional embedding, view the
completion as the closure of the defining tuples in
$C(K_s,\mathcal B_\theta)^{1+d_s}$. If a Cauchy sequence has zero
distributional limit, its $\mathcal B_\theta$ limit at the identity is zero
by \eqref{nil:eq:embedding}. Its stable derivatives then tend to zero in
distributions, since their differential parts are continuous into a
weaker leafwise Sobolev space and their multiplier parts tend to zero
in $H_H^{-\rho}$. Their $\mathcal B_\theta$ limits at the identity are
therefore zero as well. Applying each $V_\theta^s(g)$ on $H_H^{-\rho}$
gives zero for the remaining tuple limits. The uniform convergence of
the tuples proves injectivity and identifies the completed derivative
components with the distributional ones.

The intertwining identities give
\begin{align}\label{nil:eq:Econtract}
 p_0(U_\theta h)\leq p_0(h),\quad p_1(U_\theta h)\leq\kappa p_1(h).
\end{align}
In particular, $U_\theta$ is a contraction on $\mathcal E_\theta$. Smooth test functions satisfy
\begin{align}\label{nil:eq:tests}
 \norm{b}_{\mathcal E_\theta}\leq C_bR,
 \quad |\mu(ah)|\leq C_aR^\rho\norm{h}_{\mathcal E_\theta},
\end{align}
The second estimate follows from \eqref{nil:eq:embedding}; one may take
$C_b=C\|b\|_{H^1}$ and $C_a=C_\rho\|a\|_{H^\rho}$, where
$C_\rho$ is independent of $a,b,\theta$.

\subsubsection{Leafwise smoothing estimates}
We record the details needed to retain the norm of an approximate eigenvector. 
Merely smoothing an arbitrary distribution 
and then normalizing it would not give such a conclusion.

\begin{lemma}[Leafwise averaging and compact-kernel approximation]
\label{nil:lem:smoothing}
The groups $N^s$ and $N^u$ are the stable and unstable
subgroups of the nilpotent Lie group $N$, and hence are themselves
nilpotent. 
Let $R=2+|\theta|$.
For every sufficiently small $\rho>0$, there exists $\beta_1>0$
such that the following hold, with constants independent of $\theta$.

\begin{enumerate}[label=(\roman*)]
\item
For every $k_s\in C_c^\infty(N^s)$ and $k_u\in C_c^\infty(N^u)$,
the operator $V_\theta^u(k_u)V_\theta^s(k_s)$ extends uniquely
to a bounded operator from $H_H^{-\rho}$ to $L^2(M)$, with
\[
\norm{V_\theta^u(k_u)V_\theta^s(k_s)}_{H_H^{-\rho}\to L^2}
\leq C_{\rho,k_s,k_u}R^{A_{\rho,k_s,k_u}},
\]
where
\[
V_\theta^\sigma(k_\sigma)
:=\int_{N^\sigma}k_\sigma(g)V_\theta^\sigma(g)\,\rd g,
\quad \sigma\in\{s,u\}.
\]

\item
There exist an integer $\ell\geq1$,
$\sigma_1,\ldots,\sigma_\ell\in\{s,u\}$,
and a nonnegative function $q\in C_c^\infty(\mathcal P)$, where
\[
\mathcal P=N^{\sigma_1}\times\cdots\times N^{\sigma_\ell},
\quad
\int_{\mathcal P}q(\mathbf g)\,\rd\mathbf g=1,
\]
such that for $\mathbf g=(g_1,\ldots,g_\ell)\in\mathcal P$, the operator
\[
K_\theta f
:=\int_{\mathcal P}q(\mathbf g)
V_\theta^{\sigma_1}(g_1)\cdots
V_\theta^{\sigma_\ell}(g_\ell)f\,\rd\mathbf g
\]
is an $L^2$ contraction, since it averages unitary words against a
probability density. It extends uniquely to a bounded operator from
$H_H^{-\rho}$ to $H_H^{\beta_1}$, with
\[
\norm{K_\theta}_{H_H^{-\rho}\to H_H^{\beta_1}}
\leq C_{\rho,\beta_1,q}R^{A_{\rho,\beta_1,q}}.
\]
The choices of $\ell$, $\sigma_1,\ldots,\sigma_\ell$,
and $q$ can be chosen independently of $\theta$.

\item
Set $J_\theta=P_\theta^{-(1+\rho)/2}$.
Since $P_\theta\geq I$, spectral calculus gives
$\|J_\theta\|_{\mathcal B_\theta\to L^2}\leq1$.
There exists $k\in C_c^\infty(N^u)$, independent of $\theta$, such that
\[
\norm{V_\theta^u(k)-J_\theta}_{\mathcal B_\theta\to L^2}<\frac18,
\quad
\norm{V_\theta^u(k)}_{\mathcal B_\theta\to L^2}
\leq\frac98.
\]
\end{enumerate}
The kernel in \textup{(iii)} depends on $\rho$ and the chosen unstable
basis, and is independent of the representation parameter $\theta$.
\end{lemma}

\begin{proof}
Recall that, for $|s|\leq1$, the norm on $H_H^s$ 
is equivalent to the sum of the local $L_y^2H_x^s$
norms in foliation charts, using a smooth partition of unity, 
where $x$ and $y$ denote the leaf and
transverse variables, respectively.

We first prove (i). 
Recall that $H=\exp(\mathfrak h)$, 
where $\mathfrak h=\Lie\langle\frakg^s,\frakg^u\rangle$. 
In each foliation chart, every point can be written
uniquely as $x=r^{-1}x_\perp$, where $r$ varies in
a sufficiently small neighborhood of the identity in $H$
and $x_\perp$ varies in a smooth submanifold of $M$
transverse to the $H$-orbits and of complementary dimension.

For $u=\exp U$ and $s=\exp S$, we have
\[
s^{-1}u^{-1}x=(r\exp U\exp S)^{-1}x_\perp.
\]
Thus, in the leaf variable $r$, we consider the family of
diffeomorphisms
\[
\gamma_{U,S}(r)=r\exp U\exp S,
\quad U\in\frakg^u,\ S\in\frakg^s.
\]
The first-order vector fields of this family and its inverse
family contain the left-invariant vector fields corresponding
to bases of $\frakg^u$ and $\frakg^s$, up to signs.
Since $\Lie\langle\frakg^s,\frakg^u\rangle=\mathfrak h$,
both families satisfy the finite-type curvature condition in
Definition \ref{common:def:finite-type} in local coordinates on $H$.

Since $M$ is compact, we choose finitely many foliation charts
and a subordinate smooth partition of unity $(\chi_i)$.
In each chart, choose a smooth compactly supported function
$\widetilde\chi_i$ equal to $1$ on a neighborhood of 
$\operatorname{supp}\chi_i$.
Choose sufficiently small neighborhoods $U_u$ and $U_s$ of
the identities in $N^u$ and $N^s$, respectively, so that
the points $x$ and $s^{-1}u^{-1}x$ lie in the same plaque of
the chosen chart whenever $x\in\operatorname{supp}\chi_i$, and
\[
\widetilde\chi_i(s^{-1}u^{-1}x)=1
\quad\text{for }x\in\operatorname{supp}\chi_i,
\ u\in U_u,\ s\in U_s.
\]
Let $\eta_0\in(0,1)$ be a common H\"older exponent of $B^s$
and $B^u$ on fixed compact parameter sets. 

Let $D_i$ be the projection of $\operatorname{supp}\chi_i$
onto the leaf coordinates in the $i$th chart.
Refine the chart cover and shrink the relatively compact
neighborhoods $U_u,U_s$ so that
\[
K_i=D_i\times\log\overline{U_u}\times\log\overline{U_s}
\]
is contained in an admissible neighborhood from
Lemma \ref{common:lem:finite-type} for the family
$\gamma_{U,S}$. 
These compact sets are fixed before choosing $k_u,k_s$.
In each chart, Lemma \ref{common:lem:finite-type}
provides $\rho_{*,i}>0$ such that the local estimates
hold for every $0<\rho<\rho_{*,i}$.
Set $\gamma=\min_i\rho_{*,i}>0$. 
The exponent $\gamma$ depends only on the chosen charts
and neighborhoods, the family $\gamma_{U,S}$,
the compact sets $K_i$, and the H\"older exponent $\eta_0$.
It is independent of $k_u,k_s$. 
For $k_u\in C_c^\infty(U_u)$ and $k_s\in C_c^\infty(U_s)$,
we have
\begin{align*}
&\chi_i(x)V_\theta^u(k_u)V_\theta^s(k_s)f(x)\\
=& \int_{N^u\times N^s}\chi_i(x)k_u(u)k_s(s)
e^{-i\langle\theta,B^u(x,u)+B^s(u^{-1}x,s)\rangle}
(\widetilde\chi_i f)(s^{-1}u^{-1}x)\,\rd u\,\rd s.
\end{align*}
By the joint H\"older regularity of $B^u$ and $B^s$,
and the smoothness of the other factors and coordinate densities,
the coefficient in this integral, expressed in local coordinates $(r,U,S)$, 
has $C^{\eta_0}$ norm bounded by $C_{k_u,k_s}R$,
uniformly in $x_\perp$ and $\theta$. 

The local amplitudes are supported in the fixed sets $K_i$.
Fix $0<\rho<\min\{\gamma,\eta_0\}$ and apply
Lemma \ref{common:lem:finite-type} in each foliation chart.
Integrating the estimates in the transverse variables, 
summing over the charts, and using the norm equivalence for $H_H^{-\rho}$, 
for every $f\in L^2(M)$, we have 
\[
\norm{V_\theta^u(k_u)V_\theta^s(k_s)f}_2
\leq C_{\rho,k_u,k_s}R\norm{f}_{H_H^{-\rho}}.
\]
By density, the operator extends uniquely from $H_H^{-\rho}$
to $L^2(M)$ with the same bound.

Now let $k_u\in C_c^\infty(N^u)$ and $k_s\in C_c^\infty(N^s)$.
Cover their supports by finitely many left translates of $U_u$
and right translates of $U_s$, respectively.
Using smooth partitions of unity, we may write
\[
k_u(u)=\sum_i k_{u,i}(a_i^{-1}u),\quad
k_s(s)=\sum_j k_{s,j}(sb_j^{-1}),
\]
where $a_i\in N^u$, $b_j\in N^s$,
$k_{u,i}\in C_c^\infty(U_u)$, and $k_{s,j}\in C_c^\infty(U_s)$. 
Changing variables in the unstable average and using
$V_\theta^u(a_i u)=V_\theta^u(a_i)V_\theta^u(u)$, we obtain
\begin{align}
V_\theta^u(k_u)
=\sum_i\int_{N^u}
k_{u,i}(a_i^{-1}u)V_\theta^u(u)\,\rd u
=\sum_i\int_{N^u}
k_{u,i}(u)V_\theta^u(a_i u)\,\rd u
=\sum_i V_\theta^u(a_i)V_\theta^u(k_{u,i}).
\end{align}
Similarly, using right invariance of Haar measure on $N^s$
and $V_\theta^s(sb_j)=V_\theta^s(s)V_\theta^s(b_j)$, we have
\begin{align}
V_\theta^s(k_s)
=\sum_j\int_{N^s}
k_{s,j}(sb_j^{-1})V_\theta^s(s)\,\rd s
=\sum_j\int_{N^s}
k_{s,j}(s)V_\theta^s(sb_j)\,\rd s
=\sum_j V_\theta^s(k_{s,j})V_\theta^s(b_j).
\end{align}
Thus, we obtain 
\[
V_\theta^u(k_u)V_\theta^s(k_s)
=\sum_{i,j}V_\theta^u(a_i)
V_\theta^u(k_{u,i})V_\theta^s(k_{s,j})V_\theta^s(b_j).
\]
Since $V_\theta^u(a_i)$ is unitary on $L^2(M)$
and $V_\theta^s(b_j)$ is bounded on $H_H^{-\rho}$ with norm
bounded by a fixed power of $R$, for some $A>0$, we obtain
\begin{align*}
\norm{V_\theta^u(k_u)V_\theta^s(k_s)}_{H_H^{-\rho}\to L^2}
\leq\sum_{i,j}
\norm{V_\theta^u(k_{u,i})V_\theta^s(k_{s,j})}_{H_H^{-\rho}\to L^2}
\norm{V_\theta^s(b_j)}_{H_H^{-\rho}\to H_H^{-\rho}}
\leq C_{\rho,k_u,k_s}R^{A_{\rho,k_u,k_s}}.
\end{align*}
The extension is unique by density of $L^2(M)$ in $H_H^{-\rho}$.
This proves (i) for the same range of $\rho$.

We now prove (ii).
Let $G_*$ be the subgroup of $H$ generated by $N^s\cup N^u$,
and set
\[
\mathfrak a:=\operatorname{span}
\{\Ad(w)Y:w\in G_*,\ Y\in\frakg^s\cup\frakg^u\}.
\]
Since $\mathfrak a$ contains $\frakg^s$ and $\frakg^u$ and
is invariant under $\Ad(\exp(tY))$ for every
$Y\in\frakg^s\cup\frakg^u$, differentiation at $t=0$ gives
$[Y,\mathfrak a]\subseteq\mathfrak a$.
Consequently, we have 
\[
\mathfrak h=\Lie\langle\frakg^s,\frakg^u\rangle
\subseteq\mathfrak a\subseteq\mathfrak h,
\]
and hence $\mathfrak a=\mathfrak h$.
We may therefore choose $w_i\in G_*$ and
$Y_i'\in\frakg^s\cup\frakg^u$, $1\leq i\leq m:=\dim H$,
such that $\{\Ad(w_i)Y_i':1\leq i\leq m\}$ is a basis of $\mathfrak h$. 
Since each $w_i$ and $w_i^{-1}$ can be written as a finite
product of elements of $N^s\cup N^u$, the product
\[
\prod_{i=1}^m w_i\exp(t_iY_i')w_i^{-1}
\]
can also be written as a finite product of elements
of $N^s\cup N^u$. 
Regarding each factor as an independent parameter, we obtain
\[
\mathcal P=N^{\sigma_1}\times\cdots\times N^{\sigma_\ell},
\quad \sigma_j\in\{s,u\},
\]
and the map
\[
E\colon\mathcal P\to H,\quad
E(g_1,\ldots,g_\ell)=g_1\cdots g_\ell.
\]
Let $\mathbf g_*$ be the parameter point corresponding to
$t_1=\cdots=t_m=0$. Then $E(\mathbf g_*)=e$ and
\[
\left.\frac{\rd}{\rd t_i}
\left(w_i\exp(t_iY_i')w_i^{-1}\right)\right|_{t_i=0}
=\Ad(w_i)Y_i'.
\]
Thus, the image of $\rd E_{\mathbf g_*}$ contains a basis of
$\mathfrak h$, so $\rd E_{\mathbf g_*}$ is surjective.
By continuity, we choose a relatively compact open neighborhood
$\mathcal U$ of $\mathbf g_*$ such that $\rd E_{\mathbf g}$ is
surjective for every $\mathbf g\in\overline{\mathcal U}$.
Since $E(\mathbf g_*)=e$, shrinking $\mathcal U$ if necessary,
we may also assume that
\[
\widetilde\chi_i(E(\mathbf g)^{-1}x)=1
\quad\text{for }x\in\operatorname{supp}\chi_i,
\ \mathbf g\in\overline{\mathcal U}.
\]
Choose a nonnegative function $q\in C_c^\infty(\mathcal U)$
with $\int_{\mathcal P}q(\mathbf g)\,\rd\mathbf g=1$.
All these choices are independent of $\theta$.
By the definition of $K_\theta$, we have
\begin{align*}
K_\theta f(x)
=\int_{\mathcal P}q(\mathbf g)
V_\theta^{\sigma_1}(g_1)\cdots
V_\theta^{\sigma_\ell}(g_\ell)f(x)\,\rd\mathbf g
=\int_{\mathcal P}q(\mathbf g)
e^{-i\langle\theta,B(x,\mathbf g)\rangle}
f(E(\mathbf g)^{-1}x)\,\rd\mathbf g,
\end{align*}
where
\[
B(x,\mathbf g)=\sum_{j=1}^\ell
B^{\sigma_j}((g_1\cdots g_{j-1})^{-1}x,g_j),
\]
with the empty product interpreted as the identity.
By the joint H\"older regularity of $B^s$ and $B^u$
and the smoothness of the group action, we have
\[
\norm{q e^{-i\langle\theta,B\rangle}}_{C^{\eta_0}}
\leq CR\norm{q}_{C^1},
\]
where $q$ is extended by zero outside $\mathcal U$. 
In each of the foliation charts chosen in (i), 
writing $x=r^{-1}x_\perp$, we have
\[
E(\mathbf g)^{-1}x=(rE(\mathbf g))^{-1}x_\perp.
\]

Consider the map
\[
\Phi\colon H\times\mathcal P\to H\times H,\quad
\Phi(r,\mathbf g)=(r,rE(\mathbf g)).
\]
Since $\rd E_{\mathbf g}$ is surjective on
$\overline{\mathcal U}$, $\Phi$ is a submersion on a
neighborhood of $H\times\overline{\mathcal U}$.
Fixing $x_\perp$ and working in local coordinates in the leaf
variables, by the constant rank theorem, a finite smooth
partition of unity, and Fubini's theorem, the pushforward measure
\[
\Phi_*\left(\chi_i(r^{-1}x_\perp)q(\mathbf g)
e^{-i\langle\theta,B(r^{-1}x_\perp,\mathbf g)\rangle}
\,\rd r\,\rd\mathbf g\right)
\]
is absolutely continuous with respect to $\rd r\,\rd r'$, 
where $\rd r$ and $\rd r'$ denote Lebesgue
measure in the chosen leaf coordinates. 
We denote its density by $k_{\theta,x_\perp}(r,r')$.
By the H\"older regularity of $B$ and the smoothness
of $\chi_i$ and $q$, we have
\[
\norm{\chi_i(r^{-1}x_\perp)q(\mathbf g)
e^{-i\langle\theta,B(r^{-1}x_\perp,\mathbf g)\rangle}
}_{C^{\eta_0}}
\leq CR
\]
uniformly in $x_\perp$. 
By the constant rank theorem, $\Phi$ is locally a coordinate projection.
Since the coordinate changes and the associated density factors are smooth, 
integration over the remaining coordinate variables 
on fixed compact sets gives
\[
\norm{k_{\theta,x_\perp}}_{C^{\eta_0}}\leq CR
\quad\text{uniformly in }x_\perp.
\]
By construction, the kernels $k_{\theta,x_\perp}$,
extended by zero, are supported in fixed compact
subsets of the Euclidean leaf coordinates and 
are measurable in $x_\perp$.

Fix $x_\perp$. For every $f\in C^\infty(M,\C)$ and
every smooth compactly supported test function $\psi$
in the leaf coordinates, by the definition of $K_\theta$
and the choice of $\widetilde\chi_i$, we have
\begin{align*}
\int\chi_i(x)K_\theta f(x)\psi(r)\,\rd r
&=\int\chi_i(r^{-1}x_\perp)
K_\theta f(r^{-1}x_\perp)\psi(r)\,\rd r\\
&=\int\int_{\mathcal P}
\chi_i(r^{-1}x_\perp)q(\mathbf g)
e^{-i\langle\theta,B(r^{-1}x_\perp,\mathbf g)\rangle}
f((rE(\mathbf g))^{-1}x_\perp)
\psi(r)\,\rd\mathbf g\,\rd r\\
&=\int\int_{\mathcal P}
\chi_i(r^{-1}x_\perp)q(\mathbf g)
e^{-i\langle\theta,B(r^{-1}x_\perp,\mathbf g)\rangle}
(\widetilde\chi_i f)((rE(\mathbf g))^{-1}x_\perp)
\psi(r)\,\rd\mathbf g\,\rd r\\
&=\int\int k_{\theta,x_\perp}(r,r')
(\widetilde\chi_i f)((r')^{-1}x_\perp)
\psi(r)\,\rd r'\,\rd r\\
&=\int\left(\int k_{\theta,x_\perp}(r,r')
(\widetilde\chi_i f)((r')^{-1}x_\perp)\,\rd r'\right)
\psi(r)\,\rd r. 
\end{align*}
Since $\psi$ is arbitrary, we obtain
\[
\chi_i(x)K_\theta f(x)
=\int k_{\theta,x_\perp}(r,r')
(\widetilde\chi_i f)((r')^{-1}x_\perp)\,\rd r'
\]
for almost every $r$, where $x=r^{-1}x_\perp$.

Fix $\beta_1>0$ such that $\beta_1+\rho<\eta_0$.
By the continuous embedding of $C^{\eta_0}$ functions with
fixed compact support into $H^{\beta_1+\rho}$, we have
\[
\norm{k_{\theta,x_\perp}}_{H^{\beta_1+\rho}}\leq CR.
\]
For fixed $x_\perp$, we write $H^s$ instead of
$H_x^s$ in \eqref{nil:eq:leafwise-norm-equivalence}
for the Sobolev space in the leaf variable $r$. 
For each fixed $x_\perp$, we define the integral operator
$T_{\theta,x_\perp}$ in the leaf coordinates by
\[
T_{\theta,x_\perp}F(r)
:=\int k_{\theta,x_\perp}(r,r')F(r')\,\rd r',
\quad F\in C_c^\infty(\R^m,\C).
\]
By the integral representation of $\chi_i K_\theta f$
established above, for every $f\in C^\infty(M,\C)$, we have
\[
(\chi_i K_\theta f)(r^{-1}x_\perp)
=T_{\theta,x_\perp}
\left((\widetilde\chi_i f)(\cdot^{-1}x_\perp)\right)(r)
\]
for almost every $r$.
Writing $\langle\xi\rangle=(1+|\xi|^2)^{1/2}$
for any Euclidean vector $\xi$, we have
\[
\langle\xi\rangle^{\beta_1}\langle\zeta\rangle^\rho
\leq\langle(\xi,\zeta)\rangle^{\beta_1+\rho}.
\] 
For $F\in C_c^\infty(\R^m,\C)$, 
by Fourier inversion and Fubini's theorem, we obtain
\begin{align*}
\mathcal{F}(T_{\theta,x_\perp}F)(\xi)
&=\iint_{\R^m\times\R^m}
e^{-i\langle r,\xi\rangle}
k_{\theta,x_\perp}(r,r')F(r')\,\rd r'\,\rd r\\
&=\frac{1}{(2\pi)^m}\int_{\R^m}
\left(\iint_{\R^m\times\R^m}
k_{\theta,x_\perp}(r,r')
e^{-i(\langle r,\xi\rangle-\langle r',\zeta\rangle)}
\,\rd r'\,\rd r\right)
\mathcal{F}F(\zeta)\,\rd\zeta\\
&=\frac{1}{(2\pi)^m}\int_{\R^m}
\mathcal{F}{k}_{\theta,x_\perp}(\xi,-\zeta)
\mathcal{F}F(\zeta)\,\rd\zeta, 
\end{align*}
where $\mathcal{F}{k}_{\theta,x_\perp}$ denotes the
Fourier transform of $k_{\theta,x_\perp}$
with respect to both leaf variables. 
Combining this with the Cauchy--Schwarz inequality, 
for almost every $\xi$, we obtain
\begin{align*}
|\mathcal{F}(T_{\theta,x_\perp}F)(\xi)|^2
&=\frac{1}{(2\pi)^{2m}}
\left|\int_{\R^m}
\langle\zeta\rangle^\rho
\mathcal{F}{k}_{\theta,x_\perp}(\xi,-\zeta)
\langle\zeta\rangle^{-\rho}
\mathcal{F}F(\zeta)\,\rd\zeta\right|^2\\
&\leq\frac{1}{(2\pi)^{2m}}
\left(\int_{\R^m}
\langle\zeta\rangle^{2\rho}
|\mathcal{F}{k}_{\theta,x_\perp}(\xi,-\zeta)|^2
\,\rd\zeta\right)
\left(\int_{\R^m}
\langle\zeta\rangle^{-2\rho}
|\mathcal{F}F(\zeta)|^2\,\rd\zeta\right)\\
&=\frac{1}{(2\pi)^m}\norm{F}_{H^{-\rho}}^2
\int_{\R^m}\langle\zeta\rangle^{2\rho}
|\mathcal{F}{k}_{\theta,x_\perp}(\xi,-\zeta)|^2
\,\rd\zeta.
\end{align*}

Multiplying both sides by $\langle\xi\rangle^{2\beta_1}$
and integrating with respect to $\xi$, we obtain
\begin{align*}
\norm{T_{\theta,x_\perp}F}_{H^{\beta_1}}^2
&=\frac{1}{(2\pi)^m}
\int_{\R^m}\langle\xi\rangle^{2\beta_1}
|\mathcal{F}(T_{\theta,x_\perp}F)(\xi)|^2\,\rd\xi\\
&\leq\frac{\norm{F}_{H^{-\rho}}^2}{(2\pi)^{2m}}
\iint_{\R^m\times\R^m}
\langle\xi\rangle^{2\beta_1}\langle\zeta\rangle^{2\rho}
|\mathcal{F}{k}_{\theta,x_\perp}(\xi,\zeta)|^2
\,\rd\xi\,\rd\zeta\\
&\leq\frac{\norm{F}_{H^{-\rho}}^2}{(2\pi)^{2m}}
\iint_{\R^m\times\R^m}
\langle(\xi,\zeta)\rangle^{2(\beta_1+\rho)}
|\mathcal{F}{k}_{\theta,x_\perp}(\xi,\zeta)|^2
\,\rd\xi\,\rd\zeta\\
&=\norm{F}_{H^{-\rho}}^2
\norm{k_{\theta,x_\perp}}_{H^{\beta_1+\rho}}^2
\leq CR^2\norm{F}_{H^{-\rho}}^2.
\end{align*}
By density, $T_{\theta,x_\perp}$ extends uniquely
to a bounded operator from $H^{-\rho}$ to $H^{\beta_1}$,
with
\[
\norm{T_{\theta,x_\perp}}_{H^{-\rho}\to H^{\beta_1}}\leq CR,\quad 
\text{ uniformly in } \quad x_\perp. 
\]
Then, by the integral representation of
$\chi_i K_\theta f$, for every $f\in C^\infty(M,\C)$, we obtain
\begin{align*}
\norm{(\chi_i K_\theta f)(\cdot^{-1}x_\perp)}_{H^{\beta_1}}
=\norm{T_{\theta,x_\perp}
\left((\widetilde\chi_i f)(\cdot^{-1}x_\perp)\right)}_{H^{\beta_1}}
\leq CR\norm{(\widetilde\chi_i f)(\cdot^{-1}x_\perp)}_{H^{-\rho}}.
\end{align*}
Integrating the squares of these estimates in the transverse
coordinates and summing over $i$, by the norm equivalence
\eqref{nil:eq:leafwise-norm-equivalence} and the boundedness
of multiplication by $\widetilde\chi_i$, we obtain 
\begin{align*}
\norm{K_\theta f}_{H_H^{\beta_1}}^2
&\leq C\sum_i\int
\norm{(\chi_i K_\theta f)(\cdot^{-1}x_\perp)}_{H^{\beta_1}}^2
\,\rd x_\perp\\
&\leq CR^2\sum_i\int
\norm{(\widetilde\chi_i f)(\cdot^{-1}x_\perp)}_{H^{-\rho}}^2
\,\rd x_\perp
\leq CR^2\norm{f}_{H_H^{-\rho}}^2.
\end{align*}
Therefore, we conclude that 
\[
\norm{K_\theta f}_{H_H^{\beta_1}}\leq CR\norm{f}_{H_H^{-\rho}}.
\]
By density of $C^\infty(M,\C)$ in $H_H^{-\rho}$,
$K_\theta$ extends uniquely to a bounded operator
from $H_H^{-\rho}$ to $H_H^{\beta_1}$.
Since $K_\theta$ is bounded on $L^2(M)$ and
$H_H^{\beta_1}\hookrightarrow L^2(M)$, this extension
coincides with the original operator on $L^2(M)$. 
This proves (ii).

Finally, we prove (iii).
Set $a=(1+\rho)/2$ and $b=\rho/2$.
Since $P_\theta\geq I$, we have
\[
\norm{J_\theta f}_2
=\norm{P_\theta^{-1/2}P_\theta^{-b}f}_2
\leq\norm{f}_{\mathcal B_\theta}
\]
for every $f\in L^2(M)$.
By density, $J_\theta$ extends uniquely to a bounded operator
from $\mathcal B_\theta$ to $L^2(M)$ with norm at most $1$. 
Choose $\chi\in C_c^\infty(\R)$ such that $0\leq\chi\leq1$
and $\chi=1$ on $[0,1]$. For $L>1$, we define
\[
F_L(\lambda)=\chi(\lambda/L)(1+\lambda)^{-a},
\quad \lambda\geq0.
\]
By the spectral theorem (see \cite[Theorem VIII.6]{RS72}), the operator
$(P_\theta^{-a}-F_L(P_\theta-I))P_\theta^b$, initially defined
on $\cD(P_\theta^b)$, has a bounded extension to $L^2(M)$
satisfying
\begin{align*}
\norm{(P_\theta^{-a}-F_L(P_\theta-I))P_\theta^b}_{L^2\to L^2}
\leq\sup_{\lambda\geq0} |1-\chi(\lambda/L)|(1+\lambda)^{-1/2}
\leq(1+L)^{-1/2}.
\end{align*}
Choose $L$ sufficiently large, independently of $\theta$,
so that $(1+L)^{-1/2}<1/16$.

Set $d_u=\dim\frakg^u$ and let
\[
\Delta=-\sum_{j=1}^{d_u}Y_j^2
\]
be the left-invariant sub-Laplacian on $N^u$.
We record the representation argument in a form also
used in Lemma \ref{flow:lem:kernel}.
Let $\pi$ be a strongly continuous unitary representation
of $N^u$ on a Hilbert space $\mathcal H_\pi$.
For $1\leq j\leq d_u$, let $A_j$ be the skew-adjoint
generator of $t\mapsto\pi(\exp(tY_j))$.
On smooth vectors of $\pi$, we have $A_j=\rd\pi(Y_j)$.

Let $P_\pi$ be the positive self-adjoint operator
associated with the closed form
\[
\mathfrak p_\pi(v,f)
=\langle v,f\rangle
+\sum_{j=1}^{d_u}\langle A_jv,A_jf\rangle,
\quad 
v,f\in\bigcap_{j=1}^{d_u}\mathcal D(A_j).
\]
For $\pi=V_\theta^u$, this operator is $P_\theta$. 
For $\varphi\in L^1(N^u)$, we define 
\[
\pi(\varphi):=\int_{N^u}\varphi(g)\pi(g^{-1})\,\rd g.
\]
Since $N^u$ is a connected nilpotent Lie group,
it has polynomial growth.
Since $F_L\in\mathcal S([0,\infty))$, by
\cite[Theorem 1.1]{MRT}, the operator
$F_L(\Delta)$ has a convolution kernel
$r_L\in\Sch(N^u)$, independent of $\theta$.
Since $F_L$ is continuous and $r_L\in L^1(N^u)$,
it follows from \cite[Proposition 1.5]{MRT} that
\[
\pi(r_L)=F_L(\overline{\rd\pi(\Delta)}),
\]
where $\overline{\rd\pi(\Delta)}$ denotes the self-adjoint closure
of $\rd\pi(\Delta)$ on the space of smooth vectors of $\pi$ 
(see \cite[the discussion following Proposition 1.5]{MRT}). 
For every smooth vector $f$ of $\pi$ and every
$\displaystyle v\in\bigcap_{j=1}^{d_u}\mathcal D(A_j)$,
skew-adjointness gives
\[
\mathfrak p_\pi(v,f)
=\left\langle v,
\left(I-\sum_{j=1}^{d_u}A_j^2\right)f\right\rangle
=\langle v,(I+\rd\pi(\Delta))f\rangle.
\]
By the characterization of the operator associated
with a closed form, $f\in\mathcal D(P_\pi)$ and
\[
P_\pi f=(I+\rd\pi(\Delta))f.
\]
Since smooth vectors form a core for
$\overline{\rd\pi(\Delta)}$ and $P_\pi$ is closed,
\[
I+\overline{\rd\pi(\Delta)}\subseteq P_\pi.
\]
Both operators are self-adjoint, so they are equal.
Consequently,
\begin{equation}\label{common:eq:kernel-form}
P_\pi=I+\overline{\rd\pi(\Delta)},\quad
\pi(r_L)=F_L(P_\pi-I).
\end{equation}

Let $\displaystyle \Delta_R=-\sum_{j=1}^{d_u}(Y_j^R)^2$, where 
$\displaystyle Y_j^R\varphi(g)=\left.\frac{\rd}{\rd t}
\varphi(\exp(tY_j)g)\right|_{t=0}$.
Choose a sequence $(r_{L,m})_{m\geq1}$ in $C_c^\infty(N^u)$
converging to $r_L$ in the Schwartz topology. In particular, we have 
\[
\norm{(I+\Delta_R)(r_L-r_{L,m})}_{L^1}\to0
\]
as $m\to\infty$.
For every $\varphi\in\mathcal S(N^u)$, unitarity gives
$\|\pi(\varphi)\|_{\mathcal H_\pi\to\mathcal H_\pi}\leq\|\varphi\|_{L^1}$.
By the definition of $\pi$, we have
\[
\pi(\varphi)\pi(\exp(tY_j))=
\int_{N^u}\varphi(\exp(tY_j)g)\pi(g^{-1})\,\rd g.
\]
Differentiating twice at $t=0$ on the smooth vectors of $\pi$
gives
\[
\pi(\varphi)P_\pi f=\pi((I+\Delta_R)\varphi)f.
\]
By \eqref{common:eq:kernel-form}, for every $f\in\mathcal D(P_\pi)$
there exists a sequence of smooth vectors $f_n$ such that
\[
\|f_n-f\|_{\mathcal H_\pi}
+\|P_\pi f_n-P_\pi f\|_{\mathcal H_\pi}\to 0.
\]
Passing to the limit, the preceding identity therefore holds
for every $f\in\mathcal D(P_\pi)$.
 The $L^1$ bound gives
\begin{equation}\label{common:eq:kernel-weight}
\begin{aligned}
\|\pi(\varphi)P_\pi\|_{\mathcal H_\pi\to\mathcal H_\pi}
&\leq \|(I+\Delta_R)\varphi\|_{L^1(N^u)},\\
\|\pi(\varphi)P_\pi^b\|_{\mathcal H_\pi\to\mathcal H_\pi}
&\leq \|(I+\Delta_R)\varphi\|_{L^1(N^u)},
\quad 0<b<1.
\end{aligned}
\end{equation}
When $\pi=V_\theta^u$, we have $\mathcal H_\pi=L^2(M)$,
so the norms on the left-hand side are operator norms
from $L^2(M)$ to $L^2(M)$.
For the second estimate, apply the first to $P_\pi^{b-1}f$ for
$f\in\cD(P_\pi^b)$: this vector belongs to $\cD(P_\pi)$ and
$\|P_\pi^{b-1}\|\leq1$. Both estimates extend by density to bounded
operators on $\mathcal H_\pi$. These facts use only the nilpotent
group, its chosen basis, and unitarity, so the bounds are uniform in
the representation.

Return now to $\pi=V_\theta^u$ and $P_\pi=P_\theta$.
Taking $\varphi=r_L-r_{L,m}$, we obtain
\[
\norm{(\pi(r_L)-\pi(r_{L,m}))P_\theta^b}_{L^2\to L^2}
\leq\norm{(I+\Delta_R)(r_L-r_{L,m})}_{L^1}\to0
\]
uniformly in $\theta$ as $m\to\infty$. 
Since $\pi(r_L)=F_L(P_\theta-I)$, by the triangle
inequality, we obtain
\begin{align*}
&\norm{(P_\theta^{-a}-\pi(r_{L,m}))P_\theta^b}_{L^2\to L^2}\\
\leq &
\norm{(P_\theta^{-a}-F_L(P_\theta-I))P_\theta^b}_{L^2\to L^2}
+\norm{(\pi(r_L)-\pi(r_{L,m}))P_\theta^b}_{L^2\to L^2}\\
\leq & (1+L)^{-1/2}
+\norm{(I+\Delta_R)(r_L-r_{L,m})}_{L^1}
\end{align*}
Since $\norm{(I+\Delta_R)(r_L-r_{L,m})}_{L^1}\to0$ as $m\to\infty$,
we can choose $m$ sufficiently large, independently of $\theta$, such that
\[
\norm{(P_\theta^{-a}-\pi(r_{L,m}))P_\theta^b}_{L^2\to L^2}<\frac{1}{8}.
\] 
Since $N^u$ is unimodular, the compactly supported smooth kernel
$k(g):=r_{L,m}(g^{-1})$ satisfies
\begin{align*}
\pi(r_{L,m})
=\int_{N^u}r_{L,m}(g)\pi(g^{-1})\,\rd g
=\int_{N^u}r_{L,m}(h^{-1})\pi(h)\,\rd h
=\int_{N^u}k(h)V_\theta^u(h)\,\rd h
=V_\theta^u(k).
\end{align*}
For $f\in L^2(M)$, write $f=P_\theta^bP_\theta^{-b}f$ in the
weighted estimate just proved. Since
$\|P_\theta^{-b}f\|_2=\|f\|_{\mathcal B_\theta}$, it follows that
\[
\|(J_\theta-V_\theta^u(k))f\|_2
\leq\|(P_\theta^{-a}-\pi(r_{L,m}))P_\theta^b\|
\|f\|_{\mathcal B_\theta}.
\]
By density, the difference extends from $\mathcal B_\theta$ to $L^2$
with norm strictly below $1/8$. Since
$\|J_\theta\|_{\mathcal B_\theta\to L^2}\leq1$, we also have
$\|V_\theta^u(k)\|_{\mathcal B_\theta\to L^2}\leq9/8$.
This completes the proof.
\end{proof}

\subsubsection{Regularization of an approximate eigenfunction}

\begin{proposition}[Leafwise regularization with a lower norm bound]
\label{nil:prop:regularize}
Assume the nilmanifold setting of \S \ref{nil:application}.
Let $R=2+|\theta|$, and let $K_s\subset N^s$ and $K_u\subset N^u$
be fixed compact neighborhoods of the identities,
with $K_s$ as in the construction of $\mathcal E_\theta$.
For $\mathfrak N=(\rho,\beta_1,K_s,K_u)$, there exist constants
$c_{\mathfrak N},C_{\mathfrak N},B_{\mathfrak N}>0$ and
$\eta=\beta_1/[2(\beta_1+\rho)]>0$, 
independent of $\theta$, $z$, and $h$, such that the following holds.
Let $z\in\C$ satisfy $|z|=1$, and let
$h\in\mathcal E_\theta$ satisfy
$\norm{h}_{\mathcal E_\theta}=1$.
Set $\delta=\norm{(U_\theta-z)h}_{\mathcal E_\theta}$.
Then at least one of the following alternatives holds:
\begin{itemize}
\item[(i)] $\delta\geq c_{\mathfrak N}R^{-B_{\mathfrak N}}$.

\item[(ii)]
There exists $v\in L^2(M)$ with $\norm{v}_2=1$ such that
\begin{align}
\label{nil:eq:almostinv}
\sup_{g\in K_\sigma}\norm{V_\theta^\sigma(g)v-v}_2
\leq
C_{\mathfrak N}R^{B_{\mathfrak N}}\delta^\eta,
\quad \sigma=s,u.
\end{align}
\end{itemize}
Moreover, the same $v$ satisfies \eqref{nil:eq:almostinv}
on any prescribed fixed compact subsets of $N^s$ and $N^u$,
with the same exponents $B_{\mathfrak N}$ and $\eta$ and with
$C_{\mathfrak N}$ replaced by
$C_{\mathfrak N,K'_s,K'_u}$ for prescribed compact sets
$K'_s\subset N^s$ and $K'_u\subset N^u$.
\end{proposition}

\begin{remark}
Recall that $\eta_0\in(0,1)$ is a common H\"older exponent 
of $B^s$ and $B^u$ on fixed compact parameter sets. 
The exponents $\rho,\beta_1>0$ are chosen as in
Lemma \ref{nil:lem:smoothing}, with $\beta_1$ 
decreased if necessary so that $\beta_1<\eta_0$.
One may take $\displaystyle \eta=\frac{\beta_1}{2(\beta_1+\rho)}$.
\end{remark}

\begin{proof}
\smallskip\noindent{\bf Step 1. Stable invariance and the initial norm.}
By \eqref{nil:eq:Econtract}, $|z|=1$ and 
$\delta=\norm{U_\theta h-zh}_{\mathcal E_\theta}$, we obtain 
\begin{align}
p_1(h)
=p_1(zh)
\leq p_1(U_\theta h)+\delta
\leq \kappa p_1(h)+\delta.
\end{align}
This implies that 
\begin{equation}\label{nil:prop:regularize-(1)}
p_1(h)\le\frac{\delta}{1-\kappa}.
\end{equation} 

For $f\in C^\infty(M,\C)$ and $g=\exp Z\in K_s$,
write $Z=\sum_j z_jX_j$ in the fixed orthonormal
stable basis. In $\mathcal B_\theta$,
\[
V_\theta^s(g)f-f
=\int_0^1
V_\theta^s(\exp(tZ))D_{\theta,Z}^sf\,\rd t.
\]
Since $K_s$ is an exponential ball,
$\exp(tZ)\in K_s$ for every $0\leq t\leq1$.
Using $D_{\theta,Z}^s=\sum_jz_jD_{\theta,X_j}^s$
and the Cauchy--Schwarz inequality, we obtain
\begin{align}
\|V_\theta^s(g)f-f\|_{\mathcal B_\theta}
\leq |Z|\int_0^1 \left(\sum_j \|V_\theta^s(\exp(tZ)) 
D_{\theta,X_j}^sf\|_{\mathcal B_\theta}^2 \right)^{1/2}\,\rd t 
\leq |Z|p_1(f).
\end{align}
Taking the supremum over $g\in K_s$ gives
\begin{equation}\label{nil:prop:regularize-(2)}
\sup_{g\in K_s}
\|V_\theta^s(g)f-f\|_{\mathcal B_\theta}
\leq C_{K_s}p_1(f).
\end{equation}
By density of smooth functions in $\mathcal E_\theta$
and the definition of $p_0$, this estimate extends
to every $h\in\mathcal E_\theta$.
Applying \eqref{nil:prop:regularize-(1)}, we obtain
\begin{align}\label{nil:eq:stableinv}
\sup_{g\in K_s}
\|V_\theta^s(g)h-h\|_{\mathcal B_\theta}
\leq C_{\mathfrak N}\delta.
\end{align}
Since $p_1(h)\leq C_{\mathfrak N}\delta$, by the definition of $p_0$,
we have
\begin{align}
p_0(h)
=\sup_{g\in K_s}\norm{V_\theta^s(g)h}_{\mathcal B_\theta}
\leq\norm{h}_{\mathcal B_\theta}
+\sup_{g\in K_s}\norm{V_\theta^s(g)h-h}_{\mathcal B_\theta}
\leq\norm{h}_{\mathcal B_\theta}+C_{\mathfrak N}\delta.
\end{align} 
Together with
$p_0(h)+p_1(h)=\norm{h}_{\mathcal E_\theta}=1$ and
\eqref{nil:prop:regularize-(1)}, this yields
\begin{align}\label{nil:prop:regularize-(3)}
\norm{h}_{\mathcal B_\theta}
\ge1-C_{\mathfrak N}\delta.
\end{align}

\smallskip\noindent{\bf Step 2. Regularization in the unstable directions.}
We write $\displaystyle J_\theta=P_\theta^{-(1+\rho)/2}$.
Since $U_\theta$ is a contraction on $\mathcal B_\theta$, we obtain 
\begin{align}\label{nil:prop:regularize-(4)}
0
\leq \norm{h}_{\mathcal B_\theta}^2
-\norm{U_\theta h}_{\mathcal B_\theta}^2
\leq \left(\norm{h}_{\mathcal B_\theta}
+\norm{U_\theta h}_{\mathcal B_\theta}\right)
\norm{U_\theta h-zh}_{\mathcal B_\theta}
\leq 2\norm{(U_\theta-z)h}_{\mathcal E_\theta}
=2\delta.
\end{align}
Since $x\mapsto x^{-\rho}$ is operator monotone
decreasing for $0<\rho<1$, by \eqref{nil:eq:intertwine-2}, we have
\[
U_\theta^*P_\theta^{-\rho}U_\theta
\leq \left(I+\lambda^2(P_\theta-I)\right)^{-\rho},
\quad \lambda>1.
\]
By the definition of $\|\cdot\|_{\cB_\theta}$
and the preceding operator inequality, for every $f\in L^2(M)$, we have
\begin{align}
\|f\|_{\cB_\theta}^2-\|U_\theta f\|_{\cB_\theta}^2
&=\langle f,(P_\theta^{-\rho}
-U_\theta^*P_\theta^{-\rho}U_\theta)f\rangle_{L^2}\\
&\geq \left\langle f,\left(P_\theta^{-\rho}
-\left(I+\lambda^2(P_\theta-I)\right)^{-\rho}\right)f
\right\rangle_{L^2}.
\end{align}

For $t\ge1$, we define
$\displaystyle m(t)=t^{-\rho}
-\left(1+\lambda^2(t-1)\right)^{-\rho}$.
For $\lambda>1$, there exists a constant $c_{\rho,\lambda}>0$,
depending only on $\rho$ and $\lambda$, such that
\begin{equation}\label{nil:prop:regularize-(5)}
m(t)\geq c_{\rho,\lambda}(t-1)t^{-1-\rho},
\quad t\ge1.
\end{equation}
Indeed, writing $x=1-t^{-1}\in[0,1]$, the mean value theorem gives
\[
1-(1+(\lambda^2-1)x)^{-\rho}
\geq\rho(\lambda^2-1)\lambda^{-2\rho-2}x.
\]
Multiplication by $t^{-\rho}$ proves the claim.
Fix $h\in\mathcal B_\theta$, and put
$y=P_\theta^{-\rho/2}h\in L^2(M)$.
Then we have $\norm{h}_{\mathcal B_\theta}=\norm{y}_2$ and
$J_\theta h=P_\theta^{-1/2}y$.
By \eqref{nil:prop:regularize-(5)} and the spectral theorem,
we have
\[
m(P_\theta)
\geq c_{\rho,\lambda}
P_\theta^{-\rho/2}(I-P_\theta^{-1})P_\theta^{-\rho/2}.
\]
Consequently, for every $f\in L^2(M)$, we obtain
\begin{align}
\norm{f}_{\mathcal B_\theta}^2
-\norm{U_\theta f}_{\mathcal B_\theta}^2
\geq\langle f,m(P_\theta)f\rangle_{L^2}
\geq c_{\rho,\lambda}
\left\langle P_\theta^{-\rho/2}f,
(I-P_\theta^{-1})P_\theta^{-\rho/2}f
\right\rangle_{L^2}.
\end{align}
By density of $L^2(M)$ in $\mathcal B_\theta$,
the quadratic-form inequality extends to $\mathcal B_\theta$.
We now apply it to the vector $h$ in the proposition,
with $\|h\|_{\mathcal E_\theta}=1$, and set
$y=P_\theta^{-\rho/2}h$.
Using \eqref{nil:prop:regularize-(4)}, we obtain 
\begin{align}\label{nil:prop:regularize-(6)}
\left\langle y,(I-P_\theta^{-1})y\right\rangle_{L^2}
\leq C_{\mathfrak N}
\left(\norm{h}_{\mathcal B_\theta}^2
-\norm{U_\theta h}_{\mathcal B_\theta}^2\right)
\leq C_{\mathfrak N}\delta.
\end{align} 
Since
$\displaystyle P_\theta-I
=\sum_j(D_{\theta,Y_j}^u)^*D_{\theta,Y_j}^u$,
the spectral theorem gives
\begin{align}\label{nil:prop:regularize-(7)}
\sum_j\norm{D_{\theta,Y_j}^uJ_\theta h}_2^2
=\norm{(P_\theta-I)^{1/2}J_\theta h}_2^2
=\left\langle y,(I-P_\theta^{-1})y\right\rangle_{L^2}
\leq C_{\mathfrak N}\delta.
\end{align}

Furthermore,
\begin{align}
\norm{h}_{\mathcal B_\theta}^2-\norm{J_\theta h}_2^2
=\left\langle y,(I-P_\theta^{-1})y\right\rangle_{L^2}
\leq C_{\mathfrak N}\delta.
\end{align}
Combining this with \eqref{nil:prop:regularize-(3)}, 
whenever $\delta$ is sufficiently small, we obtain
\begin{equation}\label{nil:prop:regularize-(8)}
\norm{J_\theta h}_2\geq1-C_{\mathfrak N}\delta.
\end{equation}

Moreover, the inequality 
$\displaystyle 
\left(1-t^{-(1+\rho)/2}\right)^2\leq (1-t^{-1})$
for $t\geq1$ implies
\begin{align}
\norm{h-J_\theta h}_{\mathcal B_\theta}^2
=\left\langle y,
\left(I-P_\theta^{-(1+\rho)/2}\right)^2y
\right\rangle_{L^2}
\leq \left\langle y,(I-P_\theta^{-1})y\right\rangle_{L^2}
\leq C_{\mathfrak N}\delta.
\end{align}
Thus, we conclude that 
\begin{align}\label{nil:eq:Jbounds}
\sum_j\norm{D_{\theta,Y_j}^uJ_\theta h}_2^2
&\leq C_{\mathfrak N}\delta,\quad
\norm{J_\theta h}_2
\geq1-C_{\mathfrak N}\delta,\quad
\norm{h-J_\theta h}_{\mathcal B_\theta}
\leq C_{\mathfrak N}\sqrt{\delta}.
\end{align}
The bounds in \eqref{nil:eq:Jbounds} apply to the
normalized vector $h$ in the proposition.

\smallskip\noindent{\bf Step 3. Invariance under fixed finite words.}
We now establish approximate invariance under unstable translations.

Fix a compact subset $K_u\subset N^u$.
Every element of $K_u$ can be joined
to the identity by a path consisting
of a uniformly bounded number of
segments of one-parameter subgroups
generated by the fixed basis
$Y_1,\ldots,Y_{d_u}$, with uniformly
bounded parameters.

Since $V_\theta^u$ is a unitary representation on $L^2(M)$,
integrating the infinitesimal generators along these paths 
and using \eqref{nil:eq:Jbounds} gives
\begin{equation}\label{nil:prop:regularize-(9)}
\sup_{g\in K_u}
\norm{V_\theta^u(g)J_\theta h-J_\theta h}_2
\leq C_{\mathfrak N}\sqrt{\delta}.
\end{equation}
The embedding
\eqref{nil:eq:embedding} gives
\begin{equation}\label{nil:prop:regularize-(10)}
\norm{h-J_\theta h}_{H_H^{-\rho}}
\leq C_{\mathfrak N}R^\rho\sqrt{\delta}.
\end{equation}
Moreover, the twisted translations $V_\theta^\sigma(g)$,
$\sigma=s,u$, act boundedly on $H_H^{-\rho}$,
with operator norms bounded by a fixed power of $R$ on fixed
compact parameter sets.
Combining 
\begin{align}
V_\theta^u(g)h-h
=V_\theta^u(g)(h-J_\theta h)
+\left(V_\theta^u(g)J_\theta h-J_\theta h\right)
+(J_\theta h-h),
\end{align}
together with
\eqref{nil:prop:regularize-(9)},
\eqref{nil:prop:regularize-(10)}, and
$\norm{f}_{H_H^{-\rho}}\le\norm{f}_2$
for $f\in L^2(M)$, we obtain
\begin{equation}\label{nil:prop:regularize-(11)}
\sup_{g\in K_u}
\norm{V_\theta^u(g)h-h}_{H_H^{-\rho}}
\leq
C_{\mathfrak N}
R^{A_{1,\mathfrak N}}\sqrt{\delta}
\end{equation}
for some fixed $A_{1,\mathfrak N}>0$. 
Similarly, by \eqref{nil:eq:stableinv}
and \eqref{nil:eq:embedding}, we have
\begin{align}\label{nil:prop:regularize-(12)}
\sup_{g\in K_s}
\norm{V_\theta^s(g)h-h}_{H_H^{-\rho}}
&\leq C_{\mathfrak N}R^\rho
\sup_{g\in K_s}
\norm{V_\theta^s(g)h-h}_{\mathcal B_\theta}\\
&\leq C_{\mathfrak N}R^\rho\delta.
\end{align} 

Let $F_s\subset N^s$ be the union of the stable-coordinate
projections of the support of the density $q$ from
Lemma \ref{nil:lem:smoothing}(ii). This is a fixed compact set,
which need not be contained in $K_s$.
We therefore extend \eqref{nil:prop:regularize-(12)} to $F_s$.
Since $K_s$ contains a neighborhood of the identity and $N^s$
is connected, there exists an integer $m\geq1$ such that
$F_s\subset K_s^m$. For $g=h_1\cdots h_m$, with $h_j\in K_s$,
the telescoping identity gives
\[
V_\theta^s(g)h-h
=
\sum_{j=1}^m
V_\theta^s(h_1\cdots h_{j-1})
\left(V_\theta^s(h_j)h-h\right).
\]
The prefixes $h_1\cdots h_{j-1}$ range over a fixed compact subset
of $N^s$. Their operator norms on $H_H^{-\rho}$ are bounded by
a fixed power of $R$. Hence \eqref{nil:prop:regularize-(12)} implies
\[
\sup_{g\in F_s}
\norm{V_\theta^s(g)h-h}_{H_H^{-\rho}}
\leq
C_{\mathfrak N,F_s}
R^{A_{\mathfrak N,F_s}}\delta.
\]

Fix a compact family $\mathcal F$ of stable--unstable
words of uniformly bounded length.
The preceding finite-product argument extends the stable
estimate to the compact sets occurring in $\mathcal F$;
the unstable estimate likewise holds on these compact sets.

For $\mathbf g=(g_1,\ldots,g_\ell)\in\mathcal F$,
write $V_j$ for the corresponding twisted translation
and set $V_\theta(\mathbf g)=V_1\cdots V_\ell$.
The telescoping identity
\[
V_\theta(\mathbf g)h-h
=\sum_{j=1}^{\ell}V_1\cdots V_{j-1}(V_jh-h),
\]
together with the polynomial bounds for the partial
products on $H_H^{-\rho}$, gives, for $0\leq\delta\leq1$,
\begin{align}\label{nil:eq:wordinv}
\sup_{\mathbf g\in\mathcal F}
\|V_\theta(\mathbf g)h-h\|_{H_H^{-\rho}}
\leq
C_{\mathfrak N,\mathcal F}
R^{A_{\mathfrak N,\mathcal F}}\sqrt{\delta}.
\end{align}

For the subsequent applications, fix $\mathcal F$ to
consist of the words in $\operatorname{supp}q$ and
the single translations in $K_s\cup K_u$, where $q$
is the density from Lemma \ref{nil:lem:smoothing}\textup{(ii)}.
We absorb the dependence on this fixed family into
the constants and exponents below.

\smallskip\noindent
{\bf Step 4. A lower norm bound before normalization.}
Choose a fixed nonnegative smooth probability density
$k_s\in C_c^\infty(N^s)$ supported in $K_s$, 
and set $S_\theta=V_\theta^s(k_s)$.
Let $k\in C_c^\infty(N^u)$ be the
kernel provided by
Lemma \ref{nil:lem:smoothing}(iii).
By \eqref{nil:eq:stableinv}
and the positivity and normalization of $k_s$, we obtain 
\begin{align}\label{nil:prop:regularize-(13)}
\norm{S_\theta h-h}_{\mathcal B_\theta}
\leq \int_{N^s}k_s(g)
\norm{V_\theta^s(g)h-h}_{\mathcal B_\theta}\,\rd g
\leq C_{\mathfrak N}\delta.
\end{align}
Combining this with Lemma \ref{nil:lem:smoothing}(iii), we have 
\begin{align}
\norm{V_\theta^u(k)S_\theta h-J_\theta h}_2
\leq \norm{V_\theta^u(k)(S_\theta h-h)}_2
+\norm{(V_\theta^u(k)-J_\theta)h}_2
\leq C_{\mathfrak N}\delta
+\frac18\norm{h}_{\mathcal B_\theta}.
\end{align}
On the other hand, 
combining this with \eqref{nil:eq:Jbounds} and
$\norm{h}_{\mathcal B_\theta}\leq p_0(h)\le1$, we obtain
\begin{align}
\norm{V_\theta^u(k)S_\theta h}_2
\geq \norm{J_\theta h}_2
-\frac18\norm{h}_{\mathcal B_\theta}
-C_{\mathfrak N}\delta
\geq \frac78-C_{\mathfrak N}\delta.
\end{align}
Thus, for all sufficiently small $\delta$, we have 
\begin{equation}\label{nil:prop:regularize-(15)}
\norm{V_\theta^u(k)S_\theta h}_2\geq\frac12.
\end{equation}

By Lemma \ref{nil:lem:smoothing}(i),
the composite operator satisfies 
$\displaystyle 
\norm{V_\theta^u(k)S_\theta}_{H_H^{-\rho}\to L^2}
\leq C_{\mathfrak N}R^{A_{3,\mathfrak N}}$
for some fixed $A_{3,\mathfrak N}>0$.
The operator defined on
$\mathcal E_\theta$ agrees with
this extension by density.
Hence \eqref{nil:prop:regularize-(15)} implies
\begin{align}
\frac12
\leq\norm{V_\theta^u(k)S_\theta h}_2
\leq
C_{\mathfrak N}R^{A_{3,\mathfrak N}}
\norm{h}_{H_H^{-\rho}}.
\end{align} 
Therefore, for a fixed $c_{1,\mathfrak N}>0$ we conclude that
\begin{equation}\label{nil:prop:regularize-(16)}
\norm{h}_{H_H^{-\rho}}
\geq
c_{1,\mathfrak N}R^{-A_{3,\mathfrak N}}.
\end{equation}

Let $K_\theta$ be the averaging operator constructed
in Lemma \ref{nil:lem:smoothing}(ii), namely
\[
K_\theta h=\int_{\mathcal P}q(\mathbf g)
V_\theta(\mathbf g)h\,\rd\mathbf g,
\]
where $q\in C_c^\infty(\mathcal P)$ is nonnegative,
independent of $\theta$, and satisfies
$\int_{\mathcal P}q(\mathbf g)\,\rd\mathbf g=1$.  
Integrating \eqref{nil:eq:wordinv} against this density gives
\begin{equation}\label{nil:prop:regularize-(17)}
\norm{K_\theta h-h}_{H_H^{-\rho}}
\leq
C_{\mathfrak N}
R^{A_{2,\mathfrak N}}\sqrt{\delta}.
\end{equation}
Combining this with \eqref{nil:prop:regularize-(16)}, we obtain  
\begin{align}\label{nil:prop:regularize-(18)}
\norm{K_\theta h}_{H_H^{-\rho}}
\geq \norm{h}_{H_H^{-\rho}}
-\norm{K_\theta h-h}_{H_H^{-\rho}}
\geq c_{1,\mathfrak N}R^{-A_{3,\mathfrak N}}
-C_{\mathfrak N}R^{A_{2,\mathfrak N}}\sqrt{\delta}.
\end{align}
Choose $B_{\mathfrak N}>0$ sufficiently large that
$B_{\mathfrak N}/2>A_{2,\mathfrak N}+A_{3,\mathfrak N}$,
and then choose $c_{\mathfrak N}>0$ sufficiently small.
If $\delta<c_{\mathfrak N}R^{-B_{\mathfrak N}}$, the second term in
\eqref{nil:prop:regularize-(18)}
is at most
$\frac12c_{1,\mathfrak N}R^{-A_{3,\mathfrak N}}$.
The same choice of $c_{\mathfrak N}$ ensures
that $\delta$ is small enough for
all preceding estimates.
It follows that
\[
\norm{K_\theta h}_{H_H^{-\rho}}
\geq
\frac{c_{1,\mathfrak N}}2R^{-A_{3,\mathfrak N}}.
\]
Since $\Lambda_H\geq I$, we have 
$\norm{f}_{H_H^{-\rho}}\leq\norm{f}_2$ for $f\in L^2(M)$.
Consequently,
\begin{equation}\label{nil:prop:regularize-(19)}
\norm{K_\theta h}_2
\geq c_{2,\mathfrak N}R^{-A_{3,\mathfrak N}}>0.
\end{equation}

\smallskip\noindent{\bf Step 5. Interpolation and normalization.}
Suppose that
$\delta<c_{\mathfrak N}R^{-B_{\mathfrak N}}$.
Then the lower bound \eqref{nil:prop:regularize-(19)}
allows us to define 
\[
v=\frac{K_\theta h}{\norm{K_\theta h}_2}\in L^2(M).
\]
By Lemma \ref{nil:lem:smoothing}(ii), we have 
$\displaystyle 
\norm{K_\theta h}_{H_H^{\beta_1}}
\leq C_{\mathfrak N} R^{A_{4,\mathfrak N}}
\norm{h}_{H_H^{-\rho}}$
for some fixed $A_{4,\mathfrak N}>0$.
Using \eqref{nil:eq:embedding}
and $\norm{h}_{\mathcal E_\theta}=1$,
we obtain, after increasing $A_{4,\mathfrak N}$,
\begin{equation}\label{nil:prop:regularize-(20)}
\norm{K_\theta h}_{H_H^{\beta_1}}
\leq
C_{\mathfrak N}R^{A_{4,\mathfrak N}}.
\end{equation}

Fix $\sigma\in\{s,u\}$ and $g\in K_\sigma$. We have 
\begin{align}
V_\theta^\sigma(g)K_\theta h-K_\theta h
=V_\theta^\sigma(g)(K_\theta h-h)
+\left(V_\theta^\sigma(g)h-h\right)
+(h-K_\theta h).
\end{align}
The polynomial boundedness of
$V_\theta^\sigma(g)$ on
$H_H^{-\rho}$, together with
\eqref{nil:eq:wordinv} and
\eqref{nil:prop:regularize-(17)},
gives
\begin{equation}\label{nil:prop:regularize-(21)}
\sup_{g\in K_\sigma}
\norm{V_\theta^\sigma(g)K_\theta h
-K_\theta h}_{H_H^{-\rho}}
\leq
C_{\mathfrak N}
R^{A_{5,\mathfrak N}}\sqrt{\delta}
\end{equation}
for some fixed $A_{5,\mathfrak N}>0$.

On the other hand, the holonomy functions 
are uniformly H\"older continuous on fixed compact parameter sets.
By our choice of $\beta_1$, multiplication by these functions is
bounded on $H_H^{\beta_1}$, with norm at most a fixed power of $R$.
The underlying smooth translations preserve the leafwise Sobolev scale.
Thus, \eqref{nil:prop:regularize-(20)} implies
\begin{equation}\label{nil:prop:regularize-(22)}
\sup_{g\in K_\sigma}
\norm{V_\theta^\sigma(g)K_\theta h
-K_\theta h}_{H_H^{\beta_1}}
\leq
C_{\mathfrak N}R^{A_{6,\mathfrak N}}
\end{equation}
for some fixed $A_{6,\mathfrak N}>0$.

The interpolation inequality
for the Hilbert scale generated
by $\Lambda_H$ gives
\[
\norm{w}_2
\le
\norm{w}_{H_H^{-\rho}}^{
\frac{\beta_1}{\beta_1+\rho}}
\norm{w}_{H_H^{\beta_1}}^{
\frac{\rho}{\beta_1+\rho}}.
\]
Applying this to
$\displaystyle w=V_\theta^\sigma(g)K_\theta h-K_\theta h$
and using \eqref{nil:prop:regularize-(21)}
and \eqref{nil:prop:regularize-(22)}, we obtain
\begin{align}
\sup_{g\in K_\sigma}
\norm{V_\theta^\sigma(g)K_\theta h-K_\theta h}_2
\leq
C_{\mathfrak N}
R^{A_{7,\mathfrak N}}
\delta^{\frac{\beta_1}{2(\beta_1+\rho)}}
\end{align}
for some fixed $A_{7,\mathfrak N}>0$.
Set $\displaystyle\eta=\frac{\beta_1}{2(\beta_1+\rho)}$.
Combining this with \eqref{nil:prop:regularize-(19)} 
and increasing $B_{\mathfrak N}$ if necessary, we obtain 
\[
\sup_{g\in K_\sigma}
\norm{V_\theta^\sigma(g)v-v}_2
\leq
C_{\mathfrak N}
R^{B_{\mathfrak N}}\delta^\eta,
\quad \sigma=s,u,
\]
which proves \eqref{nil:eq:almostinv}.

Finally, let $K'_\sigma\subset N^\sigma$ be an arbitrary compact subset. 
Since $K_\sigma$ contains a neighborhood of the identity,
there exists $m=m(K'_\sigma)\in\mathbb N$ such that 
every $g\in K'_\sigma$ can be written as a product
\[
g=g_1\cdots g_m,\quad g_j\in K_\sigma,
\]
after enlarging $m$ if necessary.
Because $V_\theta^\sigma$ is a
unitary representation on $L^2(M)$,
the telescoping identity gives
\begin{align}
\norm{V_\theta^\sigma(g)v-v}_2
\leq\sum_{j=1}^m \norm{V_\theta^\sigma(g_j)v-v}_2
\leq mC_{\mathfrak N} R^{B_{\mathfrak N}}\delta^\eta.
\end{align}
Thus, the same estimate holds
uniformly on $K'_\sigma$,
with unchanged exponents
$B_{\mathfrak N},\eta$ and a constant
depending on $K'_\sigma$. 
This proves the proposition.
\end{proof}

\subsection{Homogeneous holonomies and finite-type averaging}\label{flow:sec:holonomy}

In this subsection, we establish covariance identities and regularity
estimates for homogeneous holonomies, and prove the averaging estimates
needed for regularization.  Lemma \ref{flow:lem:averaging} then uses
accessibility to obtain the two smoothing estimates needed below. 
The holonomy identities hold for all the flows in \S \ref{flow:application}.
Starting with Lemma \ref{flow:lem:averaging}, 
the global regularization in this section
assumes $H=G$, including for the time-one map. 
The estimates for H\"older amplitudes suffice for this construction;
smoothness of the phases is not required.

For $\theta\in\R^d$, define the {\bf twisted Koopman group} on $L^2(M)$
and its infinitesimal differential expression by
\[
 U_\theta(t)f=e^{i\langle\theta,S_t\varphi\rangle}f\circ g_t,
 \quad L_\theta=X+i\langle\theta,\varphi\rangle.
\]
The operators $U_\theta(t)$ are unitary on $L^2(M)$, with
$U_\theta(0)=I$ and $U_\theta(t)^*=U_\theta(-t)$. 
We reserve $\cL_\theta$ for the closed generator on the Banach space of
distributions constructed in \S \ref{flow:sec:spaces}, 
and put $R=2+|\theta|$.

For $n\in N^s$ and $n\in N^u$, respectively, define
\begin{align}
 B^s(x,n)&=\int_0^\infty\left(\varphi(g_t(xn))-\varphi(g_tx)\right)\,dt,\\
 B^u(x,n)&=-\int_{-\infty}^0\left(\varphi(g_t(xn))-\varphi(g_tx)\right)\,dt,\\
 V_\theta^\sigma(n)f(x)&=e^{-i\langle\theta,B^\sigma(x,n)\rangle}f(xn),
 \quad \sigma\in\{s,u\}.
\end{align}
Their infinitesimal generators are written $D_{\theta,Y}^\sigma$ for $Y\in\mathfrak n^\sigma$.

\begin{lemma}[Holonomy identities and regularity]
\label{flow:lem:holonomy}
For every $\theta\in\R^d$ and $\sigma\in\{s,u\}$,
the map $n\mapsto V_\theta^\sigma(n)$ is a
strongly continuous unitary representation of $N^\sigma$ on $L^2(M,\mu)$.

For $Y\in\mathfrak n^\sigma$, let $D_{\theta,Y}^\sigma$
denote the infinitesimal generator of the strongly
continuous unitary group
$(V_\theta^\sigma(\exp(rY)))_{r\in\R}$, with domain
\[
\cD(D_{\theta,Y}^\sigma)
=\left\{f\in L^2(M,\mu):
\lim_{r\to 0}\frac{V_\theta^\sigma(\exp(rY))f-f}{r}
\text{ exists in }L^2(M,\mu)\right\}.
\]
For every $f\in\cD(D_{\theta,Y}^\sigma)$, we have
$\displaystyle D_{\theta,Y}^\sigma f
=\lim_{r\to 0}\frac{V_\theta^\sigma(\exp(rY))f-f}{r}$.
For every $t\in\R$, $n\in N^\sigma$,
$Y\in\mathfrak n^\sigma$, and $\alpha_t(n)=a_t^{-1}na_t$, we have
\begin{align}
V_\theta^\sigma(n)U_\theta(t)
=U_\theta(t)V_\theta^\sigma(\alpha_t(n)),\quad
D_{\theta,Y}^\sigma U_\theta(t)
=U_\theta(t)D_{\theta,\Ad(a_t^{-1})Y}^\sigma.
\end{align}
The second identity holds as an equality of
unbounded operators on $L^2(M,\mu)$.

There exists an exponent $0<\eta_0<1$ such that
$B^\sigma$ is jointly $C^{\eta_0}$ on $M\times F$
for every compact subset $F\subset N^\sigma$.
Moreover, for every $Y\in\mathfrak n^\sigma$,
there exists $b_Y^\sigma\in C^{\eta_0}(M,\R^d)$ such that
\[
D_{\theta,Y}^\sigma=Y-i\langle\theta,b_Y^\sigma\rangle,
\]
with
\[
\cD(D_{\theta,Y}^\sigma)
=\{f\in L^2(M,\mu):Yf\in L^2(M,\mu)\},
\]
where $Yf$ is understood in the sense of distributions.

Furthermore, fix an integer $\ell\geq1$,
a sequence $\sigma_1,\ldots,\sigma_\ell\in\{s,u\}$,
and compact subsets $F_j\subset N^{\sigma_j}$ for $1\leq j\leq\ell$.
For every $0<\rho<\eta_0$, the operators
$V_\theta^{\sigma_1}(n_1)\cdots V_\theta^{\sigma_\ell}(n_\ell)$
extend uniquely to bounded operators on $H^{-\rho}(M)$, and satisfy
\[
\sup_{\substack{n_j\in F_j\\1\leq j\leq\ell}}
\left\|V_\theta^{\sigma_1}(n_1)\cdots
V_\theta^{\sigma_\ell}(n_\ell)\right\|_{H^{-\rho}\to H^{-\rho}}
\leq C_{\mathfrak W}R,
\]
where
\[
R=2+|\theta|,
\quad
\mathfrak W
=\left(\rho,\eta_0,(\sigma_j,F_j)_{j=1}^{\ell}\right).
\]
For a single compact parameter set $F$, the H\"older bound is
$C_{\eta_0,F}$; for the infinitesimal coefficient it is
$\|b_Y^\sigma\|_{C^{\eta_0}}\leq C_{\eta_0}|Y|$.
All these bounds are uniform in $\theta$.
\end{lemma}

\begin{proof}
Recall that $g_t(xn)=g_t(x)\alpha_t(n)$.
By the exponential contraction of $\alpha_t$ on $N^s$
in positive time and on $N^u$ in negative time,
for every compact subset $F\subset N^\sigma$, we have
\[
d_M(g_t(xn),g_t(x))\leq C_Fe^{-c_g|t|}
\]
uniformly for $x\in M$ and $n\in F$,
whenever $t\geq0$ if $\sigma=s$ and $t\leq0$ if $\sigma=u$.
Here $c_g>0$ is independent of $F$.
Since $\varphi$ is smooth and $M$ is compact, we have 
\[
|\varphi(g_t(xn))-\varphi(g_t(x))|\leq C_Fe^{-c_g|t|}.
\]
Consequently, the integrals defining $B^\sigma$
converge absolutely and uniformly on $M\times F$.

For $(x,n),(x',n')\in M\times F$, we set
\[
h=d_M(x,x')+d_{N^\sigma}(n,n'),
\]
where $d_{N^\sigma}$ is the distance associated
with a fixed Riemannian metric on $N^\sigma$.
We assume that $0<h<1$. 
By the smoothness of the right action and the
exponential bound on the first derivatives of $g_t$, we obtain 
\begin{align}
|\varphi(g_t(xn))-\varphi(g_t(x))-\varphi(g_t(x'n'))+\varphi(g_t(x'))|
\leq C_Fhe^{C_g|t|},
\end{align}
where $C_g>0$ is independent of $F$. 
For $A>0$, set $T=A\log(1/h)$.
By the definition of $B^s$ and the preceding estimates, we obtain
\begin{align}
|B^s(x,n)-B^s(x',n')|
&\leq\int_0^T
\left|\varphi(g_t(xn))-\varphi(g_t(x))
-\varphi(g_t(x'n'))+\varphi(g_t(x'))\right|\,\rd t\\
&\quad+\int_T^\infty |\varphi(g_t(xn))-\varphi(g_t(x))|\,\rd t
+\int_T^\infty|\varphi(g_t(x'n'))-\varphi(g_t(x'))|\,\rd t\\
&\leq C_Fh\int_0^T e^{C_gt}\,\rd t +2C_F\int_T^\infty e^{-c_gt}\,\rd t
\leq C_F(he^{C_gT}+e^{-c_gT})\\
&=C_F(h^{1-C_gA}+h^{c_gA}). 
\end{align}
The same estimate holds for $B^u$ after the
change of variables $t\mapsto-t$. 
Consequently, choosing $0<A<C_g^{-1}$ and
$0<\eta_0<\min\{1-C_gA,c_gA\}$, we obtain
\[
|B^\sigma(x,n)-B^\sigma(x',n')|\leq C_{\eta_0,F}h^{\eta_0}, \quad \sigma\in\{s,u\}.
\]
Thus, $B^\sigma$ is jointly $C^{\eta_0}$ on $M\times F$,
with $\eta_0$ independent of $F$.

For $Y\in\mathfrak n^\sigma$, we define
\[
b_Y^\sigma(x)
:=\left.\frac{\rd}{\rd r}B^\sigma(x,\exp(rY))\right|_{r=0}.
\]
Since $\displaystyle g_t(x\exp(rY))=g_t(x)\exp(r\Ad(a_t^{-1})Y)$, we have
\[
\frac{\rd}{\rd r}\varphi(g_t(x\exp(rY)))
=\left((\Ad(a_t^{-1})Y)\varphi\right)(g_t(x\exp(rY))).
\]
By the smoothness of $\varphi$, the compactness of $M$,
and the exponential contraction of $\Ad(a_t^{-1})$
on $\ns$ in positive time and on $\nuu$ in negative time, we obtain
\[
\left|\frac{\rd}{\rd r}\varphi(g_t(x\exp(rY)))\right|\leq C_{\eta_0}|Y|e^{-c_g|t|}
\]
uniformly in $x\in M$ and $r\in\R$ in the corresponding time direction.
This estimate allows us to differentiate under the 
integrals defining $B^\sigma$. Consequently,
\begin{align}
b_Y^s(x)
&=\int_0^\infty\left((\Ad(a_t^{-1})Y)\varphi\right)(g_t(x))\,\rd t,
\quad Y\in\ns,\\
b_Y^u(x)
&=-\int_{-\infty}^0\left((\Ad(a_t^{-1})Y)\varphi\right)(g_t(x))\,\rd t,
\quad Y\in\nuu.
\end{align} 
Since the first derivatives in $x$ of the above
integrands grow at most exponentially, the same
splitting argument gives $b_Y^\sigma\in C^{\eta_0}(M,\R^d)$
for the vectors $Y$ in fixed bases of $\ns$ and $\nuu$,
after decreasing $\eta_0$ if necessary.
By linearity in $Y$, the same exponent $\eta_0$ works
for every $Y\in\mathfrak n^\sigma$.

By the definition of $B^\sigma$, we have
\[
B^\sigma(x,nm)=B^\sigma(x,n)+B^\sigma(xn,m)
\]
for every $n,m\in N^\sigma$, and $B^\sigma(x,e)=0$.
Thus, we derive  
\begin{align}
V_\theta^\sigma(n)V_\theta^\sigma(m)f(x)
=e^{-i\langle\theta,B^\sigma(x,n)+B^\sigma(xn,m)\rangle}f(xnm)
=V_\theta^\sigma(nm)f(x).
\end{align}
Moreover, by the right invariance of $\mu$, we have 
\[
\|V_\theta^\sigma(n)f\|_2^2=\int_M|f(xn)|^2\,\rd\mu(x)=\|f\|_2^2.
\]
Therefore, we conclude that $V_\theta^\sigma(n)$ is unitary.
By the joint continuity of $B^\sigma$ 
and the smoothness of the right action, 
we have $V_\theta^\sigma(n)f\to f$ in $L^2(M,\mu)$ 
as $n\to e$ for every $f\in C^\infty(M,\C)$.
By density and unitarity, the same convergence
holds for every $f\in L^2(M,\mu)$.
Thus, $V_\theta^\sigma$ is a strongly continuous unitary representation.

Using $g_t(xn)=g_t(x)\alpha_t(n)$, we obtain
\[
B^\sigma(x,n)
=S_t\varphi(xn)-S_t\varphi(x)+B^\sigma(g_t(x),\alpha_t(n)).
\]
Consequently,
\begin{align}
V_\theta^\sigma(n)U_\theta(t)f(x)
&=e^{-i\langle\theta,B^\sigma(x,n)\rangle}
e^{i\langle\theta,S_t\varphi(xn)\rangle}f(g_t(xn))\\
&=e^{i\langle\theta,S_t\varphi(x)\rangle}
e^{-i\langle\theta,B^\sigma(g_t(x),\alpha_t(n))\rangle}f(g_t(x)\alpha_t(n))
=U_\theta(t)V_\theta^\sigma(\alpha_t(n))f(x).
\end{align}
Taking $n=\exp(rY)$ and using $\alpha_t(\exp(rY))=\exp(r\Ad(a_t^{-1})Y)$,
we have
\[
V_\theta^\sigma(\exp(rY))U_\theta(t)
=U_\theta(t) V_\theta^\sigma(\exp(r\Ad(a_t^{-1})Y)).
\]
Since $U_\theta(t)$ is unitary, the two difference quotients
\[
\frac{V_\theta^\sigma(\exp(rY))U_\theta(t)f-U_\theta(t)f}{r},\quad
\frac{V_\theta^\sigma(\exp(r\Ad(a_t^{-1})Y))f-f}{r}
\]
either both converge in $L^2(M,\mu)$ as $r\to 0$ or neither does.
Consequently, by the definition of the infinitesimal
generators, we have
\[
D_{\theta,Y}^\sigma U_\theta(t)
=U_\theta(t)D_{\theta,\Ad(a_t^{-1})Y}^\sigma
\]
as unbounded operators on $L^2(M,\mu)$.

We next identify the generator $D_{\theta,Y}^\sigma$ and its domain.
For $f\in L^2(M,\mu)$ and $r\neq0$, we set
\[
\Phi_r(\cdot):=\exp\left(-i\langle\theta,B^\sigma(\cdot,\exp(rY))\rangle\right).
\]
By the definition of $V_\theta^\sigma$, we have
\begin{align}
\frac{V_\theta^\sigma(\exp(rY))f-f}{r}
=\frac{\Phi_r(\cdot)f(\cdot\exp(rY))-f}{r}
=\Phi_r(\cdot)\frac{f(\cdot\exp(rY))-f}{r}
+\frac{\Phi_r(\cdot)-1}{r}f.
\end{align}
Since $\Phi_r\to1$ and
$r^{-1}(\Phi_r-1)\to-i\langle\theta,b_Y^\sigma\rangle$
uniformly on $M$ as $r\to 0$, the difference quotients
\[
\frac{V_\theta^\sigma(\exp(rY))f-f}{r}
\quad\text{and}\quad
\frac{f(\cdot\exp(rY))-f}{r}
\]
either both converge in $L^2(M,\mu)$ as $r\to 0$, or neither converges. 
Note that for every $\psi\in C^\infty(M,\C)$, by the invariance
of $\mu$ under right translations, we have
\begin{align}
\int_M\frac{f(x\exp(rY))-f(x)}{r}\psi(x)\,\rd\mu(x)
&=\int_M f(x)\frac{\psi(x\exp(-rY))-\psi(x)}{r}\,\rd\mu(x)\\
&\to-\int_M f(x)Y\psi(x)\,\rd\mu(x)
=(Yf)[\psi]
\end{align}
as $r\to 0$.
Thus, if the difference quotient converges in
$L^2(M,\mu)$, its limit must be $Yf$. 
Conversely, suppose that the derivative $Yf$ lies in $L^2(M,\mu)$. 
For every $\psi\in C^\infty(M,\C)$, we have
\begin{align}
\frac{\rd}{\rd s}
\int_M f(x)\psi(x\exp(-sY))\,\rd\mu(x)
&=-\int_M f(x)(Y\psi)(x\exp(-sY))\,\rd\mu(x)\\
&=\int_M (Yf)(x)\psi(x\exp(-sY))\,\rd\mu(x)\\
&=\int_M (Yf)(x\exp(sY))\psi(x)\,\rd\mu(x).
\end{align}
Integrating over $[0,r]$ for $r>0$
(and similarly for $r<0$), we obtain
\[
f(\cdot\exp(rY))-f
=\int_0^r(Yf)(\cdot\exp(sY))\,\rd s
\]
in $L^2(M,\mu)$. 
This implies that $\displaystyle  \frac{f(\cdot\exp(rY))-f}{r} \to Yf$ 
in $L^2(M,\mu)$ as $r\to 0$.
Combining this with the definition of $D_{\theta,Y}^\sigma$, 
we conclude that 
\[
\cD(D_{\theta,Y}^\sigma)
=\{f\in L^2(M,\mu):Yf\in L^2(M,\mu)\},
\]
where $Yf$ is understood in the sense of distributions.
For every $f\in\cD(D_{\theta,Y}^\sigma)$, we have
\begin{align}
D_{\theta,Y}^\sigma f
=\lim_{r\to 0}\frac{V_\theta^\sigma(\exp(rY))f-f}{r}
=\lim_{r\to 0}\left(\Phi_r\frac{f(\cdot\exp(rY))-f}{r}
+\frac{\Phi_r-1}{r}f\right)
=Yf-i\langle\theta,b_Y^\sigma\rangle f,
\end{align}
where the limits are taken in $L^2(M,\mu)$.

For $\mathbf n=(n_1,\ldots,n_\ell)$ with $n_j\in F_j$, we have
\begin{align}
V_\theta^{\sigma_1}(n_1)\cdots V_\theta^{\sigma_\ell}(n_\ell)f(x)
=e^{-i\langle\theta,B(x,\mathbf n)\rangle}f(xn_1\cdots n_\ell),
\end{align}
where
\[
B(x,\mathbf n)=\sum_{j=1}^\ell B^{\sigma_j}(xn_1\cdots n_{j-1},n_j),
\]
with the empty product interpreted as the identity.
By the joint H\"older regularity of $B^\sigma$
and the smoothness of the right action, we have
\[
\sup_{\mathbf n\in F_1\times\cdots\times F_\ell}
\|e^{-i\langle\theta,B(\cdot,\mathbf n)\rangle}\|_{C^{\eta_0}}
\leq R \left(\sup_{\mathbf n\in F_1\times\cdots\times F_\ell}
\|B(\cdot,\mathbf n)\|_{C^{\eta_0}}+1\right) \leq C_{\mathfrak W}R.
\]

Fix $0<\rho<\eta_0<1$. For every
$A\in C^{\eta_0}(M,\C)$ and $f\in H^\rho(M)$,
we have
\begin{align}
|A(x)f(x)-A(y)f(y)|
\leq\|A\|_\infty|f(x)-f(y)|+\|A\|_{C^{\eta_0}}d_M(x,y)^{\eta_0}|f(y)|
\end{align}
for almost every $x,y\in M$.
Since $\eta_0>\rho$, we have
\[
\sup_{y\in M}\int_M
d_M(x,y)^{2\eta_0-2\rho-\dim M}\,\rd\mu(x)<\infty.
\]
Thus, there exists a constant independent of $A$ and $f$ such that 
\[
\|Af\|_{H^\rho}\leq C_{\rho,\eta_0}\|A\|_{C^{\eta_0}}\|f\|_{H^\rho}.
\]
By the duality between $H^\rho(M)$ and $H^{-\rho}(M)$,
for every $f\in L^2(M,\mu)$, we have
\begin{align}
\|Af\|_{H^{-\rho}}
&\leq C_{\rho,\eta_0}\sup_{\|\psi\|_{H^\rho}\leq1}
\left|\int_M f(x)A(x)\psi(x)\,\rd\mu(x)\right|\\
&\leq C_{\rho,\eta_0}\|f\|_{H^{-\rho}}
\sup_{\|\psi\|_{H^\rho}\leq1}\|A\psi\|_{H^\rho}
\leq C_{\rho,\eta_0}\|A\|_{C^{\eta_0}}\|f\|_{H^{-\rho}}.
\end{align}
Since $L^2(M,\mu)$ is dense in $H^{-\rho}(M)$,
multiplication by $A$ extends uniquely to 
a bounded operator on $H^{-\rho}(M)$.
Moreover, since $F_1\cdots F_\ell$ is a compact subset of $G$, 
the operators $f\mapsto f(\cdot n_1\cdots n_\ell)$ 
are uniformly bounded on $H^{-\rho}(M)$.
Thus, we obtain
\begin{align}
\|V_\theta^{\sigma_1}(n_1)\cdots 
V_\theta^{\sigma_\ell}(n_\ell)f\|_{H^{-\rho}}
\leq C_{\mathfrak W}\|e^{-i\langle\theta,B(\cdot,\mathbf n)\rangle}
\|_{C^{\eta_0}} \|f(\cdot n_1\cdots n_\ell)\|_{H^{-\rho}}
\leq C_{\mathfrak W}R\|f\|_{H^{-\rho}}
\end{align}
uniformly for $n_j\in F_j$, $1\leq j\leq\ell$.
By density of $L^2(M,\mu)$ in $H^{-\rho}(M)$,
the operators extend uniquely to bounded
operators on $H^{-\rho}(M)$.
This completes the proof.
\end{proof}

\begin{lemma}[Averaging estimates]
\label{flow:lem:averaging}
{Assume $H=G$, equivalently $\Lie(\ns,\nuu)=\g$.}
Let $\eta_0$ be the fixed H\"older exponent and
set $R=2+|\theta|$ for $\theta\in\R^d$.
There exist sufficiently small relatively compact open neighborhoods
$U_u\subset N^u$ and $U_s\subset N^s$ of the identity,
and a constant $\gamma>0$, with the following properties:
\begin{enumerate}[label=(\roman*)]
\item For every $k_u\in C_c^\infty(U_u)$ and $k_s\in C_c^\infty(U_s)$,
define $Q_\theta$ on $L^2(M,\mu)$ by
\[
Q_\theta f=
\int_{N^u\times N^s}k_u(n_u)k_s(n_s)V_\theta^u(n_u)V_\theta^s(n_s)f\,\rd n_u\,\rd n_s,
\]
where $\rd n_u$ and $\rd n_s$
denote the Haar measures on $N^u$ and $N^s$, respectively.
For every $0<\rho<\gamma$, $Q_\theta$ extends uniquely to
a bounded operator $H^{-\rho}(M)\to L^2(M,\mu)$ satisfying
\[
\norm{Q_\theta}_{H^{-\rho}\to L^2}\leq C_{\rho,k_u,k_s}R,
\]
where $C_{\rho,k_u,k_s}$ includes both kernel supports in its
dependencies and is independent of $\theta$.

The same exponent $\gamma$ applies to every $k_u\in C_c^\infty(N^u)$ of
arbitrary compact support, with a possibly different constant
$C_{\rho,k_u,k_s}$.

\item Let $W_s\subseteq U_s$ and $W_u\subseteq U_u$ be open neighborhoods
of the identity in $N^s$ and $N^u$, respectively.
There exist an integer $\ell\geq1$,
a sequence $\sigma_1,\ldots,\sigma_\ell\in\{s,u\}$,
and a nonempty relatively compact open subset $\mathcal U$
of $\mathcal P:=N^{\sigma_1}\times\cdots\times N^{\sigma_\ell}$ such that
\[
\overline{\mathcal U}\subseteq W_{\sigma_1}\times\cdots\times W_{\sigma_\ell}
\]
and the endpoint map $E\colon\mathcal P\to G$ defined by
\[
E(\mathbf n)=n_1\cdots n_\ell \quad
\mathbf n=(n_1,\ldots,n_\ell)\in\mathcal P,
\]
has surjective differential $\rd E_{\mathbf n}$
at every $\mathbf n\in\overline{\mathcal U}$.

For $\mathbf n\in\mathcal P$, we write
$V_\theta(\mathbf n)
:=V_\theta^{\sigma_1}(n_1)\cdots V_\theta^{\sigma_\ell}(n_\ell)$.
For $q\in C_c^\infty(\mathcal U)$,
we define the operator $K_q$ on $L^2(M,\mu)$ by
\[
K_qf:=\int_{\mathcal P}q(\mathbf n)V_\theta(\mathbf n)f\,\rd\mathbf n,
\]
where $\rd\mathbf n=\rd n_1\cdots\rd n_\ell$
denotes the product Haar measure on $\mathcal P$.
Each word $V_\theta(\mathbf n)$ is unitary on $L^2$, so
$\norm{K_q}_{2\to2}\leq\norm{q}_{L^1(\mathcal P)}$.
With $\beta=\eta_0/4$, for every $0<\rho<\eta_0/4$,
the operator $K_q$ extends uniquely to a bounded operator
$H^{-\rho}(M)\to C^\beta(M,\C)$ satisfying
\begin{align}\label{flow:eq:submersion-averaging}
\norm{K_q}_{H^{-\rho}\to C^\beta}
\leq C_{\mathfrak A,\rho}R\norm{q}_{C^1},
\end{align}
where
$\mathfrak A=(\eta_0,(\sigma_j)_{j=1}^{\ell},\mathcal U)$.
The $C^1$ norm uses a metric on $\mathcal P$ chosen once from
the subgroup metrics. Thus, the support region $\mathcal U$ and the
word are fixed, while the bound is uniform in $q$ and $\theta$.

Finally, fix a nonnegative function $q_0\in C_c^\infty(\mathcal U)$
with $\displaystyle \int_{\mathcal P}q_0(\mathbf n)\,\rd\mathbf n=1$.
The choices of $\ell$, $\sigma_1,\ldots,\sigma_\ell$, $\mathcal U$,
and $q_0$ are independent of $\theta$.
\end{enumerate}

\end{lemma}

\begin{proof}
We first prove (i).
We consider the family of diffeomorphisms
\[
\gamma_{U,S}(x)=x\exp U\exp S, \quad U\in\nuu,\ S\in\ns.
\]
By the accessibility assumption $\Lie(\ns,\nuu)=\g$,
both $\gamma_{U,S}$ and its inverse family satisfy
the finite-type curvature condition in
Definition \ref{common:def:finite-type}
in local coordinates at every point of $M$.

Choose finitely many coordinate charts and a subordinate
smooth partition of unity $(\chi_i)$.
Let $D_i$ be the coordinate image of
$\operatorname{supp}\chi_i$.
Refine the charts and choose relatively compact identity
neighborhoods $U_u,U_s$ sufficiently small so that the
translations remain in the corresponding charts and
\[
K_i=D_i\times\log\overline{U_u}\times\log\overline{U_s}
\]
lies in an admissible neighborhood from
Lemma \ref{common:lem:finite-type}.
These sets are fixed before choosing the kernels.

For each compact set $K_i$, Lemma \ref{common:lem:finite-type}
provides $\rho_{*,i}>0$ such that the local estimates
hold for every $0<\rho<\rho_{*,i}$.
Set $\gamma=\min_i\rho_{*,i}>0$.
Since the sets $K_i$ are fixed before choosing the kernels,
$\gamma$ is independent of $k_u,k_s$. 
For kernels supported in $U_u,U_s$, the localized
amplitudes are supported in $K_i$.
By Lemma \ref{flow:lem:holonomy}, their $C^{\eta_0}$
norms are bounded by $C_{k_u,k_s}R$.
For $0<\rho<\gamma$, applying the local estimates
and summing over the charts gives
\[
\|Q_\theta f\|_2 \leq C_{\rho,k_u,k_s}R\|f\|_{H^{-\rho}}, \quad 0<\rho<\gamma,
\]
for every $f\in L^2(M,\mu)$.
By density, $Q_\theta$ extends uniquely to a bounded
operator from $H^{-\rho}(M)$ to $L^2(M,\mu)$.

Now let $k_u\in C_c^\infty(N^u)$ have arbitrary compact support.
By covering $\operatorname{supp}k_u$ with finitely
many left translates of $U_u$ and using a smooth
partition of unity, we may write
\[
k_u(n_u)=\sum_{j=1}^J k_{u,j}(a_j^{-1}n_u),
\]
where $a_j\in N^u$ and $k_{u,j}\in C_c^\infty(U_u)$. 
Combining this with the definition of $Q_\theta$, we obtain 
\begin{align}
Q_\theta f
&=\sum_{j=1}^J\int_{N^u\times N^s}k_{u,j}(a_j^{-1}n_u)k_s(n_s)
V_\theta^u(n_u)V_\theta^s(n_s)f\,\rd n_u\,\rd n_s\\
&=\sum_{j=1}^J\int_{N^u\times N^s}k_{u,j}(n_u)k_s(n_s)
V_\theta^u(a_jn_u)V_\theta^s(n_s)f\,\rd n_u\,\rd n_s\\
&=\sum_{j=1}^J V_\theta^u(a_j)\int_{N^u\times N^s} k_{u,j}(n_u)k_s(n_s)
V_\theta^u(n_u)V_\theta^s(n_s)f\,\rd n_u\,\rd n_s
=\sum_{j=1}^J V_\theta^u(a_j)Q_{\theta,j}f,
\end{align}
where $Q_{\theta,j}$ is obtained from $Q_\theta$ by
replacing $k_u$ with $k_{u,j}$, namely 
\[
Q_{\theta,j}f
:=\int_{N^u\times N^s}k_{u,j}(n_u)k_s(n_s)
V_\theta^u(n_u)V_\theta^s(n_s)f\,\rd n_u\,\rd n_s.
\]
Since $k_{u,j}\in C_c^\infty(U_u)$ and each
$V_\theta^u(a_j)$ is unitary on $L^2(M,\mu)$, we obtain
\begin{align}
\|Q_\theta f\|_2
\leq\sum_{j=1}^J \|V_\theta^u(a_j)Q_{\theta,j}f\|_2
=\sum_{j=1}^J\|Q_{\theta,j}f\|_2
\leq C_{\rho,k_u,k_s}R\|f\|_{H^{-\rho}}
\end{align}
for every $f\in L^2(M,\mu)$ and $0<\rho<\gamma$.
By density, $Q_\theta$ extends uniquely to a bounded
operator from $H^{-\rho}(M)$ to $L^2(M,\mu)$.
This proves (i).

We now prove (ii). 
By passing to smaller neighborhoods of the identity if necessary, 
we may assume that $W_s$ and $W_u$ are symmetric.  
Use the construction in the proof of
Lemma \ref{nil:lem:smoothing}\textup{(ii)}, replacing the target $H$
there by $G$. 
The hypothesis needed for its Lie-bracket argument is exactly
$\Lie(\ns,\nuu)=\g$.

To keep every factor in the prescribed neighborhoods, let $G_*$ be
the subgroup generated by $W_s\cup W_u$. Since $N^s$ and $N^u$ are
connected, these neighborhoods generate $N^s$ and $N^u$, respectively,
and hence $G_*=G$. The adjoint-span argument in the cited construction
gives $h_i\in G_*$ and $Y_i\in\ns\cup\nuu$ such that
\[
\left\{\Ad(h_i)Y_i:1\leq i\leq\dim G\right\}
\]
is a basis of $\g$. Write each $h_i$ and $h_i^{-1}$ as a word in
$W_s\cup W_u$, and insert $\exp(t_iY_i)$ between the corresponding
words for $h_i$ and $h_i^{-1}$. At the parameter point $\mathbf n_*$
where all inserted factors are the identity, the resulting endpoint
map satisfies
\[
E(\mathbf n_*)=e,\quad
\mathbf n_*\in\prod_jW_{\sigma_j},\quad
\Im\rd E_{\mathbf n_*}\supseteq
\operatorname{span}\left\{\Ad(h_i)Y_i:1\leq i\leq\dim G\right\}
=\g.
\]
Thus, $\rd E_{\mathbf n_*}$ is surjective. By continuity, there exists
a relatively compact neighborhood $\mathcal U$ of $\mathbf n_*$ such
that
\[
\overline{\mathcal U}\subseteq\prod_jW_{\sigma_j}
\]
and $\rd E_{\mathbf n}$ remains surjective for every
$\mathbf n\in\overline{\mathcal U}$. 
This proves the geometric assertion in \textup{(ii)}. 

We now prove \eqref{flow:eq:submersion-averaging}. 
By the definition of $K_q$ and Lemma \ref{flow:lem:holonomy},
we have
\begin{align}
K_qf(x)
&=\int_{\mathcal P}q(\mathbf n) V_\theta^{\sigma_1}(n_1)\cdots
V_\theta^{\sigma_\ell}(n_\ell)f(x)\,\rd\mathbf n\\
&=\int_{\mathcal P}q(\mathbf n) e^{-i\langle\theta,B(x,\mathbf n)\rangle}
f(xn_1\cdots n_\ell)\,\rd\mathbf n
=\int_{\mathcal P}q(\mathbf n) e^{-i\langle\theta,B(x,\mathbf n)\rangle}
f(xE(\mathbf n))\rd\mathbf n,
\end{align}
where
\[
B(x,\mathbf n)=\sum_{j=1}^\ell B^{\sigma_j}(xn_1\cdots n_{j-1},n_j),
\]
with the empty product interpreted as the identity. 
By Lemma \ref{flow:lem:holonomy} and the smoothness
of the right action, the phase $B$ is jointly
$C^{\eta_0}$ on $M\times\overline{\mathcal U}$.
Consequently,
\[
\|q e^{-i\langle\theta,B\rangle}\|_{C^{\eta_0}}
\leq C_{\mathfrak A}R\|q\|_{C^1},
\]
where $q$ is extended by zero outside $\mathcal U$.

Consider the map
\[
\Phi\colon M\times\mathcal P\to M\times M,\quad
\Phi(x,\mathbf n)=(x,xE(\mathbf n)).
\]
Since $\Gamma$ is discrete, the map $g\mapsto xg$
is a local diffeomorphism from $G$ to $M$
for every $x\in M$.
Together with the surjectivity of $\rd E_{\mathbf n}$
on $\overline{\mathcal U}$, this implies that $\Phi$
is a submersion on a neighborhood of
$M\times\overline{\mathcal U}$. 
By the submersion theorem and a finite smooth partition of unity, 
the pushforward measure
\[
\Phi_*\left(q(\mathbf n)e^{-i\langle\theta,B(x,\mathbf n)\rangle}
\,\rd\mu(x)\,\rd\mathbf n\right)
\]
is absolutely continuous with respect to $\rd\mu(x)\,\rd\mu(y)$. 
We denote this density by $k_q(x,y)$. 
For $f\in L^2(M,\mu)$ and $\psi\in C^\infty(M,\C)$, 
using the density $k_q$ defined above and Fubini's theorem, we obtain 
\begin{align*}
\int_M K_qf(x)\psi(x)\,\rd\mu(x)
&=\int_{M\times\mathcal P}\psi(x)q(\mathbf n)
e^{-i\langle\theta,B(x,\mathbf n)\rangle}
f(xE(\mathbf n))\,\rd\mu(x)\,\rd\mathbf n\\
&=\int_{M\times M}k_q(x,y)f(y)\psi(x)\,\rd\mu(x)\,\rd\mu(y).
\end{align*}
Since $\psi\in C^\infty(M,\C)$ is arbitrary, we obtain
\[
K_qf(x)=\int_M k_q(x,y)f(y)\,\rd\mu(y)
\]
for almost every $x\in M$. 
Since $k_q\in C^{\eta_0}(M\times M)$, the above integral defines 
a continuous representative of $K_qf$ for every $f\in L^2(M,\mu)$.

By the constant rank theorem, $\Phi$ is locally a coordinate
projection. Since the coordinate changes, the associated density
factors, and the functions in the partition of unity are smooth
and independent of $q$ and $\theta$, integration over the
remaining coordinate variables on fixed compact sets gives
\begin{align}\label{flow:eq:submersion-kernel}
\norm{k_q}_{C^{\eta_0}(M\times M)}
\leq C_{\mathfrak A}R\norm{q}_{C^1},
\end{align}
where $C_{\mathfrak A}$ is independent of $q$ and $\theta$. 
The continuous embedding 
$C^{\eta_0}(M)\hookrightarrow H^{\eta_0/2}(M)$ yields 
\begin{align}\label{flow:eq:submersion-row}
\sup_{x\in M}\|k_q(x,\cdot)\|_{H^{\eta_0/2}}\leq C_{\mathfrak A}R\|q\|_{C^1}.
\end{align}
Moreover, we have 
\begin{align}
\|k_q(x,\cdot)-k_q(x',\cdot)\|_2
\leq\sup_{y\in M}|k_q(x,y)-k_q(x',y)|
\leq C_{\mathfrak A}R\|q\|_{C^1}d_M(x,x')^{\eta_0}.
\end{align} 
Fix $0<\rho<\eta_0/4$. 
Interpolating between $L^2$ and $H^{\eta_0/2}$, we obtain
\begin{align}
\|k_q(x,\cdot)-k_q(x',\cdot)\|_{H^\rho}
&\leq C_{\mathfrak A,\rho}
\|k_q(x,\cdot)-k_q(x',\cdot)\|_2^{1-2\rho/\eta_0}
\|k_q(x,\cdot)-k_q(x',\cdot)\|_{H^{\eta_0/2}}^{2\rho/\eta_0}\\
&\leq C_{\mathfrak A,\rho}R\|q\|_{C^1}d_M(x,x')^{\eta_0-2\rho}.
\end{align}
By the duality between $H^{-\rho}(M)$ and $H^\rho(M)$, 
for every $f\in L^2(M,\mu)$, we have
\begin{align}
|K_qf(x)|
=\left|\int_M k_q(x,y)f(y)\,\rd\mu(y)\right|
\leq C_{\mathfrak A,\rho}\|k_q(x,\cdot)\|_{H^\rho}\|f\|_{H^{-\rho}}
\leq C_{\mathfrak A,\rho}R\|q\|_{C^1}\|f\|_{H^{-\rho}}.
\end{align}
Similarly, for every $x,x'\in M$, we have
\begin{align}
|K_qf(x)-K_qf(x')|
&\leq C_{\mathfrak A,\rho}\|k_q(x,\cdot)-k_q(x',\cdot)\|_{H^\rho}\|f\|_{H^{-\rho}}\\
&\leq C_{\mathfrak A,\rho}R\|q\|_{C^1}\|f\|_{H^{-\rho}}
d_M(x,x')^{\eta_0-2\rho}.
\end{align}
Since $\eta_0-2\rho>\beta=\eta_0/4$ and $M$ is compact,
we conclude that
\[
\|K_qf\|_{C^\beta}\leq C_{\mathfrak A,\rho}R\|q\|_{C^1}\|f\|_{H^{-\rho}}.
\]
Since $L^2(M,\mu)$ is dense in $H^{-\rho}(M)$, this estimate extends
$K_q$ uniquely to a bounded operator from $H^{-\rho}(M)$ to
$C^\beta(M,\C)$ and proves
\eqref{flow:eq:submersion-averaging}.

Finally, since $\mathcal U$ is nonempty and open,
we may choose a nonzero nonnegative function
$q_0\in C_c^\infty(\mathcal U)$ and normalize it so that
\[
\int_{\mathcal P}q_0(\mathbf n)\,\rd\mathbf n=1.
\]
The construction of $\mathcal P$, $\mathcal U$,
and $q_0$ does not depend on $\theta$. 
\end{proof}

\subsection{Distribution space and regularization in continuous time}
\label{flow:sec:spaces}

We first construct a space on which the forward twisted evolution is a
contraction. Its norm combines a negative unstable norm with stable
derivatives. We then show that an approximate eigenfunction in this
space can be regularized without losing its norm. The generator
commutator controls the residual of the regularized function.

Choose inner products on $\ns,\nuu$ for which, for some $\kappa>0$,
\[
 \|\Ad(a_t^{-1})|_{\ns}\|\leq e^{-\kappa t},\quad
 \|\Ad(a_t^{-1})v\|\geq e^{\kappa t}\|v\|\quad(v\in\nuu),\quad t\geq0.
\]
Such inner products exist by the standard Lyapunov integral for a matrix 
whose eigenvalues have strictly negative real parts, 
applied to the stable action and to the inverse unstable action. 
Fix orthonormal bases $Y_1,\ldots,Y_k$ of $\nuu$ and $Z_1,\ldots,Z_l$ of $\ns$. 
Let $K_s$ be the exponential of a small closed ball in $\ns$; 
then $\alpha_tK_s\subset K_s$ for $t\geq0$.

Fix once and for all
\[
 0<\rho<\min(1,\eta_0/4,\gamma),\quad \beta=\eta_0/4.
\]
These choices are made in order: first choose the common exponent
$\eta_0$ for the holonomy phases and their infinitesimal coefficients,
then the gain $\gamma$ of Lemma \ref{flow:lem:averaging}, and finally
$\rho$ and $\beta$ as above. The interpolation exponent used below is
$\eta=\beta/(2(\beta+2\rho))$. These exponents, the adapted inner products, their bases, and $K_s$
are now chosen once from the dynamics and observable. They are
independent of $\theta$, of the spectral parameter, and of time. The powers in the
resolvent bound will be chosen only after these exponents are fixed.

Suppress $\theta$ in some operator subscripts. 
On $L^2(M)$ define the positive self-adjoint operator 
associated with the closed quadratic form
\[
 P_\theta=I+\sum_{j=1}^k(D_{\theta,Y_j}^u)^*D_{\theta,Y_j}^u.
\]
Since $P_\theta\geq I$, its spectrum lies in $[1,\infty)$.
Let $\cB_\theta$ be the completion of $L^2$ in the norm
$\|u\|_{\cB_\theta}=\|P_\theta^{-\rho/2}u\|_2$;
in particular, $\|u\|_{\cB_\theta}\leq\|u\|_2$ on $L^2$.
For $u\in C^\infty(M)$ set
\begin{align}
 p_0(u)&=\sup_{n\in K_s}\|V_\theta^s(n)u\|_{\cB_\theta},\\
 p_1(u)&=\sup_{n\in K_s}\left(\sum_{j=1}^l\|V_\theta^s(n)D_{\theta,Z_j}^su\|_{\cB_\theta}^2\right)^{1/2},\\
 \|u\|_{\cE_\theta}&=p_0(u)+p_1(u).
\end{align}
Since $e\in K_s$ and $V_\theta^s(e)=I$, we have
$\|u\|_{\cB_\theta}\leq p_0(u)\leq\|u\|_{\cE_\theta}$
on smooth functions. Define $\cE_\theta$ as this completion of
$C^\infty(M)$. 
We prove below that this completion embeds continuously and injectively
into the space of distributions $\mathcal D'(M)$. 

The following results separate the four analytic tasks. Proposition
\ref{flow:prop:space} establishes the spaces and generator domain.
Lemma \ref{flow:lem:kernel} supplies a compact unstable average uniformly
in the representation. Lemma \ref{flow:lem:commutator} transfers the
generator residual through the word average. Proposition
\ref{flow:prop:regularization} combines these facts, using the averaging
bounds of Lemma \ref{flow:lem:averaging} to preserve normalization.

\begin{proposition}\label{flow:prop:space}
For every $\theta\in\R^d$, the spaces $\cE_\theta$
and $\cB_\theta$ defined above satisfy 
the continuous and injective embeddings
\[
H^1(M)\hookrightarrow\cE_\theta
\hookrightarrow\cB_\theta\hookrightarrow H^{-\rho}(M).
\]
There exists a constant $C>0$, independent of $\theta$,
such that
\begin{align}
\|f\|_{\cE_\theta}&\leq CR\|f\|_{H^1(M)},\quad f\in H^1(M),\\
\|u\|_{H^{-\rho}(M)}&\leq CR^\rho\|u\|_{\cB_\theta},\quad u\in\cB_\theta,
\end{align}
where $R=2+|\theta|$.
The operators $(U_\theta(t))_{t\geq0}$ extend to 
a strongly continuous contraction semigroup on $\cE_\theta$. 
Moreover, for every $t\geq0$ and $u\in\cE_\theta$, we have
\[
p_0(U_\theta(t)u)\leq p_0(u),\quad
p_1(U_\theta(t)u)\leq e^{-\kappa t}p_1(u).
\]
Let $\cL_\theta$ denote the generator of this semigroup. 
For every $u\in\cD(\cL_\theta)$, we have $\cL_\theta u=L_\theta u$ 
in the sense of distributions. 
Furthermore, $C^\infty(M,\C)\subseteq\cD(\cL_\theta)$
and is dense in $\cD(\cL_\theta)$ with respect to 
the norm $\|u\|_{\cE_\theta}+\|\cL_\theta u\|_{\cE_\theta}$.
\end{proposition}

\begin{proof}
\smallskip\noindent{\bf Step 1. Construction of the space $\cB_\theta$.}
Recall from Lemma \ref{flow:lem:holonomy} that
$D_{\theta,Y_j}^u=Y_j-i\langle\theta,b_{Y_j}^u\rangle$,
with $b_{Y_j}^u\in C^{\eta_0}(M,\R^d)$, and
\[
\cD(D_{\theta,Y_j}^u)=\{f\in L^2(M,\mu):Y_jf\in L^2(M,\mu)\},
\]
where $Y_jf$ is understood in the sense of distributions.

Recalling the definition of $P_\theta$, we have
$\displaystyle 
\cD(P_\theta^{1/2})=\bigcap_{j=1}^k\cD(D_{\theta,Y_j}^u)$. 
Let $f\in\cD(P_\theta^{1/2})$.
Since $b_{Y_j}^u$ is bounded, the identity
$Y_jf=D_{\theta,Y_j}^uf+i\langle\theta,b_{Y_j}^u\rangle f$
implies that $Y_jf\in L^2(M,\mu)$ for every $1\leq j\leq k$.
Combining this with Friedrichs' lemma (see \cite[Lemma 3.1.3]{MM07})
and a smooth partition of unity, we obtain 
a sequence $(f_m)_{m\geq1}$ in $C^\infty(M,\C)$ such that
\[
f_m\to f,\quad Y_jf_m\to Y_jf \quad\text{in }L^2(M,\mu)
\]
for every $1\leq j\leq k$.
Since the multiplication operators
$\langle\theta,b_{Y_j}^u\rangle$ are bounded on
$L^2(M,\mu)$, we also have
$D_{\theta,Y_j}^uf_m\to D_{\theta,Y_j}^uf$ in $L^2(M,\mu)$ and 
\[
\|P_\theta^{1/2}(f_m-f)\|_2^2
=\|f_m-f\|_2^2+\sum_{j=1}^k\|D_{\theta,Y_j}^u(f_m-f)\|_2^2\to 0.
\]
Thus, $C^\infty(M,\C)$ is dense in $\cD(P_\theta^{1/2})$ 
with respect to the norm $\|P_\theta^{1/2}\cdot\|_2$.

Since $P_\theta\geq I$ and $0<\rho<1$, the spectral
theorem gives
\[
\|P_\theta^{\rho/2}f\|_2 \leq\|P_\theta^{1/2}f\|_2 \quad
\text{for every }f\in\cD(P_\theta^{1/2}).
\]
Let $E_\theta$ denote the spectral measure of $P_\theta$, so that
\[
P_\theta=\int_{[1,\infty)}\lambda\,\rd E_\theta(\lambda).
\]
For $f\in\cD(P_\theta^{\rho/2})$, the truncations
$f_m=E_\theta([1,m])f$ belong to $\cD(P_\theta^{1/2})$ and satisfy
\[
\|P_\theta^{1/2}f_m\|_2\leq m^{1/2}\|f\|_2,\quad
\|P_\theta^{\rho/2}(f-f_m)\|_2
=\|(I-E_\theta([1,m]))P_\theta^{\rho/2}f\|_2\to0.
\]
Combining this with smooth approximation in
$\cD(P_\theta^{1/2})$ and
$\|P_\theta^{\rho/2}v\|_2\leq\|P_\theta^{1/2}v\|_2$ proves that, for every
$v\in\cD(P_\theta^{\rho/2})$, there exists a sequence
$v_j\in C^\infty(M,\C)$ such that
\begin{align}\label{flow:prop:space-(1)}
\|v_j-v\|_2+
\|P_\theta^{\rho/2}v_j-P_\theta^{\rho/2}v\|_2\to 0.
\end{align}
By the expression for $D_{\theta,Y_j}^u$, 
for every $f\in C^\infty(M,\C)$, we have 
\begin{align}
\|P_\theta^{1/2}f\|_2^2
&=\|f\|_2^2+\sum_{j=1}^k\|Y_jf-i\langle\theta,b_{Y_j}^u\rangle f\|_2^2\\
&\leq \|f\|_2^2+2\sum_{j=1}^k
\left(\|Y_jf\|_2^2+|\theta|^2\|b_{Y_j}^u\|_\infty^2\|f\|_2^2\right)
\leq CR^2\|f\|_{H^1}^2.
\end{align}
By the preceding estimate, the density of $C^\infty(M,\C)$ in
$H^1(M)$, and the closedness of $P_\theta^{1/2}$, we have
$H^1(M)\subseteq\cD(P_\theta^{1/2})$ and
\[
\|P_\theta^{1/2}f\|_2\leq CR\|f\|_{H^1}
\quad\text{for every }f\in H^1(M).
\]
For $0\leq s\leq1$, equip $\cD(P_\theta^{s/2})$ with the norm
$\|P_\theta^{s/2}\cdot\|_2$. Let $\operatorname{Id}$ denote the
identity map on $C^\infty(M,\C)$. At the two endpoints, we have
\[
\|\operatorname{Id}f\|_2=\|f\|_2
\quad\text{and}\quad
\|\operatorname{Id}f\|_{\cD(P_\theta^{1/2})}
=\|P_\theta^{1/2}f\|_2
\leq CR\|f\|_{H^1}.
\]
Calder\'on's complex interpolation theorem for these Hilbert scales
therefore gives 
\begin{align}\label{flow:eq:fractional-form-estimate}
\|P_\theta^{\rho/2}f\|_2
\leq \|\operatorname{Id}\|_{L^2\to L^2}^{1-\rho}
\|\operatorname{Id}\|_{H^1\to\cD(P_\theta^{1/2})}^{\rho}
\|f\|_{H^\rho}
\leq CR^\rho\|f\|_{H^\rho}, \quad f\in H^\rho(M).
\end{align}

By the definition of $\|\cdot\|_{\cB_\theta}$,
the operator $P_\theta^{-\rho/2}$ extends uniquely
to a linear isometry from $\cB_\theta$ to
$L^2(M,\mu)$.
For $u\in\cB_\theta$, set
$v=P_\theta^{-\rho/2}u$ and define its action
on $\psi\in C^\infty(M,\C)$ by
\[
u[\psi]:=\left\langle P_\theta^{\rho/2}\overline{\psi},v\right\rangle_{L^2}.
\]
For $u\in L^2(M,\mu)$, by the self-adjointness of $P_\theta^{-\rho/2}$, 
we have
\begin{align}
u[\psi]
=\left\langle P_\theta^{\rho/2}\overline{\psi},
P_\theta^{-\rho/2}u\right\rangle_{L^2}
=\left\langle P_\theta^{-\rho/2}
P_\theta^{\rho/2}\overline{\psi},u\right\rangle_{L^2}
=\left\langle\overline{\psi},u\right\rangle_{L^2}
=\int_M u\psi\,\rd\mu.
\end{align}
By \eqref{flow:eq:fractional-form-estimate}, we have
\begin{align}
|u[\psi]|
\leq\|P_\theta^{\rho/2}\overline{\psi}\|_2\|v\|_2
\leq CR^\rho\|\psi\|_{H^\rho}\|u\|_{\cB_\theta}.
\end{align}
Since $C^\infty(M,\C)$ is dense in $H^\rho(M)$,
$u$ extends uniquely to a bounded linear functional on $H^\rho(M)$.
By the duality between $H^\rho(M)$ and $H^{-\rho}(M)$,
we obtain $u\in H^{-\rho}(M)$ and 
\begin{align}\label{flow:eq:B-sobolev-embedding}
\|u\|_{H^{-\rho}}
\leq C\sup_{\substack{\psi\in C^\infty(M,\C)\\
\|\psi\|_{H^\rho}\leq1}}|u[\psi]|
\leq CR^\rho\|u\|_{\cB_\theta}.
\end{align}

It remains to show that the continuous map
$\cB_\theta\to H^{-\rho}(M)$ constructed above is injective. 
Suppose that $u[\psi]=0$ for every
$\psi\in C^\infty(M,\C)$.
Then we have 
$\langle P_\theta^{\rho/2}\overline{\psi},v\rangle_{L^2}=0$
for every such $\psi$. 
Since $P_\theta\geq I$, the operator
$P_\theta^{\rho/2}$ maps
$\cD(P_\theta^{\rho/2})$ onto $L^2(M,\mu)$. 
By \eqref{flow:prop:space-(1)}, $C^\infty(M,\C)$ is dense in
$\cD(P_\theta^{\rho/2})$ with respect to the graph norm.
Since $P_\theta^{\rho/2}$ maps
$\cD(P_\theta^{\rho/2})$ onto $L^2(M,\mu)$, it follows that
$P_\theta^{\rho/2}(C^\infty(M,\C))$ is dense in $L^2(M,\mu)$.
Hence $v=0$, and therefore
$\|u\|_{\cB_\theta}=\|v\|_2=0$.
This proves that $\cB_\theta$ embeds continuously
and injectively into $H^{-\rho}(M)$.

\smallskip\noindent{\bf Step 2. Construction of the space $\cE_\theta$.}
We next establish the continuous embedding
$\cE_\theta\hookrightarrow\cB_\theta$.
Since $e\in K_s$ and $V_\theta^s(e)=\operatorname{Id}$,
for every $f\in C^\infty(M,\C)$, we have
\[
\|f\|_{\cB_\theta}
=\|V_\theta^s(e)f\|_{\cB_\theta}
\leq\sup_{n\in K_s}\|V_\theta^s(n)f\|_{\cB_\theta}
=p_0(f)\leq\|f\|_{\cE_\theta}.
\]
Thus, the inclusion of $C^\infty(M,\C)$ into $\cB_\theta$ 
extends to a continuous linear map
from $\cE_\theta$ to $\cB_\theta$.
To prove that this map is injective, let
$u\in\cE_\theta$ have zero image in $\cB_\theta$,
and choose a sequence $(u_m)_{m\geq1}$ in
$C^\infty(M,\C)$ such that $\|u_m-u\|_{\cE_\theta}\to 0$.
Then $\|u_m\|_{\cB_\theta}\to 0$.
Combining this with \eqref{flow:eq:B-sobolev-embedding}, 
we derive $u_m\to 0$ in $H^{-\rho}(M)$.

For every $1\leq j\leq l$, recall that
$D_{\theta,Z_j}^s=Z_j-i\langle\theta,b_{Z_j}^s\rangle$. 
The smooth vector field $Z_j$ defines a bounded
operator from $H^{-\rho}(M)$ to $H^{-\rho-1}(M)$,
while multiplication by 
$\langle\theta,b_{Z_j}^s\rangle$ is bounded on $H^{-\rho}(M)$ 
by Lemma \ref{flow:lem:holonomy}.
Consequently, we obtain 
\[
D_{\theta,Z_j}^su_m\to 0 \quad\text{in }H^{-\rho-1}(M).
\]
Since $e\in K_s$, by the definition of $p_1$, we have
\begin{align}
\|D_{\theta,Z_j}^su_m-D_{\theta,Z_j}^su_n\|_{\cB_\theta}
\leq p_1(u_m-u_n)
\leq\|u_m-u_n\|_{\cE_\theta}\to 0
\end{align}
as $m,n\to\infty$.
Thus, $(D_{\theta,Z_j}^su_m)_{m\geq1}$ 
is a Cauchy sequence in $\cB_\theta$.
Since
$\cB_\theta\hookrightarrow H^{-\rho}(M)
\hookrightarrow H^{-\rho-1}(M)$
and $D_{\theta,Z_j}^su_m\to0$ in $H^{-\rho-1}(M)$,
the limit of $(D_{\theta,Z_j}^su_m)_{m\geq1}$
in $\cB_\theta$ must be zero.
It follows that
\[
D_{\theta,Z_j}^su_m\to0
\quad\text{in }\cB_\theta
\text{ and hence in }H^{-\rho}(M).
\]
For each fixed $n\in K_s$, the boundedness of
$V_\theta^s(n)$ on $H^{-\rho}(M)$ gives
\[
V_\theta^s(n)u_m\to 0,\quad V_\theta^s(n)D_{\theta,Z_j}^su_m\to 0
\]
in $H^{-\rho}(M)$.
By the definitions of $p_0$ and $p_1$, 
both sequences converge in $\cB_\theta$, uniformly for $n\in K_s$.
Since $\cB_\theta$ embeds injectively into $H^{-\rho}(M)$, 
their limits in $\cB_\theta$ are zero for every $n\in K_s$. 
Hence, we obtain $\|u_m\|_{\cE_\theta}\to 0$, which implies that $u=0$.

Therefore, $\cE_\theta$ is continuously embedded in $\cB_\theta$.
The same approximation argument shows that,
for every $u\in\cE_\theta$ and $n\in K_s$, the extensions of
$V_\theta^s(n)u$, $D_{\theta,Z_j}^su$ and $V_\theta^s(n)D_{\theta,Z_j}^su$
to $\cE_\theta$ with values in $\cB_\theta$
coincide with their distributional actions.

Since $P_\theta\geq I$, we have $\|f\|_{\cB_\theta}\leq\|f\|_2$ for every
$f\in L^2(M,\mu)$. 
By the unitarity of $V_\theta^s(n)$, we obtain, 
for every $f\in C^\infty(M,\C)$, 
\[
p_0(f)\leq\|f\|_2,\quad 
p_1(f) \leq \left(\sum_{j=1}^l\|D_{\theta,Z_j}^sf\|_2^2\right)^{1/2}
\leq CR\|f\|_{H^1}. 
\]
It follows that $\|f\|_{\cE_\theta}\leq CR\|f\|_{H^1}$.
By density, the inclusion of $C^\infty(M,\C)$
into $\cE_\theta$ extends to a bounded linear
map from $H^1(M)$ to $\cE_\theta$.
Since its composition with the embedding
$\cE_\theta\hookrightarrow H^{-\rho}(M)$ is
the natural inclusion of $H^1(M)$ into
$H^{-\rho}(M)$, this map is injective.

Consequently, we obtain the continuous embeddings
\[
H^1(M)\hookrightarrow\cE_\theta
\hookrightarrow\cB_\theta
\hookrightarrow H^{-\rho}(M).
\]

\smallskip\noindent{\bf Step 3. Contraction and strong continuity.}
For every $f\in C^\infty(M,\C)$,
the unitarity of $U_\theta(t)$ and Lemma \ref{flow:lem:holonomy} give
\begin{align}
\|P_\theta^{1/2}U_\theta(t)f\|_2^2
&=\|U_\theta(t)f\|_2^2+\sum_{j=1}^k
\|D_{\theta,Y_j}^uU_\theta(t)f\|_2^2\\
&=\|f\|_2^2+\sum_{j=1}^k\|D_{\theta,\Ad(a_t^{-1})Y_j}^uf\|_2^2\\
&\leq\|f\|_2^2+
k\|\Ad(a_t^{-1})|_{\nuu}\|^2
\sum_{i=1}^k\|D_{\theta,Y_i}^uf\|_2^2\\
&\leq C_t^2\left(\|f\|_2^2+
\sum_{i=1}^k\|D_{\theta,Y_i}^uf\|_2^2\right)
=C_t^2\|P_\theta^{1/2}f\|_2^2, 
\end{align}
where $C_t$ is independent of $\theta$ and $f$.
By the density of $C^\infty(M,\C)$ in
$\cD(P_\theta^{1/2})$ with respect to the norm
$\|P_\theta^{1/2}\cdot\|_2$ and the closedness
of $P_\theta^{1/2}$, this estimate extends to
every $f\in\cD(P_\theta^{1/2})$.
Applying the same argument to $U_\theta(-t)$,
we conclude that $U_\theta(t)$ maps
$\cD(P_\theta^{1/2})$ onto itself.

Recall that the inner product on $\nuu$ was
chosen so that, for some $\kappa>0$, 
\[
|\Ad(a_t^{-1})Y|\geq e^{\kappa t}|Y|
\]
for every $Y\in\nuu$ and $t\geq0$. 
Since $Y_1,\ldots,Y_k$ is an orthonormal basis,
the corresponding matrix inequality gives
\[
\sum_{j=1}^k
\|D_{\theta,\Ad(a_t^{-1})Y_j}^uf\|_2^2
\geq e^{2\kappa t}
\sum_{j=1}^k\|D_{\theta,Y_j}^uf\|_2^2.
\]
Consequently, for every $t\geq0$, we have 
\begin{align}
\|P_\theta^{1/2}U_\theta(t)f\|_2^2
\geq\|f\|_2^2+
e^{2\kappa t} \sum_{j=1}^k\|D_{\theta,Y_j}^uf\|_2^2
=\|f\|_2^2+
e^{2\kappa t}\left(\|P_\theta^{1/2}f\|_2^2-\|f\|_2^2\right).
\end{align}
Thus, by approximation in $\cD(P_\theta^{1/2})$,
we obtain
\begin{align}\label{flow:eq:form-comparison}
U_\theta(t)^*P_\theta U_\theta(t)
\geq I+e^{2\kappa t}(P_\theta-I)
\end{align}
in the sense of quadratic forms.
Combining this with the fact that 
the function $\lambda\mapsto\lambda^{-\rho}$ is operator
monotone decreasing, we obtain 
\begin{align}
U_\theta(t)^*P_\theta^{-\rho}U_\theta(t)
\leq \left(I+e^{2\kappa t}(P_\theta-I)\right)^{-\rho}
\leq P_\theta^{-\rho}.
\end{align}
Consequently, for every $f\in L^2(M,\mu)$,
we have
\begin{align}
\|U_\theta(t)f\|_{\cB_\theta}^2
=\|P_\theta^{-\rho/2}U_\theta(t)f\|_2^2
=\langle f,U_\theta(t)^*P_\theta^{-\rho}U_\theta(t)f\rangle_{L^2}
\leq\langle f,P_\theta^{-\rho}f\rangle_{L^2}
=\|f\|_{\cB_\theta}^2.
\end{align}
By completion, $U_\theta(t)$ extends to a
contraction on $\cB_\theta$ for every $t\geq0$.

We next establish the contraction estimates
for $p_0$ and $p_1$.
By Lemma \ref{flow:lem:holonomy}, we have
\[
V_\theta^s(n)U_\theta(t)
=U_\theta(t)V_\theta^s(\alpha_t(n)),\quad 
D_{\theta,Z_j}^sU_\theta(t)
=U_\theta(t)D_{\theta,\Ad(a_t^{-1})Z_j}^s.
\]
Since $\alpha_t(K_s)\subseteq K_s$ for $t\geq0$,
for every $f\in C^\infty(M,\C)$, we derive 
\begin{align}
p_0(U_\theta(t)f)
=\sup_{n\in K_s} \|U_\theta(t)V_\theta^s(\alpha_t(n))f \|_{\cB_\theta}
\leq\sup_{n\in K_s} \|V_\theta^s(\alpha_t(n))f\|_{\cB_\theta}
\leq p_0(f).
\end{align}
Similarly, using $\|\Ad(a_t^{-1})|_{\ns}\|\leq e^{-\kappa t}$ 
and the fact that $\cB_\theta$ is a Hilbert space, we obtain  
\begin{align}
p_1(U_\theta(t)f)
&=\sup_{n\in K_s}
\left(\sum_{j=1}^l\|U_\theta(t)V_\theta^s(\alpha_t(n))
D_{\theta,\Ad(a_t^{-1})Z_j}^sf\|_{\cB_\theta}^2\right)^{1/2}\\
&\leq\sup_{n\in K_s}
\left(\sum_{j=1}^l\|V_\theta^s(\alpha_t(n))
D_{\theta,\Ad(a_t^{-1})Z_j}^sf\|_{\cB_\theta}^2\right)^{1/2}\\
&\leq e^{-\kappa t}
\sup_{n\in K_s}
\left(\sum_{j=1}^l\|V_\theta^s(\alpha_t(n))
D_{\theta,Z_j}^sf\|_{\cB_\theta}^2\right)^{1/2}
\leq e^{-\kappa t}p_1(f).
\end{align}
It follows that
\[
\|U_\theta(t)f\|_{\cE_\theta}
\leq p_0(f)+e^{-\kappa t}p_1(f)
\leq\|f\|_{\cE_\theta}.
\]
Thus, $U_\theta(t)$ extends uniquely to a contraction
on $\cE_\theta$ for every $t\geq0$, and the estimates
for $p_0$ and $p_1$ extend to every $u\in\cE_\theta$. 
By density of $C^\infty(M,\C)$ in $\cE_\theta$,
the identity $U_\theta(t+s)=U_\theta(t)U_\theta(s)$
holds on $\cE_\theta$ for every $t,s\geq0$. 
For $f\in C^\infty(M,\C)$, smoothness of the flow and of
$\varphi$ gives $U_\theta(t)f\to f$ in $H^1(M)$ as $t\to0$.
Thus, by the continuous embedding
$H^1(M)\hookrightarrow\cE_\theta$, as $t\to0$, we obtain
\[
\|U_\theta(t)f-f\|_{\cE_\theta}\leq CR\|U_\theta(t)f-f\|_{H^1}\to0. 
\]
Since $C^\infty(M,\C)$ is dense in $\cE_\theta$
and $U_\theta(t)$ is a contraction on $\cE_\theta$,
the same convergence holds for every $u\in\cE_\theta$.
This proves that $(U_\theta(t))_{t\geq0}$ is a
strongly continuous contraction semigroup on
$\cE_\theta$.

\smallskip\noindent{\bf Step 4. The generator domain and approximation by smooth functions.}
Let $\cL_\theta$ be the infinitesimal generator of
$(U_\theta(t))_{t\geq0}$ on $\cE_\theta$.
For every $u\in\cD(\cL_\theta)$, we have
\[
\frac{U_\theta(t)u-u}{t}\to\cL_\theta u
\quad\text{in }\, \cE_\theta 
\]
as $t\to 0^+$. By the continuous embedding
$\cE_\theta\hookrightarrow H^{-\rho}(M)$,
the convergence also holds in the sense of
distributions.

For each fixed $t$, the smoothness of $g_t$ and
$\varphi$ implies that $U_\theta(t)$ is bounded on $H^{-\rho}(M)$. 
By density of $C^\infty(M,\C)$ in $\cE_\theta$,
its restriction to $\cE_\theta$ agrees with the
strongly continuous contraction semigroup
on $\cE_\theta$ constructed above.
By the definition of $U_\theta(t)$ and the $g_t$-invariance of $\mu$, 
for every $\psi\in C^\infty(M,\C)$, we have
\begin{align}
(\cL_\theta u)[\psi]
&= \lim_{t\to 0^+}\left(\frac{U_\theta(t)u-u}{t}\right)[\psi]
=\lim_{t\to 0^+}
\left(\frac{u\left[e^{i\langle\theta,S_t\varphi\circ g_{-t}
\rangle}\psi\circ g_{-t}\right]-u[\psi]}{t}\right)\\
&=u[-X\psi+i\langle\theta,\varphi\rangle\psi]
=(L_\theta u)[\psi].
\end{align}
Hence $\cL_\theta u=L_\theta u$ in the sense of distributions.
For every $f\in C^\infty(M,\C)$, we have
\[
\frac{U_\theta(t)f-f}{t}\to L_\theta f
\quad\text{in }H^1(M)
\]
as $t\to 0^+$.
By the continuous embedding
$H^1(M)\hookrightarrow\cE_\theta$, it follows that
$f\in\cD(\cL_\theta)$ and $\cL_\theta f=L_\theta f$.

Finally, we will prove the density of $C^\infty(M,\C)$ 
in $\cD(\cL_\theta)$ with respect to the norm
$\|u\|_{\cE_\theta}+\|\cL_\theta u\|_{\cE_\theta}$.

Fix $u\in\cD(\cL_\theta)$ and set $f=(I-\cL_\theta)u$. 
We have 
\[
u-e^{-T}U_\theta(T)u
=-\int_0^T \frac{\rd}{\rd t}\left(e^{-t}U_\theta(t)u\right)\,\rd t
=\int_0^T e^{-t}U_\theta(t)f\,\rd t.
\]
By the contraction property of $U_\theta(t)$,
letting $T\to\infty$ yields
\[
u=\int_0^\infty e^{-t}U_\theta(t)f\,\rd t
\]
in $\cE_\theta$.
Choose a sequence $(f_m)_{m\geq1}$ in $C^\infty(M,\C)$ 
such that $f_m\to f$ in $\cE_\theta$, and define
\[
v_m:=\int_0^m e^{-t}U_\theta(t)f_m\,\rd t.
\]
Since $U_\theta(t)f_m$ is smooth in $(t,x)$,
we have $v_m\in C^\infty(M,\C)$ and 
\begin{align}
\|v_m-u\|_{\cE_\theta}
&\leq\int_0^m e^{-t}\|U_\theta(t)(f_m-f)\|_{\cE_\theta}\,\rd t
+\int_m^\infty e^{-t}\|U_\theta(t)f\|_{\cE_\theta}\,\rd t\\
&\leq\|f_m-f\|_{\cE_\theta}
+e^{-m}\|f\|_{\cE_\theta}
\to 0.
\end{align}
Since $v_m\in C^\infty(M,\C)$, we have $\cL_\theta v_m=L_\theta v_m$.
Thus, we obtain
\begin{align}
\cL_\theta v_m
&=L_\theta v_m
=\int_0^m e^{-t}L_\theta U_\theta(t)f_m\,\rd t
=\int_0^m e^{-t}\frac{\rd}{\rd t}U_\theta(t)f_m\,\rd t\\
&=\left.e^{-t}U_\theta(t)f_m\right|_0^m
+\int_0^m e^{-t}U_\theta(t)f_m\,\rd t
=e^{-m}U_\theta(m)f_m-f_m+v_m.
\end{align}
By contraction property of $U_\theta(m)$ and the convergence of $f_m$, we have
\[
\|e^{-m}U_\theta(m)f_m\|_{\cE_\theta} \leq e^{-m}\|f_m\|_{\cE_\theta}\to 0.
\]
Consequently, $\cL_\theta v_m\to u-f=\cL_\theta u$ in $\cE_\theta$.
Thus, we conclude that
\[
\|v_m-u\|_{\cE_\theta}+\|\cL_\theta v_m-\cL_\theta u\|_{\cE_\theta}\to 0.
\]
This proves the required density and completes
the proof.
\end{proof}

\begin{lemma}[Uniform compact-kernel approximation]
\label{flow:lem:kernel}
Fix $0<\rho<1$, set $d_u=\dim\mathfrak n^u$, and let
$Y_1,\ldots,Y_{d_u}$ be a fixed basis of $\mathfrak n^u$. 
For every strongly continuous unitary representation $\pi$ of $N^u$ 
on a Hilbert space $\mathcal H_\pi$, let
\[
P_\pi=I+\sum_{j=1}^{d_u} \rd\pi(Y_j)^*\rd\pi(Y_j)
\]
be the positive self-adjoint operator associated
with the corresponding closed quadratic form.
For $k\in L^1(N^u)$, we write
\[
\pi(k)=\int_{N^u}k(n)\pi(n^{-1})\,\rd n.
\]
Unitarity gives
\[
\|\pi(k)\|_{\mathcal H_\pi\to\mathcal H_\pi}
\leq\|k\|_{L^1(N^u)}.
\]
For every $\epsilon>0$, there exists
$k\in C_c^\infty(N^u)$, depending only on
$\epsilon$, $\rho$, the group $N^u$, and the chosen basis of
$\mathfrak n^u$, and independent of $\pi$, such that
\begin{align}\label{flow:lem:kernel-(1)}
\left\|\left(P_\pi^{-(1+\rho)/2}-\pi(k)\right)
P_\pi^{\rho/2}\right\|_{\mathcal H_\pi\to\mathcal H_\pi}
\leq\epsilon,
\end{align}
where the operator on $\mathcal D(P_\pi^{\rho/2})$
is extended by continuity to a bounded operator on $\mathcal H_\pi$.

In particular, for every $\epsilon>0$, 
there exists $k_u\in C_c^\infty(N^u)$, independent of $\theta$, 
such that 
\begin{align}\label{flow:lem:kernel-(2)}
\left\|P_\theta^{-(1+\rho)/2}-V_\theta^u(k_u)
\right\|_{\cB_\theta\to L^2(M,\mu)}
\leq\epsilon,
\end{align}
where 
$\displaystyle
V_\theta^u(k_u) =\int_{N^u}k_u(n)V_\theta^u(n)\,\rd n$.
\end{lemma}

\begin{proof}
Write $a=(1+\rho)/2$ and $b=\rho/2$.
Since $P_\pi\geq I$, the spectral theorem gives
\[
P_\pi^{-a}
=\frac{1}{\Gamma(a)}\int_0^\infty t^{a-1}e^{-tP_\pi}\,\rd t,
\]
where $\Gamma$ denotes the Gamma function.
For $0<\delta<1<L$, we set
\[
S_{\pi,\delta,L}
:=\frac{1}{\Gamma(a)}\int_\delta^L t^{a-1}e^{-tP_\pi}\,\rd t.
\]
Since $\operatorname{spec}(P_\pi)\subseteq[1,\infty)$, the spectral
theorem gives
\[
\|e^{-tP_\pi}P_\pi^b\|
\leq\sup_{\lambda\geq1}\lambda^be^{-t\lambda}
\leq C_bt^{-b}\quad(t>0),
\quad
\|e^{-tP_\pi}P_\pi^b\|\leq C_be^{-t/2}\quad(t\geq1).
\]
Hence, after multiplication by $P_\pi^b$, the contributions of
$(0,\delta)$ and $(L,\infty)$ to the integral representation of
$P_\pi^{-a}$ have operator norms bounded, respectively, by
\[
C_\rho\int_0^\delta t^{a-b-1}\,\rd t
\leq C_\rho\delta^{1/2},
\quad 
C_\rho\int_L^\infty t^{a-1}e^{-t/2}\,\rd t
\leq C_\rho e^{-L/2}.
\]
 Here $a-b=1/2$ and $a<1$, and all bounds are uniform in $\pi$.
Thus, we obtain 
\begin{align}\label{flow:lem:kernel-(3)}
\|(P_\pi^{-a}-S_{\pi,\delta,L})P_\pi^b\|
\leq C_\rho(\delta^{1/2}+e^{-L/2}).
\end{align}
The constants $C_b$ and $C_\rho$ depend only on
$\rho$ and are independent of $\pi$, $\delta$, and $L$.

Let $\Delta$ be the left-invariant sub-Laplacian
on $N^u$ defined by $\displaystyle\Delta=-\sum_{j=1}^{d_u}Y_j^2$. 
For the fixed numbers $\delta$ and $L$, we define
\[
F_{\delta,L}(\lambda)
:=\frac{1}{\Gamma(a)}\int_\delta^L t^{a-1}e^{-t(1+\lambda)}\,\rd t,
\quad \lambda\geq0.
\]
Since $\delta>0$, the function $F_{\delta,L}$
and all its derivatives decay exponentially
as $\lambda\to\infty$.
In particular, $F_{\delta,L}$ belongs to
the Schwartz class on $[0,\infty)$.

Since $N^u$ is a connected nilpotent Lie group,
it has polynomial growth.
By \cite[Theorem 1.1]{MRT}, the operator
$F_{\delta,L}(\Delta)$ has a convolution kernel
$q\in\Sch(N^u)$.
Since $F_{\delta,L}$ is continuous and $q\in L^1(N^u)$,
it follows from \cite[Proposition 1.5]{MRT} that
\begin{align}\label{flow:lem:kernel-MRT}
\pi(q)=F_{\delta,L}(\overline{\rd\pi(\Delta)})
\end{align}
for every strongly continuous unitary representation $\pi$ of $N^u$, 
where $\overline{\rd\pi(\Delta)}$ denotes the self-adjoint closure 
of $\rd\pi(\Delta)$ on the space of smooth vectors of $\pi$
(see \cite[the discussion following Proposition 1.5]{MRT}).

The representation argument \eqref{common:eq:kernel-form} in the proof
of Lemma \ref{nil:lem:smoothing}\textup{(iii)} applies here with the
present nilpotent group $N^u$, its basis $(Y_j)$, and the arbitrary
representation $\pi$ on $\mathcal H_\pi$. In particular,
$P_\pi=I+\overline{\rd\pi(\Delta)}$. 
Consequently, by the definition of $F_{\delta,L}$, 
\eqref{flow:lem:kernel-MRT} and the spectral theorem, we obtain
\begin{align}\label{flow:lem:kernel-(4)}
\pi(q)
=F_{\delta,L}(\overline{\rd\pi(\Delta)})
=F_{\delta,L}(P_\pi-I)
=\frac{1}{\Gamma(a)} \int_\delta^L t^{a-1}e^{-tP_\pi}\,\rd t
=S_{\pi,\delta,L}.
\end{align}
Since $q$ is the convolution kernel of
$F_{\delta,L}(\Delta)$, it depends only on
$\rho,\delta,L$ and the fixed sub-Laplacian $\Delta$,
and is independent of $\pi$.

We now approximate $q$ by compactly supported
smooth kernels.
For each $j=1,\ldots,d_u$, let $Y_j^R$ denote
the right-invariant vector field corresponding
to $Y_j$, namely,
\[
Y_j^Rr(n)
=\left.\frac{\rd}{\rd s}r(\exp(sY_j)n)\right|_{s=0}.
\] 
Set $\displaystyle\Delta_R=-\sum_{j=1}^{d_u}(Y_j^R)^2$. 
Choose a sequence $q_\ell\in C_c^\infty(N^u)$
converging to $q$ in the Schwartz topology.
Since right-invariant differential operators
on the nilpotent group $N^u$ preserve the Schwartz space, 
as $\ell\to\infty$, we have
\begin{align}\label{flow:lem:kernel-(5)}
\|q-q_\ell\|_{L^1}+\|(I+\Delta_R)(q-q_\ell)\|_{L^1}\to 0. 
\end{align}

For $r\in\Sch(N^u)$, repeating the calculation preceding
\eqref{common:eq:kernel-weight} gives
\[
\pi(r)P_\pi f=\pi((I+\Delta_R)r)f
\]
for every smooth vector $f$ of $\pi$. The approximation argument
used there extends this identity to every $f\in\cD(P_\pi)$.
By unitarity, we therefore have
\begin{align}\label{flow:lem:kernel-(6)}
\|\pi(r)P_\pi\|_{\mathcal H_\pi\to\mathcal H_\pi}
\leq\|(I+\Delta_R)r\|_{L^1(N^u)}.
\end{align}
Since $0<b<1$ and $P_\pi\geq I$, the same estimate holds with $P_\pi^b$
in place of $P_\pi$, as proved there by applying the first bound to
$P_\pi^{b-1}v$ for $v\in\cD(P_\pi^b)$.
Applying this estimate to $r=q-q_\ell$
and using \eqref{flow:lem:kernel-(5)}, we obtain, uniformly in $\pi$, 
\begin{align}\label{flow:lem:kernel-(7)}
\|(\pi(q)-\pi(q_\ell))P_\pi^b\|
\leq\|(I+\Delta_R)(q-q_\ell)\|_{L^1}
\to 0.
\end{align}

Fix $\epsilon>0$.
By \eqref{flow:lem:kernel-(3)}, 
we choose $\delta>0$ sufficiently small and $L>1$
sufficiently large such that for every $\pi$, 
\[
\|(P_\pi^{-a}-S_{\pi,\delta,L})P_\pi^b\|\leq\frac{\epsilon}{2}. 
\]
For these fixed $\delta$ and $L$, by \eqref{flow:lem:kernel-(7)}, 
choose $\ell$ sufficiently large such that for every $\pi$, 
\[
\|(\pi(q)-\pi(q_\ell))P_\pi^b\|\leq\frac{\epsilon}{2}. 
\] 
Setting $k=q_\ell$ and using
\eqref{flow:lem:kernel-(4)}, we obtain
\begin{align}\label{flow:lem:kernel-(8)}
\|(P_\pi^{-a}-\pi(k))P_\pi^b\|
\leq \|(P_\pi^{-a}-S_{\pi,\delta,L})P_\pi^b\|+\|(\pi(q)-\pi(k))P_\pi^b\|
\leq\epsilon.
\end{align}
Since $a=(1+\rho)/2$ and $b=\rho/2$, this proves
\eqref{flow:lem:kernel-(1)}.

Finally, take $\pi=V_\theta^u$. Its infinitesimal generators are
$D_{\theta,Y_j}^u$, so $P_\pi=P_\theta$. Since $N^u$ is unimodular,
$k_u(n):=k(n^{-1})$ satisfies
\[
\pi(k)=\int_{N^u}k(n)V_\theta^u(n^{-1})\,\rd n
=\int_{N^u}k_u(n)V_\theta^u(n)\,\rd n=V_\theta^u(k_u).
\]
For $u\in L^2(M)$ put $v=P_\theta^{-\rho/2}u$. Then
$v\in\cD(P_\theta^{\rho/2})$, $u=P_\theta^{\rho/2}v$, and
\eqref{flow:lem:kernel-(8)} gives
\[
\|(P_\theta^{-(1+\rho)/2}-V_\theta^u(k_u))u\|_2
\leq\epsilon\|v\|_2=\epsilon\|u\|_{\cB_\theta}.
\]
Moreover, since $P_\theta\geq I$ and
$v=P_\theta^{-\rho/2}u$, we have
\[
\|P_\theta^{-(1+\rho)/2}u\|_2
=\|P_\theta^{-1/2}v\|_2
\leq\|v\|_2
=\|u\|_{\cB_\theta}.
\]
Thus, both $P_\theta^{-(1+\rho)/2}$ and $V_\theta^u(k_u)$ 
extend by density to bounded operators from $\cB_\theta$ to $L^2$,
and their extensions satisfy 
\[
\left\|P_\theta^{-(1+\rho)/2}
-V_\theta^u(k_u)\right\|_{\cB_\theta\to L^2}
\leq\epsilon.
\]
Since $k_u$ is independent of $\theta$,
this proves \eqref{flow:lem:kernel-(2)}
and completes the proof.
\end{proof}

\begin{lemma}\label{flow:lem:commutator}
Let $\mathcal P$, $\mathcal U$, 
and $q_0$ be fixed as in Lemma \ref{flow:lem:averaging}\textup{(ii)}, 
with $\beta=\eta_0/4$ and $0<\rho<\eta_0/4$. 
For each $\theta\in\R^d$, 
let $L_\theta^{(2)}$ denote the infinitesimal generator of 
the strongly continuous unitary group $(U_\theta(t))_{t\in\R}$ on $L^2(M,\mu)$. 
There exists $q_1\in C_c^\infty(\mathcal U)$, 
independent of $\theta$, such that
\[
\operatorname{supp}q_1\subseteq\operatorname{supp}q_0, \quad
\int_{\mathcal P}q_1(\mathbf n)\,\rd\mathbf n=0.
\]
Set $K_0=K_{q_0}$ and $K_1=K_{q_1}$, understood as 
the bounded extensions from $H^{-\rho}(M)$ to $C^\beta(M,\C)$ given by
Lemma \ref{flow:lem:averaging}\textup{(ii)}.
Then, for every $\theta\in\R^d$ and every $u\in\cD(\cL_\theta)$, we have
$K_0u\in C^\beta(M,\C)\cap\cD(L_\theta^{(2)})$ and
\begin{align}\label{flow:eq:generator-commutator}
L_\theta^{(2)}K_0u=K_0\cL_\theta u+K_1u,\quad \text{in } L^2(M,\mu). 
\end{align}
Consequently, in the sense of distributions, we have 
\[
L_\theta K_0u=K_0\cL_\theta u+K_1u. 
\]
\end{lemma}

\begin{proof}
Use $C_\rho=C_{\mathfrak A,\rho}$ from Lemma
\ref{flow:lem:averaging}; the density norms remain explicit below.
The time interval is chosen so that the image of
$\operatorname{supp}q_0$ is contained in $\mathcal U$.
Its length depends only on $\operatorname{supp}q_0$ and
$\mathcal U$, and is independent of $\theta$.

For $\mathbf n=(n_1,\ldots,n_\ell)\in\mathcal P$,
we define
$\boldsymbol\alpha_t(\mathbf n)
:=(\alpha_t(n_1),\ldots,\alpha_t(n_\ell))$.
By Lemma \ref{flow:lem:holonomy},
we have, for each $1\leq j\leq\ell$,
\[
U_\theta(t)V_\theta^{\sigma_j}(n_j)U_\theta(-t)
=V_\theta^{\sigma_j}(\alpha_{-t}(n_j)).
\]
Note that $V_\theta$ is defined in Lemma \ref{flow:lem:averaging}\textup{(ii)}.
Then, we obtain
\begin{align}
U_\theta(t)V_\theta(\mathbf n)U_\theta(-t)
=U_\theta(t)\left(\prod_{j=1}^\ell V_\theta^{\sigma_j}(n_j)\right)U_\theta(-t)
=\prod_{j=1}^\ell V_\theta^{\sigma_j}(\alpha_{-t}(n_j))
=V_\theta(\boldsymbol\alpha_{-t}(\mathbf n))
\end{align}
as bounded operators on $L^2(M,\mu)$.
Consequently, by the definition of $K_0$, we obtain
\begin{align}\label{flow:lem:commutator-(1)}
U_\theta(t)K_0U_\theta(-t)
=\int_{\mathcal P}q_0(\mathbf n)
V_\theta(\boldsymbol\alpha_{-t}(\mathbf n))
\,\rd\mathbf n
=\int_{\mathcal P}q^{(t)}(\mathbf n)
V_\theta(\mathbf n)\,\rd\mathbf n
=K_{q^{(t)}},
\end{align}
where $q^{(t)}$ is defined by
$q^{(t)}(\mathbf n)\,\rd\mathbf n
=(\boldsymbol\alpha_{-t})_*\left(q_0(\mathbf n)\,\rd\mathbf n\right)$.
Equivalently,
$q^{(t)}(\mathbf n)=q_0(\boldsymbol\alpha_t(\mathbf n))J_t(\mathbf n)$,
where $J_t(\mathbf n)>0$ is the Jacobian of $\boldsymbol\alpha_t$
with respect to the product Haar measure $\rd\mathbf n$.
Since $\boldsymbol\alpha_t$ is a group automorphism, $J_t$ is constant
in $\mathbf n$; it depends smoothly on $t$ and satisfies $J_0=1$.
Clearly, $q^{(t)}$ is independent of $\theta$ and satisfies
\[
\int_{\mathcal P}q^{(t)}(\mathbf n)\,\rd\mathbf n
=\int_{\mathcal P}q_0(\mathbf n)\,\rd\mathbf n=1.
\]

Since $\operatorname{supp}q^{(t)}
=\boldsymbol\alpha_{-t}(\operatorname{supp}q_0)$
and $\operatorname{supp}q_0$ is a compact subset of $\mathcal U$,
the supports of $q^{(t)}$ are contained
in a fixed compact subset of $\mathcal U$ for sufficiently small $|t|$.
Moreover, by the smooth dependence of $\boldsymbol\alpha_t$
and $J_t$ on $t$, the map $t\mapsto q^{(t)}$ is differentiable
with respect to every $C^j$ norm, $j\geq0$.
Set
\[
q_1:=\left.\frac{\rd}{\rd t}q^{(t)}\right|_{t=0}, \quad K_1=K_{q_1}.
\]
Then $q_1\in C_c^\infty(\mathcal U)$ is independent of $\theta$.
Fix $\mathbf n\notin\operatorname{supp}q_0$.
Since $\mathcal P\setminus\operatorname{supp}q_0$ is open and
$\boldsymbol\alpha_t(\mathbf n)\to\mathbf n$ as $t\to 0$, we have
$\boldsymbol\alpha_t(\mathbf n)\notin \operatorname{supp}q_0$
for all sufficiently small $|t|$.
Consequently,
\[
q^{(t)}(\mathbf n)=q_0(\boldsymbol\alpha_t(\mathbf n))J_t(\mathbf n)=0,
\]
which implies that $q_1(\mathbf n)=0$.
Since $\operatorname{supp}q_0$ is closed, we conclude that
$\operatorname{supp}q_1 \subseteq\operatorname{supp}q_0$.
Moreover, since the supports of $q^{(t)}$ are contained
in a fixed compact set for sufficiently small $|t|$, the convergence
\[
\frac{q^{(t)}-q_0}{t}\to q_1 \quad\text{in }C^0(\mathcal P)
\]
also holds in $L^1(\mathcal P)$. Since
$\displaystyle \int_{\mathcal P}q^{(t)}(\mathbf n)\,\rd\mathbf n
=\int_{\mathcal P}q_0(\mathbf n)\,\rd\mathbf n=1$, we obtain
\begin{align}
\left|\int_{\mathcal P}q_1(\mathbf n)\,\rd\mathbf n\right|
=\left|\int_{\mathcal P}
\left(q_1(\mathbf n)-\frac{q^{(t)}(\mathbf n)-q_0(\mathbf n)}{t}\right)
\,\rd\mathbf n\right|
\leq \left\|q_1-\frac{q^{(t)}-q_0}{t}\right\|_{L^1(\mathcal P)}
\to 0
\end{align}
as $t\to 0$.
Thus, we deduce that
$\displaystyle \int_{\mathcal P}q_1(\mathbf n)\,\rd\mathbf n=0$.

By \eqref{flow:eq:submersion-averaging} and
the linearity of $q\mapsto K_q$, we have
\begin{align}
\|K_{q^{(t)}}-K_0\|_{H^{-\rho}\to C^\beta}
&\leq |t|
\left(\left\|\frac{K_{q^{(t)}}-K_0}{t}-K_1\right\|_{H^{-\rho}\to C^\beta}
+\|K_1\|_{H^{-\rho}\to C^\beta}\right)\\
&\leq |t|
\left(C_\rho R\left\|\frac{q^{(t)}-q_0}{t}-q_1\right\|_{C^1}
+\|K_1\|_{H^{-\rho}\to C^\beta}\right)
\to 0
\end{align}
as $t\to 0$.
Thus, we conclude that $K_{q^{(t)}}\to K_0$ in $\mathcal L(H^{-\rho},C^\beta)$.

It follows from \eqref{flow:lem:commutator-(1)} that
$U_\theta(t)K_0=K_{q^{(t)}}U_\theta(t)$
as bounded operators on $L^2(M,\mu)$.
For each fixed $t\in\R$, it follows from the definition of $U_\theta(t)$
and the smoothness of $g_t$ and $\varphi$
that $U_\theta(t)$ is bounded on $H^{-\rho}(M)$.
Moreover, by Lemma \ref{flow:lem:averaging},
both $K_0$ and $K_{q^{(t)}}$ are bounded from
$H^{-\rho}(M)$ to $C^\beta(M,\C)$ for sufficiently small $|t|$.
Consequently, both $U_\theta(t)K_0$ and
$K_{q^{(t)}}U_\theta(t)$ extend to bounded operators
from $H^{-\rho}(M)$ to $L^2(M,\mu)$.
By density of $L^2(M,\mu)$ in $H^{-\rho}(M)$, we obtain
\begin{align}\label{flow:lem:commutator-(2)}
U_\theta(t)K_0u=K_{q^{(t)}}U_\theta(t)u
\end{align}
for every $u\in H^{-\rho}(M)$ and sufficiently
small $|t|$.

Now fix $u\in\cD(\cL_\theta)$.
By the definition of the infinitesimal generator $\cL_\theta$, we have
\[
\frac{U_\theta(t)u-u}{t} \to\cL_\theta u
\quad\text{in }\cE_\theta
\]
as $t\to 0^+$.
By the continuous embedding $\cE_\theta\hookrightarrow H^{-\rho}(M)$
given by Proposition \ref{flow:prop:space}, we obtain
\begin{align}
\left\|\frac{U_\theta(t)u-u}{t}-\cL_\theta u\right\|_{H^{-\rho}}
\leq C_\rho R^\rho \left\|\frac{U_\theta(t)u-u}{t}-\cL_\theta u\right\|_{\cE_\theta}
\to 0
\end{align}
as $t\to 0^+$.
Using \eqref{flow:lem:commutator-(2)}, we obtain
\begin{align}
\frac{U_\theta(t)K_0u-K_0u}{t}
=\frac{K_{q^{(t)}}U_\theta(t)u-K_0u}{t}
=K_{q^{(t)}}\frac{U_\theta(t)u-u}{t}
+\frac{K_{q^{(t)}}-K_0}{t}u
\to K_0\cL_\theta u+K_1u
\end{align}
in $C^\beta(M,\C)$ as $t\to 0^+$.
Since $u,\cL_\theta u\in\cE_\theta$,
the continuous embedding $\cE_\theta\hookrightarrow H^{-\rho}(M)$
and Lemma \ref{flow:lem:averaging} give
$K_0u,\ K_0\cL_\theta u,\ K_1u \in C^\beta(M,\C)$.
Since $C^\beta(M,\C)$ is continuously embedded in $L^2(M,\mu)$, we have
\begin{align}
\lim_{t\to 0^+}\frac{U_\theta(t)K_0u-K_0u}{t}=K_0\cL_\theta u+K_1u
\quad\text{in }L^2(M,\mu)
\end{align}
Since $L_\theta^{(2)}$ is the infinitesimal generator
of $(U_\theta(t))_{t\in\R}$ on $L^2(M,\mu)$,
this convergence implies that $K_0u\in\cD(L_\theta^{(2)})$ and
$\displaystyle L_\theta^{(2)}K_0u=K_0\cL_\theta u+K_1u$.
This proves \eqref{flow:eq:generator-commutator}.

Finally, for every $h\in\cD(L_\theta^{(2)})$ and $\psi\in C^\infty(M,\C)$,
by the definition of $L_\theta^{(2)}$ and the $g_t$-invariance of $\mu$,
we obtain
\begin{align}
\int_M (L_\theta^{(2)}h)\psi\,\rd\mu
=\lim_{t\to 0^+}\int_M\frac{U_\theta(t)h-h}{t}\psi\,\rd\mu
=\int_M h\left(-X\psi+i\langle\theta,\varphi\rangle\psi\right)\,\rd\mu.
\end{align}
Hence, $L_\theta^{(2)}h=L_\theta h$ in the sense of distributions.
Since $K_0u\in\cD(L_\theta^{(2)})$,
by \eqref{flow:eq:generator-commutator}, we obtain
\[
L_\theta K_0u=L_\theta^{(2)}K_0u=K_0\cL_\theta u+K_1u
\]
in the sense of distributions.
This completes the proof.
\end{proof}

\begin{proposition}\label{flow:prop:regularization}
Assume $H=G$.
Let $\eta_0$ and $\gamma$ be as in
Lemma \ref{flow:lem:averaging}, and fix
\[
\beta=\eta_0/4,
\quad 
0<\rho<\min\{1,\gamma,\eta_0/4\}.
\]
Set $\displaystyle \eta=\frac{\beta}{2(\beta+2\rho)}$. 
There exist constants $c,C>0$, 
independent of $\theta$, $\omega$, and $u$, 
such that the following holds.
For every $\theta\in\R^d$, $\omega\in\R$, and
$u\in\cD(\cL_\theta)$ with $\|u\|_{\cE_\theta}=1$,
set
\[
R=2+|\theta|,\quad \delta=\|(\cL_\theta-i\omega)u\|_{\cE_\theta}.
\]
If $\delta\leq cR^{-6}$, 
then there exists $h\in C^\beta(M,\C)\cap\cD(L_\theta^{(2)})$ such that
\[
\|h\|_2=1,\quad
\|h\|_{C^\beta}\leq CR^3,\quad 
\|(L_\theta^{(2)}-i\omega)h\|_2\leq CR^3\delta^\eta.
\]
\end{proposition}

\begin{proof}
Throughout the proof, all constants are independent of
$\theta$, $\omega$, and $u$.
We assume that the constant $c$ in the condition
$\delta\leq cR^{-6}$ satisfies $0<c\leq1$.

Let $U_s$ and $U_u$ be the identity neighborhoods
given by Lemma \ref{flow:lem:averaging}.
Choose open identity neighborhoods
$W_s\subseteq U_s\cap\operatorname{int}K_s$
and $W_u\subseteq U_u$.
Applying Lemma \ref{flow:lem:averaging} \textup{(ii)}
to $W_s$ and $W_u$, we fix the integer $\ell$,
the sequence $\sigma_1 ,\ldots,\sigma_\ell\in\{s,u\}$,
the parameter space $\mathcal P$, the open subset
$\mathcal U\subset\mathcal P$, and $q_0\in C_c^\infty(\mathcal U)$.
By construction, we have
\[
\overline{\mathcal U}
\subseteq W_{\sigma_1}\times\cdots\times W_{\sigma_\ell}.
\]
In particular, for every
$\mathbf n=(n_1,\ldots,n_\ell)\in\overline{\mathcal U}$,
we have $n_j\in K_s$ whenever $\sigma_j=s$.

Let $q_1\in C_c^\infty(\mathcal U)$ be the function associated with
$q_0$ by Lemma \ref{flow:lem:commutator}, and set
$K_0=K_{q_0}$ and $K_1=K_{q_1}$. The neighborhoods
$U_s,U_u,W_s,W_u$, the word
$\sigma_1 ,\ldots,\sigma_\ell$, the set $\mathcal U$, and the
densities $q_0,q_1$ are fixed throughout the proof. The kernels
introduced below are also fixed once $\beta$ and $\rho$ have been
chosen. All these choices depend only on the underlying homogeneous
flow and the fixed norms, and are independent of
$\theta$, $\omega$, $u$, and $\delta$. Consequently, the constants
in this proposition may depend on the dynamics, the observable,
$\beta$, and $\rho$, but not on $\theta$, $\omega$, $u$, or $\delta$.

\smallskip\noindent{\bf Step 1. Stable invariance and the initial norm.}
Set $\displaystyle r_u=(\cL_\theta-i\omega)u$,
so $r_u\in\cE_\theta$ and $\|r_u\|_{\cE_\theta}=\delta$.
Since $u\in\cD(\cL_\theta)$, we have
\begin{align}
\frac{\rd}{\rd t}\left(e^{i\omega(1-t)}U_\theta(t)u\right)
=e^{i\omega(1-t)} U_\theta(t)(\cL_\theta-i\omega)u
=e^{i\omega(1-t)}U_\theta(t)r_u.
\end{align}
Since $(U_\theta(t))_{t\geq0}$ is a contraction
semigroup on $\cE_\theta$, it follows that
\begin{align}\label{flow:prop:regularization-(0)}
\|U_\theta(1)u-e^{i\omega}u\|_{\cE_\theta}
=\left\|\int_0^1 e^{i\omega(1-t)}U_\theta(t)r_u\,\rd t \right\|_{\cE_\theta}
\leq\|r_u\|_{\cE_\theta}
=\delta.
\end{align}
By the contraction estimate for $p_1$ in
Proposition \ref{flow:prop:space} and
\eqref{flow:prop:regularization-(0)}, we obtain
\begin{align}
p_1(u)
=p_1(e^{i\omega}u)
&\leq p_1(U_\theta(1)u)+p_1(e^{i\omega}u-U_\theta(1)u)\\
&\leq e^{-\kappa}p_1(u)+\|e^{i\omega}u-U_\theta(1)u\|_{\cE_\theta}
\leq e^{-\kappa}p_1(u)+\delta.
\end{align}
Therefore, we derive 
\[
p_1(u)\leq\frac{\delta}{1-e^{-\kappa}}\leq C\delta.
\]

Recall that $K_s$ is the exponential image of 
a sufficiently small closed ball in $\ns$. 
For every $n\in K_s$, write $n=\exp Z$, 
where $Z\in\ns$ and $\exp(tZ)\in K_s$ for every $t\in[0,1]$.
For $f\in C^\infty(M,\C)$, we have 
\[
V_\theta^s(n)f-f
=\int_0^1 V_\theta^s(\exp(tZ)) D_{\theta,Z}^s f\,\rd t.
\]
Writing $Z$ in the fixed basis of $\ns$ and
using the definition of $p_1$, we obtain, uniformly for $n\in K_s$, 
\[
\|V_\theta^s(n)f-f\|_{\cB_\theta}\leq C p_1(f). 
\]
By the definition of $\cE_\theta$, there exists a sequence
$(f_m)_{m\geq1}$ in $C^\infty(M,\C)$ such that
$\|f_m-u\|_{\cE_\theta}\to 0$ as $m\to\infty$. 
In particular, we have
\begin{align}
\|f_m-u\|_{\cB_\theta}&\to 0, \quad 
\sup_{n\in K_s}\|V_\theta^s(n)f_m-V_\theta^s(n)u\|_{\cB_\theta} \to 0,
\end{align}
and
\[
|p_1(f_m)-p_1(u)|
\leq p_1(f_m-u)\to 0.
\]
Hence, passing to the limit in the estimate for $f_m$,
we obtain
\begin{align}\label{flow:prop:regularization-(1)}
\sup_{n\in K_s}
\|V_\theta^s(n)u-u\|_{\cB_\theta}
\leq Cp_1(u)\leq C\delta.
\end{align}
It follows from this and the definition of $p_0$ that 
\[
p_0(u)
=\sup_{n\in K_s}
\|V_\theta^s(n)u\|_{\cB_\theta}\leq\|u\|_{\cB_\theta}+C\delta.
\]
Since $\|u\|_{\cE_\theta}=p_0(u)+p_1(u)=1$, we conclude that
\begin{align}\label{flow:prop:regularization-(2)}
1-C\delta\leq\|u\|_{\cB_\theta}\leq1.
\end{align}

\smallskip\noindent{\bf Step 2. Regularization in the unstable directions.}

Set $J:=P_\theta^{-(1+\rho)/2}$.
Since $P_\theta\geq I$, for every $u\in L^2(M,\mu)$,
\[
\|Ju\|_2
=\|P_\theta^{-1/2}P_\theta^{-\rho/2}u\|_2
\leq\|u\|_{\cB_\theta}.
\]
By density, $J$ extends uniquely to a contraction
from $\cB_\theta$ to $L^2(M,\mu)$. 
Recall the following result established in the proof
of Proposition \ref{flow:prop:space}: 
\[
U_\theta(1)^*P_\theta U_\theta(1)
\geq I+e^{2\kappa}(P_\theta-I).
\]
Since $U_\theta(1)$ is unitary on $L^2(M,\mu)$, 
the spectral theorem implies that
\[
\left(U_\theta(1)^*P_\theta U_\theta(1)\right)^{-\rho}
=
U_\theta(1)^*P_\theta^{-\rho}U_\theta(1).
\]
Since $0<\rho<1$, the function
$\lambda\mapsto\lambda^{-\rho}$ is operator monotone decreasing
on $(0,\infty)$. Therefore,
\begin{align}\label{flow:prop:regularization-(3)}
U_\theta(1)^*P_\theta^{-\rho}U_\theta(1)
\leq
\left(I+e^{2\kappa}(P_\theta-I)\right)^{-\rho}.
\end{align}
Applying \eqref{nil:prop:regularize-(5)} with
$\lambda=e^\kappa>1$ to the spectral values of $P_\theta$ and then
using \eqref{flow:prop:regularization-(3)}, we obtain, for some
$c_*=c_{\rho,\kappa}>0$, 
\begin{align}\label{flow:prop:regularization-(4)}
  U_\theta(1)^*P_\theta^{-\rho}U_\theta(1)
\leq  \left(I+e^{2\kappa}(P_\theta-I)\right)^{-\rho}
\leq P_\theta^{-\rho}-c_*\left(P_\theta^{-\rho}-P_\theta^{-1-\rho}\right).
\end{align}
Consequently, for every $f\in L^2(M,\mu)$, we have
\begin{align}
\|U_\theta(1)f\|_{\cB_\theta}^2
&=\|P_\theta^{-\rho/2}U_\theta(1)f\|_2^2
=\left\langle f,
U_\theta(1)^*P_\theta^{-\rho}U_\theta(1)f 
\right\rangle_{L^2}\\
&\leq\|P_\theta^{-\rho/2}f\|_2^2
-c_*\left(\|P_\theta^{-\rho/2}f\|_2^2
-\|P_\theta^{-(1+\rho)/2}f\|_2^2\right)\\
&=\|f\|_{\cB_\theta}^2
-c_*\left(\|f\|_{\cB_\theta}^2-\|Jf\|_2^2\right).
\end{align}
Since $L^2(M,\mu)$ is dense in $\cB_\theta$ and 
both $U_\theta(1)\colon\cB_\theta\to\cB_\theta$ and
$J\colon\cB_\theta\to L^2(M,\mu)$ are bounded,
the above inequality extends to every $u\in\cB_\theta$.

Set $\displaystyle d_u:=\|u\|_{\cB_\theta}^2-\|Ju\|_2^2$.
Clearly, we have $d_u\geq0$.
Since $\|v\|_{\cB_\theta}\leq
\|v\|_{\cE_\theta}$ for every $v\in\cE_\theta$,
it follows from \eqref{flow:prop:regularization-(0)} that
\begin{align}
\|U_\theta(1)u-e^{i\omega}u\|_{\cB_\theta}
\leq\|U_\theta(1)u-e^{i\omega}u\|_{\cE_\theta}
\leq\delta.
\end{align}
Since $U_\theta(1)$ is a contraction on $\cB_\theta$
and $\|u\|_{\cB_\theta}\leq1$, 
it follows from \eqref{flow:prop:regularization-(4)} that
\begin{align}
c_*d_u 
\leq\|u\|_{\cB_\theta}^2
-\|U_\theta(1)u\|_{\cB_\theta}^2
\leq \left(\|u\|_{\cB_\theta}
+\|U_\theta(1)u\|_{\cB_\theta}\right)
\|U_\theta(1)u-e^{i\omega}u\|_{\cB_\theta}
\leq 2\delta.
\end{align}
Thus, we obtain 
\begin{align}\label{flow:eq:norm-defect}
0\leq d_u\leq C\delta.
\end{align}

Put $v=P_\theta^{-\rho/2}u$ and
$w=Ju=P_\theta^{-1/2}v$, using the isometric extension
$\cB_\theta\to L^2(M,\mu)$. Since
$\displaystyle 
P_\theta-I=\sum_j(D_{\theta,Y_j}^u)^*D_{\theta,Y_j}^u$,
the argument leading to \eqref{nil:eq:Jbounds} applies with
$h$ and $J_\theta h$ replaced by $u$ and $w$, respectively.
More explicitly, $w\in\cD(P_\theta^{1/2})$,
$P_\theta^{1/2}w=v$, and
\begin{align}
\sum_j\|D_{\theta,Y_j}^uw\|_2^2
=\|(P_\theta-I)^{1/2}w\|_2^2
=\langle v,(I-P_\theta^{-1})v\rangle_{L^2}
=d_u.
\end{align}
Moreover, by $(1-t^{-(1+\rho)/2})^2\leq1-t^{-1}$ for $t\geq 1$, we have  
\[
\|u-w\|_{\cB_\theta}^2
=
\|(I-P_\theta^{-(1+\rho)/2})v\|_2^2
\leq
\langle v,(I-P_\theta^{-1})v\rangle_{L^2}
=d_u.
\]
Combining these estimates with \eqref{flow:eq:norm-defect},
we obtain
\begin{align}\label{flow:eq:unstable-regularization}
\sum_j\|D_{\theta,Y_j}^uw\|_2^2
\leq C\delta,
\quad 
\|u-w\|_{\cB_\theta}
\leq C\sqrt{\delta}.
\end{align}

\smallskip\noindent{\bf Step 3. Invariance under fixed finite words.}
We now show that the unstable translations are bounded on $\cB_\theta$, 
uniformly in $\theta$ on fixed compact parameter sets.
Since $V_\theta^u$ is a strongly continuous unitary
representation of $N^u$ by Lemma \ref{flow:lem:holonomy}, we have
\begin{align}
V_\theta^u(\exp(tY))V_\theta^u(n)
=V_\theta^u(n(n^{-1}\exp(tY)n))
=V_\theta^u(n)V_\theta^u(\exp(t\Ad(n^{-1})Y)).
\end{align}
Differentiating at $t=0$, we obtain
$\displaystyle 
D_{\theta,Y}^uV_\theta^u(n)=V_\theta^u(n)D_{\theta,\Ad(n^{-1})Y}^u$ 
on $\cD(D_{\theta,\Ad(n^{-1})Y}^u)$.

Since $N^u$ is a Lie subgroup with Lie algebra $\nuu$,
the adjoint action $\Ad(n^{-1})$ preserves $\nuu$
for every $n\in N^u$.
With respect to the fixed orthonormal basis
$Y_1,\ldots,Y_k$ of $\nuu$, we write
\[
\Ad(n^{-1})Y_j=\sum_{i=1}^k a_{ji}(n)Y_i,\quad 
a_{ji}(n)=\langle\Ad(n^{-1})Y_j,Y_i\rangle_{\nuu}.
\]
Since the coefficient functions $a_{ji}$ are continuous on $N^u$, 
we have
\[
\max_{1\leq i,j\leq k}\sup_{n\in F}|a_{ji}(n)|<\infty
\]
for every fixed compact subset $F\subset N^u$.
Thus, by the unitarity of $V_\theta^u(n)$ and the
uniform boundedness of the coefficients $a_{ji}(n)$,
we obtain, for every $n\in F$ and $f\in C^\infty(M,\C)$,
\begin{align}
\|P_\theta^{1/2}V_\theta^u(n)f\|_2^2
&=\|V_\theta^u(n)f\|_2^2 +\sum_{j=1}^k
\|D_{\theta,Y_j}^uV_\theta^u(n)f\|_2^2\\
&=\|f\|_2^2+\sum_{j=1}^k
\|D_{\theta,\Ad(n^{-1})Y_j}^uf\|_2^2\\
&=\|f\|_2^2+\sum_{j=1}^k
\left\|\sum_{i=1}^k
a_{ji}(n)D_{\theta,Y_i}^uf\right\|_2^2\\
&\leq C_F\left(\|f\|_2^2+
\sum_{i=1}^k\|D_{\theta,Y_i}^uf\|_2^2\right)
=C_F\|P_\theta^{1/2}f\|_2^2,
\end{align}
where $C_F>0$ is independent of $\theta$, $n$, and $f$.

Since $C^\infty(M,\C)$ is dense in
$\cD(P_\theta^{1/2})$ with respect to the norm
$\|P_\theta^{1/2}\cdot\|_2$, the preceding estimate
and the closedness of $P_\theta^{1/2}$ imply that
$V_\theta^u(n)$ maps $\cD(P_\theta^{1/2})$ into itself
and that
\[
\|P_\theta^{1/2}V_\theta^u(n)f\|_2^2
\leq C_F\|P_\theta^{1/2}f\|_2^2
\]
for every $f\in\cD(P_\theta^{1/2})$ and $n\in F$.
Applying the same estimate to $n^{-1}\in F^{-1}$
and increasing $C_F$ if necessary, we obtain
\[
C_F^{-1}P_\theta
\leq V_\theta^u(n)^*P_\theta V_\theta^u(n)
\leq C_FP_\theta,
\]
uniformly for $n\in F$.
Since $0<\rho<1$, the operator monotonicity of
$\lambda\mapsto\lambda^{-\rho}$ gives
\[
V_\theta^u(n)^*P_\theta^{-\rho}V_\theta^u(n)
\leq C_F^\rho P_\theta^{-\rho}.
\]
Consequently, for every $f\in L^2(M,\mu)$, we obtain
\begin{align}
\|V_\theta^u(n)f\|_{\cB_\theta}^2
&=\|P_\theta^{-\rho/2}V_\theta^u(n)f\|_2^2
=\langle f,
V_\theta^u(n)^*P_\theta^{-\rho}
V_\theta^u(n)f\rangle_{L^2}\\
&\leq C_F^\rho
\langle f,P_\theta^{-\rho}f\rangle_{L^2}
=C_F^\rho\|f\|_{\cB_\theta}^2.
\end{align}
By density of $L^2(M,\mu)$ in $\cB_\theta$,
$V_\theta^u(n)$ extends uniquely to a bounded
operator on $\cB_\theta$, satisfying
\[
\sup_{n\in F}
\|V_\theta^u(n)\|_{\cB_\theta\to\cB_\theta}
\leq C_F^{\rho/2}.
\]

For $n\in U_u$, write $n=\exp Y$ with $Y\in\nuu$.
Since $U_u$ is a fixed sufficiently small relatively
compact identity neighborhood, the norm of $Y$
is uniformly bounded.
Writing $\displaystyle Y=\sum_{j=1}^k y_jY_j$, we have
\[
D_{\theta,Y}^uw
=\sum_{j=1}^k y_jD_{\theta,Y_j}^uw,
\]
where the identity extends from smooth functions to
$\cD(P_\theta^{1/2})$ by approximation in the norm
$\|P_\theta^{1/2}\cdot\|_2$ and the closedness of
$D_{\theta,Y}^u$. 
Since $w\in\cD(D_{\theta,Y}^u)$, by the definition
of the infinitesimal generator $D_{\theta,Y}^u$,
we have
\[
V_\theta^u(n)w-w
=\int_0^1 V_\theta^u(\exp(tY))D_{\theta,Y}^uw\,\rd t
\]
in $L^2(M,\mu)$.
By the unitarity of $V_\theta^u(\exp(tY))$
and \eqref{flow:eq:unstable-regularization}, we obtain
\begin{align}
\|V_\theta^u(n)w-w\|_2
\leq\|D_{\theta,Y}^uw\|_2
\leq C \left(\sum_{j=1}^k\|D_{\theta,Y_j}^uw\|_2^2\right)^{1/2}
\leq C\sqrt{\delta}.
\end{align}
Since $P_\theta\geq I$, we have
$\|f\|_{\cB_\theta}\leq\|f\|_2$ for every $f\in L^2(M,\mu)$.
Using the uniform boundedness of $V_\theta^u(n)$
on $\cB_\theta$ for $n\in\overline{U_u}$
and \eqref{flow:eq:unstable-regularization}, 
we obtain, uniformly for $n\in U_u$, 
\begin{align}
\|V_\theta^u(n)u-u\|_{\cB_\theta}
&\leq \|V_\theta^u(n)(u-w)\|_{\cB_\theta}
+\|V_\theta^u(n)w-w\|_{\cB_\theta}
+\|w-u\|_{\cB_\theta}\nonumber\\
&\leq C\|u-w\|_{\cB_\theta}
+\|V_\theta^u(n)w-w\|_2
\leq C\sqrt{\delta}. \label{flow:prop:regularization-(5)}
\end{align}

Now let $\mathbf n=(n_1,\ldots,n_\ell)\in\overline{\mathcal U}$.
Recall from Lemma \ref{flow:lem:averaging} \textup{(ii)} that
\[
V_\theta(\mathbf n)
=V_\theta^{\sigma_1}(n_1)\cdots 
V_\theta^{\sigma_\ell}(n_\ell).
\]
By the choice of $\mathcal U$, we have
$n_j\in K_s$ if $\sigma_j=s$, and $n_j\in U_u$
if $\sigma_j=u$.
Combining \eqref{flow:prop:regularization-(1)}
with \eqref{flow:prop:regularization-(5)} 
and $\delta\leq1$, for every $1\leq j\leq\ell$, we have
\[
\|V_\theta^{\sigma_j}(n_j)u-u\|_{\cB_\theta}
\leq C\sqrt{\delta}.
\]
By the embedding estimate in
Proposition \ref{flow:prop:space}, we have
\begin{align}
\|V_\theta^{\sigma_j}(n_j)u-u\|_{H^{-\rho}}
\leq CR^\rho \|V_\theta^{\sigma_j}(n_j)u-u\|_{\cB_\theta}
\leq CR^\rho\sqrt{\delta}.
\end{align}
By density of $L^2(M,\mu)$ in $\cB_\theta$,
the extension of $V_\theta^u(n)$ to $\cB_\theta$
coincides with its action on $H^{-\rho}(M)$.
Similarly, by density of $C^\infty(M,\C)$ in $\cE_\theta$, 
the action of $V_\theta^s(n)$ on $\cE_\theta$ 
with values in $\cB_\theta$ agrees with 
its action on $H^{-\rho}(M)$ for every $n\in K_s$.

By the definition of $V_\theta(\mathbf n)$, we have 
\begin{align}
V_\theta(\mathbf n)u-u
=\sum_{j=1}^\ell \left(\prod_{i=1}^{j-1}
V_\theta^{\sigma_i}(n_i)\right)
\left(V_\theta^{\sigma_j}(n_j)u-u\right),
\end{align}
where the empty product denotes the identity.
Using the uniform bounds on $H^{-\rho}(M)$
for fixed finite words established in 
Lemma \ref{flow:lem:holonomy} and $0<\rho<1$, we conclude that 
\begin{align}\label{flow:eq:wordinvariance}
\|V_\theta(\mathbf n)u-u\|_{H^{-\rho}}
\leq CR\sum_{j=1}^\ell
\|V_\theta^{\sigma_j}(n_j)u-u\|_{H^{-\rho}}
\leq CR^{1+\rho}\sqrt{\delta}
\leq CR^2\sqrt{\delta}
\end{align}
uniformly for $\mathbf n\in\overline{\mathcal U}$.

\smallskip\noindent{\bf Step 4. Preservation of a nonzero norm.}
By \eqref{flow:prop:regularization-(2)} and
\eqref{flow:eq:norm-defect}, we have
\begin{align}
\|Ju\|_2^2
=\|u\|_{\cB_\theta}^2-d_u
\geq (1-C\delta)^2-C\delta
\geq1-C\delta,
\end{align}
where we decrease $c$ if necessary so that $1-C\delta\geq0$. 
Consequently, $\|Ju\|_2\geq1-C\delta$.

By Lemma \ref{flow:lem:kernel}, there exists
$k_u\in C_c^\infty(N^u)$, independent of $\theta$,
such that the operator
\[
A_u:=\int_{N^u}k_u(n)V_\theta^u(n)\,\rd n
\]
satisfies
$\displaystyle 
\|A_u-J\|_{\cB_\theta\to L^2}\leq\frac18$.
Thus, $\|A_u\|_{\cB_\theta\to L^2}\leq9/8$.
Choose a nonnegative function
$k_s\in C_c^\infty(U_s\cap\operatorname{int}K_s)$,
independent of $\theta$, such that
\[
\int_{N^s}k_s(n)\,\rd n=1.
\]
For $f\in L^2(M,\mu)$, we define
\[
S_sf:=\int_{N^s}k_s(n)V_\theta^s(n)f\,\rd n.
\]
For every $f\in C^\infty(M,\C)$, we have
\begin{align}
\|S_sf\|_{\cB_\theta}
\leq \int_{N^s}k_s(n)\|V_\theta^s(n)f\|_{\cB_\theta}\,\rd n
\leq p_0(f)
\leq \|f\|_{\cE_\theta}.
\end{align}
Thus, $S_s$ extends uniquely to a bounded operator from
$\cE_\theta$ to $\cB_\theta$. By smooth approximation in
$\cE_\theta$ and the definition of $p_0$, its integral
representation extends to every $u\in\cE_\theta$.
Since $\int_{N^s}k_s(n)\,\rd n=1$, we have
\begin{align}
\|S_su-u\|_{\cB_\theta}
= \left\|\int_{N^s}k_s(n)
\left(V_\theta^s(n)u-u\right)\,\rd n\right\|_{\cB_\theta}
\leq \int_{N^s}k_s(n) \|V_\theta^s(n)u-u\|_{\cB_\theta}\,\rd n
\leq C\delta,
\end{align}
where the last inequality follows from
\eqref{flow:prop:regularization-(1)} and
$\operatorname{supp}k_s\subset K_s$.

We set $Q:=A_uS_s$, which is a bounded operator
from $\cE_\theta$ to $L^2(M,\mu)$.
Then, we obtain
\begin{align}
\|Qu-Ju\|_2
&\leq\|A_u(S_su-u)\|_2+\|(A_u-J)u\|_2\\
&\leq\frac98\|S_su-u\|_{\cB_\theta}+\frac18\|u\|_{\cB_\theta}
\leq\frac18+C\delta,
\end{align}
where the last inequality uses $\|u\|_{\cB_\theta}\leq1$.
Consequently,
\[
\|Qu\|_2
\geq\|Ju\|_2-\|Qu-Ju\|_2
\geq\frac78-C\delta.
\]
Decreasing $c$ if necessary, we deduce that 
$\displaystyle \|Qu\|_2\geq\frac12$. 

For every $f\in C^\infty(M,\C)$, by the definitions of
$Q$, $A_u$, and $S_s$, Fubini's theorem gives 
\begin{align}
Qf=A_uS_sf
&=\int_{N^u}k_u(n_u)V_\theta^u(n_u)
\left(\int_{N^s}k_s(n_s)V_\theta^s(n_s)f\,\rd n_s\right)\rd n_u\\
&=\int_{N^u\times N^s}
k_u(n_u)k_s(n_s)V_\theta^u(n_u)V_\theta^s(n_s)f\,\rd n_u\,\rd n_s.
\end{align}
By Lemma \ref{flow:lem:averaging} \textup{(i)},
the operator given by this integral extends to
a bounded operator from $H^{-\rho}(M)$ to $L^2(M,\mu)$.
Since $\cE_\theta$ is continuously embedded in $H^{-\rho}(M)$, 
both operators are bounded from $\cE_\theta$ to $L^2(M,\mu)$.
They therefore coincide on $\cE_\theta$ 
by density of $C^\infty(M,\C)$  in $\cE_\theta$.
Consequently, by Lemma \ref{flow:lem:averaging} \textup{(i)}, we have
\[
\frac12\leq\|Qu\|_2\leq CR\|u\|_{H^{-\rho}}.
\]
Hence, there exists a constant $c_0>0$ such that
\begin{align}\label{flow:eq:Hnegative-lower}
\|u\|_{H^{-\rho}}\geq c_0R^{-1}.
\end{align}

For every $q\in C_c^\infty(\mathcal U)$, the integral representation
\[
K_qf=\int_{\mathcal P}q(\mathbf n)
V_\theta(\mathbf n)f\,\rd\mathbf n
\]
remains valid in $H^{-\rho}(M)$ for every
$f\in H^{-\rho}(M)$.
Indeed, by Lemma \ref{flow:lem:holonomy},
the operators $V_\theta(\mathbf n)$ are uniformly
bounded on $H^{-\rho}(M)$ for
$\mathbf n\in\overline{\mathcal U}$. 
Since $L^2(M,\mu)$ is dense in $H^{-\rho}(M)$,
the uniform boundedness of $V_\theta(\mathbf n)$
on $H^{-\rho}(M)$ allows us to extend the integral
representation of $K_q$ to every $f\in H^{-\rho}(M)$.
By \eqref{flow:eq:wordinvariance}, we obtain
\begin{align}
\|K_0u-u\|_{H^{-\rho}}
\leq\int_{\mathcal P}q_0(\mathbf n)
\|V_\theta(\mathbf n)u-u\|_{H^{-\rho}}\,\rd\mathbf n
\leq CR^2\sqrt{\delta}.
\end{align}
Combining this estimate with
\eqref{flow:eq:Hnegative-lower} and using
$\delta\leq cR^{-6}$, we obtain
\begin{align}
\|K_0u\|_{H^{-\rho}}
\geq\|u\|_{H^{-\rho}}-\|K_0u-u\|_{H^{-\rho}}
\geq c_0R^{-1}-CR^2\sqrt{\delta}
\geq(c_0-C\sqrt{c})R^{-1}.
\end{align}
Choosing $c>0$ sufficiently small, we conclude that
$\|K_0u\|_{H^{-\rho}}\geq c_0 R^{-1}/2$.
Since $K_0u\in C^\beta(M,\C)$ and
$L^2(M,\mu)$ is continuously embedded in $H^{-\rho}(M)$, 
there exists a constant $c_1>0$ such that
\begin{align}\label{flow:eq:K0-lower}
\|K_0u\|_2\geq c_1R^{-1}.
\end{align}
Moreover, by \eqref{flow:eq:submersion-averaging}
and Proposition \ref{flow:prop:space}, we obtain
\begin{align}
\|K_0u\|_{C^\beta}
\leq C_\rho R\|q_0\|_{C^1}\|u\|_{H^{-\rho}}
\leq CR^{1+\rho}\|u\|_{\cB_\theta}
\leq CR^2,
\end{align}
where the last inequality follows from
$\rho<1$ and $\|u\|_{\cB_\theta}\leq1$.

\smallskip\noindent{\bf Step 5. The generator residual and normalization.}
Recall from Lemma \ref{flow:lem:commutator} that
$q_1\in C_c^\infty(\mathcal U)$ satisfies
\[
\operatorname{supp}q_1
\subseteq\operatorname{supp}q_0,
\quad
\int_{\mathcal P}q_1(\mathbf n)\,\rd\mathbf n=0.
\]
By the integral representation of $K_1$ and the fact that
$\int_{\mathcal P}q_1(\mathbf n)\,\rd\mathbf n=0$,
we obtain
\begin{align}
K_1u
=\int_{\mathcal P}q_1(\mathbf n)
\left(V_\theta(\mathbf n)u-u\right)\,\rd\mathbf n
\end{align}
in $H^{-\rho}(M)$. 
By \eqref{flow:eq:wordinvariance}, we obtain
\begin{align}
\|K_1u\|_{H^{-\rho}}
\leq\int_{\mathcal P}|q_1(\mathbf n)|
\|V_\theta(\mathbf n)u-u\|_{H^{-\rho}}\,\rd\mathbf n
\leq CR^2\sqrt{\delta}.
\end{align}
On the other hand, 
by \eqref{flow:eq:submersion-averaging} and
Proposition \ref{flow:prop:space}, we have
\begin{align}
\|K_1u\|_{C^\beta}
\leq C_\rho R\|q_1\|_{C^1}\|u\|_{H^{-\rho}}
\leq CR^{1+\rho}\|u\|_{\cB_\theta}
\leq CR^2.
\end{align}

Since $C^\beta(M,\C)$ is continuously embedded in
$H^{\beta/2}(M)$, we have
\[
\|K_1u\|_{H^{\beta/2}}\leq CR^2.
\]
Interpolating between $H^{-\rho}(M)$ and
$H^{\beta/2}(M)$, we obtain
\begin{align}
\|K_1u\|_2
\leq C\|K_1u\|_{H^{-\rho}}^{\beta/(\beta+2\rho)}
\|K_1u\|_{H^{\beta/2}}^{2\rho/(\beta+2\rho)}
\leq CR^2\delta^{\beta/(2(\beta+2\rho))}
=CR^2\delta^\eta.
\end{align}
By Lemma \ref{flow:lem:commutator}, we have
$K_0u\in C^\beta(M,\C)\cap\cD(L_\theta^{(2)})$.
Moreover, it follows from
\eqref{flow:eq:generator-commutator} that
\begin{align}
(L_\theta^{(2)}-i\omega)K_0u
=K_0(\cL_\theta-i\omega)u+K_1u
=K_0r_u+K_1u.
\end{align}
Since $\|r_u\|_{\cE_\theta}=\delta$, by
\eqref{flow:eq:submersion-averaging} and
Proposition \ref{flow:prop:space}, we obtain
\begin{align}
\|K_0r_u\|_2
\leq \|K_0r_u\|_{C^\beta}
\leq CR\|r_u\|_{H^{-\rho}}
\leq CR^{1+\rho}\|r_u\|_{\cB_\theta}
\leq CR^{1+\rho}\|r_u\|_{\cE_\theta}
\leq CR^2\delta.
\end{align}
Combining the estimates for $K_0r_u$ and $K_1u$,
and using $0<\eta<1$ and $\delta\leq1$, we obtain
\[
\|(L_\theta^{(2)}-i\omega)K_0u\|_2
\leq CR^2(\delta+\delta^\eta)
\leq CR^2\delta^\eta.
\]

Finally, by \eqref{flow:eq:K0-lower}, we define
$\displaystyle h:=\frac{K_0u}{\|K_0u\|_2}$.
Then, we conclude that 
$h\in C^\beta(M,\C)\cap\cD(L_\theta^{(2)})$ and $\|h\|_2=1$.
By the estimates for $\|K_0u\|_{C^\beta}$
and $\|K_0u\|_2$ obtained before, we conclude that 
\begin{align}
\|h\|_{C^\beta}=\frac{\|K_0u\|_{C^\beta}}{\|K_0u\|_2}\leq CR^3,\quad 
\|(L_\theta^{(2)}-i\omega)h\|_2
=\frac{\|(L_\theta^{(2)}-i\omega)K_0u\|_2}{\|K_0u\|_2}
\leq CR^3\delta^\eta.
\end{align}
This completes the proof.
\end{proof}

\subsection{Regularization for the time-one map}\label{timeone:sec:spaces} 

In this subsection, we establish regularization estimates for the
homogeneous time-one map $\mathcal T=g_1$ with the observable $f$
from \S \ref{timeone:application}. 
Its twisted Koopman operator is
$U_\theta h=e^{i\theta\cdot f}h\circ\mathcal T$.
 Define the stable and
unstable phases, respectively, by
\[
 B^s(x,u)=\sum_{j\geq0}\left(f(\mathcal T^j(xu))-f(\mathcal T^jx)\right),
 \quad
 B^u(x,u)=-\sum_{j<0}\left(f(\mathcal T^j(xu))-f(\mathcal T^jx)\right).
\]
Use the right-translation convention
$V^\sigma_\theta(u)h(x)=e^{-i\theta\cdot B^\sigma(x,u)}h(xu)$.
Shifting the sums gives
$B^\sigma(x,u)=f(xu)-f(x)+B^\sigma(\mathcal T x,\alpha_1u)$.
Thus, $V^\sigma_\theta(u)U_\theta
=U_\theta V^\sigma_\theta(\alpha_1u)$.
The cocycle identity for \(B^\sigma\) follows by telescoping the
difference of observables along two successive translations. It
makes \(V^\sigma_\theta\) a unitary representation of \(N^\sigma\).
The regularity proof of Lemma \ref{flow:lem:holonomy} applies to these
sums: the tails are geometric, and the initial terms have the same
exponential bounds on derivatives. Differentiating along the
contracted subgroup gives the same multiplier bounds. The averaging
estimates of Lemma \ref{flow:lem:averaging} use only these bounds and
the stable--unstable product maps, so they apply to the discrete
phases.

Use $P_\theta,\cB_\theta,\cE_\theta$ from
\S \ref{flow:sec:spaces}, formed with the discrete twisted
derivatives. Steps 1--3 in the proof of
Proposition \ref{flow:prop:space}, applied at time one, give the
continuous injective embeddings, $\|b\|_{\cE_\theta}\leq CR\|b\|_{H^1}$,
and the two contraction estimates. In particular the fixed test
functional $h\mapsto\mu(ah)$ has norm $O_a(R^\rho)$ on $\cE_\theta$.

\begin{proposition}\label{timeone:prop:regularization}
Assume $H=G$.
Let $\eta_0$ be the H\"older exponent chosen for the
discrete holonomy phases and their derivative coefficients,
and let $\gamma>0$ be the corresponding exponent in
the discrete version of Lemma \ref{flow:lem:averaging}\textup{(i)}.
Fix
\[
\beta=\eta_0/4,
\quad 
0<\rho<\min\{1,\gamma,\eta_0/4\},
\]
and set $\displaystyle \eta=\frac{\beta}{2(\beta+2\rho)}$. 
There exist constants $c,C>0$, independent of
$\theta$, $\lambda$, and $u$, such that the following holds.
For every $\theta\in\R^d$, $\lambda\in\mathbb S^1$,
and $u\in\cE_\theta$ with $\|u\|_{\cE_\theta}=1$, set
\[
R=2+|\theta|,\quad
\delta=\|(U_\theta-\lambda)u\|_{\cE_\theta}.
\]
If $\delta\leq cR^{-6}$, then there exists
$h\in C^\beta(M,\C)$ such that
\[
\|h\|_2=1,\quad
\|h\|_{C^\beta}\leq CR^3,\quad
\|(U_\theta-\lambda)h\|_2\leq CR^3\delta^\eta.
\]
\end{proposition}

\begin{proof}
Apply Steps 1--4 of Proposition
\ref{flow:prop:regularization} in the discrete setting, with
$U_\theta(1)$ and $e^{i\omega}$ replaced by $U_\theta$ and $\lambda$,
respectively, and using the discrete holonomies defined above.
Here the residual bound
$\|(U_\theta-\lambda)u\|_{\cE_\theta}=\delta$ 
replaces the estimate \eqref{flow:prop:regularization-(0)}.

Let $K_\theta=K_{q_0}$ be the averaging operator
given by Lemma \ref{flow:lem:averaging} \textup{(ii)},
with the continuous-time holonomy phases replaced
by their discrete counterparts. 
Similarly, we obtain 
\begin{align}\label{timeone:eq:regularization-average}
\|K_\theta u\|_2\geq c_0R^{-1},\quad
\|K_\theta u-u\|_{H^{-\rho}}
\leq CR^{1+\rho}\sqrt{\delta},\quad
\|K_\theta u\|_{C^\beta}\leq CR^{1+\rho}.
\end{align}
It remains to estimate $(U_\theta-\lambda)K_\theta u$.

Since $f\in C^\infty(M,\R^d)$ is fixed and $M$ is
compact, we have
\[
\|e^{i\langle\theta,f\rangle}\|_{C^0}=1,\quad
\|e^{i\langle\theta,f\rangle}\|_{C^1}
\leq 1+|\theta|\|\rd f\|_\infty
\leq CR.
\]
Moreover, by interpolation between the $C^0$ and $C^1$
norms, we obtain
\[
\|e^{i\langle\theta,f\rangle}\|_{C^\beta}
\leq CR^\beta.
\]
Since $\mathcal T$ is a fixed smooth diffeomorphism,
arguing as in the proof of Lemma \ref{flow:lem:holonomy}
and using the duality between $H^1(M)$ and $H^{-1}(M)$,
we obtain
\[
\|U_\theta\|_{H^{-1}\to H^{-1}}\leq CR,\quad
\|U_\theta\|_{C^\beta\to C^\beta}\leq CR^\beta.
\]
Combining this with the unitarity of $U_\theta$ on $L^2(M,\mu)$, 
Sobolev interpolation gives
\[
\|U_\theta\|_{H^{-\rho}\to H^{-\rho}}\leq CR^\rho.
\]

By \eqref{timeone:eq:regularization-average} and 
the embedding estimate in Proposition \ref{flow:prop:space}, we obtain
\begin{align}
\|(U_\theta-\lambda)K_\theta u\|_{H^{-\rho}}
&\leq \left\|(U_\theta-\lambda)u
+(U_\theta-\lambda)(K_\theta u-u) \right\|_{H^{-\rho}}\\
&\leq CR^\rho\delta +CR^\rho\|K_\theta u-u\|_{H^{-\rho}}
\leq CR^{1+2\rho}\sqrt{\delta}
\leq CR^2\sqrt{\delta}.
\end{align}
On the other hand, by the boundedness of $U_\theta$
on $C^\beta(M,\C)$ and
\eqref{timeone:eq:regularization-average}, we have
\begin{align}
\|(U_\theta-\lambda)K_\theta u\|_{C^\beta}
\leq CR^\beta\|K_\theta u\|_{C^\beta}
\leq CR^{1+\rho+\beta}
\leq CR^2.
\end{align}
The interpolation in Step 5 of Proposition
\ref{flow:prop:regularization} applies with
$K_1u$ replaced by $(U_\theta-\lambda)K_\theta u$: its
$H^{-\rho}$ norm is at most $CR^2\sqrt\delta$ and its
$C^\beta\hookrightarrow H^{\beta/2}$ norm is at most $CR^2$.
Interpolating between $H^{-\rho}(M)$ and $H^{\beta/2}(M)$, we obtain
\begin{align}
\|(U_\theta-\lambda)K_\theta u\|_2
\leq C
\|(U_\theta-\lambda)K_\theta u\|_{H^{-\rho}}^{\frac{\beta}{\beta+2\rho}}
\|(U_\theta-\lambda)K_\theta u\|_{H^{\beta/2}}^{\frac{2\rho}{\beta+2\rho}}
\leq CR^2\delta^\eta,
\quad
\eta=\frac{\beta}{2(\beta+2\rho)}.
\end{align}

Finally, by \eqref{timeone:eq:regularization-average},
we define
$\displaystyle h=\frac{K_\theta u}{\|K_\theta u\|_2}$.
Then, $h\in C^\beta(M,\C)$ with $\|h\|_2=1$, and 
\begin{align}
\|h\|_{C^\beta}\leq CR^{2+\rho}\leq CR^3,\quad 
\|(U_\theta-\lambda)h\|_2\leq CR^3\delta^\eta.
\end{align}
This completes the proof.
\end{proof}

\section{Cohomological obstructions and twisted resolvents}\label{sec:resolvents}

In this section, we combine the regularization estimates of
\S \ref{sec:regularization} with cohomological obstructions
to obtain lower bounds for the twisted operators and derive
twisted correlation estimates through resolvent bounds.
We use cycle functionals and unstable equidistribution for
nilmanifold automorphisms, and phase decomposition and asymptotic
variance for homogeneous flows and time-one maps with $H=G$.
The case $H\ne G$ is treated separately in \S \ref{ea:sec:proper}.
\S \ref{flow:sec:obstructions} discusses the properties of
the arithmetic conditions and the relations between them.

\subsection{Nilmanifold automorphisms: cycle values and cancellation}\label{nil:sec:cycles}

In this subsection, we combine cycle phase estimates with unstable
equidistribution and regularization to obtain the twisted lower bound
in Proposition \ref{nil:prop:lowerres}.
We then derive the resolvent and correlation estimates in
Proposition \ref{nil:prop:twisted}.
For background on cycle functionals and compact extensions,
see \cite{Dolgopyat02, KK}.

A fixed word $\mathbf g=(g_1,\ldots,g_l)$, each $g_j$ belonging to $N^s$ or $N^u$, 
acts by successive left translations $g_j^{-1}$. 
The successive base points are $x$, $g_1^{-1}x$, $g_2^{-1}g_1^{-1}x$, 
and so on. If $g_1\cdots g_l=e$, the word closes at every base point. 
Denote its vector cycle function by $C_{\mathbf g}(x)$. 
This is a H\"older continuous function on $M$. Moreover
\begin{align}\label{nil:eq:cyclemean}
 \mu(C_{\mathbf g})=0.
\end{align}
To see \eqref{nil:eq:cyclemean}, 
every summand in every leg has mean zero by Haar invariance, 
and the preceding legs only translate the base point by a fixed group element. 
Uniform convergence permits termwise integration.

\begin{proposition}[Quantitative cycle cancellation]
\label{nil:prop:cycles}
Under the standing nilmanifold assumptions,
suppose that the cohomological criterion of Theorem \ref{nil:in:coho} applies 
and that the covariance matrix $\Sigma$ is positive definite.
Then there exist finitely many fixed stable--unstable words
$\mathbf g_1,\ldots,\mathbf g_l$, 
each with product equal to the identity, an exponent $\beta\in(0,1)$,
and constants $c,C,D_0>0$ such that 
for every $\theta\in\R^d\setminus\{0\}$, setting $R=2+|\theta|$, 
at least one of the functions 
\[
F_{\theta,j}(x)=|e^{i\theta\cdot C_{\mathbf g_j}(x)}-1|^2
\]
satisfies
\begin{align}\label{nil:eq:cyclelower}
\mu(F_{\theta,j})\geq cR^{-D_0}\min(1,|\theta|^2), \quad
\|F_{\theta,j}\|_{C^\beta}\leq CR.
\end{align}
All these words and constants are independent of $\theta$.
\end{proposition}

\begin{proof}
We first show that the vector cycle values associated with 
null-homotopic stable--unstable cycles span $\R^d$. 
Suppose for contradiction that there exists a unit vector $v\in\R^d$ 
orthogonal to all such cycle values. 
Then the periodic cycle functionals of $f_v=v\cdot\varphi$ vanish 
on every null-homotopic stable--unstable cycle. 
Theorem \ref{nil:in:coho}, used only through its $L^2$ consequence
as explained in \S \ref{nil:sec:cycle-use}, gives
$u\in L^2(M,\R)$ and $c_v\in\R$ such that
\[
f_v=c_v+u\circ\mathcal T-u.
\]
Since $\mu(\varphi)=0$ and $\mu$ is $\mathcal T$-invariant, 
we conclude that $c_v=0$, and hence 
\begin{align}\label{nil:prop:cycles-(1)}
\frac{1}{n}\|S_nf_v\|_2^2
=\frac{1}{n}\left\|u\circ\mathcal T^n-u\right\|_2^2
\leq\frac{4\|u\|_2^2}{n}\to0. 
\end{align}
On the other hand, the Green--Kubo formula and 
the fact that $\Sigma$ is positive definite give
\[
\lim_{n\to\infty}\frac{1}{n}\|S_nf_v\|_2^2 = v^{\mathsf T}\Sigma v > 0,
\]
contradicting \eqref{nil:prop:cycles-(1)}.
Thus, the null-homotopic vector cycle values span $\R^d$.

Since $\R^d$ is finite-dimensional, 
we choose finitely many null-homotopic stable--unstable cycles, 
based at points $x_1,\ldots,x_l$, whose vector cycle values span $\R^d$.
For each such cycle based at $x_j$, 
let $\mathbf g_j=(g_{j,1},\ldots,g_{j,m_j})$ be its successive group elements, 
where each $g_{j,h}\in N^s\cup N^u$ acts by left translation by $g_{j,h}^{-1}$. 
Lifting the cycle from a lift $\widetilde x_j\in N$ of $x_j$ 
yields the endpoint $(g_{j,1}\cdots g_{j,m_j})^{-1}\widetilde x_j$. 
Because the cycle is null-homotopic, its lift is closed, and freeness of the left translation action on $N$ implies
\[
g_{j,1}\cdots g_{j,m_j}=e, \quad 1\leq j\leq l.
\]
Thus, each $\mathbf g_j$ defines a closed cycle at every base point, and the vectors $C_{\mathbf g_j}(x_j)$ span $\R^d$.

By compactness of the unit sphere, there exists $c_0>0$ such that for all $|v|=1$,
\[
\max_{1\leq j\leq l}|v\cdot C_{\mathbf g_j}(x_j)|\geq c_0 .
\]
Since the cycle functions are H\"older continuous 
and only finitely many words $\mathbf g_1,\ldots,\mathbf g_l$ are involved, 
there exist a common exponent $\beta\in(0,1)$ and a constant $L\geq 1$ such that
\begin{align}\label{nil:prop:cycles-(2)}
|C_{\mathbf g_j}(x)-C_{\mathbf g_j}(y)|\leq L\,d(x,y)^\beta, \quad x,y\in M,\ 1\leq j\leq l.
\end{align}

Now fix $\theta\in\R^d\setminus\{0\}$ and 
write $\theta=qv$ with $q=|\theta|>0$ and $|v|=1$. 
We choose $j\in\{1,\ldots,l\}$ such that 
$$|v\cdot C_{\mathbf g_j}(x_j)|\geq c_0,$$ and 
let $\varepsilon_\theta\in\{\pm 1\}$ be the sign of $v\cdot C_{\mathbf g_j}(x_j)$. 
By \eqref{nil:eq:cyclemean}, we have $\mu(v\cdot C_{\mathbf g_j})=0$.

Fix $0<a_0<\min(c_0/2,\pi/8)$. 
Since $M$ is connected and $v\cdot C_{\mathbf g_j}$ is continuous,
its range contains the interval between $0$ and $v\cdot C_{\mathbf g_j}(x_j)$. 
Thus, there exists $x_\theta\in M$ (depending only on $\theta$) 
such that 
\[
v\cdot C_{\mathbf g_j}(x_\theta)=\varepsilon_\theta a_0\min(1,q^{-1}).
\]

For the Haar probability measure, 
there exist $r_*>0$ and a constant $c_M>0$ such that for any $x\in M$ 
and $0<r\leq r_*$, we have
\[
\mu(B(x,r))\geq c_M r^{\dim M}.
\]

Set
$\displaystyle 
r_\theta=\min\!\left(r_*,\left(\frac{a_0}{4L\max(1,q)}\right)^{\frac{1}{\beta}}\right)$.
Then $r_\theta\geq c_1(2+q)^{-1/\beta}$ for a constant independent of $\theta$.
For every $y\in B(x_\theta,r_\theta)$, by \eqref{nil:prop:cycles-(2)}, we have
\[
|\theta\cdot C_{\mathbf g_j}(y)-\varepsilon_\theta a_0\min(q,1)|
\leq qL\,d(x_\theta,y)^\beta \leq qL r_\theta^\beta
\leq \frac{a_0}{4}\min(q,1). 
\]
This implies 
\[
\frac{3a_0}{4}\min(q,1)\leq |\theta\cdot C_{\mathbf g_j}(y)|\leq \frac{5a_0}{4}\min(q,1)<\pi.
\]
Using $|e^{is}-1|\geq |2s/\pi|$ on $s\in [-\pi,\pi]$, 
for $y\in B(x_\theta,r_\theta)$, we have 
\[
F_{\theta,j}(y)=|e^{i\theta\cdot C_{\mathbf g_j}(y)}-1|^2
\geq \frac{4}{\pi^2}|\theta\cdot C_{\mathbf g_j}(y)|^2
\geq \frac{9a_0^2}{4\pi^2}\min(1,q^2).
\]
Integrating over $B(x_\theta,r_\theta)$ yields
\[
\mu(F_{\theta,j})
\geq \int_{B(x_\theta,r_\theta)} F_{\theta,j}\,\rd\mu
\geq \frac{9a_0^2}{4\pi^2}\,c_M c_1^{\dim M}(2+q)^{-\dim M/\beta}\min(1,q^2),
\]
which gives the lower bound in \eqref{nil:eq:cyclelower} with $D_0=\dim M/\beta$.

Finally, since $|e^{is}-e^{it}|\leq |s-t|$ for real $s,t$ and $|e^{iz}-1|\leq 2$, we have $\|F_{\theta,j}\|_\infty\leq 4$ and
\[
|F_{\theta,j}(x)-F_{\theta,j}(y)|
\leq 4|e^{i\theta\cdot C_{\mathbf g_j}(x)}-e^{i\theta\cdot C_{\mathbf g_j}(y)}|
\leq 4qL\,d(x,y)^\beta.
\]
Since $R=2+q\geq 2$ and $1+q\leq R$, it follows that $\|F_{\theta,j}\|_{C^\beta}\leq CR$ for a constant $C>0$ independent of $\theta$. This completes the proof.
\end{proof}

For nilmanifold automorphisms, ergodicity of the induced
toral automorphism rules out nonzero integral cohomology
classes fixed by $\mathcal T^*$. 
We refer the reader to Remark \ref{nil:rem:variance-separation},
which explains how positive definite covariance yields 
the variance bound with $\tau=0$ in a discrete analogue of \textup{(D$_1$)}. 

\subsubsection{Equidistribution of the squared modulus and lower operator bounds}

\begin{lemma}\label{nil:lem:modulus}
Let $\theta\in\R^d$ and $v\in L^2(M)$ satisfy $\|v\|_2=1$. Suppose that
\[
\sup_{g\in K_u}\|V_\theta^u(g)v-v\|_2\leq\epsilon,\quad
0\leq\epsilon\leq1,
\]
where $K_u$ is a fixed compact neighborhood of the identity in $N^u$.
Then there exist $C_{\beta,K_u}>0$ and
$\gamma_{\beta,K_u}>0$, independent of $\theta,v,\epsilon$, such that
\begin{align}\label{nil:eq:modulus}
|\mu(F|v|^2)-\mu(F)|
\leq C_{\beta,K_u}\|F\|_{C^\beta}
\epsilon^{\gamma_{\beta,K_u}}
\end{align}
for every $F\in C^\beta(M)$, where $\beta$ is as in Proposition
\ref{nil:prop:cycles}. 
\end{lemma}

\begin{proof}
By the definition of $V_\theta^u(g)$, we obtain
\[
\||v|\circ L_{g^{-1}}-|v|\|_2
\leq\|V_\theta^u(g)v-v\|_2
\leq\epsilon,\quad g\in K_u,
\]
where $L_g(x)=gx$; its pullback preserves every $L^p(\mu)$ norm.
By $\|v\|_2=1$ and the Cauchy--Schwarz inequality, for $g\in K_u$, we deduce
\begin{align}
\||v|^2\circ L_{g^{-1}}-|v|^2\|_1
\leq \left(\||v|\circ L_{g^{-1}}\|_2+\|v\|_2\right)
\||v|\circ L_{g^{-1}}-|v|\|_2
\leq 2\epsilon.
\end{align}

We next extend this estimate to $\alpha^m(\operatorname{supp}\chi)$,
where $\chi\in C_c^\infty(N^u)$ is a fixed nonnegative probability density
as in \eqref{nil:eq:plaque}.

Choose an open neighborhood $K_0\subset K_u$ of the identity
and $\delta_0>0$ such that
\begin{align}\label{nil:lem:modulus-(1)}
\exp(B_{\delta_0}(0))\subset K_0\subset K_u,
\end{align}
where $B_{\delta_0}(0)$ is the ball of radius $\delta_0$ in $\mathfrak n^u$.
Since $N^u$ is simply connected and nilpotent,
the exponential map is a diffeomorphism from $\mathfrak n^u$ onto $N^u$.
For $g\in\operatorname{supp}\chi$,
we write $g=\exp Y$ where $Y\in\mathfrak n^u$.
Let $A$ denote the differential of $\alpha$ on $\mathfrak n^u$.
The compactness of $\operatorname{supp}\chi$ implies that
there exists $C>0$ such that
for any $m\in\mathbb N$ and $g\in\operatorname{supp}\chi$, we have
\[
\|\log(\alpha^m(g))\|=\|A^mY\|\leq Ce^{Cm}.
\]
Based on \eqref{nil:lem:modulus-(1)},
there exists an integer $N_m\leq C_{K_u}e^{Cm}$ such that
$\|A^mY\|/N_m<\delta_0$ and
\[
\alpha^m(g)=
\left(\exp\left(\frac{A^mY}{N_m}\right)\right)^{N_m},
\quad
\exp\left(\frac{A^mY}{N_m}\right)\in K_0.
\]
For $g\in\operatorname{supp}\chi$,
set $\displaystyle g_m=\exp\left(\frac{A^mY}{N_m}\right)\in K_0$.
Since $\alpha^m(g)=g_m^{N_m}$, we have
\begin{align}
|v|^2\circ L_{\alpha^m(g)^{-1}}-|v|^2
&=\sum_{r=0}^{N_m-1}
\left(|v|^2\circ L_{g_m^{-(r+1)}}
-|v|^2\circ L_{g_m^{-r}}\right)\\
&=\sum_{r=0}^{N_m-1}
\left(|v|^2\circ L_{g_m^{-1}}-|v|^2\right)
\circ L_{g_m^{-r}}.
\end{align}
Since left translations preserve Haar measure,
each term in the last sum has the same $L^1$ norm.
Thus, using $g_m\in K_0\subset K_u$,
for any $g\in\operatorname{supp}\chi$, we obtain
\begin{align}
\||v|^2\circ L_{\alpha^m(g)^{-1}}-|v|^2\|_1
&\leq\sum_{r=0}^{N_m-1}
\left\|
\left(|v|^2\circ L_{g_m^{-1}}-|v|^2\right)
\circ L_{g_m^{-r}}
\right\|_1 \nonumber\\
&=N_m\||v|^2\circ L_{g_m^{-1}}-|v|^2\|_1
\leq 2N_m\epsilon
\leq C_{K_u}e^{Cm}\epsilon.
\label{nil:lem:modulus-(2)}
\end{align}

We define the averaging operator $P_m$ by
\[
P_mF(x)=\int_{N^u}\chi(g)F(\alpha^m(g)x)\,\rd g.
\]
It preserves constants and the Haar integral, and
$\|P_mF\|_\infty\leq\|F\|_\infty$,
since $\chi$ is a probability density and left translations preserve $\mu$.
By $\mu(|v|^2)=\|v\|_2^2=1$ and \eqref{nil:eq:plaque}, it follows that
\begin{align}
|\mu(|v|^2P_mF)-\mu(F)|
&=|\mu(|v|^2(P_mF-\mu(F)))|\nonumber\\
&\leq\mu(|v|^2)\|P_mF-\mu(F)\|_\infty
\leq C_\beta e^{-c_\beta m}\|F\|_{C^\beta}.
\label{nil:lem:modulus-(3)}
\end{align}

On the other hand, we have
\begin{align}
\mu(|v|^2P_mF)
&=\int_{N^u}\chi(g)\int_M
|v(x)|^2F(\alpha^m(g)x)\,\rd\mu(x)\,\rd g\\
&=\int_{N^u}\chi(g)\int_M
|v(\alpha^m(g)^{-1}x)|^2F(x)\,\rd\mu(x)\,\rd g.
\end{align}
By \eqref{nil:lem:modulus-(2)}, we derive
\begin{align}
|\mu(|v|^2P_mF)-\mu(F|v|^2)|
&\leq\|F\|_\infty
\int_{N^u}\chi(g)
\||v|^2\circ L_{\alpha^m(g)^{-1}}-|v|^2\|_1\,\rd g\\
&\leq C_{K_u}e^{Cm}\epsilon\|F\|_\infty.
\end{align}
Combining this with \eqref{nil:lem:modulus-(3)},
for every integer $m\geq0$, we have
\[
|\mu(F|v|^2)-\mu(F)|
\leq C_{\beta,K_u}\|F\|_{C^\beta}
\left(e^{Cm}\epsilon+e^{-c_\beta m}\right).
\]
For $0<\epsilon\leq1$, choose
$m=\lfloor a\log(1/\epsilon)\rfloor$ and a sufficiently small
$a>0$ with $Ca<1$. Then
\begin{align}
|\mu(F|v|^2)-\mu(F)|
&\leq C_{\beta,K_u}\|F\|_{C^\beta}
\left(e^{Cm}\epsilon+e^{-c_\beta m}\right)\\
&\leq C_{\beta,K_u}\|F\|_{C^\beta}
\left(\epsilon^{1-Ca}
+e^{c_\beta}\epsilon^{ac_\beta}\right).
\end{align}
This proves the lemma with
\[
\gamma_{\beta,K_u}
=
\min(1-Ca,ac_\beta)>0.
\]
If $\epsilon=0$, letting $m\to\infty$
gives the same conclusion.
Thus, we complete the proof.
\end{proof}

\begin{proposition}[Lower bound for the twisted operator]
\label{nil:prop:lowerres}
There exist constants $c,A_*,\nu>0$ such that, 
for every $\theta\in\R^d\setminus\{\mathbf{0}\}$, $z\in\C$ with $|z|=1$, and
$h\in\mathcal E_\theta$, we have 
\begin{align}\label{nil:eq:lowerres}
\|(U_\theta-z)h\|_{\mathcal E_\theta}\geq d_\theta\|h\|_{\mathcal E_\theta}, \quad 
d_\theta=c(2+|\theta|)^{-A_*}\min(1,|\theta|^\nu).
\end{align}
We decrease $c$ so that $0<d_\theta\leq\frac12$ for $\theta\ne0$.
\end{proposition}

\begin{proof}
Write $R=2+|\theta|$ and fix
$\theta\in\R^d\setminus\{\mathbf{0}\}$ and $z\in\C$ with $|z|=1$.
It suffices to consider $h\in\mathcal E_\theta$ satisfying
$\|h\|_{\mathcal E_\theta}=1$.
Set $\delta=\|(U_\theta-z)h\|_{\mathcal E_\theta}$.

Let $c_{\mathfrak N},B_{\mathfrak N},\eta>0$ be as in
Proposition \ref{nil:prop:regularize}.

If the first alternative of that proposition holds,
since $R\geq2$ and $\min(1,|\theta|^\nu)\leq1$, we have
\[
\delta
=\|(U_\theta-z)h\|_{\mathcal E_\theta}
\geq c_{\mathfrak N}R^{-B_{\mathfrak N}}
\geq c_{\mathfrak N}(2+|\theta|)^{-B_{\mathfrak N}}
\min(1,|\theta|^\nu).
\]
This already implies \eqref{nil:eq:lowerres}, provided
$A_*\geq B_{\mathfrak N}$.

We therefore assume that the second alternative holds.

Let $\mathbf g_1,\ldots,\mathbf g_l$ be the fixed closed words
provided by Proposition \ref{nil:prop:cycles}.
Since only finitely many group elements appear in these words,
we can choose fixed compact sets $K_s\subset N^s$ and $K_u\subset N^u$
such that $K_s$ contains all stable elements appearing in the words,
while $K_u$ contains all unstable elements appearing in the words,
together with the fixed unstable neighborhood required in
Lemma \ref{nil:lem:modulus}.

By the final assertion of Proposition \ref{nil:prop:regularize},
there exists $v\in L^2(M)$ with $\|v\|_2=1$ such that
\begin{align}
\|V_\theta^\sigma(g)v-v\|_2
\leq\epsilon,\quad
\epsilon
=C_{\mathfrak N,K_s,K_u}
R^{B_{\mathfrak N}}\delta^\eta,
\end{align}
for every $g$ in the corresponding compact set and $\sigma=s,u$.

If $\epsilon>1$, then we obtain
\[
\delta>
C_{\mathfrak N,K_s,K_u}^{-1/\eta}
R^{-B_{\mathfrak N}/\eta},
\]
which implies \eqref{nil:eq:lowerres}, after choosing
$A_*\geq B_{\mathfrak N}/\eta$.

Thus, it remains to consider the case $0\leq\epsilon\leq1$. 

Fix $j\in\{1,\ldots,l\}$, and write
$\mathbf g_j=(g_{j,1},\ldots,g_{j,m_j})$,
where each $g_{j,r}$ belongs to $N^{\sigma_{j,r}}$
for some $\sigma_{j,r}\in\{s,u\}$. The triangle inequality gives
\begin{align}\label{nil:prop:lowerres-(1)}
\left\|
V_\theta^{\sigma_{j,1}}(g_{j,1})\cdots
V_\theta^{\sigma_{j,m_j}}(g_{j,m_j})v-v
\right\|_2
\leq
\sum_{r=1}^{m_j}
\|V_\theta^{\sigma_{j,r}}(g_{j,r})v-v\|_2
\leq m_j\epsilon.
\end{align}

By Proposition \ref{nil:prop:cycles}, each word is closed, i.e.
$g_{j,1}\cdots g_{j,m_j}=e$.
The corresponding product of twisted translations is
therefore the multiplication operator
\[
V_\theta^{\sigma_{j,1}}(g_{j,1})\cdots
V_\theta^{\sigma_{j,m_j}}(g_{j,m_j})
=e^{-i\theta\cdot C_{\mathbf g_j}}.
\]
Recall from Proposition \ref{nil:prop:cycles} that
$\displaystyle 
F_{\theta,j}=\left|e^{i\theta\cdot C_{\mathbf g_j}}-1\right|^2$. 
Consequently, \eqref{nil:prop:lowerres-(1)} implies
\begin{align}
\mu(F_{\theta,j}|v|^2)
=
\left\|
(e^{-i\theta\cdot C_{\mathbf g_j}}-1)v
\right\|_2^2
\leq m_j^2\epsilon^2.
\end{align}
Since the collection of words is finite and independent of $\theta$,
their lengths are uniformly bounded. Thus, we obtain
\begin{align}\label{nil:prop:lowerres-(2)}
\mu(F_{\theta,j}|v|^2)
\leq C\epsilon^2,\quad j=1,\ldots,l.
\end{align}

For the fixed $\theta\in\R^d\setminus\{\mathbf{0}\}$,
Proposition \ref{nil:prop:cycles} provides
$j=j(\theta)\in\{1,\ldots,l\}$ such that
\begin{align}\label{nil:prop:lowerres-(3)}
\mu(F_{\theta,j})
\geq cR^{-D_0}\min(1,|\theta|^2),
\quad
\|F_{\theta,j}\|_{C^\beta}\leq CR.
\end{align}
Since $v$ satisfies the hypothesis of Lemma \ref{nil:lem:modulus},
that lemma gives
\[
\left|
\mu(F_{\theta,j}|v|^2)-\mu(F_{\theta,j})
\right|
\leq
C_{\beta,K_u}\|F_{\theta,j}\|_{C^\beta}
\epsilon^{\gamma_{\beta,K_u}}.
\]
By decreasing $\gamma_{\beta,K_u}$ if necessary, we may assume
$0<\gamma_{\beta,K_u}\leq1$.
Combining this estimate with
\eqref{nil:prop:lowerres-(2)} and
\eqref{nil:prop:lowerres-(3)}, we obtain
\begin{align}
cR^{-D_0}\min(1,|\theta|^2)
&\leq\mu(F_{\theta,j})
\leq
\mu(F_{\theta,j}|v|^2)
+
\left|
\mu(F_{\theta,j}|v|^2)-\mu(F_{\theta,j})
\right|\\
&\leq
C\epsilon^2
+
C_{\beta,K_u}R
\epsilon^{\gamma_{\beta,K_u}}
\leq
C_{\beta,K_u}R
\epsilon^{\gamma_{\beta,K_u}}.
\end{align}
Thus, we obtain
\[
\epsilon
\geq
c_{\beta,K_u}
R^{-(D_0+1)/\gamma_{\beta,K_u}}
\min\left(1,|\theta|^{2/\gamma_{\beta,K_u}}\right).
\]
Substituting
$\displaystyle 
\epsilon
=
C_{\mathfrak N,K_s,K_u}
R^{B_{\mathfrak N}}\delta^\eta$ 
into this inequality, we find
\[
\delta
\geq
c
R^{-\frac{B_{\mathfrak N}}{\eta}
-\frac{D_0+1}{\eta\gamma_{\beta,K_u}}}
\min\left(
1,
|\theta|^{2/(\eta\gamma_{\beta,K_u})}
\right).
\]
Set $\displaystyle \nu=\frac{2}{\eta\gamma_{\beta,K_u}}$
and choose
$\displaystyle 
A_*
\geq
\max\left\{
B_{\mathfrak N},
\frac{B_{\mathfrak N}}{\eta},
\frac{B_{\mathfrak N}}{\eta}
+\frac{D_0+1}{\eta\gamma_{\beta,K_u}}
\right\}$.
Then, in every case,
\[
\delta
\geq cR^{-A_*}\min(1,|\theta|^\nu).
\]
This proves the proposition.
\end{proof}

\subsubsection{From lower bounds to resolvent estimates}

\begin{proposition}[Twisted correlation estimate]
\label{nil:prop:twisted}
There exist constants $A_1,c>0$ such that,
for every $a,b\in C^\infty(M,\C)$,
there is $C_{a,b}\geq0$ satisfying
\begin{align}\label{nil:eq:twisted}
|\Phi_n^{a,b}(\theta)|
\leq C_{a,b}(2+|\theta|)^{A_1}
d_\theta^{-1}e^{-cnd_\theta}
\end{align}
for all $n\geq1$ and
$\theta\in\R^d\setminus\{0\}$,
where $d_\theta$ is as in Proposition
\ref{nil:prop:lowerres}. 
One may take $C_{a,b}=C_\rho\|a\|_{H^\rho}\|b\|_{H^1}$, 
where $\rho>0$ is the exponent used in \S \ref{nil:sec:twisted} 
to define $\|h\|_{\mathcal B_\theta}=\|P_\theta^{-\rho/2}h\|_2$ 
and hence the space $\mathcal E_\theta$.
\end{proposition}

\begin{proof}
By \eqref{nil:eq:Econtract}, $U_\theta$ is a contraction on $\mathcal E_\theta$. 
Hence, for every $|\zeta|>1$, we have 
\[
(\zeta-U_\theta)^{-1}
=\sum_{j=0}^\infty\zeta^{-j-1}U_\theta^j, \quad
\|(\zeta-U_\theta)^{-1}\|\leq\frac1{|\zeta|-1},
\]
where all operator norms below are taken on $\mathcal E_\theta$.

Fix $|z|=1$ and set $\zeta_s=(1+s)z$ for $0<s<d_\theta/2$.
By Proposition \ref{nil:prop:lowerres}, we have
\[
\|(\zeta_s-U_\theta)h\|_{\mathcal E_\theta}
\geq\|(z-U_\theta)h\|_{\mathcal E_\theta}-s\|h\|_{\mathcal E_\theta}
\geq(d_\theta-s)\|h\|_{\mathcal E_\theta}, \quad h\in\mathcal E_\theta. 
\]
Since $\zeta_s-U_\theta$ is invertible and $d_\theta-s>d_\theta/2$, this implies
\[
\|(\zeta_s-U_\theta)^{-1}\|\leq (d_\theta-s)^{-1}\leq 2d_\theta^{-1}.
\]

For $0<s,t<d_\theta/2$, the resolvent identity gives
\begin{align}
\|(\zeta_s-U_\theta)^{-1}-(\zeta_t-U_\theta)^{-1}\|
=\|(t-s)z(\zeta_s-U_\theta)^{-1}(\zeta_t-U_\theta)^{-1}\|
\leq 4d_\theta^{-2}|s-t|. 
\end{align}
Thus, $(\zeta_s-U_\theta)^{-1}$ converges in operator norm as
$s\to 0$ to a bounded operator with norm at most $2d_\theta^{-1}$.
Moreover, we have 
\begin{align}
(z-U_\theta)(\zeta_s-U_\theta)^{-1}=I-sz(\zeta_s-U_\theta)^{-1}
=(\zeta_s-U_\theta)^{-1}(z-U_\theta). 
\end{align}
Passing to the limit as $s\to 0$ shows that the limiting operator
is a two-sided inverse of $z-U_\theta$. 
Therefore, $z-U_\theta$ is invertible for every $|z|=1$, with
\[
\|(z-U_\theta)^{-1}\|\leq2d_\theta^{-1}.
\]
Let $\zeta\in\C$ satisfy $1-d_\theta/8<|\zeta|<1+d_\theta/8$,
and set $z=\zeta/|\zeta|$. Then 
\[
|\zeta-z|=\left||\zeta|-1\right|<d_\theta/8.
\]
Combining $\displaystyle \|(\zeta-z)(z-U_\theta)^{-1}\|<\frac{1}{4}$ with 
\[
\zeta-U_\theta=(z-U_\theta)\left(I+(\zeta-z)(z-U_\theta)^{-1}\right), 
\]
we conclude that the operator $\zeta-U_\theta$ is invertible.
Furthermore, we have 
\begin{align}
\|(\zeta-U_\theta)^{-1}\|
\leq \frac{\|(z-U_\theta)^{-1}\|}{1-|\zeta-z|\|(z-U_\theta)^{-1}\|}
\leq 4d_\theta^{-1}.
\end{align}
Since $U_\theta$ is a contraction,
its spectrum is contained in the closed unit disk. 
On the other hand, the preceding argument shows that every $\zeta$ satisfying
\[
1-\frac{d_\theta}{8}<|\zeta|<1+\frac{d_\theta}{8}
\]
belongs to the resolvent set of $U_\theta$. 
Therefore, we obtain 
\[
\operatorname{spec}(U_\theta)\subset\{|\zeta|\leq1-d_\theta/8\}.
\]

Set $r=1-d_\theta/16$, so that the circle
$|\zeta|=r$ lies in the resolvent set. We then have 
\begin{align}
\|U_\theta^n\|_{\mathcal E_\theta\to\mathcal E_\theta}
\leq \left\| \frac1{2\pi i}
\int_{|\zeta|=r}\zeta^n(\zeta-U_\theta)^{-1}\,\rd\zeta \right\|
\leq 4d_\theta^{-1}r^{n+1}
\leq 4d_\theta^{-1}e^{-nd_\theta/16}.
\end{align}
By the definition of $U_\theta$, we obtain 
\[
\Phi_n^{a,b}(\theta)
=\mu(ae^{i\theta\cdot S_n\varphi}(b\circ\mathcal T^n))
=\mu(aU_\theta^n b).
\]
By \eqref{nil:eq:tests}, we have
$\|b\|_{\mathcal E_\theta}\leq C_b(2+|\theta|)$ and 
$|\mu(au)|\leq C_a(2+|\theta|)^\rho\|u\|_{\mathcal E_\theta}$. Thus, 
\begin{align}
|\Phi_n^{a,b}(\theta)|
\leq C_a(2+|\theta|)^\rho 
\|U_\theta^n\|_{\mathcal E_\theta\to\mathcal E_\theta}
\|b\|_{\mathcal E_\theta}
\leq C_{a,b}(2+|\theta|)^{1+\rho} d_\theta^{-1}e^{-nd_\theta/16}.
\end{align}
Since $0<\rho<1$, taking $A_1=2$ and $c=1/16$ proves \eqref{nil:eq:twisted}.
This completes the proof.
\end{proof}

\begin{remark}
The spaces $\mathcal E_\theta$ are constructed
separately for each $\theta$, and no regularity
of their dependence on $\theta$ is asserted.
They are used to obtain the twisted estimate
\eqref{nil:eq:twisted}, while the central
expansion is established independently
through finite cumulant truncation in
Proposition \ref{nil:prop:central}. 
\end{remark}

\subsection{The phase equation and resolvent for flows}\label{flow:sec:resolvent}

In this subsection, we combine phase decomposition, asymptotic
variance, and regularization to obtain resolvent estimates for
homogeneous flows with $H=G$.
Under \textup{(D)}, we prove the quantitative bounds in
Theorem \ref{flow:thm:twisted}; under \textup{(NA)}, we obtain
the compact-frequency estimates in
Proposition \ref{flow:prop:compact_frequency}.
The closed-form and cohomology results also apply when $H\ne G$.

\begin{lemma}[Closed forms and variance]
\label{flow:lem:closedforms}
The functions $J_j$ defined in \S \ref{flow:sec:intro} have zero mean. 
With $J=(J_1,\ldots,J_{b_1})$ fixed, there exists $C_J>0$ such that 
for all $T\geq1$, $\theta\in\R^d$, and $\zeta\in\R^{b_1}$,
\[
\left|
\|S_T(\langle\theta,\varphi\rangle
+\langle\zeta,J\rangle)\|_2^2
-T\mathcal Q(\theta,\zeta)
\right|
\leq C_J(|\theta|+|\zeta|)^2.
\]
Moreover, changing the smooth closed-form
representatives does not change
$\mathcal Q$. Changing the integral basis
preserves \textup{(D)} up to its constants.
\end{lemma}

\begin{proof}
Let $\omega$ be a smooth closed one-form on $M$. 
For $Y\in\mathfrak g$, let $Y_M$ denote the vector field 
generated by the right translation $x\mapsto x\exp(tY)$, and define
\[
\lambda_\omega(Y)=\int_M\omega(Y_M)\,\rd\mu.
\]
Thus, $\lambda_\omega$ is a linear functional on $\mathfrak g$.
Since $\mu$ is invariant under right translations, 
for every $f\in C^\infty(M)$ and $Y\in\mathfrak g$, we have
\[
\int_M Y_Mf\,\rd\mu
=\left.\frac{d}{dt}\right|_{t=0}\int_M f(x\exp(tY))\,\rd\mu(x)=0.
\]
Using $\rd\omega=0$, we obtain 
\begin{align}
0=\int_M \rd\omega(Y_M,Z_M)\,\rd\mu
&=\int_M\left(Y_M(\omega(Z_M))-Z_M(\omega(Y_M))-\omega([Y_M,Z_M])\right)\rd\mu\\
&=-\int_M\omega([Y_M,Z_M])\,\rd\mu.
\end{align}
Since $[Y_M,Z_M]=[Y,Z]_M$ under the right-action convention, this gives
\[
\lambda_\omega([Y,Z])=0, \quad Y,Z\in\mathfrak g.
\]
As $G$ is semisimple, $\mathfrak g=[\mathfrak g,\mathfrak g]$.
Consequently, $\lambda_\omega$ vanishes identically on $\mathfrak g$.
Then, taking $Y=H_0$, we obtain 
\[
\mu(J_j)=\int_M\omega_j((H_0)_M)\,\rd\mu=\lambda_{\omega_j}(H_0)=0.
\]
Together with the assumption $\mu(\varphi)=0$, this shows that 
\[
f_{\theta,\zeta}:=\langle\theta,\varphi\rangle+\langle\zeta,J\rangle
\]
has zero mean for every $\theta\in\R^d$ and $\zeta\in\R^{b_1}$.

For a smooth centered real-valued $f$, define $C_f(t):=\mu(f\,(f\circ g_t))$.
Invariance of $\mu$ gives $C_f(-t)=C_f(t)$.
Therefore, by Fubini's theorem, we have 
\begin{align}
\|S_Tf\|_2^2
&=\int_0^T\int_0^T\mu((f\circ g_s)(f\circ g_t))\,\rd s\,\rd t \nonumber\\
&= \int_0^T\int_0^TC_f(|t-s|)\,\rd s\,\rd t
=2\int_0^T(T-t)C_f(t)\,\rd t. \label{flow:lem:closedforms-(1)}
\end{align}
By Lemma \ref{flow:lem:directional},
there exist an integer $r_0\geq1$ and constants $C_J,c_J>0$ such that
\[
|C_f(t)|=|\mu(f(f\circ g_t))|\leq C_Je^{-c_Jt}\|f\|_{C^{r_0}}^2, \quad t\geq0.
\]
The definition of $\mathcal Q$ gives
\[
\mathcal Q(\theta,\zeta)
=\lim_{T\to\infty}T^{-1}
\left\|S_T\left(\langle\theta,\varphi\rangle+\langle\zeta,J\rangle\right)\right\|_2^2
=\lim_{T\to\infty}T^{-1} \|S_Tf_{\theta,\zeta}\|_2^2
=2\int_0^\infty C_{f_{\theta,\zeta}}(t)\,\rd t.
\]
Applying \eqref{flow:lem:closedforms-(1)} with $f=f_{\theta,\zeta}$, 
uniformly for $T\geq1$, we have 
\begin{align}
\left|\|S_Tf_{\theta,\zeta}\|_2^2-T\mathcal Q(\theta,\zeta)\right|
&=\left|-2\int_0^TtC_{f_{\theta,\zeta}}(t)\,\rd t -2T\int_T^\infty
C_{f_{\theta,\zeta}}(t)\,\rd t\right|\\
&\leq 2C_J\|f_{\theta,\zeta}\|_{C^{r_0}}^2
\left(\int_0^\infty te^{-c_Jt}\,\rd t+T\int_T^\infty e^{-c_Jt}\,\rd t\right)\\
&\leq C_J\|f_{\theta,\zeta}\|_{C^{r_0}}^2
\leq C_J(|\theta|+|\zeta|)^2. 
\end{align}
This proves the first part of the lemma. 

Suppose that the closed-form representatives are changed according to
\[
\omega_j'=\omega_j+d\phi_j, \quad 1\leq j\leq b_1,
\]
where $\phi_j\in C^\infty(M,\R)$. 
The corresponding observables satisfy $J_j'=J_j+X\phi_j$,
where $X$ is the generator of the flow.
Let $J'=(J_1',\ldots,J_{b_1}')$ and define
\[
f_{\theta,\zeta}'
:=\langle\theta,\varphi\rangle
+\langle\zeta,J'\rangle.
\]
For fixed $\zeta\in\R^{b_1}$, set
$\displaystyle \psi=\sum_{j=1}^{b_1}\zeta_j\phi_j$.
Then we have 
\begin{align}
f_{\theta,\zeta}'
=\langle\theta,\varphi\rangle+\sum_{j=1}^{b_1}\zeta_j(J_j+X\phi_j)
=f_{\theta,\zeta}+X\psi.
\end{align}
Integrating along the flow, we obtain
\begin{align}
S_Tf_{\theta,\zeta}'-S_Tf_{\theta,\zeta}
=\int_0^T(X\psi)\circ g_t\,\rd t
=\psi\circ g_T-\psi.
\end{align}
Clearly, we have
\begin{align}
0\leq\mathcal Q(\theta,\zeta)
\leq 2\int_0^\infty|C_{f_{\theta,\zeta}}(t)|\,\rd t
\leq C_J\|f_{\theta,\zeta}\|_{C^{r_0}}^2
\leq C_J(|\theta|+|\zeta|)^2.
\end{align}
Then, for all $T\geq1$, we obtain
\begin{align}
\|S_Tf_{\theta,\zeta}\|_2^2
\leq \left|\|S_Tf_{\theta,\zeta}\|_2^2-T\mathcal Q(\theta,\zeta)\right|+T\mathcal Q(\theta,\zeta)
\leq C_JT(|\theta|+|\zeta|)^2.
\end{align}
 Consequently, 
\begin{align}
\left|\|S_Tf_{\theta,\zeta}'\|_2^2-\|S_Tf_{\theta,\zeta}\|_2^2\right|
&=\left|2\operatorname{Re}\left\langle S_Tf_{\theta,\zeta},\psi\circ g_T-\psi
\right\rangle_{L^2} +\|\psi\circ g_T-\psi\|_2^2\right|\\
&\leq 4 \|S_Tf_{\theta,\zeta}\|_2 \|\psi\|_\infty +4\|\psi\|_\infty^2\\
&\leq 4C_J\|\psi\|_\infty \sqrt T(|\theta|+|\zeta|)+4\|\psi\|_\infty^2.
\end{align}
Then we obtain 
\begin{align}
\lim_{T\to\infty}\frac1T\left|\|S_Tf_{\theta,\zeta}'\|_2^2
-\|S_Tf_{\theta,\zeta}\|_2^2\right|=0.
\end{align}
Thus, the asymptotic variance
$\mathcal Q(\theta,\zeta)$ 
is independent of the chosen smooth
representatives of the cohomology classes.

Finally, consider a change of integral basis,
represented by a matrix $U\in\operatorname{GL}(b_1,\Z)$.
We write the new vector of observables as $J'=UJ$. Then, 
\[
\langle\zeta',J'\rangle=\langle U^{\mathsf T}\zeta',J\rangle,\quad 
\mathcal Q'(\theta,\zeta')=\mathcal Q(\theta,U^{\mathsf T}\zeta').
\]
Suppose that condition \textup{(D)} holds,
so that there exist $c_D>0$ and $\tau\geq0$
such that
\[
\mathcal Q(\theta,k) 
\geq c_D\frac{\min(1,|\theta|^2)}{(1+|\theta|+|k|)^\tau}
\]
for every $\theta\ne0$ and $k\in\Z^{b_1}$.
Since $U^{\mathsf T}$ maps $\Z^{b_1}$ bijectively onto itself,
for every $k'\in\Z^{b_1}$, we obtain
\begin{align}
\mathcal Q'(\theta,k')
=\mathcal Q(\theta,U^{\mathsf T}k')
\geq c_D
\frac{\min(1,|\theta|^2)}
{(1+|\theta|+|U^{\mathsf T}k'|)^\tau}
\geq c_{D,U}
\frac{\min(1,|\theta|^2)}
{(1+|\theta|+|k'|)^\tau},
\end{align}
where
\[
c_{D,U}
=c_D\max\{1,\|U^{\mathsf T}\|\}^{-\tau}>0.
\]
Thus, condition \textup{(D)} remains valid
under the new integral basis, with the
same exponent $\tau$ and lower-bound
constant $c_{D,U}$.
This completes the proof.
\end{proof}

\begin{corollary}[Condition \textup{(D)} implies condition \textup{(NA)}]
\label{flow:cor:D_NA}
Under the standing assumptions for the homogeneous flow, 
suppose that condition \textup{(D)} holds; 
namely, there exist $c_0>0$ and $\tau\ge0$ such that
\[
\mathcal Q(\theta,k) 
\geq c_0\frac{\min(1,|\theta|^2)} {(1+|\theta|+|k|)^\tau}, \quad
\theta\in\R^d\setminus\{0\}, \quad k\in\Z^{b_1}.
\]
Then the flow satisfies the continuous nonarithmeticity condition \textup{(NA)}
of Definition \ref{flow:def:arithmetic}. 
\end{corollary}

\begin{proof}
Suppose, to the contrary, that \textup{(NA)} fails. 
Then there exist $\theta\in\R^d\setminus\{0\}$,
$\omega\in\R$, and a continuous map $v:M\to \mathbb{S}^1$ such that, 
for every $x\in M$ and $t\in\R$,
\begin{align}\label{flow:cor:D_NA-(0)}
e^{i\langle\theta,S_t\varphi(x)\rangle}v(g_tx)=e^{i\omega t}v(x).
\end{align}
By the choice of $u_1,\ldots,u_{b_1}$ in \S \ref{subsect:Arithmetic hypotheses}, 
there exist $k\in\Z^{b_1}$ and a continuous real-valued function
$\phi$ on $M$ such that
\begin{align}\label{flow:cor:D_NA-(1)}
v=u_1^{k_1}\cdots u_{b_1}^{k_{b_1}}e^{i\phi}.
\end{align}
Recall that $-iu_j^{-1}\rd u_j=\omega_j$ and $J_j=\omega_j(X)$. 
Since $X$ is the infinitesimal generator of the flow $g_t$, we have
\begin{align}
\frac{\rd}{\rd t}u_j(g_tx)
=(Xu_j)(g_tx)
=i\,u_j(g_tx)\omega_j(X)(g_tx)
=iJ_j(g_tx)u_j(g_tx).
\end{align}
Consequently, 
\[
\frac{\rd}{\rd t}
\left(u_j(g_tx)\exp\left(-i\int_0^tJ_j(g_sx)\,\rd s\right)\right)=0.
\]
Thus, the function above does not depend on $t$; 
evaluating at $t=0$, for every $x\in M$ and $t\in\R$, we have 
\[
u_j(g_tx)
=u_j(x)\exp\left(i\int_0^tJ_j(g_sx)\,\rd s\right)
=u_j(x)e^{iS_tJ_j(x)}. 
\]
Combining this with \eqref{flow:cor:D_NA-(1)} 
and \eqref{flow:cor:D_NA-(0)}, we deduce  
\begin{align}
v(g_tx)
&=u_1(g_tx)^{k_1}\cdots u_{b_1}(g_tx)^{k_{b_1}}e^{i\phi(g_tx)}\\
&=\left(\prod_{j=1}^{b_1}u_j(x)^{k_j} e^{i\phi(x)}\right)
\exp\left(i\sum_{j=1}^{b_1}k_jS_tJ_j(x)
+i\phi(g_tx)-i\phi(x)\right)\\
&= v(x)\exp\left(i\sum_{j=1}^{b_1}k_jS_tJ_j(x)+i\phi(g_tx)-i\phi(x)\right)\\
&= v(g_tx)\exp\left(i\langle\theta,S_t\varphi(x)\rangle-i\omega t 
+i\sum_{j=1}^{b_1}k_jS_tJ_j(x)+i\phi(g_tx)-i\phi(x)\right). 
\end{align}
Thus, we conclude that
\begin{align}
S_t\left(\langle\theta,\varphi\rangle+\sum_{j=1}^{b_1}k_jJ_j\right)(x)
+\phi(g_tx)-\phi(x)-\omega t\in  2\pi\Z.
\end{align}
For each $x$, the real-valued expression on the left
takes values in $2\pi\mathbb Z$, is continuous in $t$,
and vanishes at $t=0$. Hence it is identically zero. 
By the definition of $S_t$ and Fubini's theorem, we derive
\begin{align}
\int_M S_t\left(\langle\theta,\varphi\rangle
+\sum_{j=1}^{b_1}k_jJ_j\right)\,\rd\mu(x)
&=\int_0^t \int_M\left(\langle\theta,\varphi(g_sx)\rangle
+\sum_{j=1}^{b_1}k_jJ_j(g_sx)\right)\,\rd\mu(x)\,\rd s \\
&=t\left(\langle\theta,\mu(\varphi)\rangle
+\sum_{j=1}^{b_1}k_j\mu(J_j)\right) =0,
\end{align}
where the last equality uses $\mu(\varphi)=0$ and $\mu(J_j)=0$ 
for $1\leq j\leq b_1$ established in Lemma \ref{flow:lem:closedforms}.
Since $\mu$ is $g_t$-invariant, integrating the resulting zero identity
with respect to $\mu$ yields $-\omega t=0$ for every $t\in\R$.
It follows that $\omega=0$. Then, we obtain 
\[
\left\|S_t\left(\langle\theta,\varphi\rangle
+\sum_{j=1}^{b_1}k_jJ_j\right)\right\|_2
=\left\|\phi-\phi\circ g_t\right\|_2
\leq \operatorname{osc}\phi<\infty, \quad t\ge0,
\]
where $\operatorname{osc}\phi:=\sup_M\phi-\inf_M\phi$.
It follows from the definition of $\mathcal{Q}$ that
\begin{align}
\mathcal{Q}(\theta,k)=\lim_{T\to\infty} \frac{1}{T}
\left\|S_T\left(\langle\theta,\varphi\rangle
+\sum_{j=1}^{b_1}k_jJ_j\right)\right\|_2^2=0.
\end{align}
Since $\theta\ne0$, this contradicts condition \textup{(D)}. 
Therefore, condition \textup{(NA)} holds.
\end{proof}

We next record an auxiliary lemma bounding the first cohomology of such homogeneous spaces. 

\begin{lemma}\label{flow:lem:h1}
Let $G$ be a connected semisimple Lie group without compact factors,
and let $\Gamma<G$ be an irreducible lattice. Set $M=\Gamma\backslash G$. 
If $\operatorname{rank}_{\R}G\geq2$, then
$H_1(M;\Z)$ is finite.
In particular, $H^1(M;\R)=0$.
\end{lemma}

\begin{proof}
Let $\widetilde G$ be the universal covering group of $G$,
and let $\widetilde\Gamma$ be the preimage of $\Gamma$
under the covering homomorphism.
Then $\widetilde\Gamma$ is a lattice in $\widetilde G$,
and
\[
M\cong\widetilde\Gamma\backslash \widetilde G, \quad
\pi_1(M)\cong\widetilde\Gamma.
\]
The Lie algebras of $G$ and $\widetilde G$ are isomorphic.
Thus $\widetilde G$ is connected and semisimple,
has no compact factors, and satisfies
$\operatorname{rank}_{\R}\widetilde G
=\operatorname{rank}_{\R}G\geq2$.

The covering homomorphism identifies the adjoint groups
of $G$ and $\widetilde G$.
Under this identification, the images of $\Gamma$
and $\widetilde\Gamma$ coincide.
Consequently, the irreducibility of $\Gamma$ implies
that $\widetilde\Gamma$ is irreducible in $\widetilde G$.

By \cite[Chapter IX, Assertion 6.18(B)]{Margulis91},
an irreducible lattice in a connected semisimple Lie group
without compact factors and of real rank at least two
has finite abelianization.
Applying this result to $\widetilde\Gamma<\widetilde G$, we obtain
$\widetilde\Gamma/[\widetilde\Gamma,\widetilde\Gamma]$ is finite. 
By the Hurewicz theorem,
\[
H_1(M;\Z)
\cong \widetilde\Gamma/[\widetilde\Gamma,\widetilde\Gamma],
\]
so we conclude that $H_1(M;\Z)$ is finite. 

Since $\R$ is abelian, every homomorphism
$\widetilde\Gamma\to\R$ vanishes on
$[\widetilde\Gamma,\widetilde\Gamma]$ and therefore has finite image. 
Since $\R$ has no nontrivial finite subgroup, we obtain
\[
\operatorname{Hom}(\widetilde\Gamma,\R)=0.
\]
Consequently, by the universal coefficient theorem
and the Hurewicz theorem, we obtain
\begin{align}
H^1(M;\R)
\cong \operatorname{Hom}(H_1(M;\Z),\R)
\cong \operatorname{Hom}(\pi_1(M),\R)
\cong \operatorname{Hom}(\widetilde\Gamma,\R)=0.
\end{align}
This completes the proof.
\end{proof}

For homogeneous flows and their time-one maps with $H\ne G$, 
the real rank of $G$ is at least two. 
Combining this with the irreducibility of $\Gamma$ and Lemma \ref{flow:lem:h1} 
then implies $H^1(M;\R)=0$.
We refer the reader to Remark \ref{flow:rem:proper-arithmetic},
which explains how positive definite covariance implies
\textup{(D)} for the flow and \textup{(D$_1$)} for its
time-one map, both with $\tau=0$. 

Under the stronger assumption that every simple factor of $G$
has real rank at least two, the same conclusion also follows
from Kazhdan's property \textup{(T)}.
Indeed, $\widetilde G$ has property \textup{(T)}
by \cite[Theorem 3.5.4]{BHV08}, 
and its lattice $\widetilde\Gamma$ inherits this property
by \cite[Theorem 1.7.1]{BHV08}.
Consequently, $\widetilde\Gamma$ has finite abelianization
by \cite[Corollary 1.7.2]{BHV08}.
Since $\pi_1(M)\cong\widetilde\Gamma$, this again gives $H^1(M;\R)=0$. 

\begin{definition}[Degree of a circle map]\label{def:degree}
Identify $\mathbb{S}^1$ with $\R/\Z$, and let
\[
\pi:\R\to \mathbb{S}^1,\quad \pi(x)=x+\Z
\]
be the canonical covering map.
For a continuous map $w:\mathbb{S}^1\to \mathbb{S}^1$,
a continuous map $\widetilde w:\R\to\R$ satisfying 
$w\circ\pi=\pi\circ\widetilde w$ is called a {\bf lift} of $w$.
The {\bf degree} of $w$ is defined by
\[
\deg(w)=\widetilde w(x+1)-\widetilde w(x),
\quad x\in\R.
\]
This is an integer independent of both $x$ and the choice of the lift.
\end{definition}

\begin{remark}\label{remark:degree}
The degree has the following properties:
\begin{itemize}
\item[(i)] It is invariant under homotopy.
In particular, if $w$ is null-homotopic,
then $\deg(w)=0$.

\item[(ii)] It is additive under multiplication
of circle maps:
\[
\deg(w_1w_2)
=\deg(w_1)+\deg(w_2).
\]
Consequently, for $k\in\Z$, $\deg(w^k)=k\deg(w)$.

\item[(iii)] If $w=e^{2\pi i\psi}$ for a continuous function $\psi:\mathbb{S}^1\to\R$,
then $\deg(w)=0$.
\end{itemize}

For further details, see
\cite[\S 8.2]{KH95}.
\end{remark}

\begin{lemma}[Quantitative phase decomposition]
\label{flow:lem:phase_decomposition}
Fix $0<\beta<1$, and let $m_0=\dim M$.
For $\theta\in\R^d$, let $L_\theta^{(2)}$
denote the infinitesimal generator on
$L^2(M,\mu)$ of 
$\displaystyle 
U_\theta(t)f
=e^{i\langle\theta,S_t\varphi\rangle}
(f\circ g_t)$.
Let $\omega\in\R$, and suppose that
$h\in C^\beta(M)$ belongs to the domain
of $L_\theta^{(2)}$, with
\[
\|h\|_2=1,\quad
\|h\|_{C^\beta}\leq B,\quad B\ge2.
\]
Set $\epsilon=\|(L_\theta^{(2)}-i\omega)h\|_2$ and 
$\displaystyle P_0=\frac{m_0+3}{\beta}$.
For $\mathfrak P=(\beta,(u_j,\omega_j)_{j=1}^{b_1})$, there exist
$c_{\mathfrak P}>0$ and $C_{\mathfrak P}>0$,
independent of $\theta,\omega,h$, and $B$,
such that at least one of the following
alternatives holds:
\begin{itemize}
\item[(i)] $\epsilon\geq c_{\mathfrak P}B^{-P_0}$.

\item[(ii)] The function $h$ is nowhere
vanishing and satisfies
$\displaystyle \frac{1}{2}\leq |h|\le\frac32$.
Moreover, there exist
$k\in\Z^{b_1}$ and a continuous
real-valued function $\phi$ on $M$
such that
\[
\frac{h}{|h|}
=u_1^{k_1}\cdots u_{b_1}^{k_{b_1}}
e^{i\phi},
\quad
|k|+\operatorname{osc}\phi
\leq C_{\mathfrak P}B^{1/\beta},
\]
where $\displaystyle 
\operatorname{osc}\phi:=\sup_{x\in M}\phi(x)-\inf_{x\in M}\phi(x)$.   
In this case,
$|\omega|\le2\epsilon$
and, for every $T\ge0$,
\[
\left\|
S_T\left(
\langle\theta,\varphi\rangle
+\langle k,J\rangle
\right)
\right\|_2
\leq C_{\mathfrak P}B^{1/\beta}+4T\epsilon.
\]
Furthermore, if
$\mathcal Q(\theta,k)>0$, then
\[
\epsilon\ge
c_{\mathfrak P}\frac{\mathcal Q(\theta,k)}
{B^{1/\beta}+|\theta|+|k|}.
\]
\end{itemize}
All constants with subscript $\mathfrak P$ in this lemma and its proof
depend only on $\mathfrak P$; in particular they are uniform in $k$,
$T$, and the residual $\epsilon$.
\end{lemma}

\begin{proof}
Put $f=|h|$ and set $w_h=(L_\theta^{(2)}-i\omega)h$, 
so that $f\geq0$, $\|f\|_2=1$, $\|f\|_{C^\beta}\leq B$, and
$\|w_h\|_2=\epsilon$. 

\smallskip\noindent{\bf Step 1: the modulus is bounded away from zero.}
Since $h$ belongs to the domain of $L_\theta^{(2)}$, 
the orbit $t\mapsto U_\theta(t)h$ is differentiable in $L^2(M)$, with
\[
\frac{\rd}{\rd t}U_\theta(t)h
=U_\theta(t)L_\theta^{(2)}h.
\]
Consequently,
\begin{align}
\frac{\rd}{\rd t}\left(e^{-i\omega t}U_\theta(t)h\right)
=e^{-i\omega t}U_\theta(t)(L_\theta^{(2)}-i\omega)h
=e^{-i\omega t}U_\theta(t)w_h.
\end{align}
Integrating from $0$ to $t$ and multiplying by $e^{i\omega t}$, we obtain
\[
U_\theta(t)h-e^{i\omega t}h
=e^{i\omega t}\int_0^t e^{-i\omega s}U_\theta(s)w_h\,\rd s.
\]
Since $U_\theta(s)$ is unitary on $L^2(M)$, the triangle inequality gives
\begin{align}
\|U_\theta(t)h-e^{i\omega t}h\|_2
\leq\int_0^t \|U_\theta(s)w_h\|_2\,\rd s
=t\|w_h\|_2
=t\epsilon, \quad t\geq0.
\end{align}
Therefore, we obtain
\begin{align}\label{flow:lem:phase_decomposition-(0)}
\|f\circ g_t-f\|_2
=\left\||U_\theta(t)h|-|e^{i\omega t}h|\right\|_2
\leq\|U_\theta(t)h-e^{i\omega t}h\|_2
\leq t\epsilon.
\end{align}
Moreover, we have $\|f\|_2=1$ and $\|f\|_{C^\beta}\leq B$. 
Applying Corollary \ref{flow:cor:holder-mixing} with $A=B=f$ gives
\[
\left|\mu\left(f(f\circ g_t)\right)-\mu(f)^2\right|
\leq C_{\mathfrak P}B^2e^{-\kappa t}.
\]
Combining this with \eqref{flow:lem:phase_decomposition-(0)}, $f\geq0$ 
and $\mu (f)\leq \|f\|_2=1$, we conclude that 
\begin{align}
\|f-1\|_2^2 &=\mu(f^2)-2\mu (f)+1 =2(1-\mu (f))
\leq 2\left(\mu(f^2)-\mu(f)^2\right)\nonumber\\
&=2\left(\mu\left(f(f-f\circ g_t)\right)+\mu\left(f(f\circ g_t)\right)-\mu(f)^2\right)\nonumber\\
&\leq 2\|f\|_2\|f-f\circ g_t\|_2 +2\left|\mu\left(f(f\circ g_t)\right)-\mu(f)^2\right|
\leq 2t\epsilon+C_{\mathfrak P}B^2e^{-\kappa t}. \label{flow:lem:phase_decomposition-(1)}
\end{align}

Suppose that $\|f-1\|_\infty\geq\frac{1}{2}$. 
Since $f$ is continuous, there exists $x_0\in M$ such that 
\[
|f(x_0)-1|\geq\frac{1}{2}. 
\]
Since $f$ is $\beta$-H\"older with norm at most $B$, 
fix $a_{\mathfrak P,0}>0$ small enough that $a_{\mathfrak P,0}^\beta\leq\frac{1}{4}$. 
Because $B\geq2$, $a_{\mathfrak P,0}B^{-1/\beta}$ is uniformly bounded. 
Then, for every $x\in M$ with $d(x,x_0)\leq a_{\mathfrak P,0}B^{-1/\beta}$, 
\begin{align}
|f(x)-1|
\geq |f(x_0)-1|-|f(x)-f(x_0)|
\geq \frac{1}{2}-Bd(x,x_0)^\beta
\geq \frac{1}{4}.
\end{align}
This implies 
\begin{align}\label{flow:lem:phase_decomposition-(2)}
\|f-1\|_2^2\geq c_{\mathfrak P}B^{-m_0/\beta}.
\end{align}
Choose $t=A_{\mathfrak P}\log B$, with $A_{\mathfrak P}>0$ sufficiently large that for  every $B\geq2$, 
\[
C_{\mathfrak P}B^2e^{-\kappa t}\leq\frac{c_{\mathfrak P}}{2}B^{-m_0/\beta}. 
\]
Combining this with \eqref{flow:lem:phase_decomposition-(1)} and \eqref{flow:lem:phase_decomposition-(2)}, we obtain
\[
c_{\mathfrak P}B^{-m_0/\beta}
\leq 2t\epsilon+C_{\mathfrak P}B^2e^{-\kappa t}
\leq 2t\epsilon+\frac{c_{\mathfrak P}}{2}B^{-m_0/\beta}.
\]
Since $B\geq2$ and $\displaystyle P_0=\frac{m_0+3}{\beta}$, we obtain 
\[
\epsilon\geq \frac{c_{\mathfrak P}}{2} \frac{B^{-m_0/\beta}}{2t}
=c_{\mathfrak P} \frac{B^{-m_0/\beta}}{\log B}  \geq c_{\mathfrak P}B^{-(m_0+3)/\beta} = c_{\mathfrak P}B^{-P_0}.
\]
Thus, if $\|f-1\|_\infty\geq\frac{1}{2}$, then $\epsilon\geq c_{\mathfrak P}B^{-P_0}$. 
Hence, we only need to consider the case $\|f-1\|_\infty<\frac{1}{2}$, 
which (since $f=|h|$) yields
\[
\frac{1}{2}<|h|<\frac{3}{2}\quad\text{on }M.
\]

\smallskip\noindent{\bf Step 2: separate the integral class and the real phase.}
Assume from now on that $\epsilon<c_{\mathfrak P}B^{-P_0}$. We define
\[
v:=\frac{h}{|h|}:M\to \mathbb{S}^1.
\]
Since $|h|\geq\frac{1}{2}$, for any $x,y\in M$, 
\begin{align}
|v(x)-v(y)|
&=\left|\frac{h(x)}{|h(x)|}-\frac{h(y)}{|h(y)|}\right|
\leq \frac{|h(x)-h(y)|}{|h(x)|}+\frac{\bigl||h(x)|-|h(y)|\bigr|}{|h(x)|}\\
&\leq 4|h(x)-h(y)|
\leq 4B\,d(x,y)^\beta.
\end{align}
Since $|v|=1$, it follows that $\|v\|_{C^\beta}\leq C_{\mathfrak P}B$.

The homotopy class of $v$ determines an element of $H^1(M;\Z)$. 
By the choice of the integral basis in \S \ref{subsect:Arithmetic hypotheses}, 
there is a unique $k=(k_1,\ldots,k_{b_1})\in\Z^{b_1}$ such that 
$v\left(u_1^{k_1}\cdots u_{b_1}^{k_{b_1}}\right)^{-1}$ is null-homotopic. 
The covering map $\R\to\mathbb{S}^1$, $s\mapsto e^{is}$, 
therefore provides a continuous real-valued function $\phi$ satisfying
\begin{align}\label{flow:lem:phase_decomposition-(4)}
v=u_1^{k_1}\cdots u_{b_1}^{k_{b_1}}e^{i\phi}. 
\end{align}
Choose fixed piecewise smooth closed curves $\gamma_1,\ldots,\gamma_{b_1}$ 
whose homology classes are dual to the chosen integral cohomology basis such that
\[
\int_{\gamma_j}\omega_\ell=2\pi\delta_{j\ell}, \quad 1\leq j,\ell\leq b_1.
\]
Choose a continuous lift $\vartheta_{\ell,j}:[0,1]\to\R$ satisfying
$u_\ell(\gamma_j(s))=e^{i\vartheta_{\ell,j}(s)}$.
On each smooth segment of $\gamma_j$, the lift
$\vartheta_{\ell,j}$ is smooth, and differentiation gives
\[
(\rd u_\ell)_{\gamma_j(s)}(\gamma_j'(s))
=i\vartheta_{\ell,j}'(s)u_\ell(\gamma_j(s)).
\]
Dividing by $u_\ell(\gamma_j(s))$ and
using $-iu_\ell^{-1}\rd u_\ell=\omega_\ell$, we obtain
\[
\vartheta_{\ell,j}'(s)
=-i\,u_\ell(\gamma_j(s))^{-1}
(\rd u_\ell)_{\gamma_j(s)}(\gamma_j'(s))
=(\omega_\ell)_{\gamma_j(s)}(\gamma_j'(s)).
\]
By the definition of the degree, we have
\[
\deg(u_\ell\circ\gamma_j)
=\frac{\vartheta_{\ell,j}(1)-\vartheta_{\ell,j}(0)}{2\pi}
=\frac{1}{2\pi}\int_0^1
(\omega_\ell)_{\gamma_j(s)}\left(\gamma_j'(s)\right)\,\rd s
=\frac{1}{2\pi}\int_{\gamma_j}\omega_\ell
=\delta_{j\ell}.
\]
Moreover, $\phi\circ\gamma_j$ is a continuous real lift of
$e^{i\phi}\circ\gamma_j$. Since $\gamma_j$ is closed,
$\phi(\gamma_j(1))=\phi(\gamma_j(0))$, so
$\deg(e^{i\phi}\circ\gamma_j)=0$.
By \eqref{flow:lem:phase_decomposition-(4)} and
Remark \ref{remark:degree}(ii), for every $1\leq j\leq b_1$, we have
\begin{align}
\deg(v\circ\gamma_j)
&=\deg\left(\prod_{\ell=1}^{b_1}(u_\ell\circ\gamma_j)^{k_\ell}
(e^{i\phi}\circ\gamma_j)\right)\\
&=\sum_{\ell=1}^{b_1}k_\ell\deg(u_\ell\circ\gamma_j)
+\deg(e^{i\phi}\circ\gamma_j)
=\sum_{\ell=1}^{b_1}k_\ell\delta_{j\ell}
=k_j.
\end{align}

Choose a fixed constant $a_{\mathfrak P,1}>0$ with $4 a_{\mathfrak P,1}^\beta<1$. 
For any piecewise smooth path segment $\gamma:[s_0,s_1]\to M$ 
with $\ell(\gamma)\leq a_{\mathfrak P,1}B^{-1/\beta}$ and every $s\in[s_0,s_1]$,
\[
|v(\gamma(s))-v(\gamma(s_0))|
\leq 4 B\,d(\gamma(s),\gamma(s_0))^\beta
\leq 4 B\,\ell(\gamma)^\beta
\leq 4 a_{\mathfrak P,1}^\beta<1.
\]
For any $z,z_0\in\mathbb{S}^1$, we have 
$|z-z_0|^2=2-2\operatorname{Re}(\overline{z_0}z)$. 
It follows that 
\[
\operatorname{Re}\left(\overline{v(\gamma(s_0))}v(\gamma(s))\right)>\frac{1}{2}>0.
\]
Thus, $v(\gamma)$ lies in the open semicircle 
$\{z\in\mathbb{S}^1:\operatorname{Re}(\overline{v(\gamma(s_0))}z)>0\}$, 
so $v\circ\gamma$ admits a continuous argument in an interval of length $\pi$, 
and its absolute argument change along $\gamma$ is strictly less than $\pi$.
Subdivide each fixed curve $\gamma_j$ into at most 
$N_j\leq C_{\gamma_j}B^{1/\beta}$ segments, 
each of length at most $a_{\mathfrak P,1}B^{-1/\beta}$. 
Note that the change of a continuous argument of $v$ along each segment 
is strictly less than $\pi$.
Consequently, using the definition of the degree, we obtain
\begin{align}
2\pi|\deg(v\circ\gamma_j)| \leq N_j\pi \leq C_{\gamma_j}\pi B^{1/\beta}.
\end{align}
Since $k_j=\deg(v\circ\gamma_j)$ and
$k=(k_1,\ldots,k_{b_1})\in\Z^{b_1}$, we conclude that
\begin{align}\label{flow:lem:phase_decomposition-(5)}
|k|\leq C_{\mathfrak P}B^{1/\beta}.
\end{align}

Fix $x,y\in M$ and join them by a minimizing geodesic $\gamma:[0,1]\to M$
of length at most $\operatorname{diam}(M)$. 
Let $\Theta_v$ be a continuous lift of $v\circ\gamma$ under $s\mapsto e^{is}$.
Subdividing $\gamma$ into at most $N\leq C_{\mathfrak P}B^{1/\beta}$ segments, 
each of length at most $a_{\mathfrak P,1}B^{-1/\beta}$, 
and using the preceding semicircle argument, we obtain
\begin{align}\label{flow:lem:phase_decomposition-(3.1)}
|\Theta_v(1)-\Theta_v(0)| \leq N\pi \leq C_{\mathfrak P}B^{1/\beta}.
\end{align}
On the other hand, for each $j=1,\ldots,b_1$, 
choose a continuous real-valued lift $\vartheta_j$ such that
\[
u_j(\gamma(s))=e^{i\vartheta_j(s)}, \quad 0\leq s\leq1.
\]
As before, the identity $-iu_j^{-1}\rd u_j=\omega_j$ gives
\[
\vartheta_j(1)-\vartheta_j(0)=\int_\gamma\omega_j.
\]
Consequently,
$\displaystyle \Theta_k(s)=\sum_{j=1}^{b_1}k_j\vartheta_j(s)$ 
is a continuous lift of $(u_1^{k_1}\cdots u_{b_1}^{k_{b_1}})\circ\gamma$, and
\[
\Theta_k(1)-\Theta_k(0)=\sum_{j=1}^{b_1}k_j\int_\gamma\omega_j.
\]
Since $\gamma$ has length at most $\operatorname{diam}(M)$ 
and the forms $\omega_j$ are fixed and smooth, we have
\begin{align}\label{flow:lem:phase_decomposition-(3.2)}
|\Theta_k(1)-\Theta_k(0)|
\leq \operatorname{diam}(M)\sum_{j=1}^{b_1}|k_j|\|\omega_j\|_\infty
\leq C_{\mathfrak P}|k|.
\end{align}
By \eqref{flow:lem:phase_decomposition-(4)} 
and $u_j(\gamma(s))=e^{i\vartheta_j(s)}$, 
for every $s\in[0,1]$ we have
\begin{align}
e^{i\Theta_v(s)}
&=v(\gamma(s))
=\left(
\prod_{j=1}^{b_1}u_j(\gamma(s))^{k_j}
\right)e^{i\phi(\gamma(s))}\\
&=\exp\left(
i\sum_{j=1}^{b_1}k_j\vartheta_j(s)
+i\phi(\gamma(s))
\right)
=e^{i(\Theta_k(s)+\phi(\gamma(s)))}.
\end{align}
Consequently, $\Theta_v(s)-\Theta_k(s)-\phi(\gamma(s)) \in2\pi\mathbb Z$.
Since the left-hand side is continuous in $s$ and $[0,1]$ is connected, 
it must be constant. Therefore, we obtain 
\begin{align}
\Theta_v(1)-\Theta_v(0)-\left(\Theta_k(1)-\Theta_k(0)\right)
=\phi(\gamma(1))-\phi(\gamma(0))
=\phi(y)-\phi(x).
\end{align}
Therefore, by \eqref{flow:lem:phase_decomposition-(3.1)} 
and \eqref{flow:lem:phase_decomposition-(3.2)}, we deduce that 
\begin{align}
|\phi(y)-\phi(x)|
\leq|\Theta_v(1)-\Theta_v(0)|+|\Theta_k(1)-\Theta_k(0)|
\leq C_{\mathfrak P}B^{1/\beta}+C_{\mathfrak P}|k|.
\end{align}
Taking the supremum over $x,y\in M$
and using \eqref{flow:lem:phase_decomposition-(5)}, we conclude that
\begin{align}\label{flow:lem:phase_decomposition-(6)}
|k|+\operatorname{osc}\phi \leq C_{\mathfrak P}B^{1/\beta}.
\end{align}

\smallskip\noindent{\bf Step 3: justify the phase equation along almost every orbit.}
Since multiplication by $\langle\theta,\varphi\rangle$ is bounded on $L^2(M)$ 
and $L_\theta^{(2)}=X+i\langle\theta,\varphi\rangle$,
the domains of $L_\theta^{(2)}$ and $X$ coincide. 
From $w_h=(L_\theta^{(2)}-i\omega)h$, we have
\begin{align}\label{flow:lem:phase_decomposition-(7)}
Xh=w_h-i\left(\langle\theta,\varphi\rangle-\omega\right)h\in L^2(M).
\end{align}
Note that the infinitesimal generator of the Koopman group $U_0(t)$ is $X$. 
Since $h$ lies in the domain of $X$, $t\mapsto U_0(t)h$ 
is continuously differentiable in $L^2(M)$ with derivative 
$U_0(t)Xh=(Xh)\circ g_t$. Integrating in $L^2(M)$ gives 
\begin{align}\label{flow:lem:phase_decomposition-(8)}
h\circ g_t-h
=U_0(t)h-U_0(0)h
=\int_0^t U_0(s)Xh\,\rd s
=\int_0^t (Xh)\circ g_s\,\rd s, \quad t\in\R.
\end{align}

We next obtain a pointwise version of \eqref{flow:lem:phase_decomposition-(8)} 
along almost every orbit.

Since $Xh\in L^2(M)$ and $\mu$ is $g_t$-invariant, Fubini's theorem gives, for each integer $N\geq1$,
\[
\int_M\int_{-N}^{N}|(Xh)(g_sx)|^2\,\rd s\,\rd\mu(x)
=\int_{-N}^{N}\int_M|(Xh)(g_sx)|^2\,\rd\mu(x)\,\rd s
=2N\|Xh\|_2^2<\infty.
\]
For each integer $N\geq1$, let
\[
A_N=
\left\{
x\in M:
\int_{-N}^{N}|(Xh)(g_sx)|^2\,\rd s<\infty
\right\},
\quad 
A=\bigcap_{N=1}^{\infty}A_N.
\]
Each $A_N$ has full measure, and hence so does $A$.

For each $q\in\mathbb Q$,
\eqref{flow:lem:phase_decomposition-(8)}
holds pointwise at time $q$ on a full-measure
subset $E_q\subseteq A$.
Set
\[
E=\bigcap_{q\in\mathbb Q}E_q.
\]
Then $E$ has full measure. 
Fix $x\in E$. Since $h$ is continuous and 
$s\mapsto(Xh)(g_sx)$ is in $L^2_{\mathrm{loc}}(\R)$, 
both $t\mapsto h(g_tx)-h(x)$ and $\displaystyle t\mapsto\int_0^t(Xh)(g_sx)\,\rd s$ 
are continuous on $\R$ and agree on $\mathbb{Q}$. 
Thus, we conclude that 
\[
h(g_tx)-h(x)=\int_0^t(Xh)(g_sx)\,\rd s,
\quad t\in\R.
\]
Hence, for every $x\in E$, $t\mapsto h(g_tx)$ is locally absolutely continuous 
with $\displaystyle \frac{\rd}{\rd t}h(g_tx)=(Xh)(g_tx)$ for almost every $t\in\R$.

Since $\frac{1}{2}\leq|h|\leq\frac{3}{2}$, 
the range of $h$ is contained in a compact subset of $\mathbb C\setminus\{0\}$.
The normalization map $N(z)=z/|z|$ is smooth on $\mathbb C\setminus\{0\}$,
with bounded derivative on this compact set. 
Then, $t\mapsto h(g_tx)/|h(g_tx)|$ is locally absolutely continuous 
along every orbit starting at $x\in E$. 
By \eqref{flow:lem:phase_decomposition-(4)}, 
the smoothness of $u_j$ and of $t\mapsto g_tx$, 
and the absolute continuity of $h$ along orbits, 
we see that $t\mapsto e^{i\phi(g_tx)}$ given by
\[
e^{i\phi(g_tx)}=\frac{h(g_tx)}{|h(g_tx)|}\prod_{j=1}^{b_1}u_j(g_tx)^{-k_j}
\]
is also locally absolutely continuous. 
For any $t_0\in\R$, on a small neighborhood $I$ of $t_0$, $e^{i\phi(g_tx)}$ 
stays in an open arc of $\mathbb{S}^1$ admitting a smooth argument branch. 
Composing this branch with $t\mapsto e^{i\phi(g_tx)}$ yields 
a locally absolutely continuous real-valued function 
that differs from $\phi(g_tx)$ on $I$ by a constant in $2\pi\Z$, 
by continuity of $\phi$. 
Thus, $t\mapsto\phi(g_tx)$ is locally absolutely continuous, 
and differentiating along orbits gives
\[
\frac{\rd}{\rd t}\phi(g_tx)
=\Im\left(\frac{(Xh)(g_tx)}{h(g_tx)}\right)
-\sum_{j=1}^{b_1}k_jJ_j(g_tx) \quad\text{for a.e.\ }t\in\R.
\]
Define
\[
X\phi:=\Im\left(\frac{Xh}{h}\right)-\sum_{j=1}^{b_1}k_jJ_j\in L^2(M),
\]
so that $\displaystyle \frac{\rd}{\rd t}\phi(g_tx)=(X\phi)(g_tx)$ for a.e.\ $t\in\R$ and $\mu$-a.e.\ $x\in M$.

By the decomposition \eqref{flow:lem:phase_decomposition-(4)}, we obtain
\[
h=|h|\prod_{j=1}^{b_1}u_j^{k_j}e^{i\phi}.
\]
The chain rule along the absolutely continuous orbits gives
the real-valued weak derivative
$X|h|=\Re(\overline h\,Xh)/|h|\in L^2(M)$.
Thus, almost everywhere on $M$, we have 
\begin{align}
\frac{Xh}{h}
&=\frac{X|h|}{|h|}+\sum_{j=1}^{b_1}k_j\frac{Xu_j}{u_j}+iX\phi\\
&=\frac{X|h|}{|h|}+\sum_{j=1}^{b_1}k_j i\omega_j(X)+iX\phi
=\frac{X|h|}{|h|}+i\sum_{j=1}^{b_1}k_j J_j+iX\phi.
\end{align}
Set $q=\Im(w_h/h)$. Since $X|h|/|h|$ is real-valued,
\eqref{flow:lem:phase_decomposition-(7)}
and the preceding identity give, almost everywhere on $M$, 
\begin{align}
q=\Im\left(\frac{w_h}{h}\right)
=\Im\left(\frac{Xh}{h}+i\langle\theta,\varphi\rangle-i\omega\right)
=X\phi+\sum_{j=1}^{b_1}k_jJ_j+\langle\theta,\varphi\rangle-\omega.
\label{flow:lem:phase_decomposition-(9)}
\end{align}
with
\begin{align}\label{flow:lem:phase_decomposition-(10)}
|q(x)|=\left|\Im\left(\frac{w_h(x)}{h(x)}\right)\right|
\leq \frac{|w_h(x)|}{|h(x)|}
\leq 2|w_h(x)|,\quad \|q\|_2\leq2\|w_h\|_2=2\epsilon.
\end{align}

By absolute continuity, $\displaystyle \phi(g_tx)-\phi(x)=\int_0^t(X\phi)(g_sx)\,\rd s$ 
for a.e.\ $x$ and all $t\in\R$. Integrating against $\mu$ 
and applying Fubini's theorem for $t>0$ gives
\[
0=\mu(\phi\circ g_t-\phi)=\int_0^t\mu\left((X\phi)\circ g_s\right)\,\rd s=t\mu(X\phi), 
\]
which implies that $\mu(X\phi)=0$. Using $\mu(\varphi)=0$ and 
$\mu(J_j)=0$ ($1\leq j\leq b_1$) from Lemma \ref{flow:lem:closedforms}, 
taking expectations in \eqref{flow:lem:phase_decomposition-(9)} gives $\mu(q)=-\omega$. 
Combining this with \eqref{flow:lem:phase_decomposition-(10)}, we obtain 
\begin{align}\label{flow:lem:phase_decomposition-(11)}
|\omega|=|\mu(q)|\leq\|q\|_2\leq 2\epsilon. 
\end{align}

\smallskip\noindent{\bf Step 4: compare the phase equation with variance growth.}
Set $\displaystyle F_{\theta,k}:=\langle\theta,\varphi\rangle+\sum_{j=1}^{b_1}k_jJ_j$.
This smooth real function is centered by Lemma \ref{flow:lem:closedforms}.
By \eqref{flow:lem:phase_decomposition-(9)},
absolute continuity along almost every orbit,
and Fubini's theorem, for $\mu$-almost every $x\in M$
and every $T\geq0$, we obtain 
\[
S_TF_{\theta,k}=S_Tq+\omega T-\left(\phi\circ g_T-\phi\right) .
\]
Thus, by \eqref{flow:lem:phase_decomposition-(6)}, 
\eqref{flow:lem:phase_decomposition-(10)}, 
and \eqref{flow:lem:phase_decomposition-(11)}, we obtain  
\begin{align}
\|S_TF_{\theta,k}\|_2
&\leq \|S_Tq\|_2+T|\omega|+\|\phi\circ g_T-\phi\|_2\nonumber\\
&\leq \int_0^T\|q\circ g_s\|_2\,\rd s+2T\epsilon+\operatorname{osc}\phi\nonumber\\
&\leq T\|q\|_2+2T\epsilon+C_{\mathfrak P}B^{1/\beta}
\leq C_{\mathfrak P}B^{1/\beta}+4T\epsilon. \label{flow:lem:phase_decomposition-(12)}
\end{align}

Since $\mathcal{Q}(\theta,k)\geq0$, the lower bound holds trivially 
when $\mathcal{Q}(\theta,k)=0$. 
Thus, we assume $\mathcal{Q}(\theta,k)>0$, and set
\[
A_0:=|\theta|+|k|, \quad D:=B^{1/\beta}+A_0.
\]
In particular, $D\geq B^{1/\beta}\geq1$ and $D\geq A_0$.
Setting $T=1$ in Lemma \ref{flow:lem:closedforms} and using 
$$
\|F_{\theta,k}\|_\infty\leq|\theta|\|\varphi\|_\infty+\sum_{j=1}^{b_1}|k_j|\|J_j\|_\infty\leq C_{\mathfrak P}A_0, 
$$
we obtain 
\[
\mathcal{Q}(\theta,k)\leq\|S_1F_{\theta,k}\|_2^2+C_{\mathfrak P}A_0^2
\leq\|F_{\theta,k}\|_\infty^2+C_{\mathfrak P}A_0^2\leq C_{\mathfrak P}A_0^2.
\]
Choose $K_{\mathfrak P}$ such that $K_{\mathfrak P}-C_{\mathfrak P}\geq (C_{\mathfrak P}+1)^2$ 
and put $\displaystyle T=\frac{K_{\mathfrak P}D^2}{\mathcal{Q}(\theta,k)}$. 
Applying Lemma \ref{flow:lem:closedforms} at time $T$ yields
\[
\|S_TF_{\theta,k}\|_2^2\geq T\mathcal{Q}(\theta,k)-C_{\mathfrak P}A_0^2
\geq K_{\mathfrak P}D^2-C_{\mathfrak P}A_0^2\geq(K_{\mathfrak P}-C_{\mathfrak P})D^2 \geq (C_{\mathfrak P}+1)^2D^2. 
\]
Using this together with \eqref{flow:lem:phase_decomposition-(12)}
and $B^{1/\beta}\leq D$, we have 
\[
(C_{\mathfrak P}+1)D\leq \|S_TF_{\theta,k}\|_2 
\leq C_{\mathfrak P}B^{1/\beta}+4T\epsilon 
\leq C_{\mathfrak P}D+\frac{4K_{\mathfrak P}D^2}{\mathcal{Q}(\theta,k)}\epsilon.
\]
Thus, we conclude that 
\[
\epsilon\geq\frac{\mathcal{Q}(\theta,k)}{4K_{\mathfrak P}D}=c_{\mathfrak P}\frac{\mathcal{Q}(\theta,k)}{B^{1/\beta}+|\theta|+|k|}.
\]
This completes the proof.
\end{proof}

\begin{proposition}[A lower bound under \textup{(D)}]
\label{flow:prop:phase}
Assume that condition \textup{(D)} holds with exponent
$\tau\geq0$ and lower-bound constant $c_D>0$.
 Let
\[
R=2+|\theta|,\quad
P_0=\frac{m_0+3}{\beta}, \quad
P=\max\left\{P_0,\frac{\tau+1}{\beta}\right\}.
\]
There exists $c_{\mathfrak P,c_D,\tau}>0$
such that for every $\theta\in\R^d
\setminus\{0\}$, $\omega\in\R$,
and every $h$ satisfying the assumptions
of Lemma \ref{flow:lem:phase_decomposition}
with
$\epsilon=\|(L_\theta^{(2)}-i\omega)h\|_2$,
we have
\[
\epsilon
\geq c_{\mathfrak P,c_D,\tau}\min(1,|\theta|^2)
R^{-(\tau+1)}B^{-P}.
\]
\end{proposition}

\begin{proof}
We establish this proposition by considering two cases.
By applying Lemma \ref{flow:lem:phase_decomposition},
in case (i) we have
$\epsilon\geq c_{\mathfrak P,c_D,\tau}B^{-P_0}$.
Combining this with $P\geq P_0$, $B\geq2$, we obtain
\[
\epsilon
\geq c_{\mathfrak P,c_D,\tau}B^{-P}
\geq c_{\mathfrak P,c_D,\tau}
\min(1,|\theta|^2)R^{-(\tau+1)}B^{-P}.
\]
In case (ii), there exists $k\in\Z^{b_1}$ such that
$\displaystyle |k|\leq C_{\mathfrak P,c_D,\tau}B^{1/\beta}$.
By condition \textup{(D)}, we have
\[
\mathcal{Q}(\theta,k)
\geq c_D
\frac{\min(1,|\theta|^2)}
{(1+|\theta|+|k|)^\tau}.
\]
Combining this with the last assertion of Lemma
\ref{flow:lem:phase_decomposition} and the conditions
$R=2+|\theta|$ and $B\geq2$, we obtain
\begin{align}
\epsilon
&\geq c_{\mathfrak P,c_D,\tau}
\frac{\mathcal{Q}(\theta,k)}
{B^{1/\beta}+|\theta|+|k|} \\
&\geq c_{\mathfrak P,c_D,\tau}
\min(1,|\theta|^2)
(1+|\theta|+|k|)^{-\tau}
(B^{1/\beta}+|\theta|+|k|)^{-1} \\
&\geq c_{\mathfrak P,c_D,\tau}
\min(1,|\theta|^2)
\left(C_{\mathfrak P,c_D,\tau}RB^{1/\beta}\right)^{-\tau}
\left(C_{\mathfrak P,c_D,\tau}RB^{1/\beta}\right)^{-1} \\
&\geq c_{\mathfrak P,c_D,\tau}
\min(1,|\theta|^2)
R^{-(\tau+1)}B^{-(\tau+1)/\beta} \\
&\geq c_{\mathfrak P,c_D,\tau}
\min(1,|\theta|^2)R^{-(\tau+1)}B^{-P}.
\end{align}
This establishes the desired lower bound in case (ii) as well,
which completes the proof.
\end{proof}

\begin{theorem}[Twisted correlation estimate]
\label{flow:thm:twisted}
Assume that condition \textup{(D)} holds with exponent $\tau\geq0$
and lower-bound constant $c_D>0$, and set $R=2+|\theta|$.
Fix the choices defining $\cE_\theta$ as in \S \ref{flow:sec:spaces} 
and the smooth cohomology representatives.
There exist constants $A_{c_D,\tau},\nu_{c_D,\tau},c_{0,c_D,\tau},C_{c_D,\tau}>0$, 
such that, for every $\theta\in\R^d\setminus \{\mathbf{0}\}$, the number
\[
d_\theta =c_{0,c_D,\tau}R^{-A_{c_D,\tau}}\min(1,|\theta|^{\nu_{c_D,\tau}})
\]
satisfies $0<d_\theta<1$, and $z-\cL_\theta$ is invertible on
$\cE_\theta$ whenever $\Re z\geq -d_\theta/4$.

Moreover, its inverse satisfies
\[
\sup_{\Re z\ge-d_\theta/4}
\|(z-\cL_\theta)^{-1}\|_{\cE_\theta\to\cE_\theta}
\leq \frac{C_{c_D,\tau}}{d_\theta},
\]
and in particular this resolvent estimate is uniform in 
$\Im z$.
For every $a,b\in C^\infty(M)$,
one may take $C_{c_D,\tau,a,b}=C_{c_D,\tau}\|a\|_{H^\rho}\|b\|_{H^3}$, independent of $\theta$ and $T$, in the estimate
\[
|\Phi_T^{a,b}(\theta)|
\leq C_{c_D,\tau,a,b}R^4d_\theta^{-1}e^{-Td_\theta/8}, \quad T\ge1.
\]
\end{theorem}

\begin{proof}
Throughout the proof, all operator norms
are taken on $\cE_\theta$, unless
otherwise specified.
The bounds are uniform
in $\theta,\omega,z,u$, and $T$.

\smallskip\noindent{\bf Step 1: a lower bound on the imaginary axis.}
Let $\beta>0$ and $\eta>0$ be the
exponents in Proposition \ref{flow:prop:regularization},
and let $P$ be as in Proposition \ref{flow:prop:phase}.
Fix $\theta\neq\mathbf{0}$ and $\omega\in\R$.
Choose $u\in\cD(\cL_\theta)$ with $\|u\|_{\cE_\theta}=1$
and put $\delta=\|(\cL_\theta-i\omega)u\|_{\cE_\theta}$.

Let $c_{c_D,\tau},C_{c_D,\tau}>0$ be the constants in
Proposition \ref{flow:prop:regularization}.

For the case $\delta>c_{c_D,\tau}R^{-6}$,
by $R\geq 2$ and $\min(1,|\theta|^{\nu_{c_D,\tau}})\leq 1$, we have
\begin{align}
\delta>c_{c_D,\tau}R^{-6}\geq c_{c_D,\tau} R^{-6}\min(1,|\theta|^{\nu_{c_D,\tau}}).
\end{align}

For the case $\delta\leq c_{c_D,\tau}R^{-6}$,
by Proposition \ref{flow:prop:regularization},
there exists $h\in C^\beta(M)$ in the $L^2$ generator domain such that
\begin{align}
\|h\|_2=1, \quad \|h\|_{C^\beta}\leq C_{c_D,\tau}R^3,\quad
\epsilon:=\|(L_\theta^{(2)}-i\omega)h\|_2\leq C_{c_D,\tau}R^3\delta^\eta.
\end{align}
Proposition \ref{flow:prop:phase} then yields
\begin{align}
C_{c_D,\tau}R^3\delta^\eta\geq \epsilon\geq c_{c_D,\tau}\min(1,|\theta|^2)R^{-(\tau+1)}(C_{c_D,\tau}R^3)^{-P}.
\end{align}
Consequently, we obtain
\begin{align}
\delta\geq c_{c_D,\tau}R^{-(3P+\tau+4)/\eta}\min(1,|\theta|^{2/\eta}).
\end{align}

Set $\nu_{c_D,\tau}=\frac{2}{\eta}$ and choose
$\displaystyle A_{c_D,\tau}\geq \max\left\{6,\frac{3P+\tau+4}{\eta}\right\}$.
Combining both cases, we obtain
\begin{align}
\delta\geq d_\theta, \quad d_\theta=c_{0,c_D,\tau} R^{-A_{c_D,\tau}}\min(1,|\theta|^{\nu_{c_D,\tau}}).
\end{align}
Decreasing $c_{0,c_D,\tau}$ if necessary, we may also assume that $0<d_\theta<1$.
This proves
\begin{align}\label{flow:thm:twisted-(1)}
\|(\cL_\theta-i\omega)u\|_{\cE_\theta}\geq d_\theta\|u\|_{\cE_\theta}
\end{align}
for every $u\in\cD(\cL_\theta)$ and $\omega\in\R$.

\smallskip\noindent{\bf Step 2: construct the resolvent and extend it to a strip.}
For $\Re z>0$, Proposition \ref{flow:prop:space} shows that
$\{U_\theta(t)\}_{t\geq0}$ is a strongly continuous contraction
semigroup on $\cE_\theta$ with generator $\cL_\theta$.
Thus, the function $t\mapsto e^{-zt}U_\theta(t)f$ is strongly
measurable and satisfies
\begin{align}
\int_0^\infty\|e^{-zt}U_\theta(t)f\|_{\cE_\theta}\,\rd t
\leq \|f\|_{\cE_\theta}\int_0^\infty e^{-t\Re z}\,\rd t
=\frac{\|f\|_{\cE_\theta}}{\Re z}<\infty.
\end{align}
Thus, the integral
$\displaystyle
\mathcal R_\theta(z)f:=\int_0^\infty e^{-zt}U_\theta(t)f\,\rd t$
converges in $\cE_\theta$ for every $f\in\cE_\theta$.

For $s>0$, the semigroup property gives
\begin{align}
U_\theta(s)\mathcal R_\theta(z)f
&=\int_0^\infty e^{-zt}U_\theta(s)U_\theta(t)f\,\rd t
=\int_0^\infty e^{-zt}U_\theta(s+t)f\,\rd t\\
&=e^{zs}\int_s^\infty
e^{-zt}U_\theta(t)f\,\rd t
=e^{zs}\left(\mathcal R_\theta(z)f
-\int_0^s e^{-zt}U_\theta(t)f\,\rd t\right).
\end{align}
For $s>0$, we have
\begin{align}
\frac{U_\theta(s)\mathcal R_\theta(z)f
-\mathcal R_\theta(z)f}{s}
=\frac{e^{zs}-1}{s}\mathcal R_\theta(z)f
-\frac{e^{zs}}{s}\int_0^s e^{-zt}U_\theta(t)f\,\rd t.
\end{align}
Since $U_\theta(t)$ is strongly continuous,
for any $f\in \cE_\theta$, we derive
\[
\lim_{s\to 0^+}\frac1s\int_0^s e^{-zt}U_\theta(t)f\,\rd t=f.
\]
Hence, by the definition of the generator $\mathcal L_\theta$, we have
\begin{align}
\mathcal L_\theta\mathcal R_\theta(z)f
=\lim_{s\to 0^+}\frac{U_\theta(s)\mathcal R_\theta(z)f
-\mathcal R_\theta(z)f}{s}
=z\mathcal R_\theta(z)f-f,
\end{align}
where the limit is taken in $\cE_\theta$.
Conversely, for $u\in\cD(\cL_\theta)$,
integrating the identity
\[
\frac{\rd}{\rd t}
\left(e^{-zt}U_\theta(t)u\right)
=-e^{-zt}U_\theta(t)
(z-\cL_\theta)u
\]
over $[0,\infty)$, and using the contraction property
together with $\Re z>0$, gives
\[
\mathcal R_\theta(z)(z-\cL_\theta)u=u.
\]
Therefore, $\mathcal R_\theta(z)$ is the
two-sided inverse of $z-\cL_\theta$.
Moreover, for $\Re z>0$, the contraction property yields
\begin{align}\label{flow:thm:twisted-(2)}
  \|\mathcal R_\theta(z)\|_{\cE_\theta\to\cE_\theta}
\leq \int_0^\infty e^{-t\Re z}
\|U_\theta(t)\|_{\cE_\theta\to\cE_\theta}\,\rd t
\leq \int_0^\infty e^{-t\Re z}\,\rd t
=\frac{1}{\Re z}.
\end{align}

Fix $\omega\in\R$. For
$0<s<d_\theta/2$, inequality \eqref{flow:thm:twisted-(1)}
and the triangle inequality give
\begin{align}
\|(s+i\omega-\cL_\theta)u\|_{\cE_\theta}
\geq \|(i\omega-\cL_\theta)u\|_{\cE_\theta}-s\|u\|_{\cE_\theta}
\geq (d_\theta-s)\|u\|_{\cE_\theta}
\geq \frac{d_\theta}{2}\|u\|_{\cE_\theta}.
\end{align}
Since $s+i\omega$ belongs to the resolvent set, it follows that
\begin{align}\label{flow:thm:twisted-(3)}
\|\mathcal R_\theta(s+i\omega)\|
=\|(s+i\omega-\cL_\theta)^{-1}\|
\leq\frac{2}{d_\theta}.
\end{align}
For $s,t\in(0,d_\theta/2)$, the resolvent identity gives
\begin{align}
\mathcal R_\theta(s+i\omega)-\mathcal R_\theta(t+i\omega)
=(t-s)\mathcal R_\theta(s+i\omega)\mathcal R_\theta(t+i\omega).
\end{align}
By \eqref{flow:thm:twisted-(3)}, we derive
\begin{align}
\|\mathcal R_\theta(s+i\omega)-\mathcal R_\theta(t+i\omega)\|
\leq\frac{4|s-t|}{d_\theta^2}.
\end{align}
Therefore, $\mathcal R_\theta(s+i\omega)$ converges in operator norm
as $s\to 0^+$ to an operator
$\mathcal R_{\theta,\omega}$ satisfying
$\|\mathcal R_{\theta,\omega}\|\leq 2/d_\theta$.

We now verify that this limit is the inverse of $i\omega-\cL_\theta$.
For $f\in\cE_\theta$, we have
\begin{align}
(i\omega-\cL_\theta)\mathcal R_\theta(s+i\omega)f
=f-s\mathcal R_\theta(s+i\omega)f.
\end{align}
As $s\to 0$, the right-hand side converges to $f$ in $\cE_\theta$,
while $\mathcal R_\theta(s+i\omega)f$
converges to $\mathcal R_{\theta,\omega}f$.
By the closedness of $\mathcal L_\theta$, we conclude that
\begin{align}
\mathcal R_{\theta,\omega}f\in\cD(\cL_\theta), \quad
(i\omega-\cL_\theta)\mathcal R_{\theta,\omega}f=f.
\end{align}
Conversely, for every $u\in\cD(\cL_\theta)$,
\begin{align}
\mathcal R_\theta(s+i\omega)(i\omega-\cL_\theta)u
=u-s\mathcal R_\theta(s+i\omega)u.
\end{align}
Passing to the limit gives
$\mathcal R_{\theta,\omega}(i\omega-\cL_\theta)u=u$.
Therefore, uniformly for $\omega\in\R$, we obtain
\begin{align}
\mathcal R_{\theta,\omega}=(i\omega-\cL_\theta)^{-1},\quad
\|(i\omega-\cL_\theta)^{-1}\|\leq\frac{2}{d_\theta}.
\end{align}

Next, we extend the inverse to a neighborhood of the imaginary axis.
Let $z=\sigma+i\omega$, with $|\sigma|\leq d_\theta/4$.
Since $|\sigma|\|(i\omega-\cL_\theta)^{-1}\|\leq 1/2$,
the Neumann series gives
\begin{align}
\|(z-\cL_\theta)^{-1}\|
\leq \left\| (i\omega-\cL_\theta)^{-1}
\left(I+\sigma(i\omega-\cL_\theta)^{-1}\right)^{-1} \right\|
\leq \frac{4}{d_\theta}.
\end{align}
For $\sigma\geq d_\theta/4$,
the same estimate follows from \eqref{flow:thm:twisted-(2)}.
Then we obtain
\begin{align}\label{flow:thm:twisted-(6)}
\sup_{\Re z\geq -d_\theta/4}\|(z-\cL_\theta)^{-1}\|\leq\frac{4}{d_\theta}.
\end{align}
In particular, the half-plane $\Re z\geq -d_\theta/4$
is contained in the resolvent set of $\cL_\theta$.

\smallskip\noindent{\bf Step 3: make the inverse Laplace integral absolutely convergent.}
Let $b\in C^\infty(M)$ and set $F_\theta=(\cL_\theta+1)^2b$.
By Proposition \ref{flow:prop:space},
smooth functions belong to the domain of every power of $\cL_\theta$,
so $b\in\cD(\cL_\theta^2)$ and $F_\theta\in\cE_\theta$.
By the definition of $\cL_\theta$, we obtain
\begin{align}
\frac{\rd}{\rd t}\left(e^tU_\theta(t)b\right)
&=e^tU_\theta(t)(\cL_\theta+1)b,\\
\frac{\rd^2}{\rd t^2}\left(e^tU_\theta(t)b\right)
&=e^tU_\theta(t)(\cL_\theta+1)^2b
=e^tU_\theta(t)F_\theta.
\end{align}
In $\cE_\theta$, applying the Taylor formula gives, for every $T\geq 0$,
\[
e^TU_\theta(T)b
=b+T(\cL_\theta+1)b+\int_0^T(T-t)e^tU_\theta(t)F_\theta\,\rd t.
\]
Multiplying by $e^{-T}$, we obtain
\begin{align}\label{flow:thm:twisted-(7)}
U_\theta(T)b=e^{-T}b+Te^{-T}(\cL_\theta+1)b+G_\theta(T),
\end{align}
where
\[
G_\theta(T)=\int_0^T(T-t)e^{-(T-t)}U_\theta(t)F_\theta\,\rd t.
\]
For $\Re z>0$, applying Fubini's theorem
and the change of variables $s=T-t$, we obtain
\begin{align}
\int_0^\infty e^{-zT}G_\theta(T)\,\rd T
&=\int_0^\infty e^{-zT}\int_0^T (T-t)e^{-(T-t)}
U_\theta(t)F_\theta\,\rd t\,\rd T\nonumber \\
&=\int_0^\infty\int_0^\infty e^{-z(s+t)}se^{-s}
U_\theta(t)F_\theta\,\rd s\,\rd t\nonumber \\
&=\left(\int_0^\infty se^{-(z+1)s}\,\rd s\right)
\left(\int_0^\infty e^{-zt}U_\theta(t)F_\theta\,\rd t\right)
=\frac{\mathcal R_\theta(z)F_\theta}{(z+1)^2}. \label{flow:thm:twisted-(8)}
\end{align}
The left-hand side of \eqref{flow:thm:twisted-(8)}
is precisely the Laplace transform of $G_\theta$.

Fix $s>0$. Since $U_\theta(t)$ is a contraction semigroup, we have
\begin{align}
\|G_\theta(T)\|_{\cE_\theta}
\leq \int_0^T(T-t)e^{-(T-t)}
\|U_\theta(t)F_\theta\|_{\cE_\theta}\,\rd t
\leq \|F_\theta\|_{\cE_\theta} \int_0^T(T-t)e^{-(T-t)}\,\rd t
\leq\|F_\theta\|_{\cE_\theta}.
\end{align}
Hence, $T\mapsto e^{-sT}G_\theta(T)$ is integrable on $[0,\infty)$
with values in $\cE_\theta$.
We use $\mathscr{L}$ to denote the Laplace transformation.
By the relation between the Laplace and Fourier transforms
(see, for example, \cite[Pg 19, (IX.10)]{RS75}), we have
\begin{align}
\mathcal F(e^{-s\cdot}G_\theta)(\xi)
=\mathscr{L}(G_\theta)(s+i\xi)
=\int_0^\infty e^{-(s+i\xi)T}G_\theta(T)\,\rd T
=\frac{\mathcal R_\theta(s+i\xi)F_\theta}{(s+1+i\xi)^2},
\end{align}
where $G_\theta$ is extended by zero to $(-\infty,0)$.
Moreover, by \eqref{flow:thm:twisted-(2)},
\begin{align}\label{flow:thm:twisted-(2-2)}
\left\|
\frac{\mathcal R_\theta(s+i\xi)F_\theta}
{(s+1+i\xi)^2}
\right\|_{\cE_\theta}
\leq
\frac{\|F_\theta\|_{\cE_\theta}}
{s|s+1+i\xi|^2}
=
\frac{\|F_\theta\|_{\cE_\theta}}
{s((s+1)^2+\xi^2)}.
\end{align}
Since the right-hand side is integrable over $\R$,
the Fourier transform is also integrable in the $\cE_\theta$ norm.
Since $G_\theta$ is continuous and $G_\theta(0)=0$,
its extension by zero to the negative half-line is also continuous.
Thus, applying Fourier inversion, we obtain
\begin{align}
e^{-sT}G_\theta(T)
=\frac{1}{2\pi}\int_\R e^{i\xi T}
\mathcal F(e^{-s\cdot}G_\theta)(\xi)\,\rd\xi
=\frac{1}{2\pi}\int_\R e^{i\xi T}
\frac{\mathcal R_\theta(s+i\xi)F_\theta}{(s+1+i\xi)^2}\,\rd\xi.
\end{align}
Multiplying both sides by $e^{sT}$ and making
the change of variables $z=s+i\xi$, we obtain
\begin{align}\label{flow:thm:twisted-(9)}
G_\theta(T)
=\frac{1}{2\pi i}
\int_{\Re z=s}
e^{zT}\frac{\mathcal R_\theta(z)F_\theta}
{(z+1)^2}\,\rd z.
\end{align}
By \eqref{flow:thm:twisted-(2-2)}, the integral
in \eqref{flow:thm:twisted-(9)} is absolutely
convergent in $\cE_\theta$.

\smallskip\noindent{\bf Step 4: shift the contour and estimate the correlation.}
We now shift the contour from the vertical line $\Re z=s$
to the vertical line $\Re z=-d_\theta/8$.
Since the resolvent is holomorphic on the resolvent set,
it follows from \eqref{flow:thm:twisted-(6)} that
$\mathcal R_\theta(z)$ is holomorphic on the open half-plane $\Re z>-d_\theta/4$.
Since $0<d_\theta<1$, the pole of $(z+1)^{-2}$ at $z=-1$
lies strictly to the left of the shifted line.
Thus, for each fixed $T\geq 0$, the $\cE_\theta$-valued function
\[
H_{\theta,T}(z):=e^{zT}\frac{\mathcal R_\theta(z)F_\theta}{(z+1)^2}
\]
is holomorphic in an open neighborhood of
the closed strip $-d_\theta /8\leq\Re z\leq s$.

Furthermore, uniformly in this closed strip,
by \eqref{flow:thm:twisted-(6)}, we have
\begin{align}
\left\|\frac{\mathcal R_\theta(z)F_\theta}{(z+1)^2}\right\|_{\cE_\theta}
\leq \frac{8\|F_\theta\|_{\cE_\theta}}
{d_\theta\big((1+\Re z)^2+|\Im z|^2\big)}
\leq \frac{C_{c_D,\tau}\|F_\theta\|_{\cE_\theta}}{d_\theta(1+|\Im z|^2)}.
\end{align}
For $N>0$, consider the rectangle
\[
\Omega_N:= \left\{z\in\C:-\frac{d_\theta}{8}\leq\Re z\leq s,\quad
|\Im z|\leq N \right\}.
\]
Since $H_{\theta,T}$ is holomorphic in an open
neighborhood of $\Omega_N$, Cauchy's theorem gives
\begin{align}
0=\int_{\partial\Omega_N}H_{\theta,T}(z)\,\rd z
&=\int_{s-iN}^{s+iN} H_{\theta,T}(z)\,\rd z
-\int_{-d_\theta/8-iN}^{-d_\theta/8+iN} H_{\theta,T}(z)\,\rd z\nonumber\\
&\quad+\int_{-d_\theta/8}^{s}H_{\theta,T}(x-iN)\,\rd x
-\int_{-d_\theta/8}^{s}H_{\theta,T}(x+iN)\,\rd x.\label{flow:thm:twisted-Cauchy}
\end{align}
Since $|e^{zT}|\leq e^{sT}$ on the strip,
the preceding strip estimate yields
\begin{align}
\left\|\int_{-d_\theta/8}^{s}
H_{\theta,T}(x\pm iN)\,\rd x \right\|_{\cE_\theta}
\leq \int_{-d_\theta/8}^{s}
\|H_{\theta,T}(x\pm iN)\|_{\cE_\theta}\,\rd x
\leq \frac{C_{c_D,\tau}e^{sT}\|F_\theta\|_{\cE_\theta}}{d_\theta(1+N^2)}
\left(s+\frac{d_\theta}{8}\right).
\end{align}
Moreover, since $(1+\xi^2)^{-1}$ is integrable over $\R$,
the preceding estimate ensures that
\[
\int_\R \|H_{\theta,T}(s+i\xi)\|_{\cE_\theta}\,\rd\xi,\quad
\int_\R \left\|H_{\theta,T}\left(-\frac{d_\theta}{8}
+i\xi\right)\right\|_{\cE_\theta}\,\rd\xi<\infty.
\]
Thus, the integrals along both vertical lines
are absolutely convergent in $\cE_\theta$.
Consequently, letting $N\to\infty$ in \eqref{flow:thm:twisted-Cauchy} gives
\[
\int_{\Re z=s}H_{\theta,T}(z)\,\rd z
=\int_{\Re z=-d_\theta/8}H_{\theta,T}(z)\,\rd z.
\]
Combining this identity with \eqref{flow:thm:twisted-(9)},
we conclude that
\begin{align}
G_\theta(T)
=\frac{1}{2\pi i}\int_{\Re z=-d_\theta/8}
e^{zT}\frac{\mathcal R_\theta(z)F_\theta}{(z+1)^2}\,\rd z.
\end{align}
On the shifted line, write $z=-d_\theta/8+i\xi$.
Using \eqref{flow:thm:twisted-(6)} and $0<d_\theta<1$, we obtain
\begin{align}\label{flow:thm:twisted-(10)}
\|G_\theta(T)\|_{\cE_\theta}
\leq \frac{e^{-Td_\theta/8}}{2\pi}\int_\R
\left\|\frac{\mathcal R_\theta(z)F_\theta}{(z+1)^2}\right\|_{\cE_\theta}\,d\xi
\leq C_{c_D,\tau}d_\theta^{-1}e^{-Td_\theta/8}\|F_\theta\|_{\cE_\theta}.
\end{align}

By Proposition \ref{flow:prop:space}, together with
$\cL_\theta=X+i\langle\theta,\varphi\rangle$ on smooth functions, we have
\begin{align}
&\|b\|_{\cE_\theta}\leq C_{c_D,\tau}R\|b\|_{H^1}, \quad
\|(\cL_\theta+1)b\|_{\cE_\theta}\leq C_{c_D,\tau}R^2\|b\|_{H^2}, \\
&\|F_\theta\|_{\cE_\theta}= \|(\cL_\theta+1)^2b\|_{\cE_\theta}\leq C_{c_D,\tau}R^3\|b\|_{H^3}.
\end{align}
Moreover, the embedding
$\cE_\theta\hookrightarrow H^{-\rho}(M)$
from the same proposition gives,
for every $a\in C^\infty(M)$ and $u\in\cE_\theta$,
\begin{align}
|\mu(au)|\leq C_{c_D,\tau}R^\rho\|a\|_{H^\rho}\|u\|_{\cE_\theta}\leq C_{c_D,\tau}R\|a\|_{H^\rho}\|u\|_{\cE_\theta},
\end{align}
where $0<\rho<1$ is the fixed exponent used in the construction of $\cE_\theta$.
Combining these estimates with \eqref{flow:thm:twisted-(7)} and
\eqref{flow:thm:twisted-(10)}, we obtain
\begin{align}
|\mu(aU_\theta(T)b)|
&=\left|\mu\left(a\left(e^{-T}b+Te^{-T}(L_\theta+1)b
+G_\theta(T)\right)\right)\right|\\
&\leq e^{-T}|\mu(ab)|+Te^{-T}|\mu(a(L_\theta+1)b)|+|\mu(aG_\theta(T))|\\
&\leq C_{c_D,\tau}R\|a\|_{H^\rho}\left(Re^{-T}\|b\|_{H^1}+R^2Te^{-T}\|b\|_{H^2}
+d_\theta^{-1}e^{-Td_\theta/8}\|F_\theta\|_{\cE_\theta}\right)\\
&\leq C_{c_D,\tau,a}\left(R^2e^{-T}\|b\|_{H^1}+R^3Te^{-T}\|b\|_{H^2}
+R^4d_\theta^{-1}e^{-Td_\theta/8}\|b\|_{H^3}\right)\\
&\leq C_{c_D,\tau,a,b}\left(R^2e^{-T}+R^3Te^{-T}
+R^4d_\theta^{-1}e^{-Td_\theta/8}\right)\\
&\leq C_{c_D,\tau,a,b}R^4d_\theta^{-1}e^{-Td_\theta/8},
\end{align}
where $C_{c_D,\tau,a,b}>0$ is independent of $\theta$ and $T$.
By the definition of $U_\theta$, we have
\begin{align}
\Phi_T^{a,b}(\theta)
=\mu\left(a\,e^{i\langle\theta,S_T\varphi\rangle}(b\circ g_T)\right)
=\mu(aU_\theta(T)b),
\end{align}
which completes the proof.
\end{proof}

\begin{proposition}[Compact frequencies under \textup{(NA)}]
\label{flow:prop:compact_frequency}
Assume that condition \textup{(NA)} holds 
and that $\Sigma$ is positive definite.
Let $K\geq 1$, and let $\eta>0$ be the exponent in Proposition \ref{flow:prop:regularization}.
Set $\nu=2/\eta$. Then there exist constants $c_K,C_K>0$ such that, 
for every $\theta\in\R^d$ with $0<|\theta|\leq K$, the quantity
\[
d_{K,\theta}=c_K\min(1,|\theta|^\nu)
\]
satisfies $0<d_{K,\theta}<1$, and for all $\omega\in\R$ and 
$u\in\cD(\cL_\theta)$,
\[
\|(\cL_\theta-i\omega)u\|_{\cE_\theta}\geq d_{K,\theta}\|u\|_{\cE_\theta}.
\]
Moreover, the resolvent of $\cL_\theta$ exists 
whenever $\Re z\geq -d_{K,\theta}/4$, and satisfies
\[
\sup_{\Re z\geq -d_{K,\theta}/4}
\|(z-\cL_\theta)^{-1}\|_{\cE_\theta\to\cE_\theta}
\leq\frac{C_K}{d_{K,\theta}}.
\]
For all $a,b\in C^\infty(M)$, we can choose 
$C_{a,b,K}=C_K\|a\|_{H^\rho}\|b\|_{H^3}$ such that 
\[
|\Phi_T^{a,b}(\theta)|
\leq C_{a,b,K}R^4d_{K,\theta}^{-1} e^{-Td_{K,\theta}/8},
\quad T\geq 1, R=2+|\theta|. 
\]
\end{proposition}

\begin{proof}

\smallskip\noindent{\bf Step 1: control frequencies near zero.}
We first establish the uniform lower bound on the imaginary axis.
We show that there exist $\theta_0\in(0,1)$ and $c>0$ such that
whenever $0<|\theta|\leq \theta_0$, uniformly in $\omega\in\R$,
\begin{align}\label{flow:prop:compact_frequency-(1)}
\|(\cL_\theta-i\omega)u\|_{\cE_\theta}
\geq c|\theta|^\nu\|u\|_{\cE_\theta}.
\end{align}
Clearly, it suffices to consider
$u\in\cD(\cL_\theta)$ with $\|u\|_{\cE_\theta}=1$.
Put $\delta=\|(\cL_\theta-i\omega)u\|_{\cE_\theta}$.

By $0<|\theta|\leq1$ and Proposition \ref{flow:prop:regularization},
there exist constants $\delta_{*}>0$, $B_0\geq 2$, and $C>0$,
independent of $\theta$ and $\omega$,
such that whenever $\delta\leq \delta_{*}$,
there is a function $h\in C^\beta(M)$ belonging to the $L^2$ generator domain
and satisfying $\|h\|_2=1$ and
\begin{align}\label{flow:prop:compact_frequency-(2)}
\|h\|_{C^\beta}\leq C R^3 \leq B_0, \quad
\epsilon:=\|(L_\theta^{(2)}-i\omega)h\|_2
\leq C R^3\delta^\eta\leq C\delta^\eta.
\end{align}
Let $c$ and $P_0$ be the constants in
Lemma \ref{flow:lem:phase_decomposition}.
Choose $0<\delta_0\leq\delta_*$ so that
\[
C\delta_0^\eta<cB_0^{-P_0}.
\]
If $\delta<\delta_0$, then
$\epsilon\leq C\delta^\eta\leq C\delta_0^\eta<cB_0^{-P_0}$,
so the first alternative of that lemma cannot hold. 
Consequently, we obtain
\begin{align}\label{flow:prop:compact_frequency-(3)}
\frac{1}{2}\leq |h|\leq \frac{3}{2}, \quad |\omega|\leq 2\epsilon.
\end{align}

Since $L_\theta^{(2)}=X+i\langle\theta,\varphi\rangle$, we obtain
\begin{align}
Xh=(L_\theta^{(2)}-i\omega)h-i(\langle\theta,\varphi\rangle-\omega)h.
\end{align}
Using $\|h\|_2=1$ and \eqref{flow:prop:compact_frequency-(3)}, we conclude that
\begin{align}
\|Xh\|_2\leq 3\epsilon+|\theta|\|\varphi\|_\infty.
\end{align}
Since $X$ is the generator of the untwisted Koopman group $U_0(t)$ on $L^2(M)$, we obtain
\begin{align}
\|h\circ g_t-h\|_2=\left\|\int_0^t (Xh)\circ g_s\,\rd s\right\|_2
\leq\int_0^t\|(Xh)\circ g_s\|_2\,\rd s
=t\|Xh\|_2
\leq t\left(3\epsilon+|\theta|\|\varphi\|_\infty\right),
\end{align}
for $t\geq 0$.
On the other hand, since $h,\overline h\in C^\beta(M,\C)$ 
and $\|\overline h\|_{C^\beta}=\|h\|_{C^\beta}\leq B_0$, 
applying Corollary \ref{flow:cor:holder-mixing} with $A=h$ and $B=\overline h$ gives 
\begin{align}
\left|\mu\left(h\overline{h\circ g_t}\right)-|\mu (h)|^2\right|
\leq CB_0^2e^{-\kappa t}
\end{align}
for some fixed $\kappa>0$.
Since $\|h\|_2=|\mu(h\overline{h})|=1$, it follows that 
\begin{align}
\|h-\mu(h)\|_2^2 &=1-|\mu (h)|^2 
\leq \left|1-\mu\left(h\overline{h\circ g_t}\right)\right|
+\left|\mu\left(h\overline{h\circ g_t}\right)-|\mu (h)|^2\right|\nonumber\\
&\leq \left|\mu\left(h\left(\overline{h\circ g_t}-\overline h\right)\right)\right|
+CB_0^2e^{-\kappa t}
\leq \|h\|_2 \|h\circ g_t-h\|_2 +CB_0^2e^{-\kappa t} \nonumber\\
&\leq t\left(3\epsilon+|\theta|\|\varphi\|_\infty\right)+CB_0^2e^{-\kappa t}.
\label{flow:prop:compact_frequency-(5)}
\end{align}

Since $M$ is compact with $m_0=\dim M$ and $\mu$ is the normalized
Haar measure, there exist $c_M,r_*>0$ such that
\[
\mu(B(x,r))\geq c_M r^{m_0}, \quad x\in M,\quad 0<r\leq r_*.
\]
Since $\|h\|_{C^\beta}\leq B_0$, there exists $\gamma_0>0$,
depending only on $B_0$, $\beta$, and $M$, such that
\begin{align}\label{flow:prop:compact_frequency-(6)}
\|h-\mu(h)\|_2^2<\gamma_0
\implies \|h-\mu(h)\|_\infty<\frac{1}{4} \quad \text{and} \quad |\mu(h)|>\frac{3}{4}.
\end{align}
Indeed, suppose that $\|h-\mu(h)\|_\infty\geq 1/4$.
By the continuity of $h$, there exists $x_0\in M$ such that
\[
|h(x_0)-\mu(h)|\geq\frac{1}{4}.
\]
Set $\displaystyle r_0:=\min\left\{r_*,\left(\frac{1}{8B_0}\right)^{1/\beta}\right\}$.
Then, for every $x\in B(x_0,r_0)$,
the H\"older continuity of $h$ gives
\begin{align}
|h(x)-\mu(h)|\geq |h(x_0)-\mu(h)|-|h(x)-h(x_0)|
\geq \frac{1}{4}-B_0r_0^\beta
\geq\frac{1}{8}.
\end{align}
Consequently, we obtain
\begin{align}
\|h-\mu(h)\|_2^2
&=\int_M|h(x)-\mu(h)|^2\,\rd\mu(x)
\geq\int_{B(x_0,r_0)}|h(x)-\mu(h)|^2\,\rd\mu(x)\\
&\geq\frac{1}{64}\mu(B(x_0,r_0))
\geq\frac{c_Mr_0^{m_0}}{64}.
\end{align}
Therefore, by choosing
$\displaystyle
\gamma_0:=\min\left\{\frac{c_Mr_0^{m_0}}{64},\frac{7}{16}\right\}$, 
we conclude that, if $\|h-\mu(h)\|_2^2<\gamma_0$, then
\[
\|h-\mu(h)\|_\infty<\frac14.
\]
Moreover, since $\|h\|_2=1$, we have
\begin{align}
|\mu(h)|^2=\|h\|_2^2-\|h-\mu(h)\|_2^2>1-\gamma_0\geq\frac{9}{16}.
\end{align}
Hence, $|\mu(h)|>3/4$, which proves the claim \eqref{flow:prop:compact_frequency-(6)}.

Choose $t_0>0$ sufficiently large that
\begin{align}
CB_0^2e^{-\kappa t_0}<\frac{\gamma_0}{3}.
\end{align}
After decreasing $\delta_0$, choose $\theta_0\in(0,1)$
sufficiently small that
\begin{align}
t_0\left(3C\delta_0^\eta+\theta_0\|\varphi\|_\infty\right)<\frac{2\gamma_0}{3}.
\end{align}
Then \eqref{flow:prop:compact_frequency-(2)} and
\eqref{flow:prop:compact_frequency-(5)} with $t=t_0$ show that 
the hypothesis of \eqref{flow:prop:compact_frequency-(6)}
is satisfied whenever $0<|\theta|\leq \theta_0$ and $\delta<\delta_0$.
It follows from \eqref{flow:prop:compact_frequency-(6)} that
the image of $h$ is contained in the disk
\begin{align}
\{z\in\C:|z-\mu h|<1/4\},
\end{align}
which does not contain the origin.
Therefore $h/|h|$ is null-homotopic as a map from $M$ to $\mathbb{S}^1$.

In the decomposition of Lemma \ref{flow:lem:phase_decomposition},
the integer vector $k$ represents the integral cohomology class of $h/|h|$.
Hence, we obtain $k={\bf 0}$.
Since $\Sigma$ is positive definite, 
by setting $\lambda_0=\lambda_{\min}(\Sigma)>0$, we have 
\begin{align}
\mathcal Q(\theta,0)=\theta^\mathsf T\Sigma\theta\geq \lambda_0|\theta|^2.
\end{align}
By $k={\bf 0}$ and the last assertion of
Lemma \ref{flow:lem:phase_decomposition}, we deduce
\begin{align}
\epsilon\geq c\frac{\mathcal Q(\theta,0)}{B_0^{1/\beta}+|\theta|}\geq c|\theta|^2.
\end{align}
Combining this with \eqref{flow:prop:compact_frequency-(2)}, we obtain
$\displaystyle
\delta=\|(\cL_\theta-i\omega)u\|_{\cE_\theta}
\geq c|\theta|^{2/\eta}=c|\theta|^\nu$.
If $\delta\geq\delta_0$, the same lower bound follows after decreasing $c$,
since $|\theta|\leq\theta_0<1$. This proves
\eqref{flow:prop:compact_frequency-(1)} in both cases.

\smallskip\noindent{\bf Step 2: A uniform lower bound on a compact frequency annulus.} 
We now consider the annulus $\theta_0\leq |\theta|\leq K$.
We claim that there exists $\delta_K>0$ such that
\begin{align}\label{flow:prop:compact_frequency-(8)}
\|(\cL_\theta-i\omega)u\|_{\cE_\theta}\geq \delta_K\|u\|_{\cE_\theta}
\end{align}
for every $\theta$ in this annulus, every $\omega\in\R$, and every $u\in\cD(\cL_\theta)$.

Suppose, to the contrary, that no such constant exists.
Then there are sequences $\theta_n\in\R^d$, $\omega_n\in\R$,
and $u_n\in\cD(\cL_{\theta_n})$ with
$\theta_0\leq |\theta_n|\leq K$ and $\|u_n\|_{\cE_{\theta_n}}=1$ such that
\begin{align}
\delta_n:=\|(\cL_{\theta_n}-i\omega_n)u_n\|_{\cE_{\theta_n}}\to 0\quad
\text{as }\, n\to\infty .
\end{align}
Since $R_n=2+|\theta_n|\leq 2+K$,
Proposition \ref{flow:prop:regularization} applies for all sufficiently large $n$.
It provides functions $h_n\in C^\beta(M)$ belonging to the corresponding
$L^2$ generator domains, with
\begin{align}\label{flow:prop:compact_frequency-(10)}
\|h_n\|_2=1, \quad \|h_n\|_{C^\beta}\leq B_K,
\end{align}
where $B_K\geq 2$ is independent of $n$, and
\begin{align}\label{flow:prop:compact_frequency-(11)}
\epsilon_n:=\|(L_{\theta_n}^{(2)}-i\omega_n)h_n\|_2
\leq C_K\delta_n^\eta\to 0 \quad \text{as }\, n\to\infty .
\end{align}
Applying Lemma \ref{flow:lem:phase_decomposition}
with the fixed H\"older bound $B_K$, we see that,
for all sufficiently large $n$, its second alternative holds. In particular,
\begin{align}\label{flow:prop:compact_frequency-(12)}
\frac{1}{2}\leq |h_n|\leq \frac{3}{2}, \quad |\omega_n|\leq 2\epsilon_n.
\end{align}
This implies that $\omega_n\to 0$ as $n\to\infty$.
By compactness of the annulus and the Arzel\`a--Ascoli theorem,
after passing to a subsequence, we may assume that
\begin{align}
\theta_n\to \theta_*, \quad h_n\to h_* \quad\text{uniformly on }M,
\end{align}
where $\theta_0\leq |\theta_*|\leq K$.
The limit $h_*$ is continuous. Moreover,
\eqref{flow:prop:compact_frequency-(10)} and
\eqref{flow:prop:compact_frequency-(12)} imply
\begin{align}\label{flow:prop:compact_frequency-(14)}
\|h_*\|_2=1, \quad |h_*|\geq \frac{1}{2}.
\end{align}

Let $r_n=(L_{\theta_n}^{(2)}-i\omega_n)h_n$.
Then $\|r_n\|_2=\epsilon_n\to 0$, and
\begin{align}
Xh_n=r_n-i\langle\theta_n,\varphi\rangle h_n+i\omega_n h_n.
\end{align}
By the convergence of $h_n$, together with $\theta_n\to\theta_*$ and $\omega_n\to 0$, we obtain
\begin{align}\label{flow:prop:compact_frequency-(15)}
Xh_n\to -i\langle\theta_*,\varphi\rangle h_* \quad\text{in }L^2(M).
\end{align}
The generator $X$ is a closed operator on $L^2(M,\mu)$.
Since $h_n\to h_*$ in $L^2$, \eqref{flow:prop:compact_frequency-(15)}
implies that $h_*$ belongs to the domain of $X$ and satisfies
\begin{align}
L_{\theta_*}^{(2)}h_*=Xh_*+i\langle\theta_*,\varphi\rangle h_*=0.
\end{align}
Since $h_*\in\cD(L_{\theta_*}^{(2)})$ and $L_{\theta_*}^{(2)}$
generates the twisted Koopman group on $L^2(M)$, we derive
\begin{align}
\frac{\rd}{\rd t}U_{\theta_*}(t)h_*=U_{\theta_*}(t)L_{\theta_*}^{(2)}h_*=0.
\end{align}
Integrating this identity in $L^2(M)$ and using $U_{\theta_*}(0)=I$,
for every $t\in\R$, we have
\begin{align}
U_{\theta_*}(t)h_*=h_* \quad\text{in }L^2(M).
\end{align}
By the definition of $U_{\theta_*}(t)$, we have
\[
U_{\theta_*}(t)h_*(x)=e^{i\langle\theta_*,S_t\varphi(x)\rangle}h_*(g_t x).
\]
Since $h_*$ is continuous and both $g_t$ and $\varphi$
are smooth, for each fixed $t\in\R$,
both $U_{\theta_*}(t)h_*$ and $h_*$ are continuous functions on $M$.
Then, for every $x\in M$ and $t\in\R$, we have
\begin{align}
e^{i\langle\theta_*,S_t\varphi(x)\rangle}
h_*(g_t x)=h_*(x)
\end{align}
Then, we have $|h_*(g_tx)|=|h_*(x)|$.
By \eqref{flow:prop:compact_frequency-(14)}, the function
$\displaystyle v_*=\frac{h_*}{|h_*|}:M\to \mathbb{S}^1$
is well defined and continuous. Then, for every $x\in M$ and $t\in\R$,
\begin{align}
e^{i\langle\theta_*,S_t\varphi(x)\rangle}v_*(g_tx)=v_*(x).
\end{align}
Since $|\theta_*|\geq \theta_0>0$, this contradicts condition \textup{(NA)}.
Thus, the claim \eqref{flow:prop:compact_frequency-(8)} follows.

Combining \eqref{flow:prop:compact_frequency-(1)} and
\eqref{flow:prop:compact_frequency-(8)}, we find $c_K>0$ such that
\begin{align}
\|(\cL_\theta-i\omega)u\|_{\cE_\theta}\geq d_{K,\theta}\|u\|_{\cE_\theta},\quad
d_{K,\theta}=c_K\min(1,|\theta|^\nu)<1,
\end{align}
uniformly for $0<|\theta|\leq K$, $\omega\in\R$, and $u\in\cD(\cL_\theta)$.

By Proposition \ref{flow:prop:space}, $\cL_\theta$ generates a strongly continuous contraction semigroup on $\cE_\theta$.
Hence, its resolvent exists for $\Re z>0$ and satisfies
\begin{align}
\|(z-\cL_\theta)^{-1}\|\leq (\Re z)^{-1}.
\end{align}
For $0<s<d_{K,\theta}/2$, we obtain
$\displaystyle \|(s+i\omega-\cL_\theta)^{-1}\|\leq \frac{2}{d_{K,\theta}}$.

Repeating the argument from \eqref{flow:thm:twisted-(3)} to
\eqref{flow:thm:twisted-(6)} in the proof of Theorem \ref{flow:thm:twisted},
with $d_\theta$ replaced by $d_{K,\theta}$,
we conclude that the half-plane $\Re z\geq-d_{K,\theta}/4$
is contained in the resolvent set of $\cL_\theta$, and
\begin{align}\label{flow:prop:compact_frequency-(18)}
\sup_{\Re z\geq-d_{K,\theta}/4}\|(z-\cL_\theta)^{-1}\|
\leq\frac{4}{d_{K,\theta}}.
\end{align}

Finally, repeating the argument from \eqref{flow:thm:twisted-(8)} to
\eqref{flow:thm:twisted-(10)} in the proof of Theorem \ref{flow:thm:twisted},
with $d_\theta$ replaced by $d_{K,\theta}$,
and using \eqref{flow:prop:compact_frequency-(18)}
in place of \eqref{flow:thm:twisted-(6)}, we obtain
\[
\|G_\theta(T)\|_{\cE_\theta}
\leq C_Kd_{K,\theta}^{-1}e^{-Td_{K,\theta}/8}\|F_\theta\|_{\cE_\theta},
\]
where $F_\theta$ and $G_\theta(T)$ are defined
as in the proof of Theorem \ref{flow:thm:twisted}.
Combining this estimate with \eqref{flow:thm:twisted-(7)}
and the embeddings and norm estimates in Proposition \ref{flow:prop:space},
we obtain
\begin{align}
|\Phi_T^{a,b}(\theta)|
=|\mu(aU_\theta(T)b)|
\leq C_{a,b,K}R^4d_{K,\theta}^{-1} e^{-Td_{K,\theta}/8},
\quad T\geq1.
\end{align}
This completes the proof.
\end{proof}

\subsection{The phase equation and resolvent for the time-one map}\label{timeone:sec:resolvent}

In this subsection, we derive the phase equation and resolvent
estimates for the homogeneous time-one map with $H=G$.
The phase equation involves a unit-circle parameter and the
cohomology observables $J_j^{(1)}$ from \S \ref{flow:application},
which satisfy
\[
 u_j(\mathcal T x)/u_j(x)=e^{iJ_j^{(1)}(x)}.
\]

\begin{lemma}[Quantitative phase decomposition for the time-one twist]
\label{timeone:lem:phase}
Fix $0<\beta<1$ and let $m_0=\dim M$.
For $\theta\in\R^d$, recall that
$U_\theta h=e^{i\langle\theta,f\rangle}(h\circ\mathcal T)$,
$R=2+|\theta|$.
Let $\lambda\in\mathbb{S}^1$ and suppose that
$h\in C^\beta(M,\C)$ satisfies
\[
\|h\|_2=1,\quad  \|h\|_{C^\beta}\leq B,\quad  B\geq2.
\]
Set $\epsilon=\|(U_\theta-\lambda)h\|_2$.
For
$\mathfrak P=(\beta,(u_j,\omega_j)_{j=1}^{b_1})$,
there exist constants
$c_{\mathfrak P},C_{\mathfrak P},P_{\mathfrak P}>0$,
independent of $\theta,\lambda,h$, and $B$, such that whenever
$\displaystyle \epsilon\leq c_{\mathfrak P}(RB)^{-P_{\mathfrak P}}$,
we have
\[
\frac12\leq |h|\leq\frac32,
\quad 
|\lambda-1|\leq C_{\mathfrak P}\epsilon.
\]
Moreover, there exist $k\in\Z^{b_1}$ and a continuous real-valued
function $\phi$ on $M$ such that
\[
\frac{h}{|h|}
=u_1^{k_1}\cdots u_{b_1}^{k_{b_1}}e^{i\phi},
\quad 
|k|+\operatorname{osc}\phi
\leq C_{\mathfrak P}B^{1/\beta}.
\]
For every integer $n\geq1$, we have
\[
\bigl\|
S_n\left(\langle\theta,f\rangle
+\langle k,J^{(1)}\rangle\right)
\bigr\|_2
\leq
\operatorname{osc}\phi+C_{\mathfrak P}n\epsilon.
\]
Furthermore, if $\mathcal Q_1(\theta,k)>0$, then
\[
\epsilon
\geq
c_{\mathfrak P}
\frac{\mathcal Q_1(\theta,k)}
{1+B^{1/\beta}+|\theta|+|k|}.
\]
The constants $c_{\mathfrak P}$, $C_{\mathfrak P}$, and
$P_{\mathfrak P}$ depend only on $\mathfrak P$ and are uniform
in $n$, $k$, and $\epsilon$.
\end{lemma}

\begin{proof}
The proof follows that of Lemma
\ref{flow:lem:phase_decomposition}, with time integrals replaced by
sums over integer iterates. We give the required modifications below. 

Put $F=|h|$ and $r=(U_\theta-\lambda)h$.
Then $F\geq0$, $\|F\|_2=1$, $\|F\|_{C^\beta}\leq B$, and $\|r\|_2=\epsilon$.
Since $|\lambda|=1$, by the $\mathcal T$-invariance of $\mu$ and
a telescoping argument, we obtain
\[
\|F\circ\mathcal T^m-F\|_2 \leq m\epsilon,\quad m\geq1.
\]
Repeating the arguments leading to \eqref{flow:lem:phase_decomposition-(1)}
and \eqref{flow:lem:phase_decomposition-(2)}
with integer times in place of continuous times,
we obtain $1/2\leq |h|\leq3/2$, 
provided that $P_{\mathfrak P}$ is sufficiently large and
$c_{\mathfrak P}$ is sufficiently small.
Moreover, since $\|r\|_{C^\beta}\leq C_{\mathfrak P}RB$, 
the same H\"older-ball argument shows that if $\|r\|_\infty\geq1/8$, then
\[
\epsilon=\|r\|_2 \geq c_{\mathfrak P,0}(RB)^{-m_0/(2\beta)}.
\]
Thus, increasing $P_{\mathfrak P}$ and decreasing
$c_{\mathfrak P}$ if necessary,
we may assume that $\|r\|_\infty<1/8$.

Put $v=h/|h|$. The degree and lift argument in Lemma
\ref{flow:lem:phase_decomposition} uses only connectedness of $M$,
$|h|\geq1/2$, the bound $\|h\|_{C^\beta}\leq B$, and the fixed
circle maps $u_j$. These hypotheses hold here with the same $\beta$
and $B$, so it gives
\[
v=u_1^{k_1}\cdots u_{b_1}^{k_{b_1}}e^{i\phi}, \quad
|k|+\operatorname{osc}\phi\leq C_{\mathfrak P}B^{1/\beta}.
\]
Thus, by the phase decomposition of $h$, we have 
\begin{align}
\frac{h\circ\mathcal T}{h}
=\frac{|h\circ\mathcal T|}{|h|}\prod_{j=1}^{b_1}
\left(\frac{u_j\circ\mathcal T}{u_j}\right)^{k_j}
e^{i(\phi\circ\mathcal T-\phi)}
=\frac{|h\circ\mathcal T|}{|h|}e^{i(\langle k,J^{(1)}\rangle
+\phi\circ\mathcal T-\phi)}.
\end{align}
Writing $\lambda=e^{i\omega}$ for some $\omega\in\R$, we obtain
\begin{align}
1+\frac{r}{\lambda h}
=\frac{U_\theta h}{\lambda h}
=\frac{e^{i\langle\theta,f\rangle}(h\circ\mathcal T)}{\lambda h}
=\frac{|h\circ\mathcal T|}{|h|}e^{i(\langle\theta,f\rangle
+\langle k,J^{(1)}\rangle+\phi\circ\mathcal T-\phi-\omega)}.
\end{align}
Since $|h|\geq1/2$, $|\lambda|=1$, and
$\|r\|_\infty<1/8$, we have
\[
\left|\frac{r}{\lambda h}\right| \leq 2|r|<\frac14.
\]
Setting $\displaystyle q:=\Im\left(
\log\left(1+\frac{r}{\lambda h}\right)\right)$, 
using the principal logarithm, which is well defined since $|r/(\lambda h)|<1/4$,
we obtain
\begin{align}\label{timeone:lem:phase-(1)}
q\equiv \langle\theta,f\rangle+\langle k,J^{(1)}\rangle
+\phi\circ\mathcal T-\phi-\omega \pmod{2\pi}.
\end{align}
Moreover, by the power series representation
of the logarithm, we have
\begin{align}
|q|&\leq \left|\log\left(1+\frac{r}{\lambda h}\right)\right|
\leq \frac{|r/(\lambda h)|}{1-|r/(\lambda h)|}
\leq \frac{8}{3}|r|.
\end{align}
In particular, $\|q\|_2\leq C_{\mathfrak P}\|r\|_2
= C_{\mathfrak P}\epsilon$.

Since all terms in \eqref{timeone:lem:phase-(1)} 
are continuous and $M$ is connected, there exists $\ell\in\Z$ such that 
\begin{align}
q=\langle\theta,f\rangle+\langle k,J^{(1)}\rangle
+\phi\circ\mathcal T-\phi-\omega-2\pi\ell.
\label{timeone:lem:phase-(2)}
\end{align}
Using $\mu(f)=0$, $\mu(J^{(1)})=0$ and the
$\mathcal T$-invariance of $\mu$, 
taking the integral with respect to $\mu$ gives $\mu(q)=-\omega-2\pi\ell$. 
Consequently, we obtain
\[
|\lambda-1|=|e^{i\omega}-1|=|e^{-i\mu(q)}-1|
\leq|\mu(q)|\leq\|q\|_2\leq C_{\mathfrak P}\epsilon.
\]

Setting $F_{\theta,k}:=\langle\theta,f\rangle+\langle k,J^{(1)}\rangle$,
which is smooth, real-valued, and centered,
by \eqref{timeone:lem:phase-(2)}, we have
\[
F_{\theta,k}+\phi\circ\mathcal T-\phi=q-\mu(q).
\]
Summing this identity along the orbit, instead of
integrating as in the continuous-time case, yields
\[
S_nF_{\theta,k}=S_n(q-\mu(q))-(\phi\circ\mathcal T^n-\phi).
\]
Thus, we obtain
\begin{align}\label{timeone:lem:phase-(3)}
\|S_nF_{\theta,k}\|_2
\leq n\|q-\mu(q)\|_2 +\operatorname{osc}\phi
\leq\operatorname{osc}\phi+C_{\mathfrak P}n\epsilon.
\end{align}

Finally, replacing the correlation integrals in
the proof of Lemma \ref{flow:lem:closedforms}
by sums over integer times, we obtain
\[
\left|\|S_nF_{\theta,k}\|_2^2-n\mathcal Q_1(\theta,k)\right|
\leq C_{\mathfrak P}(|\theta|+|k|)^2.
\]
In particular,
$\mathcal Q_1(\theta,k)\leq C_{\mathfrak P}(|\theta|+|k|)^2$.

Suppose that $\mathcal Q_1(\theta,k)>0$ and set
$D:=1+B^{1/\beta}+|\theta|+|k|$. Recall that
\[
\operatorname{osc}\phi\leq C_{\mathfrak P}B^{1/\beta}
\leq C_{\mathfrak P}D,
\quad
|\theta|+|k|\leq D.
\]
As in the final part of the proof of
Lemma \ref{flow:lem:phase_decomposition},
choose a sufficiently large constant $A_{\mathfrak P}>0$
such that
$A_{\mathfrak P}-C_{\mathfrak P}
\geq(C_{\mathfrak P}+1)^2$, and put
$\displaystyle
n=\left\lceil
\frac{A_{\mathfrak P}D^2}{\mathcal Q_1(\theta,k)}
\right\rceil$.
By the definition of $n$ and the preceding variance estimate, we obtain
\begin{align}
\|S_nF_{\theta,k}\|_2^2
\geq n\mathcal Q_1(\theta,k)
-C_{\mathfrak P}(|\theta|+|k|)^2
\geq A_{\mathfrak P}D^2-C_{\mathfrak P}D^2
\geq(C_{\mathfrak P}+1)^2D^2.
\end{align}
Taking square roots and using
$\operatorname{osc}\phi\leq C_{\mathfrak P}D$, we obtain
\[
\|S_nF_{\theta,k}\|_2
\geq(C_{\mathfrak P}+1)D
\geq\operatorname{osc}\phi+D.
\]
On the other hand, since
$\mathcal Q_1(\theta,k)
\leq C_{\mathfrak P}(|\theta|+|k|)^2
\leq C_{\mathfrak P}D^2$, we have
\begin{align}
n=\left\lceil\frac{A_{\mathfrak P}D^2}{\mathcal Q_1(\theta,k)}\right\rceil 
\leq \frac{A_{\mathfrak P}D^2}{\mathcal Q_1(\theta,k)}+1
\leq \frac{(A_{\mathfrak P}+C_{\mathfrak P})D^2}{\mathcal Q_1(\theta,k)}.
\end{align}
Combining the lower bound for $\|S_nF_{\theta,k}\|_2$ with
\eqref{timeone:lem:phase-(3)}, we obtain
\begin{align}
\operatorname{osc}\phi+D
\leq\|S_nF_{\theta,k}\|_2
\leq\operatorname{osc}\phi+C_{\mathfrak P}n\epsilon
\leq\operatorname{osc}\phi+
\frac{C_{\mathfrak P}(A_{\mathfrak P}+C_{\mathfrak P})D^2}
{\mathcal Q_1(\theta,k)}\epsilon.
\end{align}
Consequently,
\[
D\leq
\frac{C_{\mathfrak P}(A_{\mathfrak P}+C_{\mathfrak P})D^2}
{\mathcal Q_1(\theta,k)}\epsilon.
\]
Since $D>0$ and $\mathcal Q_1(\theta,k)>0$, we conclude that
\[
\epsilon
\geq \frac{1}{C_{\mathfrak P}(A_{\mathfrak P}+C_{\mathfrak P})}
\frac{\mathcal Q_1(\theta,k)}{D}
\geq c_{\mathfrak P}\frac{\mathcal Q_1(\theta,k)}
{1+B^{1/\beta}+|\theta|+|k|},
\]
after decreasing $c_{\mathfrak P}$ if necessary. This completes the proof.
\end{proof}

An exact continuous circle-valued eigenfunction has the same topological
decomposition. Its lifted equation is the preceding real
difference equation with $q=0$, by connectedness and centering.
Thus, it has $\lambda=1$ and $\mathcal Q_1(\theta,k)=0$.
In particular \textup{(D$_1$)} implies \textup{(NA$_1$)}.

\begin{proposition}[Twisted estimates for the time-one map]
\label{timeone:prop:twisted}
Assume that $\Sigma $ is positive definite.
Let $\eta>0$ be the exponent in
Proposition \ref{timeone:prop:regularization}
and set $\nu=2/\eta$.

\begin{itemize}
\item[(i)] Under \textup{(D$_1$)},
there exist $c_{c_{D_1},\tau}>0$ and $A_{c_{D_1},\tau}>0$,
where $c_{D_1},\tau$ are the constants in \textup{(D$_1$)}, such that,
for every $\theta\in\R^d\setminus\{\mathbf{0}\}$, the quantity
\[
d_\theta=c_{c_{D_1},\tau}(2+|\theta|)^{-A_{c_{D_1},\tau}}\min(1,|\theta|^\nu)
\]
satisfies $0<d_\theta<1$,
and for every $\lambda\in\mathbb S^1$ and $u\in\cE_\theta$,
\begin{align}\label{timeone:eq:lowerres}
\|(U_\theta-\lambda)u\|_{\cE_\theta}\geq d_\theta\|u\|_{\cE_\theta}.
\end{align}

\item[(ii)] Under \textup{(NA$_1$)}, for each
fixed $K\geq 1$, there exists a constant $c_K>0$
such that, for every $0<|\theta|\leq K$,
the quantity
\[
d_{K,\theta}=c_K\min(1,|\theta|^\nu)
\]
satisfies $0<d_{K,\theta}<1$, and for every $\lambda\in\mathbb S^1$ and
$u\in\cE_\theta$,
\[
\|(U_\theta-\lambda)u\|_{\cE_\theta}
\geq d_{K,\theta}\|u\|_{\cE_\theta}.
\]
\end{itemize}

In either case, writing $d$ for $d_\theta$ or $d_{K,\theta}$
as appropriate, for every $a,b\in C^\infty(M,\C)$
one may take $C_{a,b}=C\|a\|_{H^\rho}\|b\|_{H^1}$, with $C$
independent of $K$ and of the constants in \textup{(D$_1$)}, such that
\begin{align}\label{timeone:eq:twisted}
|\Phi_n^{a,b}(\theta)|
\leq C_{a,b}(2+|\theta|)^2
d^{-1}e^{-nd/16}
\end{align}
for all $n\geq 1$ and all $\theta$ in the
corresponding frequency range.
\end{proposition}

\begin{proof}
Write $R=2+|\theta|$. It suffices to consider
$u\in\cE_\theta$ with $\|u\|_{\cE_\theta}=1$.
Set $\delta=\|(U_\theta-\lambda)u\|_{\cE_\theta}$.

By Proposition \ref{timeone:prop:regularization},
there exist constants $c,C,p>0$ such that whenever
$\delta\leq cR^{-6}$, there exists
$h\in C^\beta(M,\C)$ satisfying
\begin{align}\label{timeone:prop:twisted-(1)}
\|h\|_2=1,\quad
\|h\|_{C^\beta}\leq CR^p,\quad
\epsilon:=\|(U_\theta-\lambda)h\|_2\leq CR^p\delta^\eta.
\end{align}
Let $P_{\mathfrak P}$ be the exponent in Lemma \ref{timeone:lem:phase}.
Taking $B=C_0R^p$ with $C_0$ sufficiently large, we fix
\[
A_0\geq\max\left\{6,\frac{p+(p+1)P_{\mathfrak P}}{\eta}\right\}
\]
and choose $c_0>0$ sufficiently small.
If $\delta>c_0R^{-A_0}$, then,
since $R\geq 2$ and $\min(1,|\theta|^\nu)\leq 1$, for any $A_{c_{D_1},\tau}\geq A_0$, we have
\begin{align}
\delta > c_0R^{-A_0} \geq c_0R^{-A_{c_{D_1},\tau}}\min(1,|\theta|^\nu),
\end{align}
which gives \eqref{timeone:eq:lowerres}.
We therefore assume that $\delta\leq c_0R^{-A_0}$,
which lets us apply both Proposition \ref{timeone:prop:regularization}
and Lemma \ref{timeone:lem:phase}.

By Lemma \ref{timeone:lem:phase},
there exists $k\in\Z^{b_1}$ satisfying $|k|\leq CB^{1/\beta}$.
Combining the last assertion of that lemma with \textup{(D$_1$)}, we obtain
\[
\epsilon
\geq c\frac{\mathcal Q_1(\theta,k)}{1+B^{1/\beta}+|\theta|+|k|}
\geq \frac{c_{c_{D_1},\tau}\min(1,|\theta|^2)}{(1+B^{1/\beta}+|\theta|+|k|)^{\tau+1}}.
\]
Since $B=C_0R^p$ and $|k|\leq CR^{p/\beta}$,
setting $\alpha=\max\{1,p/\beta\}$ gives
\[
\epsilon\geq c_{c_{D_1},\tau}R^{-\alpha(\tau+1)}\min(1,|\theta|^2).
\]
Combining this estimate with \eqref{timeone:prop:twisted-(1)}, we obtain
\[
\delta\geq c_{c_{D_1},\tau}R^{-\frac{p+\alpha(\tau+1)}{\eta}}\min(1,|\theta|^{2/\eta}).
\]
Thus, setting $\nu=2/\eta$ and choosing
$\displaystyle A_{c_{D_1},\tau}\geq\max\left\{A_0,\frac{p+\alpha(\tau+1)}{\eta}\right\}$,
we obtain, in both cases,
\[
\delta=\|(U_\theta-\lambda)u\|_{\cE_\theta}
\geq c_{c_{D_1},\tau}R^{-A_{c_{D_1},\tau}}\min(1,|\theta|^\nu)\geq d_\theta,\quad
d_\theta=c_{c_{D_1},\tau}(2+|\theta|)^{-A_{c_{D_1},\tau}}\min(1,|\theta|^\nu).
\]
For nonzero $u\in\cE_\theta$, apply this estimate to
$u/\|u\|_{\cE_\theta}$. Thus, for every $\lambda\in\mathbb S^1$,
and $\theta\in\R^d\setminus\{\mathbf{0}\}$, 
\[
\|(U_\theta-\lambda)u\|_{\cE_\theta}
\geq d_\theta\|u\|_{\cE_\theta},
\]
which also holds for $u=0$. 
Decreasing $c_{c_{D_1},\tau}$ if necessary, we may also assume that $0<d_\theta<1$,
which proves the desired lower bound under \textup{(D$_1$)}.

We next turn to establishing the result under \textup{(NA$_1$)}.

As in the proof of Proposition \ref{flow:prop:compact_frequency},
we first consider the case $0<|\theta|\leq1$.
Since $R\leq3$, if $\delta\leq c_0 3^{-A_0}$,
then $\delta\leq c_0R^{-A_0}$.
Consequently, Proposition \ref{timeone:prop:regularization}
and Lemma \ref{timeone:lem:phase} give
\[
\|h\|_2=1,\quad
\|h\|_{C^\beta}\leq B_0,\quad
\epsilon\leq C\delta^\eta,\quad
|\lambda-1|\leq C\epsilon,
\]
where $B_0$ and $C$ are independent of $\theta$ and $\lambda$.
By the definition of $U_\theta$, we have
\begin{align}
\|h\circ\mathcal T-U_\theta h\|_2
=\|(1-e^{i\langle\theta,f\rangle}) (h\circ\mathcal T)\|_2
\leq |\theta|\|f\|_\infty\|h\circ\mathcal T\|_2
=|\theta|\|f\|_\infty.
\end{align}
Combining this estimate with $\|h\|_2=1$,
$\|(U_\theta-\lambda)h\|_2=\epsilon$,
and $|\lambda-1|\leq C\epsilon$, we obtain
\begin{align}
\|h\circ\mathcal T-h\|_2
\leq \|h\circ\mathcal T-U_\theta h\|_2
+\|(U_\theta-\lambda)h\|_2+|\lambda-1|\|h\|_2
\leq C(|\theta|+\epsilon).
\end{align}
Consequently, for any $m\geq 1$, we have
\[
\|h\circ\mathcal T^m-h\|_2 \leq Cm(|\theta|+\epsilon).
\]
Since $\mathcal T^m=g_m$ and $\|h\|_{C^\beta}\leq B_0$, 
we apply Corollary \ref{flow:cor:holder-mixing}
 with $A=h$, $B=\overline h$, and $t=m$.
Combining this with the preceding estimate, as in
\eqref{flow:prop:compact_frequency-(5)}, gives
\[
\|h-\mu(h)\|_2^2 \leq Cm(|\theta|+\epsilon)+Ce^{-\kappa m}.
\]
Since $\epsilon\leq C\delta^\eta$,
we first choose $m$ sufficiently large and
then fix constants $\theta_0\in(0,1)$ and
$0<\delta_0\leq c_0 3^{-A_0}$ sufficiently small such that,
whenever $0<|\theta|\leq\theta_0$ and $\delta\leq\delta_0$,
the same H\"older-ball argument yields,
as in \eqref{flow:prop:compact_frequency-(6)},
\[
\|h-\mu(h)\|_\infty<\frac{1}{4},\quad |\mu(h)|>\frac{3}{4}.
\]
Consequently, $h/|h|$ is null-homotopic, and hence
$k=\mathbf{0}$ in Lemma \ref{timeone:lem:phase}.
Positive definiteness of $\Sigma $ and that lemma now give
\[
\epsilon\geq c\frac{\mathcal Q_1(\theta,\mathbf{0})}
{1+B_0^{1/\beta}+|\theta|}
=c\frac{\theta^{\mathsf T}\Sigma \theta}
{1+B_0^{1/\beta}+|\theta|}\geq c'|\theta|^2.
\]
Together with $\epsilon\leq C\delta^\eta$, this proves
$\delta\geq c|\theta|^{2/\eta}$ when $\delta\leq\delta_0$.

If $\delta>\delta_0$, then, since $|\theta|\leq\theta_0<1$
and $\nu=2/\eta>0$, we have
$\delta>\delta_0\geq\delta_0|\theta|^\nu$.
Thus, by setting $c_1=\min\{c,\delta_0\}$, we obtain,
in both cases,
\begin{align}\label{timeone:prop:twisted-(2)}
\delta=\|(U_\theta-\lambda)u\|_{\cE_\theta}
\geq c_1|\theta|^\nu\|u\|_{\cE_\theta}
\end{align}
for every $0<|\theta|\leq\theta_0$, $\lambda\in\mathbb S^1$,
and $u\in\cE_\theta$ with $\|u\|_{\cE_\theta}=1$.

As in the proof of Proposition \ref{flow:prop:compact_frequency},
we now consider the remaining frequency range $\theta_0\leq|\theta|\leq K$.

Suppose, by contradiction, that the desired uniform lower bound fails
on this compact annulus.
Then there exist sequences $\theta_j\in\R^d$,
$\lambda_j\in\mathbb S^1$, and $u_j\in\cE_{\theta_j}$ such that
\[
\theta_0\leq|\theta_j|\leq K,\quad
\|u_j\|_{\cE_{\theta_j}}=1,\quad
\delta_j:=\|(U_{\theta_j}-\lambda_j)u_j\|_{\cE_{\theta_j}} \to 0.
\]
Since $R_j:=2+|\theta_j|\leq2+K$, for all sufficiently large $j$, we have
\[
\delta_j\leq c_0(2+K)^{-A_0}\leq c_0R_j^{-A_0}.
\]
Consequently, Proposition \ref{timeone:prop:regularization}
and Lemma \ref{timeone:lem:phase} are applicable.
By \eqref{timeone:prop:twisted-(1)},
there exist functions $h_j\in C^\beta(M,\C)$ satisfying
\[
\|h_j\|_2=1,\quad
\|h_j\|_{C^\beta}\leq B_K,\quad
\epsilon_j:=\|(U_{\theta_j}-\lambda_j)h_j\|_2 \leq C_K\delta_j^\eta\to 0,
\]
where $B_K$ and $C_K$ are independent of $j$.
Moreover, Lemma \ref{timeone:lem:phase} gives
$|\lambda_j-1|\leq C_K\epsilon_j\to 0$.
By the Arzel\`a--Ascoli theorem and
the compactness of the frequency annulus,
passing to a subsequence, we assume that
\[
h_j\to h_* \text{ uniformly on } M,\quad \theta_j\to\theta_*,
\]
where $\|h_*\|_2=1$ and $\theta_0\leq|\theta_*|\leq K$.
By the definition of $U_\theta$, the uniform convergence of $h_j$,
and the convergence $\theta_j\to\theta_*$, we have
\[
U_{\theta_j}h_j\to U_{\theta_*}h_* \quad\text{uniformly on }M.
\]
Since $\lambda_j\to1$ and $\epsilon_j\to 0$,
passing to the limit in the residual equation gives
\[
U_{\theta_*}h_*=h_* \quad\text{in }L^2(M,\mu).
\]
By continuity, this identity holds everywhere on $M$.
Taking absolute values, we obtain
\[
|h_*|\circ\mathcal T=|h_*|.
\]
Since $\mathcal T$ is ergodic and $\|h_*\|_2=1$,
we have $|h_*|=1$ almost everywhere, and hence everywhere by continuity.
This contradicts \textup{(NA$_1$)}, since $\theta_*\neq\mathbf{0}$.
Consequently, there exists a constant $\delta_K>0$ such that
\begin{align}
\|(U_\theta-\lambda)u\|_{\cE_\theta} \geq\delta_K\|u\|_{\cE_\theta}
\end{align}
for every $\theta_0\leq|\theta|\leq K$,
$\lambda\in\mathbb S^1$, and $u\in\cE_\theta$.
Combining this with \eqref{timeone:prop:twisted-(2)},
and setting $c_K=\min\{c_1,\delta_K,1/2\}$, we obtain
\[
\|(U_\theta-\lambda)u\|_{\cE_\theta}
\geq d_{K,\theta}\|u\|_{\cE_\theta},\quad
d_{K,\theta}=c_K\min(1,|\theta|^\nu),
\]
for every $0<|\theta|\leq K$, $\lambda\in\mathbb S^1$,
and $u\in\cE_\theta$.
This proves the desired lower bound under \textup{(NA$_1$)}.

Finally, we turn to the estimate for $\Phi_n^{a,b}(\theta)$.
Apply the resolvent argument of Proposition \ref{nil:prop:twisted}
to the present $U_\theta$ and $\cE_\theta$: it uses only contraction
and the lower bound $\|(U_\theta-\lambda)u\|\geq d\|u\|$ for every
$|\lambda|=1$, both proved above. 
With $d=d_\theta$ or $d=d_{K,\theta}$, we obtain 
\[
\|U_\theta^n\|_{\cE_\theta\to\cE_\theta} \leq 4d^{-1}e^{-nd/16}.
\]
Combining this with the test function estimates
at the start of \S \ref{timeone:sec:spaces}, we obtain
\begin{align}
|\Phi_n^{a,b}(\theta)|
=|\mu(aU_\theta^n b)|
\leq C_aR^\rho \|U_\theta^n\|_{\cE_\theta\to\cE_\theta}\|b\|_{\cE_\theta}
\leq C_{a,b}R^{1+\rho}d^{-1}e^{-nd/16}
\leq C_{a,b}R^2d^{-1}e^{-nd/16}.
\end{align}
This completes the proof.
\end{proof}

\subsection{The case $H\neq G$} \label{ea:sec:proper}

In this subsection, we prove twisted correlation estimates when
the connected subgroup $H$ generated by $N^s$ and $N^u$
is proper in $G$.
We first treat the time-one map $\mathcal T=g_1$ and then
deduce the corresponding flow estimates at arbitrary real times.
Throughout, $f\in C^\infty(M,\R^d)$ is centered and has
positive definite asymptotic covariance $\Sigma$.
We use the discrete holonomy phases $B^\sigma$ and the unitary
operators $U_\theta,V_\theta^\sigma$ defined in \S \ref{timeone:sec:spaces}.

Let $P$ be the connected normal subgroup defined in \S \ref{sec:algebraic-notation}.
Recall that
\[
G=HP,\quad [H,P]=\{e\},\quad
\g=\mathfrak h\oplus\mathfrak p,
\]
where $\mathfrak h=\Lie(H)$ and $\mathfrak p=\Lie(P)$.
Since the hyperbolic part of $H_0$ is nonzero and
$H\ne G$, both $H$ and $P$ contain a noncompact simple
factor of $G$.
By the strong spectral gap of the right regular
representation of $G$ on $L_0^2(M)$, used in the proof of
Lemma \ref{flow:lem:directional}, its restrictions
to $H$ and $P$ have spectral gaps.
In particular, the actions of $H$ and $P$ on $(M,\mu)$
are ergodic.

First fix the geometric charts and identity neighborhoods
$U_s,U_u$ specified in Step 1 of the proof of
Proposition \ref{ea:prop:twist}, independently of the kernels.
For each $\sigma=s,u$, choose a nonnegative function
$\zeta_\sigma\in C_c^\infty(N^\sigma)$ with support
sufficiently small that
\[
(\operatorname{supp}\zeta_\sigma)^{-1}
\operatorname{supp}\zeta_\sigma\subset U_\sigma,
\]
and such that 
\[
\int_{N^\sigma}\zeta_\sigma(n)\,\rd n=1.
\]
Define
\[
k_\sigma=\check\zeta_\sigma*\zeta_\sigma,
\quad
\check\zeta_\sigma(n)=\zeta_\sigma(n^{-1}).
\]
Since $N^\sigma$ is unimodular, $k_\sigma$ is a
nonnegative smooth compactly supported probability density.
Moreover,
\[
k_\sigma(e)
=\int_{N^\sigma}\zeta_\sigma(n)^2\,\rd n>0.
\]
Thus, $k_\sigma$ is bounded below by a positive constant
on a sufficiently small neighborhood of the identity.

For every $\theta\in\R^d$, define
\[
A_{\sigma,\theta}
=\int_{N^\sigma}k_\sigma(n)V^\sigma_\theta(n)\,\rd n,
\quad
K_\theta=A_{u,\theta}A_{s,\theta}.
\]
By the unitarity of $V^\sigma_\theta(n)$ and the
normalization of $k_\sigma$, we have
$\norm{A_{\sigma,\theta}}_{L^2\to L^2}\leq1$. 
Moreover, by the representation property of
$V^\sigma_\theta$ and the unimodularity of $N^\sigma$,
we have
\begin{align*}
A_{\sigma,\theta}
&=\int_{N^\sigma}\int_{N^\sigma}
\check\zeta_\sigma(m)\zeta_\sigma(m^{-1}n)
V^\sigma_\theta(n)\,\rd m\,\rd n\\
&=\int_{N^\sigma}\int_{N^\sigma}\check\zeta_\sigma(m)
\zeta_\sigma(h)V^\sigma_\theta(mh)\,\rd h\,\rd m\\
&=\left(\int_{N^\sigma}\zeta_\sigma(m)
V^\sigma_\theta(m)\,\rd m\right)^*
\left(\int_{N^\sigma}\zeta_\sigma(h)
V^\sigma_\theta(h)\,\rd h\right).
\end{align*}
Thus, $A_{\sigma,\theta}$ is self-adjoint with $0\leq A_{\sigma,\theta}\leq I$,
and $K_\theta$ is a contraction on $L^2(M)$.

\begin{lemma}[Contraction of the horospherical averages]
\label{ea:lem:gap}
Let $G,\Gamma,a_t$ satisfy the assumptions of
\S \ref{flow:application} with $H\ne G$, and let
$f\in C^\infty(M,\R^d)$ be centered with $\Sigma >0$.
For the kernels $k_s$ and $k_u$ chosen above, there exists
$c_{k_s,k_u}>0$ such that
\[
\norm{K_\theta}_{2\to2}
\leq
1-c_{k_s,k_u}\min\{1,|\theta|^2\}
\quad \text{for every }\theta\in\R^d.
\]
\end{lemma}

\begin{proof}
Let
\[
\mathcal W
=\bigoplus_{\sigma=s,u}
L^2(M\times N^\sigma,\rd\mu(x)\,k_\sigma(n)\,\rd n),
\]
equipped with the norm
\[
\norm{F}_{\mathcal W}^2
:=\sum_{\sigma=s,u}\int_{N^\sigma}\int_M
|F_\sigma(x,n)|^2\,\rd\mu(x)\,k_\sigma(n)\,\rd n,
\]
where $F=(F_\sigma)_{\sigma=s,u}\in\mathcal W$.
Define the bounded linear operator
$D\colon L^2(M)\to\mathcal W$ by
\[
(Dv)_\sigma(x,n)=v(xn)-v(x).
\]
It vanishes on constants, commutes with complex conjugation, and satisfies
$\|Dv\|_{\mathcal W}\leq2\sqrt2\|v\|_2$ by invariance of $\mu$.

\smallskip\noindent
{\bf Step 1: Closed range of the stable and unstable difference operator.} 
We first prove that there exists $C_{k_s,k_u}>0$ such that
\begin{align}\label{ea:eq:poincare}
\norm{v-\mu(v)}_2
\leq C_{k_s,k_u}\norm{Dv}_{\mathcal W}
\end{align}
for every $v\in L^2(M)$.

For each $\sigma=s,u$, choose relatively compact
open neighborhoods $U_\sigma,W_\sigma$ of the identity
in $N^\sigma$ such that $U_\sigma$ is symmetric and
$k_\sigma$ is bounded below by a positive constant on
$W_\sigma\cup U_\sigma W_\sigma$.
For every $n_0\in U_\sigma$ and $n\in W_\sigma$,
by the triangle inequality and the invariance of $\mu$
under right translations, we have
\begin{align*}
\norm{v(\cdot n_0)-v}_2
&\leq\norm{v(\cdot n_0)-v(\cdot n_0n)}_2
+\norm{v(\cdot n_0n)-v}_2\\
&=\norm{v(\cdot n)-v}_2
+\norm{v(\cdot n_0n)-v}_2.
\end{align*}
Squaring, integrating over $W_\sigma$, and using left invariance of Haar
measure gives
\begin{align*}
\operatorname{vol}(W_\sigma)
\norm{v(\cdot n_0)-v}_2^2
&\leq 2\int_{W_\sigma}\norm{v(\cdot n)-v}_2^2\,\rd n
+2\int_{n_0W_\sigma}\norm{v(\cdot n)-v}_2^2\,\rd n\\
&\leq C_{k_s,k_u}\int_{N^\sigma}
k_\sigma(n)\norm{v(\cdot n)-v}_2^2\,\rd n\\
&\leq C_{k_s,k_u}\norm{Dv}_{\mathcal W}^2,
\end{align*}
where we used the positive lower bound for $k_\sigma$ on
$W_\sigma\cup U_\sigma W_\sigma$.
Consequently,
\begin{align}\label{ea:eq:local-displacement}
\sup_{n\in U_\sigma}\norm{v(\cdot n)-v}_2
\leq C_{k_s,k_u}\norm{Dv}_{\mathcal W}.
\end{align}

By the spectral gap of the right regular representation
of $H$ on $L_0^2(M)$, there exist a compact subset
$Q\subset H$ and $\varepsilon>0$ such that
\begin{align}\label{ea:eq:H-spectral-gap}
\varepsilon\norm{v-\mu(v)}_2
\leq\sup_{h\in Q}\norm{v(\cdot h)-v}_2
\end{align}
for every $v\in L^2(M)$.

Since $N^s$ and $N^u$ are connected, they are generated by
$U_s$ and $U_u$, respectively.
Since $\mathfrak h=\Lie\langle\ns,\nuu\rangle$, we have
\[
\mathfrak h
=\operatorname{span}\{\Ad(w)Y:
Y\in\ns\cup\nuu,\
w\text{ is a finite product of elements of }U_s\cup U_u\}.
\]
Indeed, the linear span on the right-hand side contains
$\ns$ and $\nuu$ and is invariant under $\Ad(n)$ for every
$n\in N^s\cup N^u$.
Differentiating this invariance along the one-parameter
subgroups generated by elements of $\ns$ and $\nuu$,
we see that it contains the Lie algebra generated by
$\ns$ and $\nuu$.
The reverse inclusion follows from the fact that
$N^s,N^u\subset H$.

Choose a basis $\{\Ad(w_i)Y_i\}_{i=1}^{\dim H}$ of
$\mathfrak h$ from these vectors.
Consider the map
\[
(t_1,\ldots,t_{\dim H})
\mapsto\prod_{i=1}^{\dim H}w_i\exp(t_iY_i)w_i^{-1}.
\]
Its differential at the origin sends the standard basis to
the chosen basis of $\mathfrak h$, so it is an isomorphism.
Moreover, for sufficiently small $t_i$, each
$\exp(t_iY_i)$ belongs to $U_s\cup U_u$.
Since the words $w_i$ are fixed and $U_s,U_u$ are symmetric,
by the inverse function theorem, there exists an integer
$\ell_0\geq1$ such that $(U_s\cup U_u)^{\ell_0}$
contains an open symmetric neighborhood $U_H$
of the identity in $H$.

Since $H$ is connected, we have
\[
H=\bigcup_{\ell\geq1}U_H^\ell.
\]
Since $Q$ is compact and the sets $U_H^\ell$ form an
increasing open cover of $H$, there exists an integer
$\ell_Q\geq1$ such that
\[
Q\subseteq(U_s\cup U_u)^{\ell_Q}.
\]
Consequently, for every $h\in Q$, we can write
$h=n_1\cdots n_{\ell_Q}$ with $n_i\in U_s\cup U_u$.
By the invariance of $\mu$ under right translations
and \eqref{ea:eq:local-displacement}, we obtain
\begin{align*}
\norm{v(\cdot h)-v}_2
&\leq\sum_{i=1}^{\ell_Q}\norm{v(\cdot n_i)-v}_2\\
&\leq C_{k_s,k_u}\ell_Q\norm{Dv}_{\mathcal W}.
\end{align*}
Taking the supremum over $h\in Q$ and applying
\eqref{ea:eq:H-spectral-gap}, we obtain \eqref{ea:eq:poincare}.
In particular, $\mathcal C:=D(L_0^2(M))$
is a closed complex linear subspace of $\mathcal W$.
Indeed, suppose that $(DF_j)_{j\geq1}$ converges in
$\mathcal W$, where $F_j\in L_0^2(M)$.
By \eqref{ea:eq:poincare}, we have
\[
\norm{F_j-F_k}_2
\leq C_{k_s,k_u}\norm{DF_j-DF_k}_{\mathcal W}.
\]
Thus, $(F_j)_{j\geq1}$ is a Cauchy sequence in $L_0^2(M)$
and converges to some $F\in L_0^2(M)$.
Since $D$ is bounded, we have $DF_j\to DF$ in $\mathcal W$.
This proves that $\mathcal C$ is closed.

\smallskip\noindent
{\bf Step 2: Approximate invariance under twisted translations.}
For every $v\in L^2(M)$ with $\norm{v}_2=1$, define
\[
e(v,\theta):=1-\norm{K_\theta v}_2^2.
\]
Then $0\leq e(v,\theta)\leq1$, and multiplying $v$ by a constant
of modulus one leaves $e(v,\theta)$ unchanged.
We next prove that
\begin{align}\label{ea:eq:energy}
\sum_{\sigma=s,u}\int_{N^\sigma}k_\sigma(n)
\norm{V^\sigma_\theta(n)v-v}_2^2\,\rd n
\leq10e(v,\theta).
\end{align}
Since $0\leq A_{\sigma,\theta}\leq I$, we have
\begin{align*}
e(v,\theta)
&=\langle(I-A_{s,\theta}^2)v,v\rangle_{L^2}
+\langle(I-A_{u,\theta}^2)A_{s,\theta}v,
A_{s,\theta}v\rangle_{L^2}.
\end{align*}
Both terms are nonnegative. 
Since $0\leq A_{\sigma,\theta}\leq I$, by the spectral
theorem, we have
\[
0\leq (I-A_{\sigma,\theta})^2
\leq I-A_{\sigma,\theta}\leq I-A_{\sigma,\theta}^2. 
\]
Therefore, we obtain 
\begin{align*}
\langle(I-A_{s,\theta})v,v\rangle&\leq e(v,\theta),\quad 
\|(I-A_{s,\theta})v\|_2&\leq\sqrt{e(v,\theta)},\quad
\|(I-A_{u,\theta})^{1/2}A_{s,\theta}v\|_2
\leq\sqrt{e(v,\theta)}.
\end{align*}
Since $\|(I-A_{u,\theta})^{1/2}\|\leq1$, it follows that
\begin{align*}
\norm{(I-A_{u,\theta})^{1/2}v}_2
\leq\norm{(I-A_{u,\theta})^{1/2}A_{s,\theta}v}_2
+\norm{(I-A_{s,\theta})v}_2
\leq2\sqrt{e(v,\theta)}.
\end{align*}
By the definition of $A_{\sigma,\theta}$, the unitarity of
$V^\sigma_\theta(n)$, and the normalization of $k_\sigma$,
we have 
\[
\int_{N^\sigma}k_\sigma(n)
\norm{V^\sigma_\theta(n)v-v}_2^2\,\rd n
=2-2\operatorname{Re}
\langle A_{\sigma,\theta}v,v\rangle_{L^2}
=2\langle(I-A_{\sigma,\theta})v,v\rangle_{L^2},
\]
where the last equality follows from the self-adjointness
of $A_{\sigma,\theta}$. 
 Hence, the stable integral is at most
$2e(v,\theta)$, while the unstable integral is at most
$8e(v,\theta)$. Summing these two estimates proves
\eqref{ea:eq:energy}.

\smallskip\noindent
{\bf Step 3: Nonexistence of an $L^2$ transfer function for the holonomy.}
For every unit vector $d_0\in\R^d$, define
$b=(b_\sigma)_{\sigma=s,u}\in\mathcal W$ by
\[
b_\sigma(x,n)=\langle d_0,B^\sigma(x,n)\rangle.
\]
These functions are real, continuous and bounded on
$M\times\operatorname{supp}k_\sigma$.
For every fixed $n$ they have zero $\mu$-mean: each summand of
$B^\sigma(\cdot,n)$ has mean zero by Haar invariance, and the
defining series converges uniformly.
We claim that
\begin{align}\label{ea:eq:non-coboundary}
b\notin\mathcal C.
\end{align}
Suppose, on the contrary, that $b\in\mathcal C$.
Then there exists $F\in L_0^2(M)$ such that $b=DF$.
Since $b$ is real-valued and $D$ commutes with taking
real parts, replacing $F$ by its real part, we may
assume that $F$ is real-valued.
By the definitions of $\mathcal W$ and $D$, it follows that
\[
\langle d_0,B^\sigma(\cdot,n)\rangle
=F(\cdot n)-F
\]
in $L^2(M)$ for $k_\sigma(n)\,\rd n$-almost every $n\in N^\sigma$.
Since $k_\sigma$ is bounded below by a positive constant
on $U_\sigma$, this identity holds for Haar-almost every $n\in U_\sigma$.
By the continuity of $B^\sigma$ and the strong continuity
of right translations on $L^2(M)$, both sides of this
identity are continuous in $n$ with values in $L^2(M)$.
Since $U_\sigma$ generates $N^\sigma$, by repeated
application of the cocycle identity for $B^\sigma$,
we obtain
\begin{align}\label{ea:eq:holonomy-coboundary}
\langle d_0,B^\sigma(\cdot,n)\rangle
=F(\cdot n)-F
\end{align}
in $L^2(M)$ for every $n\in N^\sigma$.
Combining this with $\alpha_1(n)=a_1^{-1}na_1$,
$\mathcal T(xn)=(\mathcal T x)\alpha_1(n)$, and
\[
B^\sigma(x,n)
-B^\sigma(\mathcal T x,\alpha_1(n))
=f(xn)-f(x),
\]
we obtain
\begin{align*}
\langle d_0,f(xn)-f(x)\rangle
=F(xn)-F(x)-F(\mathcal T(xn))+F(\mathcal T x).
\end{align*}
This implies that
\[
D(\langle d_0,f\rangle+F\circ\mathcal T-F)=0.
\]
Since $\mu(f)=0$ and $\mathcal T$ preserves $\mu$, we have
\[
\mu(\langle d_0,f\rangle+F\circ\mathcal T-F)=0.
\]
Hence, by \eqref{ea:eq:poincare}, we obtain
$\langle d_0,f\rangle=F-F\circ\mathcal T$ in $L^2(M)$.
Thus, for every $m\geq1$,
\begin{align*}
\langle d_0,S_mf\rangle
=\sum_{j=0}^{m-1}(F\circ\mathcal T^j-F\circ\mathcal T^{j+1})
=F-F\circ\mathcal T^m.
\end{align*}
Combining this with the definition of $\Sigma $, we obtain
\begin{align*}
0<d_0^{\mathsf T}\Sigma d_0
=\lim_{m\to\infty}\frac1m \norm{\langle d_0,S_mf\rangle}_2^2
\leq\lim_{m\to\infty}\frac4m\norm{F}_2^2=0,
\end{align*}
which is a contradiction.
This proves \eqref{ea:eq:non-coboundary}.

\smallskip\noindent
{\bf Step 4: A quadratic spectral gap near zero frequency.}
We now prove that there exist $c_{0,k_s,k_u}>0$ and
$0<q_{0,k_s,k_u}<1$ such that
\begin{align}\label{ea:eq:small-frequency-gap}
e(v,\theta)\geq c_{0,k_s,k_u}|\theta|^2
\end{align}
for every $v\in L^2(M)$ with $\norm{v}_2=1$ and
every $0<|\theta|\leq q_{0,k_s,k_u}$.
Suppose, on the contrary, that there exist sequences
$(\theta_j)_{j\geq1}$ in $\R^d\setminus\{\mathbf0\}$
and $(v_j)_{j\geq1}$ in $L^2(M)$ with $\norm{v_j}_2=1$
such that
\[
q_j:=|\theta_j|\to0,\quad 
e_j:=e(v_j,\theta_j)=o(q_j^2).
\]
Write $\theta_j=q_jd_j$, where $|d_j|=1$.
Passing to a subsequence, we may assume that
$d_j\to d_0$ with $|d_0|=1$.
Define
\[
b_{j,\sigma}(x,n)=\langle d_j,B^\sigma(x,n)\rangle,
\quad 
b_\sigma(x,n)=\langle d_0,B^\sigma(x,n)\rangle.
\]
Since $B^\sigma$ is continuous on
$M\times\operatorname{supp}k_\sigma$, the functions
$b_{j,\sigma}$ are uniformly bounded and converge
uniformly to $b_\sigma$ on these sets.

By the definition of $V^\sigma_{\theta_j}(n)$, we have
\begin{align}\label{ea:eq:small-frequency-displacement}
(Dv_j)_\sigma(x,n)
=(e^{iq_jb_{j,\sigma}(x,n)}-1)v_j(x)
+e^{iq_jb_{j,\sigma}(x,n)}(V^\sigma_{\theta_j}(n)v_j(x)-v_j(x)).
\end{align}
Since $b_{j,\sigma}$ is uniformly bounded on
$M\times\operatorname{supp}k_\sigma$, $|e^{it}-1|\leq|t|$ and
$\|v_j\|_2=1$ give 
\begin{align*}
\norm{((e^{iq_jb_{j,\sigma}}-1)v_j)_{\sigma=s,u}}_{\mathcal W}^2
&=\sum_{\sigma=s,u}\int_{N^\sigma}k_\sigma(n)
\int_M|e^{iq_jb_{j,\sigma}(x,n)}-1|^2
|v_j(x)|^2\,\rd\mu(x)\,\rd n\\
&\leq q_j^2\sum_{\sigma=s,u}\int_{N^\sigma}k_\sigma(n)
\int_M|b_{j,\sigma}(x,n)|^2|v_j(x)|^2
\,\rd\mu(x)\,\rd n\\
&\leq C_{k_s,k_u} q_j^2\sum_{\sigma=s,u}
\int_{N^\sigma}k_\sigma(n)\,\rd n\,\norm{v_j}_2^2
\leq C_{k_s,k_u} q_j^2.
\end{align*}
The norm of the second term in
\eqref{ea:eq:small-frequency-displacement}
is at most $\sqrt{10e_j}$ by \eqref{ea:eq:energy}. 
Thus, we obtain 
\[
\|Dv_j\|_{\mathcal W}
\leq C_{k_s,k_u}q_j+\sqrt{10e_j}
=O(q_j).
\]
Combining this with \eqref{ea:eq:poincare} and $\norm{v_j}_2=1$, we have
\[
1-|\mu(v_j)|^2
=\norm{v_j-\mu(v_j)}_2^2
=O(q_j^2).
\]
Multiplying $v_j$ by a constant of modulus one,
which does not change $e_j$, we may assume that
$\mu(v_j)\geq0$.
Consequently, $\mu(v_j)\to1$ and $v_j\to1$ in $L^2(M)$.

By the Taylor expansion of the exponential function,
uniformly on $M\times\operatorname{supp}k_\sigma$, we have
\[
\frac{e^{iq_jb_{j,\sigma}}-1}{q_j}
=ib_{j,\sigma}+O(q_j).
\]
Since $v_j\to1$ in $L^2(M)$ and $b_{j,\sigma}\to b_\sigma$
uniformly on $M\times\operatorname{supp}k_\sigma$,
it follows that
\[
\left(
\frac{e^{iq_jb_{j,\sigma}}-1}{q_j}v_j
\right)_{\sigma=s,u}
\to ib
\quad\text{in }\mathcal W.
\]
Dividing \eqref{ea:eq:small-frequency-displacement}
by $q_j$ and using the fact that $D$ vanishes on constants,
we obtain
\[
D\left(\frac{v_j-\mu(v_j)}{q_j}\right)
\to ib
\quad\text{in }\mathcal W.
\]
Since $(v_j-\mu(v_j))/q_j\in L_0^2(M)$ and
$\mathcal C$ is a closed complex linear subspace
of $\mathcal W$, we conclude that $ib\in\mathcal C$ and hence
$b\in\mathcal C$, contradicting
\eqref{ea:eq:non-coboundary}.
This proves \eqref{ea:eq:small-frequency-gap}.

\smallskip\noindent
{\bf Step 5: A uniform spectral gap away from zero frequency.}
It remains to prove that there exists $c_{1,k_s,k_u}>0$ such that
\begin{align}\label{ea:eq:large-frequency-gap}
e(v,\theta)\geq c_{1,k_s,k_u}
\end{align}
for every $v\in L^2(M)$ with $\norm{v}_2=1$ and
every $|\theta|\geq q_{0,k_s,k_u}$.
Suppose, on the contrary, that there exist sequences
$(\theta_j)_{j\geq1}$ and $(v_j)_{j\geq1}$ with
$\norm{v_j}_2=1$ such that
\[
q_j:=|\theta_j|\geq q_{0,k_s,k_u},
\quad 
e_j:=e(v_j,\theta_j)\to0.
\]
As before, write $\theta_j=q_jd_j$, where $|d_j|=1$,
and pass to a subsequence such that $d_j\to d_0$
with $|d_0|=1$.
We use the functions $b_{j,\sigma}$ and $b_\sigma$
defined as above.

Since
\begin{align*}
\bigl||v_j(xn)|-|v_j(x)|\bigr|
=\bigl||(V^\sigma_{\theta_j}(n)v_j)(x)|-|v_j(x)|\bigr|
\leq|(V^\sigma_{\theta_j}(n)v_j)(x)-v_j(x)|,
\end{align*}
integration against the defining measures of $\mathcal W$ and
\eqref{ea:eq:energy} give
$\|D|v_j|\|_{\mathcal W}^2\leq10e_j$.
Applying \eqref{ea:eq:poincare} to $|v_j|$ yields
\[
\||v_j|-\mu(|v_j|)\|_2
\leq C_{k_s,k_u}\sqrt{e_j}.
\]
Since $\norm{v_j}_2=1$ and $0\leq\mu(|v_j|)\leq1$, we have
\begin{align*}
\norm{|v_j|-1}_2^2
=2(1-\mu(|v_j|))
\leq2(1-\mu(|v_j|)^2)
=2\norm{|v_j|-\mu(|v_j|)}_2^2
\leq C_{k_s,k_u}e_j.
\end{align*}
Define
\[
u_j(x)=
\begin{cases}
v_j(x)/|v_j(x)|,&v_j(x)\ne0,\\
1,&v_j(x)=0.
\end{cases}
\]
Then $|u_j|=1$ and
\[
\norm{u_j-v_j}_2
=\norm{|v_j|-1}_2
\leq C_{k_s,k_u}\sqrt{e_j}.
\]
By the triangle inequality and the unitarity of
$V^\sigma_{\theta_j}(n)$, we have
\begin{align*}
\norm{V^\sigma_{\theta_j}(n)u_j-u_j}_2
&\leq\norm{V^\sigma_{\theta_j}(n)(u_j-v_j)}_2
+\norm{V^\sigma_{\theta_j}(n)v_j-v_j}_2
+\norm{v_j-u_j}_2\\
&=\norm{V^\sigma_{\theta_j}(n)v_j-v_j}_2
+2\norm{u_j-v_j}_2
\leq\norm{V^\sigma_{\theta_j}(n)v_j-v_j}_2
+C_{k_s,k_u}\sqrt{e_j}.
\end{align*}
Squaring both sides, integrating against
$k_\sigma(n)\,\rd n$, and summing over $\sigma=s,u$,
by \eqref{ea:eq:energy}, we obtain
\begin{align}\label{ea:eq:unit-phase-displacement}
\sum_{\sigma=s,u}\int_{N^\sigma}k_\sigma(n)
\norm{V^\sigma_{\theta_j}(n)u_j-u_j}_2^2\,\rd n
\leq C_{k_s,k_u}e_j.
\end{align}

\smallskip\noindent
{\bf Transverse differentiation and linearization.}
Fix $Z\in\mathfrak p$.
We show that the first two derivatives of $B^\sigma$
in the $x$ variable along $Z$ exist and are uniformly
bounded on $M\times\operatorname{supp}k_\sigma$.
Here differentiation along $Z$ is defined by
\[
ZB^\sigma(x,n)
=\left.\frac{\rd}{\rd t}
B^\sigma(x\exp(tZ),n)\right|_{t=0}.
\]
Since $P$ commutes with $N^\sigma$, for every $m\in\Z$,
we have
\begin{align*}
\mathcal T^m(x\exp(tZ)n)
&=xn\exp(tZ)a_m
=\mathcal T^m(xn)
\exp(t\Ad(a_m^{-1})Z),\\
\mathcal T^m(x\exp(tZ))
&=\mathcal T^m(x)
\exp(t\Ad(a_m^{-1})Z).
\end{align*}
Consequently, setting $Z_m=\Ad(a_m^{-1})Z$,
for $\ell=1,2$, we obtain
\begin{align*}
Z^\ell\left(f(\mathcal T^m(xn))-f(\mathcal T^m x)\right)
=(Z_m^\ell f)(\mathcal T^m(xn))
-(Z_m^\ell f)(\mathcal T^m x).
\end{align*}
Since $\mathfrak p$ is the sum of the simple ideals
on which the hyperbolic part of $H_0$ vanishes,
we have $\mathfrak p\subseteq\g^0$.
By the polynomial growth of the adjoint action on $\g^0$,
which follows from the real Jordan decomposition used in the proof of
Lemma \ref{flow:lem:directional}, there exist $C_Z,A>0$
such that
\[
\norm{Z_m}\leq C_Z(1+|m|)^A
\quad (m\in\Z).
\]
Since $f$ is smooth, after increasing $C_Z,A$ if necessary,
we have
\[
\norm{Z_m^\ell f}_{C^1}
\leq C_Z(1+|m|)^A,
\quad  \ell=0,1,2.
\]

On the other hand, since
\[
\mathcal T^m(xn)=(\mathcal T^m x)\alpha_m(n),
\quad 
\alpha_m(n)=a_m^{-1}na_m,
\]
by the exponential contraction of $\alpha_m$ on
$N^\sigma$ in the corresponding time direction,
there exists $\kappa>0$ such that
\[
\operatorname{dist}
(\mathcal T^m(xn),\mathcal T^m x)
\leq C_{k_s,k_u}e^{-\kappa|m|}
\]
uniformly in $x\in M$ and
$n\in\operatorname{supp}k_\sigma$, where $m\geq0$
if $\sigma=s$ and $m<0$ if $\sigma=u$.
Consequently, for $\ell=0,1,2$, we obtain
\begin{align*}
|(Z_m^\ell f)(\mathcal T^m(xn))
-(Z_m^\ell f)(\mathcal T^m x)|
&\leq
C_{k_s,k_u,Z}\norm{Z_m^\ell f}_{C^1}
\operatorname{dist}(\mathcal T^m(xn),\mathcal T^m x)\\
&\leq
C_{k_s,k_u,Z}(1+|m|)^Ae^{-\kappa|m|}.
\end{align*}
Since $\displaystyle \sum_{m\in\Z}(1+|m|)^Ae^{-\kappa|m|}<\infty$,
the defining sums for $B^\sigma$ and their first two
derivatives along $Z$ converge uniformly on
$M\times\operatorname{supp}k_\sigma$.
Thus, $ZB^\sigma$ and $Z^2B^\sigma$ exist, are continuous
on these sets, and satisfy
\begin{align}\label{ea:eq:transverse-derivatives}
\sup_{x\in M,\ n\in\operatorname{supp}k_\sigma}
\left(|ZB^\sigma(x,n)|+|Z^2B^\sigma(x,n)|\right)
\leq C_{k_s,k_u,Z}.
\end{align}

Set
\[
\lambda_j=e_j^{1/4}+\frac1j,\quad 
p_j=\exp\left(\frac{\lambda_j}{q_j}Z\right),\quad 
w_j(x)=u_j(xp_j)\overline{u_j(x)}.
\]
Multiplying $w_j$ by a constant of modulus one if necessary,
we may assume that $\mu(w_j)\geq0$.
We continue to denote the resulting function by $w_j$.
Then $|w_j|=1$ almost everywhere, and since
$e_j\to0$ and $q_j\geq q_{0,k_s,k_u}>0$, we have
\[
\lambda_j\to0,\quad 
\frac{\sqrt{e_j}}{\lambda_j}\to0,\quad 
\frac{\lambda_j}{q_j}\to0.
\]
For $\sigma=s,u$, define
\[
r_{j,\sigma}(x,n)
:=u_j(xn)-e^{iq_jb_{j,\sigma}(x,n)}u_j(x).
\]
By the definition of $V^\sigma_{\theta_j}(n)$, we have
\[
r_{j,\sigma}(x,n)
=
e^{iq_jb_{j,\sigma}(x,n)}
\left(
\left(V^\sigma_{\theta_j}(n)u_j\right)(x)-u_j(x)
\right).
\]
Since $\left|e^{iq_jb_{j,\sigma}(x,n)}\right|=1$,
\eqref{ea:eq:unit-phase-displacement} gives
\begin{align*}
\norm{(r_{j,\sigma})_{\sigma=s,u}}_{\mathcal W}^2
=\sum_{\sigma=s,u}\int_{N^\sigma}k_\sigma(n)
\norm{V^\sigma_{\theta_j}(n)u_j-u_j}_2^2\,\rd n
\leq C_{k_s,k_u}e_j.
\end{align*}

Since $p_j\in P$ and $n\in N^\sigma\subset H$,
we have $p_jn=np_j$.
The constant phase used to normalize $w_j$ does not change the
absolute value below, so we may use its original expression
$w_j(x)=u_j(xp_j)\overline{u_j(x)}$. Using $|u_j|=1$, we obtain
\begin{align*}
&\left|w_j(xn)-e^{iq_j(b_{j,\sigma}
(xp_j,n)-b_{j,\sigma}(x,n))}w_j(x)\right|\\
=& \bigl|u_j(xp_jn)\overline{u_j(xn)}
-e^{iq_jb_{j,\sigma}(xp_j,n)}u_j(xp_j)
 e^{-iq_jb_{j,\sigma}(x,n)}\overline{u_j(x)}\bigr|\\
\leq & \left|u_j(xp_jn)-e^{iq_jb_{j,\sigma}(xp_j,n)}u_j(xp_j)
\right||\overline{u_j(xn)}|\\
&\quad+ \left|e^{iq_jb_{j,\sigma}(xp_j,n)}u_j(xp_j)\right|
\left|\overline{u_j(xn)}
-e^{-iq_jb_{j,\sigma}(x,n)}\overline{u_j(x)}\right|\\
=&|r_{j,\sigma}(xp_j,n)|+|r_{j,\sigma}(x,n)|.
\end{align*}
The constant phase used to normalize $w_j$ does not affect this inequality.
Integrating and using Haar invariance gives
\begin{align}\label{ea:eq:transverse-displacement}
\left\|
\left(
w_j(xn)-
e^{iq_j(b_{j,\sigma}(xp_j,n)-b_{j,\sigma}(x,n))}
w_j(x)
\right)_{\sigma=s,u}
\right\|_{\mathcal W}
\leq C_{k_s,k_u}\sqrt{e_j}.
\end{align}

Since $b_{j,\sigma}=\langle d_j,B^\sigma\rangle$ and $|d_j|=1$,
\eqref{ea:eq:transverse-derivatives} bounds its first two
$Z$-derivatives uniformly.
Taylor's theorem along $x\exp(tZ)$ gives
\begin{align*}
b_{j,\sigma}(xp_j,n)-b_{j,\sigma}(x,n)
=\frac{\lambda_j}{q_j}Zb_{j,\sigma}(x,n)
+\int_0^{\lambda_j/q_j}
\left(\frac{\lambda_j}{q_j}-t\right)
(Z^2b_{j,\sigma})(x\exp(tZ),n)\,\rd t.
\end{align*}
The remainder is $O(\lambda_j^2/q_j^2)$,
uniformly in $j,x,n$.
Multiplying by $q_j$, we obtain
\begin{align}\label{ea:eq:transverse-taylor-0}
q_j\left(b_{j,\sigma}(xp_j,n)-b_{j,\sigma}(x,n)\right)
=\lambda_j Zb_{j,\sigma}(x,n)
+O\left(\frac{\lambda_j^2}{q_j}\right)
\end{align}
uniformly in $j$ and
$(x,n)\in M\times\operatorname{supp}k_\sigma$.
This implies that
\begin{align}\label{ea:eq:transverse-taylor}
\sup_{x\in M,\ n\in\operatorname{supp}k_\sigma}
\left|
q_j\left(b_{j,\sigma}(xp_j,n)-b_{j,\sigma}(x,n)\right)
\right|
\leq C_{k_s,k_u,Z}\lambda_j.
\end{align}
By the definition of $D$, for each $\sigma=s,u$
and $n\in N^\sigma$, we have
\begin{align*}
(Dw_j)_\sigma(x,n)
&=w_j(xn)-w_j(x)\\
&=w_j(xn)-e^{iq_j(b_{j,\sigma}(xp_j,n)-b_{j,\sigma}(x,n))}w_j(x)
+\left(e^{iq_j(b_{j,\sigma}(xp_j,n)-b_{j,\sigma}(x,n))}-1\right)w_j(x).
\end{align*}
Since $|w_j|=1$ and $|e^{it}-1|\leq|t|$ for every
$t\in\R$, by \eqref{ea:eq:transverse-taylor}, we have
\begin{align*}
\left|\left(e^{iq_j(b_{j,\sigma}(xp_j,n)-b_{j,\sigma}(x,n))}
-1\right)w_j(x)\right|
\leq q_j|b_{j,\sigma}(xp_j,n)-b_{j,\sigma}(x,n)|
\leq C_{k_s,k_u,Z}\lambda_j
\end{align*}
uniformly on $M\times\operatorname{supp}k_\sigma$.
Thus,
\begin{align*}
\left\|\left(\left(e^{iq_j(b_{j,\sigma}(xp_j,n)-b_{j,\sigma}(x,n))}
-1\right)w_j(x)\right)_{\sigma=s,u}\right\|_{\mathcal W}^2
&\leq C_{k_s,k_u,Z}\lambda_j^2
\sum_{\sigma=s,u}\int_{N^\sigma}k_\sigma(n)
\int_M\,\rd\mu(x)\,\rd n\\
&\leq C_{k_s,k_u,Z}\lambda_j^2.
\end{align*}
Combining this with \eqref{ea:eq:transverse-displacement}, we obtain
\begin{align*}
\norm{Dw_j}_{\mathcal W}
&\leq
\left\|
\left(
w_j(xn)-
e^{iq_j(b_{j,\sigma}(xp_j,n)-b_{j,\sigma}(x,n))}
w_j(x)
\right)_{\sigma=s,u}
\right\|_{\mathcal W}\\
&\quad+
\left\|
\left(
\left(
e^{iq_j(b_{j,\sigma}(xp_j,n)-b_{j,\sigma}(x,n))}
-1
\right)w_j(x)
\right)_{\sigma=s,u}
\right\|_{\mathcal W}\\
&\leq
C_{k_s,k_u}\sqrt{e_j}
+C_{k_s,k_u,Z}\lambda_j
\leq
C_{k_s,k_u,Z}(\lambda_j+\sqrt{e_j}).
\end{align*}
By \eqref{ea:eq:poincare} and $\norm{w_j}_2=1$, it follows that
\[
1-|\mu(w_j)|^2
=\norm{w_j-\mu(w_j)}_2^2
\leq
C_{k_s,k_u,Z}(\lambda_j+\sqrt{e_j})^2
\to0.
\]
Since $\mu(w_j)\geq0$, we have $\mu(w_j)\to1$,
and hence $w_j\to1$ in $L^2(M)$.

By \eqref{ea:eq:transverse-taylor},
$q_j\geq q_{0,k_s,k_u}$ and the Taylor expansion, we have
\begin{align*}
\frac{e^{iq_j(b_{j,\sigma}(xp_j,n)-b_{j,\sigma}(x,n))}-1}{\lambda_j}
=iZb_{j,\sigma}(x,n)+O\left(\frac{\lambda_j}{q_j}+\lambda_j\right)
=iZb_{j,\sigma}(x,n)+O(\lambda_j)
\end{align*}
uniformly on $M\times\operatorname{supp}k_\sigma$.
By the definitions of $b_{j,\sigma}$ and $b_\sigma$,
the Cauchy--Schwarz inequality, and
\eqref{ea:eq:transverse-derivatives}, we obtain
\begin{align*}
\sup_{x\in M,\ n\in\operatorname{supp}k_\sigma}
|Zb_{j,\sigma}(x,n)-Zb_\sigma(x,n)|
&=
\sup_{x\in M,\ n\in\operatorname{supp}k_\sigma}
|\langle d_j-d_0,ZB^\sigma(x,n)\rangle|\\
&\leq
|d_j-d_0|
\sup_{x\in M,\ n\in\operatorname{supp}k_\sigma}
|ZB^\sigma(x,n)|\\
&\leq
C_{k_s,k_u,Z}|d_j-d_0|\to0.
\end{align*}
Thus, $Zb_{j,\sigma}\to Zb_\sigma$ 
uniformly on $M\times\operatorname{supp}k_\sigma$.
Since $w_j\to1$ in $L^2(M)$, we have
\[
\left(
\frac{
e^{iq_j(b_{j,\sigma}(xp_j,n)-b_{j,\sigma}(x,n))}-1
}{\lambda_j}w_j(x)
\right)_{\sigma=s,u}
\to i(Zb_\sigma)_{\sigma=s,u}
\quad\text{in }\mathcal W.
\]
Moreover, dividing \eqref{ea:eq:transverse-displacement}
by $\lambda_j$, we obtain
\begin{align*}
  \left\|
\left(
\frac{
w_j(xn)-
e^{iq_j(b_{j,\sigma}(xp_j,n)-b_{j,\sigma}(x,n))}
w_j(x)
}{\lambda_j}
\right)_{\sigma=s,u}
\right\|_{\mathcal W}
\leq
\frac{C_{k_s,k_u}\sqrt{e_j}}{\lambda_j}\to0.
\end{align*}
Combining these two limits and using the fact that
$D$ vanishes on constants, we obtain
\[
D\left(\frac{w_j-\mu(w_j)}{\lambda_j}\right)
\to iZb
\quad\text{in }\mathcal W.
\]
Since $(w_j-\mu(w_j))/\lambda_j\in L_0^2(M)$ and
$\mathcal C$ is a closed complex linear subspace of
$\mathcal W$, we obtain $iZb\in\mathcal C$ and hence
\begin{align}\label{ea:eq:derivative-coboundary}
Zb\in\mathcal C
\quad\text{for every }Z\in\mathfrak p.
\end{align}

\smallskip\noindent
{\bf Projection to the complement of the coboundaries.}
Let $S$ be the orthogonal projection from $\mathcal W$
onto $\mathcal C^\perp$.
Thus, $S=S^*=S^2$, $\|S\|\leq1$, and $\ker S=\mathcal C$.
For every $p\in P$, define the unitary operator
$\mathcal R(p)$ on $\mathcal W$ by
\[
(\mathcal R(p)F)_\sigma(x,n)=F_\sigma(xp,n),
\quad 
F=(F_\sigma)_{\sigma=s,u}\in\mathcal W.
\]
Since $P$ commutes with $N^\sigma$, for every
$v\in L^2(M)$, we have
\begin{align*}
(D(v(\cdot p)))_\sigma(x,n)
=v(xnp)-v(xp)
=v(xpn)-v(xp)
=(\mathcal R(p)Dv)_\sigma(x,n).
\end{align*}
Thus, we have $D(v(\cdot p))=\mathcal R(p)Dv$.
Since right translations preserve $L_0^2(M)$,
we obtain $\mathcal R(p)\mathcal C\subseteq\mathcal C$.
Applying the same argument to $p^{-1}$ gives
\[
\mathcal R(p)\mathcal C=\mathcal C.
\]
Since $\mathcal R(p)$ is unitary, it also preserves
$\mathcal C^\perp$.
Consequently,
\[
S\mathcal R(p)=\mathcal R(p)S
\quad\text{for every }p\in P.
\]
By the definition of $\mathcal R(p)$, for each $\sigma=s,u$, we have
\[
\left(
\frac{\mathcal R(\exp(tZ))b-b}{t}
\right)_\sigma(x,n)
=
\frac{b_\sigma(x\exp(tZ),n)-b_\sigma(x,n)}{t}.
\]
By Taylor's theorem and \eqref{ea:eq:transverse-derivatives},
uniformly on $M\times\operatorname{supp}k_\sigma$,
\begin{align*}
\left|
\frac{b_\sigma(x\exp(tZ),n)-b_\sigma(x,n)}{t}
-Zb_\sigma(x,n)
\right|
&\leq
|t|\int_0^1(1-r)
|(Z^2b_\sigma)(x\exp(rtZ),n)|\,\rd r\\
&\leq
C_{k_s,k_u,Z}|t|\int_0^1(1-r)\,\rd r
\leq C_{k_s,k_u,Z}|t|.
\end{align*}
Consequently, for every $Z\in\mathfrak p$, as $t\to0$, we obtain
\[
\left(
\frac{\mathcal R(\exp(tZ))b-b}{t}
\right)_{\sigma=s,u}
\to
(Zb_\sigma)_{\sigma=s,u}
\quad\text{in }\mathcal W.
\]
Since $S$ is bounded and commutes with
$\mathcal R(\exp(tZ))$, by
\eqref{ea:eq:derivative-coboundary}, we obtain
\begin{align*}
\lim_{t\to0}\frac{\mathcal R(\exp(tZ))Sb-Sb}{t}
=S\left(\lim_{t\to0}\frac{\mathcal R(\exp(tZ))b-b}{t}\right)
&=S(Zb)=0.
\end{align*}
Consequently, for every $t\in\R$, we have
\begin{align*}
\frac{\rd}{\rd t}\mathcal R(\exp(tZ))Sb
=\mathcal R(\exp(tZ))\lim_{h\to0}\frac{\mathcal R(\exp(hZ))Sb-Sb}{h}
=0.
\end{align*}
It follows that
\[
\mathcal R(\exp(tZ))Sb=Sb
\quad\text{for every }t\in\R,\ Z\in\mathfrak p.
\]
Since $P$ is connected and hence generated by its
one-parameter subgroups, we obtain
\[
\mathcal R(p)Sb=Sb
\quad\text{for every }p\in P.
\]

Choose a countable dense subgroup $P_0$ of $P$.
For every $p\in P_0$, since $\mathcal R(p)Sb=Sb$ in
$\mathcal W$, by the definitions of $\mathcal R(p)$
and the norm on $\mathcal W$, we have
\begin{align*}
0
&=\norm{\mathcal R(p)Sb-Sb}_{\mathcal W}^2\\
&=\sum_{\sigma=s,u}\int_{N^\sigma}k_\sigma(n)
\int_M
|(\mathcal R(p)Sb)_\sigma(x,n)
-(Sb)_\sigma(x,n)|^2
\,\rd\mu(x)\,\rd n\\
&=\sum_{\sigma=s,u}\int_{N^\sigma}k_\sigma(n)
\int_M
|(Sb)_\sigma(xp,n)-(Sb)_\sigma(x,n)|^2
\,\rd\mu(x)\,\rd n\\
&=\sum_{\sigma=s,u}\int_{N^\sigma}k_\sigma(n)
\norm{
(Sb)_\sigma(\cdot p,n)-(Sb)_\sigma(\cdot,n)
}_2^2\,\rd n.
\end{align*}
Since each integrand is nonnegative, we conclude that
\[
(Sb)_\sigma(\cdot p,n)
=(Sb)_\sigma(\cdot,n)
\]
in $L^2(M)$ for $k_\sigma(n)\,\rd n$-almost every
$n\in N^\sigma$.
Since $P_0$ is countable, there exists a subset of
$N^\sigma$ of full $k_\sigma(n)\,\rd n$-measure on which
this identity holds for every $p\in P_0$.
By the strong continuity of right translations on
$L^2(M)$ and the density of $P_0$ in $P$, the identity
holds for every $p\in P$ on this subset.
Since the action of $P$ on $(M,\mu)$ is ergodic,
it follows that $(Sb)_\sigma(\cdot,n)$ is constant
almost everywhere on $M$ for
$k_\sigma(n)\,\rd n$-almost every $n$.

On the other hand, by the invariance of $\mu$ under
$\mathcal T$ and right translations, we have
\[
\int_M B^\sigma(x,n)\,\rd\mu(x)=0,
\quad 
\int_M b_\sigma(x,n)\,\rd\mu(x)=0
\]
for every $n\in\operatorname{supp}k_\sigma$.
Moreover, since $(I-S)b\in\mathcal C$, there exists
$F\in L_0^2(M)$ such that $(I-S)b=DF$.
By the invariance of $\mu$ under right translations,
\begin{align*}
\int_M(DF)_\sigma(x,n)\,\rd\mu(x)
&=\int_M(F(xn)-F(x))\,\rd\mu(x)=0.
\end{align*}
Consequently, since $Sb=b-(I-S)b=b-DF$, we obtain
\[
\int_M(Sb)_\sigma(x,n)\,\rd\mu(x)=0
\]
for $k_\sigma(n)\,\rd n$-almost every $n$.
Since $(Sb)_\sigma(\cdot,n)$ is constant almost everywhere
on $M$ for almost every such $n$, we conclude that
$Sb=0$ in $\mathcal W$.
Thus, $b\in\mathcal C$, contradicting
\eqref{ea:eq:non-coboundary}.
This proves \eqref{ea:eq:large-frequency-gap}.

\smallskip\noindent
{\bf Step 6: conclude the operator norm bound.}
Set
\[
c_{k_s,k_u}
:=\frac12
\min\{c_{0,k_s,k_u},c_{1,k_s,k_u}\}>0.
\]
Combining \eqref{ea:eq:small-frequency-gap}
and \eqref{ea:eq:large-frequency-gap}, together with the trivial
case $\theta=0$, we conclude that 
\[
e(v,\theta)
\geq
2c_{k_s,k_u}\min\{1,|\theta|^2\}
\]
for every unit vector $v$ and $\theta\in\R^d$.
Taking the infimum over all $v$ yields
\[
1-\norm{K_\theta}_{L^2\to L^2}^2
\geq
2c_{k_s,k_u}\min\{1,|\theta|^2\}.
\]
Since $\norm{K_\theta}_{L^2\to L^2}\leq1$, it follows that
\begin{align*}
1-\norm{K_\theta}_{L^2\to L^2}
=\frac{1-\norm{K_\theta}_{L^2\to L^2}^2}
{1+\norm{K_\theta}_{L^2\to L^2}}
\geq c_{k_s,k_u}\min\{1,|\theta|^2\}.
\end{align*}
This completes the proof.
\end{proof}

\begin{proposition}[Twisted correlations when $H$ is proper]
\label{ea:prop:twist}
Let $G,\Gamma,a_t$ satisfy the assumptions of
\S \ref{flow:application}, and suppose that $H\ne G$.

For the time-one map $\mathcal T$, 
let $f\in C^\infty(M,\R^d)$ be a centered observable
with positive definite asymptotic covariance matrix $\Sigma $.
For the flow $(g_t)_{t\in\R}$, 
let $\varphi\in C^\infty(M,\R^d)$ be a centered observable
with positive definite asymptotic covariance matrix $\Sigma$.

Then, for every $a,b\in C^\infty(M,\C)$, $\varepsilon>0$, 
and $D>0$, there exists a constant
$C_{\varepsilon,D,a,b}>0$ such that
\[
\sup_{\varepsilon/\log L\leq|\theta|\leq L}|\Phi_L^{a,b}(\theta)|
\leq C_{\varepsilon,D,a,b}L^{-D}
\]
for all sufficiently large $L$, where $L\in\N$
for the time-one map and $L\in\R_+$ for the flow.
Here the constant $C_{\varepsilon,D,a,b}$ may also depend on the fixed
dynamical system and the observable, 
but is independent of $L$ and $\theta$.
\end{proposition}

\begin{proof}
We first consider the time-one map $\mathcal T$ with observable $f$. 
Use the kernels fixed above.
The geometric charts and support neighborhoods below
are chosen independently of these kernels.
The Sobolev exponent $s>0$ will be fixed by the
finite-type averaging estimate.

\smallskip\noindent
{\bf Step 1: Smoothing along the $H$-orbits.} 
Fix a basis $Z_1,\ldots,Z_{\dim H}$ of $\mathfrak h$ and define
\[
\Lambda_H=I-\sum_{j=1}^{\dim H}Z_j^2,
\quad
\norm{v}_{H_H^s}=\norm{\Lambda_H^{s/2}v}_2,
\]
using the positive self-adjoint operator associated with
the closed quadratic form.
Thus, $H_H^0=L^2(M)$, $H_H^s\hookrightarrow L^2(M)$ for $s\geq0$, and
\[
\norm{v}_{H_H^1}^2=\norm{v}_2^2+
\sum_{j=1}^{\dim H}\norm{Z_jv}_2^2.
\]
Since the vector fields $Z_j$ are real, complex conjugation preserves these norms.

Since $\g=\mathfrak p\oplus\mathfrak h$, we can choose finitely
many foliation charts of the form $x=x_i ph$, where $p$ and $h$
vary in sufficiently small identity neighborhoods in $P$ and
$H$, respectively.
Choose real smooth cutoffs $\chi_i$ compactly supported in
these charts with $\sum_i\chi_i^2=1$.
By the same localization, patching, and interpolation argument
preceding \eqref{nil:eq:leafwise-norm-equivalence}, we have
\begin{align}\label{ea:eq:leafwise-norm-equivalence}
\norm{v}_{H_H^s}^2
\asymp\sum_i\int
\norm{(\chi_i v)(x_i p\,\cdot)}_{H^s}^2\,\rd p,
\quad 0\leq s\leq1,
\end{align}
where the local Sobolev norms are taken in the leaf
coordinates $h$.

For every $v\in C^\infty(M,\C)$, 
by the self-adjointness of $A_{\sigma,\theta}$, we have
\begin{align*}
K_\theta^*v(x)
&=A_{s,\theta}A_{u,\theta}v(x)\\
&=\int_{N^s}\int_{N^u}
k_s(n_s)k_u(n_u)
e^{-i\langle\theta,B^s(x,n_s)+B^u(xn_s,n_u)\rangle}
v(xn_sn_u)\,\rd n_u\,\rd n_s.
\end{align*}
Choose smooth cutoffs $\widetilde\chi_i$ supported in the
corresponding charts and equal to one on neighborhoods of
$\operatorname{supp}\chi_i$.
The supports of $k_s$ and $k_u$ are chosen sufficiently small
so that $\widetilde\chi_i(xn_sn_u)=1$ for every
$x\in\operatorname{supp}\chi_i$ and
$n_\sigma\in\operatorname{supp}k_\sigma$.

Writing $n_s=\exp S$ and $n_u=\exp U$, the corresponding
family of local diffeomorphisms in the leaf coordinates is
\[
\gamma_{S,U}(h)=h\exp S\exp U.
\]
Since $\mathfrak h=\Lie\langle\ns,\nuu\rangle$, the first-order
parameter vector fields of this family and their iterated
Lie brackets span the tangent space to $H$ at every point.
The same holds for the inverse family. 
Thus, the finite-type curvature condition 
in Definition \ref{common:def:finite-type} is satisfied.
Let $D_i$ be the projection of
$\operatorname{supp}\chi_i$ onto the leaf coordinates.
Refine the chart cover and fix relatively compact
identity neighborhoods $U_s,U_u$ so that
\[
K_i=D_i\times\log\overline{U_s}\times\log\overline{U_u}
\]
lies in an admissible neighborhood from
Lemma \ref{common:lem:finite-type} for $\gamma_{S,U}$.
These geometric choices precede the choice of kernels.
Let $\rho_{*,i}>0$ be the corresponding smoothing gains
and choose
\[
0<s<\min\{1,\eta_0,\min_i\rho_{*,i}\}.
\]
This choice of $s$ is independent of the kernels.

By the joint H\"older continuity of $B^s$ and $B^u$, the
coefficient functions
\[
\chi_i(x_i ph)k_s(n_s)k_u(n_u)
e^{-i\langle\theta,
B^s(x_i ph,n_s)+B^u(x_i phn_s,n_u)\rangle}
\]
have $C^{\eta_0}$ norms in the leaf and parameter variables
bounded by $CR$, uniformly in $p$, where $R=2+|\theta|$.
This estimate remains valid after including the smooth
Haar density factors in exponential coordinates. 
The localized amplitudes are supported in $K_i$.
Applying Lemma \ref{common:lem:finite-type} with this
choice of $s$, we obtain 
\[
\norm{(\chi_i K_\theta^*v)(x_i p\,\cdot)}_{H^s}
\leq CR
\norm{(\widetilde\chi_i v)(x_i p\,\cdot)}_{L^2}
\]
uniformly in $p$.
Integrating the squares of these estimates in $p$,
summing over $i$, and using
\eqref{ea:eq:leafwise-norm-equivalence}, we obtain
\begin{align*}
\norm{K_\theta^*v}_{H_H^s}^2
&\leq C\sum_i\int
\norm{(\chi_i K_\theta^*v)(x_i p\,\cdot)}_{H^s}^2
\,\rd p\\
&\leq CR^2\sum_i\int
\norm{(\widetilde\chi_i v)(x_i p\,\cdot)}_{L^2}^2\,\rd p
\leq CR^2\sum_i\norm{\widetilde\chi_i v}_2^2
\leq CR^2\norm{v}_2^2,
\end{align*}
where the third inequality follows from the fact that
the coordinate density of $\mu$ with respect to
$\rd p\,\rd h$ is bounded below by a positive constant
on $\operatorname{supp}\widetilde\chi_i$, and the last inequality
follows from the boundedness of $\widetilde\chi_i$ and
the finiteness of the chart cover. 
By density of $C^\infty(M,\C)$ in $L^2(M)$,
$K_\theta^*$ extends uniquely to a bounded operator
from $L^2(M)$ to $H_H^s$.
Since $K_\theta^*$ is bounded on $L^2(M)$ and
$H_H^s\hookrightarrow L^2(M)$, this extension agrees
with the original operator $K_\theta^*$ on $L^2(M)$.
Therefore, for every $v\in L^2(M)$, 
\begin{align}\label{ea:eq:smooth}
\norm{K_\theta^*v}_{H_H^s}\leq CR\norm{v}_2. 
\end{align}

\smallskip\noindent{\bf Step 2: estimate the errors at the two ends of an orbit block.}
Let $n=\exp Y\in N^\sigma$ be close to the identity.
Since $Y\in\mathfrak h$, we can write
\[
Y=\sum_{j=1}^{\dim H}c_jZ_j,
\quad
\sum_{j=1}^{\dim H}|c_j|^2\leq C\norm{Y}^2.
\]
For every $v\in C^\infty(M,\C)$, by the fundamental
theorem of calculus, we have
\[
v(xn)-v(x)
=\int_0^1(Yv)(x\exp(tY))\,\rd t.
\]
Haar invariance and Cauchy--Schwarz therefore give
\begin{align*}
\norm{v(\cdot n)-v}_2
&\leq\norm{Yv}_2
\leq\left(\sum_{j=1}^{\dim H}|c_j|^2\right)^{1/2}
\left(\sum_{j=1}^{\dim H}\norm{Z_jv}_2^2\right)^{1/2}
\leq C\norm{Y}\norm{v}_{H_H^1}.
\end{align*}
By density, this estimate holds for every $v\in H_H^1$.

Define the linear operator $T_n$ by
\[
T_nv=v(\cdot n)-v.
\]
By the invariance of $\mu$ under right translations
and the preceding estimate, we have
\[
\norm{T_n}_{L^2\to L^2}\leq2,
\quad
\norm{T_n}_{H_H^1\to L^2}\leq C\norm{Y}.
\]
By complex interpolation of the Hilbert scale associated
with $\Lambda_H$, for $0<s<1$, we obtain
\begin{align*}
\norm{T_n}_{H_H^s\to L^2}
\leq C
\norm{T_n}_{L^2\to L^2}^{1-s}
\norm{T_n}_{H_H^1\to L^2}^{s}
\leq C2^{1-s}(C\norm{Y})^s
\leq C\norm{Y}^s.
\end{align*}
Consequently, for every $v\in H_H^s$, we have
\begin{align}\label{ea:eq:translation}
\norm{v(\cdot n)-v}_2
\leq C\norm{Y}^s\norm{v}_{H_H^s}.
\end{align}
Moreover, by the exponential contraction of
$\alpha_m(n)=a_m^{-1}na_m$ in the corresponding direction, we have
\[
|f(\mathcal T^m(xn))-f(\mathcal T^m x)|
\leq Ce^{-\kappa|m|}\norm{Y},
\]
where $m\geq0$ if $\sigma=s$ and $m<0$ if $\sigma=u$. 
Consequently, for $\sigma=s,u$ and every
$n=\exp Y\in N^\sigma$, we obtain
\[
\norm{B^\sigma(\cdot,n)}_\infty\leq C\norm{Y},
\]
where $C$ is independent of $Y$. 
Hence, by the definition of $V_\theta^\sigma(n)$ and
\eqref{ea:eq:translation}, we obtain
\begin{align}\label{ea:eq:twisted-translation}
\norm{(V_\theta^\sigma(n)-I)v}_2
\leq\norm{v(\cdot n)-v}_2+C|\theta|\norm{Y}\norm{v}_2
\leq C(\norm{Y}^s+|\theta|\norm{Y})\norm{v}_{H_H^s}.
\end{align}

Recall the covariance identity
\[
V_\theta^\sigma(n)U_\theta^k
=U_\theta^kV_\theta^\sigma(\alpha_k(n)), \quad k\in\Z.
\]
By the unitarity of $U_\theta$, the normalization of
$k_u$, and \eqref{ea:eq:twisted-translation}, we obtain
\begin{align*}
\norm{(I-A_{u,\theta})U_\theta^{-k}v}_2
&=\norm{\int_{N^u}k_u(n)
(I-V_\theta^u(n))U_\theta^{-k}v\,\rd n}_2\\
&=\norm{\int_{N^u}k_u(n)
U_\theta^{-k}(I-V_\theta^u(\alpha_{-k}(n)))v\,\rd n}_2\\
&\leq\int_{N^u}k_u(n)
\norm{(I-V_\theta^u(\alpha_{-k}(n)))v}_2\,\rd n\\
&\leq C\int_{N^u}k_u(n)
\left(
\norm{\log\alpha_{-k}(n)}^s
+|\theta|\norm{\log\alpha_{-k}(n)}
\right)\,\rd n\,\norm{v}_{H_H^s}\\
&\leq C\int_{N^u}k_u(n)
\left(e^{-s\kappa k}\norm{\log n}^s
+|\theta|e^{-\kappa k}\norm{\log n}\right)
\,\rd n\,\norm{v}_{H_H^s}\\
&\leq CR e^{-s\kappa k}\norm{v}_{H_H^s},
\end{align*}
where we used the exponential contraction of $\alpha_{-k}$
on $N^u$. Similarly, using the contraction of $\alpha_k$
on $N^s$, we obtain
\[
\norm{(I-A_{s,\theta})U_\theta^kv}_2
\leq CR e^{-s\kappa k}\norm{v}_{H_H^s}.
\]
Consequently, for some $\gamma>0$, 
for every $v\in H_H^s$ and $k\geq1$, we have
\begin{align}\label{ea:eq:end}
\norm{(I-A_{u,\theta})U_\theta^{-k}v}_2
+\norm{(I-A_{s,\theta})U_\theta^kv}_2
\leq CR e^{-\gamma k}\norm{v}_{H_H^s}.
\end{align} 

\smallskip\noindent{\bf Step 3: insert spaced averages and sum the errors.}
For a sufficiently large integer $n$, we set
$k=\lfloor\sqrt n\rfloor$, $m=\lfloor n/k\rfloor-1$, and define
\[
I_j=\left\langle
(U_\theta^kK_\theta)^jU_\theta^{n-jk}b,
\overline a\right\rangle_{L^2},
\quad 0\leq j\leq m.
\]
In particular, we have $I_0=\overline{\Phi_n^{a,b}(\theta)}$ under our Hermitian pairing convention.
For $1\leq j\leq m$, put
\[
v_j=((U_\theta^kK_\theta)^{j-1})^*\overline a, \quad q=n-jk\geq k.
\]
Since $U_\theta$ is unitary and $K_\theta$ is a contraction,
we have $\norm{v_j}_2\leq\norm{a}_2$.
Moreover, for $j\geq2$, by \eqref{ea:eq:smooth}, we obtain 
\begin{align}
\norm{v_j}_{H_H^s}
&=\norm{((U_\theta^kK_\theta)^{j-1})^*\overline a}_{H_H^s}
=\norm{K_\theta^*U_\theta^{-k}
((U_\theta^kK_\theta)^{j-2})^*\overline a}_{H_H^s}\\
&\leq CR \norm{U_\theta^kK_\theta}_{L^2\to L^2}^{j-2}\norm{\overline a}_2
\leq CR\norm{a}_2
\leq CR\norm{a}_{H_H^s},
\end{align}
Combining this with $v_1=\overline a$, for any $1\leq j\leq m$, we have 
\begin{align}\label{ea:eq:endpoint-sobolev}
\norm{v_j}_{H_H^s}\leq CR\norm{a}_{H_H^s}. 
\end{align}
By the definitions of $I_j$ and the self-adjointness of $A_{u,\theta}$, we have
\begin{align}
I_{j-1}-I_j
&=\left\langle(I-K_\theta)U_\theta^qb,U_\theta^{-k}v_j\right\rangle_{L^2}\\
&=\left\langle\left((I-A_{u,\theta})+A_{u,\theta}(I-A_{s,\theta})\right)
U_\theta^qb,U_\theta^{-k}v_j\right\rangle_{L^2}\\
&=\left\langle U_\theta^qb,
(I-A_{u,\theta})U_\theta^{-k}v_j\right\rangle_{L^2}
+\left\langle(I-A_{s,\theta})U_\theta^qb,
A_{u,\theta}U_\theta^{-k}v_j\right\rangle_{L^2}.
\end{align}
Consequently, by the Cauchy--Schwarz inequality,
\eqref{ea:eq:end}, and \eqref{ea:eq:endpoint-sobolev}, we obtain
\begin{align*}
|I_{j-1}-I_j|
\leq CR e^{-\gamma k} \norm{b}_2\norm{v_j}_{H_H^s}
+CR e^{-\gamma q}\norm{b}_{H_H^s}\norm{v_j}_2
\leq CR^2e^{-\gamma k} \norm{a}_{H_H^s}\norm{b}_{H_H^s}.
\end{align*}
On the other hand, by Lemma \ref{ea:lem:gap}, we have
\begin{align*}
|I_m|
\leq\norm{a}_2\norm{b}_2 \norm{K_\theta}_{L^2\to L^2}^m
\leq\norm{a}_2\norm{b}_2 e^{-cm\min\{1,|\theta|^2\}}.
\end{align*}
Since $|I_0|=|\Phi_n^{a,b}(\theta)|$, by the triangle inequality
and the preceding estimates, we obtain
\begin{align}
|\Phi_n^{a,b}(\theta)|
&\leq|I_m|+\sum_{j=1}^m|I_{j-1}-I_j|\\
&\leq\norm{a}_2\norm{b}_2 e^{-cm\min\{1,|\theta|^2\}}
+CR^2\sum_{j=1}^m e^{-\gamma k}\norm{a}_{H_H^s}\norm{b}_{H_H^s}\\
&\leq C\norm{a}_{H_H^s}\norm{b}_{H_H^s}
\left(e^{-cm\min\{1,|\theta|^2\}}+mR^2e^{-\gamma k}\right)\\
&\leq  C\norm{a}_{H_H^s}\norm{b}_{H_H^s}
\left(e^{-c\sqrt n\min\{1,|\theta|^2\}}
+\sqrt n R^2e^{-\gamma\sqrt n}\right).\label{ea:eq:discrete-twist}
\end{align}
The constants $C,c,\gamma>0$ are independent of
$a,b,n$, and $\theta$, but may depend on the fixed
dynamical system and the observable $f$.
Note that for $\varepsilon/\log n\leq|\theta|\leq n$ and all
sufficiently large $n$, we have
\[
\min\{1,|\theta|^2\}
\geq\frac{\varepsilon^2}{(\log n)^2},
\quad R\leq n+2.
\] 
Thus, by \eqref{ea:eq:discrete-twist}, for every $D>0$, we obtain
\[
\sup_{\varepsilon/\log n\leq|\theta|\leq n}
|\Phi_n^{a,b}(\theta)|
\leq C_{\varepsilon,D,a,b}n^{-D}.
\]

\smallskip\noindent{\bf Step 4: pass from integer times to the flow.}
Finally, consider the continuous-time case.
Define $f_\varphi=S_1\varphi$. Since $\mu$ is invariant
under the flow, $\mu(f_\varphi)=0$. Moreover, since
$S_nf_\varphi=S_n\varphi$ for every $n\in\N$, the
asymptotic covariance matrix of $f_\varphi$ for
$\mathcal T$ is $\Sigma>0$.

For $T=n+r$, where $n=\lfloor T\rfloor$ and $0\leq r<1$,
the identities
\[
S_T\varphi=S_nf_\varphi+S_r\varphi\circ g_n,
\quad g_T=g_r\circ g_n
\]
give
\[
\Phi_T^{a,b}(\theta)=\Phi_n^{a,b_r}(\theta),
\quad
b_r=e^{i\langle\theta,S_r\varphi\rangle}b\circ g_r,
\]
where the right-hand side is computed for $\mathcal T$
with the observable $f_\varphi$.
Since $r\in[0,1]$, we have
\[
\norm{b_r}_{H_H^s}
\leq C\norm{b_r}_{C^1}
\leq CR\norm{b}_{C^1}
\]
uniformly in $r$ and $\theta$.
Applying \eqref{ea:eq:discrete-twist} with the observable
$f_\varphi$ and $b_r$ in place of $b$, we obtain
\[
|\Phi_T^{a,b}(\theta)|
\leq CR\norm{a}_{H_H^s}\norm{b}_{C^1}
\left(
e^{-c\sqrt n\min\{1,|\theta|^2\}}
+\sqrt n R^2e^{-\gamma\sqrt n}
\right).
\]
Since $n\asymp T$, for
$\varepsilon/\log T\leq|\theta|\leq T$, it follows that
\begin{align*}
|\Phi_T^{a,b}(\theta)|
\leq C\norm{a}_{H_H^s}\norm{b}_{C^1}
\left(
T e^{-c\varepsilon^2\sqrt T/(\log T)^2}
+T^{7/2}e^{-\gamma\sqrt T}
\right).
\end{align*}
Consequently, for every $D>0$ and all sufficiently large $T$,
\[
\sup_{\varepsilon/\log T\leq|\theta|\leq T}
|\Phi_T^{a,b}(\theta)|
\leq C_{\varepsilon,D,a,b}T^{-D}.
\]
This completes the proof.
\end{proof}

\subsection{Arithmetic obstructions and sufficient criteria}\label{flow:sec:obstructions}

In this subsection, we give a sufficient condition for
\textup{(D)} and \textup{(D$_1$)} in terms of the joint covariance,
and show that positive variance does not imply \textup{(NA)},
while \textup{(NA)} does not imply \textup{(D)}.
The examples are formulated for a geodesic flow; by
Remark \ref{timeone:rem:sampling}, the same conclusions apply
to its time-one map with the integrated observable.

\subsubsection{A sufficient condition for \textup{(D)} and \textup{(D$_1$)}}

Recall the quadratic form $\mathcal Q(\theta,\zeta)$ associated with the joint covariance matrix of $(\varphi,J)$, 
which we write in block form as
\[
 \begin{pmatrix}\Sigma&C_{\varphi J}\\C_{\varphi J}^{\mathsf T}&\Sigma_J\end{pmatrix}.
\]
A convenient sufficient condition for \textup{(D)} is the continuous lower bound
\[
 \inf_{\zeta\in\R^{b_1}}\mathcal Q(\theta,\zeta)\geq c|\theta|^2
 \quad(\theta\in\R^d).
\]
Since $\mathbb{Z}^{b_1}\subset\R^{b_1}$, this immediately implies \textup{(D)} with $\tau=0$. 
Explicitly, the infimum over $\zeta\in\R^{b_1}$ is given by the Schur complement
\[
 \inf_{\zeta\in\R^{b_1}}\mathcal Q(\theta,\zeta)
 =\theta^{\mathsf T}\left(\Sigma-C_{\varphi J}\Sigma_J^\dagger C_{\varphi J}^{\mathsf T}\right)\theta,
\]
where $\Sigma_J^\dagger$ denotes the Moore--Penrose pseudoinverse of $\Sigma_J$ 
(inverting $\Sigma_J$ on its range and vanishing on its kernel). 
Indeed, even when $\Sigma_J$ is singular, positive semidefiniteness 
of the block covariance matrix forces $C_{\varphi J}v=0$ 
for every $v\in\ker\Sigma_J$; 
completing the square on $\operatorname{ran}\Sigma_J$ therefore 
yields the formula without any contribution from $\ker\Sigma_J$. 
Thus, positive definiteness of $\Sigma-C_{\varphi J}\Sigma_J^\dagger C_{\varphi J}^{\mathsf T}$ 
suffices for \textup{(D)}.

Applying the same computation to $(f,J^{(1)})$ 
gives an analogous sufficient condition for \textup{(D$_1$)}. 
Note, however, that the weaker integer condition \textup{(D)} 
can still hold even when the continuous infimum over $\R^{b_1}$ vanishes; 
we do not assume this stronger Schur-complement condition in Theorem \ref{flow:thm:main}.

\subsubsection{Positive variance does not imply nonarithmeticity}
Let $S$ be a closed oriented hyperbolic surface and 
let $M=T^1S=\Gamma\backslash\operatorname{PSL}(2,\R)$, 
endowed with its geodesic flow $g_T$ and Haar probability measure $\mu$. 
This flow is accessible, as its stable and unstable root spaces together with 
their Lie bracket span $\mathfrak{sl}_2(\R)$. 
Choose a nonzero integral cohomology class on $S$ and 
let $\omega$ be a smooth closed $1$-form representing it 
with periods in $2\pi\mathbb Z$. 
Pulling $\omega$ back to $M$ (still denoted $\omega$), 
the integrality of its periods yields a smooth circle-valued map 
$u\colon M\to \mathbb{S}^1$ satisfying $-iu^{-1}\mathrm{d}u=\omega$. 
Set $\varphi=\omega(X)$, where $X$ is the geodesic spray. 
By Lemma \ref{flow:lem:closedforms}, we have $\mu(\varphi)=0$, 
and integrating along orbit segments gives
\begin{equation}\label{flow:eq:lattice-coboundary}
 e^{iS_T\varphi(x)}=\frac{u(g_Tx)}{u(x)}.
\end{equation}

We first verify that $\varphi$ has strictly positive asymptotic variance. 
Code the constant-curvature geodesic flow by a Markov suspension \cite{Bowen73}, 
under which $\mu$ corresponds to the Gibbs measure for the unstable Jacobian potential 
\cite[Theorem 5.1 and Remark 5.2]{BR75}. 
Let $\nu$ be the base Gibbs measure, $r$ the positive H\"older roof function, 
and $F$ the integral of $\varphi$ over one roof interval; 
then $\nu(F)=\nu(r)\mu(\varphi)=0$. 
Since both $r$ and $\varphi$ are bounded, the integrability
hypotheses of the suspension central limit theorem are satisfied.
By the central limit theorem on the base for $(F,r)$
and the suspension central limit theorem
\cite[Theorem 1.1 and \S 4]{MT},
$T^{-1/2}S_T\varphi$ converges in distribution to a centered
Gaussian with variance $\sigma^2_{\mathrm{base}}(F)/\nu(r)$.
Moreover, the second and fourth cumulant bounds in
Proposition \ref{flow:prop:cumulants} imply that the fourth
moments of $T^{-1/2}S_T\varphi$ are uniformly bounded,
so its second moments converge to
$\sigma^2_{\mathrm{base}}(F)/\nu(r)$ even if this limit were zero.
If $\sigma^2_{\mathrm{base}}(F)=0$, then
\cite[Proposition 4.12]{PP90} implies that $F$ is a symbolic
coboundary, so its Birkhoff sums vanish along every symbolic
periodic orbit.
Every closed geodesic on $S$ is represented by a symbolic
periodic orbit after possibly passing to a positive integer iterate.
Hence the period of $\omega$ on every closed geodesic would vanish,
contradicting our choice of a nonzero cohomology class.

On the other hand, \eqref{flow:eq:lattice-coboundary} 
obstructs the nonlattice local limit theorem. 
After multiplying $u$ by a constant of modulus one, 
pick a point where $u=1$ and choose nonnegative functions 
$a,b\in C^\infty(M)$ with positive means supported in 
a sufficiently small neighborhood of $\{u=1\}$ where $\arg u$ is close to $0$. 
Choose a nonnegative, nonzero test function $\psi\in C_c^\infty(\R)$ 
supported in a small neighborhood of $\pi$. Whenever $a(x)b(g_Tx)\neq0$, 
identity \eqref{flow:eq:lattice-coboundary} forces $S_T\varphi(x)\pmod{2\pi}$ 
to lie near $0$, outside the support of $\psi$. Consequently,
\[
 \mu\left(a(b\circ g_T)\psi(S_T\varphi)\right)=0
 \quad\text{for all }T\in\R,
\]
whereas the nonlattice leading term at $z=0$ would be strictly positive. 
Hence positive variance alone does not imply the nonlattice MLLT; 
this example violates the nonarithmeticity hypothesis of Theorem \ref{flow:thm:main}.

\subsubsection{Nonarithmeticity does not imply quantitative separation}

Let $S$ be the closed oriented hyperbolic surface from the preceding
example, and set $M=T^1S$.
Since $S$ has genus at least two, $b_1(S)\geq4$.
Choose an integral basis of $H^1(S;\mathbb Z)$ and consider its
first two elements, with associated observables $J_1,J_2$ and
circle-valued maps $u_1,u_2\colon M\to\mathbb S^1$ constructed as above. 
Set $\varphi=J_1+\lambda J_2$, 
where $\lambda\in\R$ is a Liouville irrational number. 
For integers $q,p\in\mathbb Z$, define $h_{q,p}=u_1^{-q}u_2^{-p}$. 
Direct differentiation yields
\[
 (X+iq\varphi)h_{q,p}=i(q\lambda-p)J_2h_{q,p},\quad
 \|h_{q,p}\|_2=1.
\]
For every fixed H\"older exponent, the H\"older norm of $h_{q,p}$ 
grows at most polynomially in $|q|+|p|$, 
whereas choosing rational approximations $p/q\to\lambda$ makes $|q\lambda-p|$ 
decay faster than every negative power of $|q|$ along a subsequence. 
This rules out an unconditional polynomial lower bound of the form 
in Proposition \ref{flow:prop:phase}. 
Equivalently, setting $\theta=q$ and $k=(-q,-p,0,\ldots,0)$ 
gives $\mathcal Q(\theta,k)=(q\lambda-p)^2\mathcal Q(0,e_2)$, 
so condition \textup{(D)} fails.

Nevertheless, this example satisfies the nonarithmeticity
condition \textup{(NA)}.
Suppose, to the contrary, that there exist $\theta\ne0$,
$\omega\in\R$, and a nonzero $h\in C(M,\C)$ such that
\[
e^{i\theta S_T\varphi}(h\circ g_T)=e^{i\omega T}h
\quad\text{for every }T\in\R.
\]
Ergodicity implies that $|h|$ is constant, so we may normalize
$|h|=1$.
Since the circle bundle $T^1S\to S$ has nonzero Euler class,
the Gysin sequence gives an isomorphism
$H^1(S;\mathbb Z)\to H^1(M;\mathbb Z)$.
Consequently, using the circle-valued maps associated with
the chosen integral basis, we can write
\[
h=u_1^{k_1}\cdots u_{b_1}^{k_{b_1}}e^{i\phi},
\quad k\in\mathbb Z^{b_1},\quad \phi\in C(M,\R).
\]
Substituting this decomposition and using
$u_j\circ g_T=u_j e^{iS_TJ_j}$ gives
\[
e^{iS_T(\theta\varphi+\langle k,J\rangle)}
=e^{i\omega T+i\phi-i\phi\circ g_T}.
\]
Both exponents are continuous in $T$ and vanish at $T=0$,
so
\[
S_T(\theta\varphi+\langle k,J\rangle)
=\omega T+\phi-\phi\circ g_T.
\]
Since $\varphi$ and every $J_j$ have zero mean,
integration against $\mu$ gives $\omega=0$.
Evaluating the resulting identity along closed geodesics
shows that the closed form
\[
(\theta+k_1)\omega_1+(\theta\lambda+k_2)\omega_2
+\sum_{j=3}^{b_1}k_j\omega_j
\]
has zero period along every closed geodesic on $S$.
These periods determine its cohomology class, so
\[
\theta+k_1=0,\quad \theta\lambda+k_2=0,\quad
k_j=0\quad(j\geq3).
\]
Since $k_1,k_2$ are integers and $\lambda$ is irrational,
these equalities force $\theta=0$, a contradiction.
Moreover, $\varphi$ has positive variance by the same periodic-orbit
argument as in the preceding example.
Thus, qualitative nonarithmeticity alone cannot guarantee the
polynomial frequency separation needed for
Theorem \ref{flow:thm:main}\textup{(iii)}.
This obstruction alone does not rule out an Edgeworth expansion
for a fixed Schwartz test function.

\section{Fourier inversion and proofs of the main theorems}\label{sec:inversion}
We now combine the central expansions, intermediate-frequency estimates,
and twisted correlation bounds from \S \ref{sec:central-estimates}--\ref{sec:resolvents}. 
We first give a Fourier-inversion argument with the dynamical assumptions 
stated explicitly for each of the three settings.
We then prove a concentration bound and two approximation statements.
The final subsection completes the proofs of Theorems \ref{thm: nil main thm},
\ref{flow:thm:main}, and \ref{timeone:thm:main} separately.

Throughout this section, $L=n\geq1$ in discrete time and $L=T>0$ in
continuous time. We use $R_L$ for the underlying dynamics, $S_L\varphi$
for the additive observable (with $\varphi=f$ in the time-one setting),
and $\Sigma>0$ for the corresponding asymptotic covariance. Define
\[
 \Phi_L^{a,b}(\theta)
   =\mu\left(a\,e^{i\langle\theta,S_L\varphi\rangle}
                       (b\circ R_L)\right).
\]
The polynomials $P_j$ and the coefficients $Q_j$ are those of
\eqref{common:formal} and \eqref{common:Q}; in particular, they are computed
using the appropriate time domain and covariance for the system in question.

\subsection{Fourier inversion and fixed-order expansions}
\label{sec:inversion-expansion}

\begin{proposition}[Fixed-order Edgeworth expansions]\label{ch7:prop:fourier}
Consider the nilmanifold automorphisms, homogeneous flows, 
and homogeneous time-one maps described in \S \ref{nil:application} 
and \ref{flow:application} under their respective assumptions.
Let $\varphi$ be the corresponding smooth centered $\R^d$-valued observable,
and assume that its asymptotic covariance matrix $\Sigma$ is positive definite.

Fix $N\in\N$ and $a,b\in C^\infty(M,\C)$.
Then the following statements hold.

\begin{enumerate}[label=\textup{(\arabic*)},leftmargin=*]
\item Suppose that one of the following conditions is satisfied:
\begin{itemize}
\item[(a)] the system is an ergodic nilmanifold automorphism;
\item[(b)] the system is an {essentially} accessible homogeneous flow 
and its observable $\varphi$ satisfies \textup{(D)};
\item[(c)] the system is the time-one map of an essentially accessible homogeneous flow 
and its observable $f$ satisfies \textup{(D$_1$)}; 
\item[(d)] the system is a homogeneous flow or its time-one map with $H\ne G$.
\end{itemize}
Then, for every $\psi\in\Sch(\R^d)$, there exists $C_{N,a,b,\psi}>0$ such that
\begin{align}\label{ch7:eq:edgeworth}
\sup_{z\in\R^d}
\left|L^{d/2}\mu\left(a(b\circ R_L)\psi(S_L\varphi-\sqrt L\,z)\right)
-\sum_{j=0}^N L^{-j/2}Q_j(z)\right| 
\leq C_{N,a,b,\psi}L^{-(N+1)/2}
\end{align}
for all sufficiently large admissible observation lengths $L$.

\item Suppose that the system is an essentially accessible
homogeneous flow with an observable $\varphi$ satisfying \textup{(NA)}, 
or the time-one map of an essentially accessible
homogeneous flow with an observable $f$ satisfying \textup{(NA$_1$)}. 
Then \eqref{ch7:eq:edgeworth} holds for every $\psi\in\Sch(\R^d)$ 
whose Fourier transform has compact support.
\end{enumerate}

In both cases, the coefficients $Q_j$ are 
defined by \eqref{common:formal}--\eqref{common:Q}
using the observable, time domain, and covariance matrix corresponding
to the system under consideration. 
\end{proposition}

\begin{proof}
Throughout the proof, $L=n\in\N$ in discrete time
and $L=T>0$ in continuous time.
We use the notation $R_L$, $S_L\varphi$, and $\Phi_L^{a,b}$ introduced
at the beginning of this section.
For time-one maps, $\varphi$ denotes the corresponding observable $f$.
Let $\varepsilon=L^{-1/2}$.

By applying Fourier inversion and
making the change of variables $\xi=\sqrt L\,\theta$, we obtain
\begin{align}
 L^{d/2}\mu\left(a(b\circ R_L) \psi(S_L\varphi-\sqrt L\,z)\right)
 &=\frac{L^{d/2}}{(2\pi)^d}\int_{\R^d}e^{-i\sqrt L\,\theta\cdot z}
      \mathcal{F}\psi(\theta)\Phi_L^{a,b}(\theta)\,\rd\theta\nonumber\\
 &=\frac{1}{(2\pi)^d}
   \int_{\R^d}e^{-i\xi\cdot z}\mathcal{F}\psi\left(\frac{\xi}{\sqrt L}\right)
      \Phi_L^{a,b}\left(\frac{\xi}{\sqrt L}\right)\,\rd\xi.
      \label{common:eq:fourier-inversion}
\end{align}
Both integrals are absolutely convergent,
since $\mathcal{F}\psi\in L^1(\R^d)$ and
$|\Phi_L^{a,b}(\theta)| \leq \|a\|_\infty\|b\|_\infty$
for all $\theta\in\R^d$.
Fix $M_*=(d+N+2)/2$.
By applying Proposition \ref{nil:prop:blocks} in discrete time
and Proposition \ref{flow:prop:blocking} in continuous time,
there exist $A_{M_*},c_{M_*},C_{M_*,a,b}>0$ such that
\begin{align}\label{ch7:eq:middle-estimate}
|\Phi_L^{a,b}(\theta)|\leq C_{M_*,a,b}L^{-M_*} \quad \text{whenever} \quad
A_{M_*} \sqrt{\frac{\log L}{L}} \le|\theta| \le\frac{c_{M_*}}{\log L},
\end{align}
for all sufficiently large admissible $L$.

Choose a fixed constant $A_N\geq A_{M_*}$ and set
$\Lambda_L=A_N\sqrt{\log L}$.
Since $\Lambda_L=o(L^{1/10})$
and $\displaystyle \frac{\Lambda_L}{\sqrt L}=o\left(\frac1{\log L}\right)$,
the central expansion holds uniformly for $|\xi|\leq\Lambda_L$,
and for all sufficiently large $L$,
the following three frequency regions cover $\R^d$:
\begin{align}
|\theta| \leq \frac{\Lambda_L}{\sqrt L},\quad
\frac{\Lambda_L}{\sqrt L}<|\theta|\leq \frac{c_{M_*}}{\log L},\quad
|\theta|>\frac{c_{M_*}}{\log L}.
\end{align}

We estimate their contributions separately.
This leads to the following three steps.

\smallskip\noindent
{\bf Step 1. The central region: $|\theta| \leq \Lambda_L /\sqrt L$.}

By Proposition \ref{nil:prop:central} in discrete time,
and Proposition \ref{flow:prop:central} in continuous time, we have,
uniformly for $|\xi|\le\Lambda_L$,
\begin{align}\label{ch7:eq:central-use}
\Phi_L^{a,b}(\varepsilon\xi)
=e^{-\xi^{\mathsf T}\Sigma\xi/2} \sum_{k=0}^N \varepsilon^kP_k(i\xi)
+\mathcal R_{L,N}(\xi),
\end{align}
where
\begin{align}\label{ch7:prop:fourier-(1)}
|\mathcal R_{L,N}(\xi)|
\leq C_{N,a,b}\varepsilon^{N+1}(1+|\xi|^{3N+3})e^{-c|\xi|^2}
+C_{N,a,b}e^{-cL^{1/5}}.
\end{align}
Since $|\mathcal{F}\psi(\varepsilon\xi)|\le\|\psi\|_{L^1}$, we obtain
\begin{align}\label{ch7:prop:fourier-(2)}
\int_{|\xi|\le\Lambda_L} |\mathcal{F}\psi(\varepsilon\xi)|
|\mathcal R_{L,N}(\xi)|\,\rd\xi
&\leq C_{N,a,b,\psi}\varepsilon^{N+1} \int_{\R^d}
(1+|\xi|^{3N+3})e^{-c|\xi|^2}\,\rd\xi
+C_{N,a,b,\psi}\Lambda_L^de^{-cL^{1/5}}\nonumber\\
&=O_{N,a,b,\psi}(\varepsilon^{N+1}).
\end{align}

We next expand $\mathcal{F}\psi(\varepsilon\xi)$.
For each multi-index $\alpha\in\Z_{\geq0}^d$, write
\[
m_\alpha(\psi)
=\int_{\R^d}y^\alpha\psi(y)\,\rd y.
\]
Since $\psi$ is a Schwartz function, differentiation
under the integral sign gives
\[
\partial^\alpha\mathcal{F}\psi(\xi)
=\int_{\R^d}(-iy)^\alpha
e^{-i\langle\xi,y\rangle}\psi(y)\,\rd y.
\]
In particular, evaluating at $\xi=\mathbf{0}$, we obtain
$\partial^\alpha\mathcal{F}\psi(\mathbf{0})=(-i)^{|\alpha|}m_\alpha(\psi)$.
Moreover, we have
\[
\|\partial^\alpha\mathcal{F}\psi\|_\infty
\leq\int_{\R^d}|y^\alpha\psi(y)|\,\rd y
<\infty.
\]
Thus, applying the Taylor theorem of order $N$ to $\mathcal{F}\psi$
at $\mathbf{0}$, we obtain
\begin{align}
\mathcal{F}\psi(\varepsilon\xi)
&=\sum_{|\alpha|\leq N}\frac{\partial^\alpha\mathcal{F}\psi(\mathbf{0})}
{\alpha!}(\varepsilon\xi)^\alpha
+O_{N,\psi}\left(\varepsilon^{N+1}|\xi|^{N+1}\right)\nonumber\\
&=\sum_{|\alpha|\leq N}\varepsilon^{|\alpha|}
\frac{m_\alpha(\psi)}{\alpha!}(-i\xi)^\alpha
+O_{N,\psi}\left(\varepsilon^{N+1}|\xi|^{N+1}\right).
\label{ch7:eq:window-taylor}
\end{align}

We now multiply the polynomial parts of \eqref{ch7:eq:central-use} and
\eqref{ch7:eq:window-taylor}. This gives
\begin{align}
&e^{-\xi^{\mathsf T}\Sigma\xi/2}
\left(\sum_{k=0}^{N}\varepsilon^k P_k(i\xi)\right)
\left(\sum_{|\alpha|\leq N}\varepsilon^{|\alpha|}
\frac{m_\alpha(\psi)}{\alpha!}(-i\xi)^\alpha\right)\\
=& e^{-\xi^{\mathsf T}\Sigma\xi/2}
\sum_{k=0}^{N}\sum_{|\alpha|\leq N}
\varepsilon^{k+|\alpha|}\frac{m_\alpha(\psi)}{\alpha!}
(-i\xi)^\alpha P_k(i\xi).
\end{align}
Since each term in the above sum is of order $\varepsilon^{k+|\alpha|}$,
we split the sum according to whether $k+|\alpha|\leq N$
or $k+|\alpha|\geq N+1$.

Collecting all terms of order at most $N$ in
$\varepsilon$, we obtain
\begin{align}
\label{ch7:prop:fourier-(3)}
e^{-\xi^{\mathsf T}\Sigma\xi/2}
\sum_{k=0}^{N}
\sum_{|\alpha|\leq N-k}
\varepsilon^{k+|\alpha|}
\frac{m_\alpha(\psi)}{\alpha!}
(-i\xi)^\alpha P_k(i\xi).
\end{align}
The remaining terms all contain a factor
$\varepsilon^{k+|\alpha|}$ with $k+|\alpha|\geq N+1$,
and will be included in the remainder.

We next estimate the contributions of the Taylor remainder in \eqref{ch7:eq:window-taylor}
and the higher-order products with $k+|\alpha|\geq N+1$.
Let $r_{N,\psi}(\varepsilon,\xi)$ denote the Taylor
remainder in \eqref{ch7:eq:window-taylor}, so that
\[
|r_{N,\psi}(\varepsilon,\xi)|
\leq C_{N,\psi}\varepsilon^{N+1}|\xi|^{N+1}.
\]
Since $P_0,\ldots,P_N$ are fixed polynomials
and $0<\varepsilon\leq1$, there exists a fixed
integer $D_N\geq0$ such that
\begin{align}\label{ch7:prop:fourier-(4)}
\sum_{k=0}^{N}\varepsilon^k|P_k(i\xi)|
\leq \sum_{k=0}^{N}|P_k(i\xi)|
\leq C_{N,a,b}(1+|\xi|^{D_N}).
\end{align}
Write $\lambda_\Sigma=\lambda_{\min}(\Sigma)>0$ for brevity. We obtain 
\begin{align}
\left|e^{-\xi^{\mathsf T}\Sigma\xi/2}
\sum_{k=0}^{N}\varepsilon^k P_k(i\xi)
r_{N,\psi}(\varepsilon,\xi)\right|
&\leq C_{N,a,b,\psi}\varepsilon^{N+1}
|\xi|^{N+1}(1+|\xi|^{D_N}) e^{-\lambda_\Sigma|\xi|^2/2}\\
&\leq C_{N,a,b,\psi}\varepsilon^{N+1}
(1+|\xi|^{D_N+N+1})e^{-\lambda_\Sigma|\xi|^2/2}.
\end{align}
Thus, the contribution of the Taylor remainder
to the integral over $|\xi|\leq\Lambda_L$ is
$O_{N,a,b,\psi}(\varepsilon^{N+1})$.

On the other hand, for the remaining products
with $k+|\alpha|\geq N+1$, since
$0<\varepsilon\leq1$, we have
$\varepsilon^{k+|\alpha|} \leq\varepsilon^{N+1}$.
Consequently, using $|\alpha|\leq N$ and \eqref{ch7:prop:fourier-(4)}, we obtain
\begin{align}
e^{-\xi^{\mathsf T}\Sigma\xi/2}
\sum_{\substack{0\leq k\leq N,\ |\alpha|\leq N\\k+|\alpha|\geq N+1}}
\varepsilon^{k+|\alpha|}
\left|\frac{m_\alpha(\psi)}{\alpha!}(-i\xi)^\alpha P_k(i\xi)\right|
&\leq C_{N,a,b,\psi}\varepsilon^{N+1} (1+|\xi|^N)
\sum_{k=0}^N|P_k(i\xi)|e^{-c|\xi|^2}\\
&\leq C_{N,a,b,\psi}\varepsilon^{N+1} (1+|\xi|^{D_N+N})e^{-c|\xi|^2}.
\end{align}
Since the right-hand side is integrable over $\R^d$,
these higher-order terms contribute at most
$O_{N,a,b,\psi}(\varepsilon^{N+1})$ to the integral
over $|\xi|\leq\Lambda_L$.

Combining \eqref{ch7:eq:central-use} with
\eqref{ch7:eq:window-taylor}, and separating the
terms according to their total order in $\varepsilon$, we obtain,
\begin{align}
&\int_{|\xi|\leq\Lambda_L}
\left|\mathcal{F}\psi(\varepsilon\xi)\Phi_L^{a,b}(\varepsilon\xi)
-e^{-\xi^{\mathsf T}\Sigma\xi/2}\sum_{k+|\alpha|\leq N}
\varepsilon^{k+|\alpha|}\frac{m_\alpha(\psi)}{\alpha!}
(-i\xi)^\alpha P_k(i\xi)\right|\,\rd\xi\\
\leq & \int_{|\xi|\leq\Lambda_L}
|\mathcal{F}\psi(\varepsilon\xi)||\mathcal R_{L,N}(\xi)|\,\rd\xi\\
&\quad+ \int_{|\xi|\leq\Lambda_L} e^{-\xi^{\mathsf T}\Sigma\xi/2}
\sum_{k=0}^{N}\varepsilon^k|P_k(i\xi)|
|r_{N,\psi}(\varepsilon,\xi)|\,\rd\xi\\
&\quad+\int_{|\xi|\leq\Lambda_L}e^{-\xi^{\mathsf T}\Sigma\xi/2}
\sum_{\substack{0\leq k\leq N,\ |\alpha|\leq N\\
k+|\alpha|\geq N+1}}\varepsilon^{k+|\alpha|}
\left|\frac{m_\alpha(\psi)}{\alpha!}
(-i\xi)^\alpha P_k(i\xi)\right|\,\rd\xi\\
\leq & C_{N,a,b,\psi}\varepsilon^{N+1}.
\end{align}

We now extend the integrals of the retained terms in \eqref{ch7:prop:fourier-(3)}
from $|\xi|\leq \Lambda_L$ to all of $\R^d$.
Since $\xi^{\mathsf T}\Sigma\xi \geq \lambda_\Sigma|\xi|^2$,
for every fixed polynomial $H$ and every $\Lambda\geq1$, we have 
\[
\int_{|\xi|>\Lambda}|H(\xi)|e^{-\xi^{\mathsf T}\Sigma\xi/2}\,\rd\xi
\leq C_H e^{-\lambda_\Sigma\Lambda^2/4},
\]
where $\displaystyle C_H=\int_{\R^d}|H(\xi)|e^{-\lambda_\Sigma|\xi|^2/4}\,\rd\xi<\infty$.
There are only finitely many polynomials in \eqref{ch7:prop:fourier-(3)}.
We may therefore choose $A_N$ sufficiently large,
while keeping $A_N\geq A_{M_*}$, so that
\begin{align}
\int_{|\xi|>\Lambda_L}e^{-\xi^{\mathsf T}\Sigma\xi/2}\sum_{k+|\alpha|\leq N}
\left|\frac{m_\alpha(\psi)}{\alpha!}(-i\xi)^\alpha P_k(i\xi)\right|\,\rd\xi
\leq C_{N,a,b,\psi}L^{-(N+1)/2}.
\end{align}

Since $|e^{-i\xi\cdot z}|=1$ for every $\xi,z\in\R^d$,
combining the preceding $L^1$ estimate for the difference between
$\mathcal{F}\psi(\varepsilon\xi)\Phi_L^{a,b}(\varepsilon\xi)$
and \eqref{ch7:prop:fourier-(3)}, we obtain, uniformly for $z\in\R^d$,
\begin{align}
&\frac{1}{(2\pi)^d}\int_{|\xi|\leq\Lambda_L}e^{-i\xi\cdot z}
\mathcal{F}\psi(\varepsilon\xi)\Phi_L^{a,b}(\varepsilon\xi)\,\rd\xi\nonumber\\
=&\frac{1}{(2\pi)^d}\int_{\R^d}e^{-i\xi\cdot z}e^{-\xi^{\mathsf T}\Sigma\xi/2}
\sum_{k+|\alpha|\leq N}\varepsilon^{k+|\alpha|}
\frac{m_\alpha(\psi)}{\alpha!}(-i\xi)^\alpha P_k(i\xi)\,\rd\xi
+O_{N,a,b,\psi}(\varepsilon^{N+1}).
\label{ch7:prop:fourier-(5)}
\end{align}

Let $\nabla_z=(\partial_{z_1},\ldots,\partial_{z_d})^{\mathsf T}$
denote the gradient with respect to $z$. Recall that
\[
 g_\Sigma(z)=\frac{\exp(-z^{\mathsf T}\Sigma^{-1}z/2)}
 {(2\pi)^{d/2}(\det\Sigma)^{1/2}}.
\]
Since $\Sigma^{-1}$ is symmetric, we have
$\nabla_z(z^{\mathsf T}\Sigma^{-1}z)=2\Sigma^{-1}z$.
Thus,
\begin{align}
\nabla_z g_\Sigma(z)
=-\frac12 g_\Sigma(z)\nabla_z(z^{\mathsf T}\Sigma^{-1}z)
=-\Sigma^{-1}z\,g_\Sigma(z).
\end{align}
Consequently, $z\,g_\Sigma(z)=-\Sigma\nabla_z g_\Sigma(z)$.
Since $g_\Sigma$ is a Schwartz function, we derive
\begin{align}
\nabla_\xi\mathcal F(g_\Sigma)(\xi)
&=-i\int_{\R^d}e^{-i\xi\cdot z}z\,g_\Sigma(z)\,\rd z
=i\Sigma\int_{\R^d}e^{-i\xi\cdot z}\nabla_z g_\Sigma(z)\,\rd z\\
&=-i\Sigma\int_{\R^d}\left(\nabla_z e^{-i\xi\cdot z}\right)
g_\Sigma(z)\,\rd z
=-\Sigma\xi\int_{\R^d}
e^{-i\xi\cdot z}g_\Sigma(z)\,\rd z\\
&=-\Sigma\xi\,\mathcal F g_\Sigma(\xi).
\end{align}
Since $\Sigma$ is symmetric, we have
$\nabla_\xi(\xi^{\mathsf T}\Sigma\xi)=2\Sigma\xi$.
Thus, we obtain
\begin{align}
\nabla_\xi\left(e^{\xi^{\mathsf T}\Sigma\xi/2}
\mathcal F(g_\Sigma)(\xi)\right)
=e^{\xi^{\mathsf T}\Sigma\xi/2}
\left(\Sigma\xi\,\mathcal F(g_\Sigma)(\xi)
+\nabla_\xi\mathcal F(g_\Sigma)(\xi)\right)
=\mathbf{0}.
\end{align}
Since $\R^d$ is connected, the function
$e^{\xi^{\mathsf T}\Sigma\xi/2} \mathcal F(g_\Sigma)(\xi)$
is constant on $\R^d$. Moreover, since
\[
\mathcal F(g_\Sigma)(\mathbf{0})=\int_{\R^d}g_\Sigma(z)\,\rd z=1,
\]
we conclude that
$\displaystyle \mathcal F(g_\Sigma)(\xi)=e^{-\xi^{\mathsf T}\Sigma\xi/2}$.
By Fourier inversion and the evenness of $\mathcal F(g_\Sigma)$, we obtain
\begin{align}
g_\Sigma(z)
&=\frac{1}{(2\pi)^d}
\int_{\R^d}e^{i\xi\cdot z}\mathcal F(g_\Sigma)(\xi)\,\rd\xi
=\frac{1}{(2\pi)^d}
\int_{\R^d}e^{-i\xi\cdot z}\mathcal F(g_\Sigma)(-\xi)\,\rd\xi\\
&=\frac{1}{(2\pi)^d}
\int_{\R^d}e^{-i\xi\cdot z}e^{-\xi^{\mathsf T}\Sigma\xi/2}\,\rd\xi.
\end{align}

Since $\Sigma$ is positive definite and $P_k$ is a polynomial, the function
$|\xi|^{|\alpha|}|P_k(i\xi)|e^{-\xi^{\mathsf T}\Sigma\xi/2}$
is integrable over $\R^d$.
Thus, we obtain
\begin{align}
\partial_z^\alpha\left(P_k(-\partial_z)g_\Sigma(z)\right)
=\frac{1}{(2\pi)^d} \int_{\R^d}e^{-i\xi\cdot z}
e^{-\xi^{\mathsf T}\Sigma\xi/2}(-i\xi)^\alpha P_k(i\xi)\,\rd\xi.
\end{align}
Consequently, grouping the terms according to
$j=k+|\alpha|$ and using \eqref{common:Q},
the main term on the right-hand side
of \eqref{ch7:prop:fourier-(5)} equals
\begin{align}
\sum_{k+|\alpha|\leq N}\varepsilon^{k+|\alpha|}
\frac{m_\alpha(\psi)}{\alpha!}
\partial_z^\alpha\left(P_k(-\partial_z)g_\Sigma(z)\right)
=\sum_{j=0}^{N}\varepsilon^j Q_j(z).
\end{align}
Thus, by \eqref{ch7:prop:fourier-(5)} and
$\varepsilon=L^{-1/2}$, we obtain, uniformly for $z\in\R^d$,
\begin{align}
\frac{1}{(2\pi)^d}\int_{|\xi|\leq\Lambda_L}
e^{-i\xi\cdot z}\mathcal{F}\psi(\varepsilon\xi)
\Phi_L^{a,b}(\varepsilon\xi)\,\rd\xi
=\sum_{j=0}^{N}L^{-j/2}Q_j(z)+O_{N,a,b,\psi}\left(L^{-(N+1)/2}\right).
\end{align}

\smallskip\noindent
{\bf Step 2. The intermediate region:
$\Lambda_L/\sqrt L<|\theta|\leq c_{M_*}/\log L$.}

Recall that $\Lambda_L=A_N\sqrt{\log L}$ and
$A_N\geq A_{M_*}$. Thus, throughout this region, we have
\[
A_{M_*}\sqrt{\frac{\log L}{L}}
\leq A_N\sqrt{\frac{\log L}{L}}
=\frac{\Lambda_L}{\sqrt L}
<|\theta|
\leq\frac{c_{M_*}}{\log L}.
\]
Using \eqref{common:eq:fourier-inversion} and
\eqref{ch7:eq:middle-estimate}, we obtain
\begin{align}
\left|\frac{L^{d/2}}{(2\pi)^d}\int_{\frac{\Lambda_L}{\sqrt L}<|\theta|
\leq\frac{c_{M_*}}{\log L}}e^{-i\sqrt L\,\theta\cdot z}
\mathcal{F}\psi(\theta)\Phi_L^{a,b}(\theta)\,\rd\theta\right|
&\leq \frac{L^{d/2}}{(2\pi)^d}\int_{\frac{\Lambda_L}{\sqrt L}<|\theta|
\leq\frac{c_{M_*}}{\log L}}|\mathcal{F}\psi(\theta)|
|\Phi_L^{a,b}(\theta)|\,\rd\theta\\
&\leq C_{M_*,a,b}L^{d/2-M_*}\int_{\R^d}|\mathcal{F}\psi(\theta)|\,\rd\theta\\
&\leq C_{M_*,a,b,\psi}L^{d/2-M_*},
\end{align}
where the last inequality follows from the fact
that $\mathcal{F}\psi$ is a Schwartz function and
hence belongs to $L^1(\R^d)$.
By the choice of $M_*$, we obtain, uniformly for $z\in\R^d$,
\[
\frac{L^{d/2}}{(2\pi)^d}\int_{\frac{\Lambda_L}{\sqrt L}<|\theta|
\leq\frac{c_{M_*}}{\log L}} e^{-i\sqrt L\,\theta\cdot z}
\mathcal{F}\psi(\theta)\Phi_L^{a,b}(\theta)\,\rd\theta
=O_{N,a,b,\psi}\left(L^{-(N+1)/2}\right).
\]

\smallskip\noindent
{\bf Step 3. Twisted frequencies and the Fourier tail:
$|\theta|>c_{M_*}/\log L$}

For a homogeneous flow or time-one map with $H\ne G$,
Proposition \ref{ea:prop:twist} gives
\[
\sup_{c_{M_*}/\log L\leq|\theta|\leq L}
|\Phi_L^{a,b}(\theta)|
\leq C_{N,a,b}L^{-M_*}
\]
for all sufficiently large $L$.
Consequently,
\[
\frac{L^{d/2}}{(2\pi)^d}
\int_{c_{M_*}/\log L<|\theta|\leq L}
|\mathcal F\psi(\theta)||\Phi_L^{a,b}(\theta)|\,\rd\theta
\leq C_{N,a,b}L^{d/2-M_*}\|\mathcal F\psi\|_{L^1}.
\]
For the remaining frequencies $|\theta|>L$, use
$|\Phi_L^{a,b}(\theta)|\leq\|a\|_\infty\|b\|_\infty$.
Since $\mathcal F\psi$ is a Schwartz function, we have 
\[
|\mathcal F\psi(\theta)|
\leq C_{N,\psi}(1+|\theta|)^{-d-M_*}.
\]
It follows that
\[
\frac{L^{d/2}}{(2\pi)^d}
\int_{|\theta|>L}
|\mathcal F\psi(\theta)||\Phi_L^{a,b}(\theta)|\,\rd\theta
\leq C_{N,a,b,\psi}L^{d/2}
\int_{|\theta|>L}(1+|\theta|)^{-d-M_*}\,\rd\theta
\leq C_{N,a,b,\psi}L^{d/2-M_*}.
\]
Since $d/2-M_*=-(N+2)/2$, both contributions are
$O_{N,a,b,\psi}(L^{-(N+1)/2})$.
These estimates are uniform in $z$. 
Together with Steps 1 and 2, they prove
\eqref{ch7:eq:edgeworth} for $H\ne G$ and every
$\psi\in\Sch(\R^d)$.
For the remaining homogeneous cases in Step 3, we assume $H=G$.

\smallskip\noindent
{\bf Case (1): General Schwartz test functions.}
By Proposition \ref{nil:prop:twisted}, Theorem \ref{flow:thm:twisted},
and Proposition \ref{timeone:prop:twisted},
the corresponding system admits constants $A_*,B_*,\nu_*,c_*,\gamma_*>0$
such that, for $\theta\ne0$,
\begin{align}\label{ch7:prop:fourier-(6)}
|\Phi_L^{a,b}(\theta)|
\leq C_{a,b}R^{B_*}d_\theta^{-1}e^{-\gamma_*Ld_\theta},\quad
R=2+|\theta|,\quad
d_\theta=c_*R^{-A_*}\min(1,|\theta|^{\nu_*}).
\end{align}
The constants and exponents may differ between the three systems,
but they are fixed for the system under consideration.

First, suppose that $c_{M_*}/\log L\le|\theta|\le1$.
Combining this assumption with $2\leq R\leq 3$ and \eqref{ch7:prop:fourier-(6)}, we obtain
\[
|\Phi_L^{a,b}(\theta)|
\leq C_{N,a,b}(\log L)^{\nu_*}
\exp\left(-\frac{c_N L}{(\log L)^{\nu_*}}\right).
\]
Using the first identity in \eqref{common:eq:fourier-inversion}, we derive
\begin{align}
&\left|\frac{L^{d/2}}{(2\pi)^d}
\int_{\frac{c_{M_*}}{\log L}\leq|\theta|\leq1}
e^{-i\sqrt L\,\theta\cdot z}
\mathcal{F}\psi(\theta)
\Phi_L^{a,b}(\theta)\,\rd\theta\right|\\
\leq & \frac{L^{d/2}}{(2\pi)^d}
\int_{\frac{c_{M_*}}{\log L}\leq|\theta|\leq1}
|\mathcal{F}\psi(\theta)|
|\Phi_L^{a,b}(\theta)|\,\rd\theta\\
\leq & C_{N,a,b} L^{d/2}(\log L)^{\nu_*}
\exp\left(-\frac{c_N L}{(\log L)^{\nu_*}}\right)
\int_{\R^d}|\mathcal{F}\psi(\theta)|\,\rd\theta.
\end{align}
Since $\mathcal{F}\psi\in L^1(\R^d)$, we conclude that
for every fixed $H>0$, uniformly for $z\in\R^d$,
\[
\frac{L^{d/2}}{(2\pi)^d}
\int_{\frac{c_{M_*}}{\log L}\leq|\theta|\leq1}
e^{-i\sqrt L\,\theta\cdot z}
\mathcal{F}\psi(\theta)
\Phi_L^{a,b}(\theta)\,\rd\theta
=O_{H,N,a,b,\psi} (L^{-H}).
\]

Next, choose a fixed number $0<\kappa< 1/(2A_*)$.
On the region $\displaystyle 1\le|\theta|\leq L^\kappa$, we have
$R=2+|\theta|\leq3L^\kappa$ and
$\min(1,|\theta|^{\nu_*})=1$.
Consequently, \eqref{ch7:prop:fourier-(6)} gives
\begin{align}
|\Phi_L^{a,b}(\theta)|
\leq C_{a,b}R^{B_*}d_\theta^{-1}e^{-\gamma_*Ld_\theta}
\leq C_{a,b}L^{\kappa(A_*+B_*)}
\exp\left(-cL^{1-A_*\kappa}\right).
\end{align}
Therefore, we conclude that
\begin{align}
&\left|\frac{L^{d/2}}{(2\pi)^d}
\int_{1\leq|\theta|\leq L^\kappa}
e^{-i\sqrt L\,\theta\cdot z}
\mathcal{F}\psi(\theta)
\Phi_L^{a,b}(\theta)\,\rd\theta\right|\\
\leq & \frac{L^{d/2}}{(2\pi)^d}
\int_{1\leq|\theta|\leq L^\kappa}
|\mathcal{F}\psi(\theta)|
|\Phi_L^{a,b}(\theta)|\,\rd\theta\\
\leq & C_{a,b}L^{d/2+\kappa(A_*+B_*)}
\exp\left(-cL^{1-A_*\kappa}\right)
\int_{\R^d}|\mathcal{F}\psi(\theta)|\,\rd\theta.
\end{align}
Since $1-A_*\kappa>1/2$ and $\mathcal F\psi\in L^1(\R^d)$,
the preceding upper bound is $O_{H,a,b,\psi}(L^{-H})$ for every fixed $H>0$.
Consequently, uniformly for $z\in\R^d$, we have
\[
\frac{L^{d/2}}{(2\pi)^d}
\int_{1\leq|\theta|\leq L^\kappa}e^{-i\sqrt L\,\theta\cdot z}
\mathcal{F}\psi(\theta)\Phi_L^{a,b}(\theta)\,\rd\theta
=O_{H,a,b,\psi}(L^{-H}).
\]

Finally, we consider the case $\displaystyle |\theta|>L^\kappa$.

Since $\mathcal{F}\psi$ is Schwartz, for every $H>d$,
there exists $C_{H,\psi}>0$ such that
\[
|\mathcal{F}\psi(\theta)| \leq C_{H,\psi}(1+|\theta|)^{-H}.
\]
Therefore, we obtain
\begin{align}
L^{d/2}\int_{|\theta|>L^\kappa}
|\mathcal{F}\psi(\theta)||\Phi_L^{a,b}(\theta)|\,\rd\theta
&\leq C_{H,\psi} L^{d/2}
\int_{|\theta|>L^\kappa}(1+|\theta|)^{-H}\,\rd\theta \|a\|_\infty\|b\|_\infty \\
&\leq C_{H,a,b,\psi}
L^{d/2+\kappa(d-H)}.
\end{align}
Choose $H$ sufficiently large that
$\displaystyle \frac d2+\kappa(d-H) \leq -\frac{N+1}{2}$.
Consequently,
\[
\frac{L^{d/2}}{(2\pi)^d}
\int_{|\theta|>L^\kappa}
e^{-i\sqrt L\,\theta\cdot z}
\mathcal{F}\psi(\theta)
\Phi_L^{a,b}(\theta)\,\rd\theta
=O_{N,a,b,\psi}\left(L^{-(N+1)/2}\right),
\]
uniformly for $z\in\R^d$.
Taking $H=(N+1)/2$ in the estimates over
\[
\frac{c_{M_*}}{\log L}<|\theta|\leq1
\quad\text{and}\quad
1<|\theta|\leq L^\kappa,
\]
and combining them with the preceding estimate
over $|\theta|>L^\kappa$, we obtain
\begin{align}
&\left|\frac{L^{d/2}}{(2\pi)^d}
\int_{|\theta|>\frac{c_{M_*}}{\log L}}
e^{-i\sqrt L\,\theta\cdot z}
\mathcal{F}\psi(\theta)
\Phi_L^{a,b}(\theta)\,\rd\theta\right|\\
\leq & \frac{L^{d/2}}{(2\pi)^d}
\left(\int_{\frac{c_{M_*}}{\log L}<|\theta|\leq1}
+\int_{1<|\theta|\leq L^\kappa}
+\int_{|\theta|>L^\kappa}\right)
|\mathcal{F}\psi(\theta)|
|\Phi_L^{a,b}(\theta)|\,\rd\theta\\
\leq & C_{N,a,b,\psi}L^{-(N+1)/2}.
\end{align}
The estimate is uniform for $z\in\R^d$,
since the right-hand side is independent of $z$.

\smallskip\noindent
{\bf Case (2): Schwartz test functions with
compactly supported Fourier transforms.}
Suppose now that $\mathcal{F}\psi$ has compact support.
Fix $K\geq1$ such that
\[
\operatorname{supp}\mathcal{F}\psi
\subseteq\{\theta\in\R^d:|\theta|\leq K\}.
\]
Since $\mathcal{F}\psi(\theta)=0$ for $|\theta|>K$,
it suffices to estimate $|\Phi_L^{a,b}(\theta)|$
on the frequency range $0<|\theta|\leq K$.

For homogeneous flows satisfying \textup{(NA)},
we apply Proposition \ref{flow:prop:compact_frequency},
while for homogeneous time-one maps satisfying \textup{(NA$_1$)},
we apply part (ii) of Proposition \ref{timeone:prop:twisted}.
Since $R=2+|\theta|\leq2+K$, the polynomial factors
in the corresponding correlation estimates can be
absorbed into the constant $C_{a,b,K}$.
Thus, there exist constants $c_K,\gamma_K,C_{a,b,K}>0$ and $\nu>0$ such that
\begin{align}\label{ch7:prop:fourier-(8)}
|\Phi_L^{a,b}(\theta)|
\leq C_{a,b,K}d_{K,\theta}^{-1}
e^{-\gamma_KLd_{K,\theta}},\quad
d_{K,\theta}=c_K\min(1,|\theta|^\nu), \quad
0<|\theta|\leq K.
\end{align}
Here the exponent $\nu$ is independent of $K$,
and the estimate is uniform for $0<|\theta|\leq K$.

We now consider the remaining frequency range
\[
\frac{c_{M_*}}{\log L}<|\theta|\leq K.
\]
For all sufficiently large $L$, we have $c_{M_*}/\log L\leq1$, and hence
\[
d_{K,\theta}\geq c_Kc_{M_*}^\nu(\log L)^{-\nu}=c'_{K,N}(\log L)^{-\nu}.
\]
Substituting this lower bound into \eqref{ch7:prop:fourier-(8)}, we obtain
\begin{align}
|\Phi_L^{a,b}(\theta)|
\leq C_{a,b,K}d_{K,\theta}^{-1}e^{-\gamma_KLd_{K,\theta}}
\leq C_{N,a,b,K}(\log L)^\nu
\exp\left(-\frac{\gamma_K c'_{K,N} L}{(\log L)^\nu}\right).
\end{align}
Using the first identity in \eqref{common:eq:fourier-inversion}, we obtain
\begin{align}
&\left|\frac{L^{d/2}}{(2\pi)^d}
\int_{\frac{c_{M_*}}{\log L}<|\theta|\leq K}
e^{-i\sqrt L\,\theta\cdot z}
\mathcal{F}\psi(\theta)
\Phi_L^{a,b}(\theta)\,\rd\theta\right|\\
\leq & \frac{L^{d/2}}{(2\pi)^d}
\int_{\frac{c_{M_*}}{\log L}<|\theta|\leq K}
|\mathcal{F}\psi(\theta)|
|\Phi_L^{a,b}(\theta)|\,\rd\theta\\
\leq &
C_{N,a,b,K}L^{d/2}(\log L)^\nu
\exp\left(-\frac{\gamma_Kc'_{K,N} L}{(\log L)^\nu}\right)
\|\mathcal{F}\psi\|_{L^1}.
\end{align}
Since $\mathcal F\psi\in L^1(\R^d)$ and
\[
\frac{L}{(\log L)^{\nu+1}}\to\infty \quad\text{as }L\to\infty,
\]
the preceding upper bound is $O_{N,a,b,\psi}(L^{-(N+1)/2})$.
Consequently, we obtain
\[
\frac{L^{d/2}}{(2\pi)^d}
\int_{\frac{c_{M_*}}{\log L}<|\theta|\leq K}
e^{-i\sqrt L\,\theta\cdot z}
\mathcal{F}\psi(\theta)
\Phi_L^{a,b}(\theta)\,\rd\theta
=
O_{N,a,b,\psi}\left(L^{-(N+1)/2}\right),
\]
uniformly for $z\in\R^d$.
Here the dependence on $K$ is absorbed into the
dependence on $\psi$, since $K$ is fixed once
$\mathcal{F}\psi$ is given.

Finally, since $\mathcal{F}\psi(\theta)=0$ for
$|\theta|>K$, we have
\begin{align}
\frac{L^{d/2}}{(2\pi)^d}
\int_{|\theta|>\frac{c_{M_*}}{\log L}}
e^{-i\sqrt L\,\theta\cdot z}
\mathcal{F}\psi(\theta)
\Phi_L^{a,b}(\theta)\,\rd\theta
&=
\frac{L^{d/2}}{(2\pi)^d}
\int_{\frac{c_{M_*}}{\log L}<|\theta|\leq K}
e^{-i\sqrt L\,\theta\cdot z}
\mathcal{F}\psi(\theta)
\Phi_L^{a,b}(\theta)\,\rd\theta\\
&=
O_{N,a,b,\psi}\left(L^{-(N+1)/2}\right),
\end{align}
uniformly for $z\in\R^d$.
This proves the required estimate in Case \textup{(2)}.

Combining the estimates obtained in Steps 1--3,
and using \eqref{common:eq:fourier-inversion},
we conclude that
\begin{align}
L^{d/2}\mu\left(a(b\circ R_L)\psi(S_L\varphi-\sqrt L\,z)\right)
&=\frac{L^{d/2}}{(2\pi)^d}
\int_{\R^d}e^{-i\sqrt L\,\theta\cdot z}
\mathcal F(\psi)(\theta)\Phi_L^{a,b}(\theta)\,\rd\theta\\
&=\sum_{j=0}^{N}L^{-j/2}Q_j(z)
+O_{N,a,b,\psi}\left(L^{-(N+1)/2}\right),
\end{align}
uniformly for $z\in\R^d$.
Equivalently, there exists a constant $C_{N,a,b,\psi}>0$ such that
\begin{align}
\sup_{z\in\R^d}
\left|L^{d/2}\mu\left(a(b\circ R_L)\psi(S_L\varphi-\sqrt L\,z)\right)
-\sum_{j=0}^{N}L^{-j/2}Q_j(z)\right|
\leq C_{N,a,b,\psi}L^{-(N+1)/2}
\end{align}
for all sufficiently large admissible $L$.
This completes the proof.
\end{proof}

\subsection{Concentration bounds and approximation of test functions}
\label{sec:inversion-leading}

The following lemmas separate the uniform concentration argument from
the two approximation procedures. Only the leading ($N=0$) Fourier
conclusion with a band-limited test function is needed. 
The method is related to the nonlattice local limit argument 
of Stone \cite{Stone65}; see also \cite{DN}.
We use the cube-sum norm defined in \S \ref{app:toral-proofs}. 

\begin{lemma}[Uniform concentration and a window norm]\label{ch7:lem:concentration}
Suppose the order-zero conclusion of Proposition \ref{ch7:prop:fourier}
holds for Schwartz functions with compactly supported Fourier transforms,
specifically when $a=b=1$. 
Then there exists $C>0$ such that for all admissible $L$,
\begin{align}\label{ch7:eq:concentration}
 \sup_{w\in\R^d}L^{d/2} \mu\{S_L\varphi-w\in[0,1]^d\}\leq C.
\end{align}
Moreover, for $a,b\in L^\infty(M,\mu)$ and every Borel
function $\psi:\mathbb R^d\to\mathbb C$ with
$\|\psi\|_{\operatorname{cube}}<\infty$, we have 
\begin{align}\label{common:eq:window-norm}
 \sup_{z\in\R^d}|L^{d/2}\mu\left(a(b\circ R_L) \psi(S_L\varphi-\sqrt L\,z)\right)|
 \leq C\|a\|_\infty\|b\|_\infty \|\psi\|_{\operatorname{cube}}.
\end{align}
\end{lemma}

\begin{proof}
Choose $\delta=1/(4\sqrt d)$ and fix a
nonnegative $\rho\in C_c^\infty(B(0,\delta))$ with
$\displaystyle \int_{\R^d}\rho(\xi)\,\rd\xi=(2\pi)^d$. 
If $F=\mathcal F^{-1}\rho$, then for
$y\in[0,1]^d$,
\begin{align}
|F(y)-1|
\leq \frac{1}{(2\pi)^d}\int_{\R^d}|e^{i\xi\cdot y}-1|\rho(\xi)\,\rd\xi
\leq \frac{1}{(2\pi)^d}\int_{\R^d}|\xi|\,|y|\,\rho(\xi)\,\rd\xi
\leq \delta\sqrt d<\frac{1}{2}.
\end{align}
Thus, $\chi=4|F|^2$ is nonnegative, Schwartz, and at least one on
$[0,1]^d$. Moreover,
$\mathcal F\chi=4(2\pi)^{-d}\rho*\widetilde\rho$, where
$\widetilde\rho(\xi)=\overline{\rho(-\xi)}$, so its Fourier support
lies in $B(0,2\delta)$.

Taking $a=b=1$ and applying the order-zero conclusion to $\chi$, we obtain
\[
\lim_{L\to\infty}\sup_{z\in\R^d}
\left|L^{d/2}\mu\left(\chi(S_L\varphi-\sqrt L\,z)\right)
-\left(\int_{\R^d}\chi(y)\,\rd y\right)g_\Sigma(z)\right|=0.
\]
Since $\Sigma$ is positive definite,
$g_\Sigma$ is a bounded function on $\R^d$.
Therefore, there exists $C>0$ such that 
for all sufficiently large
admissible $L$, we have 
\[
\sup_{z\in\R^d}L^{d/2}\mu\left(\chi(S_L\varphi-\sqrt L\,z)\right)\leq C.
\]
On $0<L\leq L_0$, the
left-hand side is at most $L_0^{d/2}\|\chi\|_\infty$, so enlarging
$C$ covers the remaining times. Taking $z=w/\sqrt L$ and using
$\mathbf 1_{[0,1]^d}\leq\chi$ proves \eqref{ch7:eq:concentration}.

We now establish the window estimate \eqref{common:eq:window-norm}.
For $j\in\Z^d$, let
\[
Q_j=j+[0,1)^d, 
\quad
c_j(\psi)=\sup_{y\in j+[0,1]^d}|\psi(y)|.
\]
Since the cubes $Q_j$ form a disjoint partition of $\R^d$, 
for every $y\in\R^d$, we have 
\[
|\psi(y)|\leq \sum_{j\in\Z^d} c_j(\psi)\mathbf 1_{Q_j}(y).
\]
Fix $z\in\R^d$. Since functions $a,b$ are bounded,
we obtain 
\begin{align}
L^{d/2}\left|\mu\left(a(b\circ R_L)\psi(S_L\varphi-\sqrt L\,z)\right)\right|
&\leq L^{d/2}\|a\|_\infty\|b\|_\infty \mu\left( |\psi(S_L\varphi-\sqrt L\,z)|\right)\\
&\leq \|a\|_\infty\|b\|_\infty \sum_{j\in\Z^d}c_j(\psi)
L^{d/2}\mu\{S_L\varphi-\sqrt L\,z\in Q_j\}.
\end{align}
Since $[0,1)^d\subset[0,1]^d$, 
by applying \eqref{ch7:eq:concentration} with $w=\sqrt L\,z+j$, 
for any $z,j$, we have  
\[
L^{d/2}\mu\{S_L\varphi-\sqrt L\,z\in Q_j \}\leq C
\]
Consequently, we deduce 
\begin{align}
L^{d/2} \left|\mu\left(a(b\circ R_L)\psi(S_L\varphi-\sqrt L\,z)\right)\right|
&\leq C\|a\|_\infty\|b\|_\infty \sum_{j\in\Z^d}
\sup_{y\in j+[0,1]^d}|\psi(y)|\\
&=C\|a\|_\infty\|b\|_\infty \|\psi\|_{\operatorname{cube}}.
\end{align}
Thus, \eqref{common:eq:window-norm} follows from 
taking the supremum over $z\in\R^d$. 
\end{proof}

\begin{lemma}[Approximation of windows and endpoint observables]
\label{ch7:lem:approximation}
Assume the concentration estimate \eqref{common:eq:window-norm},
and suppose that the leading mixing local limit
\[
\lim_{L\to\infty}\sup_{z\in\R^d}
\bigg|L^{d/2}\mu\left(a(b\circ R_L)\psi(S_L\varphi-\sqrt L\,z)\right)
-\mu(a)\mu(b)\left(\int_{\R^d}\psi\right)g_\Sigma(z)\bigg|=0
\]
holds for $a,b\in C^\infty(M,\C)$ and
$\psi\in\Sch(\R^d)$ with compactly supported Fourier transforms.
Then the leading limit holds for
$a,b\in C(M,\C)$ and $\psi\in C_c(\R^d)$.
This convergence is uniform in $z$.
\end{lemma}

\begin{proof}
For convenience, we write
\[
\mathcal I_L^{a,b,\psi}(z)
=L^{d/2}\mu\left(a(b\circ R_L)\psi(S_L\varphi-\sqrt L\,z)\right).
\]

First fix smooth $a,b$ and $\psi\in\Sch(\R^d)$. Choose
$\chi_0\in C_c^\infty(\R^d)$ equal to one in 
a neighborhood of the origin and set
$\mathcal F\psi_R(\theta)=\chi_0(\theta/R)\mathcal F\psi(\theta)$.
Each $\psi_R$ is Schwartz with compact Fourier support. The Leibniz
rule and rapid decay of $\mathcal F\psi$ give $\psi_R\to\psi$ in
the Schwartz topology, so Lemma \ref{ch7:lem:schwartz-cube} yields
\begin{align}\label{ch7:lem:approximation-(1)}
 \|\psi_R-\psi\|_{\operatorname{cube}}+
 \|\psi_R-\psi\|_{L^1}\to0.
\end{align}
It follows from \eqref{common:eq:window-norm} that
\begin{align}\label{ch7:lem:approximation-(2)}
\sup_{z\in\R^d}\left|\mathcal I_L^{a,b,\psi}(z)-\mathcal I_L^{a,b,\psi_R}(z)\right|
\leq C\|a\|_\infty\|b\|_\infty \|\psi-\psi_R\|_{\operatorname{cube}}.
\end{align}
For each fixed $R$, the assumed leading 
mixing local limit applies to $\psi_R$, giving
\begin{align}
\sup_{z\in\R^d} \bigg|\mathcal I_L^{a,b,\psi_R}(z)
-\mu(a)\mu(b)\left(\int_{\R^d}\psi_R\right)g_\Sigma(z)\bigg|
\to 0, \quad \text{as }\, L\to\infty.
\end{align} 
Combining this with \eqref{ch7:lem:approximation-(2)}, 
by taking $L\to\infty$ with fixed $R$, we obtain
\begin{align}
\limsup_{L\to\infty}\sup_{z\in\R^d}
&\bigg|\mathcal I_L^{a,b,\psi}(z)
-\mu(a)\mu(b)\left(\int_{\R^d}\psi\right)g_\Sigma(z)\bigg|\\
&\quad\leq C\|a\|_\infty\|b\|_\infty\|\psi-\psi_R\|_{\operatorname{cube}}
+|\mu(a)\mu(b)|\|g_\Sigma\|_\infty\|\psi-\psi_R\|_{L^1}.
\end{align}
Letting $R\to\infty$ proves the leading limit for all Schwartz windows.

Now take $a,b\in C(M,\C)$ and $\psi\in C_c(\R^d)$. 
Choose $a_m,b_m\in C^\infty(M,\C)$ and 
$\psi_m\in C_c^\infty(\R^d)$ such that
\[
\|a_m-a\|_\infty+\|b_m-b\|_\infty+\|\psi_m-\psi\|_\infty\to 0,
\]
with the supports of $\psi_m$ contained in a fixed compact set. 
 Only finitely many unit cubes meet
this set, so $\|\psi_m-\psi\|_{\operatorname{cube}}+
\|\psi_m-\psi\|_1\to0$. 
By triangle inequality and \eqref{common:eq:window-norm}, 
\begin{align}
\sup_{z\in\R^d} 
\left|\mathcal I_L^{a,b,\psi}(z)-\mathcal I_L^{a_m,b_m,\psi_m}(z)\right|
&\leq C\Big(\|a\|_\infty\|b\|_\infty\|\psi-\psi_m\|_{\operatorname{cube}}\\
&\quad +\|a-a_m\|_\infty\|b\|_\infty \|\psi_m\|_{\operatorname{cube}} 
+\|a_m\|_\infty\|b-b_m\|_\infty\|\psi_m\|_{\operatorname{cube}}\Big),
\end{align}
uniformly for all admissible $L$. 
For each fixed $m$, the conclusion of the first part of the proof 
applies to $(a_m,b_m,\psi_m)$, since $\psi_m\in\Sch(\R^d)$.
Letting $L\to\infty$ and then $m\to\infty$, we obtain
\[
\lim_{L\to \infty}\sup_{z\in\R^d} \bigg|\mathcal I_L^{a,b,\psi}(z)
-\mu(a)\mu(b) \left(\int_{\R^d}\psi\right)g_\Sigma(z)\bigg|= 0.
\]
This completes the proof that the leading mixing local limit
holds uniformly in $z$ for all $a,b\in C(M,\C)$ and $\psi\in C_c(\R^d)$. 
\end{proof}

\subsection{Proofs of the main theorems}\label{ch7:sec:main-proofs}

In this subsection, we complete the proof of Theorems \ref{thm: nil main thm}, 
\ref{flow:thm:main}, and \ref{timeone:thm:main}. 

\begin{proof}[Proof of Theorem \ref{thm: nil main thm}]
The nilmanifold setting satisfies case \textup{(1)(a)} of
Proposition \ref{ch7:prop:fourier}. 
Thus, for all $N\in\N$, $a,b\in C^\infty(M,\C)$ and $\psi\in\Sch(\R^d)$,
\eqref{ch7:eq:edgeworth} yields \eqref{thm: nil main thm-(1)} for all sufficiently large $n$. 
Increasing the constant covers the finitely many smaller $n\geq1$,
since the endpoints, the window, and the coefficients $Q_j$ are bounded. 
The formulas and properties of the coefficients follow
from \eqref{common:formal}--\eqref{common:Q}.

Setting $N=0$ gives the leading mixing local limit \eqref{thm: nil main thm-(2)} 
for $a,b\in C^\infty(M,\C)$ and $\psi\in\Sch(\R^d)$. 
Lemmas \ref{ch7:lem:concentration} and \ref{ch7:lem:approximation} 
extend this result to $a,b\in C(M,\C)$ and $\psi\in C_c(\R^d)$. 
This completes the proof of the theorem. 
\end{proof}

\begin{proof}[Proof of Theorem \ref{flow:thm:main}]
Under \textup{(NA)}, Proposition \ref{ch7:prop:fourier} \textup{(2)} proves part \textup{(ii)}
for every fixed order and every Schwartz function with compactly
supported Fourier transform.
Under \textup{(D)}, Proposition \ref{ch7:prop:fourier} \textup{(1)} 
proves part \textup{(iii)} for arbitrary Schwartz functions.

For part \textup{(i)}, applying part \textup{(ii)}
with $N=0$ and $a=b=1$ gives the hypothesis of
Lemma \ref{ch7:lem:concentration}. 
Combining this with Lemma \ref{ch7:lem:concentration} and 
Lemma \ref{ch7:lem:approximation} 
yields the leading limit for all $a,b\in C(M,\C)$ and $\psi\in C_c(\R^d)$. 
The first stage of Lemma \ref{ch7:lem:approximation} also gives the
leading limit for all Schwartz functions with smooth endpoints.
If $H\ne G$, Proposition \ref{ch7:prop:fourier}\textup{(1)(d)} proves
part \textup{(iv)}, and the same concentration and approximation argument
gives its continuous-test conclusion. Bounds on the compact interval of
remaining times $2\leq T\leq T_0$ follow by enlarging the error constant.
All limits are uniform in $z$.
The coefficient properties follow from \eqref{common:formal}--\eqref{common:Q}.
Thus, the proof is complete.  
\end{proof}

The proof of Theorem \ref{timeone:thm:main} follows the same argument 
as that of Theorem \ref{flow:thm:main}, using the discrete-time formulation 
with an arbitrary $f\in C^{\infty}(M,\mathbb{R}^d)$ and covariance $\Sigma $.

\begin{proof}[Proof of Theorem \ref{timeone:thm:main}]
Under \textup{(NA$_1$)}, Proposition \ref{ch7:prop:fourier} \textup{(2)} gives part \textup{(ii)},
while under \textup{(D$_1$)}, Proposition \ref{ch7:prop:fourier} \textup{(1)} gives part \textup{(iii)}.

For part \textup{(i)}, taking $N=0$ in part \textup{(ii)}
and applying Lemma \ref{ch7:lem:concentration}
and Lemma \ref{ch7:lem:approximation} extends the conclusion 
to $a,b\in C(M,\C)$ and $\psi\in C_c(\R^d)$. 
The first stage of Lemma \ref{ch7:lem:approximation} gives the leading
limit for Schwartz windows with smooth endpoints as well. For $H\ne G$,
Proposition \ref{ch7:prop:fourier}\textup{(1)(d)} and the same approximation
argument prove part \textup{(iv)}. Increasing the constants covers the
finitely many remaining $n\geq2$. This proof uses arbitrary smooth $f$,
not only sampled flow integrals. The convergence is uniform in $z$,
and the coefficients are given by \eqref{common:formal}--\eqref{common:Q},
with the discrete-time observable $f$ and covariance $\Sigma $. 
This finishes the proof.
\end{proof}

\appendix

\begin{center}
{\Large\bfseries Appendix}
\end{center}

\section{Directional exponential mixing in the three settings}\label{sec:directional-inputs}

In this appendix, we state the directional exponential mixing estimates used in the paper.
We first recall the spectral-gap terminology needed in the homogeneous setting. 

\begin{definition}[Spectral gap and strong spectral gap]
A unitary representation $\rho$ of a locally compact
group $H$ on a Hilbert space $\mathcal H$ is said
to have a {\bf spectral gap} if there exist a compact
subset $Q\subset H$ and $\varepsilon>0$ such that
\[
\sup_{h\in Q}\|\rho(h)v-v\|_{\mathcal H}
\geq \varepsilon\|v\|_{\mathcal H},
\quad v\in\mathcal H.
\]
If $H$ is semisimple, the representation $\rho$
is said to have a {\bf strong spectral gap}
if its restriction to every noncompact simple
factor of $H$ has a spectral gap.
\end{definition}

\begin{theorem}[Directional exponential mixing; Wang \cite{WangNil,WangFlow}]
\label{nil:in:mix}
\leavevmode\par
\textup{(i)} In the nilmanifold setting of \S \ref{nil:application},
there exist an integer $r_0\geq1$ and constants $C,c>0$ such that,
for all $F,G\in C^\infty(M,\C)$ and integers $m\geq0$,
\[
\abs{\mu(F(G\circ\mathcal T^m))-\mu(F)\mu(G)}
\leq Ce^{-cm}\norm{F}_{C^{r_0}(N^{cu})}\norm{G}_{C^{r_0}(N^s)}.
\]

\textup{(ii)} In the homogeneous setting of \S \ref{flow:application},
there exist an integer $r_0\geq1$ and constants $C,c>0$ such that,
for all $F,G\in C^\infty(M,\C)$ and $t\geq0$,
\[
\abs{\mu(F(G\circ g_t))-\mu(F)\mu(G)}
\leq Ce^{-ct}\norm{F}_{C^{r_0}(N^uG^0)}\norm{G}_{C^{r_0}(N^s)}.
\]
Restricting to integer times gives the corresponding estimate
for the time-one map $\mathcal T=g_1$.

\smallskip\noindent
In each case, $r_0,C,c$ depend only on the fixed system and
the chosen norms, and are independent of the observables and time.
\end{theorem}

For \textup{(i)}, apply
\cite[Theorem 10.1 and Remarks 10.2, 10.5]{WangNil}
to $G-\mu(G)$ and $F-\mu(F)$ as the translated and untranslated
vectors, respectively.
For $m>0$, the subgroups $H_{-,\alpha^m}$ and $H_{+0,\alpha^m}$
in \cite{WangNil} are $N^s$ and $N^{cu}$.
Fix a positive fractional order and a sufficiently small decay loss,
and choose $r_0$ large enough that the leafwise $C^{r_0}$ norms
control all partial Sobolev norms appearing in that estimate.
For $m=0$, use the supremum norms.

For \textup{(ii)}, the corresponding estimate is
\cite[Theorem 6.1 and Remark 6.2]{WangFlow}, applied to the
representation on $L^2_0(M)$, which has a strong spectral gap. 
Let $H_h\ne0$ be the hyperbolic part of $H_0$.
After conjugation, choose the positive roots so that
$\alpha(H_h)\geq0$ for every positive root $\alpha$.
Since $H_h\ne0$, at least one of these roots satisfies $\alpha(H_h)>0$.
Applying \cite[Theorem 6.1]{WangFlow} with this single root
and a sufficiently small decay loss gives exponential decay along $a_t$. 
For the hyperbolic component of $a_t$, the expanding and
nonexpanding subgroups in \cite{WangFlow} correspond, under our
right-action convention, to $N^s$ and $N^uG^0$, respectively.
That estimate differentiates the translated vector along a subgroup
of $N^s$ and the untranslated vector along a subgroup of $N^uG^0$.
The commuting elliptic and unipotent components contribute at most
polynomial growth to these derivative norms, which is absorbed by
decreasing the exponential decay rate.
Choosing $r_0$ above the required partial Sobolev orders gives
the stated estimate. 

These directional exponential mixing estimates are due to Wang \cite{WangNil,WangFlow}, 
who established the nilmanifold and semisimple cases via her fractional-cohomological method. 
Here we use only the forms stated above, adapted to our framework; 
for completeness and the reader's convenience, 
we provide alternative, self-contained proofs from 
ordinary exponential mixing by local smoothing. 
We warmly encourage interested readers to consult Wang's original papers \cite{WangNil,WangFlow} 
for the more general estimates, her fractional-cohomological approach, 
and its deeper connection with cohomological equations. 

Below, we formulate the precise hypotheses and resulting estimates 
in as much detail as possible so that the proofs can be read independently. 

\begin{lemma}[Directional exponential mixing for homogeneous flows]
\label{flow:lem:directional}
Let $G$ be a connected semisimple Lie group with finite center
and no compact factors, and let $\Gamma<G$ be an irreducible
cocompact lattice. Let $M=\Gamma\backslash G$ carry normalized
Haar measure $\mu$.
Fix $H_0\in\mathfrak g=\Lie(G)$ whose hyperbolic part is nonzero,
and set
\[
a_t=\exp(tH_0),\quad  g_t(x)=xa_t.
\]
Let $N^s,G^0,N^u$ be the connected subgroups whose Lie algebras
are the real generalized spectral subspaces of
$-\operatorname{ad}(H_0)$ corresponding to eigenvalues with
negative, zero, and positive real parts, respectively.
There exist an integer $r_0\geq1$ and constants
$C,\lambda>0$ such that, for all
$A,B\in C^\infty(M,\C)$ and $t\geq0$,
\[
|\mu(A(B\circ g_t))-\mu(A)\mu(B)|
\leq Ce^{-\lambda t} \|A\|_{C^{r_0}(N^uG^0)}\|B\|_{C^{r_0}(N^s)}.
\]
Here the leafwise norms involve derivatives
only in the indicated Lie algebras. 

Moreover, there exists $p\geq0$ such that,
for every $n\geq1$ and $f_1,\ldots,f_n
\in C^\infty(M,\C)$,
\begin{align}
\left\|\prod_{j=1}^n f_j\circ g_{-s_j}
\right\|_{C^{r_0}(N^uG^0)}
&\leq C^n n^{r_0}(1+D)^p
\prod_{j=1}^n\|f_j\|_{C^{r_0}},
\quad 0\leq s_j\leq D,\\
\left\|\prod_{j=1}^n f_j\circ g_{s_j}
\right\|_{C^{r_0}(N^s)}
&\leq C^n n^{r_0}
\prod_{j=1}^n\|f_j\|_{C^{r_0}},
\quad s_j\geq0.
\end{align}
The integer $r_0$ and the constants $C,\lambda,p$
depend only on $G,\Gamma,H_0$ and the chosen norms.
They do not depend on the functions $A,B,f_1,\ldots,f_n$,
the number $n$ of factors, or the time parameters
$D,t,s_1,\ldots,s_n$. 
\end{lemma}

\begin{proof}
\smallskip\noindent
\textbf{Step 1. Exponential mixing with full smooth norms.}
The right regular representation
\[
\pi(g)h(x)=h(xg)
\]
on $L_0^2(M)$ has strong spectral gap
since $\Gamma$ is an irreducible cocompact lattice and
$G$ has no compact factors;
see \cite[\S 1.1]{BEG20}, and also \cite[Theorem 2]{KS}
for products of $\operatorname{PSL}(2,\R)$.
Since $M$ is compact, the Sobolev norms in \cite[(1.4)]{BEG20} 
are bounded by a fixed $C^r$ norm.
Consequently, there exist an integer $r\geq1$ and constants
$C,\eta>0$ such that
\[
\left|\mu(F_1(F_2\circ g_t))-\mu(F_1)\mu(F_2)\right|
\leq
Ce^{-\eta d_G(e,a_t)}
\|F_1\|_{C^r}\|F_2\|_{C^r}
\]
for all smooth $F_1,F_2$ and $t\geq0$, where $d_G$ is the
fixed left-invariant Riemannian distance used in that estimate.

We verify that $d_G(e,a_t)$ grows at least linearly in $t$.
Consider the real Jordan decomposition
\[
H_0=H_{\mathrm h}+H_{\mathrm e}+H_{\mathrm n}. 
\]
Since $\mathfrak g$ is semisimple, its center is trivial,
so $\operatorname{ad}$ is injective.
Thus, $H_{\mathrm h}\ne0$ implies that
$\operatorname{ad}(H_{\mathrm h})$ is not the zero operator.
This operator is diagonalizable with real eigenvalues. 
Since $\mathfrak g=[\mathfrak g,\mathfrak g]$ 
and the trace of a commutator is zero, we have
$$
\operatorname{tr}\operatorname{ad}(H_{\mathrm h})=0.
$$ 
Its eigenvalues therefore include both positive and negative
values.
Fix an eigenvalue $\chi>0$.
The three adjoint components commute and can be simultaneously
upper triangularized over $\C$.
Their diagonal entries are respectively real, purely imaginary,
and zero.
Hence $\operatorname{ad}(H_0)$ has an eigenvalue
$\chi+i\beta$ for some $\beta\in\R$.
It follows that $\Ad(a_t)=e^{t\operatorname{ad}(H_0)}$
has an eigenvalue of modulus $e^{\chi t}$, and therefore
\[
\|\Ad(a_t)\|\geq e^{\chi t}.
\]

Use the norm $\|\cdot\|$ on $\mathfrak g$ induced by the metric at the
identity and choose $c_{\mathrm{ad}}>0$ such that
\[
\|\operatorname{ad}(Y)\|\leq c_{\mathrm{ad}}\|Y\|,
\quad Y\in\mathfrak g.
\]
For a piecewise smooth path $\gamma$ from $e$ to $g$, let
$v(s)$ be its velocity translated to the identity by left
translation.
Then
\[
\frac{\rd}{\rd s}\Ad(\gamma(s))
=
\Ad(\gamma(s))\operatorname{ad}(v(s)).
\]
Gronwall's inequality gives
\[
\|\Ad(g)\|
\leq
\exp\left(c_{\mathrm{ad}}\int\|v(s)\|\,\rd s\right).
\]
Taking the infimum over such paths yields
$\displaystyle \|\Ad(g)\|\leq e^{c_{\mathrm{ad}}d_G(e,g)}$.
Hence,
$\displaystyle 
d_G(e,a_t)\geq \frac{\chi}{c_{\mathrm{ad}}}t$. 
The preceding correlation estimate therefore implies
\[
\left|\mu(F_1(F_2\circ g_t))-\mu(F_1)\mu(F_2)\right|
\leq
Ce^{-\sigma t}\|F_1\|_{C^r}\|F_2\|_{C^r},
\quad t\geq0,
\]
where $\sigma=\eta\chi/c_{\mathrm{ad}}>0$.

\smallskip\noindent
\textbf{Step 2. Directional growth and local factorizations.}
The subspaces $\mathfrak n^s$ and
$\mathfrak n^u\oplus\mathfrak g^0$ are invariant under
$\operatorname{ad}(H_0)$.
Its eigenvalues have strictly positive real parts on
$\mathfrak n^s$ and nonpositive real parts on
$\mathfrak n^u\oplus\mathfrak g^0$.
Thus, there exist $\nu>0$ and an integer $b\geq0$ such that,
for all $s\geq0$,
\begin{align}
\|\Ad(a_s^{-1})|_{\mathfrak n^s}\|
&\leq C(1+s)^b e^{-\nu s}\leq C,\\
\|\Ad(a_s)|_{\mathfrak n^u\oplus\mathfrak g^0}\|
&\leq C(1+s)^b.
\end{align}
The second bound includes the polynomial growth that may
occur on $\mathfrak g^0$.

Since
$\displaystyle \mathfrak g
=\mathfrak n^s\oplus(\mathfrak n^u\oplus\mathfrak g^0)$, 
the differentials at the identity of the multiplication maps
\[
N^s\times(N^uG^0)\to G,
\quad
(N^uG^0)\times N^s\to G
\]
are isomorphisms.
The inverse function theorem therefore gives, near the identity,
smooth factorizations
\[
g=sc=c's',
\quad
s,s'\in N^s,\quad c,c'\in N^uG^0.
\]
Choose $\delta_0\in(0,1)$ small enough that these factorizations
are defined whenever $g=\exp Z$ with $\|Z\|\leq\delta_0$.
Writing
\[
s=\exp Z_s,\quad c=\exp Z_c,\quad
c'=\exp Z_{c'},\quad s'=\exp Z_{s'},
\]
smoothness of the inverse maps gives
\[
\|Z_s\|+\|Z_c\|+\|Z_{c'}\|+\|Z_{s'}\|
\leq C\|Z\|.
\]

For any $Z\in\mathfrak g$ and smooth $h$,
\[
h(x\exp Z)-h(x)
=
\int_0^1 (Zh)(x\exp(uZ))\,\rd u.
\]
Consequently,
\begin{align}\label{flow:lem:directional-(0)}
\|h(\,\cdot\,\exp Z)-h\|_\infty
\leq \|Zh\|_{\infty}\leq 
\begin{cases}
C\|Z\|\|h\|_{C^1(N^s)},
& Z\in\mathfrak n^s,\\[3pt]
C\|Z\|\|h\|_{C^1(N^uG^0)},
& Z\in\mathfrak n^u\oplus\mathfrak g^0.
\end{cases}
\end{align}
These estimates do not require $Z$ to be small.

\smallskip\noindent
\textbf{Step 3. Smoothing and directional norm bounds.}
Fix a nonnegative smooth function $\psi$ on $\mathfrak g$,
supported in the unit ball and satisfying
$\int_{\mathfrak g}\psi(Z)\,\rd Z=1$.
In the exponential chart, write Haar measure as
\[
\rd g=J(Z)\,\rd Z,\quad g=\exp Z,
\]
where $J$ is smooth and positive.
For $0<\delta\leq\delta_0$, define
\[
k_\delta(\exp Z)
=
\frac{\delta^{-m_0}\psi(Z/\delta)}{J(Z)},
\quad m_0=\dim G=\dim M,
\]
and extend $k_\delta$ by zero outside the chart.
Then $k_\delta$ is nonnegative, smooth, supported in
$\exp(B_\delta(0))$, and has integral one.
Set
\[
P_\delta h(x)=\int_G k_\delta(g)h(xg)\,\rd g.
\]
Haar invariance and positivity give
\[
\mu(P_\delta h)=\mu(h),
\quad
\|P_\delta h\|_\infty\leq\|h\|_\infty.
\]

For $Y\in\mathfrak g$, we define invariant vector fields on $G$ by
\[
Y^Rq(g)
=
\left.\frac{\rd}{\rd u}\right|_{u=0}q(\exp(uY)g),
\quad
Y^Lq(g)
=
\left.\frac{\rd}{\rd u}\right|_{u=0}q(g\exp(uY)).
\]
In exponential coordinates, a derivative of order $q$ of
$\psi(Z/\delta)$ contributes a factor of $\delta^{-q}$. 
The derivatives of $J^{-1}$ and of the coefficients of the
invariant vector fields are uniformly bounded for
$\|Z\|\leq\delta_0$. 
For each integer $j\geq0$, there exists a constant $C_j>0$,
depending only on $j$, the fixed basis, the exponential chart,
and the chosen smoothing function $\psi$, such that, for any
$Y_1,\ldots,Y_j$ chosen from the fixed basis, we have
\[
\|Y_1^R\cdots Y_j^R k_\delta\|_{L^1(G)}
\leq C_j\delta^{-j},
\quad 0<\delta\leq\delta_0<1.
\]
The constant $C_j$ arises from bounds on derivatives up to order
$j$ of $\psi$, $J^{-1}$, and the coefficients of the invariant
vector fields; it is independent of $\delta$. 
A change of variables gives
\[
YP_\delta h(x)
=
-\int_G (Y^Rk_\delta)(g)h(xg)\,\rd g.
\]
Repeated application of this identity yields
\[
Y_1\cdots Y_jP_\delta h(x)
=
(-1)^j\int_G
(Y_1^R\cdots Y_j^Rk_\delta)(g)h(xg)\,\rd g.
\]
Consequently, for $j\leq r$,
\begin{align}
\|Y_1\cdots Y_jP_\delta h\|_\infty
\leq
\|Y_1^R\cdots Y_j^Rk_\delta\|_{L^1(G)}
\|h\|_\infty
\leq C_j\delta^{-j}\|h\|_\infty
\leq C_j\delta^{-r}\|h\|_\infty.
\end{align}

Since the vector fields induced by a fixed basis of
$\mathfrak g$ form a smooth frame on the compact quotient $M$,
the supremum norms of their derivatives up to order $r$ are
equivalent to the fixed global $C^r$ norm; bounding all
words of length at most $r$ therefore yields
\[
\|P_\delta h\|_{C^r}
\leq C\delta^{-r}\|h\|_\infty.
\]
We also need a bound that does not lose a power of $\delta$
in the $N^uG^0$ directions.
Since $G$ is unimodular, integration by parts also gives
\[
P_\delta(Yh)(x)
=
-\int_G (Y^Lk_\delta)(g)h(xg)\,\rd g.
\]
Hence
\[
[Y,P_\delta]h(x)
=
\int_G\left((Y^L-Y^R)k_\delta\right)(g)
h(xg)\,\rd g.
\]
The vector fields $Y^L$ and $Y^R$ agree at the identity.
For $\|Y\|\leq 1$, on the support $\exp(B_\delta(0))$ of
$k_\delta$ we have $\|Z\|\leq\delta$ in the exponential chart,
so the coefficients of $Y^L-Y^R$ in a fixed frame are
bounded by $C\delta$. 

The preceding derivative estimate with $j=1$ gives
$\|Y_i^R k_\delta\|_{L^1(G)}\leq C_1\delta^{-1}$
for each vector $Y_i$ in the fixed basis.
Since the coefficients of $Y^L-Y^R$ in the frame
$\{Y_i^R\}$ are bounded by $C\delta$, we obtain
\[
\|(Y^L-Y^R)k_\delta\|_{L^1(G)}
\leq C\delta\,\delta^{-1}\leq C.
\]
Differentiating $(P_\delta h)(x)=\int_G k_\delta(g)h(xg)\,\rd g$
along $Y$ rewrites the derivative in terms of the right-invariant
lift $Y^R$ in $g$. Splitting $Y^R=Y^L+(Y^R-Y^L)$, integrating
by parts on the unimodular group $G$, and using the identity
$P_\delta(Yh)(x)=-\int_G (Y^L k_\delta)(g)h(xg)\,\rd g$ for the
$Y^L$-term yields
\begin{align}
(YP_\delta h)(x)
&=P_\delta(Yh)(x)
+\int_G\left((Y^L-Y^R)k_\delta\right)(g)h(xg)\,\rd g
\\
&=\int_G k_\delta(g)(Yh)(xg)\,\rd g
+\int_G\left((Y^L-Y^R)k_\delta\right)(g)h(xg)\,\rd g.
\end{align}
Using $\int_G k_\delta(g)\,\rd g=1$ for the first term and
$\|(Y^L-Y^R)k_\delta\|_{L^1(G)}\leq C$ for the second, we obtain
\[
\|YP_\delta h\|_\infty
\leq
\|Yh\|_\infty+C\|h\|_\infty
\]
for $\|Y\|\leq 1$.
Combining this estimate with
$\|P_\delta h\|_\infty\leq\|h\|_\infty$ and applying it to a
fixed basis of $\mathfrak n^u\oplus\mathfrak g^0$ yields
\begin{align}\label{flow:lem:directional-(1)}
\|P_\delta h\|_{C^1(N^uG^0)}
\leq C\|h\|_{C^1(N^uG^0)},
\end{align}
uniformly for $0<\delta\leq\delta_0$.
The same argument also gives
\begin{align}\label{flow:lem:directional-(2)}
\|P_\delta h\|_{C^1(N^s)}
\leq C\|h\|_{C^1(N^s)},
\end{align}
uniformly for $0<\delta\leq\delta_0$.
 
\smallskip\noindent
\textbf{Step 4. Comparison of the correlations.}
Set
\[
A_\delta=P_\delta A,\quad
B_\delta=P_\delta B,\quad
D_0=\|A\|_{C^1(N^uG^0)}\|B\|_{C^1(N^s)}.
\]

We first estimate the effect of smoothing $A$.
Fix $g$ in the support of $k_\delta$ and write
$g=sc=\exp Z_s\exp Z_c$, with $c=\exp Z_c$ and $\|Z_c\|\leq C\delta$, 
where $C$ is independent of $g$ and $0<\delta\leq\delta_0$.  

Applying the estimate \eqref{flow:lem:directional-(0)} with
$Z=Z_c$ at the point $xs$ gives 
\begin{equation}\label{flow:eq:sc-shift}
\|A(\,\cdot\,sc)-A(\,\cdot\,s)\|_\infty
\leq C\|Z_c\|\|A\|_{C^1(N^uG^0)}
\leq C\delta\|A\|_{C^1(N^uG^0)}.
\end{equation}
For the remaining stable displacement, the change of variables
$x'=xs$ gives
\begin{equation}\label{flow:eq:stable-cov}
\int_M A(xs)B(xa_t)\,\rd\mu(x)
=
\int_M A(x')B(x's^{-1}a_t)\,\rd\mu(x').
\end{equation}
Moreover,
\[
x's^{-1}a_t=x'a_t\exp\left(-\Ad(a_t^{-1})Z_s\right),
\]
where
\[
\Ad(a_t^{-1})Z_s\in\mathfrak n^s, \quad
\|\Ad(a_t^{-1})Z_s\|\leq C\delta.
\]

Applying \eqref{flow:lem:directional-(0)} with $h=B$ and
$Z=-\Ad(a_t^{-1})Z_s$, and using
\eqref{flow:eq:stable-cov}, we obtain
\begin{equation}\label{flow:eq:stable-disp}
\begin{aligned}
\left|\int_M A(xs)B(xa_t)\,\rd\mu(x)
-\mu\left(A(B\circ g_t)\right)\right|
&=\left|\int_M A(x')\bigl[B(x's^{-1}a_t)-B(x'a_t)\bigr]\,\rd\mu(x')\right|\\
&\leq \int_M |A(x')|\, \left|B(x's^{-1}a_t)-B(x'a_t)\right|\,\rd\mu(x')\\
&\leq C\delta\|A\|_\infty\|B\|_{C^1(N^s)}.
\end{aligned}
\end{equation}

For each $g\in\operatorname{supp}k_\delta$, write $g=sc$.
By \eqref{flow:eq:sc-shift} and \eqref{flow:eq:stable-disp},
\begin{align}
\left|\int_M A(xg)B(xa_t)\,\rd\mu(x)
-\mu\left(A(B\circ g_t)\right)\right|
&\leq \int_M |A(xsc)-A(xs)|\,|B(xa_t)|\,\rd\mu(x)\\
&+\left|\int_M A(xs)B(xa_t)\,\rd\mu(x)
-\mu\left(A(B\circ g_t)\right)\right|\\
&\leq C\delta\left(\|A\|_{C^1(N^uG^0)}\|B\|_\infty
+\|A\|_\infty\|B\|_{C^1(N^s)}\right)\\
&\leq C\delta D_0.
\end{align}
The constant is uniform over $g\in\operatorname{supp}k_\delta$.
Thus, we obtain
\begin{align}
\left|\mu\left(A_\delta(B\circ g_t)\right)
-\mu\left(A(B\circ g_t)\right)\right|
&=\left|\int_G k_\delta(g)
\left[\int_M A(xg)B(xa_t)\,\rd\mu(x)
-\mu\left(A(B\circ g_t)\right)\right]\,\rd g\right|\\
&\leq \int_G k_\delta(g)
\left| \int_M A(xg)B(xa_t)\,\rd\mu(x)
-\mu\left(A(B\circ g_t)\right)\right|\,\rd g\\
& \leq C\delta D_0\int_G k_\delta(g)\,\rd g
=C\delta D_0.
\end{align}
We next estimate the effect of smoothing $B$.
For each $g\in\operatorname{supp}k_\delta$, use the local factorization
\[
g=c's', \quad
c'=\exp Z_{c'}\in N^uG^0, \quad
s'=\exp Z_{s'}\in N^s,
\]
where
\[
Z_{c'}\in\mathfrak n^u\oplus\mathfrak g^0, \quad
Z_{s'}\in\mathfrak n^s, \quad
\|Z_{c'}\|+\|Z_{s'}\|\leq C\delta.
\]
The fundamental theorem of calculus gives
\[
B(xa_tc's')-B(xa_tc')
=\int_0^1 (Z_{s'}B)\left(xa_tc'\exp(uZ_{s'})\right)\,\rd u.
\]
Hence, uniformly in $x$,
\[
|B(xa_tc's')-B(xa_tc')|
\leq C\|Z_{s'}\|\,\|B\|_{C^1(N^s)}
\leq C\delta\|B\|_{C^1(N^s)}.
\]
Since $\|A_\delta\|_\infty\leq\|A\|_\infty$, it follows that
\begin{align}
&\left|\int_M A_\delta(x)B(xa_tg)\,\rd\mu(x)
-\int_M A_\delta(x)B(xa_tc')\,\rd\mu(x)\right|\\
=&\left| \int_M A_\delta(x)
\bigl[B(xa_tc's')-B(xa_tc')\bigr]\,\rd\mu(x)\right|\\
\leq& C\delta\|A_\delta\|_\infty\|B\|_{C^1(N^s)}
\leq C\delta D_0.
\end{align}
For the remaining integral, set $x'=xa_tc'a_t^{-1}$.
Then, $xa_tc'=x'a_t$ and
$x=x'a_t(c')^{-1}a_t^{-1}$. By the right invariance of $\mu$, we have 
\[
\int_M A_\delta(x)B(xa_tc')\,\rd\mu(x)
=\int_M A_\delta\left(x'a_t(c')^{-1}a_t^{-1}\right)B(x'a_t)\,\rd\mu(x').
\]
Moreover,
\[
a_t(c')^{-1}a_t^{-1}
=\exp\,\left(-\Ad(a_t)Z_{c'}\right),
\]
and the adjoint estimate on $\mathfrak n^u\oplus\mathfrak g^0$ gives
\[
\Ad(a_t)Z_{c'}\in\mathfrak n^u\oplus\mathfrak g^0,\quad
\|\Ad(a_t)Z_{c'}\| \leq C(1+t)^b\|Z_{c'}\|\leq C\delta(1+t)^b.
\]
Applying the fundamental theorem of calculus along
$u\mapsto x'\exp(-u\Ad(a_t)Z_{c'})$, we obtain
\begin{align}
A_\delta\left(x'a_t(c')^{-1}a_t^{-1}\right)-A_\delta(x')
=-\int_0^1
\left((\Ad(a_t)Z_{c'})A_\delta\right)
\!\left(x'\exp\!\left(-u\Ad(a_t)Z_{c'}\right)\right)\,\rd u.
\end{align}
Consequently,
\[
\left|A_\delta\left(x'a_t(c')^{-1}a_t^{-1}\right)-A_\delta(x')\right|
\leq C\delta(1+t)^b\|A_\delta\|_{C^1(N^uG^0)}.
\]
Integrating against $B(x'a_t)$ and using the directional smoothing
bound \eqref{flow:lem:directional-(1)} yields
\begin{align}
&\left|\int_M A_\delta(x)B(xa_tc')\,\rd\mu(x)
-\mu\left(A_\delta(B\circ g_t)\right)\right| \\
=&\left| \int_M \left[
A_\delta\left(x'a_t(c')^{-1}a_t^{-1}\right)-A_\delta(x')
\right]B(x'a_t)\,\rd\mu(x') \right|\\
\leq & C\delta(1+t)^b \|A_\delta\|_{C^1(N^uG^0)}\|B\|_\infty \\
\leq & C\delta(1+t)^b \|A\|_{C^1(N^uG^0)}\|B\|_\infty
\leq C\delta(1+t)^bD_0.
\end{align}
Combining the two estimates, we conclude that, uniformly for
$g\in\operatorname{supp}k_\delta$,
\begin{align}
&\left| \int_M A_\delta(x)B(xa_tg)\,\rd\mu(x)
-\mu\left(A_\delta(B\circ g_t)\right) \right|\\
\leq & \left| \int_M A_\delta(x)B(xa_tg)\,\rd\mu(x)
-\int_M A_\delta(x)B(xa_tc')\,\rd\mu(x) \right|\\
&\quad+\left|\int_M A_\delta(x)B(xa_tc')\,\rd\mu(x)
-\mu\left(A_\delta(B\circ g_t)\right)\right|\\
\leq & C\delta D_0+C\delta(1+t)^bD_0
\leq C\delta(1+t)^bD_0.
\end{align}
Since 
$\displaystyle B_\delta(xa_t)=\int_G k_\delta(g)B(xa_tg)\,\rd g$, 
Fubini's theorem and $\int_G k_\delta(g)\,\rd g=1$ give
\begin{align}
\left|\mu\left(A_\delta(B_\delta\circ g_t)\right)
-\mu\left(A_\delta(B\circ g_t)\right) \right|
\leq & \int_G k_\delta(g)
\left| \int_M A_\delta(x)B(xa_tg)\,\rd\mu(x)
-\mu\left(A_\delta(B\circ g_t)\right) \right|\,\rd g\\
\leq & C\delta(1+t)^bD_0\int_G k_\delta(g)\,\rd g
=C\delta(1+t)^bD_0.
\end{align}

Both means are preserved by $P_\delta$.
Applying Step 1 to $A_\delta,B_\delta$ and using Step 3,
we therefore obtain
\begin{align}
\left|\mu(A(B\circ g_t))-\mu(A)\mu(B)\right|
&\leq
Ce^{-\sigma t}\|A_\delta\|_{C^r}
                    \|B_\delta\|_{C^r}
+C\delta(1+t)^bD_0\\
&\leq
C\left(e^{-\sigma t}\delta^{-2r}
+\delta(1+t)^b\right)D_0.
\end{align}
Choose $\displaystyle \delta=\delta_0e^{-\sigma t/(2r+1)}$.
Then
\[
e^{-\sigma t}\delta^{-2r}
+\delta(1+t)^b
=
\left(\delta_0^{-2r}+\delta_0(1+t)^b\right)
e^{-\sigma t/(2r+1)}.
\]
With $\displaystyle \lambda=\frac{\sigma}{2(2r+1)}>0$,
the right-hand side is bounded by $Ce^{-\lambda t}$,
because $(1+t)^b e^{-\lambda t}$ is bounded on $[0,\infty)$.
Thus
\[
\left|\mu(A(B\circ g_t))-\mu(A)\mu(B)\right|
\leq
Ce^{-\lambda t}
\|A\|_{C^1(N^uG^0)}\|B\|_{C^1(N^s)}.
\]
Taking $r_0=r\geq1$ gives the asserted correlation estimate.

\smallskip\noindent
\textbf{Step 5. Products of translated observables.}
Let
\[
F_-=\prod_{j=1}^n f_j\circ g_{-s_j},
\quad 0\leq s_j\leq D.
\]
For $Y\in\mathfrak n^u\oplus\mathfrak g^0$, the identity
$\displaystyle 
x\exp(uY)a_{-s_j}=xa_{-s_j}\exp\!\left(u\Ad(a_{s_j})Y\right)$ 
gives 
\begin{align}
Y(h\circ g_{-s_j})(x)
=
\left.\frac{\rd}{\rd u}
h\left(x\exp(uY)a_{-s_j}\right)\right|_{u=0}
=
\left((\Ad(a_{s_j})Y)h\right)(xa_{-s_j}).
\end{align}
Thus, for a word $Y_1\cdots Y_{\ell_j}$ in the fixed basis of
$\mathfrak n^u\oplus\mathfrak g^0$, with $0\leq\ell_j\leq r_0$,
\[
Y_1\cdots Y_{\ell_j}(f_j\circ g_{-s_j})
=
\left[
(\Ad(a_{s_j})Y_1)\cdots
(\Ad(a_{s_j})Y_{\ell_j})f_j
\right]\circ g_{-s_j}.
\]
For fixed $s_j$, the transformed vectors have constant coefficients
in the fixed Lie algebra basis. The adjoint estimate from Step 2 gives
\[
\|\Ad(a_{s_j})Y_q\|
\leq C(1+s_j)^b
\leq C(1+D)^b.
\]
Since $g_{-s_j}$ is a diffeomorphism, expanding these vectors in
the fixed basis yields
\begin{align}
\bigl\|Y_1\cdots Y_{\ell_j}
(f_j\circ g_{-s_j})\bigr\|_\infty
&=
\bigl\|
(\Ad(a_{s_j})Y_1)\cdots
(\Ad(a_{s_j})Y_{\ell_j})f_j
\bigr\|_\infty
\\
&\leq
C\left(\prod_{q=1}^{\ell_j}
\|\Ad(a_{s_j})Y_q\|\right)\|f_j\|_{C^{r_0}}
\\
&\leq
C(1+D)^{b\ell_j}\|f_j\|_{C^{r_0}}.
\end{align}
The constant is uniform for $\ell_j\leq r_0$, since $r_0$ is fixed.
For $\ell_j=0$, the bound follows from
$\|f_j\circ g_{-s_j}\|_\infty=\|f_j\|_\infty$.

Now apply a basis word $Y_1\cdots Y_\ell$, with $\ell\leq r_0$,
to $F_-$. Repeated application of Leibniz's rule gives at most
$n^\ell$ terms, counted with multiplicity.
In each term, the derivatives assigned to the $j$th factor
retain their original order and form a word of length $\ell_j$,
where
\[
\ell_1+\cdots+\ell_n=\ell.
\]
The preceding bound shows that the supremum norm of this term
is at most
\[
\prod_{j=1}^n
\left[C(1+D)^{b\ell_j}\|f_j\|_{C^{r_0}}\right]
=
C^n(1+D)^{b\ell}
\prod_{j=1}^n\|f_j\|_{C^{r_0}}.
\]
Consequently,
\[
\|Y_1\cdots Y_\ell F_-\|_\infty
\leq
C^n n^\ell(1+D)^{b\ell}
\prod_{j=1}^n\|f_j\|_{C^{r_0}}.
\]
Summing over the finitely many basis words of length at most
$r_0$ and enlarging $C$, we obtain, with $p=br_0$,
\begin{align}
\|F_-\|_{C^{r_0}(N^uG^0)}
\leq
C^n n^{r_0}(1+D)^{br_0}
\prod_{j=1}^n\|f_j\|_{C^{r_0}}
=
C^n n^{r_0}(1+D)^p
\prod_{j=1}^n\|f_j\|_{C^{r_0}}.
\end{align}

For
\[
F_+=\prod_{j=1}^n f_j\circ g_{s_j},
\quad s_j\geq0,
\]
a word $Y_1\cdots Y_{\ell_j}$ in the fixed basis of
$\mathfrak n^s$ satisfies
\[
Y_1\cdots Y_{\ell_j}(f_j\circ g_{s_j})
=
\left[
(\Ad(a_{s_j}^{-1})Y_1)\cdots
(\Ad(a_{s_j}^{-1})Y_{\ell_j})f_j
\right]\circ g_{s_j}.
\]
The stable adjoint estimate from Step 2 gives
\[
\|\Ad(a_{s_j}^{-1})Y_q\|\leq C,
\quad s_j\geq0.
\]
Hence, for every $0\leq\ell_j\leq r_0$,
\[
\bigl\|Y_1\cdots Y_{\ell_j}
(f_j\circ g_{s_j})\bigr\|_\infty
\leq C\|f_j\|_{C^{r_0}},
\]
uniformly in $s_j$. Each term in the Leibniz expansion is now
bounded by $C^n\prod_{j=1}^n\|f_j\|_{C^{r_0}}$, so
\[
\|Y_1\cdots Y_\ell F_+\|_\infty
\leq C^n n^\ell\prod_{j=1}^n\|f_j\|_{C^{r_0}},
\quad \ell\leq r_0.
\]
Summing over the basis words gives
\[
\|F_+\|_{C^{r_0}(N^s)}
\leq
C^n n^{r_0}\prod_{j=1}^n\|f_j\|_{C^{r_0}}.
\]
In both estimates, $C\geq1$ depends only on the fixed system,
the chosen norms, and $r_0$, and is independent of $n$, $D$,
the observation times, and the functions $f_j$.
\end{proof}

\begin{lemma}[Directional exponential mixing for nilmanifold automorphisms]
\label{nil:lem:directional}
Let $N$ be a connected, simply connected nilpotent Lie group,
and let $\Gamma<N$ be a cocompact lattice.
Let $M=N/\Gamma$ carry normalized Haar measure $\mu$.
Let $\alpha\in\operatorname{Aut}(N)$ satisfy $\alpha(\Gamma)=\Gamma$,
and assume that the induced automorphism
$\mathcal T(x\Gamma)=\alpha(x)\Gamma$ is ergodic.
Let $N^s$ and $N^{cu}$ be the connected subgroups whose Lie algebras
are the real generalized spectral subspaces of $\rd\alpha$
corresponding to eigenvalues of modulus less than $1$
and at least $1$, respectively.

There exist an integer $r_0\geq1$ and constants $C,c>0$ such that,
for every $F,G\in C^\infty(M,\C)$ and every integer $m\geq0$,
\begin{align}\label{nil:eq:directional}
\left|
\mu\left(F(G\circ\mathcal T^m)\right)-\mu(F)\mu(G)
\right|
\leq
Ce^{-cm}
\norm{F}_{C^{r_0}(N^{cu})}
\norm{G}_{C^{r_0}(N^s)}.
\end{align}
Here the leafwise norms involve derivatives
only in the indicated Lie algebras.

Moreover, there exists $p\geq0$ such that, for every $n\geq1$
and $f_1,\ldots,f_n\in C^\infty(M,\C)$,
\begin{align}
\left\|
\prod_{j=1}^n f_j\circ\mathcal T^{-s_j}
\right\|_{C^{r_0}(N^{cu})}
&\leq
C^n n^{r_0}(1+D)^p
\prod_{j=1}^n\norm{f_j}_{C^{r_0}},
\quad  0\leq s_j\leq D, \\
\left\|
\prod_{j=1}^n f_j\circ\mathcal T^{s_j}
\right\|_{C^{r_0}(N^s)} &\leq C^n n^{r_0} \prod_{j=1}^n\norm{f_j}_{C^{r_0}}, \quad  s_j\geq0. 
\end{align}
Here $D\geq0$ is real and $s_1,\ldots,s_n$ are nonnegative integers. 
The integer $r_0$ and the constants $C,c,p$
depend only on $N,\Gamma,\alpha$ and the chosen norms.
They do not depend on the functions $F,G,f_1,\ldots,f_n$,
the number $n$ of factors, or the time parameters
$m,D,s_1,\ldots,s_n$.
\end{lemma}

\begin{proof}
We use Steps 3--5 of the proof of
Lemma \ref{flow:lem:directional}, with the following modifications.

By \cite[Theorem 1.1]{GS}, there exist an integer $r\geq1$
and constants $C,\sigma>0$ such that
\begin{align}\label{nil:eq:ordinary-mixing}
\left|
\mu\left(F(G\circ\mathcal T^m)\right)-\mu(F)\mu(G)
\right|
\leq
Ce^{-\sigma m}\norm{F}_{C^r}\norm{G}_{C^r},
\quad  m\geq0.
\end{align}
Let $\mathfrak n=\Lie(N)$ and let
$A=\rd_e\alpha:\mathfrak n\to\mathfrak n$
be the differential of $\alpha$ at the identity.
For $Y\in\mathfrak n$, $j\in\Z$, and $t\in\R$,
we have $\alpha^j(\exp(tY))=\exp(tA^jY)$,
and hence 
$$
\mathcal T^j(\exp(tY)x)=\exp(tA^jY)\mathcal T^j(x).
$$
For $h\in C^\infty(M,\C)$,
the definition of the directional derivative gives
\begin{align}\label{nil:eq:differentiation}
Y(h\circ\mathcal T^j)(x)
=\left.\frac{\rd}{\rd t}\right|_{t=0}
h\left(\exp(-tA^jY)\mathcal T^j(x)\right)
=\left((A^jY)h\right)\left(\mathcal T^j(x)\right).
\end{align} 
The generalized spectral decomposition of $A$ implies that,
for some $b\geq0$ and every $j\geq0$,
\begin{align}\label{nil:eq:adjoint-growth}
\norm{A^jY}\leq C\norm{Y},\quad Y\in \frakg^s,\quad \norm{A^{-j}Y}
\leq C(1+j)^b\norm{Y},\quad Y\in \frakg^c\oplus\frakg^u.
\end{align}
Since $\mathfrak n=(\frakg^c\oplus\frakg^u)\oplus\frakg^s$, 
the inverse function theorem gives $\delta_0\in(0,1)$ such that
every $g=\exp Z$ with $\norm{Z}\leq\delta_0$ admits
factorizations
\[
g=cs=s'c',
\quad  c,c'\in N^{cu},
\quad  s,s'\in N^s,
\]
with all factors close to the identity in their respective subgroups. 
The factors depend smoothly on $g$ and equal the identity
when $g=e$. Thus, whenever $g=\exp Z$ 
with $\norm{Z}\leq\delta\leq\delta_0$, we have
\[
\norm{\log c}+\norm{\log c'}
+\norm{\log s}+\norm{\log s'}
\leq C\delta,
\]
where $C$ is independent of $g$ and $\delta$.

For $0<\delta\leq\delta_0$, construct $k_\delta$ as in Step 3
of the proof of Lemma \ref{flow:lem:directional},
with $N$ in place of $G$, so that
$\operatorname{supp}k_\delta\subseteq\exp(B_\delta(0))$, and set
\[
P_\delta h(x)=\int_N k_\delta(g)h(gx)\,\rd g.
\]
Since $N$ is unimodular and its left action preserves $\mu$,
the same argument, with the left- and right-invariant vector
fields interchanged, gives
\[
\mu(P_\delta h)=\mu(h), \quad
\norm{P_\delta h}_\infty\leq\norm{h}_\infty,\quad 
\norm{P_\delta h}_{C^r}\leq C\delta^{-r}\norm{h}_\infty.
\]
It also gives the directional bounds
\eqref{flow:lem:directional-(1)}
and \eqref{flow:lem:directional-(2)},
with $N^{cu}$ in place of $N^uG^0$, namely,
\[
\norm{P_\delta h}_{C^1(N^{cu})}\leq C\norm{h}_{C^1(N^{cu})},\quad
\norm{P_\delta h}_{C^1(N^s)}\leq C\norm{h}_{C^1(N^s)},
\]
uniformly for $0<\delta\leq\delta_0$.

To estimate the change in the correlation when $F$ is replaced
by $P_\delta F$, fix $g\in\operatorname{supp}k_\delta$
and write $g=cs$.
We first estimate $F(csx)-F(sx)$ using the displacement
estimate along $N^{cu}$.
For the remaining stable displacement, set $y=sx$; then
\[
\mathcal T^m(s^{-1}y)
=\alpha^m(s^{-1})\mathcal T^m(y).
\]
We keep $P_\delta F$ fixed and compare the correlations
with $G$ and $P_\delta G$, following the comparison of
$B$ and $B_\delta$ in Step 4 of the proof of
Lemma \ref{flow:lem:directional}.
For each $g\in\operatorname{supp}k_\delta$, write $g=s'c'$.
The displacement estimate along $N^s$ gives, for every $x\in M$,
\[
\left|G(s'c'\mathcal T^m(x))-G(c'\mathcal T^m(x))\right|
\leq C\norm{\log s'}\norm{G}_{C^1(N^s)}
\leq C\delta\norm{G}_{C^1(N^s)}.
\]
For the remaining displacement, set $y=\alpha^{-m}(c')x$; then
\[
\mathcal T^m(y)=c'\mathcal T^m(x),
\quad 
x=\alpha^{-m}((c')^{-1})y.
\]
The bounds $\norm{\log s},\norm{\log c'}\leq C\delta$
and \eqref{nil:eq:adjoint-growth} give, uniformly for
$g\in\operatorname{supp}k_\delta$,
\[
\norm{\log\alpha^m(s^{-1})}\leq C\delta,
\quad 
\norm{\log\alpha^{-m}((c')^{-1})}
\leq C\delta(1+m)^b.
\]
Thus, the comparison argument in Step 4 of the proof of
Lemma \ref{flow:lem:directional}, together with
\eqref{nil:eq:ordinary-mixing}, gives
\begin{align}\label{nil:eq:directional-preliminary}
\left|\mu\left(F(G\circ\mathcal T^m)\right)-\mu(F)\mu(G) \right|
\leq
C\left(
e^{-\sigma m}\delta^{-2r}
+\delta(1+m)^b
\right)
\norm{F}_{C^1(N^{cu})}
\norm{G}_{C^1(N^s)}.
\end{align}
Taking $\delta=\delta_0e^{-\sigma m/(2r+1)}$
and absorbing the polynomial factor into the exponential
proves \eqref{nil:eq:directional} with $r_0=r$.

For the product estimates, repeated application of
\eqref{nil:eq:differentiation} replaces each differentiation
vector $Y$ by $A^{-s_j}Y$ on $f_j\circ\mathcal T^{-s_j}$
and by $A^{s_j}Y$ on $f_j\circ\mathcal T^{s_j}$.
The bounds in \eqref{nil:eq:adjoint-growth} therefore allow
the same Leibniz argument as in Step 5 of the proof of
Lemma \ref{flow:lem:directional}. 
The product estimates follow with $p=br_0$ and constants
independent of $n$, $D$, and the observation times. 
\end{proof}

\begin{corollary}[Exponential mixing for H\"older observables]
\label{flow:cor:holder-mixing}
Under the assumptions of Lemma \ref{flow:lem:directional} or
Lemma \ref{nil:lem:directional},
write $R_L=g_L$ for the homogeneous flow, and
$R_L=\mathcal T^L$ for either the nilmanifold automorphism
or the homogeneous time-one map $\mathcal T=g_1$.
Here $L\geq0$ is real in the flow case and an integer in either map case.
For each fixed $0<\beta<1$, there exist constants $C,\kappa>0$
such that
\begin{align}
|\mu(A(B\circ R_L))-\mu(A)\mu(B)|
\leq Ce^{-\kappa L}\|A\|_{C^\beta}\|B\|_{C^\beta},
\quad A,B\in C^\beta(M,\C).
\end{align}
The constants $C,\kappa$ depend only on $\beta$, the chosen norms,
and $G,\Gamma,H_0$ in the homogeneous cases or $N,\Gamma,\alpha$
in the nilmanifold case. They are independent of $A,B$, and $L$.
\end{corollary}

\begin{proof}
For $A,B\in C^\beta(M,\C)$, choose $A_\delta,B_\delta\in C^\infty(M,\C)$ 
at scale $\delta\in(0,1]$ satisfying
\[
\|A-A_\delta\|_\infty\leq C\delta^\beta\|A\|_{C^\beta},
\quad
\|A_\delta\|_\infty\leq C\|A\|_\infty,
\quad
\|A_\delta\|_{C^{r_0}}\leq C\delta^{-r_0}\|A\|_{C^\beta},
\]
and the same estimates for $B$. Then 
\begin{align}
\left|\mu(A(B\circ R_L))-\mu(A_\delta(B_\delta\circ R_L))\right|
&\leq \|A-A_\delta\|_\infty\|B\|_\infty
+\|A_\delta\|_\infty\|B-B_\delta\|_\infty\\
&\leq C\delta^\beta\|A\|_{C^\beta}\|B\|_{C^\beta}, \\
|\mu(A)\mu(B)-\mu(A_\delta)\mu(B_\delta)|
&\leq
\|A-A_\delta\|_\infty\|B\|_\infty
+\|A_\delta\|_\infty\|B-B_\delta\|_\infty\\
&\leq C\delta^\beta\|A\|_{C^\beta}\|B\|_{C^\beta}.
\end{align}
We next estimate the correlation of the smooth approximants.
In the homogeneous cases, apply Lemma \ref{flow:lem:directional},
restricting to integer times when $\mathcal T=g_1$.
In the nilmanifold case, apply Lemma \ref{nil:lem:directional}.
Since the directional norms are bounded by the full $C^{r_0}$ norm,
in each case there exists $\lambda>0$ such that
\[
|\mu(A_\delta(B_\delta\circ R_L))-\mu(A_\delta)\mu(B_\delta)|
\leq Ce^{-\lambda L}\|A_\delta\|_{C^{r_0}}\|B_\delta\|_{C^{r_0}}
\leq Ce^{-\lambda L}\delta^{-2r_0}\|A\|_{C^\beta}\|B\|_{C^\beta}.
\]
Here $r_0$ and $\lambda$ depend only on the corresponding system
and the chosen norms.
The triangle inequality and the preceding three bounds yield
\[
|\mu(A(B\circ R_L))-\mu(A)\mu(B)|
\leq C\|A\|_{C^\beta}\|B\|_{C^\beta}
\left(\delta^\beta+e^{-\lambda L}\delta^{-2r_0}\right).
\]
Thus, this corollary follows by taking  $\delta=e^{-\lambda L/(2r_0+\beta)}$ 
and $\displaystyle \kappa=\frac{\lambda\beta}{2r_0+\beta}>0$. 
\end{proof}

\section{The null-homotopic cycle criterion}\label{app:cycle-criterion}

In this appendix, we prove the null-homotopic cycle criterion 
used in the nilmanifold case.
Throughout, we assume the setting of \S \ref{nil:application}. 

 Recall that a real-valued function on $M$ is a \textbf{real coboundary} 
 (with respect to $\mathcal{T}$) if it has the form $u\circ\mathcal T-u$ 
 for some transfer function $u\colon M\to\R$, 
 whose regularity is specified whenever the term is used.

For $g\in N^s$ or $N^u$, respectively, set
\begin{align}
 B^s_f(x,g)&=\sum_{k\geq0}\left(f(\mathcal T^k(g^{-1}x))-f(\mathcal T^kx)\right),\\
 B^u_f(x,g)&=-\sum_{k<0}\left(f(\mathcal T^k(g^{-1}x))-f(\mathcal T^kx)\right).
\end{align}
Both series converge absolutely, satisfy $B_f^s(x,e)=B_f^u(x,e)=0$, and are linear in $f$.
For a word of stable and unstable legs,
we sum these quantities at the successive base points;
for a closed word, this defines its \textbf{periodic cycle functional} under our sign convention.
A closed stable--unstable path is called \textbf{null-homotopic}
if it is contractible in $M$.
Since $N$ is simply connected, this is equivalent to its lift
to $N$ being closed, or to the product of its successive leg
translations being the identity.
The stable and unstable functionals in
\cite[\S 2.1, (2.2)--(2.3)]{DW26}, evaluated at
$y=g^{-1}x$, are respectively $-B_f^s(x,g)$ and $-B_f^u(x,g)$,
so the cycle-vanishing conditions coincide.

\begin{theorem}[Null-homotopic cycle criterion; Dong--Wu \cite{DW26}]\label{nil:in:coho}
Assume the nilmanifold setting of \S \ref{nil:application}.
If $f\in C^\infty(M,\R)$ has zero periodic cycle functional 
on every null-homotopic strong stable--unstable cycle, then
\[
 f-\mu(f)=u\circ \mathcal T-u
\]
for some $u\in C^\infty(M,\R)$.
\end{theorem}

This is the implication \textup{(i)}$\Rightarrow$\textup{(ii)}
in \cite[Theorem 1.1]{DW26}.
We first construct a real $L^2$ transfer following
\cite[\S 3.1--3.3]{DW26}, and then establish its smoothness
using the argument of \cite[Lemma 2.3]{DW26}.
The application to cycle spanning in
\S \ref{nil:sec:cycle-use} uses only the $L^2$ conclusion.

\begin{proof}
Subtracting $\mu(f)$, we may assume that $\mu(f)=0$.
Write $A=\rd_e\alpha$ and $Uh=h\circ\mathcal T$.
We use exponential mixing and unstable-leaf equidistribution
from \cite[Theorems 1.1 and 5.1]{GS}, also on ergodic quotient
nilmanifolds.
Exponential mixing and Sobolev embedding give an integer
$q\geq1$ and constants $C,\sigma>0$ such that
\begin{equation}\label{nil:eq:coho-negative-sobolev}
\|U^nF\|_{H^{-q}}\leq Ce^{-\sigma|n|}\|F\|_{H^q},
\quad n\in\Z,\quad F\in C^\infty(M),\quad \mu(F)=0.
\end{equation}

\smallskip\noindent
{\bf Step 1. Holonomy and central quotients.}
Let $\mathfrak h=\Lie(\frakg^s,\frakg^u)$ and $H=\exp\mathfrak h$.
For $h\in N^\sigma$, $\sigma=s,u$, set
\[
b_f(h,x)=-B_f^\sigma(x,h^{-1}).
\]
Extend this definition by summing along stable--unstable paths.
Two words with the same product determine a closed lifted
path in $N$, so the cycle hypothesis makes their sums equal.
Thus, $b_f(h,x)$ is well defined for $h\in H$. 
Then we have $\mu(b_f(h,\cdot))=0$ and 
\[
b_f(hk,x)=b_f(h,kx)+b_f(k,x),\quad 
b_f(\alpha(h),\mathcal T x)-b_f(h,x)=f(hx)-f(x). 
\]

Every $h\in H$ can be written as a finite product of elements
of $N^s$ and $N^u$.
For $h$ in a sufficiently small neighborhood of any fixed
$h_0\in H$, these factors can be chosen to depend smoothly
on $h$, with the number of factors and the subgroup
containing each factor fixed.
Indeed, the vectors $\Ad(w)Y$, where $w$ is a stable--unstable
word and $Y\in\frakg^s\cup\frakg^u$, span $\mathfrak h$:
their span contains the generators and is invariant under
their adjoint exponentials, hence under their brackets.
Choose a basis among these vectors.
The product of the corresponding words
$w\exp(tY)w^{-1}$ has surjective differential at zero,
so the inverse function theorem gives local smooth
representations near the identity.
Since $H=\exp\mathfrak h$ is connected, the generated subgroup is both open and closed in $H$, hence equals $H$.
Translation gives such representations elsewhere. 
Each compact subset of $H$ is covered by finitely many such
neighborhoods, with the factors in these representations
ranging over fixed compact subsets of $N^s$ and $N^u$.
Uniform convergence of the corresponding holonomy series
then implies that $b_f$ is continuous in $(h,x)$.

Let $\frakg_{\mathbb Q}=\operatorname{span}_{\mathbb Q}\log\Gamma$
be the rational structure on $\frakg$ determined by the lattice $\Gamma$. 
The spectral decomposition gives
$[\frakg^c,\frakg^\sigma]\subseteq\frakg^\sigma$
for $\sigma=s,u$.
Since $\mathfrak h$ is generated by $\frakg^s$ and
$\frakg^u$, the Jacobi identity implies
$[\frakg^c,\mathfrak h]\subseteq\mathfrak h$.
Together with $\frakg^s,\frakg^u\subseteq\mathfrak h$,
this shows that $\mathfrak h$ is an ideal. 
Let $W$ be the smallest rational subspace containing $\mathfrak h$.
For rational $Y$, the rational subspace
$(\operatorname{ad}Y)^{-1}W$ contains $\mathfrak h$ and hence $W$,
so $W$ is also an ideal. 
For every $x\in M$, \cite[Theorem 5.1]{GS} shows that averages
over expanding subsets of $N^ux$ converge to integration against $\mu$.
Since $\mu$ has full support, the orbit $N^ux$ meets every
nonempty open subset of $M$, and hence $\overline{N^ux}=M$.
A proper rational ideal $W$ would give a positive-dimensional
nilmanifold quotient on which these orbits project to points.
Consequently, the rational hull of $\mathfrak h$ is $\frakg$,
and every $H$-orbit is dense.

Let $\mathfrak z$ be an $A$-invariant rational central subspace,
set $Z=\exp\mathfrak z$, and let $P_Z$ denote averaging over
the central torus $K=Z/(Z\cap\Gamma)$.
Since the automorphism induced by $\alpha$ on $K$ preserves
normalized Haar measure, averaging over $K$ gives $P_ZU=UP_Z$.
Moreover, centrality of $Z$ gives
\[
P_Z\left(f(n^{-1}\,\cdot\,)\right)(x)=(P_Zf)(n^{-1}x),
\quad n\in N^\sigma,\quad \sigma=s,u.
\]
Applying these identities term by term to the uniformly
convergent series defining $B_f^\sigma$, we obtain
\[
B_{P_Zf}^\sigma(x,n)
=P_Z\left(B_f^\sigma(\,\cdot\,,n)\right)(x),
\quad n\in N^\sigma,\quad \sigma=s,u.
\]
Hence both $P_Zf$ and $f-P_Zf$ satisfy the cycle hypothesis.

For $F=P_Zf$, the function $b_F(h,x)$ is $Z$-invariant in $x$.
For $z\in H\cap Z$ and $h\in H$, we have $hz=zh$. 
Combining this with the cocycle identity, we obtain 
\[
b_F(z,hx)+b_F(h,x)=b_F(zh,x)=b_F(hz,x)=b_F(h,zx)+b_F(z,x).
\]
Since $b_F(h,\cdot)$ is $Z$-invariant, we have
$b_F(h,zx)=b_F(h,x)$.
It follows that  
\[
b_F(z,hx)=b_F(z,x),\quad h\in H.
\]
Thus, $b_F(z,\cdot)$ is constant along each $H$-orbit.
By continuity and density of these orbits, it is constant on $M$.
Since $\mu(b_F(z,\cdot))=0$, we conclude that $b_F(z,\cdot)=0$.
Every null-homotopic stable--unstable cycle in the quotient
by $Z$ lifts to a word whose product belongs to $H\cap Z$.
Such lifts exist because the stable and unstable generalized
spectral subspaces project onto those of the quotient. 
The stable and unstable holonomy values on the quotient agree
with those of $F$ along the lifted path, so their sum vanishes.
Thus, the observable induced by $P_Zf$ on the quotient has zero
periodic cycle functional on every null-homotopic
stable--unstable cycle.

\smallskip\noindent
{\bf Step 2. A central torus without root-of-unity eigenvalues.}
Suppose that $A|_{\mathfrak z}$ has no root-of-unity eigenvalue,
and put $F=f-P_Zf$.
The distribution
\[
D_F=\sum_{n\in\Z}U^nF
\]
is well defined by absolute convergence in $H^{-q}$.
Write $\mathcal R_z h(x)=h(zx)$.
For $s\in Z\cap N^s$ and $v\in Z\cap N^u$, 
the cycle hypothesis applied to the rectangle
$x\to sx\to vsx\to vx\to x$ gives
\begin{align*}
0
&=b_F(s,x)+b_F(v,sx)+b_F(s^{-1},vsx)+b_F(v^{-1},vx)\\
&=b_F(s,x)+b_F(v,sx)-b_F(s,vx)-b_F(v,x)\\
&=\bigl[(I-\mathcal R_v)b_F(s,\cdot)
-(I-\mathcal R_s)b_F(v,\cdot)\bigr](x),
\end{align*}
where the second equality follows from $sv=vs$ and
$b_F(g^{-1},gy)=-b_F(g,y)$.
Since $\mathcal R_s\mathcal R_v=\mathcal R_v\mathcal R_s$,
substituting the preceding series expressions gives,
in the sense of distributions,
\begin{align*}
0
&=(I-\mathcal R_v)b_F(s,\cdot)
-(I-\mathcal R_s)b_F(v,\cdot)\\
&=(I-\mathcal R_v)(I-\mathcal R_s)\sum_{n\geq0}U^nF
+(I-\mathcal R_s)(I-\mathcal R_v)\sum_{n<0}U^nF\\
&=(I-\mathcal R_s)(I-\mathcal R_v)D_F.
\end{align*}

The stable subspace of $A|_{\mathfrak z}$ has full rational
hull in $\mathfrak z$.
Its rational hull is $A$-invariant: both $A$ and $A^{-1}$
preserve rational subspaces and the stable subspace,
so invariance follows from minimality.
If this rational hull were proper, quotienting by it
would give a lattice automorphism with all eigenvalues
of modulus at least one. 
Its determinant has modulus one, so all its eigenvalues
would have modulus one and would be roots of unity by
Kronecker's theorem, a contradiction.
Applying the same argument to $A^{-1}$ gives the corresponding
assertion for the unstable subspace.

For every nontrivial character $\chi$ of $K$, one may therefore choose
$s\in Z\cap N^s$ and $v\in Z\cap N^u$ with $\chi(s)\neq1$ and $\chi(v)\neq1$,
so that both $I-\mathcal R_s$ and $I-\mathcal R_v$ act on $\chi$ as nonzero scalars.
Thus, the Fourier component of $D_F$ corresponding to each
nontrivial character of the central torus $K$ vanishes. 
Its zero component vanishes because $P_ZU^nF=0$.
Since the central Fourier expansions of smooth test functions
converge in every smooth norm, $D_F=0$ as a distribution.

Set $c_n=\mu(F\,U^nF)$.
Testing $D_F=0$ on $F$ gives $\sum_n c_n=0$, and hence
\[
\|S_jF\|_2^2
=\sum_{n\in\Z}(j-|n|)_+c_n
\leq\sum_{n\in\Z}|n|\,|c_n|<\infty,
\quad  j\geq1.
\]
The last bound is independent of $j$ by exponential mixing.
Consequently, $\displaystyle u_m=-\frac1m\sum_{j=1}^m S_jF$
is bounded in $L^2$, and
\[
(U-I)u_m=F-\frac1mUS_mF\to  F
\quad\text{in }L^2.
\]
Taking a weakly convergent subsequence gives a real
$L^2$ solution of $(U-I)u=F$.

\smallskip\noindent
{\bf Step 3. A quasi-unipotent last central term.}
Suppose that $N$ is nonabelian, that $\mathfrak z$ is the
last nonzero term of its lower central series, and that
all eigenvalues of $A|_{\mathfrak z}$ are roots of unity.
Put $F=f-P_Zf$ and $\mathfrak c=\mathfrak h\cap\mathfrak z$.

The smallest rational subspace of $\mathfrak z$ containing
$\mathfrak c$ is $\mathfrak z$ itself. 
Indeed, let $\xi$ be a rational linear functional on
$\mathfrak z$ that vanishes on $\mathfrak c$.
Let $Y$ be any rational vector in the penultimate term
of the lower central series. 
Since $\mathfrak h$ is an ideal and $[\frakg,Y]\subseteq\mathfrak z$,
we have $[\mathfrak h,Y]\subseteq\mathfrak h\cap\mathfrak z=\mathfrak c$.
Thus, $V\mapsto\xi([V,Y])$ is a rational linear functional
on $\frakg$ that vanishes on $\mathfrak h$.
By Step 1, it vanishes on all of $\frakg$.
The preceding lower-central term is rational, so its rational
vectors span it over $\R$.
Consequently, the brackets $[V,Y]$ obtained in this way span
$\mathfrak z$, and hence $\xi=0$. 

Let $\Lambda=\log(Z\cap\Gamma)$ and let
$\Lambda^*=\{\ell\in\mathfrak z^*:\ell(\Lambda)\subseteq\Z\}$
be its dual lattice. 
Since $A$ has rational coefficients, each generalized
eigenspace has a basis of vectors whose coordinates
in a fixed rational basis of $\frakg$ are algebraic numbers. 
Taking real and imaginary parts gives real algebraic
spanning vectors for $\frakg^s$ and $\frakg^u$.
The Lie bracket has rational coefficients, so taking
iterated brackets and then computing the intersection
$\mathfrak h\cap\mathfrak z$ by linear elimination gives
a basis $C_1,\ldots,C_b$ of $\mathfrak c$
with algebraic coordinates in a lattice basis of $\mathfrak z$.
There exist constants $c>0$ and $\tau\geq0$ such that
\[
\max_j|\ell(C_j)|\geq c(1+|\ell|)^{-\tau},
\quad  0\ne\ell\in\Lambda^*.
\]
For each $0\ne\ell\in\Lambda^*$, choose $j$ with
$\ell(C_j)\ne0$; such an index exists because $\mathfrak c$
is not contained in any proper rational subspace of $\mathfrak z$.
Fix a number field $\mathbb K\subset\R$ and an integer $q_0\geq1$
such that all lattice coordinates of $q_0C_1,\ldots,q_0C_b$
are algebraic integers in $\mathbb K$.
Then, $q_0\ell(C_j)$ is a nonzero algebraic integer, and
$|\sigma(q_0\ell(C_j))|\leq C(1+|\ell|)$ for every embedding
$\sigma:\mathbb K\hookrightarrow\C$, uniformly in $\ell$ and $j$.
The product over all embeddings is a nonzero integer, so
\[
1\leq
\prod_{\sigma:\mathbb K\hookrightarrow\C}
|\sigma(q_0\ell(C_j))|
\leq C|\ell(C_j)|(1+|\ell|)^{[\mathbb K:\mathbb Q]-1}.
\]
Consequently, with $\tau=[\mathbb K:\mathbb Q]-1$, we have
\[
\max_j|\ell(C_j)|\geq c(1+|\ell|)^{-\tau},
\quad 0\ne\ell\in\Lambda^*,
\]
where $c>0$ is independent of $\ell$.

On each fixed compact subset of $H$, the functions
$b_F(h,\cdot)$ have uniformly bounded central derivatives
of every order.
For a stable leg, differentiating $r$ times introduces
central vectors $A^nY$, whose norms grow at most polynomially.
The contracting displacement therefore bounds the
differentiated summand by
\[
C_{F,r}(1+n)^{pr}e^{-cn}.
\]
For unstable displacements, the same argument applies to the
series over negative iterates, since $\alpha^{-n}$ contracts
$N^u$ exponentially and $A^{-n}$ grows at most polynomially
on $\mathfrak z$.

On any fixed compact subset of $H$, use the finitely many
local product representations from Step 1, whose factors
range over fixed compact subsets of $N^s$ and $N^u$.
The cocycle identity expresses $b_F(h,\cdot)$ as a finite sum
of stable and unstable holonomy functions composed with
translations. Since $Z$ is central, differentiation in
$\mathfrak z$ commutes with these translations.
The preceding estimates therefore bound all central derivatives
uniformly for $h$ in that compact subset.

For $\ell\in\Lambda^*$, define
$\chi_\ell(\exp Y)=e^{2\pi i\ell(Y)}$.
Since $\ell(\Lambda)\subseteq\Z$, this defines a character
of $K=Z/(Z\cap\Gamma)$.
For $z\in\exp\mathfrak c$, define
\[
b_\ell(z,x):=\int_K\overline{\chi_\ell(\zeta)}
b_F(z,\zeta x)\,\rd\zeta,
\]
where $\rd\zeta$ denotes normalized Haar measure on $K$.
A change of variables gives
\[
b_\ell(z,wx)=\chi_\ell(w)b_\ell(z,x),\quad w\in Z.
\]
For $z,w\in\exp\mathfrak c$, the cocycle identity and $zw=wz$ give
\[
b_F(z,wx)+b_F(w,x)=b_F(w,zx)+b_F(z,x).
\]
Taking the $\ell$th Fourier component and using the preceding
translation identity, we obtain
\[
\chi_\ell(w)b_\ell(z,x)+b_\ell(w,x)
=\chi_\ell(z)b_\ell(w,x)+b_\ell(z,x).
\]
Rearranging yields
\[
(\chi_\ell(w)-1)b_\ell(z,\cdot)
=(\chi_\ell(z)-1)b_\ell(w,\cdot).
\]

For $\ell\ne0$, choose $j$ maximizing $|\ell(C_j)|$ and put
\[
t_\ell=\min\left(1,\frac1{4|\ell(C_j)|}\right),
\quad  w_\ell=\exp(t_\ell C_j).
\]
Since $0<t_\ell\leq1$ and $j\in\{1,\ldots,b\}$,
all elements $w_\ell$ lie in the fixed compact subset
$\displaystyle \bigcup_{j=1}^b\{\exp(tC_j):0\leq t\leq1\}$ of $H$.
Moreover, the choice of $t_\ell$ and the preceding lower bound
for $\max_j|\ell(C_j)|$ give
\[
|\chi_\ell(w_\ell)-1|\geq c'(1+|\ell|)^{-\tau},
\]
where $c'>0$ is independent of $\ell$. Define
\[
u_\ell=\frac{b_\ell(w_\ell,\cdot)}
{\chi_\ell(w_\ell)-1}.
\]
Choose a fixed basis $Y_1,\ldots,Y_{\dim\mathfrak z}$ of
$\mathfrak z$ and, for each $\ell\ne0$, choose $i$ such that
$|\ell(Y_i)|\geq c|\ell|$.
Integration by parts gives, for every integer $m\geq1$,
\begin{align*}
\|u_\ell\|_\infty
&=\frac{\|b_\ell(w_\ell,\cdot)\|_\infty}
{|\chi_\ell(w_\ell)-1|}
=\frac{\displaystyle\sup_{x\in M}
\left|\int_K\overline{\chi_\ell(\zeta)}b_F(w_\ell,\zeta x)\,\rd\zeta\right|}
{|\chi_\ell(w_\ell)-1|}\\
&=\frac{\displaystyle\sup_{x\in M}
\left|\int_K\overline{\chi_\ell(\zeta)}
\left(Y_i^{2m}b_F(w_\ell,\cdot)\right)(\zeta x)\,\rd\zeta\right|}
{(2\pi|\ell(Y_i)|)^{2m}|\chi_\ell(w_\ell)-1|}
\leq\frac{\|Y_i^{2m}b_F(w_\ell,\cdot)\|_\infty}
{(2\pi|\ell(Y_i)|)^{2m}|\chi_\ell(w_\ell)-1|}\\
&\leq C_{F,m}|\ell|^{-2m}(1+|\ell|)^\tau
\leq C_{F,m}(1+|\ell|)^{\tau-2m}.
\end{align*}
Choosing $2m>\tau+\dim\mathfrak z$ shows that
$u=\sum_{\ell\ne0}u_\ell$ converges uniformly. 
Since each $u_\ell$ has zero average over $K$ and the series
converges uniformly, we have $P_Zu=0$. 
The zero Fourier component of $b_F$ also vanishes because
$P_ZF=0$.
Summing the character identity therefore yields
\[
b_F(z,x)=u(zx)-u(x),\quad  z\in\exp\mathfrak c.
\]
Taking real parts, we may assume that $u$ is real. 
Since $\mathfrak c$ is $A$-invariant, we have
$\alpha(z)\in\exp\mathfrak c$ for every $z\in\exp\mathfrak c$.
Using the holonomy covariance identity from Step 1 and
$b_F(z,x)=u(zx)-u(x)$, we obtain
\begin{align*}
F(zx)-F(x)
&=b_F(\alpha(z),\mathcal T x)-b_F(z,x)\\
&=u(\alpha(z)\mathcal T x)-u(\mathcal T x)-u(zx)+u(x)\\
&=((U-I)u)(zx)-((U-I)u)(x),
\end{align*}
where we used $\mathcal T(zx)=\alpha(z)\mathcal T x$.
Consequently,
\[
\left(F-(U-I)u\right)(zx)=\left(F-(U-I)u\right)(x),
\quad z\in\exp\mathfrak c.
\]
The image of $\exp\mathfrak c$ is dense in $K$.
Since $F-(U-I)u$ is continuous and invariant under
$\exp\mathfrak c$, it is also invariant under $K$.
Averaging over $K$ therefore gives
\[
F-(U-I)u
=P_Z\left(F-(U-I)u\right)
=P_ZF-(U-I)P_Zu
=0,
\]
where we used $P_ZU=UP_Z$ and $P_ZF=P_Zu=0$.
Thus, $(U-I)u=F$. 

\smallskip\noindent
{\bf Step 4. Induction on dimension.} 
If $N$ is abelian, ergodicity implies that no eigenvalue of $A$
is a root of unity: such an eigenvalue would give a finite
orbit of nonzero dual characters and hence a nonconstant invariant function. 
Step 2 therefore applies with $Z=N$. 

For nonabelian $N$, decompose the last nonzero lower-central
term into the rational primary subspaces corresponding
to cyclotomic and noncyclotomic factors of the
characteristic polynomial of $A$, retaining their full
generalized multiplicities.
If the noncyclotomic part is nonzero, choose it for
$\mathfrak z$ and apply Step 2.
Otherwise, use the entire last central term and Step 3.
In either case, $f-P_Zf$ has a real $L^2$ transfer.

By Step 1, $P_Zf$ defines a smooth function on the quotient
nilmanifold with zero mean and satisfying the cycle hypothesis.
The quotient has smaller dimension, and the induced
automorphism is ergodic. 
Induction gives a real $L^2$ transfer for that observable;
the dimension-zero case is immediate.
Lifting this transfer and adding the transfer of $f-P_Zf$,
then restoring the mean subtracted at the beginning, gives
\[
f-\mu(f)=(U-I)u=u\circ\mathcal T-u,
\quad  u\in L^2(M,\R).
\]

\smallskip\noindent
{\bf Step 5. Smoothness of the transfer.}
Put $F=f-\mu(f)$ and normalize $\mu(u)=0$.
With $U$, $A$, and $q$ as above, mixing extends to
$L^2$ by smooth approximation and unitarity, so
$U^nu\rightharpoonup0$ in $L^2$ as $n\to\pm\infty$.
Telescoping gives
\[
u=-\sum_{n\geq0}U^nF
=\sum_{n\geq1}U^{-n}F
\quad\text{in distributions}.
\]

Choose a real basis $Y_1,\ldots,Y_{m_0}$ of $\frakg$,
with each $Y_i$ belonging to $\frakg^s$, $\frakg^c$, or $\frakg^u$.
We use the same notation for the induced vector fields on $M$. 
For each such vector $Y$ and every integer $r\geq1$,
\[
Y^r(U^nF)=U^n((A^nY)^rF).
\]
Differentiating termwise in the sense of distributions:
if $Y$ is stable, the differentiated forward series converges
absolutely in $L^2$ by exponential contraction of $A^nY$;
if $Y$ is unstable, use the backward series.
For $Y\in\frakg^c$, we have
$\|A^nY\|\leq C(1+|n|)^b$.
The function $(A^nY)^rF$ has zero mean because homogeneous
vector fields preserve Haar measure. 
Applying \eqref{nil:eq:coho-negative-sobolev} to the centered
function $(A^nY)^rF$ and using the forward series for $u$, we obtain
\begin{align*}
\|Y^ru\|_{H^{-q}}
&\leq \sum_{n\geq0}\|U^n((A^nY)^rF)\|_{H^{-q}}
\leq C\sum_{n\geq0}e^{-\sigma n}\|(A^nY)^rF\|_{H^q}\\
&\leq C_r\sum_{n\geq0}e^{-\sigma n}\|A^nY\|^r
\|F\|_{H^{q+r}}
\leq C_r\sum_{n\geq0}e^{-\sigma n}(1+n)^{br}
\|F\|_{H^{q+r}}<\infty.
\end{align*}
Here the third inequality follows by expanding $A^nY$ in the
fixed Lie algebra basis; its coefficients are constant on $M$.
The integer $q$ is independent of $r$.
Thus, every directional derivative $Y^r u$ belongs to
$H^{-q}$, with the same fixed $q$.

Since $Y_1(x),\ldots,Y_{m_0}(x)$ form a basis of $T_xM$
at every $x\in M$, the differential operator
\[
I+(-1)^j\sum_{i=1}^{m_0}Y_i^{2j}
\]
is elliptic of order $2j$ for every integer $j\geq1$.
The preceding derivative estimates show that its value on $u$
belongs to $H^{-q}(M)$. Elliptic regularity therefore gives
\[
\|u\|_{H^{2j-q}}
\leq C_j\left(
\left\|\left(I+(-1)^j\sum_{i=1}^{m_0}Y_i^{2j}\right)u
\right\|_{H^{-q}}+\|u\|_2
\right)<\infty.
\]
For every integer $k\geq0$, choose $j$ so that
$2j-q>k+m_0/2$. Sobolev embedding then gives $u\in C^k(M)$.
Thus, $u\in C^\infty(M,\R)$.

The identity $f-\mu(f)=u\circ\mathcal T-u$ already holds
almost everywhere. Both sides are now continuous, and every
nonempty open subset of $M$ has positive Haar measure.
Hence the identity holds everywhere. 
\end{proof}

\subsection{Application to cycle spanning}\label{nil:sec:cycle-use}
We apply the criterion only to centered scalar observables
$f_v=v\cdot\varphi$ ($v\in\R^d$).
If a nonzero $v$ annihilated every null-homotopic vector cycle value,
all null-homotopic cycle functionals of $f_v$ would vanish.
By Theorem \ref{nil:in:coho}, we would obtain $f_v=u\circ\mathcal T-u$ with $u\in L^2(M,\R)$. Telescoping and Haar invariance then give
\[
 S_nf_v=u\circ\mathcal T^n-u,\quad 
 \frac1n\|S_nf_v\|_2^2\leq\frac{4\|u\|_2^2}{n}\to0 \quad (n\to\infty).
\]
The Green--Kubo formula identifies this limit with $v^{\mathsf T}\Sigma v$,
contradicting $\Sigma>0$. Thus, the vector cycle values span $\R^d$.
This is the sole use of cohomological solvability in Proposition \ref{nil:prop:cycles},
which selects finitely many spanning cycles and derives their quantitative phase separation
without requiring any uniform bound on $\|u\|_2$ in $v$ or frequency.

Finally, we record the uniform exponential equidistribution of images of a fixed unstable plaque, proved in \cite[Theorem 5.1]{GS}. Let $\alpha$ denote the covering automorphism of $N$ inducing $\mathcal{T}$ (so $\mathcal{T}^m(gx)=\alpha^m(g)\mathcal{T}^m x$). If $\chi$ is a fixed smooth probability density of compact support on $N^u$, then for any fixed H\"older exponent $0<\beta<1$,
\begin{align}\label{nil:eq:plaque}
 \sup_{x\in M}\left|\int_{N^u}\chi(g)F(\alpha^m(g)x)\,\rd g-\mu(F)\right|
 \leq C_{\chi,\beta}e^{-c_{\chi,\beta}m}\norm{F}_{C^\beta},
\end{align}
where $\rd g$ denotes a Haar measure on $N^u$. 
Indeed, let $\Psi:\R^{\dim N^u}\to N^u$ be the ordered
product coordinate map constructed in \cite[\S 5]{GS}.
Normalize Lebesgue measure $\rd b$ so that
$\Psi_*(\rd b)=\rd g$, and set
$\widetilde\chi=\chi\circ\Psi$.
Then $\widetilde\chi$ is smooth, compactly supported,
nonnegative, and has integral one.

Fix a cube containing $\operatorname{supp}\widetilde\chi$
and partition it into cubes $B_j$ of side length
comparable to $e^{-\eta m}$.
Replacing $\widetilde\chi$ on each cube by its average
preserves its integral and gives an $L^1$ error
of $O_\chi(e^{-\eta m})$.
By \cite[Theorem 5.1]{GS}, applied with $h=e$,
\[
\left|\frac{1}{|B_j|}
\int_{B_j}F(\alpha^m(\Psi(b))x)\,\rd b-\mu(F)\right|
\leq C_\beta e^{\kappa_\beta\eta m}\rho_\beta^m\|F\|_{C^\beta},
\]
uniformly in $x$ and $j$, where $\kappa_\beta>0$ and $0<\rho_\beta<1$.
The weights $w_j=\int_{B_j}\widetilde\chi(b)\,\rd b$
are nonnegative and sum to one.
Combining the weighted estimates with the approximation
error gives
\[
\sup_{x\in M}\left| \int_{N^u}\chi(g)F(\alpha^m(g)x)\,\rd g-\mu(F)\right|
\leq C_{\chi,\beta} \left(e^{-\eta m}
+e^{\kappa_\beta\eta m}\rho_\beta^m\right)\|F\|_{C^\beta}.
\]
Choosing $\eta>0$ so that $e^{\kappa_\beta\eta}\rho_\beta<1$
yields \eqref{nil:eq:plaque}. 
Moreover, replacing $\chi(g)$ by $\chi(g^{-1})$ 
preserves this estimate because $N^u$ is unimodular. 

\section{A short proof of LLT for ergodic toral automorphisms}
\label{app:short proof}

In this appendix, we give a self-contained proof of the
local and mixing local limit theorems for ergodic toral automorphisms 
with $C^1$ observables and positive definite asymptotic covariance.
The proof illustrates how directional exponential mixing,
blocking, and twisted translation averages combine in this setting. 
 
Let $T(x)=Ax$ be a toral automorphism on
$\mathbb T^m=\mathbb R^m/\mathbb Z^m$, where
$A\in\mathrm{GL}(m,\mathbb Z)$ has no root of unity
as an eigenvalue.
Let $\mu$ denote the normalized Haar measure on $\mathbb T^m$.
For $\varphi\in C^1(\mathbb T^m,\mathbb R^d)$ satisfying
$\mu(\varphi)=\mathbf 0$, we define
\[
S_n:=\sum_{j=0}^{n-1}\varphi\circ T^j, \quad n\geq1.
\]
By Corollary \ref{cor:asymptotic-covariance}, the asymptotic
covariance matrix
\[
\Sigma
=\lim_{n\to\infty}\frac1n\mu(S_nS_n^{\mathsf T})
\]
exists and is symmetric and positive semidefinite.

\begin{theorem}\label{thm:toral-llt}
For $T$ and $\varphi$ as above, suppose that $\Sigma$
is positive definite.
Then, for every $\psi\in C_c(\mathbb R^d)$,
uniformly in $y\in\mathbb R^d$,
\begin{equation}\label{llt}
\lim_{n\to\infty}
n^{d/2}\mu\left(\psi(S_n-\sqrt n\,y)\right)
=g_\Sigma(y)\int_{\mathbb R^d}\psi(x)\,\rd x,
\end{equation}
where
\[
g_\Sigma(y)
=\frac{\exp\left(-\frac12y^{\mathsf T}\Sigma^{-1}y\right)}
{(2\pi)^{d/2}\sqrt{\det\Sigma}},
\quad y\in\mathbb R^d.
\]
The asymptotic formula \eqref{llt} remains valid when $\psi$
is the indicator function of a bounded Borel set whose
boundary has Lebesgue measure zero.
In particular, eigenvalues of $A$ of modulus one are allowed
to have nontrivial Jordan blocks.
\end{theorem} 

This is the nondegenerate case of Problem \ref{Do-problem}
(Problem 2.1 in \cite{DolgopyatICM}).
For a noncentered observable, subtract its mean before forming $S_n$.
Positive asymptotic variance is needed to exclude degenerate
cases such as continuous coboundaries.

The MLLT in this setting also admits a relatively simple proof.

\begin{corollary}\label{cor:toral-mllt}
Under the assumptions of Theorem \ref{thm:toral-llt}, 
for every $a,b\in C(\T^m,\mathbb C)$ and $\psi\in C_c(\R^d)$, we have 
\[
\lim_{n\to\infty}\sup_{y\in\R^d}
\left|n^{d/2}\mu\left(a(b\circ T^n)\psi(S_n-\sqrt n\,y)\right)
-\mu(a)\mu(b)g_\Sigma(y)\int_{\R^d}\psi(x)\,\rd x\right|
= 0.
\]
\end{corollary} 

The {\bf key observation} is that {\bf one stable--unstable rectangle suffices}. 
Under positive definiteness of the covariance $\Sigma$,
Lemma \ref{lem:rectangle-nonconstant} shows that $\omega\cdot\mathcal C$
is nonconstant for every unit vector $\omega\in\mathbb R^d$.
Using finitely many stable translates of this rectangle,
Lemma \ref{lem:averaging-contraction} establishes a contraction bound for
$K=P_uP_s$.
Finally, Lemma \ref{lem:outer-frequency} applies this bound via repeated
insertions of $K$ at well-separated times.

\subsection{Directional exponential mixing}
\label{app:toral-mixing}

We first prove a directional exponential mixing estimate by Fourier analysis.
This estimate also gives the existence of the asymptotic covariance matrix. 

Given $A\in\mathrm{GL}(m,\Z)$, 
let $\R^m= E^s \oplus E^c\oplus E^u $ be the real generalized
eigenspace decomposition of $A$, where $ E^s $, $E^c$, and $ E^u $
are the {\bf stable}, {\bf center} and {\bf unstable generalized eigenspaces},
respectively. Here $ E^s $, $E^c$, and $ E^u $ correspond to
eigenvalues of modulus less than one, equal to one, and
greater than one, respectively. Set $ E^{cs} =E^c\oplus E^s $. 

\begin{lemma}\label{lem:dense-stable-unstable}
Let $A\in\mathrm{GL}(m,\Z)$ have no eigenvalue that is
a root of unity, and let $ E^s $ and $ E^u $ be its stable and
unstable generalized eigenspaces, respectively. Then both
$ E^s $ and $ E^u $ project densely to $\T^m$.
\end{lemma}

\begin{proof}
We first consider $ E^s $. 
Let $W\subset\R^m$ be the smallest rational subspace containing $ E^s $, 
where a subspace is rational if it is spanned by vectors in $\Q^m$. 
Since both $A$ and $A^{-1}$ preserve $\Q^m$ and $ E^s $, 
the minimality of $W$ yields $AW=W$.

Let $\pi:\R^m\to\R^m/W$ be the induced quotient map. 
Since $W$ is rational, $\pi(\Z^m)$ is a lattice in $\R^m/W$, 
and the induced map $\overline{A}$ on $\R^m/W$ is a lattice automorphism.

Suppose for contradiction that $W\ne\R^m$. Since $W$ contains $ E^s $, 
every eigenvalue of $\overline{A}$ has modulus at least one. 
On the other hand, since $\overline{A}$ preserves the lattice $\pi(\Z^m)$, 
we have
\[
 |\det\overline{A}|=1,
\]
and hence every eigenvalue of $\overline{A}$ has modulus one. 
Moreover, the characteristic polynomial of
$\overline{A}$ is monic with integer coefficients and divides that of $A$. 
By Kronecker's theorem, every eigenvalue of $\overline{A}$ is a root of unity, 
and thus an eigenvalue of $A$, contradicting the hypothesis.

Therefore $W=\R^m$. Since a linear subspace of $\R^m$
projects densely to $\T^m$ if and only if it is not
contained in any proper rational subspace, the projection
of $ E^s $ is dense. Applying the same argument to $A^{-1}$
(for which $ E^u $ is the stable generalized eigenspace)
shows that $ E^u $ also projects densely to $\T^m$.
\end{proof} 

For a subspace $E\subset\R^m$, we define a seminorm by
\[
|p|_E:=\sup_{\substack{v\in E\\ |v|=1}}|p\cdot v|.
\] 
We write $D_E F$ for the derivative of $F$ along $E$.
Given an orthonormal basis $e_1,\ldots,e_{\dim E}$ of $E$,
set $D_E F=(\partial_{e_1}F,\ldots,\partial_{e_{\dim E}}F)$
and equip it with the Euclidean norm
\[
\norm{D_E F}_2
=\left(\sum_{j=1}^{\dim E}\norm{\partial_{e_j}F}_2^2\right)^{1/2},
\]
which is independent of the choice of orthonormal basis. 
Every unit vector $v\in E$ can be written as
$\displaystyle v=\sum_{j=1}^{\dim E}c_je_j$ with
$\displaystyle \sum_{j=1}^{\dim E}c_j^2=1$.
By the Cauchy--Schwarz inequality, we have 
\[
|p\cdot v|
=\left|\sum_{j=1}^{\dim E}c_j(p\cdot e_j)\right|
\leq \left(\sum_{j=1}^{\dim E}|p\cdot e_j|^2\right)^{1/2}.
\]
If the right-hand side is nonzero, equality is attained at
\[
v=\frac{\sum_{j=1}^{\dim E}(p\cdot e_j)e_j}
{\left(\sum_{j=1}^{\dim E}|p\cdot e_j|^2\right)^{1/2}};
\]
if it vanishes, then $p\cdot v=0$ for all $v\in E$, so $|p|_E=0$.
Taking the supremum over all unit vectors $v\in E$ yields
\[
|p|_E^2=\sum_{j=1}^{\dim E}|p\cdot e_j|^2.
\]

\begin{lemma}\label{lem:directional-mixing}
Let $Tx=Ax$ on $\T^m$, where $A\in\mathrm{GL}(m,\Z)$
has no root of unity as an eigenvalue. 
Let $ E^u $ and $ E^{cs} $ denote the unstable 
and center-stable generalized eigenspaces of $A$, respectively. 
There exist constants $C,c>0$, depending only on $A$ 
and the fixed Euclidean metric, 
such that for every $F,G\in C^1(\T^m,\mathbb{C})$ and every integer $r\ge0$,
\begin{equation}
\big|\av{F(G\circ T^r)}-\mu(F)\mu(G)\big|
\leq Ce^{-cr}
\left(
\norm{D_{ E^u }F}_2\norm{G}_2
+\norm{F}_2\norm{D_{ E^{cs} }G}_2
\right).
\end{equation}
\end{lemma}

\begin{proof}
We first establish a lower bound for $|p|_{ E^u }$ when $p\in\Z^m\setminus\{0\}$. 
Since $A$ has integer entries, its eigenvalues are algebraic, 
and its generalized eigenspaces admit bases with algebraic entries.
Taking real and imaginary parts gives a real basis
$u_1,\ldots,u_k$ of $ E^u $ with algebraic entries.
Scaling these vectors by a common positive integer, 
we may assume that all their coordinates are algebraic
integers in a fixed number field $K\subset\R$.

By Lemma \ref{lem:dense-stable-unstable}, 
the projection of $ E^u $ is dense in $\T^m$, 
so no nonzero $p\in\Z^m$ vanishes identically on $ E^u $. 
Thus, for each $p\in\Z^m\setminus\{0\}$, 
there exists an index $j\in\{1,\ldots,k\}$ such that
\[
\alpha=p\cdot u_j\ne0.
\]
Since $\alpha \in K$ is a nonzero algebraic integer, its
field norm $N_{K/\mathbb{Q}}(\alpha)$ is a nonzero integer.  
Set $q=[K:\mathbb Q]$. 
Since $K/\mathbb Q$ is a finite separable extension
of degree $q$, there are exactly $q$ distinct field embeddings
\[
\sigma_1,\ldots,\sigma_q:K\hookrightarrow\mathbb C.
\]
Each embedding sends every rational number to itself:
\[
\sigma_r(a)=a,
\quad a\in\mathbb Q,\quad 1\leq r\leq q.
\]
Since $K\subset\mathbb R$, the map $a\mapsto a$
from $K$ into $\mathbb C$ is one of these embeddings.
After relabeling, we may assume that
$\sigma_1(a)=a$, $a\in K$. 
The formula for the field norm in terms of embeddings gives
\[
N_{K/\mathbb Q}(\alpha)
=\prod_{r=1}^q\sigma_r(\alpha);
\]
see \cite[Chapter I, Proposition 2.6(iii)]{Neukirch99}.
Taking absolute values and using $\sigma_1(\alpha)=\alpha$,
we obtain
\[
\big|N_{K/\mathbb Q}(\alpha)\big|
=|\alpha|\prod_{r=2}^q|\sigma_r(\alpha)|.
\]
Since there are only finitely many fixed basis vectors and embeddings, 
$|\sigma_r(\alpha)|\leq C|p|$ uniformly in $j$ and $r$. 
Since $\alpha$ is a nonzero algebraic integer,
its norm is a nonzero rational integer. 
Combining these two facts, we have 
\[
1
\le\big|N_{K/\mathbb Q}(\alpha)\big|
=|\alpha|\prod_{r=2}^q|\sigma_r(\alpha)|
\leq C_0|\alpha|\,|p|^{q-1},
\]
where $C_0>0$ depends only on the fixed basis and
embeddings, and is independent of $p$ and $j$. 
Since $|\alpha|\leq |u_j|\,|p|_{ E^u }$,
it follows that there exist constants $c_0>0$ and $b>0$ such that
\[
|p|_{ E^u }\geq c_0|p|^{-b},
\quad p\in\Z^m\setminus\{0\}.
\]

Exponential contraction of $A^{-r}$ on $ E^u $ yields 
constants $C_A,\lambda>0$ such that
\[
\norm{A^{-r}|_{ E^u }}\leq C_A e^{-\lambda r},
\quad r\ge0.
\]
We set $B=A^{\mathsf{T}}$. 
Using $p\cdot v = p\cdot A^r(A^{-r}v) = (B^r p)\cdot A^{-r}v$ for $v\in E^u $, 
we get
\[
|p|_{ E^u }
=\sup_{\substack{v\in E^u \\ |v|=1}} |(B^r p)\cdot A^{-r}v|
\leq C_A e^{-\lambda r}|B^r p|_{ E^u }.
\]

For $p\in\Z^m\setminus\{0\}$ and $r\ge0$, we define
\[
M_r(p):=\max\bigl\{|B^r p|_{ E^u },\,|p|_{ E^{cs} }\bigr\}.
\]
Since $\R^m= E^u \oplus E^{cs} $, the quantity
$|p|_{ E^u }+|p|_{ E^{cs} }$ defines a norm on the dual space
$(\R^m)^*$. By equivalence of norms in finite dimensions,
there exists a constant $C_1>0$, depending only on this
splitting, such that
\[
|p|
\leq C_1\left(|p|_{ E^u }+|p|_{ E^{cs} }\right)
\leq C_1(C_A+1)M_r(p).
\] 
Thus, we obtain 
\[
M_r(p)\geq |B^r p|_{ E^u }
\geq C_A^{-1}e^{\lambda r}|p|_{ E^u }
\geq c_0 C_A^{-1}e^{\lambda r}|p|^{-b}
\geq \frac{c_0 C_A^{-1}}{C_1^b(C_A+1)^b} e^{\lambda r}M_r(p)^{-b}.
\]
Hence, there exist constants $c_1>0$ and
$c=\lambda/(b+1)>0$ such that
\[
M_r(p)=\max\bigl\{|B^r p|_{ E^u },\,|p|_{ E^{cs} }\bigr\}
\geq c_1 e^{cr},
\quad p\in\Z^m\setminus\{0\},\quad r\ge0.
\]

Expand in Fourier series with Fourier coefficients
\[
\widehat{F}(p)
=\int_{\T^m}F(x)e^{-2\pi i p\cdot x}\,\rd\mu(x).
\]
Since $B=A^{\mathsf T}$ and $B^r$ maps $\Z^m$ bijectively
onto itself, we have
\[
\widehat{G\circ T^r}(q)=\widehat G(B^{-r}q).
\]
By Parseval's identity and the formula for
$\widehat{G\circ T^r}$, we have
\[
\mu\left(F(G\circ T^r)\right)
=\sum_{q\in\Z^m}\widehat F(-q)\widehat G(B^{-r}q)
=\sum_{p\in\Z^m}\widehat F(-B^rp)\widehat G(p),
\]
where the last equality follows from the change of variables
$q=B^rp$, since $B^r$ maps $\Z^m$ bijectively onto itself. 
The term with $p=0$ equals
$\widehat F(0)\widehat G(0)=\mu(F)\mu(G)$.
Subtracting this term gives
\[
\mu\left(F(G\circ T^r)\right)-\mu(F)\mu(G)
=\sum_{p\ne0}\widehat F(-B^rp)\widehat G(p).
\]
The series converges absolutely, since the
Cauchy--Schwarz inequality and Parseval's identity give
\[
\sum_{p\ne0}|\widehat F(-B^rp)\widehat G(p)|
\le
\left(\sum_{p\ne0}|\widehat F(-B^rp)|^2\right)^{1/2}
\left(\sum_{p\ne0}|\widehat G(p)|^2\right)^{1/2}
\leq \|F\|_2\|G\|_2.
\] 
Integration by parts on the torus gives
$\widehat{\partial_{e_j}F}(p)=2\pi i(p\cdot e_j)\widehat F(p)$. 
Applying Parseval's identity to each directional derivative,
we obtain
\begin{align}
\|D_EF\|_2^2
=\sum_{j=1}^{\dim E}\sum_{p\in\Z^m}
  \left|\widehat{\partial_{e_j}F}(p)\right|^2
=4\pi^2\sum_{p\in\Z^m}
  \left(\sum_{j=1}^{\dim E}|p\cdot e_j|^2\right)
  |\widehat F(p)|^2
=4\pi^2\sum_{p\in\Z^m}|p|_E^2|\widehat F(p)|^2.
\end{align}

Set
\[
\Lambda_r
=\bigl\{p\in\Z^m\setminus\{0\}:
|B^r p|_{ E^u }\geq |p|_{ E^{cs} }\bigr\}.
\]
For $p\in\Lambda_r$, we have $|B^r p|_{ E^u }\geq c_1 e^{cr}$.
Applying the Cauchy--Schwarz inequality, changing
variables $q=-B^r p$ in the first factor, and using
Parseval's identity gives
\begin{align}
\left|\sum_{p\in\Lambda_r}
\widehat{F}(-B^r p)\widehat{G}(p)\right|
&\leq C e^{-cr}
\left(\sum_{p\ne0}|B^r p|_{ E^u }^2
|\widehat{F}(-B^r p)|^2\right)^{1/2}
\left(\sum_{p\ne0}|\widehat{G}(p)|^2\right)^{1/2}\\
&\leq C e^{-cr}\norm{D_{ E^u }F}_2\norm{G}_2.
\end{align}
For $p\in(\Z^m\setminus\{0\})\setminus\Lambda_r$, we have
$|p|_{ E^{cs} }\geq c_1 e^{cr}$. Similarly, we derive 
\begin{align}
\left|\sum_{\substack{p\ne0\\ p\notin\Lambda_r}}
\widehat{F}(-B^r p)\widehat{G}(p)\right|
&\leq C e^{-cr}
\left(\sum_{p\ne0}|\widehat{F}(-B^r p)|^2\right)^{1/2}
\left(\sum_{p\ne0}|p|_{ E^{cs} }^2
|\widehat{G}(p)|^2\right)^{1/2}\\
&\leq C e^{-cr}\norm{F}_2\norm{D_{ E^{cs} }G}_2.
\end{align}
The lemma follows by summing these two bounds. 
\end{proof}

The directional exponential mixing estimate above implies
that the asymptotic covariance matrix exists 
and is positive semidefinite. 

\begin{corollary}\label{cor:asymptotic-covariance}
Let $T(x)=Ax$ be a toral automorphism of $\mathbb T^m$, 
where $A\in\mathrm{GL}(m,\mathbb Z)$ has no eigenvalue that is a root of unity.
Let $\varphi\in C^1(\mathbb T^m,\mathbb R^d)$ satisfy
$\mu(\varphi)=\mathbf 0$.
Then the limit
$\displaystyle 
\Sigma=\lim_{n\to\infty}\frac1n\mu(S_nS_n^{\mathsf T})$ 
exists and is a symmetric positive semidefinite matrix.
Moreover,
\[
\Sigma
=\sum_{j\in\mathbb Z}
\mu\left(\varphi(\varphi\circ T^j)^{\mathsf T}\right),
\]
where the series converges absolutely. 

Furthermore, there exists a constant $C>0$, depending only on $T$ and
$\varphi$, such that
\begin{equation}\label{second}
\mu(S_\ell S_\ell^{\mathsf T})=\ell\Sigma+O(1),
\quad
\left\|\sum_{j\in J}\varphi\circ T^j\right\|_2^2
\leq C|J|
\end{equation}
for every integer $\ell\ge1$ and every finite set
$J\subset\mathbb Z$.
\end{corollary}

\begin{proof}
Throughout this proof, we use $\|\cdot\|$ to denote the Euclidean
operator norm on $d\times d$ matrices.
For $j\in\mathbb Z$, set $C_j=\mu\left(\varphi(\varphi\circ T^j)^{\mathsf T}\right)$.
Applying Lemma \ref{lem:directional-mixing} to the
coordinates of $\varphi$ gives
$\|C_j\|\leq Ce^{-cj}$ for $j\ge0$.
Since $C_{-j}=C_j^{\mathsf T}$ by $T$-invariance of $\mu$,
we obtain
\[
\|C_j\|\leq Ce^{-c|j|},
\quad j\in\mathbb Z.
\]
Consequently, the matrix series $\sum_{j\in\mathbb Z}C_j$ converges absolutely.
Expanding the product and using $T$-invariance gives 
\[
\mu(S_\ell S_\ell^{\mathsf T})
=\sum_{|j|<\ell}(\ell-|j|)C_j.
\]
Hence
\[
\left\|\mu(S_\ell S_\ell^{\mathsf T})-\ell\sum_{j\in\mathbb Z}C_j\right\|
\leq
\sum_{|j|<\ell}|j|\|C_j\|
+\ell\sum_{|j|\ge\ell}\|C_j\|
\leq C.
\]
Dividing the preceding estimate by $\ell$ and letting
$\ell\to\infty$ shows that the asymptotic covariance matrix
exists and satisfies
\[
\Sigma
=\lim_{\ell\to\infty}\frac1\ell
\mu(S_\ell S_\ell^{\mathsf T})
=\sum_{j\in\mathbb Z}C_j.
\]
Substituting this identity into the preceding bound proves
the first estimate in \eqref{second}. 

The identity $C_{-j}=C_j^{\mathsf T}$ implies that
$\Sigma$ is symmetric.
For every $t\in\mathbb R^d$,
\[
t^{\mathsf T}\Sigma t
=\lim_{\ell\to\infty}\frac1\ell
\mu\left((t\cdot S_\ell)^2\right)
\geq0,
\]
which implies that $\Sigma$ is positive semidefinite.

Finally, for every finite set $J\subset\mathbb Z$,
$T$-invariance and exponential correlation decay give
\begin{align}
\left\|\sum_{j\in J}\varphi\circ T^j\right\|_2^2
=\sum_{i,j\in J} \mu\left((\varphi\circ T^i)\cdot(\varphi\circ T^j)\right)
\leq C\sum_{i\in J}\sum_{j\in J}e^{-c|j-i|}
\leq C|J|.
\end{align}
This proves the second estimate in \eqref{second}.
\end{proof}

\subsection{Characteristic function estimates}
\label{app:toral-characteristic}

We next obtain a Gaussian approximation near zero
and decay estimates for the remaining frequencies in each fixed ball.
The first estimate follows from directional exponential
mixing and a blocking argument. 
The second uses a stable--unstable rectangle
and contraction of twisted translation averages. 

\begin{lemma}[Central characteristic function estimate]
\label{lem:central}
Under the assumptions of
Corollary \ref{cor:asymptotic-covariance}, set
$\Phi_n(t)=\mu(e^{it\cdot S_n})$ and $Q(t)=t^{\mathsf T}\Sigma t$.  
As $n\to\infty$, we have
\begin{equation}\label{central}
\sup_{|t|\leq (\log n)^2/\sqrt n}
\left|\Phi_n(t)-e^{-nQ(t)/2}\right|
=O(n^{-1/8}).
\end{equation}
\end{lemma}

\begin{proof}
For sufficiently large $n$, we set
\[
\ell=\lfloor n^{1/3}\rfloor, \quad
r=\lceil D\log n\rceil, \quad
p=\left\lfloor\frac{n}{\ell+r}\right\rfloor,
\]
where $D>0$ will be chosen below.
For $0\leq j<p$ and $1\leq q\leq p$, we define
\[
I_j=\{j(\ell+r),\ldots,j(\ell+r)+\ell-1\},\quad 
J_q=\bigcup_{j=0}^{q-1}I_j, \quad
\Psi_q(t) =\mu\left( \exp\left(it\cdot 
\sum_{k\in J_q}\varphi\circ T^k\right)\right).
\]

In particular, $\Psi_1(t)=\Phi_\ell(t)$.
The number of indices in $\{0,\ldots,n-1\}\setminus J_p$ satisfies 
\[
h=n-p\ell =pr+\left(n-p(\ell+r)\right) <pr+\ell+r =O(n^{2/3}\log n).
\]
Using $|e^{iu}-e^{iv}|\leq|u-v|$ for $u,v\in \mathbb{R}$, 
the Cauchy--Schwarz inequality, and \eqref{second},
we obtain
\begin{align}\label{lem:central-(1)}
|\Phi_n(t)-\Psi_p(t)|
\leq |t|\left\|\sum_{k\in\{0,\ldots,n-1\}\setminus J_p}
\varphi\circ T^k\right\|_2
\leq C|t|\sqrt h.
\end{align}

Fix constants $\lambda>0$ and $b\geq0$ such that
\[
\|A^{-j}|_{E^u}\|\leq Ce^{-\lambda j},
\quad
\|A^j|_{E^{cs}}\|\leq C(1+j)^b,
\quad j\geq0.
\]
The first estimate follows from exponential contraction
of $A^{-1}$ on $E^u$.
The second follows from contraction on the stable subspace
and polynomial growth on the generalized eigenspaces
corresponding to eigenvalues of modulus one.

Fix $2\leq q\leq p$ and let $\tau_q=(q-2)(\ell+r)+\ell-1$
be the last index of $I_{q-2}$. Then
\[
I_{q-1}=\{\tau_q+r+1,\ldots,\tau_q+r+\ell\}.
\]
Set $\displaystyle F_q =\exp\left(it\cdot\sum_{k\in J_{q-1}}
\varphi\circ T^{k-\tau_q}\right)$ and $G=e^{it\cdot S_\ell}$.
By $T$-invariance of $\mu$, we obtain 
\[
\Psi_q(t)=\mu\left(F_q(G\circ T^{r+1})\right), \quad
\mu(F_q)=\Psi_{q-1}(t), \quad
\mu(G)=\Phi_\ell(t).
\]
Every index $k\in J_{q-1}$ satisfies $k\leq\tau_q$,
and these indices are distinct.
The chain rule gives
\[
\|D_{E^u}F_q\|_\infty
\leq C|t|\sum_{k\in J_{q-1}}\|A^{k-\tau_q}|_{E^u}\|
\leq C|t|\sum_{j=0}^{\infty}e^{-\lambda j}
\leq C|t|.
\]
Similarly, by setting $a=b+1$, we have
\[
\|D_{E^{cs}}G\|_\infty
\leq C|t|\sum_{j=0}^{\ell-1}
\|A^j|_{E^{cs}}\|
\leq C|t|\ell^a.
\]
Since $|F_q|=|G|=1$ and $\mu(\mathbb T^m)=1$, we have
$\|F_q\|_2=\|G\|_2=1$.
Applying Lemma \ref{lem:directional-mixing} and using
the preceding derivative bounds, we obtain
\begin{align}
|\Psi_q(t)-\Psi_{q-1}(t)\Phi_\ell(t)|
&=\left|\mu\left(F_q(G\circ T^{r+1})\right)-\mu(F_q)\mu(G)\right|\\
&\leq Ce^{-c(r+1)}
\left(\|D_{E^u}F_q\|_2\|G\|_2+\|F_q\|_2\|D_{E^{cs}}G\|_2\right)\\
&\leq Ce^{-c r}
\left(\|D_{E^u}F_q\|_\infty+\|D_{E^{cs}}G\|_\infty\right)
\leq C e^{-c r}|t|(1+\ell^a).
\end{align} 
Iterating over $q=2,\ldots,p$ and using
$|\Phi_\ell(t)|\leq1$, we obtain
\[
|\Psi_p(t)-\Phi_\ell(t)^p|
\leq Cpe^{-cr}|t|(1+\ell^a)
\leq Cn^{-2},
\quad |t|\leq1.
\]
Choose $D$ sufficiently large that $cD>2+(a+2)/3$.  
Combining this with \eqref{lem:central-(1)} gives
\begin{align}
|\Phi_n(t)-\Phi_\ell(t)^p|
\leq|\Phi_n(t)-\Psi_p(t)|+|\Psi_p(t)-\Phi_\ell(t)^p|
\leq C\left(|t|\sqrt h+n^{-2}\right),
\quad |t|\leq1.
\end{align} 

Since $\mu(S_\ell)=0$, Taylor's formula, \eqref{second},
and $\|S_\ell\|_\infty\leq\ell\|\varphi\|_\infty$ give
\begin{align}
\Phi_\ell(t)
=1-\frac12\mu\left((t\cdot S_\ell)^2\right)
+O\left(|t|^3\|S_\ell\|_\infty\,\mu(|S_\ell|^2)\right)
=1-\frac12\ell Q(t)
+O\left(|t|^2+\ell^2|t|^3\right).
\end{align} 
Using $|e^{-x}-1+x|\leq x^2/2$ for $x\geq0$ 
and Corollary \ref{cor:asymptotic-covariance}, we obtain
\[
\left|
e^{-\ell Q(t)/2}
-\left(1-\frac12\ell Q(t)\right)
\right|
\leq \ell^2 Q(t)^2
\leq C\ell^2|t|^4.
\]
Consequently, for $|t|\leq1$,
\[
|\Phi_\ell(t)-e^{-\ell Q(t)/2}|
\leq C\left(|t|^2+\ell^2|t|^3\right).
\]
Since $\Phi_\ell(t)$ and $e^{-\ell Q(t)/2}$ have modulus at most one, 
the inequality $|z^p-w^p|\leq p|z-w|$ for $|z|,|w|\leq1$ gives
\[
|\Phi_\ell(t)^p-e^{-p\ell Q(t)/2}|
\leq Cp\left(|t|^2+\ell^2|t|^3\right).
\]
Since $n-p\ell=h\geq0$ and $Q(t)\geq0$, the inequality
$0\leq1-e^{-x}\leq x$ for $x\geq0$ gives
\begin{align}
|e^{-p\ell Q(t)/2}-e^{-nQ(t)/2}|
=e^{-p\ell Q(t)/2}\left(1-e^{-hQ(t)/2}\right)
\leq C hQ(t)
\leq Ch|t|^2.
\end{align}
By the triangle inequality and the preceding estimates,
\begin{align}
|\Phi_n(t)-e^{-nQ(t)/2}|
&\leq |\Phi_n(t)-\Phi_\ell(t)^p|
+|\Phi_\ell(t)^p-e^{-p\ell Q(t)/2}|
+|e^{-p\ell Q(t)/2}-e^{-nQ(t)/2}|\\
&\leq C\left(|t|\sqrt h+n^{-2}
+p|t|^2+p\ell^2|t|^3+h|t|^2\right), \quad |t|\leq1.
\end{align} 
For sufficiently large $n$, the range
$|t|\leq (\log n)^2/\sqrt n$ lies in $|t|\leq1$.
On this range,
\[
|t|\sqrt h \leq C n^{-1/6}(\log n)^{5/2}, \quad
p|t|^2+p\ell^2|t|^3+h|t|^2 \leq C n^{-1/6}(\log n)^6.
\]
It follows that
\[
\sup_{|t|\leq (\log n)^2/\sqrt n}
|\Phi_n(t)-e^{-nQ(t)/2}|
\leq Cn^{-1/6}(\log n)^6
=O(n^{-1/8}),
\]
which proves this lemma.
\end{proof}

We now turn to the remaining frequencies.
The following construction relates positive asymptotic
variance to the values of a stable--unstable rectangle. 

By Lemma \ref{lem:dense-stable-unstable}, 
both $ E^s $ and $ E^u $ project densely onto $\T^m$. 
Thus, for every $p\in\Z^m\setminus\{0\}$,
the linear functional $v\mapsto p\cdot v$ is not identically zero
on either $ E^s $ or $ E^u $. 
For each $p\in\Z^m\setminus\{0\}$ and $k\in\Z$,
the sets $\{v\in E^s  : p\cdot v=k\}$ and $\{v\in E^u  : p\cdot v=k\}$
are proper affine hyperplanes in $ E^s $ and $ E^u $, respectively.
Each of these countable unions has Lebesgue measure zero. 
Thus, there exist $x_s\in E^s $ and $x_u\in E^u $ such that
$p\cdot x_s\notin\Z$ and $p\cdot x_u\notin\Z$
for every $p\in\Z^m\setminus\{0\}$.
Therefore, the cyclic subgroups $\{jx_s+\Z^m:j\in\Z\}$ and
$\{jx_u+\Z^m:j\in\Z\}$ are both dense in $\T^m$. 

Given $v\in \mathbb{R}^m$, 
we write $\D_v f(x)=f(x+v)-f(x)$ and define
\begin{equation}\label{rect}
 \mathcal C(x):=\sum_{j\in\Z}\D_{x_s}\D_{x_u}(\varphi\circ T^j)(x).
\end{equation} 
For every $j\in\Z$, we have 
$$
\D_{x_s}\D_{x_u}(\varphi\circ T^j)=(\D_{A^jx_s}\D_{A^jx_u}\varphi)\circ T^j.
$$
Since $x_s\in E^s$ and $x_u\in E^u$, 
there exist constants $C,c,L_\varphi>0$ such that
\[
\|\D_{x_s}\D_{x_u}(\varphi\circ T^j)\|_\infty
\leq 2L_\varphi\min\{|A^jx_s|,|A^jx_u|\}
\leq Ce^{-c|j|},
\quad j\in\Z.
\]
Thus, the series in \eqref{rect} converges uniformly and
defines a continuous function $\mathcal C$.
Each summand has zero Haar mean by translation invariance,
so $\mu(\mathcal C)=0$.

\begin{lemma}\label{lem:rectangle-nonconstant}
Let $x_s\in E^s $ and $x_u\in E^u $ each generate a dense cyclic
subgroup of $\T^m$, and let $\mathcal C$ be defined by
\eqref{rect}. If $\Sigma$ is positive definite, then
$\omega\cdot\mathcal C$  is nonconstant for every unit $\omega\in\R^d$. 
\end{lemma}

\begin{proof}
Fix a unit vector $\omega\in\R^d$, set $f=\omega\cdot\varphi$,
and consider
\[
 H(y)=\sum_{j\in\Z}\int_{\T^m} f(x)\,f\left(T^j(x+y)\right)\,\rd\mu(x).
\]
For $j\ge 0$, the change of variables $z=x+y$ and Lemma \ref{lem:directional-mixing} give
\[
\int_{\T^m} f(x)\,f\left(T^j(x+y)\right)\,\rd\mu(x)
=\int_{\T^m} f(z-y)f(T^j z)\,\rd\mu(z)=O(e^{-cj})
\]
uniformly in $y$. Similarly, for $j<0$, 
$T^j$-invariance of $\mu$ and the change of variables $z=T^j(x+y)$ yield 
\[
\int_{\T^m} f(x)\,f\left(T^j(x+y)\right)\,\rd\mu(x)
=\int_{\T^m} f(T^{-j}z - y)f(z)\,\rd\mu(z)=O(e^{cj})
\]
uniformly in $y$. 
The uniform convergence of the defining series shows that $H$ is continuous.
For every $x\in\T^m$ and $j\in\Z$, invariance of Haar measure
under translations and $T^j$ gives 
\[
\int_{\T^m}f(T^j(x+y))\,\rd\mu(y)=\mu(f)=0.
\]
Thus, every term in the series defining $H$ has zero
integral in $y$, and hence $\mu(H)=0$. 
Moreover, using $f=\omega\cdot\varphi$ and the series
representation of $\Sigma$, we obtain
\[
H(0)
=\sum_{j\in\Z}\mu\left(f(f\circ T^j)\right)
=\omega^{\mathsf T}\Sigma\omega
=Q(\omega)>0.
\] 
If $\omega\cdot\mathcal C$ were constant, 
it would equal its mean $\mu(\omega\cdot\mathcal C)=0$. 
Suppose $\omega\cdot\mathcal C\equiv 0$. Then
\[
\D_{x_s}\D_{x_u} H(y)
=\int_{\T^m}f(x)\,\omega\cdot\mathcal C(x+y)\,\rd\mu(x)
=0.
\]
Hence $\D_{x_u} H$ is continuous and invariant under translation by $x_s$.
Because the cyclic subgroup generated by $x_s$ is dense in $\T^m$,
$\D_{x_u} H$ is constant. By translation invariance of Haar measure,
\[
\mu(\D_{x_u} H)
=\int_{\T^m}\left(H(y+x_u)-H(y)\right)\,\rd\mu(y)
=0,
\]
so $\D_{x_u} H=0$, meaning that $H$ is invariant under translation by $x_u$.
Density of the cyclic subgroup generated by $x_u$ and continuity of $H$
then force $H$ to be constant. Since $\mu(H)=0$, we get $H\equiv 0$,
contradicting $H(0)=Q(\omega)>0$. Therefore $\omega\cdot\mathcal C$ is
nonconstant.
\end{proof}

We use the rectangle constructed above to prove
contraction of an average of twisted translations. 

Fix $R>0$ and consider $|t|\leq R$.
Define the unitary operator $U$ on $L^2(\mu)$ by
\[
Uv(x)=e^{it\cdot\varphi(x)}v(Tx).
\]
For the fixed vectors $x_s\in E^s$ and $x_u\in E^u$, set
\[
b_{x_s}=\sum_{j\geq0}\D_{x_s}(\varphi\circ T^j), \quad
b_{x_u}=-\sum_{j<0}\D_{x_u}(\varphi\circ T^j).
\]
The same series define $b_w$ for every $w\in E^s$
using the sum over $j\geq0$, and for every $w\in E^u$
using the negative sum over $j<0$.
For $w\in E^s\cup E^u$, define
\[
V_wv(x)=e^{-it\cdot b_w(x)}v(x+w).
\]
We write $V_s:=V_{x_s}$, $V_u:=V_{x_u}$. 
The series defining $b_{x_s}$ and $b_{x_u}$ converge
uniformly, so we may apply the difference operators termwise.
Since translations commute, we obtain
\begin{align}
\D_{x_u}b_{x_s}-\D_{x_s}b_{x_u}
=\sum_{j\ge0}\D_{x_u}\D_{x_s}(\varphi\circ T^j)
+\sum_{j<0}\D_{x_s}\D_{x_u}(\varphi\circ T^j)
=\sum_{j\in\Z}\D_{x_s}\D_{x_u}(\varphi\circ T^j)
=\mathcal C.
\end{align}
For every $w\in E^s\cup E^u$, the defining series gives
$b_w=\D_w\varphi+b_{Aw}\circ T$.
Combining this with the preceding identity, we obtain
by direct computation 
\begin{equation}\label{cov}
 V_wU^k=U^kV_{A^kw}\quad(k\in\Z),\quad
 V_sV_uV_s^{-1}V_u^{-1}=M_{e^{it\cdot\mathcal C}},
\end{equation}
where $M_g$ denotes the multiplication operator $v\mapsto gv$. 
Set
\[
 P_s=\tfrac12(I+V_s),\quad P_u=\tfrac12(I+V_u),\quad K=P_u P_s.
\]
Note that the operators $U$, $V_s$, $V_u$, $P_s$, $P_u$, and $K$ all depend on the frequency $t$. 

\begin{lemma}\label{lem:averaging-contraction}
Assume that $\Sigma$ is positive definite. 
For every $R>0$, there exists $c_R>0$ such that
\begin{equation}
\norm{K}_{L^2\to L^2}\leq e^{-c_R|t|^2}, \quad |t|\leq R.
\end{equation}
\end{lemma}

\begin{proof}
Fix $R>0$. For $0\le\rho\leq R$ and $|\omega|=1$ ($\omega\in\R^d$), define
\[
F_{\rho,\omega}(x)=
\begin{cases}
|e^{i\rho\omega\cdot\mathcal C(x)}-1|/\rho,
&0<\rho\leq R,\\
|\omega\cdot\mathcal C(x)|,
&\rho=0.
\end{cases}
\]
This function is jointly continuous in $(x,\rho,\omega)$. 

We claim that $F_{\rho,\omega}$ is not identically zero
for every $0\leq\rho\leq R$ and $|\omega|=1$.
For $\rho=0$, this follows from
$F_{0,\omega}=|\omega\cdot\mathcal C|$
and Lemma \ref{lem:rectangle-nonconstant}.
For $\rho>0$, suppose that $F_{\rho,\omega}\equiv0$.
Then
\[
\rho\omega\cdot\mathcal C(x)\in2\pi\mathbb Z
\quad\text{for every }x\in\mathbb T^m.
\]
Since $\rho\omega\cdot\mathcal C$ is continuous
and $\mathbb T^m$ is connected, this function must be constant.
This contradicts Lemma \ref{lem:rectangle-nonconstant}. 

Since translation by $x_s$ has dense orbits on $\mathbb T^m$,
for every $(x,\rho,\omega)$, there exists $j\in\mathbb Z$ such that
\[
F_{\rho,\omega}(x+jx_s)>0.
\]
By joint continuity, the inequality
$F_{\rho,\omega}(x+jx_s)>0$ remains valid in a neighborhood
of $(x,\rho,\omega)$ with the same integer $j$.
These neighborhoods form an open cover of
$\mathbb T^m\times[0,R]\times\mathbb S^{d-1}$,
and compactness gives a finite subcover. 
Hence, there exists an integer $J\geq0$ such that
\[
\delta_R:=
\min_{\substack{x\in\mathbb T^m\\
0\leq\rho\leq R\\
|\omega|=1}}
\max_{|j|\leq J}F_{\rho,\omega}(x+jx_s)>0.
\]

For $0<|t|\leq R$, set $\rho=|t|$ and $\omega=t/|t|$.
Then the definitions of $F_{\rho,\omega}$ and $\delta_R$ give
\begin{equation}\label{cover}
\max_{|j|\leq J}
|e^{it\cdot\mathcal C(x+jx_s)}-1|
=\rho\max_{|j|\leq J}F_{\rho,\omega}(x+jx_s)
\geq\rho\delta_R
=\delta_R|t|.
\end{equation}
For $t=0$, both sides of the inequality are zero.
Thus \eqref{cover} holds for every $x\in\mathbb T^m$ and $|t|\leq R$. 
Fix such a frequency $t$ and a unit vector $v\in L^2(\mu)$. 
Since $P_s$ and $P_u$ are contractions, $\|Kv\|_2\leq\|v\|_2=1$.
Define $\varepsilon\geq0$ by
\[
\varepsilon^2:=1-\|Kv\|_2^2.
\] 
For any unitary operator $V$ and any $w\in L^2(\mu)$,
the parallelogram identity gives
\[
\left\|\frac12(I+V)w\right\|_2^2
=\|w\|_2^2-\frac14\|(I-V)w\|_2^2.
\]
Since $K=P_uP_s$ and $\|v\|_2=1$, the preceding identity gives
\begin{align}
4\varepsilon^2
&=4\left(\|v\|_2^2-\|P_uP_sv\|_2^2\right)\\
&=4\left(\|v\|_2^2-\|P_sv\|_2^2\right)
+4\left(\|P_sv\|_2^2-\|P_uP_sv\|_2^2\right)\\
&=\|(I-V_s)v\|_2^2
+\|(I-V_u)P_sv\|_2^2.
\end{align}
This implies that 
\[
\|(I-V_s)v\|_2\leq2\varepsilon, \quad
\|P_sv-v\|_2=\frac12\|(V_s-I)v\|_2\leq\varepsilon.
\]
Since $\|I-V_u\|_{L^2\to L^2}\leq2$, the triangle inequality gives
\begin{align}
\|(I-V_u)v\|_2
\leq\|(I-V_u)P_sv\|_2 +\|(I-V_u)(v-P_sv)\|_2
\leq2\varepsilon+2\varepsilon
=4\varepsilon.
\end{align}
Unitarity also gives
\[
\|(V_\sigma^{-1}-I)v\|_2=\|(V_\sigma-I)v\|_2,\quad \sigma=s,u.
\]

For $|j|\leq J$, consider $W_j=V_s^j(V_sV_uV_s^{-1}V_u^{-1})V_s^{-j}$. 
It follows from \eqref{cov} that 
\[
W_j=M_{e^{it\cdot\mathcal C(\,\cdot+jx_s)}}.
\]
This operator is a product of at most $2J+4$ factors
from $\{V_s,V_s^{-1},V_u,V_u^{-1}\}$.
For any such product $W_1'\cdots W_\ell'$, the identity
\[
W_1'\cdots W_\ell'-I
=\sum_{a=1}^{\ell}
W_1'\cdots W_{a-1}'(W_a'-I)
\]
and unitarity give
\[
\|(W_1'\cdots W_\ell'-I)v\|_2
\leq\sum_{a=1}^{\ell}\|(W_a'-I)v\|_2
\leq 4\ell\varepsilon.
\]
Consequently, for $|j|\leq J$, we obtain 
\[
\int_{\mathbb T^m}|e^{it\cdot\mathcal C(x+jx_s)}-1|^2|v(x)|^2\,\rd\mu(x)
=\|(W_j-I)v\|_2^2 
\leq16(2J+4)^2\varepsilon^2.
\]
Squaring \eqref{cover}, using $\|v\|_2=1$,
and bounding the pointwise maximum by the sum, we obtain
\begin{align}
\delta_R^2|t|^2
&=\delta_R^2|t|^2 \int_{\mathbb T^m}|v(x)|^2\,\rd\mu(x)
\leq \int_{\mathbb T^m} \max_{|j|\leq J} 
|e^{it\cdot\mathcal C(x+jx_s)}-1|^2 |v(x)|^2\,\rd\mu(x)\\
&\leq \sum_{|j|\leq J} \int_{\mathbb T^m}
|e^{it\cdot\mathcal C(x+jx_s)}-1|^2 |v(x)|^2\,\rd\mu(x)
\leq 16(2J+1)(2J+4)^2\varepsilon^2
=C_J\varepsilon^2,
\end{align}
where $C_J=16(2J+1)(2J+4)^2$. 
Set $\kappa_R=\delta_R^2/C_J$. Then, 
\[
\|Kv\|_2^2
=1-\varepsilon^2
\leq1-\kappa_R|t|^2
\leq e^{-\kappa_R|t|^2}.
\]
Taking the supremum over all unit vectors $v\in L^2(\mu)$, 
we complete the proof by choosing $c_R=\kappa_R/2$. 
\end{proof}

To estimate correlations, we insert $K=P_uP_s$ at separated times.
The identity
\[
I-K=P_u(I-P_s)+(I-P_u)
\]
and the contraction property of $P_u$ give, for $F,G\in L^2(\mu)$,
\[
|\langle(I-K)F,G\rangle|
\leq
\|(I-P_s)F\|_2\|G\|_2
+\|F\|_2\|(I-P_u^*)G\|_2.
\]
Thus the insertion error is small when $P_sF$ is close to $F$
and $P_u^*G$ is close to $G$ in $L^2$.
To control these errors under repeated insertions,
we first establish a uniform bound for the unstable
H\"older seminorms of the functions produced by the iteration. 

For a function $f$ on $\mathbb T^m$, write
\[
\operatorname{Lip}(f)
:=\sup_{x\ne y} \frac{|f(x)-f(y)|}{d(x,y)}
\]
for its Lipschitz seminorm.
For an exponent $\alpha\in(0,1)$ to be fixed below,
write $[f]_{C^\alpha}$ for the usual H\"older seminorm.
For $v\in L^\infty(\mathbb T^m,\mathbb C)$, define
the {\bf unstable H\"older seminorm} by
\[
[v]_u :=\sup_{\substack{w\in E^u\\w\ne0}}
\frac{\|v(\cdot+w)-v\|_\infty}{|w|^\alpha}.
\] 
We choose $\alpha$ so that both $b_{x_s}$ and $b_{x_u}$ are $\alpha$-H\"older.
Let $f_j$ denote the summand indexed by $j$ in either defining series.
Contraction in the corresponding stable or unstable
direction and the chain rule give constants $a,b>0$ such that
\[
\|f_j\|_\infty\leq Ce^{-a|j|}, \quad 
\operatorname{Lip}(f_j)\leq Ce^{b|j|}.
\]
Choose and fix $0<\alpha<a/(a+b)$.
Then
\[
[f_j]_{C^\alpha}
\leq C\|f_j\|_\infty^{1-\alpha}\operatorname{Lip}(f_j)^\alpha
\leq Ce^{-[a(1-\alpha)-b\alpha]|j|}
<\infty.
\]
These seminorms are summable, so both $b_{x_s}$ and
$b_{x_u}$ are $\alpha$-H\"older.

\begin{lemma}\label{lem:outer-frequency}
Assume that $\Sigma$ is positive definite.
There exist $\gamma>0$ and an integer $k_0\geq1$ such that,
for every $R>0$, there are constants $c_R,C_R>0$ satisfying
\begin{equation}\label{outer}
|\Phi_n(t)|
\leq e^{-c_RM|t|^2}+C_RM e^{-\gamma k}
\end{equation}
for all integers $k\geq k_0$, $n\geq2k$, and $|t|\leq R$, 
where $M=\lfloor n/k\rfloor-1$.
Consequently, as $n\to\infty$,
\[
\sup_{(\log n)^2/\sqrt n\leq|t|\leq R}|\Phi_n(t)|=O_R(n^{-d-2}).
\]
\end{lemma}

\begin{proof}
Fix $R>0$ and $|t|\leq R$. 
We first prove that, for $\|v\|_\infty\leq1$ and $k\geq1$,
\begin{equation}\label{holder}
[K^*v]_u\leq[v]_u+C_R,
\quad 
[U^{-k}v]_u\leq C_R+Ce^{-\gamma k}[v]_u.
\end{equation}

For $\sigma\in\{s,u\}$, recall that $V_\sigma=V_{x_\sigma}$. 
Using translation invariance of $\mu$, we obtain
\begin{align}
\langle V_\sigma f,v\rangle_{L^2}
&=\int_{\mathbb T^m}
e^{it\cdot b_{x_\sigma}(x)}
\overline{f(x+x_\sigma)}v(x)\,\rd\mu(x)\\
&=\int_{\mathbb T^m}
\overline{f(y)}
e^{it\cdot b_{x_\sigma}(y-x_\sigma)}
v(y-x_\sigma)\,\rd\mu(y).
\end{align}
Therefore, the adjoint operator $V_\sigma^*$ is given by 
\[
V_\sigma^*v(x)
=e^{it\cdot b_{x_\sigma}(x-x_\sigma)}v(x-x_\sigma).
\]
For $\sigma\in\{s,u\}$ and $0\ne w\in E^u$, 
the inequality $|e^{ia}-e^{ib}|\leq|a-b|$ for $a,b\in \mathbb{R}$ gives
\begin{align}
\|V_\sigma^*v(\cdot+w)-V_\sigma^*v\|_\infty
&\leq \|v(\cdot+w-x_\sigma)-v(\cdot-x_\sigma)\|_\infty\\
&\quad + \|v\|_\infty \left\|e^{it\cdot b_{x_\sigma}(\cdot+w-x_\sigma)}
-e^{it\cdot b_{x_\sigma}(\cdot-x_\sigma)}\right\|_\infty\\
&\leq \|v(\cdot+w)-v\|_\infty
+|t|\|v\|_\infty \|b_{x_\sigma}(\cdot+w)-b_{x_\sigma}\|_\infty\\
&\leq \bigl([v]_u+R[b_{x_\sigma}]_{C^\alpha}\bigr)|w|^\alpha
\leq \bigl([v]_u+C_R\bigr)|w|^\alpha.
\end{align}
Dividing by $|w|^\alpha$ and taking the supremum over
$0\ne w\in E^u$ yields
\[
[V_\sigma^*v]_u\leq[v]_u+C_R.
\] 
Since $P_\sigma^*=\frac12(I+V_\sigma^*)$ preserves
the unit ball of $L^\infty$ and $K^*=P_s^*P_u^*$,
the first estimate in \eqref{holder} follows.

For the second estimate, write
\[
U^{-k}v(x)=e^{-it\cdot\sum_{j=1}^k\varphi(T^{-j}x)}v(T^{-k}x).
\]
Choose $\lambda>0$ such that
\[
\|A^j|_{E^s}\|+\|A^{-j}|_{E^u}\|
\leq Ce^{-\lambda j},
\quad  j\geq0.
\]
The chain rule gives
\[
\left\|
D_{E^u}\sum_{j=1}^k\varphi\circ T^{-j}
\right\|_\infty
\leq C\sum_{j=1}^k e^{-\lambda j}
\leq C.
\]
Using $\|v\|_\infty\leq1$ and
$|e^{ia}-e^{ib}|\leq|a-b|$ for real $a,b$,
we obtain, for $w\in E^u$ with $0<|w|\leq1$,
\begin{align}
&\|U^{-k}v(\cdot+w)-U^{-k}v\|_\infty\\
\leq & \|v(\cdot+A^{-k}w)-v\|_\infty +|t|\sum_{j=1}^k
\|\varphi(T^{-j}(\cdot+w))-\varphi(T^{-j}(\cdot))\|_\infty\\
\leq & [v]_u|A^{-k}w|^\alpha
+R\|D\varphi\|_\infty\sum_{j=1}^k|A^{-j}w|\\
\leq & Ce^{-\alpha\lambda k}[v]_u|w|^\alpha+C_R|w|
\leq  \left(Ce^{-\alpha\lambda k}[v]_u+C_R\right)|w|^\alpha.
\end{align}
Here we used exponential contraction of $A^{-1}$ on $E^u$
and the inequality $|w|\leq|w|^\alpha$ for $|w|\leq1$. 
Set $\displaystyle 
E_k(x)=\exp\left(-it\cdot\sum_{j=1}^k\varphi(T^{-j}x)\right)$,
so that $U^{-k}v=E_k(v\circ T^{-k})$ and $|E_k|=1$. 
Since $|E_k(\cdot+w)-E_k|\leq2$ and 
the composition with $T^{-k}$ preserves the $L^\infty$ norm, 
for $w\in E^u$ with $|w|>1$, we have 
\begin{align}
&\|U^{-k}v(\cdot+w)-U^{-k}v\|_\infty\\
\leq & \left\| E_k(\cdot+w)
\bigl[(v(\cdot+A^{-k}w)-v)\circ T^{-k}\bigr]\right\|_\infty
+\left\|(E_k(\cdot+w)-E_k)(v\circ T^{-k})\right\|_\infty\\
\leq & \|v(\cdot+A^{-k}w)-v\|_\infty +2\|v\|_\infty
\leq  [v]_u|A^{-k}w|^\alpha+2 \\
\leq & Ce^{-\alpha\lambda k}[v]_u|w|^\alpha+2
\leq \left(Ce^{-\alpha\lambda k}[v]_u+2\right)|w|^\alpha.
\end{align}
Thus, the second estimate in \eqref{holder} follows 
by setting $\gamma=\alpha\lambda$.

Define $v_0=\mathbf 1$ and $v_j=K^*U^{-k}v_{j-1}$ for $j\geq 1$. 
Since $U^{-k}$ and $K^*$ preserve the unit ball of
$L^\infty$, we have $\|v_j\|_\infty\leq1$.
By \eqref{holder},
\[
[v_j]_u 
\leq [U^{-k}v_{j-1}]_u+C_R
\leq Ce^{-\gamma k}[v_{j-1}]_u+C_R.
\]
Choose $k_0$ so that $Ce^{-\gamma k_0}\leq\frac12$.
Since $[v_0]_u=0$, iteration gives
\[
\sup_{j\geq0}[v_j]_u\leq C_R, \quad  k\geq k_0.
\]
For integers $q\geq k$, \eqref{cov} and the unitarity
of $U$ and $V_u$ give
\begin{align}
\|(I-P_s)U^q\mathbf 1\|_2
&=\frac12\|(I-V_s)U^q\mathbf 1\|_2
=\frac12\|(I-V_{A^qx_s})\mathbf 1\|_2,\\
\|(I-P_u^*)U^{-k}v_j\|_2
&=\frac12\|(I-V_u^*)U^{-k}v_j\|_2
=\frac12\|(I-V_u)U^{-k}v_j\|_2
=\frac12\|(I-V_{A^{-k}x_u})v_j\|_2.
\end{align} 

The series defining $b_w$ and exponential contraction give
\[
\|b_w\|_\infty\leq C|w|,
\quad  w\in E^s\cup E^u.
\]
Consequently,
\[
\|(I-V_{A^qx_s})\mathbf 1\|_2
\leq R\|b_{A^qx_s}\|_\infty
\leq C_R e^{-\lambda q}.
\]
For $w\in E^u$, the definition of $V_w$ gives 
\begin{align}
\|(I-V_w)v_j\|_2
&=\|v_j-e^{-it\cdot b_w}v_j(\cdot+w)\|_2\\
&\leq \|v_j-v_j(\cdot+w)\|_2 +\|(1-e^{-it\cdot b_w})v_j(\cdot+w)\|_2\\
&\leq \|v_j-v_j(\cdot+w)\|_\infty
+\|1-e^{-it\cdot b_w}\|_\infty  \|v_j(\cdot+w)\|_2\\
&\leq [v_j]_u|w|^\alpha+|t|\|b_w\|_\infty\|v_j\|_2
\leq C_R\bigl(|w|^\alpha+|w|\bigr).
\end{align}
Thus, for $q\geq k$ and $j\geq0$, the preceding estimates give
\begin{align}
\|(I-P_s)U^q\mathbf 1\|_2 +\|(I-P_u^*)U^{-k}v_j\|_2
&=\frac12\|(I-V_{A^qx_s})\mathbf 1\|_2 +\frac12\|(I-V_{A^{-k}x_u})v_j\|_2\nonumber\\
&\leq C_R\left(|A^qx_s|+|A^{-k}x_u|^\alpha+|A^{-k}x_u|\right)\nonumber\\
&\leq C_R\left(e^{-\lambda q}+e^{-\alpha\lambda k}+e^{-\lambda k}\right)
\leq C_Re^{-\gamma k}, \label{err}
\end{align}
where the last inequality uses $q\geq k$ and $\gamma=\alpha\lambda<\lambda$. 

Now let $M=\lfloor n/k\rfloor-1$ and set
$I_j=\langle v_j,U^{n-jk}\mathbf 1\rangle_{L^2}$ for $0\leq j\leq M$. 
For $1\leq j\leq M$, put $q=n-jk$.
Then $q\geq k$.
By unitarity of $U$ and the identity
$v_j=K^*U^{-k}v_{j-1}$, we have
\[
\begin{aligned}
I_{j-1}
&=\langle v_{j-1},U^{q+k}\mathbf 1\rangle_{L^2}
=\langle U^{-k}v_{j-1},U^q\mathbf 1\rangle_{L^2},\\
I_j
&=\langle K^*U^{-k}v_{j-1},U^q\mathbf 1\rangle_{L^2}
=\langle U^{-k}v_{j-1},KU^q\mathbf 1\rangle_{L^2}.
\end{aligned}
\]
Using $I-K=(I-P_u)+P_u(I-P_s)$, 
the Cauchy--Schwarz inequality and \eqref{err} give 
\[
\begin{aligned}
|I_{j-1}-I_j|
&=\left|
\langle U^{-k}v_{j-1},(I-K)U^q\mathbf 1\rangle_{L^2}
\right|\\
&\leq \|(I-P_u^*)U^{-k}v_{j-1}\|_2 \|U^q\mathbf 1\|_2
+\|P_u^*U^{-k}v_{j-1}\|_2 \|(I-P_s)U^q\mathbf 1\|_2
\leq C_Re^{-\gamma k}.
\end{aligned}
\]

Since $U^{-k}$ is unitary, for $1\leq j\leq M$, we have
\[
\|v_j\|_2
=\|K^*U^{-k}v_{j-1}\|_2
\leq\|K^*\|_{L^2\to L^2}\|U^{-k}v_{j-1}\|_2
=\|K^*\|_{L^2\to L^2}\|v_{j-1}\|_2.
\]
Iterating this inequality and using $\|v_0\|_2=1$ gives
\[
\|v_M\|_2
\leq\|K^*\|_{2\to2}^M\|v_0\|_2
=\|K\|_{2\to2}^M.
\]
Therefore, by the Cauchy--Schwarz inequality,
unitarity of $U$, and Lemma \ref{lem:averaging-contraction}, we derive 
\[
\begin{aligned}
|I_M|
=\left|\langle v_M,U^{n-Mk}\mathbf 1\rangle_{L^2}\right|
\leq\|v_M\|_2\|U^{n-Mk}\mathbf 1\|_2
=\|v_M\|_2
\leq\|K\|_{2\to2}^M
\leq e^{-c_RM|t|^2}.
\end{aligned}
\]
Since $v_0=\mathbf 1$, we have
$ I_0
=\langle\mathbf 1,U^n\mathbf 1\rangle_{L^2}
=\mu(e^{it\cdot S_n})
=\Phi_n(t)$. 
Therefore, we obtain 
\[
|\Phi_n(t)|
\leq|I_M|+\sum_{j=1}^M|I_{j-1}-I_j|
\leq e^{-c_RM|t|^2}+C_RMe^{-\gamma k},
\]
which proves \eqref{outer}.

For the last assertion, fix $D>0$ with $\gamma D>d+3$
and set $k=\lceil D\log n\rceil$.
For sufficiently large $n$, we have $k\geq k_0$,
$n\geq4k$, and $k\leq2D\log n$.
Hence
\[
M=\lfloor n/k\rfloor-1
\geq\frac{n}{2k}
\geq\frac{n}{4D\log n}.
\]
On $(\log n)^2/\sqrt n\leq|t|\leq R$, this gives
\[
M|t|^2
\geq\frac{n}{4D\log n}
\frac{(\log n)^4}{n}
=\frac{(\log n)^3}{4D}.
\]
The first term in \eqref{outer} therefore satisfies
\[
e^{-c_RM|t|^2}
\leq \exp\left(-\frac{c_R}{4D}(\log n)^3\right)
=O_R(n^{-d-2}),
\]
while the second term satisfies 
$Me^{-\gamma k} \leq n^{1-\gamma D} =O(n^{-d-2})$. 
This completes the proof.
\end{proof}

\subsection{Proofs of Theorem \ref{thm:toral-llt} and Corollary \ref{cor:toral-mllt}}
\label{app:toral-proofs}

We now combine the characteristic function estimates with Fourier inversion.
We continue with an auxiliary norm that allows us to pass
from Schwartz functions with compact Fourier support
to compactly supported continuous test functions. 

For a measurable function $h:\R^d\to\C$ with finite right-hand side
below, we define the {\bf cube-sum norm} by
\[
\|h\|_{\operatorname{cube}}:=\sum_{j\in\Z^d} \sup_{y\in j+[0,1]^d}|h(y)|.
\]
Positive homogeneity and the triangle inequality follow from those of
the supremum and the sum. Since unit cubes cover
$\R^d$ with unit volume, we have $\|h\|_{L^1}\leq\|h\|_{\operatorname{cube}}$.

\begin{lemma}\label{ch7:lem:schwartz-cube}
For every integer $N_0>d$, there exists a constant $C_{d,N_0}>0$ such that
\[
\|h\|_{\operatorname{cube}} \leq C_{d,N_0} \sup_{y\in\R^d}(1+|y|)^{N_0}|h(y)|
\]
for every $h\in\Sch(\R^d)$.
Consequently, if $\psi_n\to\psi$ in $\Sch(\R^d)$, then
\[
\|\psi_n-\psi\|_{\operatorname{cube}}\to 0
\quad\text{and}\quad
\|\psi_n-\psi\|_{L^1}\to 0.
\]
\end{lemma}

\begin{proof}
Fix an integer $N_0>d$ and set
$\displaystyle A_{N_0}(h):= \sup_{y\in\R^d}(1+|y|)^{N_0}|h(y)|$.
Fix $j\in\Z^d$. For any $y\in j+[0,1]^d$, we have $|y-j|\leq\sqrt{d}$,
so the triangle inequality gives
$1+|j|\leq 1+|y|+\sqrt{d}\leq(1+\sqrt{d})(1+|y|)$. Consequently,
\[
\|h\|_{\operatorname{cube}}
\leq (1+\sqrt{d})^{N_0}A_{N_0}(h)
\sum_{j\in\Z^d}(1+|j|)^{-N_0}.
\]
This yields the desired bound with
$\displaystyle C_{d,N_0}:=(1+\sqrt{d})^{N_0}\sum_{j\in\Z^d}(1+|j|)^{-N_0}<\infty$
since $N_0>d$. 
If $\psi_n\to\psi$ in $\Sch(\R^d)$, then $A_{N_0}(\psi_n-\psi)\to 0$,
proving convergence in the cube-sum norm and hence in $L^1$.
\end{proof}

Now we are ready to prove Theorem \ref{thm:toral-llt} and Corollary \ref{cor:toral-mllt}. 

\begin{proof}[Proof of Theorem \ref{thm:toral-llt}]
We first prove \eqref{llt} for
$\psi\in\mathcal S(\mathbb R^d)$ with compact Fourier support.
We use the Fourier transform convention
\[
\mathcal{F}\psi(t)
=\int_{\mathbb R^d}e^{-it\cdot x}\psi(x)\,\rd x.
\]
Choose $R>0$ such that
$\operatorname{supp}\mathcal{F}\psi\subset\{|t|\leq R\}$.
Fourier inversion and the change of variables
$\xi=\sqrt n\,t$ give
\begin{align}\label{thm:toral-llt-(1)}
n^{d/2}\mu\left(\psi(S_n-\sqrt n\,y)\right)
=\frac{1}{(2\pi)^d}
\int_{\mathbb R^d} e^{-i\xi\cdot y}\mathcal{F}\psi(\xi/\sqrt n)
\Phi_n(\xi/\sqrt n)\,\rd\xi.
\end{align}
On the region $|\xi|\leq(\log n)^2$, Lemma \ref{lem:central} gives
\[
\int_{|\xi|\leq(\log n)^2}
|\mathcal{F}\psi(\xi/\sqrt n)|
\left|
\Phi_n(\xi/\sqrt n)-e^{-\xi^{\mathsf T}\Sigma\xi/2}
\right|\,\rd\xi
=O_\psi\left(n^{-1/8}(\log n)^{2d}\right)
=o(1).
\]
On the remaining frequencies,
Lemma \ref{lem:outer-frequency} gives
\[
\int_{(\log n)^2<|\xi|\leq R\sqrt n}
|\mathcal{F}\psi(\xi/\sqrt n)\Phi_n(\xi/\sqrt n)|\,\rd\xi
=O_{R,\psi}(n^{-d/2-2})
=o(1).
\]
Since $\Sigma$ is positive definite, the Gaussian
$e^{-\xi^{\mathsf T}\Sigma\xi/2}$ is integrable. 

The preceding estimates and the positive definiteness of $\Sigma$ give
\[
\begin{aligned}
&\int_{\mathbb R^d} |\mathcal F\psi(\xi/\sqrt n)|
\left|\Phi_n(\xi/\sqrt n)-e^{-\xi^{\mathsf T}\Sigma\xi/2}\right|\,\rd\xi\\
\leq & C_\psi n^{-1/8}(\log n)^{2d}
+C_{R,\psi}n^{-d/2-2}
+\|\mathcal F\psi\|_\infty \int_{|\xi|>(\log n)^2}
e^{-\xi^{\mathsf T}\Sigma\xi/2}\,\rd\xi
\to 0.
\end{aligned}
\]
Moreover, $\mathcal F\psi(\xi/\sqrt n)\to\mathcal F\psi(0)$ 
for every $\xi$, and
\[
|\mathcal F\psi(\xi/\sqrt n)-\mathcal F\psi(0)|
e^{-\xi^{\mathsf T}\Sigma\xi/2}
\leq
2\|\mathcal F\psi\|_\infty
e^{-\xi^{\mathsf T}\Sigma\xi/2}.
\]
The right-hand side is integrable, so dominated convergence gives
\[
\int_{\mathbb R^d}
|\mathcal F\psi(\xi/\sqrt n)-\mathcal F\psi(0)|
e^{-\xi^{\mathsf T}\Sigma\xi/2}\,\rd\xi
\to 0.
\]
Therefore, we obtain 
\[
\int_{\mathbb R^d}
\left|\mathcal F\psi(\xi/\sqrt n)\Phi_n(\xi/\sqrt n)
-\mathcal F\psi(0)e^{-\xi^{\mathsf T}\Sigma\xi/2}\right|\,\rd\xi\to 0.
\]
Combining this with \eqref{thm:toral-llt-(1)}, 
$\mathcal{F}\psi(0)=\int_{\mathbb R^d}\psi(x)\,\rd x$ and
\[
\frac{1}{(2\pi)^d} 
\int_{\mathbb R^d} e^{-i\xi\cdot y}e^{-\xi^{\mathsf T}\Sigma\xi/2}\,\rd\xi
=g_\Sigma(y),
\]
we conclude that \eqref{llt} holds uniformly in $y\in \mathbb{R}^d$. 

We next establish a bound that allows approximation in the cube-sum norm.
Choose a nonnegative function $\eta\in\mathcal S(\mathbb R^d)$
with compact Fourier support such that
\[
c_\eta:=\min_{x\in[0,1]^d}\eta(x)>0.
\]
Applying \eqref{llt} to $\eta$ gives
\[
\sup_{\substack{n\geq1\\y\in\mathbb R^d}}
n^{d/2}\mu\left(\eta(S_n-\sqrt n\,y)\right)<\infty.
\]
Since $\eta$ is nonnegative and $\eta\geq c_\eta$ on $[0,1]^d$, 
there exists $C>0$ such that 
\[
\begin{aligned}
n^{d/2}\mu\{S_n-\sqrt n\,y\in[0,1]^d\}
\leq c_\eta^{-1}n^{d/2} \mu\left(\eta(S_n-\sqrt n\,y)\right)
\leq C,
\end{aligned}
\]
uniformly in $n\geq1$ and $y\in\mathbb R^d$.
For every $j\in\mathbb Z^d$, we have 
\[
\{S_n-\sqrt n\,y\in j+[0,1]^d\}
=\left\{S_n-\sqrt n\left(y+\frac{j}{\sqrt n}\right)\in[0,1]^d \right\}.
\]
Because the preceding bound is uniform in $y$, 
it follows that for all $n\geq1$, $y\in\mathbb R^d$, and $j\in\mathbb Z^d$, 
\[
n^{d/2}\mu\{S_n-\sqrt n\,y\in j+[0,1]^d\}\leq C. 
\]
For every Borel function $h$ with finite cube-sum norm,
summing over unit cubes gives
\[
\begin{aligned}
n^{d/2}\mu\left(|h(S_n-\sqrt n\,y)|\right)
\leq
\sum_{j\in\mathbb Z^d}
\left(\sup_{x\in j+[0,1]^d}|h(x)|\right)
n^{d/2}\mu\{S_n-\sqrt n\,y\in j+[0,1]^d\}
\leq C\|h\|_{\operatorname{cube}}.
\end{aligned}
\]
This implies that 
\begin{equation}\label{eq:toral-cube-control}
\sup_{\substack{n\geq1\\y\in\mathbb R^d}}
n^{d/2}\mu\left(|h(S_n-\sqrt n\,y)|\right)
\leq C\|h\|_{\operatorname{cube}}.
\end{equation}
The limiting expression satisfies
\[
\sup_{y\in\mathbb R^d}
\left|g_\Sigma(y)\int_{\mathbb R^d}h(x)\,\rd x\right|
\leq\|g_\Sigma\|_\infty\|h\|_{L^1}
\leq\|g_\Sigma\|_\infty\|h\|_{\operatorname{cube}}.
\]
These two bounds show that \eqref{llt} passes to limits
in the cube-sum norm, with convergence still uniform in $y$.

Let $\psi\in\mathcal S(\mathbb R^d)$.
Choose $\chi\in C_c^\infty(\mathbb R^d)$ equal to one
near the origin, and define $\psi_\epsilon$ by
\[
\mathcal F\psi_\epsilon(t)
=\chi(\epsilon t)\mathcal F\psi(t),
\quad \epsilon>0.
\]
Then $\psi_\epsilon$ is a Schwartz function with compact
Fourier support, and $\psi_\epsilon\to\psi$ in
$\mathcal S(\mathbb R^d)$ as $\epsilon\to0$.
Lemma \ref{ch7:lem:schwartz-cube} gives
\[
\|\psi_\epsilon-\psi\|_{\operatorname{cube}}\to0.
\]
Since \eqref{llt} holds for each $\psi_\epsilon$,
the preceding approximation argument proves that 
it also holds for every $\psi\in\mathcal S(\mathbb R^d)$.

For $\psi\in C_c(\mathbb R^d)$, choose
$\psi_j\in C_c^\infty(\mathbb R^d)$ converging uniformly
to $\psi$, with all supports contained in a fixed compact set.
Only finitely many unit cubes meet this set, so
\[
\|\psi_j-\psi\|_{\operatorname{cube}}\to0.
\]
Since each $\psi_j$ is a Schwartz function,
the same approximation argument proves \eqref{llt}
for every $\psi\in C_c(\mathbb R^d)$.

Finally, let $B\subset\mathbb R^d$ be a bounded Borel set 
whose boundary has Lebesgue measure zero. 
For every $\epsilon>0$, choose nonnegative
$\psi_-,\psi_+\in C_c(\mathbb R^d)$ such that
\[
\psi_-\leq\mathbf 1_B\leq\psi_+,
\quad
\int_{\mathbb R^d}(\psi_+-\psi_-)\,\rd x<\epsilon.
\]
Applying \eqref{llt} to $\psi_-$ and $\psi_+$ yields 
\[
\limsup_{n\to\infty}\sup_{y\in\mathbb R^d}
\left|
n^{d/2}\mu\{S_n-\sqrt n\,y\in B\}
-g_\Sigma(y)\operatorname{Leb}(B)
\right|
\leq\|g_\Sigma\|_\infty\epsilon.
\]
Letting $\epsilon\to0$ proves the assertion for indicators. 
This completes the proof. 
\end{proof}

\begin{proof}[Proof of Corollary \ref{cor:toral-mllt}] 
We first prove the result for $a,b\in C^1(\mathbb T^m,\mathbb C)$.
By homogeneity, we may assume that $\|a\|_\infty,\|b\|_\infty\leq1$. 
Set
\[
\Phi_n^{a,b}(t)=\mu\left(a(b\circ T^n)e^{it\cdot S_n}\right).
\]
The insertion argument of Lemma \ref{lem:outer-frequency} applies with
\[
v_0=\overline a, \quad
v_j=K^*U^{-k}v_{j-1}, \quad
I_j=\langle v_j,U^{n-jk}b\rangle_{L^2}.
\]
With our convention for the inner product,
\[
I_0
=\langle\overline a,U^nb\rangle_{L^2}
=\mu\left(a(b\circ T^n)e^{it\cdot S_n}\right)
=\Phi_n^{a,b}(t).
\]
The operators $U^{-k}$ and $K^*$ are contractions on $L^\infty$, 
so $\|v_j\|_\infty\leq\|a\|_\infty$.
Since $[v_0]_u<\infty$, the same seminorm estimates give
\[
[v_j]_u
\leq Ce^{-\gamma k}[v_{j-1}]_u+C_R\|a\|_\infty.
\]
Thus, for $k\geq k_0$, we have $\sup_{j\geq0}[v_j]_u\leq C_{R,a}$. 
For the observable $b$, we have
\[
\|(I-V_{A^qx_s})b\|_2
\leq C_R\|b\|_{C^1}|A^qx_s|
\leq C_{R,b}e^{-\lambda q}.
\] 
The proof of Lemma \ref{lem:outer-frequency} therefore gives
\[
\sup_{(\log n)^2/\sqrt n\leq|t|\leq R}
|\Phi_n^{a,b}(t)|
=O_{R,a,b}(n^{-d-2}).
\]

For the central range, set $r=\lceil D\log n\rceil$,
where $D$ is sufficiently large.
Deleting the first and last $r$ terms of $S_n$ changes
$\Phi_n^{a,b}(t)$ by at most $C_{a,b}r|t|$. 
Set $\ell=n-2r$ and
\[
G=e^{it\cdot S_\ell}(b\circ T^{n-r}).
\]
After deleting the first and last $r$ summands,
the resulting expression is $\mu(a(G\circ T^r))$.
For $|t|\leq1$, the chain rule and polynomial growth
of $A^j$ on $E^{cs}$ give $\|G\|_\infty\leq\|b\|_\infty$
and, for some fixed $P>0$,
\[
\begin{aligned}
\|D_{E^{cs}}G\|_\infty
\leq C_b\left(|t|\sum_{j=0}^{\ell-1}\|A^j|_{E^{cs}}\|
+\|A^{n-r}|_{E^{cs}}\|\right)
\leq C_b n^P.
\end{aligned}
\]
Applying Lemma \ref{lem:directional-mixing} to $a$ and $G$
therefore gives
\[
\begin{aligned}
|\mu(a(G\circ T^r))-\mu(a)\mu(G)|
\leq Ce^{-cr}\left( \|D_{E^u}a\|_2\|G\|_2
+\|a\|_2\|D_{E^{cs}}G\|_2 \right)
\leq C_{a,b}e^{-cr}n^P.
\end{aligned}
\]

To estimate $\mu(G)$, set
\[
F=\exp\left(it\cdot\sum_{j=0}^{\ell-1}\varphi\circ T^{-j}\right).
\]
Since $\ell=n-2r$, we have $n-r-(\ell-1)=r+1$.
By $T$-invariance of $\mu$,
\[
\begin{aligned}
\mu(G)
&=\mu\left(G\circ T^{-(\ell-1)}\right)
=\mu\left(
\exp\left(it\cdot\sum_{j=0}^{\ell-1}
\varphi\circ T^{j-(\ell-1)}\right)
(b\circ T^{n-r-(\ell-1)})
\right)\\
&=\mu\left(
\exp\left(it\cdot\sum_{j=0}^{\ell-1}
\varphi\circ T^{-j}\right)
(b\circ T^{r+1})
\right)
=\mu\left(F(b\circ T^{r+1})\right).
\end{aligned}
\]
Similarly, we have 
\[
\begin{aligned}
\mu(F)
=\mu\left(F\circ T^{\ell-1}\right)
=\mu\left(\exp\left(it\cdot\sum_{j=0}^{\ell-1}
\varphi\circ T^{\ell-1-j}\right)\right)
=\mu\left(e^{it\cdot S_\ell}\right)
=\Phi_\ell(t).
\end{aligned}
\] 
Since $A^{-1}$ contracts $E^u$, the chain rule gives
\[
\|D_{E^u}F\|_\infty
\leq C|t|\sum_{j=0}^{\ell-1}\|A^{-j}|_{E^u}\|
\leq C|t|.
\]
Applying Lemma \ref{lem:directional-mixing} to $F$ and $b$, 
and using $|F|=1$ and $|t|\leq1$, we obtain 
\[
\begin{aligned}
|\mu(G)-\Phi_\ell(t)\mu(b)|
\leq Ce^{-c(r+1)}\left( \|D_{E^u}F\|_2\|b\|_2+\|F\|_2\|D_{E^{cs}}b\|_2 \right)
\leq C_b e^{-cr}.
\end{aligned}
\]
Choose $D$ sufficiently large that $cD>P+2$.
Since $r=\lceil D\log n\rceil$, both mixing errors
are then $O_{a,b}(n^{-2})$.
Combining these estimates with the error
$C_{a,b}r|t|$ from deleting the first and last $r$ summands
gives
\[
\Phi_n^{a,b}(t)
=\mu(a)\mu(b)\Phi_{n-2r}(t)
+O_{a,b}\left(r|t|+n^{-2}\right),
\quad  |t|\leq1.
\] 

For large $n$, the central frequency range for $n$
is contained in that for $n-2r$.
Applying Lemma \ref{lem:central} and using
\[
|e^{-(n-2r)Q(t)/2}-e^{-nQ(t)/2}|
\leq Cr|t|^2,
\]
we obtain
\[
\sup_{|t|\leq(\log n)^2/\sqrt n}
\left|
\Phi_n^{a,b}(t)
-\mu(a)\mu(b)e^{-nQ(t)/2}
\right|
=O_{a,b}(n^{-1/8}).
\]
Indeed, both $r|t|$ and $r|t|^2$ are $o(n^{-1/8})$
on this range.

The Fourier-inversion argument in the proof of
Theorem \ref{thm:toral-llt} now gives the claimed limit
for Schwartz test functions with compact Fourier support.
Moreover, \eqref{eq:toral-cube-control} implies
\[
\sup_{\substack{n\geq1\\y\in\mathbb R^d}}
n^{d/2}
\left|
\mu\left(a(b\circ T^n)h(S_n-\sqrt n\,y)\right)
\right|
\leq C\|a\|_\infty\|b\|_\infty
\|h\|_{\operatorname{cube}}
\]
for every Borel function $h$ with finite cube-sum norm.
The limiting expression also satisfies
\[
\sup_{y\in\mathbb R^d}
\left|
\mu(a)\mu(b)g_\Sigma(y)
\int_{\mathbb R^d}h(x)\,\rd x
\right|
\leq
\|a\|_\infty\|b\|_\infty\|g_\Sigma\|_\infty
\|h\|_{\operatorname{cube}}.
\]
The same approximation argument therefore extends the limit
first to all Schwartz functions and then to every
$\psi\in C_c(\mathbb R^d)$.

Finally, let $a,b\in C(\mathbb T^m,\mathbb C)$ and approximate
them uniformly by $C^1$ functions $\widetilde a,\widetilde b$.
By \eqref{eq:toral-cube-control}, we have 
\[
\begin{aligned}
&\sup_{\substack{n\geq1\\y\in\mathbb R^d}}
n^{d/2}\left|\mu\left(
[a(b\circ T^n)-\widetilde a(\widetilde b\circ T^n)]
\psi(S_n-\sqrt n\,y)\right)\right|\\
&\quad\leq
C\left(\|a-\widetilde a\|_\infty\|b\|_\infty
+\|\widetilde a\|_\infty\|b-\widetilde b\|_\infty\right)\|\psi\|_{\operatorname{cube}}.
\end{aligned}
\]
The limiting coefficient
$\mu(\widetilde a)\mu(\widetilde b)$ converges to
$\mu(a)\mu(b)$ under these approximations.
Passing to the limit proves this corollary. 
\end{proof}

\bigskip
\noindent\textsc{Chern Institute of Mathematics and LPMC, Nankai University, Tianjin 300071 China}\\
Email: \texttt{dongchg@nankai.edu.cn}

\medskip
\noindent\textsc{Chern Institute of Mathematics and LPMC, Nankai University, Tianjin 300071 China}\\
Email: \texttt{qiujieqiao@mail.nankai.edu.cn}

\end{document}